\documentclass[reqno, dvipsnames]{amsart}
\usepackage{lmodern}
\usepackage[T1]{fontenc}
\usepackage[utf8]{inputenc}
\usepackage[margin=1.5in]{geometry}

\usepackage{amssymb,amsfonts,amsmath, mathtools}

\usepackage{enumitem}
\usepackage{csquotes} 
\usepackage{booktabs} 
\usepackage{array}
\usepackage{stackengine}
\usepackage{caption}
\usepackage{bm,bbm}
\usepackage{tikz}
\usepackage{tikz-cd}
\usepackage{bbm}
\usepackage{graphicx}
\usepackage{comment}

\usetikzlibrary{calc}
\usepackage{tikz}

\usepackage{stmaryrd}
\usepackage{xspace}

\usepackage{xargs}            
\usepackage{etoolbox}

\usepackage{xcolor} 
\definecolor{DefColor}{RGB}{139,30,30} 
\definecolor{citeblue}{RGB}{0, 4, 37}
\definecolor{crefcolor}{RGB}{0, 4, 37} 

\usepackage[pagebackref]{hyperref}
\hypersetup{                    
	colorlinks, linkcolor=crefcolor, 
	citecolor=citeblue, urlcolor=black
} 
\usepackage[nameinlink,capitalise,noabbrev]{cleveref}

\makeatletter
\renewcommand{\subsection}{%
  \par
  \if@nobreak
    \vskip8pt\relax 
  \fi
  \@startsection{subsection}{2}{\z@}%
    {-8pt}
    {2pt}
    {\normalfont\bfseries}%
}
\makeatother

\makeatletter
\renewcommand{\subsubsection}{%
  \par
  \if@nobreak
    \vskip8pt\relax
  \fi
  \@startsection{subsubsection}{3}{\z@}%
    {-8pt}
    {2pt}
    {\normalfont\itshape}%
}
\makeatother

\newcommand{\subsubsubsection}[1]{\medskip\textit{#1}.\;}

\newcommand\noloc{%
	\nobreak
	\mspace{6mu plus 1mu}
	{:}
	\nonscript\mkern-\thinmuskip
	\mathpunct{}
	\mspace{2mu}
}

\newtheorem{thm}{Theorem}[subsection]
\newtheorem*{thm*}{Theorem}

\newtheorem*{thmB}{Theorem B}
\newtheorem*{thmC}{Theorem C}
\newtheorem*{thmD}{Theorem D}
\newtheorem*{proposition*}{Proposition}

\newtheorem{theorem}[thm]{Theorem}
\newtheorem{corollary}[thm]{Corollary}
\newtheorem{proposition}[thm]{Proposition}
\newtheorem{lemma}[thm]{Lemma}

\newtheorem*{question*}{Question}
\newtheorem*{motquestion*}{Motivating question}

\newtheorem*{theorem*}{Theorem} 
\newtheorem*{conjecture*}{Conjecture}

\theoremstyle{definition}       
\newtheorem{definition}[thm]{Definition}
\newtheorem*{definition*}{Definition}
\newtheorem*{applications*}{Applications}
\newtheorem{construction}[thm]{Construction}
\newtheorem{example}[thm]{Example}
\newtheorem*{example*}{Example}
\newtheorem{examples}[thm]{Examples}
\newtheorem{notation}[thm]{Notation}
\newtheorem*{notation*}{Notation}
\newtheorem{observation}[thm]{Observation}

\newtheorem{warning}[thm]{Warning}
\newtheorem{remark}[thm]{Remark}
\newtheorem*{remark*}{Remark}
\newtheorem{convention}[thm]{Convention}

\newtheorem{motivation}[thm]{Motivation}

\newtheorem{recollection}[thm]{Recollection} 

\newtheorem{introthm}{Theorem}

\Crefname{introthm}{Theorem}{Theorems}
\Crefname{thm}{Theorem}{Theorems}
\Crefname{improvement}{Improvement}{Improvements}
\Crefname{conjecture}{Conjecture}{Conjectures}
\Crefname{question}{Question}{Questions}
\Crefname{claim}{Claim}{Claims}
\Crefname{construction}{Construction}{Constructions}
\Crefname{examples}{Examples}{Examples}
\Crefname{notation}{Notation}{Notations}
\Crefname{observation}{Observation}{Observations}
\Crefname{hypothesis}{Hypothesis}{Hypotheses}
\Crefname{warning}{Warning}{Warnings}
\Crefname{convention}{Convention}{Conventions}
\Crefname{summary}{Summary}{Summaries}
\Crefname{goal}{Goal}{Goals}
\Crefname{idea}{Idea}{Ideas}
\Crefname{motivation}{Motivation}{Motivations}
\Crefname{scenario}{Scenario}{Scenarios}
\Crefname{recollection}{Recollection}{Recollections}

\makeatletter
\newcommand{\NoIndentAfterEnvironment}[1]{%
  \AfterEndEnvironment{#1}{%
    \@afterindentfalse
    \@afterheading
  }%
}
\makeatother

\forcsvlist{\NoIndentAfterEnvironment}{%
thm,thm*,thmA,thmB,thmC,thmD,%
proposition*,improvement,theorem,corollary,proposition,lemma,%
conjecture,question,question*,claim,theorem*,conjecture*,%
definition,definition*,construction,example,examples,notation,%
observation,hypothesis,slogan,warning,remark,convention,%
summary,goal,idea,motivation,scenario,recollection,proof%
}
\newcommand{\citeThm}[2]{\cite[Thm.~#1]{#2}}
\newcommand{\citeProp}[2]{\cite[Prop.~#1]{#2}}
\newcommand{\citeLem}[2]{\cite[Lem.~#1]{#2}}
\newcommand{\citeCor}[2]{\cite[Cor.~#1]{#2}}
\newcommand{\citeConstr}[2]{\cite[Constr.~#1]{#2}}
\newcommand{\citeEx}[2]{\cite[Ex.~#1]{#2}}
\newcommand{\citeRem}[2]{\cite[Rem.~#1]{#2}}
\newcommand{\citeDef}[2]{\cite[Def.~#1]{#2}}
\newcommand{\citeVar}[2]{\cite[Var.~#1]{#2}}
\newcommand{\citeNot}[2]{\cite[Not.~#1]{#2}}
\newcommand{\citeSec}[2]{\cite[Sec.~#1]{#2}}
\newcommand{\citeCh}[2]{\cite[Ch.~#1]{#2}}

\newcommand{\boldsubsubsection}[1]{%
  \par\addvspace{1.5ex plus 0.5ex minus 0.2ex}%
  \noindent\textbf{#1}\par\nobreak\vspace{0.5ex}%
}

\newcommand{\C}{\mathbb{C}}

\newcommand{\N}{\mathbb{N}}

\newcommand{\R}{\mathbb{R}}
\newcommand{\Z}{\mathbb{Z}}

\newcommand{\bA}{\mathbb{A}}

\newcommand{\bD}{\mathrm{SD}}
\newcommand{\bE}{\mathbb{E}}
\newcommand{\bG}{\mathbb{G}}
\newcommand{\bH}{\mathbb{H}}

\newcommand{\bP}{\mathbb{P}}
\newcommand{\bQ}{\bm{Q}}
\newcommand{\bS}{\mathbb{S}}
\newcommand{\bT}{\mathbb{T}}

\DeclareMathOperator{\bigB}{B}

\DeclareMathOperator{\bigU}{U}

\DeclareMathOperator{\cA}{\mathcal{A}}
\newcommand{\cB}{\mathcal{B}}
\DeclareMathOperator{\cC}{\mathcal{C}}
\DeclareMathOperator{\cD}{\mathcal{D}}
\DeclareMathOperator{\cE}{\mathcal{E}}
\DeclareMathOperator{\cF}{\mathcal{F}}
\DeclareMathOperator{\cG}{\mathcal{G}}
\newcommand{\cH}{\mathcal{H}}

\newcommand{\cK}{\mathcal{K}}
\newcommand{\cL}{\mathcal{L}}
\newcommand{\cM}{\mathcal{M}}
\newcommand{\cN}{\mathcal{N}}
\DeclareMathOperator{\cO}{\mathcal{O}}
\DeclareMathOperator{\cP}{\mathcal{P}}

\newcommand{\cR}{\mathcal{R}}
\DeclareMathOperator{\cS}{\mathcal{S}}
\DeclareMathOperator{\cT}{\mathcal{T}}

\newcommand{\cX}{\mathcal{X}}
\newcommand{\cY}{\mathcal{Y}}

\newcommand{\tj}{\tilde{\jmath}}

\newcommand{\mdef}[1]{\textcolor{DefColor}{#1}} 
\newcommand{\tdef}[1]{\textit{\mdef{#1}}}

\DeclareRobustCommand{\minwidthbox}[2]{%
	\mathmakebox[\ifdim#2<\width\width\else#2\fi]{#1}%
}

\newcommand{\too}[1][]{\xrightarrow{\minwidthbox{#1}{1em}}}
\newcommand{\oot}[1][]{\xleftarrow{\minwidthbox{#1}{1em}}}
\newcommand{\iso}{\too[\smash{\raisebox{-0.5ex}{\ensuremath{\scriptstyle\sim}}}]}
\newcommand{\osi}{\oot[\smash{\raisebox{-0.5ex}{\ensuremath{\scriptstyle\sim}}}]}
\newcommand{\isoo}{\too[\;\smash{\raisebox{-0.5ex}{\ensuremath{\scriptstyle\sim}}}\;]}
\newcommand{\into}{\hookrightarrow}%
\newcommand{\intoo}[1][]{\xhookrightarrow{\minwidthbox{#1}{1em}}}
\newcommand{\onto}{\twoheadrightarrow}%
\newcommand{\qin}{\quad\in}

\tikzset{curve/.style={settings={#1},to path={(\tikztostart)
			.. controls ($(\tikztostart)!\pv{pos}!(\tikztotarget)!\pv{height}!270:(\tikztotarget)$)
			and ($(\tikztostart)!1-\pv{pos}!(\tikztotarget)!\pv{height}!270:(\tikztotarget)$)
			.. (\tikztotarget)\tikztonodes}},
	settings/.code={\tikzset{quiver/.cd,#1}
		\def\pv##1{\pgfkeysvalueof{/tikz/quiver/##1}}},
	quiver/.cd,pos/.initial=0.35,height/.initial=0}

\tikzset{between/.style n args={2}{/tikz/execute at end to={
			\tikzset{spath/split at keep middle={current}{#1}{#2}}
}}}

\tikzset{tail reversed/.code={\pgfsetarrowsstart{tikzcd to}}}
\tikzset{2tail/.code={\pgfsetarrowsstart{Implies[reversed]}}}
\tikzset{2tail reversed/.code={\pgfsetarrowsstart{Implies}}}
\tikzset{no body/.style={/tikz/dash pattern=on 0 off 1mm}}

\DeclareMathOperator{\Cat}{Cat}
\DeclareMathOperator{\cat}{cat}
\newcommand{\CatL}{\Cat_L}
\newcommand{\CatR}{\Cat_R}
\DeclareMathOperator{\Catl}{\Cat}

\newcommand{\bCat}{\mathbf{Cat}}
\newcommand{\bFun}{\mathbf{Fun}}
\newcommand{\bCatlaxt}{\bCat^{\lax,\otimes}}

\newcommand{\PrL}{\mathrm{Pr}{}^L} 

\newcommand{\PrLst}{\PrL_{\mathrm{st}}}
\newcommand{\PrLwst}{\mathrm{Pr}^{L,\omega}_{\mathrm{st}}}
\DeclareMathOperator{\rex}{rex}

\newcommand{\perpAff}{\prescript{\perp}{}{\Aff}}

\newcommand{\laxsliceF}{\int_{\bm{C}_f}\left\{ \Spc_{\bullet}^{\omega} \xRightarrow{\,\oplax\,}\aff_{\!/\bm{C}_f(\bullet)}\right\}^{\op}}

\DeclareMathOperator{\An}{An}
\DeclareMathOperator{\Spc}{\An} 

\DeclareMathOperator{\Sp}{Sp} 

\DeclareFontFamily{U}{dmjhira}{}
\DeclareFontShape{U}{dmjhira}{m}{n}{ <-> dmjhira }{}
\DeclareRobustCommand{\yo}{\text{\usefont{U}{dmjhira}{m}{n}\symbol{"48}}} 

\DeclareMathOperator{\Ab}{Ab}

\DeclareMathOperator{\CAlg}{CAlg}
\DeclareMathOperator{\cCAlg}{cCAlg}

\DeclareMathOperator{\grp}{grp}
\DeclareMathOperator{\CMon}{CMon}

\DeclareMathOperator{\Grp}{Grp}
\DeclareMathOperator{\LMod}{LMod}
\DeclareMathOperator{\Set}{Set}

\DeclareMathOperator{\fact}{fact}
\DeclareMathOperator{\ff}{ff}
\DeclareMathOperator{\inj}{inj}
\DeclareMathOperator{\sm}{sm}
\DeclareMathOperator{\sur}{sur}

\DeclareMathOperator{\CptLie}{CptLie}
\DeclareMathOperator{\Glo}{Glo}
\newcommand{\Gloab}{\Glo_{\Ab}}
\newcommand{\Glori}{\Glo_{\cT}}
\DeclareMathOperator{\gl}{gl}
\DeclareMathOperator{\RO}{RO}
\DeclareMathOperator{\Tori}{Tori}

\newcommand{\Bclas}[1]{\bigB\mkern-3mu #1} 
\newcommand{\Bclastwo}[1]{\bigB^2\mkern-3mu #1} 
\newcommand{\Bclass}[2]{\text{B}_{#1}{(#2)}}    

\newcommand{\Bgl}[1]{\cB\mkern-0.3mu #1}   

\DeclareMathOperator{\hyphen}{-}

\DeclareMathOperator{\hyphenabglobal}{Ab-gl}
\DeclareMathOperator{\hyphenaff}{-uni}
\DeclareMathOperator{\hyphenglobal}{-gl}

\newcommand{\TAff}{\cT\!\!\hyphenaff}
\newcommand{\TAffine}{$\cT$-unipotent\xspace}

\newcommand{\TAffiness}{$\cT$-unipotence\xspace}
\newcommand{\TAffineb}{$\cT$-unipotent }

\providecommand\sslash{\mathbin{/\mkern-5.5mu/\mkern-1mu}}
\DeclareMathOperator{\hgl}{\sslash}
\newcommand{\Spcgl}{\Spc_{\gl}}
\newcommand{\SpcglF}{\Spc_{\cF\!\hyphen\!\gl}}
\newcommand{\Spcglab}{\Spc_{\hyphenabglobal}} 

\newcommand{\SpcpG}{\Spc_{G,\ast}} 
\DeclareMathOperator{\Spgl}{Sp_{gl}} 
\newcommand{\SpglF}{\Sp_{\cF\!\hyphen\!\gl}}
\newcommand{\SpglFp}{\Sp_{\cF'\!\hyphen\!\gl}}
\newcommand{\SpglT}{\Sp_{\cT\!\hyphen\!\gl}}
\newcommand{\Spglab}{\Sp_{\hyphenabglobal}}

\DeclareMathOperator{\Orb}{Orb}

\DeclareMathOperator{\preor}{preOr}
\DeclareMathOperator{\orbl}{orble}
\newcommand{\Corbl}{\orbl}
\newcommand{\Cori}{\ORI}
\newcommand{\unCori}{\ori}
\DeclareMathOperator{\ori}{or}
\DeclareMathOperator{\ORI}{Or}
\DeclareMathOperator{\ext}{ext}

\DeclareMathOperator{\Stk}{Stk}
\DeclareMathOperator{\FSpDm}{FSpDM}

\DeclareMathOperator{\SpDm}{SpDM}
\DeclareMathOperator{\ad}{ad}
\DeclareMathOperator{\cn}{cn}
\DeclareMathOperator{\cpl}{cpl}
\newcommand{\hyphencpl}{\text{-}\!\cpl}
\DeclareMathOperator{\nc}{nc}

\DeclareMathOperator{\Spec}{Spec}
\DeclareMathOperator{\Spf}{Spf}
\DeclareMathOperator{\cSpec}{cSpec}
\newcommand{\Spet}{\mathrm{Spét}}
\DeclareMathOperator{\Lat}{Lat}
\newcommand{\LatZ}{\Lat_{\Z}}
\DeclareMathOperator{\Aff}{aff}
\newcommand{\aff}{{\mathrm{aff}}}
\DeclareMathOperator{\oAff}{1Aff}

\DeclareMathOperator{\QCoh}{QCoh}
\DeclareMathOperator{\dbl}{dbl}
\DeclareMathOperator{\Hyp}{FHyp}

\DeclareMathOperator{\Shv}{Shv}

\newcommand{\et}{\textup{ét}}

\DeclareMathOperator{\thick}{thick}
\newcommand{\heart}{\heartsuit}

\DeclareMathOperator{\Fun}{Fun}
\DeclareMathOperator{\const}{const}
\DeclareMathOperator{\Ar}{Ar} 
\DeclareMathOperator{\Mod}{Mod}
\newcommand{\Map}{\operatorname{Map}} 
\newcommand{\map}{\operatorname{map}}  
\DeclareMathOperator{\End}{End} 
\DeclareMathOperator{\Hom}{\underline{Hom}} 

\DeclareMathOperator{\fib}{fib}
\DeclareMathOperator{\cofib}{cofib}
\DeclareMathOperator{\colim}{colim}
\DeclareMathOperator{\pt}{pt}
\DeclareMathOperator{\unit}{\mathbbm{1}}

\DeclareMathOperator{\op}{op}

\DeclareMathOperator{\can}{can}

\DeclareMathOperator{\im}{Im}

\DeclareMathOperator{\Res}{Res}
\DeclareMathOperator{\res}{res}
\DeclareMathOperator{\red}{red}
\DeclareMathOperator{\Ind}{Ind}

\DeclareMathOperator{\ev}{ev}
\DeclareMathOperator{\pr}{pr}
\DeclareMathOperator{\id}{id}

\DeclareMathOperator{\Sym}{Sym}
\DeclareMathOperator{\Lan}{Lan}
\DeclareMathOperator{\Ran}{Ran}
\DeclareMathOperator{\fgt}{fgt}
\newcommand{\Unco}[1]{\mathrm{Un}^\mathrm{co}(#1)}

\newcommand{\adj}[4]{#1\;\negmedspace\colon #2\rightleftarrows #3 \noloc\negmedspace\; #4}
\DeclareMathOperator{\lex}{lex}
\DeclareMathOperator{\Nat}{Nat}

\newcommand{\laxlim}{\operatorname*{laxlim}}

\DeclareMathOperator{\lax}{lax}
\DeclareMathOperator{\oplax}{oplax}

\DeclareMathOperator{\GGL}{GGL}

\DeclareMathOperator{\Repr}{FamCoh}
\newcommand{\Rep}[1]{\Repr_{#1}^{\mathrm{st}}}
\newcommand{\Repust}[1]{\Repr_{#1,}^{\mathrm{ust}}}
\newcommand{\Reppt}[1]{\Repr_{#1}^{\mathrm{pt}}}
\newcommand{\Replax}[1]{\Repr_{#1}^{\mathrm{st},\lax}}

\newcommand{\SpIgl}{\Sp_{\cF\mkern-3mu\hyphenglobal}}
\newcommand{\SpIgllax}{\SpIgl^{\lax}}

\newcommand{\deAb}{{pal}}
\newcommand{\DeAb}{Pal}
\newcommand{\preAbObj}{\deAb-object\xspace}
\newcommand{\preAbObjb}{\deAb-object }
\newcommand{\PreAbObjb}{\DeAb-object }
\newcommand{\preAbObjs}{\deAb-objects\xspace}
\newcommand{\preAbObjsb}{\deAb-objects }
\newcommand{\PreAbObjsb}{\DeAb-objects }

\newcommand{\uPreAbObj}{unital \deAb-object}
\newcommand{\uPreAbObjb}{unital \deAb-object }
\newcommand{\uPreAbObjs}{unital \deAb-objects}
\newcommand{\preAbcurve}{Cartier \deAb}
\newcommand{\preAbcurves}{Cartier pals\xspace}
\newcommand{\preAbcurveb}{Cartier \deAb\xspace}
\newcommand{\preAbcurvesb}{Cartier pals }
\newcommand{\PreAbcurvesb}{Cartier pals }
\newcommand{\monic}{monic}
\newcommand{\monicb}{monic }
\newcommand{\abglRing}{Ab-global $\bE_{\infty}$-ring\xspace}
\newcommand{\abglRingb}{Ab-global $\bE_{\infty}$-ring }
\newcommand{\abglRings}{Ab-global $\bE_{\infty}$-rings\xspace}
\newcommand{\abglRingsb}{Ab-global $\bE_{\infty}$-rings }
\newcommand{\spaceb}{anima }
\newcommand{\spaces}{anima}
\newcommand{\spacesb}{anima }

\DeclareMathOperator{\preAbo}{\deAb}
\newcommand{\SPals}{Curval pals\xspace} 
\newcommand{\Spal}{curval pal\xspace}
\newcommand{\Spalb}{curval pal }
\newcommand{\Spals}{curval pals\xspace}
\newcommand{\Spalsb}{curval pals }
\DeclareMathOperator{\tor}{tor}
\DeclareMathOperator{\tors}{tor}
\newcommand{\preAbTorso}{\preAbo_{\tors}}
\DeclareMathOperator{\fg}{fg}
\newcommand{\uPreAbo}{\preAbo_{0}}
\newcommand{\preAb}[1]{\preAbo(#1)}
\newcommand{\preAbTors}[1]{\preAbTorso(#1)}
\newcommand{\uPreAb}[1]{\uPreAbo(#1)}

\newcommand{\PDual}[1]{\widehat{#1}}

\newcommand{\CoH}{\mathrm{FamCoh}}
\newcommand{\CohoDF}{{\CoH_{\cF}}}
\newcommand{\CohoDAb}{{\CoH_{\Ab}}}
\newcommand{\CohoAb}{{\CoH_{\Ab}}}
\DeclareMathOperator{\coeff}{coeff}

\newcommand{\FamCohForist}{\CoH^{\ori}_{\cF}}
\newcommand{\FamCohFTori}{\CoH^{\cT\!\text{-}\!\ori}_{\cF}}
\newcommand{\FamCohAbTorisep}{\CoH^{\cT\!\text{-}\!\ori}_{\Ab,\sep}}
\newcommand{\FamCohAbTstsep}{\CoH^{\cT\!\text{-}\mathrm{st}}_{\Ab,\sep}}

\newcommand{\FamCohFFori}{\CoH^{\cF\!\text{-}\!\ori}_{\cF}}
\newcommand{\FamCohTorisep}{\CoH^{\ori}_{\cT,\sep}}
\newcommand{\FamCohTstsep}{\CoH^{\mathrm{st}}_{\cT,\sep}}

\newcommand{\FamCohF}{\CoH_{\cF}}
\newcommand{\FamCohFOrb}{\CoH_{\cF}^{\Orb}}

\DeclareMathOperator{\sep}{sep}

\newsavebox\ellbox
\AtBeginDocument{\sbox\ellbox{\tikz[x=.32ex,y=.3ex,line width=.066em,
    line cap=round,baseline=-.215em]
  \draw plot[domain=-2.08:2.08,samples=41,smooth,variable=\t]
    ({\t*\t-2},{\t*sqrt((\t*\t-3)^2+.25)});}}

\newcommand{\ellcurve}{\mathord{\mathchoice
  {\usebox\ellbox}{\usebox\ellbox}
  {\scalebox{.7}{\usebox\ellbox}}{\scalebox{.5}{\usebox\ellbox}}}}

\newsavebox\mellbox
\AtBeginDocument{\sbox\mellbox{\tikz[x=.32ex,y=.32ex,line width=.06em,
    line cap=round,baseline=-.215em]
  \draw[DefColor] plot[domain=-2.08:2.08,samples=41,smooth,variable=\t]
    ({\t*\t-2},{\t*sqrt((\t*\t-3)^2+.25)});}}

\newcommand{\mellcurve}{\mathord{\mathchoice
  {\usebox\mellbox}{\usebox\mellbox}
  {\scalebox{.7}{\usebox\mellbox}}{\scalebox{.5}{\usebox\mellbox}}}}
  
\DeclareMathOperator{\glGrp}{\ellcurve\text{-}\mathrm{pal}}
\DeclareMathOperator{\mglGrp}{\mellcurve\text{-}\mathrm{pal}}
\DeclareMathOperator{\univ}{univ}
\DeclareMathOperator{\FG}{FG}
\newcommand{\Mfg}{\cM_{\mathrm{fg}}}
\newcommand{\Mell}{\cM_{\mathrm{ell}}}
\DeclareMathOperator{\add}{add}

\newcommand{\ecurve}{{\textup{\textbf{E}}}}

\DeclareMathOperator{\Vect}{Vect}
\newcommand{\bGO}[1][G]{\Vect_{#1}^{\simeq}}
\newcommand{\bglO}{\Vect_{\gl}^{\simeq}}
\newcommand{\BGOP}[1][G]{\Vect_{#1}^{\mathrm{gp}}}
\newcommand{\BglOP}{\Vect_{\gl}^{\mathrm{gp}}}

\DeclareMathOperator{\thom}{th}
\DeclareMathOperator{\Thom}{Th}
\DeclareMathOperator{\KO}{KO}
\DeclareMathOperator{\ku}{ku}
\DeclareMathOperator{\KU}{KU}
\DeclareMathOperator{\conj}{conj}
\DeclareMathOperator{\MU}{MU}
\DeclareMathOperator{\MUP}{MUP}
\DeclareMathOperator{\TMF}{TMF}

\usepackage[colorinlistoftodos,prependcaption,textsize=tiny]{todonotes}
\newcommandx{\change}[2][1=]{\todo[linecolor=blue,backgroundcolor=blue!25,bordercolor=blue,#1]{#2}}
\newcommandx{\info}[2][1=]{\todo[linecolor=OliveGreen,backgroundcolor=OliveGreen!25,bordercolor=OliveGreen,#1]{#2}}
\newcommandx{\thiswillnotshow}[2][1=]{\todo[disable,#1]{#2}}
\newcommandx{\unsure}[2][1=]{\todo[linecolor=red,backgroundcolor=red!25,bordercolor=red,#1]{#2}}

\definecolor{fabiopurple}{RGB}{155, 48, 255} 
\definecolor{lennartteal}{RGB}{0, 128, 128}  
\newcommandx{\fabio}[2][1=]{\todo[linecolor=fabiopurple,backgroundcolor=fabiopurple!25,bordercolor=fabiopurple,#1]{#2}}
\newcommandx{\lennart}[2][1=]{\todo[linecolor=lennartteal,backgroundcolor=lennartteal!25,bordercolor=lennartteal,#1]{#2}}
\newcommandx{\sil}[2][1=]{\todo[linecolor=orange,backgroundcolor=orange!25,bordercolor=orange,#1]{#2}}

\usepackage{longtable,array,booktabs,needspace}
\DeclareUnicodeCharacter{00E9}{\ifmmode\acute{e}\else\'{e}\fi}
\newcommand{\GlossaryCurrentGroup}{}
\newcommand{\GlossaryNotationFraction}{.20}
\newcommand{\GlossaryReferenceFraction}{.20}
\newcommand{\GlossaryMeaningFraction}{.60}
\newcommand{\GlossaryGroup}[2]{\par\addvspace{.8\baselineskip}\Needspace{6\baselineskip}\renewcommand{\GlossaryCurrentGroup}{#2}\hypertarget{glossary-group-#1}{}\pdfbookmark[1]{#2}{glossary-bookmark-#1}\noindent\makebox[\linewidth]{\small\textbf{Table #1.}\enspace #2}\par\nobreak}
\newenvironment{GlossaryTable}{%
\setlength{\tabcolsep}{5pt}%
\setlength{\LTleft}{0pt}\setlength{\LTright}{0pt}%
\setlength{\LTpre}{.4\baselineskip}\setlength{\LTpost}{.5\baselineskip}%
\begin{longtable}{@{}>{\raggedright\arraybackslash}p{\GlossaryNotationFraction\linewidth}>{\raggedright\arraybackslash}p{\GlossaryReferenceFraction\linewidth}>{\raggedright\arraybackslash}p{\dimexpr\GlossaryMeaningFraction\linewidth-4\tabcolsep\relax}@{}}%
\toprule
\textbf{Notation}&\textbf{Reference}&\textbf{Meaning}\\
\midrule\endfirsthead
\multicolumn{3}{@{}l}{\small\itshape\GlossaryCurrentGroup\ (continued)}\\[4pt]
\toprule
\textbf{Notation}&\textbf{Reference}&\textbf{Meaning}\\
\midrule\endhead
\bottomrule\endfoot
\bottomrule\endlastfoot
}{\end{longtable}}
\newcommand{\GlossaryEntry}[4]{\hypertarget{glossary-entry-#1}{}#2&{\small #4}&#3\\[3pt]}

\newcommand{\GlossaryRef}[1]{\Cref{#1}}
\newcommand{\GlossaryPage}[1]{\hyperref[#1]{p.~\pageref*{#1}}}

\title[Equivariant cohomology theories via spectral algebraic geometry]{Classifying equivariant cohomology theories via spectral algebraic geometry}
\author{Sil Linskens, Lennart Meier, Fabio Neugebauer}
\date{}

\begin{document}

\begin{abstract}
We introduce the notion of a \emph{curval pal}, which simultaneously generalizes global group laws, $1$-dimensional commutative group schemes and formal groups. We construct a ``genuine global sections'' functor from oriented spectral curval pals to $\bE_\infty$-algebras in globally equivariant spectra (equivariant w.r.t.\ all abelian compact Lie groups). This recovers globally equivariant K-theory and globally equivariant $\TMF$ for $1$-dimensional tori and the universal elliptic curve, respectively. 

We show that genuine global sections has a fully faithful left adjoint, thereby embedding (a large class of) global $\bE_{\infty}$-rings into oriented spectral curval pals. As an example, this allows us to compute the $\bE_{\infty}$-endomorphisms of globally equivariant K-theory. We moreover deduce that complex-oriented global $\bE_{\infty}$-rings are equivalent to oriented spectral global group laws.
\end{abstract}
\maketitle

\setcounter{tocdepth}{2}
\tableofcontents

\newpage

\section*{Introduction}
\label{sec:introduction}
\noindent 
In this article we introduce \emph{\Spals}, a class of spectral algebro-geometric objects containing $1$-dimensional commutative group schemes, as well as (spectral) global group laws. To every oriented \Spal, we functorially associate an \abglRingb of \emph{genuine global sections}, i.e.\ a highly-coherent compatible family of multiplicative $G$-equivariant cohomology theories for all compact abelian Lie groups $G$.  

As examples, genuine global sections produce Borel-equivariant theories from formal groups, forms of globally equivariant $K$-theory from algebraic tori, and globally equivariant elliptic cohomology from elliptic curves. These familiar examples and their universal instances are summarized in
\Cref{tab:global-group-dictionary}.

Curval pals provide an economical higher-algebraic model for many \abglRings: a large class of them, including all complex-orientable ones, embeds faithfully into oriented curval pals. A curval pal only records a diagram of torus fixed points, and so genuine global sections reconstructs from it all of the remaining structure of the \abglRing, such as transfers and fixed points for finite groups.

This algebraic model provides a new tool for calculations in equivariant homotopy theory. We will discuss more applications later in the introduction. However to provide a proof of concept, we highlight one application to global periodic complex $K$-theory. 
\begin{thm*}[{\Cref{thm:endomorphisms-global-K-theory}}]
The mapping space
\[
		\Map_{\CAlg(\Spgl)}
		\bigl(\KU_{\gl},\KU_{\gl}\bigr)
		\simeq
		\{\id,\conj\}_{\mathrm{disc}}
\]
is discrete. Its two points are the identity and complex conjugation. 
\end{thm*}

We achieve this calculation by passing to the algebraic model provided by \Spals, which reduces it to the fact that the \monicb endomorphisms of the multiplicative group $\bG_m$ are multiplication by $1$ and $-1$. We note that the space of non-equivariant $\bE_{\infty}$-endomorphisms of $\KU$ has a copy of $\widehat{\Z}/\Z$ in all odd homotopy; see \Cref{rem:non-equivariant-E-infty-endomorphism-space-of-KU}. Thus, the globally equivariant result is considerably cleaner. We also compute the space of endomorphisms of $\KO_{\gl}$, which ends up being contractible; see \Cref{thm:endomorphism-of-KO}.

We now give some additional history and motivation, and afterwards explain our results and definitions in more detail.
\begin{table}[htt]
	\centering
	\begingroup
	\small
	\renewcommand{\arraystretch}{1.2}
	\newcolumntype{L}[1]{>{\raggedright\arraybackslash}p{#1}}
	\newcommand{\dictionaryrule}{%
		\noalign{%
			\vskip 0.45em
			{\color{black!20}\hrule height 0.3pt}%
			\vskip 0.45em
		}%
	}
	\begin{tabular}{@{}L{0.45\textwidth}L{0.48\textwidth}@{}}
		\toprule
		\textbf{Oriented \Spal} &
		\textbf{Equivariant cohomology theory} \\
		\midrule
		
		Oriented formal groups $\widehat{C}$ over $\cM$ &
		Borel-equivariant cohomology theories
		$\Gamma_{\gl}(\widehat{C})\simeq R^b$, where
		$R=\Gamma(\cM)$ \\
		
		\addlinespace[0.25em]
		\emph{Universal example.}
		The universal oriented formal group &
		The Borel sphere $\bS^b$ \\
		
		\dictionaryrule
		
		Oriented $1$-dimensional algebraic tori &
		Forms of topological $K$-theory
		 \\
		
		\addlinespace[0.25em]
		\emph{Split example.}
		The oriented multiplicative group
		$\bG_{m,\KU}^{\ori}$ &
		Global complex $K$-theory $\KU_{\gl}$ \\
		
		\addlinespace[0.15em]
		\emph{Universal example.}
		The universal oriented torus
		$\cT^{\ori}_{\univ}$ &
		Global real $K$-theory $\KO_{\gl}$ \\
		
		\dictionaryrule
		
		Oriented elliptic curves $\ecurve$ &
		Global equivariant elliptic cohomology
		$\Gamma_{\gl}(\ecurve)$ \\
		
		\addlinespace[0.25em]
		\emph{Universal example.}
		The universal oriented elliptic curve
		$\ecurve^{\univ}$ &
		Global topological modular forms
		$\TMF_{\gl}$ \\
		
		\dictionaryrule
		
		Oriented global group laws  &
		Complex-oriented \abglRingsb \\
		
		\addlinespace[0.25em]
		\emph{Initial example.}
		The initial normalized complex-oriented global group law
		$L^{\Cori}$ &
		The initial complex-oriented
		\abglRingb $L_{\Cori,\gl}$ \\
		~
	\end{tabular}
	\endgroup
	\caption{The dictionary between oriented \Spalsb and
		globally equivariant cohomology theories. The objects on the right
		are obtained from those on the left by the genuine global sections functor, cf. \Cref{sec_7examples_of_gen_global_secs}}
	\label{tab:global-group-dictionary}
\end{table}
\subsection{History and motivation}

The motivation for curval pals comes from the plethora of examples of important equivariant cohomology theories which arise from algebraic groups.

\subsubsection*{Equivariant $K$-theory and the multiplicative group}
An instructive example is equivariant complex $K$-theory. Let \phantomsection\label{page:circle-group}$\mdef{\bT}=U(1)$ and let $z$ denote its tautological character. The coefficient ring of genuine $\bT$-equivariant $K$-theory is
\begin{equation*}
\KU_{\bT}^0(\pt)
\cong \mathrm{RU}(\bT)
\cong \Z[z^{\pm1}]
\cong \Gamma(\bG_m).
\end{equation*}
This identification also respects the group structure of the multiplicative group $\bG_m$: restriction along multiplication $\bT\times\bT\to\bT$ sends $z$ to $z_1z_2$ and hence agrees with the coproduct on $\Gamma(\bG_m)$. In fact, equivariant $K$-theory encodes the entire multiplicative group $\bG_m$ (over $\Spec(\KU)$); see \cite[Section 4]{GM1}.

\subsubsection*{Borel cohomology and formal groups}

Recall that, by the Atiyah--Segal completion theorem, we have an isomorphism
\begin{equation*}
\KU^0(\Bclas{\bT})
\cong \mathrm{RU}(\bT)^\wedge_{(1-z)}
\cong \Z\llbracket x\rrbracket,
\qquad x=1-z.
\end{equation*}
Once again the product on $\bT$, which corresponds geometrically to the tensor product of complex line bundles, endows the left hand side with the structure of a group. The isomorphism above improves to a formal group isomorphism
\[
\Spf\bigl(\KU^0(\Bclas{\bT})\bigr)
\simeq \widehat{\bG}_m.
\]
Thus, the Borel theory associated to $\KU$ encodes the formal group $\widehat{\bG}_m$. Moreover, the canonical map from $\KU_{\gl}$ to the Borel theory associated to $\KU$ encodes the map $\widehat{\bG}_m\to \bG_m$.

This interpretation of Borel theories holds more generally. Given any complex orientation of a multiplicative cohomology theory $R$, Quillen provides an identification
\[
R^*(\Bclas{\bT})\cong R^* \llbracket x_R\rrbracket.
\]
Moreover, the tensor product of line bundles determines a $1$-dimensional formal group over $R$, and this formal group is again encoded by the Borel global theory associated to $R$. 

\subsubsection*{Elliptic curves}

Classically, an elliptic cohomology theory is defined to be the data of an elliptic curve $\ecurve$ whose formal completion $\widehat{\ecurve}$ is identified with the formal group of a complex oriented cohomology theory $R$. Inspired by the case of $\KU_{\gl}$, one may look for a genuine equivariant refinement of such theories, which instead encodes the entire elliptic curve. That this is possible over the complex numbers goes back to the 1994 paper \cite{Grojnowski} of Grojnowski. One can extend this to more general elliptic theories by considering (oriented) elliptic curves in spectral algebraic geometry, a perspective pioneered in \cite{LurieSurvey} and further developed in \cite{GM1}.\footnote{Needless to say, we are only mentioning a small fraction of a huge list of relevant work here, starting from classic work on equivariant elliptic cohomology \cite{GKV} to recent refinements like in \cite{BalderramaDaviesLinskensAmbidextrous}. We also leave out any discussion of the important applications of equivariant elliptic cohomology to physics and representation theory, for which we refer to the introduction of \cite{GM1}.} What arises are equivariant elliptic cohomology theories, the universal example of which is equivariant topological modular forms $\TMF_{\gl}$. 

\subsubsection*{The broader picture}

From this discussion we may conclude, in the words of Greenlees:
\begin{quote}
\enquote{Many important cohomology theories are associated to algebraic
groups, and this is clearest when equivariant theories are considered.}
\cite[p.~89]{Greenlees2007AlgebraicGroups}
\end{quote}

In fact, one may be tempted to conclude that in some sense, the fixed points of an arbitrary globally equivariant theory are reminiscent of a 1-dimensional algebraic group. Making such a suggestion rigorous is one impetus for this paper. Of course, the precise statements are immediately complicated by the fact that it is not literally true: Most interesting equivariant theories do not have corresponding algebraic groups. As an extreme example, we recall that Hausmann showed in \cite{Haus_GGL} that complex oriented theories like $\MU$ are best captured by \emph{global group laws}, whose underlying ``global group'' is extremely far from a group scheme in general.\footnote{In fact, from group schemes one can only get theories at chromatic height $\le 2$, while global group laws allow for arbitrary chromatic height.} However, Hausmann's observation does lead to a suitable replacement of the notion of a 1-dimensional algebraic group, our curval pals, which capture many more equivariant cohomology theories.




\subsection{Main definitions and results}
\subsubsection*{Oriented curval pals} 

Recall that an abelian group object in a category $\cD$ can be encoded by a finite-product-preserving functor 
$
C\colon \LatZ^{\op}\to \cD
$
from the category of finitely generated free abelian groups. Taking $\cD$ to be a suitable category of spectro-algebraic stacks, this encodes both abelian varieties and formal groups. To encode more general globally equivariant cohomology theories, such as global group laws in the sense of \cite{Haus_GGL}, we keep the data of an abelian group object, but weaken the axioms. A \tdef{\preAbObj} is a functor $C\colon \LatZ^{\op}\to \cD$ that, for every $d\ge 2$, sends the square 
\[ 
\begin{tikzcd}[cramped] 
	\Z \arrow[r,"{(1,0,\ldots,0)}"] \arrow[d] & \Z^d \arrow[d,"{\pr_{2,\ldots,d}}"] \\ 
	0 \arrow[r] & \Z^{d-1} 
\end{tikzcd} 
\]
to a pullback square. This is a substantial weakening of the notion of an abelian group object. Nevertheless, pal-objects are still well-behaved in various important ways. For example, we can still meaningfully discuss the torsion of a \preAbObj; see \cref{sec_1:Pre_Ab_Objects}.

\begin{definition*}
A \preAbObjb $C$ in stacks is called \tdef{semi-separated} if its identity section $e\colon C(0)\to C(\Z)$ is an affine morphism of stacks. It is called \tdef{curval} if, in addition, the augmentation ideal
    \[
        \cO(-e)\coloneqq \fib(\unit_{C(\Z)}\too e_*\unit_{C(0)})
    \]
    is a line bundle, i.e. an invertible quasi-coherent sheaf on the stack $C(\Z)$.\footnote{The adjective \emph{curval} is chosen to emphasize that $C(\Z)$ behaves 
    like 
    a smooth curve over $C(0)$.}
\end{definition*}    
A crucial additional piece of structure on a \preAbObjb is that of a \emph{preorientation}. For simplicity, and to emphasize intuition, we first restrict to the case that the identity section $e$ of $C$ is a Cartier divisor and $C(0)=\Spec(R)$ for an even periodic $\bE_{\infty}$-ring $R$. In this case we may define a \tdef{preorientation} of $C$ to be a map
\[
    \sigma\colon  \Spf(R^{\Bclas{\bT}})\too C
\]
of \Spalsb over $\Spec(R)$, where $\Spf(R^{\Bclas{\bT}})$ is the Quillen formal group \citeSec{4.1}{ell2}. Completing the \Spalb $C$ at the identity section produces a (1-dimensional) spectral formal group $\widehat{C}$. We say that $\sigma$ is an \tdef{orientation} if the induced map
\[
\Spf(R^{\Bclas{\bT}})\too \widehat{C}
\]
is an equivalence of spectral formal groups over $R$. 
\begin{remark*}
    We will later realize the global sections of $\sigma$ 
    \[
        \Gamma(\sigma)\colon \Gamma(C)\too R^{\Bclas{\bT}}
    \]
    as the effect on torus fixed points of the canonical map from the genuine equivariant theory associated to $C$ to the Borel theory on $R$. The Atiyah--Segal completion theorem dictates that this map is an equivalence upon completion at the identity section. For us, this is forced by the orientation condition.
\end{remark*}

One can suitably reinterpret the discussion above to obtain a definition which functions well for all \preAbObjs.

\begin{definition*}
    For a general semi-separated \preAbObjb $C$ we can define a \tdef{preorientation} of $C$ as a map of \preAbObjsb $\sigma\colon  \Bclas{\bT}\to \Map_{/C(0)}(C(0),C(-))$ in \spaces. The preorientation $\sigma$ is called an \tdef{orientation} if the induced Beck-Chevalley map $e^*e_*\unit_{C(0)}\to (\unit_{C(0)})^{S^1}$ is an equivalence.\footnote{Concretely, the map is induced by mapping $e^*e_*\unit_{C(0)}$ via Beck--Chevalley to the pushforward of $\unit_{C(0)\times_{C(\Z)}C(0)}$ to $C(0)$ and mapping this in turn to $\unit_{C(0)}^{\pt\times_{B\bT} \pt}$ by a limit-exchange map, facilitated by the preorientation; see \cref{glossary:G029b} and \cref{lem:orientation-BC} for details.}
\end{definition*}

\subsubsection*{Family cohomology theories and global spectra from oriented curval pals}

We fix a suitable category $\Stk$ of stacks, e.g.\ \'etale sheaves on $\bE_{\infty}$-rings. Following Gepner--Meier's recipe for elliptic cohomology, or the more recent generalization thereof by \cite{GLP}, we associate a family of equivariant cohomology theories with any oriented \Spal in $\Stk$; see \Cref{sec:informal-ell-cohomology} for a discussion. 
\begin{introthm}
    To an oriented \Spalb $C\colon \LatZ^{\op}\to \Stk$ we associate a symmetric monoidal left exact functor
    \[
        \bH_{\bT^d}(-,C)\colon (\Sp^{\omega}_{\bT^d})^{\op} \too \QCoh(C(\Z^d)),
    \]
    where $\Sp_{\bT^d}^{\omega}$ is the category of compact genuine $\bT^d$-spectra. This functor is natural in 
    $$\bT^d\in \Tori^{\op}\simeq \LatZ\ni \Z^d$$ (in fact, natural in the stack $\Bgl{\bT^d}\in \Glori^{\op}$). 
    Moreover, for any subgroup inclusion $\alpha\colon T\to \bT^d$ of tori, the Beck-Chevalley map
    \[
        \bH_{\bT^d}(\Ind_{T}^{\bT^d}(-),C)\too \alpha_*\bH_{T}(-,C)\qquad \text{(induction isomorphism)}
    \]
    is an equivalence of functors $(\Sp_T^{\omega})^{\op}\to \QCoh(C(\Z^d))$.
\end{introthm}

For any torus $T$ and oriented \Spal, we define an $\bE_{\infty}$-algebra in genuine $T$-spectra by representing the following lax symmetric monoidal functor:
\[
    \map_{\Sp_T}(-,\mdef{\Gamma_T(C)})\; \simeq \; \Gamma(\bH_T(-,C))\colon (\Sp_{T}^{\omega})^{\op}\too \Sp 
\]
By a family version of the Brown representability theorem, this construction assembles into the \tdef{genuine global sections} functor 
\begin{align*}
    \Gamma_{\gl}\colon (\glGrp^{\ori,\inj})^{\op}\too \CAlg(\Spglab) 
\end{align*}
from oriented curval pals, 
where
\begin{itemize}
    \item $\mdef{\Spglab}$ is Schwede's category of global spectra \cite{schwede2018global} for the family of abelian compact Lie groups. It encodes a genuine $A$-spectrum for every compact abelian Lie group $A$, together with coherent change-of-group and transfer data.
    \item For an oriented \Spalb $C$ and $T\in \Tori$, the $\bE_{\infty}$-algebra in genuine $T$-spectra encoded by $\Gamma_{\gl}(C)$ is $\Gamma_T(C)$, as defined above.
    \item The superscript $\mdef{\inj}$ on the category of oriented \Spalsb $\mdef{\mglGrp^{\ori}}$ means that we restrict to \monicb morphisms, namely those that preserve the augmentation ideal under pullback. The name \enquote{\monic} refers to the morphism behaving like an injection of abelian group objects after pullback to any common base; it is not necessarily a monomorphism in the category of \preAbObjs.
\end{itemize} 

\begin{notation*}
    We call the objects $R_{\gl}\in \CAlg(\Spglab)$ \tdef{\abglRings}.
\end{notation*}
\begin{remark*}
    The name \emph{genuine global sections} is motivated by the fact that the genuine fixed points of $\Gamma_{\bT^d}(C)$ are naturally equivalent to the global sections of $C(\Z^d)$. Here, $\bT$ still denotes the circle group $U(1)$.
\end{remark*}
In \Cref{sec_5examples} we explain how $1$-dimensional formal groups, elliptic curves, and $1$-dimensional algebraic tori are examples of \Spals. We gain extra flexibility by allowing a nonconnective étale base stack $\cM$, for example, the moduli of oriented elliptic curves. We summarize some examples of oriented \Spalsb and their genuine global sections in \Cref{tab:global-group-dictionary}. Notably, we can also produce novel interesting globally equivariant cohomology theories via the functor $\Gamma_{\gl}$, e.g. \Cref{exmp:non-split-spectral-torus}.

\subsubsection*{Classifying globally equivariant cohomology theories by their pals}
As our goal is to classify globally equivariant cohomology theories via spectral algebraic geometry, we want not only to associate globally equivariant cohomology to pals but also the other way round. Following the example of K-theory, the most obvious attempt is to consider for an \abglRing $R$ the functor 
\begin{equation}\label{eq:SpecR}\Spec R^{\bullet}\colon \LatZ^{\op} \too \Stk, \qquad \Z^d \mapsto \Spec R^{\bT^d}\end{equation}
of fixed points. There are two drawbacks: 
\begin{enumerate}
    \item By the very definition, non-affine pals (like elliptic curves) cannot be in the image.
    \item Worse: $\Spec R^{\bullet}$ is not even a pal in general. 
\end{enumerate}
Our \emph{first solution}, which only fixes the second drawback (2), is to restrict to certain subcategories of \abglRings and oriented pals, respectively. 
\begin{itemize}
    \item Denote by $\glGrp_{\mdef{\aff}}^{\ori,\inj}$ the category of oriented pals such that $C(\Z^d)$ is affine for all $d\geq 0$, together with monic morphisms.
    \item  Denote further by $\CAlg(\Spglab)_{\TAff}$ the subcategory of \abglRings satisfying the \mdef{$\cT$-unipotence} condition that
genuine fixed points induce
equivalences
\[
(-)^T\colon
\Mod_{R_T}(\Sp_T)
\xrightarrow{\ \simeq\ }
\Mod_{(R_T)^T}(\Sp)
\]
for all tori $T$; see \Cref{defn:T-uni-potent-global-ring}. By
\Cref{prop:recognition-of-T-unipotence-of-global-ring}, this is equivalent to the condition that the representation sphere of the tautological $\bT$-representation $\tau$ satisfies
\[
R_{\bT}\otimes\bS^\tau
\qin
\thick_{\Mod_{R_{\bT}}(\Sp_{\bT})}(R_{\bT}).
\]
\end{itemize}
Every complex-orientable
\abglRingb is \TAffineb (for example, $\KU_{\gl}$ and $\MU_{\gl}$). The \abglRingsb
$\KO_{\gl}$ and Borel higher real $K$-theories are \TAffine although they are not complex-orientable; see
\Cref{exmp:unipotent-global-spectra,exp:wood-type-rings}.

\begin{introthm}[{\Cref{thm:unipotent-global-groups}}]\label{thm:introThmAffinePals}
    The functor $\Spec (-)^{\bullet}$ restricts to an equivalence 
    \begin{equation*}
	        \CAlg(\Spglab)_{\TAff}^{\op} \xrightarrow{\simeq}
            \glGrp_{\aff}^{\ori,\inj}
    \end{equation*}
    with inverse $\Gamma_{\gl}$. The orientation on $\Spec R^{\bullet}$ comes from the natural comparison maps to the Borel theory $(R_{\bT^d})^{\bT^d}\to (R_1)^{\Bclas{\bT^d}}$.
\end{introthm}

Our \emph{second solution} works without restrictions but replaces our early choice of $\Stk$ by the categorified target $\mdef{\oAff}\coloneqq \CAlg(\PrLst)^{\op}$. All of our theory and definitions still apply and we obtain a category $\glGrp_{\cat}^{\ori,\inj}$ of oriented curval pal-objects in $\oAff$. For any \abglRingb $R_{\gl}$, we consider the categorification of \eqref{eq:SpecR}:
\[
    \Mod_{R_\bullet}\colon \LatZ^{\op}\too \oAff,
    \qquad \Z^d \mapsto \Mod_{R_{\bT^d}}(\Sp_{\bT^d}).
\]
The crucial observation: \emph{Without any assumptions, this defines an oriented curval pal-object in $\oAff$.}

\begin{introthm}[{\Cref{thm:ur-adjunction}}]\label{thm:categorified-adjunction}
	The above two constructions are mutually adjoint
	\begin{equation*}
		\Mod_\bullet\colon
		\CAlg(\Spglab)
		\rightleftarrows
		(\glGrp_{\cat}^{\ori,\inj})^{\op}
		\noloc\Gamma_{\gl},
		\qquad
		\Mod_\bullet\dashv\Gamma_{\gl},
	\end{equation*}
	and the left adjoint $R_{\gl}\mapsto \Mod_{R_{\bullet}}$ is fully faithful. 
\end{introthm} 
Thus, \abglRingsb are fully captured by their associated categorified pals. 

Moreover, taking quasi-coherent sheaves maps any other reasonable choice of $\Stk$ (like étale sheaves) to $\oAff$ and the resulting functor $\Stk\to \oAff$ is an embedding on important classes of stacks by a wealth of Tannakian results like \cite[Theorem 9.6.0.1]{SAG}.\footnote{The functor $\Stk\to \oAff$ preserves curval pal-objects, thus allowing to transfer results from $\oAff$ to $\Stk$.} This allows the possibility that $\QCoh$ of many non-affine curval pals is in the image of $\Mod_{\bullet}$. And indeed, $\QCoh$ of the universal oriented elliptic curve $\mathbf{E}^{\univ}$ is equivalent to  $\Mod_{\bullet}\Gamma_{\gl}\mathbf{E}^{\univ}$, i.e.\ to $\Mod_{\bullet}$ of global $\TMF$, by \cite{DaviesLinskensTokic}. 

Thus, working in a categorified setting, both drawbacks of considering $\Spec R^{\bullet}$ as in \eqref{eq:SpecR} are resolved. Moreover, following the lead of \cite{GLP}, we will in our proofs work mostly in the categorified setting and deduce the non-categorical results and structures from it at the end. In particular, \cref{thm:introThmAffinePals} will be a consequence of \cref{thm:categorified-adjunction}.\footnote{The primacy of working in the categorified setting is also in accordance with the general philosophy of Gestalten by Scholze and Stefanich as in \cite{ScholzeGestalten}. Our results are strongest and most natural in the $1$-affine setting. Forcing ourselves to instead be in the $0$-affine setting as in \cref{thm:introThmAffinePals} comes with restrictions.}

\begin{applications*}
    As a benchmark of the theory of \Spals,  we do some computations in equivariant homotopy theory that are of independent interest, and which we wouldn't know how to do otherwise. We prove:
    \begin{enumerate}

        \item The space of $\bE_{\infty}$-endomorphisms of $\KU_{\gl}$ is discrete and consists of the identity and complex conjugation (\Cref{thm:endomorphisms-global-K-theory}).
        \item The space of $\bE_{\infty}$-endomorphisms of real topological global $K$-theory $\KO_{\gl}$ is contractible (\Cref{thm:endomorphism-of-KO}).
        \item Moreover, we have a uniqueness result for periodic complex $K$-theory $\KU_{\gl}$, viewed as an $\bE_{\infty}$-algebra in global spectra. This allows us to show that different constructions of equivariant complex $K$-theory from the literature agree (\Cref{prop:any-gl-KU-equivalent}).
    \end{enumerate}
\end{applications*}

Another set of applications arises from the theory of equivariant complex orientations.

\subsubsection*{Complex orientations and global group laws}

Work of Quillen implied a close connection between complex-oriented homotopy ring spectra $R$ and formal group laws. To each such $R$ one can associate a formal group law over $\pi_*R$, and moreover, applied to the universal example $\MU$ of a complex-oriented homotopy ring spectrum one obtains the universal formal group law. 

Work by Cole, Greenlees, Kriz and later Groenjes \cite{cole1996complex}, \cite{CGK00},  \cite{Cole2002TheUO} and \cite{Julius} studied an $A$-equivariant analogue of this story for abelian compact Lie groups $A$. An \emph{equivariant complex orientation} of a homotopy $A$-ring spectrum $R$ corresponds to a multiplicative choice of Thom classes for $A$-equivariant vector bundles. As in the non-equivariant case, $\MU_A$ is the universal example. To every complex-oriented $R$, Cole--Greenlees--Kriz associated an \emph{$A$-equivariant formal group law}. They left open, though, whether the $A$-equivariant formal group law associated to $\MU_A$ is the universal one. 

This was proven by Hausmann in \cite{Haus_GGL}. A crucial insight was that the definitions and proofs simplify in the \emph{global setting}, and that the $A$-equivariant statement for a fixed group $A$ is a consequence of the global statement. To this purpose, Hausmann developed the notions of \emph{complex orientations of global ring spectra} and of \emph{global group laws}.

\begin{definition*}
    A \tdef{complex orientation} of an $\Ab$-global ring spectrum $R_{\gl}$ is an $\RO(\bT)$-graded unit $t\in R_{\bT}^2(S^\tau)$.\footnote{In the body of the article, we will call this an \emph{unnormalized} complex orientation. Hausmann works in fact with the \tdef{normalized} version, i.e.\ he demands that the restriction of $t$ to the trivial group is $\Sigma^2 1\in R_1^2(S^2)$. Since unnormalized complex orientations can always be normalized, the difference is minor and we will treat both variants in the body of the article.}
\end{definition*}

To capture the algebraic structure induced by such a complex orientation, Hausmann introduced the notion of a \emph{global group law}. He showed that every complex-oriented $\Ab$-global ring spectrum $R$ gives rise to a global group law $\Z^d \mapsto \pi_*R^{\bT^d}$, and that the one associated to global $\MU$ is indeed the universal one. 

The connection between these results and this article comes from the fact that one can rephrase Hausmann's notion of global group laws directly into the language of pals. We state the definition immediately in the spectral setting.

\begin{definition*}
    A \tdef{(spectral) global group law} is a (necessarily curval) \preAbObjb $F$ in $\CAlg(\Sp)^{\op}$ together with a free generator of the two-fold suspension of the augmentation ideal, i.e.\ an $F(\Z)$-linear equivalence $\Sigma^{-2}F(\Z) \simeq \cO(-e)$.
\end{definition*}

To be precise, Hausmann's notion of a (graded) global group law is recovered by applying the previous definition in the category of classical (graded) commutative rings (\Cref{cor:global-group-law-homotopy-groups}). The reformulation into the language of pals given above played a big part in the original motivation for introducing them.

In particular, we immediately obtain a notion of (pre)orientations of global group laws from the theory of pals. Concretely, a preorientation of a global group law is the same datum as a natural transformation $\sigma\colon F(\Z^d)\Rightarrow F(0)^{\Bclas{\bT^d}}$ of functors $\LatZ\to \CAlg(\Sp)_{F(0)/}$. It is an orientation if and only if the induced map on augmentation ideals $$\sigma\colon \cO(-e)\to F(0)^{\Sigma^{\infty}\!\Bclas{\bT}}$$ sends the generator to a complex orientation of the ring spectrum $F(0)$.
\begin{notation*}
We denote the category of oriented spectral global group laws by $\mdef{\GGL^{\ori}}$ and Hausmann's category of graded global group laws by \phantomsection\label{page:graded-global-group-laws}$\mdef{\GGL^{\heartsuit}}$.  
\end{notation*}
Complex oriented \abglRingsb are complex stable and thus $\cT$-unipotent; so  \cref{thm:introThmAffinePals} allows to lift Hausmann's construction along graded homotopy rings $\pi_*$:  
\[\begin{tikzcd}[cramped]
	&& {\GGL^{\ori}} \\
	{\{\text{complex-oriented \abglRings}\}} && {\GGL^{\heart}}
	\arrow["{\pi_*}", from=1-3, to=2-3]
	\arrow["{\text{Theorem B}}", dashed, from=2-1, to=1-3]
	\arrow["{\text{Hausmann}}"', from=2-1, to=2-3]
\end{tikzcd}\]
Here, the complex orientation of the \abglRingb provides a generator of the augmentation ideal. 
\begin{introthm}
[{\Cref{thm:oriented-global-group-laws-is-complex-oriented-Ab-global-rings}}]
The dashed functor above is an equivalence. 
\end{introthm}
In particular, complex oriented \abglRingsb such as $\MU_{\gl}$ and $\KU_{\gl}$ are uniquely determined by their associated oriented global group laws.

\subsection{Outline of our approach}\boldsubsubsection{Roadmap to genuine global sections}
To help orient the reader, we give a roadmap of how to construct a globally equivariant cohomology theory $\Gamma_{\gl}(C)\in \CAlg(\Spglab)$ from a functor $C\colon \LatZ^{\op}\to \Stk$ to a suitable category of stacks. We will divide this construction into several natural steps. At every step, we will motivate our constructions by recording the \emph{minimal} data and properties of $C$ necessary to proceed. 

To give a spoiler, the only necessary data will be that of a preorientation while the necessary properties will be precisely the definition of an oriented \Spal.

To proceed, we begin with a brief recollection of equivariant homotopy theory. For an abelian compact Lie group $A$, we write $\Spc_A =\cP(\Orb_A)$ for the category of $A$-spaces and $\Spcglab = \cP(\Gloab)$ for the category of global spaces with abelian isotropy. The objects of $\Gloab$ are the stacks $\Bgl{H}$ for compact abelian Lie groups $H$. We can embed $A$-spaces into global spaces via a fully faithful functor 
$$ \Spc_A \into (\Spcglab)_{/\Bgl{A}}$$ 
that sends an $A$-space $X$ to the global quotient $X_{\sslash A}$; in particular, $A/H\mapsto \Bgl{H}$. We refer to \Cref{rec:on-equivariant} for more details.

\subsubsection*{Defining a functor on the global orbit category (\Cref{sec_1:Pre_Ab_Objects}).}

 Fix a functor $C\colon \LatZ^{\op}\to \Stk$. Like any global spectrum, our putative $\Gamma_{\gl}(C)$  represents a cohomology theory on $\Spcglab$. We start by defining a functor $\bm{C}_{\tors}\colon \Gloab \to \Stk$ on the full subcategory $\Gloab \subset \Spcglab$. The cohomology theory on $\Spcglab$ will later arise by taking global sections and Kan extending. 

We divide the construction of $\bm{C}_{\tors}$ up into two steps. Firstly, we extend $C$ from $\LatZ^{\op}$ to the opposite $\Ab_{\fg}^{\op}$ of the category of all finitely generated abelian groups. To this end, we resolve any finitely generated abelian group by free abelian groups, apply $C$ to the resolution and take the fiber, e.g. 
\[
    C_{\tors}(\Z/n)\coloneqq \text{\enquote{ker}}(C(\Z)\too[\cdot n]C(\Z)).
\]
It turns out (\Cref{motivating-thm-torsion-extension}) that the minimal hypothesis on the functor $C\colon \LatZ^{\op}\to \cD$ which makes this construction independent of the resolution is $C$ being a \preAbObj. For the second step, observe that Pontryagin duality defines an essentially surjective and full (but not faithful!) functor
\[
    \Ab_{\fg}^{\op}\to \Gloab, \qquad A \mapsto \Bgl{\PDual{A}}. 
\]
We prove (\Cref{thm:preorientation-of-preAbObj-is-lift-to-Glo} and \Cref{prop:torsion_compatibility}) that the space of preorientations of the \preAbObjb $C\colon \LatZ^{\op} \to \Stk$ is naturally equivalent to the space of extensions of $C_{\tors}$ to a functor $\bm{C}_{\tors}\colon \Gloab\to \Stk$. 
\subsubsection*{Constructing $\Stk$-valued cohomology theories (\Cref{sec_2:AG-context,sec_3:Families_of_Cohomology_Theories}).}
To keep control, we will postpone taking global sections as long as possible and first define a ``$\Stk$-valued cohomology theory''. The most obvious idea would be simply to left Kan extend our functor $\bm{C}_{\tor}\colon \Gloab \to \Stk$ to $\Spcglab$. But this would run into the issue that general colimits in $\Stk$ are hard to control. 

 As an antidote, we first work one group at a time: For any preoriented \preAbObjb $\bm{C}_{\tors}\colon \Gloab\to \Stk$ and $\Bgl{A}\in \Gloab$ we consider the functor
\[
    \bH_A(-,C)\colon \Orb_A\too \Stk_{/\bm{C}_{\tors}(\Bgl{A})},\qquad A/H \mapsto \bm{C}_{\tors}(\Bgl{H}).
\]
The full cohomology theory $\bH_{A}(-,C)$ is constructed via a Kan extension from the values on orbits, but not in $\Stk_{/\bm{C}_{\tors}(\Bgl{A})}$: To avoid general colimits in $\Stk$, we want to take the Kan extension in the full subcategory $\aff_{/\bm{C}_{\tors}(\Bgl{A})}$ of affine morphisms.\footnote{This is inspired by parts of \cite{GM1} and \cite{GLP}.} 

Recall that $C$ is semi-separated if the identity section $C(0)\to C(\Z)$ is an affine morphism. This has the desired consequence (\Cref{cor:marked-diagonal}): The previous functor factors through the full subcategory 
\[
    \aff_{/\bm{C}_{\tors}(\Bgl{A})}\; \subseteq \; \Stk_{/\bm{C}_{\tors}(\Bgl{A})}
\]
of affine morphisms. By the universal property of presheaves, there is a unique colimit-preserving extension
\[
    \bH_{A}(-,C)\colon \Spc_A\too \aff_{/\bm{C}_{\tors}(\Bgl{A})}.
\]
It turns out that this construction admits coherent comparison maps 
\[
    Q_{\alpha}\colon \bH_A(\alpha^* X, C) \too \bH_{D}(X,C)\times_{\bm{C}_{\tors}(\Bgl{D})}\bm{C}_{\tors}(\Bgl{A})
\] 
with respect to changing the equivariance group along morphisms $\Bgl{\alpha} \colon \Bgl{A}\to \Bgl{D}$ in $\Gloab$; see \Cref{sec:informal-ell-cohomology} for a more detailed discussion of the family of equivariant cohomology theories $\bH_{\bullet}(-,C)$. In fact, there is a \emph{unique} choice of a coherent such structure that is compatible with induction along subgroup inclusions (\Cref{prop:affine-cohomology-theories}). 

One of our most important technical results is that the preorientation of $C$ is an \emph{orientation} precisely when the comparison maps $Q_{\alpha}$ are equivalences on \emph{compact} equivariant spaces, for morphisms of tori (\Cref{thm:orientation-in-terms-of-cohomology}). In this case the functors
\[
   \bH_{T}(-,C)\colon \Spc_T^{\omega}\too \aff_{/\bm{C}_{\tors}(\Bgl{T})}
\]
also preserve finite products (\Cref{prop:product-preservation-of-oriented-cohomology}). In other words, $C$ is oriented precisely when its associated family of cohomology theories satisfies change-of-group axioms à la Ginzburg--Kapranov--Vasserot \cite{GKV}.
\subsubsection*{Globally equivariant stabilization (\Cref{sec:qcoh-cohfam}).}
Still assuming that our pal $C$ is oriented, we postcompose the product-preserving functor $\bH_T(-; C)$ with the relative global sections functor 
\[
\left(\aff_{/\bm{C}_{\tors}(\Bgl{T})}\right)^{\op}\too \QCoh(\bm{C}_{\tors}(\Bgl{T})), \qquad (f\colon \cX\to \bm{C}_{\tors}(\Bgl{T}))\mapsto f_*\unit_{\cX}
\]
to obtain a left exact and symmetric monoidal functor, again denoted by 
\[
     \bH_{T}(-,C)\colon \Spc_T^{\omega,\op}\too \QCoh(\bm{C}_{\tors}(\Bgl{T})) .
\]
By the universal property of equivariant spectra, the functor $\bH_{T}(-,C)$ extends symmetric monoidally to an exact functor
\[\begin{tikzcd}[cramped]
	{(\Spc_T^{\omega})^{\op}} && {\QCoh(\bm{C}_{\tors}(\Bgl{T}))} \\
	{(\Sp_T^{\omega})^{\op}}
	\arrow[from=1-1, to=1-3]
	\arrow["{\Sigma^{\infty}_+}"', from=1-1, to=2-1]
	\arrow[dashed, from=2-1, to=1-3]
\end{tikzcd}\]
from genuine $T$-spectra if and only if it $\otimes$-inverts representation spheres. We show this holds for all $T\in \Tori$ if and only if the augmentation ideal
\[
    \cO(-e) \simeq \bH_{\bT}(S^{\tau},C) \qin \QCoh(C(\Z))
\]
is $\otimes$-invertible. Here $\tau$ is the tautological complex representation of $\bT=U(1)$. Collecting all the properties and data we have demanded so far, we arrive precisely at the definition of an oriented \Spal. We denote the resulting exact and symmetric monoidal functor again by 
\begin{align}
     \bH_{T}(-,C)\colon \Sp_T^{\omega,\op}\too \QCoh(\bm{C}_{\tors}(\Bgl{T})),\qquad \Bgl{T}\in \Glori. \label{eq:intro-coh-stable-at-T}
\end{align}
This construction is precisely what we claimed in Theorem~A. Brown representability produces a commutative algebra object $\Gamma_T(C)\in \CAlg(\Sp_T)$ representing the lax symmetric monoidal functor $\Gamma(\bH_T(-,C))\colon \Sp_T^{\omega,\op}\to  \Sp$. Because \Cref{eq:intro-coh-stable-at-T} is both natural in changing the group along morphisms in $\Glori^{\op}$ and compatible with induction along injective group homomorphisms, these algebras assemble to the desired $\Gamma_{\gl}(C)$. We have arrived at our final destination.
\boldsubsubsection{How to compare \abglRings with \Spals?}
We compare \Spalsb and \abglRingsb through the cohomology theories
they define. Each gives a $T$-equivariant cohomology theory for
every torus $T$, and the change-of-group maps relate these theories as $T$ varies, giving a \tdef{family of equivariant cohomology theories}. For $T=\bT^d$, the
theory $\bH_T(-,C)$ associated to an oriented \Spalb $C$ takes
values in $\QCoh(C(\Z^d))$, while the theory represented by an \abglRingb $R_{\gl}$ takes values in $\Mod_{R_T}(\Sp_T)$. 
These two constructions give functors
\begin{align}
    (\glGrp^{\ori,\inj})^{\op}
    \too \FamCohTstsep \oot \CAlg(\Spglab) \label{eq:intro-comparing-in-family-cohomology-theories}
\end{align}
into the same category of families of Tori-equivariant cohomology theories $\mdef{\FamCohTstsep}$. To construct the adjunction $(\glGrp^{\ori,\inj}_{\cat})^{\op}\rightleftarrows\CAlg(\Spglab) $ in \cref{thm:categorified-adjunction} we need two main ingredients:
\begin{enumerate}
    \item If we work with categorified \Spals, then the left functor in \Cref{eq:intro-comparing-in-family-cohomology-theories} admits a retraction: We can recover a categorified \Spalb from its family of $\Tori$-equivariant cohomology theories by taking the targets of the equivariant cohomology theories together with the restriction functors between them. 
    \item Note that the right functor in \Cref{eq:intro-comparing-in-family-cohomology-theories} is the inclusion of \emph{representable} families of cohomology theories into all families. We show in \Cref{sec:families} that this inclusion admits a right adjoint; and this right adjoint sends the family $\{\bH_{T}(-,C)\}_{T\in \Tori}$ of an oriented \Spalb to $\Gamma_{\gl}(C)$. 
\end{enumerate}

\boldsubsubsection{The appendices}
The crucial \Cref{sec:families} defines and studies our notion of families of equivariant cohomology theories. It contains various refinements of the constructions in \cite{GLP}. Because this theory is not specialized to abelian compact Lie groups and might be of independent interest, we moved this theory to the appendix and refer to the introduction of \Cref{sec:families} for an overview.

There are three further appendices containing various categorical and spectral algebro-geometric technicalities:
\begin{itemize}
	\item In \Cref{secA_factorization_systems}, we prove a local-to-global
	recognition theorem for factorization systems which may be folklore;
	see \Cref{lem:local-to-global-factorization-system}.
	\item In \Cref{sec:stacks-on-large-site} we explain how we conveniently deal with size issues when considering sheaves on large categories.
	\item In \Cref{secC_sag} we collect some necessary
	background from spectral algebraic geometry.
\end{itemize}
\addtocontents{toc}{\protect\setcounter{tocdepth}{0}}
\subsection*{Notation and Conventions}
\begin{enumerate}
    \item\label{page:categories} We refer to an $(\infty,1)$-category simply as a category. We write $\Cat$ for the category of large categories and $\Cat_{\mathrm{small}}$ for the full subcategory of small categories.
    \item\label{page:anima-and-mapping-objects} The full subcategory of $\Cat_{\mathrm{small}}$ spanned by groupoids is denoted $\mdef{\Spc}$ and its objects are called \spaces. A $0$-truncated \spaceb is called discrete and a category with $0$-truncated mapping \spaceb is called ordinary or discrete. We write $\mdef{\Map}$ for mapping \spaces, $\mdef{\map}$ for mapping spectra of stable categories and $\mdef{\Hom}$ for the internal Hom of presentably symmetric monoidal categories. 
    \item Subcategories are replete; therefore a subcategory of $\cC$ is the same as a faithful functor with target $\cC$, i.e.\ a functor that induces an inclusion of components on all mapping \spaces.
    \item\label{page:presentable-categories} We write $\PrLst$ for the category of stable presentable large categories. We view it as a symmetric monoidal category via the Lurie tensor product, so that $\CAlg(\PrLst)$ is the category of presentably symmetric monoidal stable categories. 
    \item\label{page:monoidal-dual} We denote the $\otimes$-dual of an object $X$ by $\bD(X)$, in homage to Spanier--Whitehead duality.
\end{enumerate}
For a more complete list of the notations used and introduced in this article we refer to our glossary of notation at the end of the article.
\subsection*{Acknowledgments}
We thank Markus Hausmann, who took crucial part in coming up with this project. We would like to thank Luca Pol and David Gepner for enlightening discussions about the paper \cite{GLP}. We thank the Regensburg AG-seminar for preventing us from calling our pals bad names.

FN would like to thank Jack Davies for his idea to use chromatic reconstruction to compute the endomorphisms of $\KO_{\gl}$, Marius Nielsen for telling me about the properties of affine morphisms of stacks and Lucas Piessevaux for popularizing global group laws and telling me about \Cref{prop:recognition-of-unipotence-at-a-torus}. Further, FN would like to thank Emma Brink and Tobias Lenz for explaining equivariant Thom spectra to me, Emma Brink (again) for enlightening discussions about the functor $\Glo_{\ast/}\to\Glo$, Christian Carrick for explaining his work on Wood type rings, John Greenlees for making me aware of non-split algebraic tori and Qi Zhu for informing me about $\mathrm{MX}_1$. Also, thanks to William Balderrama, Thomas Blom, Fernando Abellán and Stefan Schwede for insightful conversations. Finally, FN would like to thank Markus Hausmann for advising me throughout this project.  

The second author was supported by NWO Vidi grant VI.Vidi.193.111. The third author was supported by the European Research Council (ERC) under Horizon Europe (Starting Grant BorSym, ID: 101163408) and thanks the Max Planck Institute for Mathematics in Bonn for its hospitality.

\subsection*{AI disclosure}
LLMs were used for: Making glossary, checking typos (also mathematically), looking through literature, cleaning up the latex, creating the $\ellcurve$-symbol, finding an easy argument for \Cref{exm:Borel-sphere-not-unipotent}. During the search for mistakes, it also suggested a more direct proof of \Cref{lem:Ab-from-free-by-cofibers}, which we sketch in \Cref{rem:alternative-proof}. Information about the exact models we used is available upon request. 
\addtocontents{toc}{\protect\setcounter{tocdepth}{2}}
\section{\PreAbObjsb}
\label{sec_1:Pre_Ab_Objects}


\subsection{Motivation and overview}
In this section we begin by introducing the first key definition of the article: the notion of a \emph{\preAbObj}\footnote{\PreAbObjb is short for protoadditive $\LatZ^{\op}$-object, i.e.\ a functor $\LatZ^{\op}\to \cD$ that sends split short exact sequences to pullback squares. Unital protoadditive functors have been studied in \cite{Everaert2010HomologyON}.} in a category $\cD$ with finite limits. Our first motivation for this generalization of an abelian group object is to capture the underlying ``global group'' of a global group law in the sense of Hausmann \cite{Haus_GGL}.  
We refer the reader to \Cref{cor:global-group-law-homotopy-groups} for details on this comparison. From another perspective, it is motivated as a minimal axiomatization of those functors on free abelian groups whose torsion extension is well-defined, as we make precise now. 

\begin{definition}\label{glossary:G002}
    Let $\Ab_{\fg}$ denote the ordinary category of finitely generated abelian groups and let $\LatZ\subseteq \Ab_{\fg}$ denote the full subcategory spanned by finitely generated \emph{free} abelian groups.
\end{definition}
Recall that an \tdef{abelian group object} in $\cD$ is a finite product preserving functor $C\colon \LatZ^{\op}\to \cD$ \cite[Definition 1.2.4]{ell1}. Intuitively, this equips the object $C(\Z)$ with an addition map given by $C(\Delta)\colon C(\Z)\times C(\Z)\to C(\Z)$ and a neutral element given by $C(\Z\to 0) \colon \pt  \to C(\Z)$. 

Given any abelian group object $C$ we can define its $n$-torsion in the usual way, namely as the fiber $C[n]\in \cD$ of the multiplication by $n$-map $[n]\colon C(\Z)\to C(\Z)$. More generally, by choosing a short exact sequence
\begin{align}
   0\too  \Z^{d_1}\too \Z^{d_2} \too A\too 0 \label{eq:free-resolution-of-generic-fg-abelian-group}
\end{align}
we can define the $A$-torsion points of $C$ as 
\[
    C_{\tors}(A)\coloneqq \fib(C(\Z^{d_2})\too C(\Z^{d_1})).
\]

Informally a \preAbObjb is a functor $C\colon \LatZ^{\op}\to \cD$ satisfying the minimal hypotheses such that the previous definition of $C_{\tors}(A)$ is well-defined. Formally, we make the following definition, essentially demanding that $C_{\tors}(\Z) \simeq C(\Z)$.

\begin{definition}\label{defn:preAb-object}
	Let $\cD$ be a category with finite limits. A \tdef{\preAbObj} $C$ in $\cD$ is a functor $C\colon \LatZ^{\op}\to \cD$ such that for all $d\in \N_{\ge 2}$, the functor $C$ sends the square
	\[\begin{tikzcd}[cramped]
		\Z && {\Z^d} \\
		0 && {\Z^{d-1}}
		\arrow["{(1,0,\ldots,0)}", from=1-1, to=1-3]
		\arrow[from=1-1, to=2-1]
		\arrow["{\pr_{2,\ldots,d}}", from=1-3, to=2-3]
		\arrow[from=2-1, to=2-3]
		\arrow["\lrcorner"{anchor=center, pos=0.125, rotate=180}, draw=none, from=2-3, to=1-1]
	\end{tikzcd}\]
	in $\LatZ$ to a cartesian square
	in $\cD$.
\end{definition}
In \Cref{subsection:torsion-points} we will prove the following theorem, which shows that \preAbObjsb admit torsion extensions as promised. 

\begin{theorem}[\Cref{thm:torsion-extension-Ab} \& \Cref{prop:char_torsion_ext}]\label{motivating-thm-torsion-extension}
    Let $C\colon \LatZ^{\op}\to \cD$ be a \preAbObj. There is an unique\footnote{Throughout this article \enquote{unique} will always mean that the category of such gadgets forms a contractible groupoid.} and natural extension $C_{\tors}\colon \Ab_{\fg}^{\op}\to \cD$ of $C$ with the property that $C_{\tors}$ sends any short exact sequence 
	\[
        0\too \Z^{d_1} \too \Z^{d_2} \too A \too 0
    \]
	to a cartesian square
    \[\begin{tikzcd}[cramped]
    	{C_{\tors}(A)} & {C(\Z^{d_2})} \\
    	{C(0)} & {C(\Z^{d_1})}
    	\arrow[from=1-1, to=1-2]
    	\arrow[from=1-1, to=2-1]
    	\arrow["\lrcorner"{anchor=center, pos=0.125}, draw=none, from=1-1, to=2-2]
    	\arrow[from=1-2, to=2-2]
    	\arrow[from=2-1, to=2-2]
    \end{tikzcd}\]
	in $\cD$. 
\end{theorem}

\subsubsection*{Preorientations of \preAbObjs}

We will also introduce a crucial additional piece of structure on \preAbObjsb in this section: preorientations. We would like to motivate this from two perspectives.

\subsubsubsection{The decompletion perspective}
Suppose $C$ is an abelian group object in the category of separated smooth spectral schemes over $C(0)=\Spec(R)$, where $R$ is an even periodic $\bE_{\infty}$-ring. As suggested in the introduction, our goal is to study those $C$ which decomplete the \tdef{Quillen formal group} $\Spf(R^{\Bclas{\bT}})$ of $R$ \citeSec{4.1.3}{ell2}. 

Recognizing $C$ as a decompletion of $\Spf(R^{\Bclas{\bT}})$ requires extra structure, namely a \emph{preorientation}: This is a comparison map $\Spf(R^{\Bclas{\bT}}) \to \widehat{C}$ to the completion of $C$ at the neutral element \citeProp{1.5.15}{ell2}. If this comparison map is an equivalence, we will speak of an \emph{orientation}. 

Our actual definition of the preorientation of a \preAbObjb in an arbitrary $\cD$ is a slight variant of this definition which is still meaningful for general \preAbObjs. We will show that the general definition specializes to the previous discussion in \Cref{prop:preorientation-in-terms-of-completion}. To state it we begin with a definition.






\begin{example}\label{ex:BT}
The tensor product of complex line bundles gives the classifying space $\Bclas{\bT}$ of the circle group $\bT$ the structure of an abelian group object in the category of \spaces. To be precise, we may define $\Bclas{\bT}$ as the composite functor
	\begin{align}\label{defn:group-structure-on-CPinfty}
		\mdef{\Bclas{\bT}}\colon \LatZ^{\op}\too[\PDual{(-)}] \Ab_{\mathrm{locCmp}} \too[\Bclas{-}] \Spc.
	\end{align}
	Here $\mdef{\Ab_{\mathrm{locCmp}}}$ is the category of locally compact Hausdorff abelian groups and 
	\begin{align}\label{eq:Pontryagin-duality}
		\mdef{\PDual{(-)}}\colon \Ab_{\mathrm{locCmp}}^{\op}\isoo \Ab_{\mathrm{locCmp}} 
	\end{align}
	is the \tdef{Pontryagin duality functor}, i.e. the internal-Hom functor $\Hom(-,\bT)$.
\end{example}

\begin{definition}
Let $\cD$ be a category with finite limits. A \tdef{preorientation} of a \hyperref[defn:preAb-object]{\preAbObj} $C\in \preAb{\cD}$ is a morphism
\[
\sigma\colon \Bclas{\bT} \too \Map_{\cD_{/C(0)}}(\pt, C(-))
\]
of \preAbObjsb in \spaces.
\end{definition}

\subsubsubsection{The stack-extension perspective}
Our second perspective can be summarized in the following statement: A preorientation is exactly the datum necessary to construct from a \preAbObjb a \emph{global cohomology theory}, i.e.~a cohomology theory for topological stacks. 

To be precise, let $\Glori$ be the full subcategory of $\Spc$ spanned by the classifying stacks of tori, see \Cref{rem:Glo-abelian-case} if you want to compare with the global orbit category. For clarity later, we will denote the objects of $\Glori$ by $\Bgl{\bT^d}$. We can consider the composite 
\begin{align*}
	\Bgl{\PDual{(-)}}\colon \LatZ^{\op}\too[\PDual{(-)}] \Tori \too[\Bgl{-}] \Glori,
\end{align*} 
from \Cref{defn:group-structure-on-CPinfty}. We follow \cite{GM1} in calling this \tdef{shifted Pontryagin duality}.

In \Cref{subsec:preorientations} we will show that choosing a preorientation of a \preAbObjb $C\colon \LatZ^{\op} \to \cD$ is precisely equivalent to choosing an extension $\bm{C}\colon \Glori\to \cD$ of $C$ along shifted Pontryagin duality:

\begin{theorem}[{\Cref{thm:preorientation-of-preAbObj-is-lift-to-Glo}}]
Let $C\colon \LatZ^{\op}\to \cD$ be a preoriented \preAbObj. Then there is a unique and natural extension of $C$ to $\bm{C}\colon \Glori\to \cD$ such that the diagram 
\[\begin{tikzcd}
	{\LatZ^{\op}} & \cD \\
	\Glori
	\arrow["{C(-)}", from=1-1, to=1-2]
	\arrow["{\Bgl{\PDual{(-)}}}"', from=1-1, to=2-1]
	\arrow["{\bm{C}}"', from=2-1, to=1-2]
\end{tikzcd}\]
commutes and the preorientation is recovered as the effect of $\bm{C}$ on the mapping anima $\Bclas{\bT}\simeq \Map_{\Glori}(\pt,\Bgl{(-)})$.
\end{theorem}


Using \cite[Remark 2.14]{GM1}, one can show that $\Bgl{\PDual{(-)}}$ would be an equivalence if we worked with the pointed objects $\pt \to \Bgl{\bT^d}$. Thus, the preorientation precisely allows us to pass from a functor on the pointed $\Bgl{\bT^d}$ to a functor on the unpointed $\Bgl{\bT^d}$.

To go beyond tori, we need preorientations and torsion extensions to interact. We denote by $\Gloab$ the subcategory of $\Spc$ spanned by the classifying spaces of compact abelian Lie groups, whose objects we again denote by $\Bgl{A}$. We will call these \emph{orbit stacks} since they correspond to the orbit stacks $[\pt/A]$ under a fully faithful embedding of $\Gloab$ into a category of topological stacks, called $\Stk_{\infty}$ in \cite[Section 2]{GM1}; see \Cref{rec:on-equivariant} for a recollection on the global orbit category $\Gloab$ and its connection to equivariant homotopy theory and topological stacks.

\begin{theorem}[{\Cref{thm:torsion-extension-Glo}}]
Let $C\colon \LatZ^{\op}\to \cD$ be a preoriented \preAbObj. Then there is a unique and natural extension of $\bm{C}\colon \Glori\to \cD$ to $\bm{C}_{\tors}\colon \Gloab\to \cD$ with the property that $\bm{C}_{\tors}$ sends any fiber sequence 
\[
\Bgl{A}\to \Bgl{\bT^{d_1}} \to \Bgl{\bT^{d_2}}
\]
in $\Gloab$ to a cartesian square. Moreover torsion extension is compatible with passing to stacks, as witnessed by a natural equivalence 
\[
C_{\tors}(-) \simeq \bm{C}_{\tors}(\Bgl{\PDual{(-)}}).
\]
\end{theorem}

While this only defines a functor on abelian orbit stacks, we will discuss in detail in \Cref{sec_3:Families_of_Cohomology_Theories} how to extend these to suitable cohomology theories. 

Let us summarize the upshot of the three theorems so far discussed, which we will use constantly below.

\begin{convention}\label{glossary:G017}
    Let $C\colon \LatZ^{\op}\to \cD$ be a preoriented \preAbObj. Then we may associate to $C$:
    \begin{enumerate}
        \item its torsion extension $C_{\tors}\colon \Ab_{\fg}^{\op}\to \cD$,
        \item its factorization 
        $\bm{C}\colon \Glori \to \cD$ through orbit stacks.
        \item its torsion extension 
        $\bm{C}_{\tors}\colon \Gloab\to \cD$ on orbit stacks.
    \end{enumerate}
\end{convention}

For the remainder of the section we will give precise definitions of everything and prove the three main theorems of this section.

\subsection{Elementary properties of \preAbObjs}
We will now record some elementary observations concerning \preAbObjs.
\begin{definition}\label{defn:unital-pre-Ab-object}
	Let $\cD$ be a category with finite limits. We define $\mdef{\preAb{\cD}}$ to be the full subcategory
	\[
		\mdef{\preAb{\cD}}\; \subseteq \; \Fun(\LatZ^{\op},\cD)
	\] 
	spanned by the \hyperref[defn:preAb-object]{\preAbObjs}. 
\end{definition} 

\begin{remark}
Let $\cD$ be a category with finite limits. Let $\mdef{\Ab(\cD)}\subset \Fun(\LatZ^{\op},\cD)$ denote the category of abelian group objects. One easily shows that this defines a fully faithful inclusion $\Ab(\cD)\subseteq \preAb{\cD}$, establishing the latter as a faithful generalization of the former.
\end{remark}
When discussing \preAbObjs, we fix the following notation.

\begin{convention}\label{conv:names-for-addition}
	Given a functor $A\colon \LatZ^{\op}\to \cD$, we define:
	\begin{enumerate}
        \item the object $A(\Z)\in \cD$ to be \tdef{the underlying object} of $A$.
		\item The image of $\Z\to 0$, denoted $\mdef{e}\colon A(0) \to A(\Z)$, to be the \tdef{identity section} of $A$.
		\item the image of $(1,1)\colon\Z\to \Z\times \Z$, denoted $\mdef{\add}\colon A(\Z \times \Z)\to A(\Z)$, to be the \tdef{addition} of $A$.
		\item for any $a\in \Z$, the image of $a\cdot(-)\colon \Z\to \Z$, denoted  $\mdef{[a]}\colon A(\Z)\to A(\Z)$, to be the \tdef{multiplication by $a$}.
	\end{enumerate}
\end{convention}
It will often be useful to consider a variant of the definition of a \preAbObjb in which the value at $0\in \LatZ$ is fixed.

\begin{definition}\label{glossary:G015}
We note that the functor $\ev_0\colon \preAb{\cD}\to \cD$
is a cartesian fibration, and that a map $F\colon C\to C'$ of \preAbObjsb is $\ev_0$-cartesian if and only if the square 
    \[\begin{tikzcd}[cramped]
		C(\Z^n) && {C'(\Z^n)} \\
		C(0) && {C'(0)}
		\arrow[from=1-1, to=1-3]
		\arrow[from=1-1, to=2-1]
		\arrow[from=1-3, to=2-3]
		\arrow[from=2-1, to=2-3]
		\arrow["\lrcorner"{anchor=center, pos=0.125}, draw=none, from=1-1, to=2-3]
	\end{tikzcd}\] is a pullback for all $n\in \N$. We denote the functor associated to $\ev_0\colon \preAb{\cD}\to \cD$ via unstraightening by 
    \[
    \preAb{\cD,-}\colon \cD^{\op}\to \Cat, \quad X\mapsto \preAb{\cD,X}.
    \]
    We call an object of $\preAb{\cD,X}$ a \tdef{\preAbObjb over $X$}. As the characterization of the cartesian edges above makes clear, a map $f\colon X\to Y$ in $\cD$ is sent by $\preAb{\cD,-}$ to the functor 
    \[
    f^*\colon \preAb{\cD,Y}\to \preAb{\cD,X}
    \]
    given by taking pullback.
\end{definition}
As in ordinary algebra, unital \preAbObjsb play an important role, so they deserve a special notation:
\begin{definition}\label{defn:uPreAb-object}
    A \preAbObjb $C$ is called \tdef{unital} if the unique map $C(0)\to \pt$ to the terminal object is an equivalence. We abbreviate the category of \tdef{unital} \preAbObjsb by 
    \[
        \mdef{\uPreAb{\cD}}:=\preAb{\cD,\pt}.
    \]
\end{definition}

\begin{remark} 
Out of interest, we note that if $\cD$ is additive, then the inclusion $\Ab(\cD)\subseteq \uPreAb{\cD}$ is an equivalence of categories. In particular, the notion of a \preAbObjb is most interesting in the case that $\cD$ is not additive. For us it will typically be a category of \enquote{geometric} objects.
\end{remark}

The following result will often allow us to reduce proofs and definitions to the case of \uPreAbObjs.

\begin{proposition}\label{prop:pre_ab_in_slices}
For any category with finite limits $\cD$ and $X\in \cD$, the forgetful functor defines an equivalence
\[
\uPreAb{\cD_{/X}}\simeq \preAb{\cD,X}.
\] 
This assembles into an equivalence of functors $\cD^{\op}\to \Cat$.
\end{proposition}

\begin{proof}
    Apply the mapping-in property of a slice category and the fact that $0$ is terminal in $\LatZ^{\op}$. Under this identification, the conditions for a functor to be a \preAbObjb correspond because the forgetful functor $\cD_{/X}\to \cD$ preserves weakly contractible limits.
\end{proof}

The definition of a \preAbObjb requires that certain squares in $\LatZ$ which are cocartesian in $\Ab_{\fg}$ are sent to cartesian squares. As a final crucial observation we show that it is in fact excisive on many more such squares.

\begin{lemma}\label{lem:split-injective-pullback}
	Let $\cD$ be a category with finite limits. Consider a square
	\[\begin{tikzcd}[cramped]
		A && {A'} \\
		D && {D'}
		\arrow[hook, from=1-1, to=1-3]
		\arrow[two heads, from=1-1, to=2-1]
		\arrow[two heads, from=1-3, to=2-3]
		\arrow[hook, from=2-1, to=2-3]
		\arrow["\lrcorner"{anchor=center, pos=0.125, rotate=180}, draw=none, from=2-3, to=1-1]
	\end{tikzcd}\]
	in $\LatZ$ which is cocartesian in $\Ab_{\fg}$ and such that $A\to D$ is surjective and $A\to A'$ is injective. Then, any \hyperref[defn:preAb-object]{\preAbObj} $C\colon\LatZ^{\op}\to \cD$ sends this square to a cartesian square
	\[\begin{tikzcd}[cramped]
		{C(D')} && {C(A')} \\
		\\
		{C(D)} && {C(A)}
		\arrow[from=1-1, to=1-3]
		\arrow[from=1-1, to=3-1]
		\arrow["\lrcorner"{anchor=center, pos=0.125}, draw=none, from=1-1, to=3-3]
		\arrow[from=1-3, to=3-3]
		\arrow[from=3-1, to=3-3]
	\end{tikzcd}\]
	in $\cD$. 
\end{lemma}
\begin{proof}
	By pullback pasting, we learn from applying $C$ to the following diagram 
	\[\begin{tikzcd}[cramped]
		{\ker(W)} & A && {A'} \\
		0 & D && {D'}
		\arrow[from=1-1, to=1-2]
		\arrow[from=1-1, to=2-1]
		\arrow[from=1-2, to=1-4]
		\arrow["W", two heads, from=1-2, to=2-2]
		\arrow[from=1-4, to=2-4]
		\arrow[from=2-1, to=2-2]
		\arrow[from=2-2, to=2-4]
		\arrow["\lrcorner"{anchor=center, pos=0.125, rotate=180}, draw=none, from=2-4, to=1-2]
	\end{tikzcd}\]
	that it suffices to treat the case that $D=0$. We proceed by induction on the rank of $A$, where the case $A=\Z$ is by \Cref{defn:preAb-object}. In the induction step we choose an isomorphism $A=A''\times \Z$ and consider the following diagram 
	\[\begin{tikzcd}[cramped]
		\Z & A && {A'} \\
		0 & {A''} && {A'/\Z} \\
		& 0 && {D'}
		\arrow[from=1-1, to=1-2]
		\arrow[from=1-1, to=2-1]
		\arrow[from=1-2, to=1-4]
		\arrow[from=1-2, to=2-2]
		\arrow[from=1-4, to=2-4]
		\arrow[from=2-1, to=2-2]
		\arrow["\lrcorner"{anchor=center, pos=0.125, rotate=180}, draw=none, from=2-2, to=1-1]
		\arrow[from=2-2, to=2-4]
		\arrow[from=2-2, to=3-2]
		\arrow["\lrcorner"{anchor=center, pos=0.125, rotate=180}, draw=none, from=2-4, to=1-2]
		\arrow[from=2-4, to=3-4]
		\arrow[from=3-2, to=3-4]
		\arrow["\lrcorner"{anchor=center, pos=0.125, rotate=180}, draw=none, from=3-4, to=2-2]
	\end{tikzcd}\]
	of squares in $\LatZ$ which are cocartesian in $\Ab_{\fg}$. The \preAbObjb $C$ sends the left upper square and the big horizontal rectangle to a pullback square in $\cD$. By pullback pasting, $C$ sends the right upper square to a pullback in $\cD$. By the induction hypothesis, $C$ sends the lower right square to a pullback in $\cD$. Therefore, by pullback pasting, $C$ sends the big vertical rectangle to a pullback square in $\cD$, proving the induction step.
\end{proof}

\subsection{Preorientations of \preAbObjs}\label{subsec:preorientations}

We begin by setting up the definitions leading to the preorientation theorem \Cref{thm:preorientation-of-preAbObj-is-lift-to-Glo}, which states that the above two perspectives on preorientations are equivalent.
In the situation for $p$-divisible groups \citeSec{3.5}{ell3} proved an analog of this theorem. Moreover, our result is a direct generalization of the abelian group object case \citeSec{3}{GM1}.

\begin{definition}\label{defn:preorientation-of-pre-Ab-Object}
Let $\cD$ be a category with finite limits. A \tdef{preorientation} of a \hyperref[defn:uPreAb-object]{\uPreAbObj} $C\in \uPreAb{\cD}$ is a morphism
\[
\sigma\colon \Bclas{\bT} \too \Map_{\cD}(\pt, C(-))
\]
of \preAbObjsb in \spaces. If $C\in \preAb{\cD,X}$ is instead a \preAbObjb over $X$, we apply the equivalence $\preAb{\cD,X}\simeq \uPreAb{\cD_{/X}}$ to also define preorientations of $C$.
\end{definition}

Note this definition clearly agrees with that given in the introduction of this section.

\begin{definition}\label{defn:category-of-preoriented-preAb-objects}
Let $\cD$ be a category with finite limits and $X\in \cD$. We denote by $\mdef{\preAb{\cD,X}^{\preor}}$ the category of preoriented \preAbObjsb over $X$, defined as the evident pullback of categories. Clearly this defines a functor
\[
\preAb{\cD,-}^{\preor}\colon \cD^{\op}\to \Cat, \quad X\mapsto \preAb{\cD,X}^{\preor}.
\]
We denote by $\mdef{\preAb{\cD}^{\preor}}$ its cartesian unstraightening. This comes equipped with a forgetful functor 
\[
\preAb{\cD}^{\preor}\to \preAb{\cD},
\]
whose restriction over each fixed base $X$ is the left fibration classifying the functor that sends $C\in\preAb{\cD,X}$ to its \spaceb of preorientations. 
\end{definition}

\begin{remark}\label{rmk:internal_version_of_preorientations}
Suppose $\cD$ admits small colimits and so is canonically tensored over \spaces. Then a preorientation of $C$ is an extension of the unit section $C(0)\to C(-)$, viewed as a map from the constant \preAbObjb on $C(0)$ to $C(-)$, to a natural transformation
\[
C(0)\otimes \Bclas{\bT} \to C(-)
\]
of functors $\LatZ^{\op}\to \cD$.
Here, we use that 
$$\Map_{\cD_{/C(0)}}(C(0),-)\colon \cD_{/C(0)}\to \Spc$$
is right adjoint to the functor $C(0) \otimes (-)\colon \An \to \cD_{/C(0)}$. If $\cD$ is an $\infty$-topos, then $C(0)\times(-)$ preserves pullbacks and we may view this as a morphism of \preAbObjs
\[
C(0)\times \Bclas{\bT} \to C
\]
in $\cD$. 
\end{remark}

\begin{example}\label{exmp:preorientation-of-ab-obj}
Suppose the \preAbObjb $C$ in $\cD$ is in fact an abelian group object. Then our definition of preorientation manifestly agrees with the definition of \citeDef{3.6}{GM1}. 
Be warned that \cite{GM1} use the notation $\mathrm{PreAb}(\cD)$ to denote preoriented abelian group objects in $\cD$.
Since $\Bclas{\bT}$ is the free abelian group object on the pointed \spaceb $S^2$, a preorientation of an abelian group object encodes precisely a map of pointed spaces $S^2\to \Map_{\cD}(\pt, C(\Z))$.
\end{example}

For the remainder of the subsection we will relate preorientations to extensions along shifted Pontryagin duality. Let us first make our goal explicit.

\begin{definition}\label{glossary:G020}
Define $\Glori$ to be the subcategory of $\Glo$ spanned by the orbits of tori. Let $\cD$ be a category with finite limits and define 
\[
\mdef{\Fun^{\preAbo}(\Glori,\cD)}\,\subseteq \,\Fun(\Glori,\cD)
\]
to be the full subcategory spanned by those functors $C\colon \Glori\to \cD$ such that the composite
\[
\LatZ^{\op} \xrightarrow{\PDual{(-)}} \Tori\xrightarrow{\Bgl{}} \Glori \xrightarrow{C} \cD
\]
is a \preAbObj.
\end{definition}

\begin{theorem}\label{thm:preorientation-of-preAbObj-is-lift-to-Glo}
Let $\cD$ be a category with finite limits. Then the canonical forgetful functor $\Fun^{\preAbo}(\Glori,\cD) \to \preAb{\cD}$ lifts to an equivalence
\[
\Fun^{\preAbo}(\Glori,\cD) \xrightarrow{\sim} \preAb{\cD}^{\preor}.
\]
\end{theorem}

We begin the proof of this theorem with various reductions. After changing universes, we may suppose that $\cD$ is small. We also observe that the theorem for $\cP(\cD)$, the category of presheaves on $\cD$, easily implies the theorem for $\cD$. Therefore, we may assume that $\cD$ is an $\infty$-topos for the argument. Now consider the commutative diagram
\[\begin{tikzcd}
	{\Fun^{\preAbo}(\Glori,\cD)} && {\preAb{\cD}} \\
	& \cD.
	\arrow["{\Bgl{\PDual{(-)}}^*}", from=1-1, to=1-3]
	\arrow["{\ev_\ast}"', from=1-1, to=2-2]
	\arrow["{\ev_0}", from=1-3, to=2-2]
\end{tikzcd}\]
One easily shows that this is a map of cartesian fibrations, and so encodes a natural transformation of the form
\[
\Fun^{\preAbo}_{\ast \mapsto X}(\Glori,\cD)\Rightarrow \preAb{\cD,X},
\]
where the left-hand side is the fiber of $\ev_\ast$ over $X\in \cD$ by definition. Explicitly, it consists of those functors $C\colon \Glori\to \cD$ such that $C(\Bgl{\PDual{-}})$ is a \preAbObjb over $X$. Now we consider the following commutative diagram of natural transformations:
\[\begin{tikzcd}
	{\Fun^{\preAbo}_{\ast \mapsto X}(\Glori,\cD)} & {\preAb{\cD,X}} \\
	{\Fun^{\preAbo}_{\ast}(\Glori,\cD_{/X})} & {\uPreAb{\cD_{/X}}}
	\arrow[Rightarrow, from=1-1, to=1-2]
	\arrow["\simeq"', Rightarrow, from=1-1, to=2-1]
	\arrow["\simeq", Rightarrow, from=1-2, to=2-2]
	\arrow[Rightarrow, from=2-1, to=2-2]
\end{tikzcd}\]
The natural transformation on the right is an equivalence by \cref{prop:pre_ab_in_slices}. The proof that the one on the left is as well is completely analogous. Having made these reductions, we conclude that to prove \cref{thm:preorientation-of-preAbObj-is-lift-to-Glo} it will suffice to lift the natural transformation
\begin{equation}\label{eq:pre_ab_vs_glo_funct}
\Fun^{\preAbo}_{\ast}(\Glori,\cD_{/X}) \Rightarrow \uPreAb{\cD_{/X}}
\end{equation}
to a natural equivalence 
\[
\Fun^{\preAbo}_{\ast}(\Glori,\cD_{/X}) \xRightarrow{\simeq} \uPreAb{\cD_{/X}}^{\preor}.
\]
To begin, we note that the representable functor $y(\Bgl{1})\otimes \pt$ is initial in $\Fun^{\preAbo}_{\ast}(\Glori,\cD_{/X})$, and by definition restricts along $\Bgl{\PDual{(-)}}$ to the \preAbObjb $\Bclas{\bT}$ of \cref{ex:BT}. Therefore, passing to slices under $y(\Bgl{1})$, we obtain from \cref{eq:pre_ab_vs_glo_funct} a natural transformation
\[
\Fun^{\preAbo}_{\ast}(\Glori,\cD_{/X}) \Rightarrow \uPreAb{\cD_{/X}}_{\Bclas{\bT}/} \simeq \uPreAb{\cD_{/X}}^{\preor},
\] 
where the final equivalence is \cref{rmk:internal_version_of_preorientations}. Because $\cD_{/X}$ is an $\infty$-topos again, we can reduce to the case that $X=\pt$ is terminal. That is, we need to show that the functor
\begin{align}\label{eq:constr-equivalence-glori-preabo}
    \Fun^{\preAbo}_{\ast}(\Glori,\cD) \too \uPreAb{\cD}^{\preor} 
\end{align}
is an equivalence for any $\infty$-topos $\cD$.
Equivalently, the functor $\Fun^{\preAbo}_{\ast}(\Glori,\cD) \to \uPreAb{\cD}$ is a left fibration classifying the functor sending $C$ to the space of preorientations of $C$, i.e.~the space of maps $\Bclas{\bT}\to \Map_{\cD}(\pt,C(-))$ of \preAbObjs.
\newline
\subsubsection{Extending a functor to the category of classifying spaces}

To complete the proof of our theorem we must take a detour and recast the data of an extension of a functor $\Tori\to \cD$ to $\Glo_{\cT}\to \cD$ as the data of an action of the functor 
\[
B(-)\colon \Tori\to \An, \quad A\mapsto BA.
\]

In fact, we will do this slightly more generally:
\begin{convention}\label{conv:effect-on-copresheaves-by-pointing-small-cartesian-cat}
    Let $\cC$ be a small cartesian symmetric monoidal category. This will play the role of $\Glo_{\cT}$. Let $\Bgl{}\colon \cC_*\to \cC$ denote the forgetful functor from the slice under the terminal object. This plays the role of the global classifying space functor $\Bgl{}\colon\Tori\to \Glo_{\cT}$, see \citeRem{2.14}{GM1}. 
    Let $\cD$ be a monoidal category where the tensor product commutes with small colimits in each variable.
	We equip $\cC_*$ with the cartesian monoidal structure, so that $\Bgl{}$ is a monoidal functor.
	By \citeEx{2.2.6.17}{HA} we may equip $\Fun(\cC,\cD)$ and $\Fun(\cC_*,\cD)$ with the Day convolution monoidal structure. Then restriction along $\Bgl{}$ defines the lax monoidal functor
    \[
    \Bgl{}^*\colon \Fun(\cC,\cD)\to \Fun(\cC_*,\cD)
    \] 
    which sends the monoidal unit $\Map_{\cC}(\pt,-)\otimes \unit$ to the functor $\Map_{\cC}(\pt,\Bgl{-})\otimes \unit$. We write
    \[
    \mdef{\Bclas{}}=\Map_{\cC}(\pt,\Bgl{(-)})\colon \cC_*\to\Spc.
    \]
    This notation is motivated by the example $\Map_{\Glo_{\cF}}(\pt,\Bgl{(-)})$, which is the functor that sends a global orbit to its classifying space. Passing to modules we obtain a unique unital\footnote{Unital in the sense that $\unit\to F(\unit)$ is an equivalence.} lax monoidal functor
	\begin{align}\label{eq:functors-out-of-glo-to-modules}
		\Psi\colon \Fun(\cC,\cD)\too \LMod_{\Bclas{}\otimes\! \unit}(\Fun(\cC_*, \cD)) 
	\end{align}
	over $\Fun(\cC_*,\cD)$. 
\end{convention}
\begin{proposition}\label{prop:lift-to-Glo-as-left-modules}
    We are in the situation of \Cref{conv:effect-on-copresheaves-by-pointing-small-cartesian-cat} and make the following additional assumptions on our indexing category $\cC$: 
    \begin{itemize}
        \item For all $x\in \cC$, the space $\Map_{\cC}(\pt, x)$ is nonempty.
        \item $\cC_*$ is additive.
    \end{itemize}
    Then, the functor \hyperref[eq:functors-out-of-glo-to-modules]{$\Psi$} is an equivalence of categories.
\end{proposition}
\begin{example}
   For any $\Bgl{T}\in \Glori$, we have $\Map(\pt, \Bgl{T})\simeq \Bclas{T}$ which is non-empty. By \citeRem{2.14}{GM1}, $(\Glori)_*\simeq\Tori$ so both hypothesis are satisfied for $\cC=\Glori$.
\end{example}

\begin{proof}[Proof of \Cref{prop:lift-to-Glo-as-left-modules}]
    The first condition ensures that the adjunction $\Lan_{\Bgl{}} \dashv \Bgl{}^*$ is monadic. By \citeCor{4.7.3.16}{HA}, the assertion holds if and only if for all functors $F\colon \cC_*\to \cD$, the map of monads evaluates to an equivalence
    \begin{align}\label{eq:map-from-module-monad-to-lan-monad}
        \Bclas{}\otimes F \too \Bgl{}^*\Lan_{\Bgl{}}F 
    \end{align}
    at $F$. The functor $\Bgl{}^*\Lan_{\Bgl{}}F$ evaluates at $p\colon \pt\to x$ to the colimit of the composite functor
    \[
        \Map(\pt,x)\too[\fgt] \cC_{*} \too[F] \cD, \qquad(r\colon\pt\to x)\mapsto F(r)
    \]
    because $\Map_{\cC}(\pt,x)=\cC_{*}\times_{\cC} \{x\}\to \cC_{\ast}\times_{\cC} \cC_{/x}$ is colimit final.\footnote{The pullback of the colimit final functor $\{x\}\to \cC_{/x}$ along the left fibration $\cC_*\to \cC$ is colimit final by \citeProp{4.1.2.15 and Rem.~4.1.2.10}{HTT}}. Because $\cC_*$ is cocartesian symemtric monoidal, by our second hypothesis, the Day convolution is computed pointwise, cf. \citeEx{3.14}{LNP}). So, the functor $\Bclas{}\otimes F$ evaluates at $p$ to 
    \[
        \Map(\pt,x)\otimes_{\cD}F(p) \simeq \underset{r\in\Map(\pt,x)}{\colim} F(p).
    \]
    Unraveling the definition \citeRem{4.7.3.17}{HA}, the map (\ref{eq:map-from-module-monad-to-lan-monad}) 
    \[
        \underset{r\in\Map(\pt,x)}{\colim} F(p) \too \underset{r\in\Map(\pt,x)}{\colim} F(r)
    \]
    is obtained by applying $\colim F(-)$ to a natural transformation $\const(p)\Rightarrow \fgt$ of functors $\Map(\pt,x)\to \cC_*$ whose component at $r\in \Map(\pt,x)$ is the map 
    \[
      r\oplus (-)\colon x\too[r\oplus \id_x] x\oplus x \too[\text{fold}_p] x \qin \cC_*
    \]
    Here we use the fold map of $p\in \cC_*$. Since $\cC_*$ is additive, the translation $r\oplus (-)$ is an equivalence and the result follows. 
\end{proof}

\subsubsection{Returning to preorientations}
Having understood the structure of an extension from $\Tori$ to $\Glori$, we return to our task of identifying such extensions with preorientations for \preAbObjs. Consider again the map
    \[
    \Fun^{\preAbo}_{\ast}(\Glori,\cD) \too \uPreAb{\cD}_{\Bclas{\bT}/},
    \]
    which it is our goal to show is an equivalence whenever $\cD$ is an $\infty$-topos. We observe that the equivalence of \Cref{prop:lift-to-Glo-as-left-modules} restricts to an equivalence
	\begin{align*}
	\Psi\colon \Fun^{\preAbo}_\ast(\Glori,\cD)\isoo\LMod_{\Bclas{\bT}}(\uPreAb{\cD})
	\end{align*}
	living over $\uPreAb{\cD}$. Under this equivalence, the forgetful functor
    \[
    \Phi\colon \LMod_{\Bclas{\bT}}(\uPreAb{\cD}) \to \uPreAb{\cD}_{\Bclas{\bT}/}
    \]
    is given by sending a \uPreAbObjb $C$ in $\cD$ with an action of $\Bclas{\bT}$ to the composite 
    \[
    \Bclas{\bT}\times \pt \to \Bclas{\bT}\times C(-)\to C(-).
    \]
    Written in this way, it is clear that both the source and the target are monadic over $\uPreAb{\cD}$. The associated monads are given by the functors
    \[
    \Bclas{\bT}\times (-) \quad \text{and}\quad  \Bclas{\bT}\,\sqcup \, (-)
    \] respectively. By the Barr-Beck-Lurie criterion \citeCor{4.7.3.16}{HA}, it is an equivalence if and only if the induced map of monads
    \[
    \Bclas{\bT}\,\sqcup \, (-)\too \Bclas{\bT}\times (-)
    \]
defines an equivalence of endofunctors $\uPreAb{\cD}\to \uPreAb{\cD}$. Unraveling our construction, this map is nothing but the usual natural morphism from the coproduct to the product in the pointed category $\uPreAb{\cD}$. In other words, we need to prove the following:
\begin{proposition}\label{prop:product-with-B-is-coproduct}
	Let $\cD$ be an $\infty$-topos. For all $C\in \uPreAb{\cD}$, the two maps
	\[
	C \simeq  \pt\times C \too[ e \times C]  \Bclas{\bT}\times C \qquad \text{and}\qquad \Bclas{\bT}\simeq \Bclas{\bT}\times \pt\too[\Bclas{\bT}\times e] \Bclas{\bT}\times C
	\]
	exhibit $\Bclas{\bT}\times C$ as a coproduct in $\uPreAb{\cD}$.
\end{proposition}

As we have explained, proving \Cref{prop:product-with-B-is-coproduct} will also prove \Cref{thm:preorientation-of-preAbObj-is-lift-to-Glo}. We summarize the argument here:

\begin{proof}[Proof of \Cref{thm:preorientation-of-preAbObj-is-lift-to-Glo}]
As argued after the statement of the theorem, we may assume that $\cD$ is an $\infty$-topos. Then it suffices to show that the functor
\[
\Fun^{\preAbo}_{\ast}(\Glori,\cD) \rightarrow \uPreAb{\cD}_{\Bclas{\bT}/}
\]
lying over $\uPreAb{\cD}$ is an equivalence. By the discussion in the beginning of this subsection, the source and the target are both monadic over $\uPreAb{\cD}$, with the associated monads given by $\Bclas{\bT}\times (-)$ and $\Bclas{\bT}\,\sqcup \, (-)$ respectively. By Barr--Beck--Lurie it suffices to show that the induced map of endofunctors is an equivalence, which follows from \cref{prop:product-with-B-is-coproduct}.
\end{proof}

To prove \Cref{prop:product-with-B-is-coproduct} we need the following \Cref{lem:unique-lift-for-pre-Ab-Obj}:
\begin{lemma}\label{lem:unique-lift-for-pre-Ab-Obj}
	Let $\cD$ be an $\infty$-topos and let $C\colon \LatZ^{\op}\to \cD$ be a \hyperref[defn:uPreAb-object]{\uPreAbObj} in $\cD$. Let $g\colon \Bclas{\bT}\to C$ be a morphism of \preAbObjsb and $A\in \LatZ$. Consider the following pullback square
	\[\begin{tikzcd}[cramped]
		{P(A)} && {C(A\times A)} \\
		\\
		{\Bclas{\PDual{A}}\times C(A)} && {C(A)\times C(A)}
		\arrow[from=1-1, to=1-3]
		\arrow[from=1-1, to=3-1]
		\arrow["\lrcorner"{anchor=center, pos=0.125}, draw=none, from=1-1, to=3-3]
		\arrow["{(C(\iota_1),C(\iota_2))}", from=1-3, to=3-3]
		\arrow["{g\times C}", from=3-1, to=3-3]
	\end{tikzcd}\]
	in $\cD$, where $\iota_1,\iota_2\colon A\to A\times A$ are the coordinate inclusions. Then, the map $P(A)\to \Bclas{\PDual{A}}\times C(A)$ is an equivalence.
\end{lemma}
\begin{proof}
	Consider the following diagram of cartesian rectangles
	\[\begin{tikzcd}[cramped]
		{C(A)} &&&&& \\
		{P'(A)} &&& {P(A)} && {C(A\times A)} \\
		\\
		{C(A)} &&& {\Bclas{\PDual{A}}\times C(A)} && {C(A)\times C(A)} \\
		\pt &&& {\Bclas{\PDual{A}}} && {C(A)}
		\arrow[from=1-1, to=2-1]
		\arrow["{C(\pr_2)}"{description}, from=1-1, to=2-6]
		\arrow[from=2-1, to=2-4]
		\arrow[from=2-1, to=4-1]
		\arrow["\lrcorner"{anchor=center, pos=0.125}, draw=none, from=2-1, to=4-4]
		\arrow[from=2-4, to=2-6]
		\arrow[from=2-4, to=4-4]
		\arrow["\lrcorner"{anchor=center, pos=0.125}, draw=none, from=2-4, to=4-6]
		\arrow[from=2-6, to=4-6]
		\arrow["{e\times C(A)}", two heads, from=4-1, to=4-4]
		\arrow[from=4-1, to=5-1]
		\arrow["{g\times C(A)}", from=4-4, to=4-6]
		\arrow["{\pr_1}", from=4-4, to=5-4]
		\arrow["{\pr_1}", from=4-6, to=5-6]
		\arrow["e", two heads, from=5-1, to=5-4]
		\arrow["g", from=5-4, to=5-6]
	\end{tikzcd}\]
	in $\cD$. By the axioms of a \hyperref[defn:preAb-object]{\preAbObj} the map $C(A)\to P'(A)$ is an equivalence. Consequently, its left inverse $P'(A)\to C(A)$ is an equivalence, as well. Whether the map under consideration is an equivalence can be checked after pullback along the effective epimorphism $C(A)\to \Bclas{\PDual{A}}\times C(A)$.
\end{proof}

\begin{proof}[Proof of \Cref{prop:product-with-B-is-coproduct}]
	Let $D\colon \LatZ^{\op} \to \cD$ be another \hyperref[defn:uPreAb-object]{\uPreAbObj} in $\cD$ and let $g\colon \Bclas{\bT}\to D$ and $f\colon C\to D$ be morphisms of \preAbObjs. By \Cref{lem:unique-lift-for-pre-Ab-Obj} there is a unique morphism $l\colon \Bclas{\bT}\times C\to P$ of \preAbObjsb making the following diagram
	\[\begin{tikzcd}[cramped]
		&& P && {D\circ(-)^2} \\
		\\
		{\Bclas{\bT}\times C} && {\Bclas{\bT}\times D} && {D\times D}
		\arrow["{(g\times D)'}", from=1-3, to=1-5]
		\arrow["\simeq", from=1-3, to=3-3]
		\arrow["\lrcorner"{anchor=center, pos=0.125}, draw=none, from=1-3, to=3-5]
		\arrow[from=1-5, to=3-5]
		\arrow["l", dashed, from=3-1, to=1-3]
		\arrow["{\Bclas{\bT}\times f}", from=3-1, to=3-3]
		\arrow["{g\times D}", from=3-3, to=3-5]
	\end{tikzcd}\]
	in $\uPreAb{\cD}$ commute, where $P$ denotes the pullback of the above square. We denote the composite map 
	\[
	T\colon \Bclas{\bT}\times C \too[l] P \too[(g\times D)'] D\circ(-)^2 \too[\add] D
	\]
	by $\mdef{T}$. 
	
	Because $D\too[D(\pr_2)]D\circ(-)^2\too[\add]D$ is homotopic to the identity, the following commutative diagram
	\[\begin{tikzcd}[cramped]
		C & D &&& \\
		&& P && {D\circ(-)^2} \\
		\\
		{\Bclas{\bT}\times C} && {\Bclas{\bT}\times D} && {D\times D}
		\arrow["f"', from=1-1, to=1-2]
		\arrow["{e\times C}"', from=1-1, to=4-1]
		\arrow[dashed, from=1-2, to=2-3]
		\arrow["{D(\pr_2)}", curve={height=-18pt}, from=1-2, to=2-5]
		\arrow["{e\times D}"'{pos=0.2}, curve={height=18pt}, from=1-2, to=4-3]
		\arrow["{(g\times D)'}"', from=2-3, to=2-5]
		\arrow["\simeq", from=2-3, to=4-3]
		\arrow["\lrcorner"{anchor=center, pos=0.125}, draw=none, from=2-3, to=4-5]
		\arrow[from=2-5, to=4-5]
		\arrow["{\Bclas{\bT}\times f}"', from=4-1, to=4-3]
		\arrow["{g\times D}"', from=4-3, to=4-5]
	\end{tikzcd}\]
	witnesses that $T$ restricts on $C$ to $f$. Because $D\too[D(\pr_1)]D\circ(-)^2\too[\add]D$ is homotopic to the identity, the following commutative diagram
	\[\begin{tikzcd}[cramped]
		{\Bclas{\bT}} && D && \\
		&& P && {D\circ(-)^2} \\
		\\
		{\Bclas{\bT}\times C} && {\Bclas{\bT}\times D} && {D\times D}
		\arrow["g", from=1-1, to=1-3]
		\arrow[dashed, from=1-1, to=2-3]
		\arrow["{\Bclas{\bT}\times e}"', from=1-1, to=4-1]
		\arrow[curve={height=18pt}, from=1-1, to=4-3]
		\arrow["{D(\pr_1)}", from=1-3, to=2-5]
		\arrow["{(g\times D)'}"', from=2-3, to=2-5]
		\arrow["\simeq", from=2-3, to=4-3]
		\arrow["\lrcorner"{anchor=center, pos=0.125}, draw=none, from=2-3, to=4-5]
		\arrow[from=2-5, to=4-5]
		\arrow["{\Bclas{\bT}\times f}"', from=4-1, to=4-3]
		\arrow["{g\times D}"', from=4-3, to=4-5]
	\end{tikzcd}\]
	witnesses that $T$ restricts on $\Bclas{\bT}$ to $g$. 
	
	Now suppose we are given any other map $F\colon \Bclas{\bT}\times C\to D$ that restricts on $\Bclas{\bT}$ to $g$ and on $C$ to $f$. We finish by providing a natural homotopy $F\simeq T$. To this end, we define a map $\mdef{k}$ as the composite
	\begin{align*}\hspace{-17.135pt}
		\Bclas{\bT}\times C\too[\pr_1^* ] (\Bclas{\bT}\times C)\circ(-)^2 \iso \Bclas{\bT^2}\times C\circ(-)^2 \too[\Bclas{\bT^2}\times \mathrm{swap}^*] \Bclas{\bT^2}\times C\circ (-)^2 \xleftarrow{\sim} (\Bclas{\bT}\times C)\circ (-)^2.
	\end{align*}
	Then, the composite 
	\[
	\Bclas{\bT}\times C \too[k] (\Bclas{\bT}\times C)\circ (-)^2 \too (\Bclas{\bT}\times C)^2
	\]
	is homotopic to $(\Bclas{\bT}, e,e,C)$. In particular, 
	\[\begin{tikzcd}[cramped]
		{\Bclas{\bT}\times C} &&& {(\Bclas{\bT}\times C)\circ (-)^2} && {D\circ (-)^2} \\
		&&& {(\Bclas{\bT}\times C)^2} \\
		\\
		&&& {D\times D}
		\arrow["k", from=1-1, to=1-4]
		\arrow["{g\times f}"{description}, from=1-1, to=4-4]
		\arrow["{F\circ(-)^2}", from=1-4, to=1-6]
		\arrow[from=1-4, to=2-4]
		\arrow[from=1-6, to=4-4]
		\arrow["{F\times F}"{description}, from=2-4, to=4-4]
	\end{tikzcd}\]
	commutes naturally in $F$.
	
	Moreover, because $ \mathrm{swap}\circ (1,1)\simeq(1,1)$ as natural transformations from $\id_{\LatZ}$ to $(-)^2\colon\LatZ\to\LatZ$ and $\pr_1\circ (1,1)\simeq\id$ as natural transformations of $\id_{\LatZ}$, the composite
	\[
	\Bclas{\bT}\times C\too[k] (\Bclas{\bT}\times C)\circ (-)^2\too[\add] \Bclas{\bT}\times C
	\]
	is homotopic to the identity. Naturally in $F$, we obtain a commutative diagram
	\[\begin{tikzcd}[cramped]
		& {\Bclas{\bT}\times C} &&& \\
		& P & {(\Bclas{\bT}\times C)\circ (-)^2} && {\Bclas{\bT}\times C} \\
		\\
		{\Bclas{\bT}\times D} && {D\circ(-)^2} && D \\
		\\
		& {D\times D}
		\arrow[dashed, from=1-2, to=2-2]
		\arrow["k"{description}, from=1-2, to=2-3]
		\arrow["\id", from=1-2, to=2-5]
		\arrow["{\Bclas{\bT}\times f}"', curve={height=24pt}, from=1-2, to=4-1]
		\arrow["\simeq"{description}, from=2-2, to=4-1]
		\arrow[from=2-2, to=4-3]
		\arrow["\lrcorner"{anchor=center, pos=0.125, rotate=-45}, draw=none, from=2-2, to=6-2]
		\arrow["\add"', from=2-3, to=2-5]
		\arrow["{F\circ(-)^2}", from=2-3, to=4-3]
		\arrow["F"', from=2-5, to=4-5]
		\arrow["{g\times D}"{description}, from=4-1, to=6-2]
		\arrow["\add"', from=4-3, to=4-5]
		\arrow[from=4-3, to=6-2]
	\end{tikzcd}\]
	providing a homotopy from the left-most composite $T\colon\Bclas{\bT}\times C\to D$ to the right-most composite $F\colon\Bclas{\bT}\times C\to D$. Altogether, this shows that $\Bclas{\bT}\times C$ is the coproduct of $\Bclas{\bT}$ and $C$ in the homotopy category of $\uPreAb{\cD}$. To obtain the $\infty$-categorical statement, denote the restriction map by
	\[
	\mdef{r_D}\colon \Map_{\uPreAb{\cD}}(\Bclas{\bT}\times C,D) \longrightarrow \Map_{\uPreAb{\cD}}(\Bclas{\bT},D)\times \Map_{\uPreAb{\cD}}(C,D).
	\]
	For any space $K$, the pointwise cotensor $D^K$, defined by $D^K(A)=D(A)^K$, is again an object of $\uPreAb{\cD}$. Applying the preceding argument with target $D^K$ and using the cotensor adjunction shows that $\pi_0\Map_{\Spc}(K,r_D)$ is a bijection. Since this holds for every space $K$, the Yoneda lemma in the homotopy category of spaces implies that $r_D$ is an equivalence.
\end{proof}

\subsection{Torsion of \preAbObjs}\label{subsection:torsion-points}

We once again generalize the definition of torsion subgroups from abelian group objects to \preAbObjs.

\begin{definition}
Given a \preAbObjb $C\colon\LatZ^{\op}\to \cD$ in a category with finite limits $\cD$ and a nonzero integer $n\in \Z$, the $n$-torsion points of $C$ are defined by the following pullback
\[\begin{tikzcd}[cramped]
	{C(\Z/n)} & {C(\Z)} \\
	{C(0)} & {C(\Z)}
	\arrow[from=1-1, to=1-2]
	\arrow[from=1-1, to=2-1]
	\arrow["\lrcorner"{anchor=center, pos=0.125}, draw=none, from=1-1, to=2-2]
	\arrow["{[n]}", from=1-2, to=2-2]
	\arrow[from=2-1, to=2-2]
\end{tikzcd}\]
	computed in $\cD$. More generally, we may define $C(A)$ for any finitely generated abelian group $A$ by picking a resolution \[
		\Z^n \overset{f}{\into} \Z^m \onto A
\]
of $A$ and then defining $C(A)$ via the pullback square
\[\begin{tikzcd}[cramped]
	{C(A)} & {C(\Z^m)} \\
	{C(0)} & {C(\Z^n)}
	\arrow[from=1-1, to=1-2]
	\arrow[from=1-1, to=2-1]
	\arrow["\lrcorner"{anchor=center, pos=0.125}, draw=none, from=1-1, to=2-2]
		\arrow["{C(f)}", from=1-2, to=2-2]
	\arrow[from=2-1, to=2-2]
\end{tikzcd}\]
in $\cD$.
\end{definition}
 
%
In this section we will exhibit the functoriality of the torsion points of a \preAbObjb in the category $\mdef{\Ab_{\fg}}$ of \emph{discrete} finitely generated abelian groups and characterize the resulting functors. We will then explain how to capture the additional functoriality of the torsion points when the \preAbObjb is additionally preoriented.
\newline 

We begin without preorientations. In this case, the functoriality of torsion points is controlled by the functoriality of 2-step resolutions of $A\in \Ab_{\fg}$ by finitely generated free abelian groups:
\[
	\Z^n \into \Z^m \onto A.
\]
We will make this precise now.

\begin{definition}\label{defn:marking-on-inj-arrows-in-lat}
	Consider the full subcategory $\mdef{ \Ar^{\inj}(\LatZ)}\subseteq \Ar(\LatZ)$ of injective morphisms of finitely generated free abelian groups. We mark the category $ \Ar^{\inj}(\LatZ)$ at the class $\mdef{W_s}$ of morphisms $f\to f'$ consisting of squares in $\LatZ$ which are cocartesian in $\Ab_{\fg}$ and have surjective horizontal arrows:
	\[\begin{tikzcd}[cramped]
		T && {T'} \\
		\\
		A && {A'}.
		\arrow["h", two heads, from=1-1, to=1-3]
		\arrow["f", hook, from=1-1, to=3-1]
		\arrow["{f'}", hook, from=1-3, to=3-3]
		\arrow["{h'}", two heads, from=3-1, to=3-3]
		\arrow["\lrcorner"{anchor=center, pos=0.125, rotate=180}, draw=none, from=3-3, to=1-1]
	\end{tikzcd}\]
\end{definition}
\begin{lemma}\label{lem:Ab-from-free-by-cofibers}
	Taking cofibers defines a functor
	\begin{align*}
		\mdef{\cofib}\colon \Ar^{\inj}(\LatZ)\too \Ab_{\fg}
	\end{align*}
	to the category of finitely generated discrete abelian groups. This functor is a Dwyer-Kan localization at the class of morphisms $W_s$.
\end{lemma}
\begin{proof}
	The proof we give in \Cref{prop:Gloab-from-Glori-via-fibers} of the analogous statement for global orbit categories $\Glori\subseteq \Gloab$ works identically for $\Tori\subseteq \Ab_{\CptLie}$ (also the cited results from \cite{GLP} and \cite{LNP} carry over). 
    We obtain the lemma by passing to Pontryagin duals.
\end{proof}
\begin{remark}\label{rem:alternative-proof}
    To sketch a direct proof of \Cref{lem:Ab-from-free-by-cofibers} we use Hinich's Key Lemma \citeLem{1.3.6}{Hin}. To verify its hypothesis, let $n\ge 0$ and consider a functor $Q\colon [n]\to \Ab_{\fg}$. The category of lifts of $Q$ to $\Ar^{\inj}(\LatZ)$ is equivalent to the category of functors $P\colon [n]\to \LatZ$ equipped with a natural transformation $P\Rightarrow Q$ in $\Ab_{\fg}$ consisting of levelwise surjections. We may choose such a lift $P$.  Naturally in any other lift $P'$ we obtain a span $P\leftarrow P\times_{Q}P'\to P'$. This defines a contraction of the group-completion of the category of such lifts, so Hinich's Key Lemma says that the functor in \Cref{lem:Ab-from-free-by-cofibers} is a Dwyer-Kan localization. A short diagrammatic argument shows that inverting the class $W_s$ already inverts all $\cofib$-equivalences.
\end{remark}
Using this result we can build the torsion of a \hyperref[defn:preAb-object]{\preAbObj} functorially.
\begin{definition}
Given a \preAbObjb $C\in \preAb{\cD}$ in a category with finite limits, consider the functor 
$$
	\fib\circ \,C_*\colon \Ar^{\inj}(\LatZ)^{\op}\too \cD, 
$$
that sends $f\colon T\into A$ to the pullback of the diagram
\[\begin{tikzcd}[cramped]
	& {C(A)} \\
	{C(0)} & {C(T).}
	\arrow[from=1-2, to=2-2]
	\arrow[from=2-1, to=2-2]
\end{tikzcd}\]
This functor inverts $W_s$ by \Cref{lem:split-injective-pullback}, and so by \Cref{lem:Ab-from-free-by-cofibers} there exists a unique functor $C_{\tors}\colon \Ab_{\fg}^{\op}\to \cD$ making the diagram
\[\begin{tikzcd}[cramped]
	{\Ar^{\inj}(\LatZ)^{\op}} && \cD \\
	& {\Ab_{\fg}^{\op}}
	\arrow[from=1-1, to=1-3]
	\arrow["{\cofib^{\op}}"', from=1-1, to=2-2]
	\arrow["{C_{\tors}}"', dashed, from=2-2, to=1-3]
\end{tikzcd}\]
commute. By the universal property of Dwyer-Kan localization, this defines a functor 
\[
\mdef{(-)_{\tors}}\colon \preAb{\cD}\to \Fun(\Ab_{\fg}^{\op},\cD).
\]
Given $C\in \preAb{\cD}$, we call $C_{\tors}$ the \mdef{torsion extension} of $C$.
\end{definition}

Our next goal is to prove that $(-)_{\tors}$ is fully faithful and therefore an equivalence onto its image. In fact, for later use, we will prove something slightly stronger.

\begin{definition}\label{glossary:G141}
Define $\Fun^{\preAbo}(\Ab_{\fg}^{\op},\cD)\subset \Fun(\Ab_{\fg}^{\op},\cD)$ to be the full subcategory of functors $C\colon \Ab_{\fg}^{\op}\to \cD$ such that the restriction of $C$ to $\LatZ^{\op}$ is a \preAbObj.
\end{definition}

\begin{thm}\label{thm:torsion-extension-Ab}
Let $\cD$ be a category with finite limits and let $C\in \preAb{\cD}$. Then $C_{\tors}$ is an object of $\Fun^{\preAbo}(\Ab^{\op}_{\fg},\cD)$. Moreover, restriction along the inclusion $\LatZ^{\op}\to \Ab_{\fg}^{\op}$ induces a left adjoint 
\[\begin{tikzcd}[cramped]
	{\preAb{\cD}} && {\Fun^{\preAbo}(\Ab_{\fg}^{\op},\cD)}
	\arrow[""{name=0, anchor=center, inner sep=0}, "{(-)_{\tors}}"', shift right=2, hook, from=1-1, to=1-3]
	\arrow[""{name=1, anchor=center, inner sep=0}, "\Res"', shift right=2, from=1-3, to=1-1]
	\arrow["\dashv"{anchor=center, rotate=-90}, draw=none, from=1, to=0]
\end{tikzcd}\]
to the torsion extension functor. The torsion extension functor is fully faithful. 
\end{thm}

To prove this theorem we will apply the following well-known principle:
\begin{lemma}\label{lem:bousfield-adjunction-detection}
Let $L\colon \cC\to \cD$ and $R\colon \cD\to \cC$ be two functors together with a natural transformation $\epsilon\colon  LR\Rightarrow \id_{\cD}$. Suppose
\begin{enumerate}[label=\alph*.]
    \item $\epsilon_{L(c)}$ is an equivalence for all $c\in \cC$,
    \item $LR\epsilon_d$ is an equivalence for all $d\in \cD$,
    \item The composite $R\circ L$ is an equivalence of categories.
\end{enumerate}
Then $\epsilon$ is the counit of an adjunction $L\dashv R$ and $L$ is fully faithful. An object $d\in \cD$ lies in the essential image of $L$, if and only if, $\epsilon_d$ is an equivalence.
\end{lemma}

\begin{proof}
We note that (a) and (b) imply that $LR\colon \cD\to \im(LR)$ is right adjoint to the inclusion $\im(LR)\into \cD$ with counit $\epsilon$, by the criterion \citeProp{5.2.7.4}{HTT} applied for opposite categories. Since $d\in \im(LR)$ if and only if $\epsilon_d$ is an equivalence, we find that $L(\cC)\subset \im(LR)$. But then one easily shows that $L\colon \cC\to \im(LR)$ and $R\colon \im(LR)\to \cC$ are inverse equivalences using (c).
\end{proof}

\begin{proof}[Proof of \cref{thm:torsion-extension-Ab}]
Consider the functor
\[
\LatZ^{\op}\to \Ar^{\inj}(\LatZ)^{\op}, \quad A\mapsto [0\to A].
\]
This clearly fits into the following commutative diagram:
\[\begin{tikzcd}[cramped]
	{\LatZ^{\op}} && {\Ar^{\inj}(\LatZ)^{\op}} &&& \cD \\
	&& {\Ab_{\fg}^{\op}}
	\arrow[from=1-1, to=1-3]
	\arrow[hook, from=1-1, to=2-3]
	\arrow["{\fib\circ \,C_*}", from=1-3, to=1-6]
	\arrow["{\cofib^{\op}}", from=1-3, to=2-3]
	\arrow["{C_{\tors}}"', dashed, from=2-3, to=1-6]
\end{tikzcd}\]
Since the composite along the top is clearly equivalent to $C$ again, we conclude that $C_{\tors}$ lands in $\Fun^{\preAbo}(\Ab_{\fg}^{\op},\cD)$ and that the composite $\Res\circ (-)_{\tors}$ is naturally equivalent to the identity. On the other hand, given any $C \in \Fun^{\preAbo}(\Ab_{\fg}^{\op},\cD)$, we may consider the diagram above with $C_*$ replaced by $\Res(C)_*$, where now the right triangle is filled by the canonical limit-interchange transformation
\begin{align} 
    C\circ \cofib^{\op} \Longrightarrow \fib \circ \Res(C)_*. \label{eq:proof-of-torsion-extension-limit-interechange-trafo}
\end{align}
By assumption $\Res(C)$ is a \preAbObjb, and so both composite functors $\Ar^{\inj}(\LatZ)^{\op} \to \cD$ in \Cref{eq:proof-of-torsion-extension-limit-interechange-trafo} invert the morphisms in $W_s$. By \cref{lem:Ab-from-free-by-cofibers}, \Cref{eq:proof-of-torsion-extension-limit-interechange-trafo} produces a map $\alpha\colon C\to (\Res C)_{\tors}$, naturally in $C\in \Fun^{\preAbo}(\Ab_{\fg}^{\op},\cD)$. By construction $\alpha$ always restricts to an equivalence on $\LatZ^{\op}$, and is an equivalence on all of $\Ab_{\fg}^{\op}$ for objects in the image of $(-)_{\tors}$. We conclude via \Cref{lem:bousfield-adjunction-detection} applied to opposite categories.
\end{proof}


Finally, we note that our construction of the functor $(-)_{\tors}$ also allows us to immediately characterize those functors $C\colon \Ab_{\fg}^{\op}\to \cD$ which are the torsion extension of a \preAbObj.

\begin{proposition}\label{prop:char_torsion_ext}
A functor $C\colon \Ab_{\fg}^{\op}\to \cD$ is the torsion extension of a \preAbObj, if and only if, it sends any cocartesian square
	\[\begin{tikzcd}[cramped]
		T && {T'} \\
		0 && A
		\arrow[hook, from=1-1, to=1-3]
		\arrow[from=1-1, to=2-1]
		\arrow[two heads, from=1-3, to=2-3]
		\arrow[hook, from=2-1, to=2-3]
		\arrow["\lrcorner"{anchor=center, pos=0.125, rotate=180}, draw=none, from=2-3, to=1-1]
	\end{tikzcd}\]
	of finitely generated abelian groups such that $T$ and $T'$ are free and $T\to T'$ is injective to a cartesian square
    \[\begin{tikzcd}[cramped]
    	{C(A)} & {C(T')} \\
    	{C(0)} & {C(T)}
    	\arrow[from=1-1, to=1-2]
    	\arrow[from=1-1, to=2-1]
    	\arrow["\lrcorner"{anchor=center, pos=0.125}, draw=none, from=1-1, to=2-2]
    	\arrow[from=1-2, to=2-2]
    	\arrow[from=2-1, to=2-2]
    \end{tikzcd}\]
	in $\cD$. 
    \end{proposition}
\begin{proof}
    Both conditions are equivalent to the natural transformation in \Cref{eq:proof-of-torsion-extension-limit-interechange-trafo} being an equivalence.
\end{proof}
We briefly note that the torsion points of a \preAbObjb are excisive on a larger class of squares.

\begin{proposition}\label{lem:surj-pullback}
	Let $\cD$ be a category with finite limits. A functor $C\colon \Ab_{\fg}^{\op}\to \cD$ is the torsion extension of a \preAbObj, if and only if, it sends any cocartesian square 
	\[\begin{tikzcd}[cramped]
		T && D \\
		A && {A'}
		\arrow[hook, from=1-1, to=1-3]
		\arrow[two heads, from=1-1, to=2-1]
		\arrow[two heads, from=1-3, to=2-3]
		\arrow[hook, from=2-1, to=2-3]
		\arrow["\lrcorner"{anchor=center, pos=0.125, rotate=180}, draw=none, from=2-3, to=1-1]
	\end{tikzcd}\]
	with surjective vertical and injective horizontal morphisms to a cartesian square 
	\[\begin{tikzcd}[cramped]
		{C(A')} && {C(D)} \\
		{C(A)} && {C(T)}
		\arrow[from=1-1, to=1-3]
		\arrow[from=1-1, to=2-1]
		\arrow["\lrcorner"{anchor=center, pos=0.125}, draw=none, from=1-1, to=2-3]
		\arrow[from=1-3, to=2-3]
		\arrow[from=2-1, to=2-3]
	\end{tikzcd}\]
	in $\cD$. 
\end{proposition}
\begin{proof}
    Suppose $C$ is a torsion extension. 
	We first assume that $A=0$. We choose a surjection $T'\to D$ with $T'$ finitely generated and free. We denote the kernel of $T'\to A'$ by $K$ and the kernel of $K\to T$ by $K'$, so that we obtain a diagram
	\[\begin{tikzcd}[cramped]
		{K'} & K && {T'} \\
		0 & T && D \\
		& 0 && {A'}
		\arrow[hook, from=1-1, to=1-2]
		\arrow[from=1-1, to=2-1]
		\arrow[hook, from=1-2, to=1-4]
		\arrow[two heads, from=1-2, to=2-2]
		\arrow[two heads, from=1-4, to=2-4]
		\arrow[from=2-1, to=2-2]
		\arrow[hook, from=2-2, to=2-4]
		\arrow[two heads, from=2-2, to=3-2]
		\arrow[two heads, from=2-4, to=3-4]
		\arrow[hook, from=3-2, to=3-4]
	\end{tikzcd}\]
	consisting of cocartesian squares in $\Ab_{\fg}$. By \Cref{prop:char_torsion_ext}, $C$ sends the big horizontal rectangle, the big right vertical rectangle and the left upper square to a pullback. This settles the case $A=0$ by pullback pasting.
	
	In the general case, we denote the kernel of $T\to A$ by $K$ so that we obtain a commutative diagram
	\[\begin{tikzcd}[cramped]
		K && T && D \\
		0 && A && {A'}
		\arrow[hook, from=1-1, to=1-3]
		\arrow[from=1-1, to=2-1]
		\arrow[hook, from=1-3, to=1-5]
		\arrow[two heads, from=1-3, to=2-3]
		\arrow[two heads, from=1-5, to=2-5]
		\arrow[from=2-1, to=2-3]
		\arrow[hook, from=2-3, to=2-5]
	\end{tikzcd}\]
	consisting of cocartesian squares in $\Ab_{\fg}$. By the above special case, $C$ sends the big rectangle and the left square to a pullback square. The result follows by pullback pasting.
\end{proof}

\subsubsection{Torsion of preoriented pre-Ab objects}

We need to understand how the passage to torsion points is improved by the existence of a  \hyperref[defn:preorientation-of-pre-Ab-Object]{preorientation} of a \hyperref[defn:preAb-object]{\preAbObj}. Our strategy will be to extend along the inclusion $\Glori\to \Gloab$ precisely as we extended along $\LatZ^{\op}\to \Ab_{\fg}^{\op}$.
Our extension theorem will exhibit the torsion of a preoriented \preAbObjb as functorial in $\Gloab$, and show that both extensions are suitably compatible.

Here $\Gloab$ is the full subcategory of the global orbit category spanned by the global classifying spaces $\Bgl{A}$ of abelian compact Lie groups. Equivalently, by \citeProp{2.12}{GM1} the category $\Gloab$ is identified via the functor $\Map(\Bgl{1},-)$ with the full subcategory of the category of \spacesb spanned by the deloopings of compact abelian Lie groups. 

\begin{definition}
	Consider the category $\mdef{ \Ar^{\sur}_{*}(\Glori)}$ of cospan-shaped diagrams in $\Glori$ such that the right vertex is the terminal object and the opposite leg is equivalent to $\Bgl{f}$ for some surjective morphism $f$ of Tori:
	\begin{equation}\label{diagr:elements-in-tori-sur}\begin{tikzcd}[cramped]
		&& \pt \\
		{\Bgl{A}} && {\Bgl{D}}
		\arrow[from=1-3, to=2-3]
		\arrow["{\Bgl{f}}", two heads, from=2-1, to=2-3]
	\end{tikzcd} 
	\end{equation}
	We denote the image of the class of morphisms $W_s$ from \Cref{defn:marking-on-inj-arrows-in-lat} under the functor
	\[
		\Ar^{\inj}(\LatZ)^{\op} \too[\PDual{(-)}] \Ar^{\sur}(\Tori) \too[\Bgl{}]\Ar^{\sur}_{*}(\Glori)
	\]
	by $\mdef{W_t}$. $W_t$ consists of morphisms of cospans of the following form
	\[\begin{tikzcd}[cramped]
		&&& \pt \\
		{\Bgl{A'}} && {\Bgl{D'}} \\
		&&& \pt \\
		{\Bgl{A}} && {\Bgl{D}}
		\arrow[from=1-4, to=2-3]
		\arrow[from=1-4, to=3-4]
		\arrow["{\Bgl{f'}}"', two heads, from=2-1, to=2-3]
		\arrow["{\Bgl{h'}}"', hook, from=2-1, to=4-1]
		\arrow["{\Bgl{h}}"', hook, from=2-3, to=4-3]
		\arrow[from=3-4, to=4-3]
		\arrow["{\Bgl{f}}"', two heads, from=4-1, to=4-3]
	\end{tikzcd}\]
	with $h$ and $h'$ injective morphisms of Tori and such that the induced map $\fib(f')\to \fib(f)$ is an isomorphism.  
\end{definition}
\begin{proposition}\label{prop:Gloab-from-Glori-via-fibers}
	The full subcategory $ \Ar^{\sur}_{*}(\Glori)\into \Fun(\Lambda_2^2, \Gloab)$ is contained in the full subcategory of diagrams $\mdef{\Fun^{\lim}(\Lambda_2^2, \Gloab)}$ that admit a limit in $\Gloab$. The resulting composite functor
	\begin{align*}
		\mdef{\fib}\colon \Ar^{\sur}_{*}(\Glori)\too \Fun^{\lim}(\Lambda_2^2, \Gloab)\too[\lim]\Gloab
	\end{align*}
	sends a diagram of the form (\ref{diagr:elements-in-tori-sur}) to $\Bgl{\fib(f)}$. This functor $\fib\colon\Ar^{\sur}_{*}(\Glori)\to\Gloab$ is a Dwyer-Kan localization at the class of morphisms $W_t$.
\end{proposition}

\begin{proof}
	The proof strategy is reduce to a known Dwyer-Kan localization via an immediate category of squares. We first recall the known Dwyer--Kan localization. 
    
    Let $(s,t)\colon\Ar^{\ff}(\Glo_{\Ab})\to \Glo_{\Ab}^2$ denote the restricted source and target functor from the full subcategory $\Ar^{\ff}(\Glo_{\Ab})\subseteq \Ar(\Glo_{\Ab})$ of the arrow category spanned by injective (faithful) morphisms. By \citeConstr{6.9}{LNP} the target functor $t\colon\Ar^{\ff}(\Glo_{\Ab})\to \Glo_{\Ab}$ is the cocartesian unstraightening of the functor
	\[
	\Orb_{-}\colon \Glo_{\Ab}\to \Cat, \; \Bgl{A}\mapsto \Orb_A, \; (\Bgl A\xrightarrow{V} \Bgl A')_!(A/C)=A'/V(C) .
	\]
	We denote by $\Ar^{\ff}_{\Glori}(\Glo_{\Ab})\subseteq \Ar^{\ff}(\Glo_{\Ab})$ the full subcategory spanned by morphisms with targets in $\Glori$. Because cocartesian fibrations are closed under pullbacks, the target morphism $t\colon \Ar^{\ff}_{\Glori}(\Glo_{\Ab})\to \Glori$ is a cocartesian fibration classifying the restriction of $\Orb_{-}$ to $\Glori$.
	
	By the proof of \citeProp{6.10}{LNP} the source functor $s\colon \Ar^{\ff}(\Glo_{\Ab}) \to \Glo_{\Ab}$ is a Bousfield localization at the cocartesian lifts of faithful morphisms. By \citeThm{4.14}{GLP} the functor $\Glori\to \Glo_{\Ab}$ is marked cofinal, so $\Ar^{\ff}_{\Glori}(\Glo_{\Ab})\to \Ar^{\ff}(\Glo_{\Ab})$ induces an equivalence upon localizing at cocartesian lifts of faithful morphisms. We conclude that the restricted source functor
	\[
	s\colon \Ar^{\ff}_{\Glori}(\Glo_{\Ab})\longrightarrow \Glo_{\Ab}
	\]
	is the Dwyer-Kan localization at the class $W_c$ of cocartesian lifts of faithful morphisms. By \citeProp{6.7}{LNP} the morphisms in $W_c$ from $\Bgl{h}\colon\Bgl{A}\into \Bgl{T}$ to $\Bgl{h'}\colon \Bgl{A'}\into \Bgl{T'}$ are squares of the form
	\[\begin{tikzcd}[cramped]
		{\Bgl{A}} && {\Bgl{A'}} \\
		{\Bgl{T}} && {\Bgl{T'}}
		\arrow["\simeq", from=1-1, to=1-3]
		\arrow["{\Bgl{h}}"', hook, from=1-1, to=2-1]
		\arrow["{\Bgl{h'}}"', hook, from=1-3, to=2-3]
		\arrow["{\Bgl{f}}", hook, from=2-1, to=2-3]
	\end{tikzcd}\]
	with $f$ injective and the top horizontal arrow an equivalence. 
	
	Let $$\mdef{\cC} \subseteq \Fun([1]^2, \Gloab)$$
	denote the full subcategory of squares in $\Gloab$ of the following form
	\[\begin{tikzcd}[cramped]
		{\Bgl{A}} && \pt \\
		{\Bgl{T}} && {\Bgl{T'}}
		\arrow[from=1-1, to=1-3]
		\arrow["{\Bgl{h}}"', hook, from=1-1, to=2-1]
		\arrow[hook, from=1-3, to=2-3]
		\arrow["{\Bgl{f}}", two heads, from=2-1, to=2-3]
	\end{tikzcd}\]
	with $T,T'$ connected, $f$ surjective, $h$ injective and the top right corner the terminal object. 
	
	Note that for any morphism $\Bgl{h}\colon\Bgl{A}\to \Bgl{T}$ in $\Gloab$ with $T$ connected and $h$ injective, the square 
	\[\begin{tikzcd}[cramped]
		{\Bgl{A}} && \pt \\
		{\Bgl{T}} && {\Bgl{T/A}}
		\arrow[from=1-1, to=1-3]
		\arrow["{\Bgl{h}}", hook, from=1-1, to=2-1]
		\arrow[hook, from=1-3, to=2-3]
		\arrow[from=2-1, to=2-3]
	\end{tikzcd}\]
	is bicartesian in $\Gloab$. Thus, sending $\Bgl{h}$ to this square defines a fully faithful left adjoint
	\[
		\mathrm{cofibSq}\colon  \Ar^{\ff}_{\Glori}(\Glo_{\Ab})\too \cC
	\]
	to restriction to the span, with essential image consisting of those squares which are bicartesian in $\Gloab$.
	
	Similarly, for any element $\Bgl{f}$ of $\Ar_{*}^{\sur}(\Glori)$, i.e.~a diagram of the form (\ref{diagr:elements-in-tori-sur}), the square
	\[\begin{tikzcd}[cramped]
		{\Bgl{\fib(f)}} && \pt \\
		{\Bgl{T}} && {\Bgl{T'}}
		\arrow[from=1-1, to=1-3]
		\arrow[hook, from=1-1, to=2-1]
		\arrow[hook, from=1-3, to=2-3]
		\arrow["{\Bgl{f}}", from=2-1, to=2-3]
	\end{tikzcd}\]
	is bicartesian in $\Gloab$. Thus, sending $\Bgl{f}$ to this square defines a fully faithful right adjoint
	\[
		\mathrm{fibSq}\colon \Ar_{*}^{\sur}(\Glori) \too \cC
	\]
	to restriction to the cospan, with essential image consisting of those squares which are bicartesian in $\Gloab$.
	
	We conclude that the composite functor
	\[
	\Ar_{*}^{\sur}(\Glori) \too[\mathrm{fibSq}]\cC \too[\Res]\Ar^{\ff}_{\Glori}(\Glo_{\Ab})
	\]
	is an inverse of 
	\[
		  \Ar^{\ff}_{\Glori}(\Glo_{\Ab})\too[\mathrm{cofibSq}] \cC \too[\Res] \Ar_{*}^{\sur}(\Glori). 
	\]
	The latter functor sends $W_c$ to $W_t$ by the 5-Lemma. We conclude that the composite functor
	\begin{align*}
		\fib\colon \Ar_{*}^{\sur}(\Glori) \too[\mathrm{fibSq}]\cC \too[\Res]\Ar^{\ff}_{\Glori}(\Glo_{\Ab})\too[s] \Gloab
	\end{align*}
	is a Dwyer-Kan localization at $W_t$.
\end{proof}

With this result in hand we may imitate the construction of the previous section to define the functor
\begin{equation}\label{eq:torsion-extension-preoriented}
(-)_{\tors}\colon \Fun^{\preAbo}(\Glori,\cD)\to \Fun(\Gloab,\cD). 
\end{equation}
As before, given $C\in \Fun^{\preAbo}(\Glori,\cD)$, we call $C_{\tors}\in \Fun(\Gloab,\cD)$ the \mdef{torsion extension} of $C$.

\begin{remark}
The potential clash of notations with torsion extension in the non-preoriented case is resolved by \cref{prop:torsion_compatibility}.
\end{remark}

\begin{definition}\label{glossary:G020b}
 We define
\begin{align*}
\mdef{\Fun^{\preAbo}(\Gloab,\cD)} \; \subseteq \Fun(\Gloab, \cD)
\end{align*} to be the full subcategory spanned by those functors whose restriction to $\Glori$ lies in $\Fun^{\preAbo}(\Glori,\cD)$, i.e.~corresponds to a preoriented \preAbObj.
\end{definition}

Imitating the argument~\ref{thm:torsion-extension-Ab} for torsion extension along $\LatZ\into \Ab_{\fg}$, we obtain the following theorem.

\begin{theorem}\label{thm:torsion-extension-Glo}
Let $\cD$ be a category with finite limits and let $C\in \Fun^{\preAbo}(\Glori,\cD)$. Then $C_{\tors}\in\Fun^{\preAbo}(\Gloab,\cD) $ and restriction along the inclusion $\Glori\to \Gloab$ give rise to an adjunction
\[\begin{tikzcd}[cramped]
	{\Fun^{\preAbo}(\Glori,\cD)} && {\Fun^{\preAbo}(\Gloab,\cD).}
	\arrow[""{name=0, anchor=center, inner sep=0}, "{(-)_{\tors}}"', shift right=2, hook, from=1-1, to=1-3]
	\arrow[""{name=1, anchor=center, inner sep=0}, "\Res"', shift right=2, from=1-3, to=1-1]
	\arrow["\dashv"{anchor=center, rotate=-90}, draw=none, from=1, to=0]
\end{tikzcd}\]
with fully faithful right adjoint.
\end{theorem}

Finally, we record the compatibility of both torsion extensions, which is immediate from the constructions.

\begin{proposition}\label{prop:torsion_compatibility}
Let $\cD$ be a category with finite limits. The following diagram commutes:
\[\begin{tikzcd}
	{\Fun^{\preAbo}(\Glori,\cD)} && {\Fun^{\preAbo}(\Gloab,\cD)} \\
	\\
	{\preAb{\cD}} && {\Fun^{\preAbo}(\Ab_{\fg}^{\op},\cD).}
	\arrow[""{name=0, anchor=center, inner sep=0}, "{{(-)_{\tors}}}"', shift right=2, from=1-1, to=1-3]
	\arrow["{{\Bgl{(\PDual{-})}^*}}"', from=1-1, to=3-1]
	\arrow[""{name=1, anchor=center, inner sep=0}, "\Res"', shift right=2, from=1-3, to=1-1]
	\arrow["{{\Bgl{(\PDual{-})}^*}}", from=1-3, to=3-3]
	\arrow[""{name=2, anchor=center, inner sep=0}, "{{(-)_{\tors}}}"', shift right=2, from=3-1, to=3-3]
	\arrow[""{name=3, anchor=center, inner sep=0}, "\Res"', shift right=2, from=3-3, to=3-1]
	\arrow["\dashv"{anchor=center, rotate=-90}, draw=none, from=1, to=0]
	\arrow["\dashv"{anchor=center, rotate=-90}, draw=none, from=3, to=2]
\end{tikzcd}\]
\end{proposition}
\begin{proof}
The only assertion requiring verification is the square formed by the two torsion-extension functors. Each of these functors factors as an equivalence onto its essential image. After restricting the right-hand categories to these essential images and replacing the torsion-extension functors by their inverse restriction functors, the assertion reduces to the commutativity of the square of restriction functors, which follows directly from the definitions. Hence the original square commutes.
\end{proof}

\begin{remark}
From this result it also follows that $C\in \Fun(\Gloab,\cD)$ lies in the essential image of $(-)_{\tors}$ if and only if its restriction along shifted Pontryagin duality satisfies the conditions of \cref{prop:char_torsion_ext}.
\end{remark}

\section{\PreAbObjsb in algebraic geometry and orientations}
\label{sec_2:AG-context}
 We will now specialize further and study \preAbObjsb in a category $\Stk$ of algebro-geometric objects. It is in this generality that we can define when a \preAbObjb is \emph{oriented}, which roughly says that the preorientation witnesses the \preAbObjb as 1-dimensional. This is the crucial condition to ensure that the equivariant cohomology theories that we associate to the preoriented pal-object in the next section behave well with restrictions and products; see \Cref{thm:orientation-in-terms-of-cohomology} and \Cref{prop:product-preservation-of-oriented-cohomology}.

We are in fact quite agnostic as to the precise category of algebro-geometric objects we work in. Our definitions are only sensitive to the notion of \emph{affine morphism} in $\Stk$ and the notion of quasi-coherent sheaves $\QCoh(\cX)$ on an object $\cX$ of $\Stk$.

\begin{examples}
In particular, the category $\Stk$ could be any of the following categories:

\begin{enumerate}
    \item The category $\CAlg(\Sp)^{\op}$ of affine schemes. In this case every morphism is affine.
    \item The category $\mathrm{SpDM}$ of nonconnective Deligne--Mumford stacks. A morphism $\cX\to \cY$ is affine if its pullback to any affine scheme is affine.
    \item\label{page:sheaves-on-a-site} The category $\Shv_{\mathrm{fpqc}}(\CAlg(\Sp)^{\op})$ of fpqc sheaves on commutative ring spectra, as defined in \cite{balderrama2025affinenessreconstructioncomplexperiodicgeometry}. See also \Cref{sec:stacks-on-large-site}. As in the previous example, a morphism is affine if it is representable by an affine scheme \citeDef{2.2.2.4}{balderrama2025affinenessreconstructioncomplexperiodicgeometry}.
\end{enumerate}
In each case, $\QCoh$ is the standard construction. For example, on fpqc sheaves it is defined to be the unique small-limit-preserving extension of the assignment $\Spec(R)\mapsto \Mod_R(\Sp)$; see \citeProp{2.1.2.2}{balderrama2025affinenessreconstructioncomplexperiodicgeometry} and \citeDef{3.1.2.2}{balderrama2025affinenessreconstructioncomplexperiodicgeometry}. For the other examples we may simply restrict along the functor of points. We note this agrees with Lurie's construction of quasi-coherent sheaves on a nonconnective Deligne--Mumford stack; see \citeDef{2.2.2.1}{SAG} and \citeEx{3.2.2.3}{balderrama2025affinenessreconstructioncomplexperiodicgeometry}.
\end{examples}
 
Of course, there are many variations on the examples above: one could instead consider spectral schemes, étale or Zariski sheaves; one could work relative to some base, etc. However, $\Stk$ could also be slightly more exotic, as in the following example.

\begin{example}\label{exm:1Aff}
    One could take $\Stk$ to be the category $\oAff\coloneqq \CAlg(\PrLst)^{\op}$ of \tdef{1-affine Gestalten}\footnote{This name is inspired by Scholze's winter 2025/26 lecture on \emph{Geometry and Higher Category Theory} \cite{ScholzeGestalten} As opposed to op.\ cit., our $1$-affine Gestalten are not assumed to be $\kappa$-compactly generated for a fixed regular cardinal $\kappa$.}. A morphism is affine if it corresponds to an affine morphism of $\CAlg(\PrLst)$, as in the following definition.
    
    \begin{definition}\label{defn:affine-morphism-of-2-rings}
	A morphism $f^*\colon \cC\to \cD$ in $\CAlg(\PrLst)$ is called \tdef{affine} if its right adjoint, which we always denote by $\mdef{f_*}\colon \cD\to \cC$, induces an equivalence
	\[
	\cD\isoo \Mod_{f_*\!\unit}(\cC). 
	\] 
\end{definition}
    The notion of quasi-coherent sheaves for this choice of $\Stk$ is simply the identity. In particular, we will see shortly that $\oAff$ is the terminal choice of $\Stk$.
\end{example}

The plan of this section is to first give our on precise assumptions on the category $\Stk$, then discuss a separation axiom for pal-objects in $\Stk$ and finally to motivate and give several equivalent definition of an orientation. 

\subsection{What is \texorpdfstring{$\Stk$}{Stk}?}
\label{sec:WhatisStk}

 In this subsection we make precise our assumptions on the category $\Stk$. To do so we first recall some additional properties of affine morphisms in $\oAff$. 

\begin{recollection}\label{rec:taking-modules-as-left-adjoint}
For any $\cE\in \CAlg(\PrLst)$, the functor
\[
\Mod_{-}(\cE)\colon \CAlg(\cE)\too \CAlg(\PrLst)_{\cE/}
\]
is fully faithful with essential image the \hyperref[defn:affine-morphism-of-2-rings]{affine} morphisms. Moreover, it admits a right adjoint given by
\begin{align}\label{eq:rel-global-section-2-ring}
\CAlg(\PrLst)_{\cE/} \too \CAlg(\cE), \qquad (f^*\colon  \cE\to \cX) \mapsto f_*\unit. 
\end{align}
For a proof of these facts, see \citeThm{4.8.5.11 and Cor. 4.8.5.21}{HA}.
\end{recollection}

We also recall a useful equivalent characterization of affine functors.

\begin{recollection}\label{rec:taking-modules-as-left-adjoint2}
 By \citeProp{5.29}{MNN17}, a symmetric monoidal left adjoint $f^*\colon\cC\to \cD$ in $\CAlg(\PrLst)$ is affine if and only if the right adjoint $f_*$ is
    \begin{enumerate}
        \item conservative,
        \item preserves small colimits,
        \item and the \tdef{projection formula} holds, i.e. the map 
	\[
	c\otimes f_*(d)\too f_*(f^*(c)\otimes d)
	\]
	is an equivalence for all $c\in \cC$ and $d\in \cD$.
    \end{enumerate}
\end{recollection}

Finally, we will often make use of the following proposition.

\begin{proposition}[{\citeProp{2.2.1.11}{balderrama2025affinenessreconstructioncomplexperiodicgeometry}}]\label{prop:affine-pullbacks}
	Consider a commutative diagram 
	\begin{equation}\label{diag:affine-pullback-on-QCoh}
		\begin{tikzcd}[cramped]
			\cC && \cD \\
			{\cC'} && {\cD'}
			\arrow["{g^*}", from=1-1, to=1-3]
			\arrow["{f^*}"', from=1-1, to=2-1]
			\arrow["{(f')^*}", from=1-3, to=2-3]
			\arrow["{(g')^*}", from=2-1, to=2-3]
	\end{tikzcd}
\end{equation}
	in $\CAlg(\PrLst)$, and suppose $f$ and $f'$ are \hyperref[defn:affine-morphism-of-2-rings]{affine}. Then the following are equivalent:
	\begin{enumerate}[label=\alph*)]
		\item The square (\ref{diag:affine-pullback-on-QCoh}) is a pushout in $\CAlg(\PrLst)$.
		\item The Beck-Chevalley transformation $ g^*f_*\Rightarrow (f')_*(g')^*$ obtained by passage to vertical right adjoints in the diagram (\ref{diag:affine-pullback-on-QCoh}) is an equivalence. 
		\item \label{item:BC-equivalence-at-unit} The evaluation of the Beck-Chevalley transformation above at the unit $g^*f_*\unit_{\cC'} \Rightarrow f'_*\unit_{\cD'}$ is an equivalence.
	\end{enumerate}
    Moreover, affine morphisms are stable under pushouts in $\CAlg(\PrLst)$ by \citeThm{4.8.4.6}{HA}.
\end{proposition}
\begin{convention}
\label{defn:geometric-context}
	We fix a (possibly very large) category $\Stk$ with finite limits together with a wide subcategory $\aff\subset \Stk$ of \tdef{affine morphisms} which is closed under pullbacks in $\Stk$. Finally, we fix a functor
    \[
    \bQ\colon \Stk^{\op}\to \CAlg(\PrLst), \quad \cX \mapsto \bQ(\cX)
    \] 
    satisfying the following properties:
    \begin{enumerate}[label=(\roman*)]
		\item\label{item:0-affine} For any affine morphism $f\colon\cY\to \cX$ in $\Stk$, the functor $f^*\colon \bQ(\cX)\to \bQ(\cY)$ is affine in the sense of \Cref{defn:affine-morphism-of-2-rings}.
		\item\label{item:affine-base-change} \textit{Affine Base Change:} Given a cartesian square 
		\begin{equation*}
			\begin{tikzcd}[cramped]
				W & Z \\
				X & Y
				\arrow["{f'}", from=1-1, to=1-2]
				\arrow["{g'}"', from=1-1, to=2-1]
				\arrow["{g}", from=1-2, to=2-2]
				\arrow["{f}", from=2-1, to=2-2]
		\end{tikzcd}\end{equation*}
		in $\Stk$ such that $f$ is affine, the square  
        \begin{equation*}\label{diag:affine-base-change-condition}\begin{tikzcd}[cramped]
			{\bQ(Y)} & {\bQ(Z)} \\
			{\bQ(X)} & {\bQ(W)}
			\arrow["{g^*}", from=1-1, to=1-2]
			\arrow["{f^*}", from=1-1, to=2-1]
			\arrow["{(f')^*}", from=1-2, to=2-2]
			\arrow["{(g')^*}", from=2-1, to=2-2]
		\end{tikzcd}
		\end{equation*}
        satisfies the equivalent conditions of \Cref{prop:affine-pullbacks}.
	\end{enumerate}
\end{convention}

\begin{remark}\label{rmk:bQ_lim_preserving}
In examples the functor $\bQ$ is always a functor taking quasi-coherent sheaves on the stack. We note that, passing to opposites, $\bQ$ can equivalently be viewed as a functor
\[
\bQ\colon \Stk\to \oAff.
\]
From this perspective, properties \ref{item:0-affine} and \ref{item:affine-base-change} above simply say that $\bQ$ preserves affine maps and pullback squares in which one set of parallel arrows is affine. This makes it clear that $\oAff$ is the terminal choice for $\Stk$.
\end{remark}

\begin{remark}
All of the examples recalled at the beginning of the section satisfy the conventions. Indeed, fpqc-sheaves on commutative ring spectra satisfy the even stronger assumption of \Cref{conv:affine-context} by \Cref{lem:exmp-of-affine-fact}. The same assertion holds for étale sheaves. These properties then restrict along the functor of points \Cref{thm:embedding-of-DM-stacks} to nonconnective Deligne-Mumford stacks and, similarly, to affine schemes.
\end{remark}

\subsection{Semi-separated \preAbObjs}

We will now provide an affineness condition on a \preAbObjb in $\Stk$ which ensures that it remains a \preAbObjb when pushed to $\oAff$ via $\bQ$.

\begin{definition}\label{defn:semi-separated}
	A \hyperref[defn:preAb-object]{\preAbObj} $C\in \preAb{\Stk}$ is called \tdef{semi-separated} if the \enquote{diagonal} $C(\nabla)\colon C(\Z)\to C(\Z\oplus \Z)$ is an affine morphism. We define $\preAb{\Stk}_{\sep}$ to be the full subcategory of $\preAb{\Stk}$ spanned by the semi-separated \preAbObjs.
\end{definition}

\begin{remark}
We recall that a stack $X$ is often called semi-separated if it has affine diagonal \cite[\S3.1]{GeometricStacks2015}. Therefore when $C$ is an actual abelian group object in $\Stk$, the pal-object $C$ is semi-separated if and only if $C(\Z)$ is a semi-separated stack. We emphasize that this is in practice a very mild condition on $C$.
\end{remark}

\begin{lemma}\label{cor:marked-diagonal}
	Consider $C\in \preAb{\Stk}$ and denote by $C_{\tors}$ its torsion extension. Then, the following are equivalent:
	\begin{enumerate}[label=\alph*)]
		\item \label{item:marked-diagonal} $C$ is semi-separated.
		\item\label{item:marked-codim-1-some} There exists a split surjection $f\colon T\to T'$ with $\ker(f)\cong \Z$ such that $C_{\tors}(f)$ is affine.
		\item\label{item:marked-codim-1} The functor $C_{\tors}\colon \Ab_{\fg}^{\op}\to \Stk$ sends every surjection with kernel $\Z$ to an affine morphism.
        \item\label{item:marked-free-kernel} $C_{\tors}$ sends every surjection $f\colon T\to A$ with free kernel to an affine morphism in $\Stk$.
        \item\label{item:marked-identity} The identity section $e\colon C(0)\to C(\Z)$ is affine.
		\item\label{item:marked-prolonged-identity} For any $d\in \N$, $C$ sends $\Z^d\to 0$ to an affine morphism in $\Stk$.
	\end{enumerate}
	Moreover, if the collection of affine morphisms is left cancellative, meaning that ${g}\circ{f}, g\in \aff$ implies that $f\in \aff$, then all of the above conditions are equivalent to the following:
	\begin{enumerate}[resume*]
		\item\label{item:marked-any-surjection} The functor $C_{\tors}\colon \Ab_{\fg}^{\op}\to \Stk$ sends every surjection $f\colon D\to A$ to an affine morphism. 
	\end{enumerate} 
\end{lemma}
\begin{proof}
	The morphism $\nabla \colon \Z\oplus \Z\to \Z$ is a split surjection with kernel $\Z$, so that \ref{item:marked-diagonal} implies  \ref{item:marked-codim-1-some}.
	We show \ref{item:marked-codim-1-some} implies \ref{item:marked-identity} by choosing a retraction $r\colon T\to \ker(f)$ of the inclusion $\ker(f)\into T$. Observe that the following diagram consists of pullback squares
	\[\begin{tikzcd}[cramped]
		{C(0)} && {C_{\tors}(\ker(f))} \\
		{C_{\tors}(T')} && {C_{\tors}(T)} \\
		{C(0)} && {C_{\tors}(\ker(f)).}
		\arrow["e", from=1-1, to=1-3]
		\arrow[from=1-1, to=2-1]
		\arrow["{r}", from=1-3, to=2-3]
		\arrow["{f}", from=2-1, to=2-3]
		\arrow[from=2-1, to=3-1]
		\arrow[from=2-3, to=3-3]
		\arrow["e", from=3-1, to=3-3]
	\end{tikzcd}\]
	Since affine morphisms are closed under pullback, considering the upper pullback square shows the implication. On the other hand, considering the lower pullback square shows that \ref{item:marked-identity} implies \ref{item:marked-codim-1}. Because affine morphisms compose, \ref{item:marked-codim-1} implies \ref{item:marked-prolonged-identity}. By \Cref{lem:surj-pullback}, the functor $C_{\tors}$ sends the fiber square defining the kernel of any surjection $f$ to a cartesian square in $\Stk$. Once again, since affine morphisms are closed under pullbacks, \ref{item:marked-prolonged-identity} implies \ref{item:marked-free-kernel}.
	
	For a general surjection $f\colon D\to A$ in $\Ab_{\fg}$, we choose a surjection $g\colon T\to D$ with $T\in \LatZ$. Then, $\fib(g)$ and $\fib(f\circ g)$ are subgroups of $T$, hence free abelian. Consequently, if \ref{item:marked-free-kernel} holds, then $C_{\tors}(g)$ and $C_{\tors}(f\circ g)=C_{\tors}(g)\circ C_{\tors}(f)$ are affine. Therefore, if affine morphisms are left cancellative, \ref{item:marked-any-surjection} holds. Finally, \ref{item:marked-diagonal} is a special case of either \ref{item:marked-free-kernel} or \ref{item:marked-any-surjection}.
\end{proof}

We now show that semi-separated \preAbObjsb are preserved by applying quasi-coherent sheaves.

\begin{proposition}\label{prop:pushing-pre-Ab-object-to-2-rings}
	Let $C\in \preAb{\Stk}_{\sep}$ be a \hyperref[defn:semi-separated]{semi-separated} \hyperref[defn:preAb-object]{\preAbObj} in stacks. Then $\bQ(C)$ is again a semi-separated \preAbObjb in $\oAff$. Similarly, applying $\bQ$ induces a functor 
	\[
		\bQ\colon \preAb{\Stk}_{\sep}^{\preor}\to \preAb{\oAff}_{\sep}^{\preor}
	\]
	on the full subcategories of \hyperref[thm:preorientation-of-preAbObj-is-lift-to-Glo]{preoriented} \hyperref[defn:preAb-object]{\preAbObjs} that are \hyperref[defn:semi-separated]{semi-separated}.
\end{proposition}
\begin{proof}
	As observed in \cref{rmk:bQ_lim_preserving}, $\bQ$ preserves pullback squares such that one of the legs is affine. Therefore, it suffices to observe that by \Cref{cor:marked-diagonal}, $C$ sends split cofiber sequences to cartesian diagrams with two opposite legs affine. These are then preserved by $\bQ$, proving that $\bQ C(-)$ is again a \preAbObj. That it is again semi-separated is obvious.
\end{proof}

\subsection{Orientations of \preAbObjsb}
We will now define when a semi-separated preoriented \preAbObjb in $\Stk$ is \emph{oriented}, generalizing Lurie's definition for preoriented elliptic curves. We begin as usual with an informal discussion.

\subsubsection*{Informal discussion of orientation} As previously mentioned, if a semi-separated \preAbObjb in stacks $C$ is sufficiently smooth and $C(0)=\Spec(R)$ for an even periodic $\bE_{\infty}$-ring $R$, then a preorientation of $C$ is equivalent to a map 
\[
\sigma\colon \Spf(R^{\Bclas{\bT}})\too C
\]
from the Quillen formal group of $R$ to $C$. This map factors through $\widehat{C}$, the completion of $C$ at the identity section. We will say that $\sigma\colon \Spf(R^{\Bclas{\bT}})\too \widehat{C}$ is an \emph{orientation} if it an equivalence. Therefore in the presence of an orientation we are justified in viewing $C$ as a \emph{decompletion} of $\Spf(R^{\Bclas{\bT}})$.

From the perspective of equivariant cohomology theories, we will later identify the global sections 
\[
    \Gamma(\sigma)\colon \Gamma(C)\too R^{\Bclas{\bT}}
\]
of $\sigma$ with the Atiyah--Segal comparison map from the genuine equivariant theory associated to $C$ to the Borel theory on $R$ (\Cref{thm:genuine-global-sections-of-formal-group}), evaluated on $\bT$-fixed points. 

Therefore $\sigma$ is an orientation if and only if the Atiyah-Segal completion theorem holds in the genuine equivariant cohomology theory associated to $C$. 

We in fact afford ourselves one more simplification. Note that if $\sigma\colon \Spf(R^{\Bclas{\bT}})\to C$ induces an equivalence upon completing at the identity section, then it certainly induces an equivalence after taking derived self-intersections\footnote{The derived self-intersection of a closed immersion of spectral schemes is computed as the pullback along itself. We use that $S^1 \iso \pt \times_{\Bclas{\bT}} \pt$.} of the identity section
\[
      S^1\otimes C(0)  \isoo C(0)\times_{C(\Z)}C(0).
\]
We will prove that under suitable smoothness conditions the converse also holds in \Cref{prop:elliptic-curve-oriented-iff-completion}. Interestingly, in the special case where $\Stk$ is $\oAff$, we will show in \Cref{sub:orientation-in-terms-of-completion} that the converse always holds. We are therefore justified to use this self-intersection formula as our definition of orientation below.

\subsubsection*{Definition of orientation}
We will first give a definition of orientation for \preAbObjsb in $\oAff$. We will then use \Cref{prop:pushing-pre-Ab-object-to-2-rings} to inherit a definition for semi-separated \preAbObjsb in $\Stk$.

\begin{definition}\label{defn:orientation-of-pre-Ab-Obj-in-1Aff}
     Let $C\in \preAb{\oAff}_{\sep}^{\preor}$ be a \hyperref[defn:semi-separated]{semi-separated} \hyperref[defn:preAb-object]{\preAbObj} in $\oAff$ together with a \hyperref[defn:preorientation-of-pre-Ab-Object]{preorientation} $\sigma\colon \Bclas{\bT}\otimes C(0) \too C$. Consider the composite
	\begin{align}\label{eq:constr-j-sigma}
		\mdef{j_{\sigma}}\colon\; S^1\otimes C(0) \too  C(0)\times_{\left(\Bclas{\bT}\otimes C(0)\right)} C(0) \too[\sigma] C(0)\times_{C(\Z)} C(0)
	\end{align}
    given by the canonical limit interchange map followed by the preorientation $\sigma$. We say that $\sigma$ is an \tdef{orientation} if the induced map 
    \begin{equation}\label{eq:orientation_def_one}
    \unit_{C(0)\times_{C(\Z)} C(0)} \to (j_\sigma)_*\unit_{S^1\otimes C(0)}
    \end{equation}
    is an equivalence.
\end{definition}

Let us immediately generalize this to \preAbObjsb in stacks. 

\begin{definition}\label{defn:orientation-of-pre-Ab-Obj}
    Let $\sigma$ be a \hyperref[defn:preorientation-of-pre-Ab-Object]{preorientation} of a \hyperref[defn:semi-separated]{semi-separated} \hyperref[defn:preAb-object]{\preAbObj} $C$ in $\Stk$. Then $\sigma$ is an \tdef{orientation} if the pushforward of $\sigma$ is an orientation of $\bQ(C) \in \preAb{\oAff}$.
\end{definition}

\begin{remark}
We will abuse notation slightly by not distinguishing the preorientation $\sigma$ of $C$ and the induced preorientation of $\bQ(C)$.
\end{remark}

Our definition of orientation serves us well for proving general theorems about oriented \preAbObjs. However, there are various equivalent characterizations of orientations which are more evocative, and sometimes useful. They also explain how our definition agrees with the notion of orientation for preoriented abelian group objects in $\Stk$ due to Lurie. 

To give these equivalent characterizations, we consider the following diagram in $\oAff$ induced by a preorientation $\sigma$ of $C\in \preAb{\oAff}_{\sep}$:
\begin{equation}\label{diag:Beck-Chevalley-pasting}\begin{tikzcd}[cramped]
	{S^1\otimes C(0)} && {C(0)\times_{C(\Z)}C(0)} && {C(0)} \\
	{C(0)} && {C(0)} && {C(\Z)}
	\arrow["{j_\sigma}", from=1-1, to=1-3]
	\arrow["{r_1}", curve={height=-30pt}, from=1-1, to=1-5]
	\arrow["{r_2}"', from=1-1, to=2-1]
	\arrow["{\pi_1}", from=1-3, to=1-5]
	\arrow["{\pi_2}"', from=1-3, to=2-3]
	\arrow["e", from=1-5, to=2-5]
	\arrow["\id", from=2-1, to=2-3]
	\arrow["e", from=2-3, to=2-5] 
\end{tikzcd} \end{equation}
with $r_1=r_2$ induced by $S^1\to \pt$. 
\begin{notation}\label{glossary:G029b}
    Consider the Beck-Chevalley transformation $e^*e_* \Rightarrow (r_1)_*(r_2)^*$ of the outer rectangle of (\ref{diag:Beck-Chevalley-pasting}). We identify the composite functor $(r_1)_*(r_2)^*= (-)^{S^1}$ with the constant limit indexed by $S^1\in \Spc$. Evaluating this natural transformation at the monoidal unit $\unit_{C(0)}\in C(0)$ yields the morphism
	\begin{align}\label{eq:defn-j-sigma-beck-chevalley}
	   	\mdef{\tj_{\sigma}}\colon e^*e_*\unit \too \unit^{S^1}\qin \CAlg(C(0)), 
	\end{align}
    of interest.
\end{notation}
\begin{lemma}\label{lem:orientation-BC}
    A preorientation $\sigma$ of $C\in \preAb{\oAff}_{\sep}$ is an orientation if and only if the map $\tj_{\sigma}$ is an equivalence in $C(0)$.
\end{lemma}
\begin{proof}
    To begin we observe that the Beck-Chevalley transformation $(\pi_2)^*(\id)_*\Rightarrow (j_{\sigma})_* r_2^*$ of the left square in (\ref{diag:Beck-Chevalley-pasting}) evaluates at the unit of $C(0)$ to the morphism (\ref{eq:orientation_def_one}). 
    
    Since $C$ is semi-separated, the identity section $e\colon C(0)\to C(\Z)$ is affine. Therefore, by \cref{rec:taking-modules-as-left-adjoint2}, $(\pi_1)_*$ is conservative and the Beck-Chevalley transformation $e^*e_*\Rightarrow (\pi_1)_*(\pi_2)^*$ of the right square in (\ref{diag:Beck-Chevalley-pasting}) is an equivalence. Therefore the result follows from the pasting law for Beck-Chevalley transformations \citeCor{2.2.6(2)}{ambi_in_chromatic}.
\end{proof}

\begin{definition}\label{def:aug_and_bott}
Let $C$ be a preoriented semi-separated \preAbObjb in $\Stk$. We define 
\begin{enumerate}
    \item the \tdef{augmentation ideal} of $C$ to be 
    \[
    \mdef{\cO(-e)} := \fib(\unit_{C(\Z)}\too e_* \unit_{C(0)}) \in \bQ(C(\Z))
    \]
    \item the \tdef{dualizing line} of $C$ to be $\mdef{\omega_C}:=e^*\cO(-e)$. 
    \item Consider the commutative square of $\bE_{\infty}$-algebras
    \[\begin{tikzcd}[cramped]
	{e^*\unit_{C(\Z)}} && {\unit} \\
	{e^*e_*\unit} && {\unit^{S^1}}
	\arrow["\simeq", from=1-1, to=1-3]
	\arrow[from=1-1, to=2-1]
	\arrow[from=1-3, to=2-3]
	\arrow["{\tj_{\sigma}}"', from=2-1, to=2-3]
\end{tikzcd}\]
in $\bQ(C(0))$ (the square commutes because $\unit$ is the initial $\bE_{\infty}$-algebra). We call the morphism obtained by passing to vertical fibers in $\bQ(C(0))$ the \tdef{Bott map}
\begin{align}\label{eq:defn-Bott-map}
\mdef{\beta_{\sigma}}\colon \omega_C \too \Sigma^{-2}\unit \qin \bQ(C(0)).
\end{align}
\end{enumerate}
\end{definition}

This allows us to reformulate the previous result. 

\begin{proposition}\label{lem:orientation-in-AG-context}
	In the situation of \Cref{defn:orientation-of-pre-Ab-Obj}, the following are equivalent:
	\begin{enumerate}
        \item $\sigma$ is an orientation.
        \item The map $\tj_{\sigma}\colon e^*e_*\unit \to \unit^{S^1}$ from \Cref{eq:defn-j-sigma-beck-chevalley} is an equivalence in $\bQ(C(0))$.
		\item \label{item:bott-map-is-equivalence} The Bott map $\beta_\sigma\colon \omega_C\to \Sigma^{-2}\unit$ from \cref{eq:defn-Bott-map} is an equivalence in $\bQ(C(0)).$
	\end{enumerate}
\end{proposition}

\begin{proof}
The equivalence of (1) and (2) is \Cref{lem:orientation-BC}, while the equivalence of (2) and (3) is by definition.
\end{proof}

\begin{remark}
\Cref{def:aug_and_bott} follows the notation of Lurie, see \citeDef{4.2.1}{ell2} and \citeConstr{4.3.7}{ell2}. 

In the case that $C$ is a classical 1-dimensional formal group $C$ over an ordinary commutative ring $R$, the dualizing line of $C$ lies in $\Mod_R^{\heart}$ and can be identified with the cotangent space $T_{C,e}^*$ of $C$ at the identity section, cf. \citeEx{4.2.3}{ell2}.

We note that Lurie defines a spectral formal group oriented if an analogous Bott map is an equivalence \citeDef{4.3.9}{ell2}. We will prove that his Bott map is homotopic to ours in \Cref{lem:bott-map-agrees-with-Luries-def}, and so both notions of orientation agree. 

We also relate orientation to local complex-orientibility of $C(0)$ in \Cref{rem:complex-orientability-of-the-base}.
\end{remark}

\section{From \preAbObjsb to equivariant cohomology theories}
\label{sec_3:Families_of_Cohomology_Theories}
Fix a nice category $\Stk$ of stacks. Generalizing equivariant elliptic cohomology, we construct in this section for every preoriented semi-separated pal-object $C$ a coherent family of equivariant cohomology theories. To be more precise, let $\An_A$ denote for a compact Lie group $A$ the category obtained by inverting $A$-equivariant homotopy equivalences in $A$-CW-complexes, and let $\An_A^{\omega}$ the subcategory of compact objects. We will construct in \Cref{subsec:intuition_for_fam_coh_of_coeff} a \emph{family of cohomology theories}
\[
    \bH_A(-,C)\colon \Spc_A^\omega \to \Stk_{/C(\PDual{A})},
\]
one for each compact abelian Lie group $A$, together with coherent \emph{change-of-group transformations}. As one might imagine, $\bH_A(-,C)$ is constructed via a left Kan extension from the values on the orbits $A/H$ for closed subgroups $H\subset A$. Since, however, general colimits are hard to control in $\Stk$, we will take this left Kan extension in a subcategory $\aff_{/C(\PDual{A})}$ of affines.\footnote{This is inspired by parts of \cite{GM1} and \cite{GLP}.} This requires us to restrict to a category $\Stk$ with a well-behaved notion of affine morphisms, as made precise in \Cref{sec:affine-factorization}. 

We will show in \Cref{thm:orientation-in-terms-of-cohomology} that our preoriented pal-object $C$ is \emph{oriented} if and only if the change-of-group transformations along morphisms $\alpha\colon H \to T$ are \emph{equivalences} for $T$ a torus. Since this is one of the axioms put forward by Ginzburg--Kapranov--Vasserot \cite{GKV} in their axiomatization of equivariant elliptic cohomology, we will call this the \emph{GKV-axiom}. 

At the end of the section, we show that $\bH_A(-,-)$ is natural in monic morphisms of oriented pal-objects and that this induces an adjunction between oriented pal-objects and families of equivariant cohomology theories; see \Cref{cor:pal-stacks-Fam-Coh-adjunction}. 


\subsection{Affine factorization}\label{sec:affine-factorization}

As we will see, constructing equivariant elliptic cohomology requires the existence of \enquote{affine factorizations} in $\Stk$. By this we mean that any morphism of stacks $f\colon X\to Y$ should factor in an essentially unique way as
\[
    X\to \Spec_Y(f_*\unit_X) \to Y.
\]
Typically $\Spec_Y(f_*\unit_X)$ is referred to as a \emph{relative spectrum construction}. Clearly not every choice of a category of stacks $(\Stk,\aff,\bQ)$ as in \Cref{defn:geometric-context} admits affine factorizations. However, as we will see in a second, the following examples do:
\begin{enumerate}
    \item Stacks on $\bE_{\infty}$-rings in the sense of \cite{balderrama2025affinenessreconstructioncomplexperiodicgeometry}.
    \item The terminal choice $\oAff$.  
\end{enumerate}

Therefore, in this section, we restrict our choice of stacks to the those which satisfy the convention below, which imply the existence of affine factorization.
\begin{convention}\label{conv:affine-context}
    We fix a category $\Stk$ of \tdef{stacks} with finite limits and small colimits together with a wide subcategory $\aff \, \subseteq \, \Stk$ of \tdef{affine morphisms} which is closed under pullbacks in $\Stk$. Finally, we fix a functor 
    \[
        \bQ\colon \Stk^{\op}\to \CAlg(\PrLst), \quad \cX\mapsto \bQ(\cX)
    \]
    satisfying the properties (i) and (ii) of \Cref{defn:geometric-context} and the following two additional properties for any stack $\cX\in \Stk$.
    \begin{enumerate}[label=(\roman*),series=convAffineCtx]
        \item\label{item:affine-vs-CAlg} The functor 
        $$(\Stk_{/\cX})^{\op} \too \CAlg(\bQ(\cX)),\quad  (f\colon\cE\to \cX)\mapsto  f_* \unit_{\cE}$$
        restricts to an equivalence $(\aff_{/\cX})^{\op} \iso \CAlg(\bQ(\cX))$. 
    \end{enumerate}
    Let us denote the inverse equivalence by 
        $$\mdef{\Spec_{\cX}(-)}\colon \CAlg(\bQ(\cX))^{\op}\too \aff_{/\cX}.$$
    \begin{enumerate}[resume*=convAffineCtx]
        \item\label{item:affine-reflection} The forgetful functor $\aff_{/\cX}\to \Stk_{/\cX}$ is a fully faithful right adjoint to the composite functor
        \[
            \Stk_{/\cX} \to \aff_{/\cX}, \quad (f\colon \cE\to \cX)\mapsto  \Spec_{\cX}(f_*\unit_{\cE}).
        \]
    \end{enumerate}
\end{convention}

\begin{remark}
As we will explain later, our constructions are even independent of the choice of stacks satisfying the convention above, and so one may always push to the terminal choice $\oAff$ to define equivariant elliptic cohomology. This is true even if the \preAbObjb $C$ of interest is defined in a category of stacks which does not admit affine factorization.


\end{remark}
\begin{lemma}\label{lem:exmp-of-affine-fact}
    The following choices of a category of stacks satisfy \Cref{conv:affine-context}. 
    \begin{enumerate}[label=(\alph*)]
        \item\label{item:fpqc-sheaves-conv}  The category of fpqc (étale, or Zariski) sheaves on $\bE_{\infty}$-rings in the sense of \cite{balderrama2025affinenessreconstructioncomplexperiodicgeometry}.
        \item\label{tautological-qcoh-context-is-example} Generalizing \ref{item:fpqc-sheaves-conv}, stacks on the tautological quasi-coherent sheaf context (\Cref{defn:qcoh-context}, \ref{defn:qcoh-in-a-qcoh-context}) associated to any stable presentably symmetric monoidal category $\cC$ together with a Grothendieck pretopology on $\CAlg(\cC)^{\op}$ for which $R\mapsto \Mod_R(\cC)$ satisfies descent. 
        \item The category $\oAff=\CAlg(\PrLst)^{\op}$ with $\bQ=\id$ from \Cref{exm:1Aff}.
\end{enumerate}
\end{lemma}
\begin{proof}
    \Cref{tautological-qcoh-context-is-example}, and therefore \ref{item:fpqc-sheaves-conv} as well, is precisely \Cref{prop:stacks-are-affine-ctxt}. In the case of $\Stk=\oAff$, Property \ref{item:affine-vs-CAlg} and the adjunction in \ref{item:affine-reflection} are contained in \Cref{rec:taking-modules-as-left-adjoint}. Therefore it remains to be seen that the forgetful functor $\aff_{/\cE}\to \oAff_{/\cE}$ is fully faithful, i.e. that affine morphisms in $\CAlg(\PrLst)$ are right cancellative. 
    
    We need to check that for $\cE\in \CAlg(\PrLst)$ and a morphism $A\to B$ in $\CAlg(\cE)$ the base-change functor $B\otimes_A -\colon \Mod_A(\cE)\to \Mod_B(\cE)$ is affine. The unital, lax-symmetric monoidal functor 
	\[
	\Mod_B(\cE)\too \Mod_B(\Mod_A(\cE)) 
	\] 
	induced by $\fgt\colon \Mod_B(\cE)\to \Mod_A(\cE)$ is an equivalence by \citeCor{3.4.1.9}{HA}, i.e. the functor $B\otimes_A(-)$, viewed as a morphism in $\CAlg(\PrLst)$, is affine.
\end{proof}

As mentioned, the main technical advantage of \Cref{conv:affine-context} is the following.
\begin{proposition}\label{prop:factorization-system-in-affine-ctxt}
    The affine morphisms define the right class of an (orthogonal) factorization system on $\Stk$ in the sense of \Cref{defn:orthogonal-factorization-system}. A morphism $f\colon\cE\to \cX$ lies in the associated left class if and only if the map $\unit_{\cX}\to f_*\unit_{\cE}$ is an equivalence in $\bQ(\cX)$.
\end{proposition}
\begin{proof}
    In \Cref{lem:local-to-global-factorization-system} we prove a general recognition principle for the right class of a factorization system. The conditions are satisfied here by \Cref{defn:geometric-context}.\ref{item:0-affine} and \Cref{conv:affine-context}.\ref{item:affine-reflection}. The second assertion follows from  \Cref{lem:local-to-global-factorization-system}.\ref{item:identification-of-left-orthogonal} because the functor $\aff_{/\cX} \to \bQ(\cX)^{\op}$ given by $f\mapsto f_*\unit_{\cE}$ is conservative. 
\end{proof}
We finish this section by recording the following useful property of affine maps of stacks.
\begin{lemma}\label{lem:pullback-of-affines-preserves-finite-colimits}
    In the situation of \Cref{conv:affine-context}, for any morphism of stacks $f\colon \cE\to \cX$, the pullback functor $f^*\colon\aff_{/\cX}\to \aff_{/\cE}$ preserves finite colimits.
\end{lemma}
\begin{proof}
    By \Cref{conv:affine-context}.\ref{item:affine-vs-CAlg} it suffices to show that the functor 
    $$f^*\colon \CAlg(\bQ(\cX))^{\op} \too \CAlg(\bQ(\cE))^{\op}$$
    preserves finite colimits. As limits in $\CAlg(\bQ(\cX))$ are computed on underlying objects, we are asking whether $f^*\colon\bQ(\cX)\to \bQ(\cE)$ preserves finite limits. This is true because $f^*$ is a left adjoint between \emph{stable} categories.
\end{proof}

\subsection{Recollections on globally equivariant homotopy theory}\label{rec:on-equivariant}
As a second prerequisite we briefly give some additional recollections on global and equivariant homotopy theory. 
Recall from \cite[Section~2]{GM1} that the \tdef{global orbit category} $\Glo$ is the full subcategory of $\Stk_{\infty}$, the category of topological stacks ``modulo homotopy equivalence", spanned by the orbit stacks $\Bgl{G}=[\pt/G]$ of compact Lie groups $G$ \citeDef{2.7}{GM1}. Its mapping anima are the homotopy orbits
\[
\Map_{\Glo}(\Bgl{H},\Bgl{G})\simeq\Hom(H,G)_{hG}
\]
of the conjugation action of $G$ on the space of continuous homomorphisms. By \citeRem{2.14}{GM1}, the category $\Glo_{\ast/}$ of pointed orbit stacks is equivalent to the category $\CptLie$ of compact Lie groups, so forgetting the base point yields a functor
\[
	\Bgl{-}\colon \CptLie\to\Glo
\]
which, as the notation suggests, sends $G$ to $\Bgl{G}$.

\begin{definition}\label{defn:global-family}
A \tdef{global family} is a full subcategory $\cF$ of the category of compact Lie groups closed under subgroups. We write $\mdef{\Glo_{\cF}}\subseteq \Glo$ for the full subcategory of the global orbit category spanned by $\Bgl{G}$ with $G\in \cF$. We define $\mdef{\SpcglF}\coloneqq \cP(\Glo_{\cF})$ to be the category of $\mdef{\cF}$\tdef{-global anima}.
\end{definition}

We highlight that the results of this article only concern \emph{abelian} compact Lie groups, in which case the category $\Glo_{\cF}$ simplifies considerably:
\begin{remark}[The abelian case]\label{rem:Glo-abelian-case}
	Readers who are only interested in abelian groups can avoid topological stacks altogether. If $\cF$ consists of abelian compact Lie groups, the functor $\Map_{\Glo}(\Bgl{1},-)$, which sends $\Bgl{A}$ to the classifying space $\Bclas{A}$, identifies $\Glo_{\cF}$ with the full subcategory of $\An$ spanned by the classifying spaces of the groups in $\cF$ \citeProp{2.12}{GM1}. This reflects the fact that an abelian group acts trivially on itself by conjugation, so that both $\Map_{\Glo}(\Bgl{H},\Bgl{G})$ and $\Map_{\An}(\Bclas{H},\Bclas{G})$ are equivalent to $\Hom(H,G)\times\Bclas{G}$, cf. \cite{Rezk1truncated}. In particular, for $\cF=\Ab$ we recover the category $\Gloab\subseteq\An$ used in \Cref{subsection:torsion-points}, and $\Spcglab=\cP(\Gloab)$. Everything in this section may be read with this more elementary definition.
\end{remark}
\begin{remark}\label{rem:models-of-global-anima}
	The category $\Spcgl$ of global anima admits several descriptions in the literature, all of which are known to be equivalent. It was originally introduced by Gepner and Henriques as the homotopy theory of orbispaces \cite{GH}, while Schwede developed global homotopy theory using orthogonal spaces up to global equivalence \cite{schwede2018global}; the two approaches are compared in \cite{KorOrbi,SchwedeOrbi}. More recently, $\Spcgl$ has been described as a partially lax limit of the categories $\Spc_G$ of $G$-anima over $\Glo^{\op}$ \cite{LNP}. The stable analog of this result will be crucial for our results. In another direction, $\Spcgl$ has been shown to be equivalent to the category of homotopy-invariant sheaves on separated stacks on smooth manifolds \cite{clough2026globalspaceshomotopytheory}, suggesting again that $\Spcgl$ is something akin to the category of ``stacks modulo homotopy".
\end{remark}

Crucially for our purposes, the relationship between equivariant and global homotopy theory is governed by a factorization system on $\Glo$.

\begin{definition}\label{def:faithful-map-in-Glo}
We say a morphism $f\colon \Bgl{G}\to \Bgl{H}$ is \emph{faithful} if $f$ is equivalent to $\Bgl{\alpha}$ for an injective group homomorphism $\alpha\colon G\to H$. We define $\Orb\subset \Glo$ to be the wide subcategory spanned by faithful maps. Analogously we also define $\Orb_{\cF}\subset \Glo_{\cF}$.
\end{definition}
\begin{theorem}\label{thm:fact-symstem-on-Glo}
$\Orb_{\cF}\subset \Glo_{\cF}$ is the right class of an orthogonal factorization system on $\Glo_{\cF}$ in the sense of \Cref{defn:orthogonal-factorization-system}. A map is in the associated left class if and only if it is homotopic to $\Bgl{\alpha}$, where $\alpha$ is a surjective map of compact Lie groups. Moreover, for all $G\in \cF$, the slice category ${\Orb_{\cF}}_{/\Bgl{G}}$ is equivalent to $\Orb_G$, the \emph{orbit category} of $G$.
\end{theorem}

\begin{proof}
When $\cF$ is the family of all compact Lie groups, this combines \citeLem{6.12, Proposition 6.13}{LNP}. For any other family, the characterization of both classes easily shows that the orthogonal factorization system restricts to $\Glo_{\cF}$, and that $(\Orb_{\cF})_{/\Bgl{G}} \simeq \Orb_G$.
\end{proof}


We now recall the following classical theorem.

\begin{theorem}[Elmendorf's Theorem]
    Let $G\in \cF$. Then the inclusion $\Orb_G\subseteq \Spc_G$ extends along the Yoneda embedding to an equivalence of categories $\cP(\Orb_G)\simeq \Spc_G$ exhibiting $G$-\spacesb as a presheaf $\infty$-topos.
\end{theorem}

In particular, we may extend the forgetful functor $\Orb_G\to \Glo_{\cF}$ by colimits to obtain the global orbit functor \begin{align}
    \mdef{(-)_{\sslash G}}\colon \Spc_G\to \SpcglF. \label{eq:global-orbit-functor}
\end{align}
By construction, $\pt_{\sslash G}\simeq \Bgl{G}\in \Glo_{\cF}$ lies in the Yoneda image.
\begin{notation}\label{not:Spc-bullet}
	We write
	\[
		\mdef{\Spc_{\bullet}}\colon \Glo_{\cF}^{\op}\too \Catl, \qquad \Bgl{G}\mapsto \cP\bigl((\Orb_{\cF})_{/\Bgl{G}}\bigr)\simeq \Spc_G
	\]
	for the functor that sends $\Bgl{G}$ to the category of $G$-anima; the equivalence combines $$(\Orb_{\cF})_{/\Bgl{G}}\simeq\Orb_G \text{ with Elmendorf's theorem.}$$ For a homomorphism $\alpha\colon G\to K$ in $\cF$, we denote the induced functor by $\alpha^*\colon\Spc_K\to\Spc_G$. Under Elmendorf's theorem, $\alpha^*$ is restriction of the action: it naturally sends a $K$-CW-complex $X$ to the same underlying topological space, regarded as a $G$-space via $\alpha$ \citeProp{6.16}{LNP}. We also write $\Spc^{\omega}_{\bullet}\subseteq\Spc_{\bullet}$ for the subfunctor of compact $G$-anima, which is the source of the family cohomology theories studied below.
\end{notation}
\begin{convention}
    To simplify notation, for a functor $\bm{C}_f\colon \Glo_{\cF}\to \Stk$ we will write $\bm{C}_f(G)$ for the image of $\Bgl{G}$.
\end{convention}
\subsection{Equivariant cohomology theories}\label{subsec:intuition_for_fam_coh_of_coeff}

Given these prerequisites we can give a description of what our construction achieves. Recall a $T$-equivariant cohomology theory is encoded by a finite limit preserving functor
\[
\bH_T(-)\colon
\Spc_T^{\omega,\op}\too\CAlg(\Sp).
\]
This can equivalently be encoded by a finite colimit and
terminal object preserving functor
\[
\Spc_T^\omega\too
\aff_{/\Spec(\bH_T(\pt))},
\qquad
X\longmapsto\Spec(\bH_T(X)).
\]
This turn of our heads emphasizes the value of $\bH_T(-)$ as \emph{geometric objects} over $\Spec(\bH_T(\pt))$, and suggests the following generalization. By a
\emph{$T$-equivariant cohomology theory} with coefficient stack
$\bm{C}(T)$, we mean a finite-colimit- and
terminal-object-preserving functor
\[
\bH_T\colon
\Spc_T^\omega\longrightarrow
\aff_{/\bm{C}(T)}.
\]
The stack $\bH_T(X)$ is an algebro-geometric refinement of its global
sections, which form the ring of $\bH_T$-cohomology classes on $X$. Informally, a family of equivariant cohomology theories consists of one
such theory for every compact abelian Lie group, together with coherent compatibility data for changing the equivariance group. More precisely:

\begin{definition}\label{def:intuitive_family_cohomology}
A \tdef{family cohomology theory} consists of a coefficient functor\footnote{The subscript $f$ in $\bm{C}_f$ is a place-holder allowing us to make \Cref{conv:coefficient_functor}, consistent with the case of $\bm{C}_{\tors}$. Also, $\bm{C}_f$ is a \textbf{C}oefficient \textbf{f}unctor.} $\bm{C}_f\colon \Gloab\to \Stk$ and a collection of equivariant cohomology theories
\[\left\{\bH_{A}(-,C)\colon \Spc_A^{\omega}\too \aff_{/\bm{C}_{f}(A)}\right\}_{\Bgl{A}\in \Gloab}\]
coherently equipped with change of group transformations 
$$Q_\alpha(X)\colon  \bH_{A}(\alpha^*X,C)\too \bH_{K}(X,C)\times_{\bm{C}_f(K)} \bm{C}_f(A)$$
for every morphism of compact abelian Lie groups $\alpha\colon A\to K$ and every compact $K$-space $X$. We do not consider all such pairs but impose properties:
\begin{enumerate}
    \item For every abelian compact Lie group $A$, the functor $\bH_A(-,C)$ preserves finite colimits and the terminal object 
    \[
        \bH_A(\pt, C)\overset{!}{=} \bm{C}_f(A).
    \]
    \item \textit{Induction axiom:} For every subgroup $H\subseteq A$ and compact $H$-space $X$, the cohomology of an induction $\Ind_H^A(X)$ is the pushforward of the cohomology of $X$. More formally, writing $\alpha\colon H\to A$ for the inclusion, the Beck-Chevalley transformation 
    \[
        T_{\alpha}(X)\colon \alpha_* \bH_H(X,C)\too \bH_A(\Ind_H^A(X),C) \qin \aff_{/\bm{C}_f(A)},
    \]
    of $Q_{\alpha}$ is an equivalence of functors $\Spc_H^{\omega}\to \aff_{/\bm{C}_f(A)}$.
\end{enumerate}
\end{definition}

\begin{remark}
Clearly the definition above is still informal since it does not make precise the exact coherences the $Q_\alpha$ are required to satisfy. See \cref{subsection:geometric-families-of-cohomology-theories} for a completely formal definition.
\end{remark}

\begin{example}\label{exmp:induction-axiom-at-orbit}
    Note that the induction axiom for $\Ind_{H}^A(\pt)=A/H$ requires that $$\bH_A(A/H,C)\overset{!}{=}\alpha_*\bH_H(\pt,C).$$ By terminal object preservation, the latter is $\alpha_*\bm{C}_f(H)$, i.e. we have a unique factorization
    $$ \bm{C}_f(\alpha)\colon\; \bm{C}_f(H)\too[\in \perpAff]  \bH_A(A/H,C) \too[\in \aff] \bm{C}_f(A).$$
\end{example}

The collection of family cohomology theories $(\bm{C}_f,\bH_{\bullet}(-,C))$ naturally assemble into a category:

\begin{definition}\label{def:Fam_Coh_Ab_intuitively}
    A morphism 
    \[
    \gamma \colon (\bm{D}_f,\bH_{\bullet}(-,D))\to(\bm{C}_f,\bH_{\bullet}(-,C))
    \] consists of a natural transformation $\gamma \colon \bm{C}_f\to \bm{D}_f$ of coefficient functors together with natural transformations filling the triangle 
    \begin{equation}\begin{tikzcd}[cramped]
    	& {\An^\omega_A} & \\
    	{\aff_{/\bm{D}_f(A)}} && {\aff_{/\bm{C}_f(A)},}
    	\arrow["{\bH_{A}(-,D)}"', from=1-2, to=2-1]
    	\arrow[""{name=0, anchor=center, inner sep=0}, "{\bH_{A}(-,C)}", from=1-2, to=2-3]
    	\arrow["{\gamma(A)^*}"', from=2-1, to=2-3]
    	\arrow[Rightarrow, from=0, to=2-1, shorten = 4mm]
    \end{tikzcd}\label{equation:morphisms-of-family-cohomology-theories}\end{equation}
    which are themselves natural in $\Bgl{A}\in \Gloab$, using the $Q_{\alpha}$. We make this precise 
    in \Cref{subsection:geometric-families-of-cohomology-theories} using the notion of oplax natural transformations, leading to a definition of $\mdef{\CohoAb}$.
\end{definition}

We note that there is a forgetful functor
    \[
        \CohoDAb \too \Fun(\Gloab, \Stk)^{\op}, \qquad (\bm{C}_f,\bH_{\bullet}(-,C))\mapsto \bm{C}_f.
    \]

\subsubsection{Constructing family cohomology theories from pals}\label{sec:informal-ell-cohomology}
Having introduced the notion of a family cohomology theory, our next goal is to construct such a family of equivariant cohomology theories starting from a preoriented \hyperref[defn:semi-separated]{semi-separated} \preAbObjb $C\colon \LatZ^{\op}\to \Stk$.

We begin by explaining how such a family is defined intuitively. Recall that $C$ admits a torsion extension
\[
C_{\tors}\colon \Ab_{\fg}^{\op}\to \Stk.
\]
Now let $A$ be a compact abelian Lie group. We wish to define the $A$-equivariant cohomology theory associated to $C$ to be a functor
\[
\bH_A(-,C)\colon \Spc_A^\omega \to \aff_{/C_{\tors}(\PDual{A})}, \quad
\]
which preserves finite colimits and sends every orbit $A/H\in \Orb_{A}$ to the affine map 
\[
C_{\tors}(\PDual{H}) \too C_{\tors}(\PDual{A})
\]
induced by the Pontryagin dual map $\PDual{A}\twoheadrightarrow \PDual{H} \in \Ab_{\fg}$ of the inclusion $H\into A$.

\begin{example}
    If $H=C_n \into \bT$ is the inclusion of the cyclic group with $n$ elements, the map $C_{\tors}(\Z/n)\to C(\Z)$ is precisely the inclusion of the $n$-torsion points of $C$.
\end{example}


To build the functor $\bH_{A}(-,C)$ formally we can proceed by the following steps:
\begin{enumerate}
    \item As shown previously in \Cref{thm:torsion-extension-Glo}, the preorientation of $C$ provides an extension $\bm{C}_{\tors}\colon \Gloab\to \Stk$ of $C_{\tors}$ along shifted Pontryagin duality $\Ab_{\fg}^{\op}\to \Gloab$.
    \[\begin{tikzcd}[cramped]
    	& \Gloab & \\
    	{\Ab_{\fg}^{\op}} && \Stk
    	\arrow["\bm{C}_{\tors}", dashed, from=1-2, to=2-3]
    	\arrow[from=2-1, to=1-2]
    	\arrow["{C_{\tors}}", from=2-1, to=2-3]
    \end{tikzcd}\]
    \item The left Kan extension $\Lan \bm{C}_{\tors}\colon \Spcglab\to \Stk$ restricts along the Yoneda embedding to $\bm{C}_{\tors}$ and the diagram 
    \[\begin{tikzcd}[cramped]
    	{\Orb_A} && \Gloab && \\
    	{\Spc_A} && \Spcglab && \Stk
    	\arrow[from=1-1, to=1-3]
    	\arrow[from=1-1, to=2-1]
    	\arrow[from=1-3, to=2-3]
    	\arrow["\bm{C}_{\tors}", from=1-3, to=2-5]
    	\arrow["{(-)_{\sslash A}}"', from=2-1, to=2-3]
    	\arrow["{\Lan \bm{C}_{\tors}}"', dashed, from=2-3, to=2-5]
    \end{tikzcd}\]
    induces a terminal-object-preserving functor $ \Spc_A \to \Stk_{/\bm{C}_{\tors}(A)}$.
    \item Currently the functor constructed fails to send finite global quotients to affine maps over $\bm{C}_{\tors}(A)$. We resolve this issue by reflecting into affine morphisms. The composite
    \[
        \mdef{\bH_A(-,C)}\colon \Spc_A\too[{\Lan \bm{C}_{\tors}}\circ{(-)_{\sslash A}}] \Stk_{/\bm{C}_{\tors}(A)}\too\aff_{/\bm{C}_{\tors}(A)}
    \]
    is the required functor, where the second functor is the left adjoint to the inclusion $\aff_{/\bm{C}_{\tors}(A)}\to\Stk_{/\bm{C}_{\tors}(A)}. $
\end{enumerate}

This family of cohomology theories $\{\bH_{A}(-,C): \Bgl{A}\in \Gloab\}$ is naturally equipped with change of group transformations. Indeed, for every map  $V\colon A\to K$ of compact abelian Lie groups and $X\in \Spc_K$, there is a natural comparison map
\begin{equation}
    Q_V(X)\colon  \bH_A(V^*X,C)\too \bH_K(X,C)\times_{\bm{C}_{\tors}(K)} \bm{C}_{\tors}(A) \label{eq:change-of-group-transformation-informally}
\end{equation}
in $\aff_{/\bm{C}_{\tors}(A)}$. We can build this data in the following way: 
\begin{enumerate}
    \item A pullback square in $\Spcglab$ as on the left induces a commutative square in $\Stk$ as on the right a diagram
	\[
	\begin{tikzcd}[cramped, column sep=small]
		{(V^*X)_{\sslash A}} \arrow[r] \arrow[d] \arrow[dr, "\lrcorner"{anchor=center, pos=0.125}, draw=none] & {X_{\sslash K}} \arrow[d] \\
		{\Bgl{A}} \arrow[r, "V"'] & {\Bgl{K}}
	\end{tikzcd}
	\quad \xrightarrow{\Lan \bm{C}_{\tors}} \quad
	\begin{tikzcd}[cramped, column sep=small]
		{\Lan \bm{C}_{\tors}((V^*X)_{\sslash A})} \arrow[r] \arrow[d] & {\Lan \bm{C}_{\tors} ( X_{\sslash K})} \arrow[d] \\
		{\bm{C}_{\tors}(A)} \arrow[r, "V"'] & {\bm{C}_{\tors}(K).}
	\end{tikzcd}
	\]
    \item 
	Applying affine factorization to the vertical morphisms provides:
	\begin{equation}\label{eq:description-of-family-cohomology}
		\begin{tikzcd}[cramped]
			{\Lan \bm{C}_{\tors} ((V^*X)_{\sslash A})} && {\Lan \bm{C}_{\tors} (X_{\sslash K})} \\
			{\bH_A(V^*X,C)} && {\bH_K(X,C)} \\
			{\bm{C}_{\tors}(A)} && {\bm{C}_{\tors}(K)}
			\arrow[from=1-1, to=1-3]
			\arrow[from=1-1, to=2-1]
			\arrow[from=1-3, to=2-3]
			\arrow[from=2-1, to=2-3]
			\arrow[from=2-1, to=3-1]
			\arrow[from=2-3, to=3-3]
			\arrow["V"', from=3-1, to=3-3]
		\end{tikzcd}
	\end{equation}
    The lower square is precisely the datum of the required morphism $Q_V(X)$.
\end{enumerate}
\subsubsection{Uniqueness of the construction}
Clearly, the construction in \Cref{sec:informal-ell-cohomology} should work for any coefficient functor $\bm{C}_f\colon \Gloab\to \Stk$ and not just for the torsion extension of a preoriented \preAbObj. In fact, it turns out this construction is also the only family of equivariant cohomology theories $\bH_{\bullet}(-,C)$ lifting the coefficient functor $\bm{C}_{f}$. That is, a family cohomology theory is uniquely pinned down by its coefficient functor. Intuitively:
    \begin{itemize}
        \item Because $\bH_{H}(-,C)$ preserves terminal objects, the base-change condition implies that $\bm{C}_{f}$ uniquely determines the effect of $\bH_{A}(-,C)$ on any orbit $A/H$ as in \Cref{exmp:induction-axiom-at-orbit}.
        \item  Because $\bH_{G}(-,C)$ preserves finite colimits, its values on the orbits uniquely dictate the entire functor.
    \end{itemize}
The following theorem, which we prove in more generality in \Cref{prop:affine-cohomology-theories}, makes this intuition precise:
\begin{theorem}\label{thm:affine-cohomology-theories-Ab}
    The forgetful functor
    \[
        \CohoDAb \too \Fun(\Gloab, \Stk)^{\op}, \qquad (\bm{C}_f,\bH_{\bullet}(-,C))\mapsto \bm{C}_f.
    \]
    is an equivalence of categories. The inverse implements the construction described previously in \Cref{sec:informal-ell-cohomology}, see \Cref{subsec:describing-famcoh} for the technical details. 
\end{theorem}
\begin{remark}\label{rem:explanation_of_the_cohomology_theory-orbits}
	Let us make a couple of simple observations about the family of equivariant cohomology theories $\bH_{\bullet}(-,C)$ associated to a coefficient functor $\bm{C}_f$. Let $X=K/H\in \Spc_K^{\omega}$ be an orbit, so that the square \eqref{eq:description-of-family-cohomology} specializes to
    \[\begin{tikzcd}[cramped]
    	{\Lan \bm{C}_{f} ((V^*X)_{\sslash A})} && {\bm{C}_f(H)} \\
    	{\bH_{A}(V^*(X),C)} && {\bH_{K}(X,C)} \\
    	{\bm{C}_{f}(A)} && {\bm{C}_f(K)}
    	\arrow[from=1-1, to=1-3]
    	\arrow["{\in \perpAff}", from=1-1, to=2-1]
    	\arrow["{\in \perpAff}", from=1-3, to=2-3]
    	\arrow[from=2-1, to=2-3]
    	\arrow["{\in \aff}", from=2-1, to=3-1]
    	\arrow["{\in \aff}", from=2-3, to=3-3]
    	\arrow["V", from=3-1, to=3-3]
    \end{tikzcd}\]
    Here the outer square is the application of $\Lan \bm{C}_{f}$ to the pullback of the span
	\begin{equation}\label{eq:span}
	\Bgl{A}\too[\Bgl{V}] \Bgl{K} \oot[\alpha] \Bgl{H}.
	\end{equation}
	of global classifying spaces, where $\alpha$ is the faithful morphism of global spaces representing the inclusion $H\into K$. The change of group homomorphism 
    \[
        Q_V(X)\colon \bH_{A}(V^*(X),C)\too \bH_{K}(X,C)\times_{\bm{C}_f(K)}\bm{C}_f(A)
    \]
    is precisely the map induced by the lower square.
	\begin{description}
		\item[Case A: $V$ is surjective] In this case the pullback of $(\ref{eq:span})$ is $\Bgl{H'}$, where $H' = V^{-1}(H)$. In particular, if $\bm{C}_{f}$ sends $\alpha$ and $\alpha'$ to affine morphisms, then $Q_V(K/H)$ is an equivalence if and only if $\bm{C}_{f}$ preserves pullback square:
		\begin{equation*}
			\begin{tikzcd}[cramped]
				\Bgl{{H'}} \arrow[r, two heads] \arrow[d, hook, "\alpha'"'] \arrow[dr, "\lrcorner"{anchor=center, pos=0.125}, draw=none] & \Bgl{H} \arrow[d, hook, "\alpha"] \\
				\Bgl{A} \arrow[r, "V"', two heads] & \Bgl{K}
			\end{tikzcd}
		\end{equation*}
		
		\item[Case B: $V$ is injective] Let $A \le K$ and assume $\bm{C}_{f}$ sends $\alpha$ and $V$ to affine morphisms. Then $Q_V(K/H)$ is an equivalence if and only if the square
		\[
		\begin{tikzcd}[cramped]
			{\Lan \bm{C}_{f}(\Bgl{A}\times_{\Bgl{K}}\Bgl{H})} && {\bm{C}_{f}(H)} \\
			{\bm{C}_{f}(A)} && {\bm{C}_{f}(K)}
			\arrow[from=1-1, to=1-3]
			\arrow[from=1-1, to=2-1]
			\arrow["\alpha"', from=1-3, to=2-3]
			\arrow["\Bgl{V}", from=2-1, to=2-3]
		\end{tikzcd}
		\]
        is sent to a pullback by the reflection $\Stk_{/\bm{C}_{f}(K)}\to \aff_{/\bm{C}_{f}(K)}$.
	\end{description}
\end{remark}
\subsection{The GKV-axiom and orientations}\label{subsec:axioms}

In this subsection we introduce the Ginzburg--Kapranov--Vasserot (GKV) axiom for the family cohomology theory associate to a coefficient functor $\bm{C}_f$. We then relate this to the condition of being oriented when the coefficient functor $\bm{C}_f$ is given by a semi-separated preoriented \preAbObjb $\bm{C}_{\tors}$.
    
\begin{convention}\label{conv:coefficient_functor}
For this section we fix a coefficient functor $\bm{C}_{f}\colon \Gloab \to \Stk$. We fix the following additional notations for the various restriction thereof:
 \begin{align}
    &\bm{C}\colon \Glori \into \Gloab \too[\bm{C}_{f}] \Stk, \label{eq:restriction-of-coeffic-fct-to-Glori}\\
    & C_f\colon \Ab_{\fg}^{\op}\too[\PDual{(-)}] \Ab_{\CptLie}\too[\Bgl{(-)}] \Gloab \label{eq:restriction-of-coeffic-fct-to-Ab-fg}\too[\bm{C}_{f}] \Stk, \\
        & C\colon \LatZ^{\op}\into \Ab_{\fg}^{\op} \too[C_f] \Stk.\label{eq:restriction-of-coeffic-fct-to-Lat-Z}
    \end{align}
Recall that \Cref{thm:affine-cohomology-theories-Ab} associates to $\bm{C}_{f}\colon \Gloab\to \Stk$ a unique family of equivariant cohomology theories
\[\left\{\bH_{A}(-,C)\colon \Spc_A^{\omega}\too \aff_{/\bm{C}_{f}(A)}\right\}_{\Bgl{A}\in \Gloab}\]
equipped with change of group transformations $Q_\alpha$ as in \eqref{eq:change-of-group-transformation-informally}.
\end{convention}

Considering such families of cohomology theories is a well-established theme in equivariant elliptic cohomology, going back at least to \cite{GKV}. There the following additional crucial property is further singled out:

    \begin{definition}
    The \tdef{Ginzburg-Kapranov-Vasserot (GKV) change-of-group axiom} requires that for a homomorphism $V\colon A\to T$ of compact abelian Lie groups such that $T$ is a torus, the oplax structure map
    \begin{align}
        Q_V(X)\colon \bH_A(V^*(X),C) \too \bH_T(X,C)\times_{\bm{C}_f(T)} \bm{C}_f(A) \label{eq:lax-structure-map-C-V}
    \end{align}
    is an equivalence for all $X\in \Spc_T^{\omega}$.
    \end{definition}

    \begin{remark}\label{rem:failure-target-not-torus}
        \cite{GKV} actually asks the analogous axiom also for group homomorphisms where the target is not a torus. This fails, however, for relevant coefficient functors, e.g. for the torsion extension of an oriented multiplicative group or elliptic curve already for the inclusion $1 \to C_2$ and the $C_2$-space $X = C_2$. 
    \end{remark}

    Our goal is to prove the following theorem, which relates the GKV-axiom to being the condition of being a semi-separated oriented \preAbObj.

    \begin{theorem}\label{thm:orientation-in-terms-of-cohomology} Suppose the functor $C_f$ sends all surjective morphisms in $\Ab_{\fg}$ to affine morphisms. Then, the following are equivalent:
	\begin{enumerate}[label=\alph*)]
		\item\label{item:defn-j-sigma} $\bm{C}_{f}$ is the torsion extension of a semi-separated \hyperref[defn:orientation-of-pre-Ab-Obj]{oriented} \hyperref[defn:preAb-object]{\preAbObj} in stacks.
        \item The family cohomology theory $\bH_{\bullet}(-,C)$ satisfies the GKV change-of-group axiom.
	    \item For all morphisms of tori $V\colon T'\to T$ and $X\in \Spc_T^{\omega}$, the oplax structure map
        \[
            Q_{V}\colon \bH_{T'}(V^*X,C) \too \bH_{T}(X,C) \times_{\bm{C}(T)} \bm{C}(T')
        \]
        is an equivalence.
		\item\label{item:lax-structure-is-strict} The oplax natural transformation $\bH_{\bullet}(-,C)$ restricts along $\Glori\subseteq \Gloab$ to a strict natural transformation
		\[
		\bH_{\bullet}(-,C)\colon \Spc_{\bullet}^{\omega} \Longrightarrow \aff_{/\bm{C}(-)}
		\]
		of functors $\Glori^{\op}\to \Catl$.
	\end{enumerate}
\end{theorem}~

Importantly, we note that a family cohomology theory which satisfies the equivalent conditions of the theorem above automatically satisfies the K\"unneth axiom at tori.

\begin{proposition}\label{prop:product-preservation-of-oriented-cohomology}
	Let $\bH_{\bullet}(-,C)$ be a family cohomology theory which satisfies the GKV change-of-group axiom and suppose the coefficient functor $C_f$ sends all surjective morphisms in $\Ab_{\fg}$ to affine morphisms. Then $\bH_{\bullet}(-,C)$ satisfies the Künneth formula at tori, i.e. the functor
	\[
		\bH_{T}(-,C)\colon \Spc_T^{\omega} \too \aff_{/\bm{C}(T)}
	\]
	preserves finite products for every torus $T\in \Tori$.
\end{proposition}
\begin{proof}
	For compact $T$-spaces $X$ and $Y$, consider the map
	\begin{equation}
			\bH_T(X\times Y,C)\too \bH_T(X,C)\times_{\bm{C}_{f}(T)} \bH_T(Y,C) \label{eq:product-preservation}.
	\end{equation}
	For each fixed $Y$, the class of $X$ for which this map is an equivalence is closed under finite colimits and retracts; the same holds after interchanging $X$ and $Y$. Hence, it suffices to prove that the map is an equivalence whenever $X$ and $Y$ are both orbits, i.e. $X=T/H_1$ and $Y=T/H_2$. We compute
	\begin{align*}
		\bH_T(T/H_1\times T/H_2,C) & \simeq \bH_T(\Ind_{H_2}^T(\Res_{H_2}^T(T/H_1)), C)\simeq \bH_{H_2}(\Res_{H_2}^T(T/H_1),C)\\&\simeq \bH_T(T/H_1,C)\times_{\bm{C}(T)}\bm{C}_{f}(H_2)\simeq \bH_T(T/H_1,C)\times_{\bm{C}(T)}\bH_T(T/H_2,C).
	\end{align*}
	The first equivalence is the left projection formula (shearing isomorphism). The second and last equivalences are induced by the Beck-Chevalley transformation $T_{\alpha_2}$, where $\alpha_2\colon H_2\to T$ is the inclusion; see \Cref{defn:family-of-cohomology-theories-in-aff-ctxt}. The third equivalence is the oplax-structure map $Q_{\alpha_2}$ evaluated at $T/H_1$. A diagram chase shows that the equivalence constructed agrees with the map in \Cref{eq:product-preservation}.
\end{proof}
    
    We now prove the theorem. To begin note that since every homomorphism decomposes as the composition of a surjective followed by an injective homomorphism, and the transformations $Q_\alpha$ compose, it suffices to deal with each case separately. 
    
    \subsubsection{The case of surjections}
    
    To begin proving this theorem, we begin by analyzing the case where $V\colon A\to T$ is \emph{surjective}.

     \begin{proposition}\label{cor:pre-Ab-in-terms-of-cohomology-tors}
		  Suppose the functor $C_f$ from \Cref{eq:restriction-of-coeffic-fct-to-Ab-fg} sends all surjective morphisms in $\Ab_{\fg}$ to affine morphisms. Then, the following are equivalent:
		\begin{enumerate}[label=(\alph*)]
			\item $C$ is a semi-separated \hyperref[defn:preorientation-of-pre-Ab-Object]{preoriented} \hyperref[defn:preAb-object]{\preAbObj}, and $C_{f}$ is its torsion extension.
			\item For any surjective morphism $V\colon A\to A'$ of compact abelian Lie groups, the oplax structure 			
			\[
			Q_V\colon \bH_{A}(V^*(-), C)  \Longrightarrow \bH_{A'}(-, C) \times_{\bm{C}_{f}(A')} \bm{C}_{f}(A)
			\]
			is a natural equivalence.
            \item For any surjective morphism $V\colon T'\to T$ of tori, the oplax structure 			
			\[
			Q_V\colon \bH_{T'}(V^*(-), C)  \Longrightarrow \bH_{T}(-, C) \times_{\bm{C}_{f}(T)} \bm{C}_{f}(T')
			\]
			is a natural equivalence.
		\end{enumerate}
\end{proposition}

    \begin{proof}
    Clearly the map \Cref{eq:lax-structure-map-C-V} is an equivalence for all $X\in \Spc_T^{\omega}$ if and only if it is an equivalence for all orbits $T/H\in \Orb_{T}$. Indeed, the class of compact $T$-spaces for which $Q_V$ is an equivalence is closed under finite colimits and retracts by \Cref{lem:pullback-of-affines-preserves-finite-colimits}.
    
    Suppose now that $V$ is surjective. Then, by Case A in \Cref{rem:explanation_of_the_cohomology_theory-orbits}, the oplax structure map $Q_V$ evaluates to an equivalence at $T/H$ if and only if the functor $C_{f}$ preserves the Pontryagin dual of the pullback square
    \[\begin{tikzcd}[cramped]
    	{V^{-1}(H)} & A \\
    	H & T.
    	\arrow[from=1-1, to=1-2]
    	\arrow[from=1-1, to=2-1]
    	\arrow["\lrcorner"{anchor=center, pos=0.125}, draw=none, from=1-1, to=2-2]
    	\arrow["V", from=1-2, to=2-2]
    	\arrow[from=2-1, to=2-2]
    \end{tikzcd}\]
    
    By \Cref{lem:surj-pullback} this is equivalent to $C_f$ being the torsion extension of $C$. So we have shown that $(a)$ and $(b)$ are equivalent. Clearly $(b)$ implies $(c)$, which implies $(a)$ by \Cref{prop:char_torsion_ext}.
    \end{proof}

    In our study of global spectra we will also encounter coefficient functors $\bm{C}_{f}\colon \Gloab\to \Stk$ such that $C$ only sends \emph{split} surjective morphisms in $\LatZ$ to affine morphisms. In this case, the above argument still works for the pullback squares appearing in the definition of a \preAbObj. We record this in the following proposition.
    
    \begin{proposition}\label{cor:pre-Ab-in-terms-of-cohomology-LatZ}
     Suppose the functor $C$ sends all split surjective morphisms in $\LatZ$ to affine morphisms. Then, the following are equivalent:
		\begin{enumerate}[label=(\alph*)]
			\item $C\colon \Lat_{\Z}^{\op}\to \Stk$ is a \hyperref[defn:preAb-object]{\preAbObj} in stacks.
		\item \label{item:pre-ab-object-in-terms-of-cohomology} For any $d\ge 2$, the oplax structure map
			\[
			Q_{\pr_1}(\bT)\colon  \bH_{\bT^d}(\pr_1^*(\bT), C) \too \bH_{\bT}(\bT,C)\times_{\bm{C}(\bT)} \bm{C}(\bT^d)
			\]
			is an equivalence, where $\pr_1\colon \bT^d\to \bT$ is the projection.
		\end{enumerate}
    \end{proposition}

We now move on to the case of $V$ being an injection. 
\subsubsection{Orientations and the GKV axiom for injections}
We will show in this section that the GKV axiom for injections into tori is essentially equivalent to being oriented. This fact originates in the following lemma, which is essentially just a reformulation of \cref{lem:orientation-BC}, using \cref{prop:affine-pullbacks}.

\begin{lemma}\label{defn:orienation-of-pre-Ab-factorization-system}
    A preorientation $\sigma\colon\Bclas{\bT}\otimes C(0)\to C $ of a \hyperref[defn:semi-separated]{semi-separated} \hyperref[defn:preAb-object]{\preAbObj} in stacks is an \tdef{orientation} if and only if the square induced by \hyperref[eq:constr-j-sigma]{$j_{\sigma}$}
    \begin{equation}
    \begin{tikzcd}[cramped]
	{S^1\otimes C(0)} && {C(0)} \\
	{C(0)} && {C(\Z)}
	\arrow[from=1-1, to=1-3]
	\arrow[from=1-1, to=2-1]
	\arrow[from=1-3, to=2-3]
	\arrow[from=2-1, to=2-3]
    \end{tikzcd}\end{equation}
    is sent to a pullback by the reflection $\Stk_{/C(\Z)}\to \aff_{/C(\Z)}$.
\end{lemma}

We will show that this is a special case of the GKV axiom, and then explain how this special case can be bootstrapped up to prove the general case.\footnote{The argument we present is inspired by \citeSec{8}{GM1}, but doesn't rely on the Eilenberg-Moore spectral sequence.}

To do so, we begin by recalling how \enquote{disjoint} pullbacks are computed in the global orbit category. These are precisely the pullbacks which appear for the GKV axiom for injections, see Case B of \Cref{rem:explanation_of_the_cohomology_theory-orbits}.

\begin{lemma}\label{lem:disjoint-intersection-of-torus-subgroups-in-Glo}
	Let $H_1, H_2 \le T$ be two subgroups of a connected compact abelian Lie group $T$ such that $H_1\cap H_2 = \{1\}$. Then, the global \spaceb
	\[
	\cX:=\Bgl{H_1} \times_{\Bgl T} \Bgl{H_2} \qin \Spcglab
	\]
		lies in the image of $\const\colon \Spc \hookrightarrow \Spcglab$ and there are natural equivalences
	\begin{align}
		\Bgl{ H_1 }\times_{\Bgl{T}} \Bgl{H_2} \too \Bclas{H_1}\times_{\Bclas{T}}\Bclas{H_2} \too T/(H_1\cdot H_2), \label{eq:disjoint-intersection-of-torus-subgroups-in-Glo}
	\end{align}
	where $T/(H_1\cdot H_2)\cong (S^1)^r$ for $r=\dim(T)-\dim(H_1)-\dim(H_2).$ Moreover, the map $\cX\to \Bgl{T}$ is noncanonically nullhomotopic.
\end{lemma}
\begin{proof}
	Recall the natural isomorphism 
	$$\Map(\Bgl G, \Bgl  G')\too \hom(G,G')\times \Bclas{G'}$$ 
	of functors $\Ab_{\CptLie}^{\op}\times \Ab_{\CptLie} \to \Spc$. For any $G\in \Ab_{\CptLie}$, we obtain an equivalence
	\[
	\Map(\Bgl G, \Bgl H_1 \times_{\Bgl T} \Bgl{H_2})\iso\Map(\Bgl G, \Bgl H_1)\times_{\Map(\Bgl G, \Bgl{T})} \Map(\Bgl G, \Bgl H_2) \iso \Bclas{H_1}\times_{\Bclas{T}} \Bclas{H_2},
	\]
	because $\hom(G, H_1\times_T H_2)=\pt$. This shows that the left map in \Cref{eq:disjoint-intersection-of-torus-subgroups-in-Glo} is an equivalence.
	
	The map $\Bclas{H_1}\times_{\Bclas{T}}\Bclas{H_2}\to \Bclas{T}$ classifies the diagonal $T$-action on $T/H_1\times T/H_2$. So, the pullback of $\pt \to \Bclas{T}$ along $\Bclas{H_1}\times_{\Bclas{T}}\Bclas{H_2}\to \Bclas{T}$ is equivalent to the principal $T$-bundle
	\begin{equation}
		p\colon  T/H_1\times T/H_2 \too T/(H_1\cdot H_2), \qquad (aH_1,bH_2)\mapsto ab^{-1}H_1H_2. \label{eq:the-principle-bundle-diagonal-action}
	\end{equation}
	In particular, $\Bclas{H_1}\times_{\Bclas{T}}\Bclas{H_2}\simeq T/(H_1\cdot H_2)$ under $T/H_1\times T/H_2$. This produces the natural equivalences in  \Cref{eq:disjoint-intersection-of-torus-subgroups-in-Glo}. Also the quotient $T/(H_1\cdot H_2)$ is a torus of dimension $r$, so its underlying space is homeomorphic to $(S^1)^r$.
	
	By adjunction, the space of maps $\cX\to \Bgl{T}$ identifies with the space of maps of \spacesb $T/(H_1\cdot H_2)\to \Bclas{T}$.  Via this identification, the map $\cX\to \Bgl{T}$ corresponds to the principal $T$-bundle $p$ from (\ref{eq:the-principle-bundle-diagonal-action}).
	Consequently, the space of nullhomotopies of $\cX\to \Bgl{T}$ is equivalent to the space of sections of $p$. But $p$ is clearly split, as it is a $\pi_1$-surjection between products of $S^1$'s.
\end{proof}

Given this computation we can precisely begin to examine the GKV axiom for injections.

\begin{proposition}\label{prop:higher-dim-self-intersection-of-unit}
        Let $n\ge 1$. Applying $\Lan \bm{C}_{f}\colon \Spcglab\to \Stk$ to the pullback square of global anima 
	\[\begin{tikzcd}[cramped]
		{(S^1)^n} && \pt \\
		\pt && {\Bgl{\bT^n}}
		\arrow[from=1-1, to=1-3]
		\arrow[from=1-1, to=2-1]
		\arrow["\lrcorner"{anchor=center, pos=0.125}, draw=none, from=1-1, to=2-3]
		\arrow[from=1-3, to=2-3]
		\arrow[from=2-1, to=2-3]
	\end{tikzcd}\]
    and reflecting into the subcategory of affine morphisms over $\bm{C}(\bT^n)$
	produces a commutative square 
	\begin{equation}\begin{tikzcd}[cramped]
		{\bH_{1}(\Res_1^{\bT^n}(\bT^n),C)} && {\bm{C}(1)} \\
		{\bm{C}(1)} && {\bm{C}(\bT^n)}
		\arrow[from=1-1, to=1-3]
		\arrow[from=1-1, to=2-1]
		\arrow[from=1-3, to=2-3]
		\arrow[from=2-1, to=2-3] \label{diag:orientation-square-n-dim-torus}
	\end{tikzcd}\end{equation}
	in $\Stk$. Suppose that the functor $C\colon\LatZ^{\op}\to \Stk$ from \Cref{eq:restriction-of-coeffic-fct-to-Lat-Z} is a semi-separated \preAbObj.  Then, the following are equivalent:
    \begin{enumerate}[label=(\alph*)]
        \item The functor $\bm{C}\colon\Glori\to \Stk$ from \Cref{eq:restriction-of-coeffic-fct-to-Glori} defines an oriented \preAbObj.
        \item The square (\ref{diag:orientation-square-n-dim-torus}) is cartesian for $n=1$.
        \item The square (\ref{diag:orientation-square-n-dim-torus}) is cartesian for all $n\ge 1$.
	        \item For all $n\ge 1$, consider the map of tori $V\colon1\to \bT^n$. Then, the oplax structure map of the family cohomology theory $\bH_{\bullet}(-,C)$ evaluates to an equivalence
        \begin{align}
            Q_V\colon \bH_1(V^*(\bT^n),C)\too \bH_{\bT^n}(\bT^n,C)\times_{\bm{C}(\bT^n)} \bm{C}(1) \label{eq:lax-structure-map-n-dim-torus-at-torus}
        \end{align}
        at $\bT^n\in \Spc_{\bT^n}^{\omega}$.
    \end{enumerate}
\end{proposition}
\begin{proof}
	By \Cref{defn:orienation-of-pre-Ab-factorization-system}, the square (\ref{diag:orientation-square-n-dim-torus}) is cartesian for $n=1$ if and only if $\bm{C}$ is oriented. This proves (a) is equivalent to (b). 
        
    Next we will prove that (a) implies (c); the converse is clear from the previous. So assume that $\bm{C}$ is an oriented \preAbObj. We will prove that the square (\ref{diag:orientation-square-n-dim-torus}) is cartesian by induction on $n\ge 1$.  Note that any map 
	\[
	S^1 \too \Bgl{\bT^n}
	\]
	in $\Spcglab$ factors through the terminal object. Indeed,
	$$ [S^1, \Bgl{\bT^n}]\cong [S^1, \Bclas{\bT^n}] \cong [S^1, \Bclastwo{\Z^n}]\cong H^2(S^1, \Z^n)=0.$$
	We obtain a diagram of cartesian squares 
	\[\begin{tikzcd}[cramped]
		{(S^1)^{n+1}} & {(S^1)^n} & \pt & \\
		{S^1} & \pt & {\Bgl{\bT^n}} & \pt \\
		\pt && {\Bgl{\bT^{n+1}}} & {\Bgl \bT}
		\arrow[from=1-1, to=1-2]
		\arrow[from=1-1, to=2-1]
		\arrow[from=1-2, to=1-3]
		\arrow[from=1-2, to=2-2]
		\arrow[from=1-3, to=2-3]
		\arrow[from=2-1, to=2-2]
		\arrow[from=2-1, to=3-1]
		\arrow[from=2-2, to=2-3]
		\arrow[from=2-3, to=2-4]
		\arrow[from=2-3, to=3-3]
		\arrow[from=2-4, to=3-4]
		\arrow[from=3-1, to=3-3]
		\arrow[from=3-3, to=3-4]
	\end{tikzcd}\]
		in $\Spcglab$. Applying $\Lan \bm{C}_{f}$ and pushing the top square into $\aff_{/\bm{C}(1)}$ yields a commutative diagram
	\[\begin{tikzcd}[cramped]
		{\bH_1((S^1)^{n+1},C)} & {\bH_1((S^1)^n,C)} & {\bm{C}(1)} & \\
		{\bH_1(S^1,C)} & {\bm{C}(1)} & {\bm{C}(\bT^n)} & {\bm{C}(1)} \\
		{\bm{C}(1)} && {\bm{C}(\bT^{n+1})} & {\bm{C}(\bT)}
		\arrow[from=1-1, to=1-2]
		\arrow[from=1-1, to=2-1]
		\arrow[from=1-2, to=1-3]
		\arrow[from=1-2, to=2-2]
		\arrow[from=1-3, to=2-3]
		\arrow[from=2-1, to=2-2]
		\arrow[from=2-1, to=3-1]
		\arrow[from=2-2, to=2-3]
		\arrow[from=2-3, to=2-4]
		\arrow[from=2-3, to=3-3]
		\arrow[from=2-4, to=3-4]
		\arrow[from=3-1, to=3-3]
		\arrow[from=3-3, to=3-4]
	\end{tikzcd}\]
	in $\Stk$. Because $C$ is a \preAbObj, the lower right square is cartesian. By the already established case $n=1$, the big lower rectangle is cartesian. By the induction hypothesis, we may assume that the top right square is a pullback. We need to show that the big square is cartesian. Hence, by pullback pasting, it is enough to prove that the top left square is cartesian. By \Cref{lem:pullback-of-affines-preserves-finite-colimits}, pullback along $\bH_1(S^1,C)\to \bm{C}(1)$ defines a finite-colimit-preserving functor $\aff_{/\bm{C}(1)} \too \aff_{/\bH_1(S^1,C)}$. In particular, it sends $\bH_1((S^1)^n,C)$, which is the constant colimit indexed by $(S^1)^n$ at the terminal object of $\aff_{/\bm{C}(1)}$, to the constant colimit indexed by $(S^1)^n$ at $\bH_1(S^1,C)$ in $\aff_{/\bH_1(S^1,C)}$. Thus, we need to check whether the map
	\[
	\bH_1((S^1)^{n+1},C)=\colim_{(S^1)^{n+1}} \const(\bm{C}(1)) \too \colim_{(S^1)^n} \const\left( \colim_{S^1} \const(\bm{C}(1))\right)
	\]
	is an equivalence in $\aff_{/\bm{C}(1)}$. But this map is induced by the equivalence $(S^1)^{n+1}\simeq S^1\times (S^1)^n$.

    To finish we note that by Case B of \Cref{rem:explanation_of_the_cohomology_theory-orbits}, the map in \Cref{eq:lax-structure-map-n-dim-torus-at-torus} is an equivalence if and only if the square (\ref{diag:orientation-square-n-dim-torus}) is cartesian. So (c) is equivalent to (d).
\end{proof}

\begin{corollary}\label{cor:subgroup-of-torus-pullback} Let $\bm{C}_{f}\colon\Gloab \to \Stk$ be the torsion extension of a \hyperref[defn:semi-separated]{semi-separated} \hyperref[defn:orientation-of-pre-Ab-Obj]{oriented} \hyperref[defn:preAb-object]{\preAbObj}. Let $H\le T$ be a subgroup of a torus. Consider the commutative diagram  
	\begin{equation}\label{diag:restricting-orbit-to-trivial-group}\begin{tikzcd}[cramped]
			{\bH_1(T/H,C)} & {\bm{C}_{f}(H)} \\
			{\bm{C}(1)} & {\bm{C}(T)}
			\arrow[from=1-1, to=1-2]
			\arrow[from=1-1, to=2-1]
			\arrow[from=1-2, to=2-2]
			\arrow[from=2-1, to=2-2]
	\end{tikzcd}\end{equation}
	obtained by applying $\Lan \bm{C}_{f}$ to the pullback square
	\[\begin{tikzcd}[cramped]
		{T/H} & {\Bgl{H}} \\
		\pt & {\Bgl{T}}
		\arrow[from=1-1, to=1-2]
		\arrow[from=1-1, to=2-1]
		\arrow[from=1-2, to=2-2]
		\arrow[from=2-1, to=2-2]
	\end{tikzcd}\]
	in $\Spcglab$ and reflecting the vertical arrows into affine morphisms. Then, the square (\ref{diag:restricting-orbit-to-trivial-group}) is cartesian in $\Stk$.
\end{corollary}
\begin{proof}
	Consider the quotient map $T\to T/H$ in $\Ab_{\CptLie}$. Then, $T/H$ is connected. We obtain a diagram of cartesian squares
	\[\begin{tikzcd}[cramped]
		{T/H} & {\Bgl{H}} & \pt \\
		\pt & {\Bgl{T}} & {\Bgl{T/H}}
		\arrow[from=1-1, to=1-2]
		\arrow[from=1-1, to=2-1]
		\arrow[from=1-2, to=1-3]
		\arrow[from=1-2, to=2-2]
		\arrow[from=1-3, to=2-3]
		\arrow[from=2-1, to=2-2]
		\arrow[from=2-2, to=2-3]
	\end{tikzcd}\]
		in $\Spcglab$. Applying $\Lan \bm{C}_{f}$ and reflecting the vertical arrows into $\aff$ yields a commutative diagram
	\[\begin{tikzcd}[cramped]
			{\bH_1(T/H,C)} & {\bm{C}_{f}(H)} & {\bm{C}(1)} \\
		{\bm{C}(1)} & {\bm{C}(T)} & {\bm{C}_{f}(T/H)}
		\arrow[from=1-1, to=1-2]
		\arrow[from=1-1, to=2-1]
		\arrow[from=1-2, to=1-3]
		\arrow[from=1-2, to=2-2]
		\arrow[from=1-3, to=2-3]
		\arrow[from=2-1, to=2-2]
		\arrow[from=2-2, to=2-3]
	\end{tikzcd}\]
	in $\Stk$. Because $\bm{C}_{f}$ comes from a \preAbObj, the right square is cartesian, cf. \Cref{prop:char_torsion_ext}. The big rectangle is cartesian by \Cref{prop:higher-dim-self-intersection-of-unit}, so the left square is cartesian by pullback pasting.
\end{proof}
\begin{corollary}\label{cor:intersection-of-disjoint-subgroups} Let $\bm{C}_{f}\colon\Gloab \to \Stk$ be the torsion extension of a \hyperref[defn:semi-separated]{semi-separated} \hyperref[defn:orientation-of-pre-Ab-Obj]{oriented} \hyperref[defn:preAb-object]{\preAbObj}.
	Let $H_1,H_2\le T$ be two subgroups of $T\in \Ab_{\CptLie}$ with $T$ connected. Suppose $H_1\cap H_2=\{1\}$ and abbreviate $\cX:=T/(H_1\cdot H_2)\in \Spc$. Applying $\Lan \bm{C}_{f}$ to the pullback square of global anima
	\[\begin{tikzcd}[cramped]
		\cX && {\Bgl H_2} \\
		{\Bgl H_1} && {\Bgl T}
		\arrow[from=1-1, to=1-3]
		\arrow[from=1-1, to=2-1]
		\arrow[from=1-3, to=2-3]
		\arrow[from=2-1, to=2-3]
	\end{tikzcd}\]
	 and reflecting into affine morphisms over $\bm{C}(T)$ produces a cartesian square
	\[\begin{tikzcd}[cramped]
		{\bH_{H_2}(\Res_{H_2}^T(T/H_1),C)} && {\bm{C}_{f}(H_2)} \\
		\\
		{\bm{C}_{f}(H_1)} && {\bm{C}(T)}
		\arrow[from=1-1, to=1-3]
		\arrow[from=1-1, to=3-1]
		\arrow[from=1-3, to=3-3]
		\arrow[from=3-1, to=3-3]
	\end{tikzcd}\]
	in $\Stk$.
\end{corollary}
\begin{proof}
	Consider the quotient map $T\to T/H_1$, where $T/H_1\in \Ab_{\CptLie}$ is connected. We obtain a diagram of cartesian squares
	\[\begin{tikzcd}[cramped]
		\cX && {\Bgl H_1} && \pt \\
		{\Bgl H_2} && {\Bgl T} && {\Bgl{T/H_1}}
		\arrow[from=1-1, to=1-3]
		\arrow[from=1-1, to=2-1]
		\arrow[from=1-3, to=1-5]
		\arrow[from=1-3, to=2-3]
		\arrow[from=1-5, to=2-5]
		\arrow[from=2-1, to=2-3]
		\arrow[from=2-3, to=2-5]
	\end{tikzcd}\]
	in $\Spcglab$. Applying $\Lan \bm{C}_{f}$ and reflecting the vertical arrows into $\aff$ yields a commutative diagram
	\[\begin{tikzcd}[cramped]
		{\bH_{H_2}(\Res_{H_2}^T(T/H_1),C)} && {\bm{C}_{f}(H_1)} && {\bm{C}(1)} \\
		{\bm{C}_{f}(H_2)} && {\bm{C}(T)} && {\bm{C}(T/H_1)}
		\arrow[from=1-1, to=1-3]
		\arrow[from=1-1, to=2-1]
		\arrow[from=1-3, to=1-5]
		\arrow[from=1-3, to=2-3]
		\arrow[from=1-5, to=2-5]
		\arrow[from=2-1, to=2-3]
		\arrow[from=2-3, to=2-5]
	\end{tikzcd}\]
	in $\Stk$. The right square is cartesian because $\bm{C}_f$ is the torsion extension of a \preAbObj; see \Cref{prop:char_torsion_ext}. By pullback pasting it suffices to show that the big rectangle is cartesian. Because $H_2\to T/H_1$ is injective, $\bH_{H_2}(\Res_{H_2}^T(T/H_1),C)$ is affine over $\bm{C}_{f}(T/H_1)$. Hence, the top horizontal composite $\bH_{H_2}(\Res_{H_2}^T(T/H_1),C)\too \bm{C}(1)$ is affine, as well. We conclude that the unique dashed arrow making the diagram below commute
	\[\begin{tikzcd}[cramped]
		{\Lan \bm{C}_{f} (\cX)} && {\bH_1(\cX,C)} \\
		\\
		{\bH_{H_2}(\Res_{H_2}^T(T/H_1),C)} & {\bm{C}_{f}(H_1)} & {\bm{C}(1)}
		\arrow[from=1-1, to=1-3]
		\arrow[from=1-1, to=3-1]
		\arrow[from=1-3, to=3-3]
		\arrow[dashed, from=3-1, to=1-3]
		\arrow[from=3-1, to=3-2]
		\arrow[from=3-2, to=3-3]
	\end{tikzcd}\]
	is an equivalence. So, it suffices to show that the square 
	\[\begin{tikzcd}[cramped]
		{\bH_1(\cX,C)} && {\bm{C}(1)} \\
		{\bm{C}_{f}(H_2)} && {\bm{C}(T/H_1)}
		\arrow[from=1-1, to=1-3]
		\arrow[from=1-1, to=2-1]
		\arrow[from=1-3, to=2-3]
		\arrow[from=2-1, to=2-3]
	\end{tikzcd}\]
	is cartesian in $\Stk$, which we have seen in \Cref{cor:subgroup-of-torus-pullback}. 
\end{proof}
\begin{proposition}\label{prop:intersection-of-torus-subgroups}
	Let $\bm{C}_{f}\colon \Gloab \to \Stk$ be the torsion extension of a \hyperref[defn:semi-separated]{semi-separated} \hyperref[defn:orientation-of-pre-Ab-Obj]{oriented} \hyperref[defn:preAb-object]{\preAbObj}. Let $H_1,H_2\le T$ be two subgroups of $T\in \Ab_{\CptLie}$ with $T$ connected, and set $\cX:=\Bgl{H_1}\times_{\Bgl T}\Bgl{H_2}$. Applying $\Lan \bm{C}_{f}$ to the pullback square of global anima
	\[\begin{tikzcd}[cramped]
		\cX && {\Bgl H_2} \\
		{\Bgl H_1} && {\Bgl T}
		\arrow[from=1-1, to=1-3]
		\arrow[from=1-1, to=2-1]
		\arrow[from=1-3, to=2-3]
		\arrow[from=2-1, to=2-3]
	\end{tikzcd}\]
	and reflecting into affine morphisms over $\bm{C}(T)$ produces a cartesian square
	\[\begin{tikzcd}[cramped]
		{\bH_{H_2}(\Res_{H_2}^T(T/H_1), C)} && {\bm{C}_{f}(H_2)} \\
		\\
		{\bm{C}_{f}(H_1)} && {\bm{C}(T)}
		\arrow[from=1-1, to=1-3]
		\arrow[from=1-1, to=3-1]
		\arrow[from=1-3, to=3-3]
		\arrow[from=3-1, to=3-3]
	\end{tikzcd}\]
	in $\Stk$.
\end{proposition}
\begin{proof}
	Let $K=H_1\cap H_2$. By \Cref{lem:disjoint-intersection-of-torus-subgroups-in-Glo}, the pullback $\Bgl{H_1/K} \times_{\Bgl T/K} \Bgl{H_2/K}$ is equivalent to a product $(S^1)^k$ of $k$ circles. Moreover, we can choose a factorization of the map $\Bgl{H_1/K} \times_{\Bgl{T/K}} \Bgl{H_2/K}\to\Bgl{T/K}$ through the point. We obtain a commutative diagram
	\begin{equation*}\begin{tikzcd}[cramped]
			{\Bgl{H_1}\times_{\Bgl T} \Bgl{H_2}} && {\Bgl{(H_1/K)} \times_{\Bgl{(T/K)}} \Bgl{(H_2/K)}\simeq (S^1)^k} \\
			{\Bgl{K}} && \pt \\
			{\Bgl{T}} && {\Bgl{T/K}}
			\arrow[from=1-1, to=1-3]
			\arrow[from=1-1, to=2-1]
			\arrow[from=1-3, to=2-3]
			\arrow[from=2-1, to=2-3]
			\arrow[from=2-1, to=3-1]
			\arrow[from=2-3, to=3-3]
			\arrow[from=3-1, to=3-3]
		\end{tikzcd}
	\end{equation*}
	 of cartesian squares in $\Spcglab$. Note this gives an isomorphism $\cX \simeq (S^1)^k\times \Bgl{K}\simeq \colim_{(S^1)^k} \Bgl{K}$. Let us denote by $L_{\bm{C}(T)}\colon \Stk_{/\bm{C}(T)}\to \aff_{/\bm{C}(T)}$ the left adjoint to the inclusion. Applying $\Lan \bm{C}_{f}$ and applying affine factorization to the vertical morphisms yields a commutative diagram
	\begin{equation}\begin{tikzcd}[cramped]
			{L_{\bm{C}(T)}\Lan \bm{C}_{f}(\cX)} && {\bH_1((S^1)^k,C)} \\
			{\bm{C}_{f}(K)} && {\bm{C}_{f}(1)} \\
			{\bm{C}_{f}(T)} && {\bm{C}_{f}(T/K)}
			\arrow[from=1-1, to=1-3]
			\arrow[from=1-1, to=2-1]
			\arrow[from=1-3, to=2-3]
			\arrow[from=2-1, to=2-3]
			\arrow[from=2-1, to=3-1]
			\arrow[from=2-3, to=3-3]
			\arrow[from=3-1, to=3-3]
		\end{tikzcd}\label{diag:intersection-of-torus-subgroups}
	\end{equation}
	in $\Stk$. The lower square in (\ref{diag:intersection-of-torus-subgroups}) is cartesian because $\bm{C}_{f}$ is the torsion extension of a preoriented \preAbObj; see \Cref{lem:surj-pullback}. Because the functor
	\[
	(\bm{C}_{f}(K)\to \bm{C}(1))^*\colon \aff_{/\bm{C}(1)}\too \aff_{/\bm{C}_{f}(K)}
	\] 
	preserves finite colimits, it sends $$\bH_1((S^1)^k, C)=\colim_{(S^1)^k}\const(\bm{C}(1))$$
	to $\colim_{(S^1)^k}\const(\bm{C}_{f}(K))$. We conclude that the top square in (\ref{diag:intersection-of-torus-subgroups}) is cartesian, as well. The resulting big cartesian rectangle in the above diagram (\ref{diag:intersection-of-torus-subgroups}) maps to the square
	\begin{equation}\label{diag:comparison-intersection-of-torus-subgroups}\begin{tikzcd}[cramped]
			{\bm{C}_{f}(H_1)\times_{\bm{C}_{f}(T)} \bm{C}_{f}(H_2) } && {\bm{C}_{f}(H_1/K)\times_{\bm{C}_{f}(T/K)} \bm{C}_{f}(H_2/K)} \\
			{\bm{C}(T)} && {\bm{C}_{f}(T/K)}
			\arrow[from=1-1, to=1-3]
			\arrow[from=1-1, to=2-1]
			\arrow[from=1-3, to=2-3]
			\arrow[from=2-1, to=2-3]
		\end{tikzcd}\end{equation}
			and this morphism of squares is objectwise an equivalence by \Cref{cor:intersection-of-disjoint-subgroups}, except possibly at the upper-left vertex. Our goal is precisely to show that this morphism at the upper-left vertex
    \[
        L_{\bm{C}(T)} \Lan \bm{C}_{f}(\cX) \too  \bm{C}_{f}(H_1)\times_{\bm{C}_{f}(T)} \bm{C}_{f}(H_2)
    \]
	    is an equivalence. It remains to be shown that the square \eqref{diag:comparison-intersection-of-torus-subgroups} is cartesian, as well. To this end, it suffices to show that, for $i=1,2$, the functor $\bm{C}_{f}$ sends the commutative diagram
	\[\begin{tikzcd}[cramped]
		{H_i} && {H_i/K} \\
		T && {T/K}
		\arrow[two heads, from=1-1, to=1-3]
		\arrow[hook, from=1-1, to=2-1]
		\arrow["\lrcorner"{anchor=center, pos=0.125}, draw=none, from=1-1, to=2-3]
		\arrow[hook, from=1-3, to=2-3]
		\arrow[two heads, from=2-1, to=2-3]
	\end{tikzcd}\]
	in $\Ab_{\CptLie}$ to a pullback square in $\Stk$. This holds because $\bm{C}_f$ is the torsion extension of a \preAbObj; see \Cref{lem:surj-pullback}.
\end{proof}

We are finally ready to prove our main theorem.

\begin{proof}[Proof of \Cref{thm:orientation-in-terms-of-cohomology}]
	We first prove (a)$\Rightarrow$(b). Assume that $\bm{C}_{f}\colon \Gloab \to \Stk$ is the torsion extension of an \hyperref[defn:orientation-of-pre-Ab-Obj]{oriented} \hyperref[defn:semi-separated]{semi-separated} \hyperref[defn:preAb-object]{\preAbObj}. By Case B of \Cref{rem:explanation_of_the_cohomology_theory-orbits}, \Cref{prop:intersection-of-torus-subgroups} shows that, for every inclusion $V\colon H_1\into T$, the oplax structure map
	\[
		Q_V(T/H_2)\colon \bH_{H_1}(V^*(T/H_2), C)\too \bH_{T}(T/H_2, C)\times_{\bm{C}(T)} \bm{C}_{f}(H_1)
	\]
	is an equivalence for every orbit $T/H_2$. Since both sides of this expression preserve finite colimits, the same holds for every $X\in\Spc_T^{\omega}$. On the other hand, for arbitrary surjective morphisms $V\colon A\to A'$, the GKV axiom follows from \Cref{cor:pre-Ab-in-terms-of-cohomology-tors}. Every morphism with target a torus factors as a surjection followed by an inclusion, so we are done.
    
	Clearly (b)$\Rightarrow$(c). Suppose instead that (c) holds. Applying the converse of \Cref{cor:pre-Ab-in-terms-of-cohomology-tors}, we conclude that $\bm{C}_{f}$ is the torsion extension of a \preAbObj. Applying it to the maps $1\to \bT^n$ at $\bT^n$ shows by \Cref{prop:higher-dim-self-intersection-of-unit} that this \preAbObjb is oriented. Thus (a) holds.
    
    Finally (c) and (d) are equivalent by definition: the restriction of $\bH_{\bullet}(-,C)$ to $\Glori$ is strict precisely when its oplax structure maps are equivalences for all morphisms of tori.
\end{proof}

\subsection{Monic morphisms of \preAbObjs} \label{subsec:monic}

As a result of the previous section, any oriented \preAbObjb $\bm{C}\colon \Glori\to \Stk$ gives rise to a natural transformation 
\[
\bH_{\bullet}(-,C)\colon \Spc_{\bullet}^{\omega}\Rightarrow \aff_{/\bm{C}(-)}
\] 
of functors $\Glori^{\op}\to \Catl.$
However a general morphism of oriented \preAbObjb $f\colon \bm{C}\to \bm{D}$ still only gives rise to a lax morphism, meaning that the transformation filling the triangles
\begin{equation}\label{eq:lax_morphism-at-torus}
    \begin{tikzcd}[column sep = small]
	& {\An^\omega_T} & \\
	{\aff_{/\bm{D}(T)}} && {\aff_{/\bm{C}(T)}}
	\arrow[""{name=1, anchor=center, inner sep=0}, "{\bH_{T}(-,D)}"', from=1-2, to=2-1]
	\arrow[""{name=0, anchor=center, inner sep=0}, "{\bH_{T}(-,C)}", from=1-2, to=2-3]
	\arrow["{f^*}"', from=2-1, to=2-3]
	\arrow[Rightarrow, from=0, to=2-1, shorten=4mm]
\end{tikzcd}
\end{equation}
is not necessarily an equivalence. Our next goal is to understand precisely when this is the case.

\begin{definition}\label{defn:T-strict-morphisms-ab}
    We say that a morphism of family cohomology theories is \mdef{$\cT$-strict} if the natural transformation \Cref{eq:lax_morphism-at-torus} is an equivalence for all $T\in \Tori$.
\end{definition}
Unraveling our construction of $\bH_{\bullet}(-,-)$ we obtain the following concrete criterion.
\begin{proposition}\label{prop:criterion-T-strict}
    Consider a morphism
	\[
		\tilde{f}\colon (\bm{D}_{f},\bH_{\bullet}(-,D))\to (\bm{C}_{f},\bH_{\bullet}(-,C))
	\]
	in $\FamCohF$. Let $f\colon \bm{C}_f\to \bm{D}_f$ denote the induced morphism of coefficient functors. The following are equivalent:
	\begin{enumerate}[label=\alph*)]
		\item The morphism $\tilde{f}$ is $\cT$-strict.
		\item\label{item:monic-morphism-at-compact-T-space} Let $T\in \Tori$ and $X\in \Spc_{T}^{\omega}$. Note that the natural transformation $f\colon\Lan \bm{C}_{f}\to \Lan \bm{D}_f$ induces a commutative diagram
		\[\begin{tikzcd}[cramped]
			{\Lan \bm{C}_{f}(X_{\sslash T})} && {\Lan \bm{D}_f(X_{\sslash T})} \\
			{\bH_T(X,C)} && {\bH_T(X,D)} \\
			{\bm{C}(T)} && {\bm{D}(T)}
			\arrow["{\Lan f(X_{\sslash T})}"', from=1-1, to=1-3]
			\arrow["{\in \perpAff}", from=1-1, to=2-1]
			\arrow["{\in\perpAff}", from=1-3, to=2-3]
			\arrow[from=2-1, to=2-3]
			\arrow["{\in \aff}", from=2-1, to=3-1]
			\arrow["{\in \aff}", from=2-3, to=3-3]
			\arrow["{f_T}", from=3-1, to=3-3]
		\end{tikzcd}\]
		in $\Stk$. We demand that the lower square is cartesian in $\Stk$.
		\item\label{item:monic-morphism-at-orbits} For any injective morphism $\alpha\colon H\to T$ in $\Ab_{\CptLie}$ with $T\in \Tori$, the lower square in the diagram
        \[\begin{tikzcd}[cramped]
        	{\bm{C}_f(H)} && {\bm{D}_f(H)} \\
        	{\bH_T(T/H,C)} && {\bH_T(T/H,D)} \\
        	{\bm{C}(T)} && {\bm{D}(T)}
        	\arrow["{f_H}", from=1-1, to=1-3]
        	\arrow["{\in \perpAff}", from=1-1, to=2-1]
        	\arrow["{\in\perpAff}", from=1-3, to=2-3]
        	\arrow[from=2-1, to=2-3]
        	\arrow["{\in \aff}", from=2-1, to=3-1]
        	\arrow["{\in \aff}", from=2-3, to=3-3]
        	\arrow["{f_T}", from=3-1, to=3-3]
        \end{tikzcd}\]
		is cartesian in $\Stk$.
	\end{enumerate}
\end{proposition}
\begin{proof}
    By definition, the morphism $\tilde{f}$ is $\cT$-strict if and only if for all $T\in \Tori$, the natural transformation
	\begin{align}
		\tilde{f}_T\colon \bH_{T}(-,C) \Longrightarrow f_T^*\bH_T(-,D) \label{eq:morphism-of-families-at-T}
	\end{align}
	of functors $\Spc_T^{\omega} \to \aff_{/\bm{C}(T)}$ is an equivalence. If we evaluate the natural transformation at $X\in \Spc_{T}$ we get the map induced by the lower square in \ref{item:monic-morphism-at-compact-T-space}, cf. \Cref{subsec:describing-famcoh}. Consequently, $\tilde{f}$ is $\cT$-strict if and only if \ref{item:monic-morphism-at-compact-T-space} holds. By \Cref{lem:pullback-of-affines-preserves-finite-colimits}, the class of $X\in \Spc_T^{\omega}$ for which the map in \Cref{eq:morphism-of-families-at-T} is an equivalence is closed under finite colimits and retracts. So, it suffices to ask that \ref{item:monic-morphism-at-compact-T-space} holds for $X\in \Orb_{T}$.
\end{proof}
\subsubsection{$\cT$-strictness of a morphism extended from \preAbObjs}

We will now show that for a morphisms of oriented \preAbObjsb the induced morphism of cohomology theories is $\cT$-strict if and only if it is \monic, in the following sense.

\begin{definition}\label{defn:monic-morphism-of-pre-Ab-Obj}
	Let $\cD$ be a category with finite limits.
	We say that a morphism $f\colon C\to D$ of  \hyperref[defn:preAb-object]{\preAbObjs} in $\cD$ is \tdef{\monic} if
	the square
	\begin{equation}\label{diag:defn-monic-square}\begin{tikzcd}[cramped]
			{C(0)} && {D(0)} \\
			{C(\Z)} && {D(\Z)}
			\arrow["f", from=1-1, to=1-3]
			\arrow["e"', from=1-1, to=2-1]
			\arrow["e"', from=1-3, to=2-3]
			\arrow["f", from=2-1, to=2-3]
	\end{tikzcd}\end{equation}
	is cartesian in $\cD$. We will denote by \begin{align}
    \mdef{\preAb{\cD}_{\inj}}\subset \preAb{\cD}
	\end{align} 
	the wide subcategory spanned by \monicb morphisms, and similarly for preoriented, semi-separated, and oriented \preAbObjs.
\end{definition} 
\begin{lemma}\label{lem:monic-morphisms-of-pre-Ab-Obj}
	Let $\cD$ be a category with finite limits and $f\colon C\to D$ a morphism of  \hyperref[defn:preAb-object]{\preAbObjs} in $\cD$. Then, the following are equivalent:
	\begin{enumerate}[label=(\roman*)]
		\item The morphism $f$ is \hyperref[defn:monic-morphism-of-pre-Ab-Obj]{\monic}.
		\item\label{item:monic-induction} For any f.g. free abelian group $T\in \LatZ$, the square
		\[\begin{tikzcd}[cramped]
			{C(0)} && {D(0)} \\
			{C(T)} && {D(T)}
			\arrow["{f_0}"', from=1-1, to=1-3]
			\arrow["e", from=1-1, to=2-1]
			\arrow["e"', from=1-3, to=2-3]
			\arrow["{f_T}", from=2-1, to=2-3]
		\end{tikzcd}\]
		is cartesian in $\cD$.
		\item\label{item:monic-all-subgroups-of-tori} For any $T\in \LatZ$ and surjective morphism $\alpha\colon T\to H$ in $\Ab_{\fg}$, the square
		\[\begin{tikzcd}[cramped]
			{C_{\tors}(H)} && {D_{\tors}(H)} \\
			{C(T)} && {D(T)}
			\arrow["{f_H}"', from=1-1, to=1-3]
			\arrow["\alpha", from=1-1, to=2-1]
			\arrow["\alpha"', from=1-3, to=2-3]
			\arrow["{f_T}", from=2-1, to=2-3]
		\end{tikzcd}\]
		is cartesian in $\cD$. 
	\end{enumerate}
\end{lemma}
\begin{proof}
	Let us assume that $f$ is monic and prove \ref{item:monic-induction} by induction on the rank of $T\cong \Z^n$. The case $n=1$ is by definition of a \monicb morphism.
	Applying the available 2-out-of-3 properties of cartesian squares to the following diagram
	\[\begin{tikzcd}[cramped]
		&& {C(0)} && {C(\Z^n)} && {C(\Z^{n+1})} \\
		\\
		&&&& {C(0)} && {C(\Z)} \\
		{D(0)} &&& {D(\Z^n)} && {D(\Z^{n+1})} \\
		\\
		&&& {D(0)} && {D(\Z)}
		\arrow[from=1-3, to=1-5]
		\arrow[from=1-3, to=4-1]
		\arrow[from=1-5, to=1-7]
		\arrow[from=1-5, to=3-5]
		\arrow["\lrcorner"{anchor=center, pos=0.125}, draw=none, from=1-5, to=3-7]
		\arrow[from=1-5, to=4-4]
		\arrow[from=1-7, to=3-7]
		\arrow[from=1-7, to=4-6]
		\arrow[from=3-5, to=3-7]
		\arrow[from=3-5, to=6-4]
		\arrow[from=3-7, to=6-6]
		\arrow[from=4-1, to=4-4]
		\arrow[from=4-4, to=4-6]
		\arrow[from=4-4, to=6-4]
		\arrow["\lrcorner"{anchor=center, pos=0.125}, draw=none, from=4-4, to=6-6]
		\arrow[from=4-6, to=6-6]
		\arrow[from=6-4, to=6-6]
	\end{tikzcd}\]
	yields the induction step. 
	
	Now let us assume that \ref{item:monic-induction} holds and prove \ref{item:monic-all-subgroups-of-tori}. Note that $K:=\ker(\alpha)$ is a free abelian group. In the following commutative diagram
	\[\begin{tikzcd}[cramped]
		& {C_{\tors}(H)} && {C(T)} \\
		& {C(0)} && {C(K)} \\
		{D_{\tors}(H)} && {D(T)} \\
		{D(0)} && {D(K)}
		\arrow[from=1-2, to=1-4]
		\arrow[from=1-2, to=2-2]
		\arrow[from=1-2, to=3-1]
		\arrow[from=1-4, to=2-4]
		\arrow[from=1-4, to=3-3]
		\arrow[from=2-2, to=2-4]
		\arrow[from=2-2, to=4-1]
		\arrow[from=2-4, to=4-3]
		\arrow[from=3-1, to=3-3]
		\arrow[from=3-1, to=4-1]
		\arrow[from=3-3, to=4-3]
		\arrow[from=4-1, to=4-3]
	\end{tikzcd}\]
	the back and front squares are pullbacks by \Cref{prop:char_torsion_ext}. The bottom rectangle is a pullback by assumption, so that the result follows by pullback pasting.
\end{proof}
\begin{proposition}\label{prop:monic-gives-morphism-of-natural-trafos}
    Let $f\colon \bm{C}_{\tors}\to \bm{D}_{\tors}$ be a morphism of preoriented semi-separated \preAbObjs. Consider the induced morphism
	\[
		\tilde{f}\colon (\bm{D}_{\tors},\bH_{\bullet}(-,D))\to (\bm{C}_{\tors},\bH_{\bullet}(-,C))
	\]
	in $\FamCohF$. The following are equivalent:
	\begin{enumerate}[label=(\alph*)]
		\item The morphism $\tilde{f}$ is $\cT$-strict.
		\item\label{item:monic-morphism-at-orbits-sep} For any injective morphism $\alpha\colon H\to T$ in $\Ab_{\CptLie}$ with $T\in \Tori$, the square
		\[\begin{tikzcd}[cramped]
			{\bm{C}_{\tors}(H)} && {\bm{D}_{\tors}(H)} \\
			{\bm{C}(T)} && {\bm{D}(T)}
			\arrow["{f_H}", from=1-1, to=1-3]
			\arrow["{\bm{C}_{\tors}(\alpha)}", from=1-1, to=2-1]
			\arrow["{\bm{D}_{\tors}(\alpha)}", from=1-3, to=2-3]
			\arrow["{f_T}", from=2-1, to=2-3]
		\end{tikzcd}\]
		is cartesian in $\Stk$.
		\item $f$ is a \hyperref[defn:monic-morphism-of-pre-Ab-Obj]{\monic} morphism of \preAbObjs.
	\end{enumerate}
\end{proposition}
\begin{proof}
	   Because $\bm{C}_{f}(\alpha)$ and $\bm{D}_f(\alpha)$ are assumed affine (see \Cref{defn:family-of-cohomology-theories-oriented}), the $\cT$-strictness criterion \Cref{prop:criterion-T-strict}.\ref{item:monic-morphism-at-orbits} holds for $\alpha$ if and only if \ref{item:monic-morphism-at-orbits-sep} holds. By \Cref{lem:monic-morphisms-of-pre-Ab-Obj}, the condition \ref{item:monic-morphism-at-orbits-sep} holds if and only if $f\colon C\to D$ is a \monicb morphism.
\end{proof}
\subsection{Revisiting torsion extension}
Using the results of this section, we reinterpret torsion extension as an adjunction between semi-separated oriented \preAbObjsb and semi-separated $\cT$-strict family cohomology theories. We define the latter category as follows:
\begin{definition}\label{glossary:G049}
    Let $\FamCohAbTorisep$ be the subcategory of $\CohoAb$ spanned
    \begin{enumerate}
        \item on objects by those families of cohomology theories $(\bm{C}_f,\bH_{\bullet}(-,C))$ such that 
        \begin{enumerate}
            \item $\bm{C}_f$ sends all split injections of tori to affine morphisms.
            \item For all $T\in \Tori$ the functor 
            \[
                \bH_T(-,C)\colon \Spc_T^{\omega}\too \aff_{/\bm{C}_f(T)}
            \]
            preserves products.
            \item For all morphisms of tori $V\colon T'\to T$ and $X\in \Spc_T^{\omega}$, the oplax structure map
            \[
                Q_{V}\colon \bH_{T'}(V^*X,C) \too \bH_{T}(X,C) \times_{\bm{C}(T)} \bm{C}(T')
            \]
            is an equivalence.
        \end{enumerate}
        \item by the $\cT$-strict morphisms in the sense of \Cref{defn:T-strict-morphisms-ab}.
    \end{enumerate}
\end{definition}

\begin{remark}
To serve as some motivation, let us note that the category $\FamCohAbTorisep$ is a natural place to work for us for three reasons: Firstly, restricting to  $\Glori^{\op}$ we obtain strictly natural transformations and in this situation we can potentially lift to stable cohomology theories. Secondly, any oriented separated \preAbObjb gives rise to an example, as we make clear below. Finally, we will see later that passing from an \abglRingb $R_{\gl}\in \CAlg(\Spglab)$ to the cohomology theory it represents gives an object in $\FamCohAbTorisep$ (for $\Stk = \oAff$).
\end{remark}
\begin{lemma}\label{lem:coeff-T-factors-through-sep-preAb}
    The functor that extracts the $\Glori$-restriction of the coefficient functor 
    \[
        \coeff_{\cT}\colon \FamCohAbTorisep\too \Fun(\Glori,\Stk)^{\op}, \qquad(\bm{C}_f,\bH_{\bullet}(-,C))\mapsto \bm{C} 
    \]
    factors through oriented semi-separated \preAbObjs and monic morphisms.
\end{lemma}
\begin{proof}
    On objects we cite \Cref{cor:pre-Ab-in-terms-of-cohomology-LatZ} and \Cref{prop:higher-dim-self-intersection-of-unit}. It remains to check on morphisms, where this follows from the criterion of \Cref{prop:criterion-T-strict}.\ref{item:monic-morphism-at-orbits}.
\end{proof}
Recall that torsion-extension defines a fully faithful right adjoint of the restriction functor $\Fun^{\preAbo}(\Gloab,\Stk)\to \preAb{\Stk}^{\preor}$. We want to combine this with the family cohomology theorem \ref{thm:affine-cohomology-theories-Ab}.
\begin{notation}\label{not:torsion-extend-then-family-coh}
     Consider the fully faithful composite functor 
    \[
         (\preAb{\Stk}^{\preor})^{\op}\too[(-)_{\tors}] \Fun(\Gloab,\Stk)^{\op}\osi \CohoAb.
    \]
    This functor restricts on objects (\Cref{thm:orientation-in-terms-of-cohomology}) and on morphsims (\Cref{prop:monic-gives-morphism-of-natural-trafos}) to a fully faithful functor 
    \[
        \mdef{\mathrm{ext}_{\tors}}\colon (\preAb{\Stk}^{\ori}_{\sep,\inj})^{\op}\too \FamCohAbTorisep.
    \]
    Explicitly $\mathrm{ext}_{\tors}$ sends a semi-separated oriented \preAbObjb $C$ to the family cohomology theory $(\mathbf{C}_{\tors},\bH_{\bullet}(-,C))$.
\end{notation}
\begin{corollary}\label{cor:pal-stacks-Fam-Coh-adjunction}
    The functors from \Cref{lem:coeff-T-factors-through-sep-preAb} and \Cref{not:torsion-extend-then-family-coh} fit into an adjunction
    \[
        \mathrm{ext}_{\tors}\colon (\preAb{\Stk}^{\ori}_{\sep,\inj})^{\op}\rightleftarrows \FamCohAbTorisep\noloc \coeff_{\cT}.
    \]
\end{corollary}
\begin{proof}
    We restrict the torsion extension adjunction \Cref{thm:torsion-extension-Glo} to the subcategories of spanned by morphisms \monicb on underling \preAbObjs. We obtain the required adjunction by taking opposite categories and using the identification 
    \[
        \coeff\colon \CohoDAb\isoo \Fun(\Gloab,\Stk)^{\op}.
    \]
    from \Cref{thm:affine-cohomology-theories-Ab}.
\end{proof}
\section{Curval \preAbObjs}
\label{sec:qcoh-cohfam}
In this section we introduce our main definition, \emph{curval pal objects.} Moreover, we recall globally equivariant homotopy theory and explain how the category of \abglRings embeds into the category of oriented curval pal objects in $\oAff$.
\subsection{Motivation and overview}\label{sec:curval_motivation}
We begin with an informal discussion of the constructions of this section. Formal definitions and statements of theorems will largely be omitted, but appear in the following subsections.

Recall that in the previous section we associated to any preoriented \preAbObjb $C$ a family of cohomology theories
\[
\bH_A(-,C)\colon \Spc_A^{\omega} \to \aff_{/\bm{C}_{\tors}(A)}
\]
on all compact abelian Lie groups, together with a collection of change of group transformations. As we saw, the properties of the family cohomology theory $\bH_\bullet(-,C)$ are intimately connected to that of $C$. For example, we saw that if $C$ is semi-separated, then the functors 
\begin{equation}\label{eq:T-cohom}
\bH_T(-,C)\colon \An_T^\omega \to \aff_{/\bm{C}(T)}
\end{equation}
respect restrictions and preserve products if and only if $C$ is oriented. 

The category of affine maps to $\bm{C}(T)$ is contravariantly equivalent to commutative algebras in the category $\bQ(\bm{C}(T))$ of quasi-coherent sheaves on $\bm{C}(T)$. 
Under this equivalence, the product in $\aff_{/\bm{C}(T)}$ corresponds to the coproduct in $\CAlg(\bQ(\bm{C}(T)))$, which is computed by the tensor product in $\bQ(\bm{C}(T))$. Using this and that the diagonal makes every $T$-anima  canonically into a comonoid, a coproduct preserving functor 
\[
(\An_T^{\omega})^{\op} \to \CAlg \bQ(\bm{C}(T))
\]
is equivalent to a symmetric monoidal functor 
\[
(\An_T^{\omega})^{\op}\to \bQ(\bm{C}(T)).\footnote{To make this observation formal, one appeals to the universal property of the cocartesian monoidal structure on $(\An_T^{\omega})^{\op}$, see \cref{prop:different-descriptions-of-unstable-family-cohomology-theories}.}
\]
So we can reinterpret the functors $(\ref{eq:T-cohom})$ as a natural collection of symmetric monoidal functors
\begin{equation}\label{eq:AntoQCoh}
\bH_T(-,C)\colon (\An_T^\omega)^{\op} \to \bQ(\bm{C}(T)).
\end{equation}
Postcomposing with global sections, yields a natural collection of cohomology theories 
\[ (\An_T^{\omega})^{\op} \to \Sp.\]
\begin{motquestion*}When are the cohomology theories represented by a compatible family of genuine $T$-ring spectra, i.e.\ an \abglRing?\end{motquestion*}

As a necessary first step, we investigate in this section when the functors \eqref{eq:AntoQCoh} extend to cohomology theories from compact $T$-spaces to compact $T$-\emph{spectra}. By the universal property of $T$-spectra, this is precisely the case when the reduced cohomology of the representation sphere $S^V$ is invertible for all representations $V$ of $T$. 

Note that since the theories $\bH_T(-,C)$ are natural in $T$ and satisfy K\"unneth, it suffices to show that the reduced cohomology of the tautological $\bT$-representation is invertible in $\bQ(C(\Z))$. Unwinding the definitions, we find that the reduced cohomology of the tautological $\bT$-representation is precisely the augmentation ideal:
\begin{align*}
    \cO(-e) := \fib(\unit_{C(\Z)} \to e_*\unit_{C(0)}) \qin \bQ(C(\Z)),
\end{align*}
where $e\colon C(0)\to C(\Z)$ still denotes the identity section of $C$. In other words, the family cohomology theory associated to a semi-separated oriented \preAbObjb extends to a stable family cohomology theory on tori if and only if the augmentation ideal of $C$ is an invertible object of $\bQ(C(\Z))$. This condition is so fundamental that we make the following definition.

\begin{definition}
Let $C$ be a semi-separated \hyperref[defn:preAb-object]{\preAbObj}. We say that $C$ is a \tdef{curval} if the augmentation ideal $\cO(-e)$ is an invertible object of $\bQ(C(\Z))$.
\end{definition}

\begin{remark}
The adjective curval is supposed to suggest that $C$ is reminiscent of an algebraic curve. Suppose that $C$ was actually a smooth group scheme. Then the number of local generators of the augmentation ideal sheaf corresponds to its relative dimension over its base. Since we are requiring $\cO(-e)$ to be a line bundle, this implies that $C$ is of relative dimension one and so a (relative) algebraic curve.

Examples of curval pals include elliptic curves, formal groups and $1$-dimensional tori; see \cref{sec_5examples}.
\end{remark}

Let $C$ be an oriented curval \preAbObj. By the discussion above, we obtain multiplicative cohomology theories 
\[
\bH_T(-,C)\colon (\Sp_T^\omega)^{\op}\to \bQ(\bm{C}(T)),
\]
on $T$-spectra, naturally in $T\in \Tori$.
As above, consider the composite 
\[
(\Sp_T^\omega)^{\op}\xrightarrow{\bH_T(-,C)} \bQ(\bm{C}(T))\xrightarrow{\Gamma(\bm{C}(T),-)} \Sp
\]
of $\bH_T(-,C)$ by the global sections functor, which is a lax symmetric monoidal finite limit preserving functor to $\Sp$. By a higher categorical form of Brown representability this is necessarily represented by a commutative algebra in $T$-spectra $\Gamma_T(C)\in \CAlg(\Sp_T)$.

One can show that the naturality of $\bH_T(-,C)$ in $T\in \Tori$ implies that the $T$-spectra $\Gamma_T(C)$ come equipped with comparison maps 
\[
\alpha^*\Gamma_{T'}(C)\to \Gamma_T(C)
\]for every map $\alpha \colon T\to T'$ of tori. Moreover, the induction isomorphism implies that this map is an isomorphism when $\alpha$ is injective. As we will recall in more detail below, by combining the main result of \cite{LNP} with \cite[Theorem 4.7]{GLP}, this is equivalently a \abglRingb $\Gamma_{\gl}(C) \in \CAlg(\Spglab)$, where $\Spglab$ is a the category of global spectra for the family of compact abelian Lie groups, in the sense of \cite{schwede2018global}.

We follow \cite{GLP} in calling $\Gamma_{\gl}(C)$ the \emph{genuine global sections} of $C$. A major contribution of this section is to show that $\Gamma_{\gl}$ deserves its name, by proving that taking genuine global sections is actually adjoint to something akin to taking $\Spec$ of an \abglRing $R_{\gl}$. To make this precise we have to work in the categorical setting, i.e.~we associate $R_{\gl}$ a curval pal in $\oAff$. Denoting by $\{R_A\}_{A\in \Gloab}$ the family of $A$-spectra associated to $R_{\gl}$, we may consider the functor
\[
\Mod_{R_\bullet}\colon \Glori\to \oAff, \quad \Bgl{T}\mapsto \Mod_{R_T}(\Sp_T).
\]
Our main observation is that $\Mod_{R_\bullet}$ is in fact an oriented curval \preAbObjb in $\oAff$, and that this functor defines a fully faithful left adjoint to the functor $\Gamma_{\gl}$. In the theorem below $\glGrp_{\cat}^{\ori,\inj}$ denotes the category of oriented curval \preAbObjsb in $\oAff$ and monic morphisms thereof.

\begin{theorem}[\cref{thm:ur-adjunction}]
The previously constructed functors are mutually adjoint
\[
\Mod_{\bullet}\colon \CAlg(\Spglab)\rightleftarrows (\glGrp_{\cat}^{\ori,\inj})^{\op}\noloc \Gamma_{\gl}
\]
and $\Mod_{\bullet}$ is fully faithful.
\end{theorem}

\begin{remark}
One subtlety which we believe is worth emphasizing is that given a \abglRingb $R_{\gl}$, the torsion extension of the \preAbObjb $\Mod_{R_\bullet}$ is \emph{not} the obvious functor
\[
\Mod_{R_\bullet}\colon \Gloab \to \oAff, \quad \Bgl{A} \mapsto \Mod_{R_A}(\Sp_A)
\]
In other words, the square 
\[\begin{tikzcd}
	{\Sp_{C_n}} & {\Sp_\bT} \\
	\Sp & {\Sp_\bT}
	\arrow[from=1-1, to=1-2]
	\arrow[from=1-1, to=2-1]
	\arrow["{[n]^*}", from=1-2, to=2-2]
	\arrow[from=2-1, to=2-2]
\end{tikzcd}\]
is \emph{not} a pullback in $\oAff$.
\end{remark}

This fact is a source of complexity in the proof of the theorem above, which would otherwise follow immediately from the results of \cref{sec:families}. Nevertheless, the results in this section rely heavily on this appendix, which collects many technical details which we omit here. The reader may benefit from reading the introduction of \cref{sec:families}, and its body whenever they desire more details in the remainder of this section.

\subsection{Curval pals in \texorpdfstring{$\oAff$}{1Aff}}

As the motivation above hopefully makes clear, most of the crucial constructions are most naturally phrased for \preAbObjsb in $\oAff\coloneqq \CAlg(\PrLst)^{\op}$. In \cref{sec:general_curval_pals} we will push \preAbObjsb in any $\Stk$ along the functor $\bQ(-)$ to obtain the analogous constructions for any $\Stk$. Therefore, in this subsection, just as in real life, all our pals are really into cats.

\subsection{Family cohomology theories on tori}
Since $\aff_{/\cX} \simeq \CAlg(\cX)^{\op}$ for every $\cX\in \oAff$, the cohomology theories 
\[\left\{\bH_{T}(-,C)\colon \Spc_T^{\omega}\too \aff_{/\bm{C}(T)}\right\}_{\Bgl{T}\in \Glori}\]
associated to an oriented semi-separated \preAbObj $C$ are equivalently encoded as a family
\[
\left\{\bH_{T}(-,C)\colon (\Spc_T^{\omega})^{\op}\too \bm{C}(T)\right\}_{\Bgl{T}\in \Glori}
\]
of strong monoidal functors. Because the $\bH_{T}(-,C)$ satisfy the GKV-axioms, these functors are also \emph{strictly} natural in $T$. This allows us to simply define the category of such family cohomology theories as follows.


Let $\Cat^{\otimes}$ denote the category of symmetric monoidal large categories and symmetric monoidal functors.
\begin{definition}\label{defn:tori-oriented-tori-family-cohomology}
    We consider the (non-full) subcategory  $$\mdef{\FamCohTorisep} \subset \Fun(\Glori^{\op},\Cat^{\otimes})_{(\Spc^{\omega}_{\bullet})^{\op}/}$$
    whose objects $\bH_{\bullet}(-)\colon \Spc_{\bullet}^{\omega,\op}\Rightarrow \cC_{\bullet}$ satisfy the following additional properties:
    \begin{enumerate}[label=(\alph*)]
        \item The functor $\cC_{\bullet}$ factors through the subcategory $\CAlg(\PrLst)\subseteq \Cat^{\otimes}$ and $\cC_{\bullet}$ sends any split injection of tori to an affine morphism.
        \item For each $T\in \Tori$, the functor $\bH_T(-)\colon \Spc_T^{\omega,\op}\to \cC_T$ preserves finite limits.
        \item \emph{Induction axiom:} For any injective map of tori $\alpha\colon H\to T$, the Beck-Chevalley transformation 
        \[
            \bH_T(\Ind_H^T(-))\Rightarrow \alpha_*\bH_H(-) \; \text{is an equivalence of functors $\Spc_H^{\omega,\op}\to \cC_T$.}
        \]
         Here $\alpha_*$ denotes the right adjoint of $\alpha^*\coloneqq \cC_{\alpha}$.
    \end{enumerate}
    For morphisms  
    \[\begin{tikzcd}
	   & {(\Spc_\bullet^{\omega})^{\op}} & \\
	{\cC_\bullet} && {\cD_\bullet}
	\arrow["{\bH_\bullet}"', from=1-2, to=2-1]
	\arrow["{\bH_\bullet'}", from=1-2, to=2-3]
	\arrow[from=2-1, to=2-3]
    \end{tikzcd}\] 
    in the slice category we require that the functor $\cC_T\to \cD_T$ is a left adjoint for all $T\in \Tori$.
\end{definition}

\begin{remark} 
We could alternatively have first defined the category $\mathrm{FamCoh}_{\cT}$
of family cohomology theories indexed by the family of tori $\cT$ exactly as we defined $\CohoAb$ in   \Cref{def:Fam_Coh_Ab_intuitively}, and then imposed semi-separatedness (i.e.\ the condition that restrictions along split injections of tori are affine) and orientability (i.e.\ the symmetric monoidality of the $\bH_{\bullet}$ and their strict naturality in restrictions) as additional properties. It follows from the results of \Cref{sec:families}, see \Cref{prop:different-descriptions-of-unstable-family-cohomology-theories} and \Cref{prop:from-strict-to-lax} in particular, that these approaches are equivalent.
\end{remark}

As the previous remark suggests, we obtain a restriction functor from family cohomology indexed on all compact abelian Lie groups (with the requisite semi-separatedness and orientation requirements) to $\FamCohTorisep$ as defined above.

\begin{lemma}
Suitably translating definitions and restricting along $\Glori^{\op}\to \Gloab^{\op}$ defines a functor 
\[  
\mdef{\Res_{\cT}}\colon \FamCohAbTorisep\too \FamCohTorisep.
\]
\end{lemma}

\begin{proof}
Combining \Cref{prop:from-strict-to-lax} and \Cref{prop:different-descriptions-of-unstable-family-cohomology-theories} for $\cF=\cT$ translates between our two definitions. Then we can simply restrict as claimed. 
\end{proof}

As usual, cohomology theories in $\FamCohTorisep$ are determined by their coefficient functors. The following remark explains how.

\begin{remark}\label{rem:cohomology-at-orbits}
    Let $(\cC, \bH_\bullet)$ be an object of $\FamCohTorisep$ and consider a cartesian diagram of compact abelian Lie groups 
    	\[\begin{tikzcd}[cramped]
    		H && 1 \\
    		T && {T'}
    		\arrow[from=1-1, to=1-3]
    		\arrow["\alpha", hook, from=1-1, to=2-1]
    		\arrow["e"', from=1-3, to=2-3]
    		\arrow["V", from=2-1, to=2-3]
    	\end{tikzcd}\]
    so that $\alpha$ is injective, $T$ is a torus and $V$ is surjective. Then, the induction axiom for $e\colon1\to T'$ provides an equivalence
    \begin{align*}
        \bH_T(T/H) = \bH_T(V^*(T'))\simeq V^*\bH_{T'}(T')= V^*\bH_{T'}(\Ind_1^{T'}(\pt))\isoo V^*e_*\bH_{1}(\pt)=V^*e_*\unit.
    \end{align*}
	in $\cC_T$. Since any $T/H\in \Orb_T$ determines such a diagram, this relation
    \begin{align}\label{cor:cohomology-at-orbits}
    \bH_T(T/H)\; \simeq \;  V^*e_*\unit_{\cC_1} 
    \end{align}
    determines the family of cohomology theories at all orbits.
\end{remark}
To any families of cohomology theories there is an associated \preAbObjb in $\oAff$:
\begin{lemma}\label{lem:coeff-T-factors-through-sep-preAb-for-T-families}
    The functor that extracts the coefficient functor 
    \[
        \coeff \colon \FamCohTorisep\too \Fun(\Glori,\oAff)^{\op} , \qquad(\cC_{\bullet},\bH_{\bullet}(-))\mapsto \cC_{\bullet}
    \]
    factors through oriented semi-separated \preAbObjsb and \monicb morphisms.
\end{lemma}
The argument for this is essentially the same as what we did in \Cref{sec_3:Families_of_Cohomology_Theories} to show that $\coeff_{\cT}$ sends a semi-separated oriented family of $\Ab$-equivariant cohomology theories to a \preAbObj.
\begin{proof}
    Let $(\cC_{\bullet},\bH)$ be a family cohomology theory. To see that $\cC_{\bullet}\colon \Glori^{\op}\to \CAlg(\PrLst)$ is an oriented \preAbObj, we need that the Beck--Chevalley transformations for vertical right adjoint in the following squares
    \[\begin{tikzcd}[cramped]
    	{\cC_{\bT}} && {\cC_1} & {\cC_{\bT}} && {\cC_{\bT^n}} \\
    	{\cC_{1}} && {\cC_1^{S^1}} & {\cC_{1}} && {\cC_{\bT^{n-1}}}
    	\arrow["{e^*}", from=1-1, to=1-3]
    	\arrow["{e^*}"', from=1-1, to=2-1]
    	\arrow["\const"', from=1-3, to=2-3]
    	\arrow["{\pr_n^{*}}", from=1-4, to=1-6]
    	\arrow["{e^*}"', from=1-4, to=2-4]
    	\arrow["{\mathrm{incl}_{n-1}^*}", from=1-6, to=2-6]
    	\arrow["\const"', from=2-1, to=2-3]
    	\arrow[from=2-4, to=2-6]
    \end{tikzcd}\]
    evaluate to equivalences at the monoidal unit, see \Cref{prop:affine-pullbacks}. By the induction axiom these Beck-Chevalley transformations evaluate at the monoial unit to the maps
    \[
        \bH_{1}(\Res^{\bT}_1(\bT))\too \unit^{S^1}\quad \text{and}\quad   \bH_{\bT^n}(\pr_n^*(\bT))\too \bH_{\bT^{n}}(\Ind_{\bT^{n-1}}^{\bT^n}(\pt)).
    \]
    The first map is an equivalence by exactness and the second since 
    $$\Ind_{\bT^{n-1}}^{\bT^n}(\pt)=\bT^n/\bT^{n-1}=\pr_n^*(\bT).$$ 
    Similarly, for a morphisms $\bH\to \bH'$ the induced map of coffecient functors $f\colon\cC\to \cC'$ is \monicb because the Beck-Chevalley transformation for passing to vertical right adjoints in the square 
\[\begin{tikzcd}[cramped]
	{\cC_{\bT}} & {\cC'_{\bT}} \\
	{\cC_1} & {\cC'_1}
	\arrow[from=1-1, to=1-2]
	\arrow["{e^*}"', from=1-1, to=2-1]
	\arrow["{e^*}", from=1-2, to=2-2]
	\arrow[from=2-1, to=2-2]
\end{tikzcd}\]
    evaluates at the unit to the naturality equivalence $f_{\bT}(\bH_{\bT}(\bT))\to\bH_{\bT}'(\bT)$. Here we used the induction axiom $e_*\unit\simeq e_*\bH_{1}(\pt)\simeq \bH_{\bT}(\Ind_1^{\bT}(\pt))=\bH_{\bT}(\bT)$ for $\bH$ and, similarly, for $\bH'$.
\end{proof}

\subsubsection{Families of stable cohomology theories}

We will now explain when an object $(\cC_\bullet,\bH_\bullet(-))$ extends to a family of cohomology theories on equivariant spectra. As we will see, this is the case precisely when the reduced cohomology associated to the representations sphere \phantomsection\label{page:tautological-representation}$S^{\tau}$ of the tautological complex $\bT$-representation is $\otimes$-invertible.

Let $T$ be a torus and let $V$ be an orthogonal $T$-representation. Denote by \phantomsection\label{page:representation-spheres}$S(V)$ the sphere of unit vectors in $V$ as a $T$-space. We recall that the representation sphere $S^V$ is equivalent to the cofiber of the map $S(V)\to \pt$. We denote by $\Sp_T$ the category of genuine $T$-spectra. 
\begin{recollection}
    The suspension spectrum functor $\Sigma^{\infty}_+\colon \Spc_T^{\omega,\op}\to \Sp_T^{\omega,\op}$ enjoys the following universal property. A symmetric monoidal, left exact functor $F\colon \Spc_T^{\omega,\op}\to \cC$ to a stably symmetric monoidal category $\cC$ extends to a symmetric monoidal left exact functor 
\[\begin{tikzcd}[cramped]
	{\Sp_T^{\omega,\op}} & \\
	{\Spc_T^{\omega,\op}} & \cC
	\arrow[dashed, from=1-1, to=2-2]
	\arrow["{\Sigma^{\infty}_+}", from=2-1, to=1-1]
	\arrow[from=2-1, to=2-2]
\end{tikzcd}\]
if and only if for every irreducible complex $T$-representation $V$, the fiber
\[
    F(S^V)\coloneqq \fib(F(\pt)\to F(S(V)))
\]
taken in $\cC$ is $\otimes$-invertible, and in this case the extension is unique. See \cite[Proposition 11.8]{GLP}, which builds off of the results in \cite[Appendix C]{GM1}.
\end{recollection}

We can apply this result to understand when a family of cohomology theories stabilizes. Recall that any irreducible complex representation $V$ of a torus $T$ is a character. In particular it is the restriction along $V\colon T\to \bT$ of the tautological $\bT$-representation $\tau$ which comes from viewing $\bT$ as the unit vectors in $\mathbb{C}$. 

Let $\bH_\bullet(-)\in \FamCohTorisep$ be a family cohomology theory and for a complex irreducible representation define $\bH_T(S^V)$ as in the previous recollection. We observe for any family cohomology theory $(\cC_\bullet,\bH_{\bullet})\in \FamCohTorisep$, 
\[
    \bH_T(S^V) \;  = \bH_T(V^*(S^{\tau})) \, \simeq \, V^* \bH_{\bT}(S^{\tau})
\]
is $\otimes$-invertible if $\bH_{\bT}(S^{\tau})$ is. Moreover, note that $S(\tau)$ is precisely the orbit $\bT/1$. Therefore by \Cref{rem:cohomology-at-orbits} we find that 
\begin{equation}
\bH_\bT(S^{\tau}) \simeq \fib(\unit_{\cC_\bT} \too e_*\unit_{\cC_1}), \label{eq:cohomology-of-taut-sphere-as-augmentation-ideal}
\end{equation}
where the map $\unit\to e_*\unit$ is the unit of the adjunction $e^*\dashv e_*$. We may summarize this discussion as follows.

\begin{definition}\label{glossary:G050b}
We define the (non full) subcategory $$\mdef{\FamCohTstsep} \subset \, \Fun(\Glori^{\op},\Cat^{\otimes})_{(\Sp_{\bullet}^{\omega})^{\op}/}$$  
of stable, semi-separated family cohomology theories analogously to \Cref{defn:tori-oriented-tori-family-cohomology}, but replace $\Spc_{\bullet}$ with $\Sp_{\bullet}$. 
\end{definition}

From the previous discussion we obtain the following criterion for extending a family cohomology theory from equivariant \spacesb to spectra:
\begin{proposition}\label{prop:stabilization-of-family-cohomology-T}
The functor 
\[
\FamCohTstsep\to \FamCohTorisep,\quad \{\bH_{T}\} \mapsto \{\bH_T(\Sigma^\infty_+(-))\}
\]
is fully faithful with essential image those families 
\[
\bH_\bullet\colon (\Spc_{\bullet}^{\omega})^{\op} \to \CAlg(\cC_\bullet)
\] 
such that the fiber
\[
\bH_{\bT}(S^{\tau}) \coloneqq \mathrm{fib}(\bH_{\bT}(\pt)\to \bH_{\bT}(S(\tau))), 
\]
taken in $\cC_{\bT}$, is $\otimes$-invertible.
\end{proposition}
\begin{proof}
    Apply \Cref{thm:stabilization-of-family-cohomology-F} for $\cF = \cT$, together with the observation before the proposition.
\end{proof}

\subsubsection{\SPals}

The results of the previous section lead naturally to the definition of curval \preAbObjs, as defined in \Cref{sec:curval_motivation}.

\begin{definition}
    Let $C$ be a \hyperref[defn:preAb-object]{\preAbObj} in $\oAff$. We denote the identity section by $e\colon C(0)\to C(\Z)$ and consider the augmentation ideal
    \begin{align*}
        \mdef{\cO(-e)} := \fib(\unit_{C(\Z)} \to e_*\unit_{C(0)}) \qin C(\Z).
    \end{align*}
    We say that $C$ is a \tdef{curval} if $C$ is \hyperref[defn:semi-separated]{semi-separated} and $\cO(-e)$ is $\otimes$-invertible. We write 
	\[
	\mdef{\mglGrp_{\cat}} \;\subseteq\; \preAb{\oAff}
	\]
	for the subcategory spanned by \Spalsb in $\oAff$, and similarly with any additional decorations.
\end{definition}

\begin{observation}\label{obs:stabilization-of-family-of-curval-pal}
Let $C$ be a \preAbObjb in $\oAff$, with associated family cohomology theory $\bH_\bullet(-,C)$. Clearly the augmentation ideal $\cO(-e)$ of $C$  agrees with $\bH_\bT(S^\tau,C)$, cf. \Cref{eq:cohomology-of-taut-sphere-as-augmentation-ideal}, and so  a semi-separated oriented \preAbObjb $\bm{C}$ in $\oAff$ is curval if and only if the associated family of cohomology theories (\Cref{sec:informal-ell-cohomology}) at tori stabilize.
\end{observation}

Recall the coreflective adjunction
\[
\mathrm{ext}_{\tors}\colon (\preAb{\Stk}^{\ori}_{\sep,\inj})^{\op}\rightleftarrows \FamCohAbTorisep\noloc \coeff_{\cT}.
\]
from \Cref{cor:pal-stacks-Fam-Coh-adjunction}. We may restrict this to an adjunction on oriented curval \preAbObjs, after which it restricts on the other side to the following subcategory of $\FamCohAbTorisep$.

\begin{definition}\label{glossary:G051}
We define $\mdef{\FamCohAbTstsep}$ as the full subcategory of $\FamCohAbTorisep$ on those $(\bm{C}_f,\bH_\bullet(-,C))$ such that $\bH_{\bT}(S^\tau,C) \coloneqq \mathrm{fib}(\bH_{\bT}(\pt)\to \bH_{\bT}(S(\tau)))$ is invertible.
\end{definition}

 \begin{corollary}\label{cor:pal-stacks-Fam-Coh-adjunction-stable}
The functor $\bm{C}\mapsto  (\bm{C}_{\tors}, \bH_{\bullet}(-,C))$ defines a fully faithful left adjoint
\[
\mathrm{ext}_{\tors}\colon(\glGrp_{\cat}^{\ori,\inj})^{\op}\rightleftarrows \FamCohAbTstsep\noloc \coeff_{\cT}.
\]
of the functor $(\bm{C}_{f}, \bH_{\bullet}(-,C))\mapsto \bm{C}\coloneqq (\bm{C}_f)_{\vert \Glori}$.
\end{corollary}

\begin{notation}\label{not:pal-stack-family}
    The composite functor
    \begin{equation}
        \mdef{\bH_{\bullet}(-,-)}\colon (\glGrp^{\ori,\inj}_{\mathrm{cat}})^{\op}\too[\mathrm{ext}_{\tors}]\FamCohAbTstsep\too[\Res_{\cT}]\FamCohTstsep.\label{eq:st-famcoh-from-gl-grp}
    \end{equation}
    sends $\bm{C}\in \glGrp_{\cat}^{\ori}$ to a natural transformation
    $
        \bH_{\bullet}(-,C)\colon \Sp_{\bullet}^{\omega,\op} \Rightarrow \bm{C}$ of functors $\Glori^{\op}\to \Cat^{\otimes}
    $
    satisfying the exactness and the induction axiom. We warn the reader that we don't use separate notations for $\bH_{\bullet}(-,C)$ and its unstable version $\bH_{\bullet}(\Sigma^{\infty}_+(-),C)$.
\end{notation}
\begin{corollary}\label{cor:T-stable-family-cohomology-as-section}
    We have a commutative diagram
    \begin{equation}\label{eq:factorization-of-coeff}\begin{tikzcd}[cramped]
    	\FamCohAbTstsep && \FamCohTstsep \\
    	&& {(\glGrp_{\cat}^{\ori,\inj})^{\op}}
    	\arrow["{\Res_{\cT}}", from=1-1, to=1-3]
    	\arrow["{\coeff_{\cT}}"', from=1-1, to=2-3]
    	\arrow["\coeff", from=1-3, to=2-3]
    \end{tikzcd}
    \end{equation}
    In particular, the functor $\bH_{\bullet}(-,-)$ is a section of 
    \[
        \coeff\colon \FamCohTstsep \too (\glGrp_{\cat}^{\ori,\inj})^{\op}, \qquad (\cC_{\bullet},\bH_{\bullet}(-))\mapsto \cC_{\bullet}.
    \]
\end{corollary}
\begin{proof}
    The functor $\coeff$ factors through $(\glGrp_{\cat}^{\ori,\inj})^{\op}$ by \Cref{lem:coeff-T-factors-through-sep-preAb-for-T-families}. The diagram clearly commutes.
\end{proof}
\subsection{Genuine global sections of  \Spals}

We now explain how the family cohomology theory associated to an oriented curval \preAbObjb $C$ naturally leads to the construction of an \abglRingb $\Gamma_{\gl}(C)$. We begin by recalling the theory of global spectra and the main results of \cite{LNP}.

\subsubsection{Recollection on global spectra}

The notion of a \enquote{global spectra} grew out of equivariant stable homotopy theory, first appearing in \cite{GreenleesMay1997}. Fundamental examples of global spectra are equivariant topological K-theory and equivariant bordism spectra.

\begin{definition}
Let $\cF$ be a full subcategory of the category of compact Lie groups. We write $\mdef{\Glo_{\cF}}\subseteq \Glo$ for the full subcategory of the global orbit category spanned by global orbits $\Bgl{G}$ with $G\in \cF$.
\end{definition}

Morally, an $\cF$-global spectrum is a compatible family of $G$-equivariant spectra for all compact Lie groups $G\in \cF$ at once. There are multiple ways to make this precise, leading to equivalent definitions of the category of global spectra. Perhaps the most prominent is Schwede's construction \cite{schwede2018global}. For us, the following description due to \citeThm{11.10}{LNP} is convenient.
\begin{definition}\label{glossary:G055}
    We define the symmetric monoidal category of $\cF$-global spectra $\mdef{\SpglF}$ as the partially lax limit of the functor 
    \[
    \Glo_{\cF}^{\op}\to \Catl,\qquad  \Bgl{G}\mapsto \Sp_G
    \]
    from \citeThm{11.10}{LNP}, where the faithful morphisms in the sense of \Cref{def:faithful-map-in-Glo} are marked. The category $\mdef{\SpglF}$ inherits a symmetric monoidal structure via \citeProp{2.9}{GLP}.
\end{definition}

\begin{remark}
    Informally, an object $M_{\gl}\in \SpglF$ consists of a genuine $G$-spectrum $M_G \in \Sp_G$ for each $G\in \cF$, together with a coherent family of morphisms $\{\alpha^*M_G\to M_H\}$ indexed by all maps $\alpha\colon H\to G$ in $\Glo_{\cF}$. The structure map $\alpha^*M_G\to M_H$ is required to be an equivalence whenever $\alpha$ is faithful in $\Glo_{\cF}$. The symmetric monoidal structure of the category $\SpglF$ is \enquote{pointwise}, so that the projection functors
	\[
	\mdef{(-)_G}\colon \SpglF\to \Sp_G, \qquad M_{\gl} \mapsto M_G
	\]
    are symmetric monoidal.
\end{remark}

As mentioned, \cite[Theorem 11.10]{LNP} proves that the definition above agrees with that of \cite{schwede2018global}, see \Cref{exm:global-spectra}. 

For brevity we introduce the following notation in the special case of \phantomsection\label{page:abelian-family}the family of abelian compact lie groups:

\begin{definition}\label{defn:ab-global-ring}
	An \tdef{\abglRing} $R_{\gl}$ is an $\bE_\infty$-algebra in
	$\Spglab$.
\end{definition}
\begin{notation}\label{not:genuine-fixed-point-of-global}
	For an \abglRingb $R_{\gl}$ and a compact abelian Lie group $A$ we write $R_A\in\CAlg(\Sp_A)$ for the
	$A$-restriction of $R_{\gl}$ and
	\[
	R^{\Bgl A}
	=
	\map_{\Spglab}(\Sigma^\infty_+\Bgl A,R_{\gl})
	\simeq
	(R_A)^A
	\]
	for its genuine $A$-fixed points.
\end{notation}

An important observation is that since any compact abelian Lie group embeds in a torus, an \abglRingb are actually determined by its values at tori. The following lemma makes this precise, where we denote by \phantomsection\label{page:torus-family}$\cT$ the family of tori.

\begin{lemma}\label{lem:lax-cofinal-tori-ab}
	The lax cone $\{\Spglab \to \Sp_T\}_{\Bgl{T}\in \Glori}$ induces a symmetric monoidal equivalence
	\[
	\Spglab \too \SpglT, \qquad \{M_A\}_{\Bgl{A}\in\Gloab} \mapsto \{M_T\}_{\Bgl{T}\in\Glori}.
	\]
\end{lemma}

\begin{proof}
Restriction along $\Glori\to \Gloab$ is marked cofinal for the marking by faithful morphisms by \citeEx{4.5 and Theorem 4.16}{GLP}, and so induces an isomorphism on partially lax limits.
\end{proof}

\subsubsection{Genuine Global Sections}

Having established our conventions for global spectra we now describe the genuine global sections of a family cohomology theory $\bH_\bullet\in \FamCohTstsep$.

\begin{convention}\label{glossary:G059}
    To match notation from algebraic geometry, for $\cC\in \oAff$ we call the lax symmetric monoidal functor 
    \[
        \Gamma\coloneqq \map_{\cC}(\unit_{\cC}, -)\colon \cC\to \Sp
    \]
    the \tdef{global sections functor} and write $\Gamma(\cC)=\Gamma(\unit_{\cC})$ for the value at the unit. 
\end{convention}

Recall that for every $T\in \Tori$, the functor $
\bH_{T}(-)\colon (\Sp_{T}^{\omega})^{\op} \too \cC_T$
is symmetric monoidal and finite-limit-preserving. In particular, the composite functor 
\begin{align*}
	   \Gamma(\bH_T(-))\colon (\Sp_{T}^{\omega})^{\op} \too \cC_T \too[\Gamma]\Sp
\end{align*}
is a lax symmetric monoidal left exact functor. Therefore it is \phantomsection\label{page:representing-torus-ring}representable by some 
\[ 
\mdef{\Gamma_T(\bH)}\in \CAlg(\Sp_T),
\] 
see \citeCor{A.4}{GLP}, meaning that there is an equivalence 
\begin{align*}
\map_{\Sp_{T}}(-,\Gamma_T(\bH))\simeq \Gamma(\bH_T(-))
\end{align*}
of functors of the form $(\Sp_T^{\omega})^{\op}\to  \Sp$. Unraveling definitions, one finds that the naturality of the cohomology theories $\bH_T$ in $T$ induce comparison maps $\alpha^* \Gamma_{T'}(\bH)\to \Gamma_{T}(\bH)$ for every map $\alpha\colon T\to T'$ of tori. We show in \ref{thm:lax-morita-left-adjoint-of-modules} that these maps can be built sufficiently naturally, and so we obtain a functor
\begin{align}
    \Gamma_{\gl}\colon \FamCohTstsep\too \CAlg(\SpglT), \qquad \bH_{\bullet}(-)\mapsto \Gamma_{\gl}(\bH)\label{eq:T-family-Brown-representability}
\end{align}
    such that the restriction of $\Gamma_{\gl}(\bH)$ to any $T\in \Tori$ recovers $\Gamma_T(\bH)$.

We may apply this construction to the family cohomology theory associated to an oriented curval \preAbObjb in $\oAff$.

\begin{definition}\label{glossary:G059b}
    We call the composite functor
    \begin{align}\label{eq:genuine-global-section-functor}
		\mdef{\Gamma_{\gl}}\colon (\glGrp_{\cat}^{\ori,\inj})^{\op} \too[\bH_{\bullet}(-,-)] \FamCohTstsep \too[\Gamma_{\gl}]\CAlg(\Sp_{\cT\mkern-3mu\hyphenglobal}) \iso\CAlg(\Spglab), 
\end{align}
    the \tdef{genuine global sections}. The functors are from Equation \eqref{eq:st-famcoh-from-gl-grp} and \eqref{eq:T-family-Brown-representability}. By abuse of notation we reuse the symbol $\Gamma_{\gl}$ from \Cref{eq:T-family-Brown-representability} for the composite functor.
\end{definition}
\begin{remark}
    Let $\bm{C}$ be an oriented \Spalb in $\oAff$. By construction we have a natural equivalence
    \begin{align}
        \Gamma_{\gl}(C)^{\Bgl{T}} \; \simeq \; \Gamma(\bm{C}(T)) \qin \CAlg(\Sp) \label{eq:fixed-points-of-gen-global-secs}
    \end{align}
    identifying the genuine fixed points of the \abglRingb $\Gamma_{\gl}(C)$ (cf. \Cref{not:genuine-fixed-point-of-global}) with the global sections of $\bm{C}(T)$. This equivalence is natural in $\Bgl{T}\in \Glori$ and in \monicb morphisms of oriented \Spals.
\end{remark}
\begin{remark}\label{rem:GLP-genuine-global-sections}
	The \abglRingb $\Gamma_{\gl}(\bm{C})$ naturally agrees with the construction from Gepner-Linskens-Pol \citeThm{12.7}{GLP} applied to the $\cT$-genuine\footnote{That this defines a \emph{$\cT$-genuine} global $2$-ring in the sense of \citeDef{11.10}{GLP} follows from the results of \Cref{sec_3:Families_of_Cohomology_Theories}, in particular the GKV-axioms.} global 2-ring $\cR\coloneqq \Lan (\bm{C})_{\tors}$. This follows because the associated strict families of stable cohomology theories agree by \Cref{rem:relation-to-GLP} and the Gepner-Linskens-Pol construction also represents that family of cohomology theories in the same way we do, compare \citeDef{12.6}{GLP} and \Cref{prop:description-of-global-sections-via-yoneda}. 
\end{remark}

\subsection{The curval associated to an Ab-global \texorpdfstring{$\bE_{\infty}$}{Eoo}-ring}\label{subsection:from-global-rings-to-curval-pals}

Let $R_{\gl}\in \CAlg(\Spglab)$ be an \abglRing. By definition $R_{\gl}$ restricts to a family of $T$-spectra, each of which tautologically determines a stable cohomology theory. In \Cref{secC_global_Morita_theory} we carefully spell out the details, the result of which is a natural transformation
\[
    \mdef{\Hom(-,R_{\bullet})}\colon  \Sp_{\bullet}^{\omega,\op} \Rightarrow \Mod_{R_{\bullet}}(\Sp_{\bullet}),
\]
of functors $\Gloab^{\op}\to \Cat^{\otimes}$, which we call the \tdef{stable family cohomology theory represented by $R_{\gl}$}. With more work, which we reserve for \Cref{secC_global_Morita_theory}, one constructs the following functor.

\begin{lemma}\label{lem:family-represented-by-ab-global-ring}
    There exists a functor
    \[
        (\Mod_{\bullet},\Hom)\colon \CAlg(\Spglab)\too \FamCohAbTstsep,
    \]
    sending $R_{\gl}$ to the stable family cohomology theory it represents.
\end{lemma}

\begin{proof}
    The details of the construction and its functoriality in maps of global rings is given in \Cref{secC_global_Morita_theory}, see specifically \Cref{thm:lax-morita-left-adjoint-of-modules}. However we must additionally check the additional separateness axiom imposed in \ref{defn:tori-oriented-tori-family-cohomology}.(a), which asks that for any split injective morphism $\alpha\colon H\to A$ of tori, the restriction functor $\alpha^*\colon \Mod_{R_A}(\Sp_A)\to \Mod_{R_H}(\Sp_H)$ is affine. We check the criteria for affineness from \Cref{rec:taking-modules-as-left-adjoint}.
	Because $\alpha^*$ is a symmetric monoidal functor of rigidly compactly generated categories, the projection formula is automatic. Its right adjoint functor $\alpha_*\colon  \Mod_{R_H}(\Sp_H)\to \Mod_{R_A}(\Sp_A)$ preserves small colimits by the Wirthmüller isomorphism. Finally, the chosen splitting of $\alpha$ induces a retraction of $\alpha_*$, so $\alpha_*$ is conservative.
\end{proof}
\begin{notation}
    We use the following notation for the composite functor 
    \[
        \mdef{\Mod_{\bullet}}\colon \CAlg(\Spglab)\too[(\Mod_{\bullet},\Hom)] \FamCohAbTstsep \too[\coeff_{\cT}] (\glGrp_{\cat}^{\ori,\inj})^{\op}.
    \]  
    It sends an \abglRingb $R_{\gl}$ to the oriented \Spalb $\Bgl{T}\mapsto \Mod_{R_T}(\Sp_T)$.
\end{notation}

\subsubsection{The $(\Mod_\bullet,\Gamma_{\gl})$-adjunction}

Our goal now is to prove the following theorem:
\begin{theorem}\label{thm:ur-adjunction}
    The previously constructed functors are mutually adjoint
    \[
        \Mod_{\bullet}\colon \CAlg(\Spglab)\rightleftarrows (\glGrp_{\cat}^{\ori,\inj})^{\op}\noloc \Gamma_{\gl}
    \]
    and $\Mod_{\bullet}$ is fully faithful.
\end{theorem}
We will describe the image of the fully faithful left adjoint in \Cref{cor:criterion-for-equivariant-affiness}.
\begin{motivation}\label{mot:proof-of-ur-adjunction}
    To prove the theorem \ref{thm:ur-adjunction} we use the general principal contained in \Cref{lem:bousfield-adjunction-detection}. In particular we will construct a natural transformation $\bar{\epsilon}\colon \Mod_{\bullet}\circ \Gamma_{\gl}\Rightarrow \id$ and show the following three properties:
    \begin{enumerate}
        \item For any $R_{\gl}\in \CAlg(\Spglab)$ the map $\bar{\epsilon}_{\Mod_{R_{\gl}}}$ is an equivalence.
        \item For any $\bm{C}\in \glGrp_{\cat}^{\ori,\inj}$ the map $\Gamma_{\gl}(\bar{\epsilon}_{\bm{C}})$ is an equivalence. 
        \item The composite $\Gamma_{\gl}\circ \Mod_{\bullet}$ is an equivalence. 
    \end{enumerate}
    This implies \Cref{thm:ur-adjunction} and, moreover, shows that $\bar{\epsilon}$ can be taken as a counit of this adjunction.
\end{motivation}

To construct the counit $\bar{\epsilon}$ we begin with the following observation:
\begin{observation}
The co-reflective adjunctions 
\[
\Mod_{\bullet}(\Sp_T)\colon \CAlg(\Sp_T) \rightleftarrows \CAlg(\PrLst)_{\Sp_T/} 
\]
from \Cref{rec:taking-modules-as-left-adjoint} taken together induce an adjunction
\begin{equation}
(\Mod_{\bullet},\Hom)\colon \CAlg(\SpglT) \rightleftarrows \FamCohTstsep\noloc \Gamma_{\gl} \label{eq:morita-adjunction-Tori}
\end{equation}
after passing to partially lax limits. Our choice of notation is not misleading, since:
\begin{enumerate}
\item the right adjoint is precisely the genuine global sections functor from \Cref{eq:T-family-Brown-representability};
\item the left adjoint factors as a composite 
    \[
        \CAlg(\SpglT)\osi \CAlg(\Spglab) \too \FamCohAbTstsep \too[\Res_{\cT}] \FamCohTstsep 
    \]
    where the middle functor is from \Cref{lem:family-represented-by-ab-global-ring};
\end{enumerate}
Moreover, the left adjoint is again fully faithful. Note also that $\Mod_{\bullet}\in \preAb{\oAff}$ is semi-separated by \Cref{lem:family-represented-by-ab-global-ring}. 
\end{observation}

\begin{remark}
We spell out all the details, proving formally that an adjunction as claimed above exists, in \Cref{secC_global_Morita_theory}. 
\end{remark}

We denote the counit of the adjunction by $\mdef{\epsilon}$. We explain how the counit is constructed now, because this is useful for the proof of \Cref{thm:ur-adjunction}.
\begin{remark}\label{rem:adjunction-counit-as-affine-factorization}
    For any family of cohomology theories $\bH_{\bullet}$ the adjunction counit evaluates at any $\Bgl{T}\in \Glori$ to a functor 
    \[
        \epsilon_{\bH}(T)\colon \Mod_{\Gamma_{T}(\bH)}(\Sp_T)\too \cC_{T}.
    \]
    To construct this functor we first consider the Ind-extension of $\bH_{T}(\bD(-))\colon \Sp^{\omega}_T\to \cC_T$.\footnote{Here $\bD\colon \Sp_T^\omega\to (\Sp_T^\omega)^{\op}$ denotes the functor taking monoidal dual in the category $\Sp_T^\omega$, also known as Spanier--Whitehead duality.} This lies in $\CAlg(\PrLst)$, and so we may uniquely factor it into an affine morphism (\Cref{defn:affine-morphism-of-2-rings}) followed by a functor whose right adjoint preserves the monoidal unit, see \Cref{prop:factorization-system-in-affine-ctxt}:
    \[
        \Ind(\bH_{T}(\bD(-)))\colon \Sp_T\too[\in \aff]\Mod_{\Gamma_{T}(\bH)}(\Sp_T)\too[\epsilon_{\bH}(T)] \cC_{T}.
    \]
    The latter map is the adjunction counit at $T$. For more details see \Cref{constr-counit-of-genuine-global-sections}.
\end{remark}

\begin{construction}\label{constr:counit-ur-adjunction}To implement the proof strategy from \Cref{mot:proof-of-ur-adjunction} we start by defining the natural transformation $\bar{\epsilon}$ as the whiskering along the following diagram
\[\begin{tikzcd}[cramped,column sep=scriptsize]
	&&& {\CAlg(\SpglT)} && \\
	\\
	{(\glGrp_{\cat}^{\inj,\ori})^{\op}} && \FamCohTstsep && \FamCohTstsep & {(\glGrp_{\cat}^{\inj,\ori})^{\op}}
	\arrow["{(\Mod_{\bullet},\Hom)}"{description}, from=1-4, to=3-5]
	\arrow["{\Mod_{\bullet }}", from=1-4, to=3-6]
	\arrow["{\Gamma_{\gl}}", from=3-1, to=1-4]
	\arrow["{\bH_{\bullet}(-,-)}"', from=3-1, to=3-3]
	\arrow["{\Gamma_{\gl}}"{description}, from=3-3, to=1-4]
	\arrow[""{name=0, anchor=center, inner sep=0}, "\id"', from=3-3, to=3-5]
	\arrow["\coeff"', from=3-5, to=3-6]
	\arrow["\epsilon", shorten =2mm, Rightarrow, from=1-4, to=0]
\end{tikzcd}\]
where the lower horizontal composition is the identity by \Cref{cor:T-stable-family-cohomology-as-section}.
\end{construction}
\begin{proof}[Proof of \Cref{thm:ur-adjunction}]
    We claim that it suffices to prove the two Lemmas \ref{lem:Gamma-gl-of-Mod-is-id} and \ref{lem:Gamma-gl-eps-is-equiv}, which appear below. Indeed, $\epsilon$ is the counit of a \emph{coreflective} adjunction and together with \Cref{lem:Gamma-gl-of-Mod-is-id} this readily implies that both $\bar{\epsilon}_{\Mod_{\bullet}}$ and $\Gamma_{\gl}\circ \Mod_{\bullet}$ are equivalence. By \Cref{lem:Gamma-gl-eps-is-equiv}, the natural transformation $\Gamma_{\gl}(\bar{\epsilon})$ is an equivalence. Therefore we have verified the conditions of \Cref{lem:bousfield-adjunction-detection}.
\end{proof}
\begin{remark}
    We conclude from the prove that the \Cref{constr-counit-of-genuine-global-sections} defines a counit of the adjunction in \Cref{thm:ur-adjunction}.
\end{remark}
\begin{lemma}\label{lem:Gamma-gl-of-Mod-is-id}
    There is a natural transformation making the diagram 
    \[\begin{tikzcd}[cramped]
    	& {\CAlg(\SpglT)} & \\
    	{(\glGrp_{\cat}^{\ori,\inj})^{\op}} && \FamCohTstsep
    	\arrow["{\Mod_{\bullet}}"', from=1-2, to=2-1]
    	\arrow["{(\Mod_{\bullet},\Hom)}", from=1-2, to=2-3]
    	\arrow["{\bH_{\bullet}(-,-)}"', from=2-1, to=2-3]
    \end{tikzcd}\]
    commute. 
\end{lemma}

We recall that the composite above passes to family cohomology theory associated to the torsion extension of the restriction of $R_{\gl}\in\CAlg(\SpglT)$ to tori, while the right functor passes directly to the family cohomology theory represented by $R_{\gl}$. Therefore there is something to show. 

\begin{proof}
    Consider the counit of the coreflective adjunction
    \[\begin{tikzcd}[cramped]
    	& {(\glGrp_{\cat}^{\ori,\inj})^{\op}} & \\
    	\FamCohAbTstsep && \FamCohAbTstsep
    	\arrow["{\ext_{\tors}}", from=1-2, to=2-3]
    	\arrow["\coeff_{\cT}", from=2-1, to=1-2]
    	\arrow[""{name=0, anchor=center, inner sep=0}, "\id"{description}, from=2-1, to=2-3]
    	\arrow["c", shorten=3mm, Rightarrow, from=1-2, to=0]
    \end{tikzcd}\]
    from \Cref{cor:pal-stacks-Fam-Coh-adjunction-stable}. Because we are considering a slice category, the functor 
    $$\coeff\colon \FamCohTstsep\to (\glGrp_{\cat}^{\ori,\inj})^{\op}$$ is conservative. Therefore, since $(\coeff\circ\Res_{\cT})(c)$ is clearly an equivalence, the natural transformation 
    $\Res_{\cT}(c)\colon  \bH_{\bullet}(-,\coeff_{\cT}(-))\Rightarrow \Res_{\cT}$ is an equivalence of functors $\FamCohAbTstsep\to \FamCohTstsep$.
    Pre-whiskering with the functor $(\Mod_{\bullet},\Hom)$ from \Cref{lem:family-represented-by-ab-global-ring} provides the required filler.
\end{proof}
\begin{lemma}\label{lem:Gamma-gl-eps-is-equiv}
    For any oriented \Spalb in $\oAff$ the map 
    \[
        \Gamma_{\gl}(\bar{\epsilon}_{\bm{C}})\colon \Gamma_{\gl}(\Mod_{\Gamma_{\gl}(\bm{C})})\too \Gamma_{\gl}(\bm{C})
    \]
    is an equivalence of \abglRings. 
\end{lemma}
\begin{proof}
    Let $f\colon \bm{C}\to \bm{D}$ be a morphism in $(\glGrp_{\cat}^{\ori,\inj})^{\op}$ and $T\in \Tori$. Suppose that $\bm{C}(T)\to \bm{D}(T)$ lies in the orthogonal of the class of affine morphisms. We claim that $\Gamma_{T}(f)$ is an equivalence. Note that the claim implies the lemma when applied to the adjunction counit $f=
    \bar{\epsilon}_{\bm{C}}$. To prove the claim it suffices to show that for any map $(\bm{C},\bH)\to (\bm{D},\bH')$ in $\FamCohTstsep$ lifting $f$, the induced map $\Gamma_T(\bH)\to \Gamma_T(\bH')$ is an equivalence. But by \Cref{rem:adjunction-counit-as-affine-factorization} we have a diagram
    \[\begin{tikzcd}[cramped]
    	& {\Sp_{T}} & \\
    	{\Mod_{\Gamma_{T}(\bH)}(\Sp_T)} && {\Mod_{\Gamma_{T}(\bH')}(\Sp_T)} \\
    	{\bm{C}(T)} && {\bm{D}(T)}
    	\arrow["{\in\Aff}"', from=1-2, to=2-1]
    	\arrow["{\in \Aff}", from=1-2, to=2-3]
    	\arrow["\perpAff", from=2-1, to=3-1]
    	\arrow["\perpAff", from=2-3, to=3-3]
    	\arrow["\perpAff", from=3-1, to=3-3]
    \end{tikzcd}\]
    and the result follows by uniqueness of affine factorization.
\end{proof}
\subsection{Curval pals in algebraic geometry}\label{sec:general_curval_pals}

We now briefly extend our definitions and constructions to \preAbObjsb to a general category of stacks satisfying the standard axioms from \Cref{defn:geometric-context}.

We say that a semi-separated \preAbObjb $C$ in stacks is curval if $\bQ(C)$ is curval in $\oAff$:
\begin{definition}\label{glossary:G033}\label{glossary:G033b}
    Let $C$ be a \hyperref[defn:preAb-object]{\preAbObj} in $\Stk$. We denote the identity section by $e\colon C(0)\to C(\Z)$ and consider the augmentation ideal
    \begin{align*}
        \mdef{\cO(-e)} := \fib(\unit \to e_*\unit) \qin \bQ (C(\Z)).
    \end{align*}
    We say that $C$ is a \tdef{curval} 
    if $C$ is \hyperref[defn:semi-separated]{semi-separated} and $\cO(-e)$ is $\otimes$-invertible.
    We write 
    \[
    \mdef{\mglGrp(\Stk)}\subset \preAb{\Stk}
    \]
    for the subcategory of \Spalsb in $\Stk$, and similarly with the \monicb and oriented decorations. 
\end{definition}
We have a convenient characterization of \monicb morphisms in stacks.
\begin{lemma}\label{lem:monic-morphism-in-AG-context}
	Let $f\colon C\to D$ be a morphism of \hyperref[defn:semi-separated]{semi-separated} \hyperref[defn:preAb-object]{\preAbObjs} in stacks. Then \ref{item:taut-ideal-preserving} implies \ref{item:taut-ideal-beck-chevalley}, and \ref{item:taut-ideal-beck-chevalley} and \ref{item:taut-ideal-pullback} are equivalent. If, in addition, $\Stk$ satisfies the stronger assumptions of \Cref{conv:affine-context}, then the following three conditions are equivalent:
	\begin{enumerate}[label=\alph*)]
		\item\label{item:taut-ideal-preserving} $f$ is \hyperref[defn:monic-morphism-of-pre-Ab-Obj]{monic}, that is, the square
		\begin{equation}\label{diag:taut-ideal-preserving-square}\begin{tikzcd}[cramped]
				{C(0)} && {D(0)} \\
				{C(\Z)} && {D(\Z)}
				\arrow["f", from=1-1, to=1-3]
				\arrow["e"', from=1-1, to=2-1]
				\arrow["e"', from=1-3, to=2-3]
				\arrow["f", from=2-1, to=2-3]
		\end{tikzcd}\end{equation}
		is cartesian.
		\item\label{item:taut-ideal-beck-chevalley} The Beck-Chevalley transformation
		$
		f^* e_* \Rightarrow e_*f^*
		$
		associated to the square (\ref{diag:taut-ideal-preserving-square}) 
		evaluates to an equivalence $f^* e_*\unit \iso e_*\unit$ at the unit.
		\item \label{item:taut-ideal-pullback} The Beck-Chevalley transformation
		$
		f^* e_* \Rightarrow e_*f^*
		$
		associated to the square (\ref{diag:taut-ideal-preserving-square}) induces an equivalence of ideal sheaves
		\[
		f^*\cO(-e) \isoo  \cO(-e) 
		\]
		in $\bQ(C(\Z))$. 
	\end{enumerate} 
\end{lemma}
\begin{proof}
	Affine base change (\Cref{defn:geometric-context}) shows that \ref{item:taut-ideal-preserving} implies \ref{item:taut-ideal-beck-chevalley}.
	The equivalence of \ref{item:taut-ideal-beck-chevalley} and \ref{item:taut-ideal-pullback} is obtained by inspecting a morphism of fiber sequences
	\[\begin{tikzcd}[cramped]
		{f^*\cO(-e)} && {f^*\unit} && {f^*e_*\unit} \\
		{\cO(-e)} && \unit && {e_*\unit}
		\arrow[from=1-1, to=1-3]
		\arrow[from=1-1, to=2-1]
		\arrow[from=1-3, to=1-5]
		\arrow["\simeq", from=1-3, to=2-3]
		\arrow[from=1-5, to=2-5]
		\arrow[from=2-1, to=2-3]
		\arrow[from=2-3, to=2-5]
	\end{tikzcd}\]
	Suppose now that $\Stk$ satisfies \Cref{conv:affine-context}. Since both identity sections are affine, the square (\ref{diag:taut-ideal-preserving-square}) is cartesian if and only if the canonical comparison
	\[
		C(0)\longrightarrow C(\Z)\times_{D(\Z)}D(0)
	\]
	is an equivalence in $\aff_{/C(\Z)}$. Under the equivalence
	\[
		\bigl(\aff_{/C(\Z)}\bigr)^{\op}\simeq \CAlg\bigl(\bQ(C(\Z))\bigr)
	\]
	from \Cref{conv:affine-context}, this is precisely the map in \ref{item:taut-ideal-beck-chevalley}. Thus \ref{item:taut-ideal-beck-chevalley} implies \ref{item:taut-ideal-preserving} under the stronger assumptions.
\end{proof}
Recall that the quasi-coherent sheaf functor $\bQ\colon \Stk\to \oAff$ preserves pullbacks squares whenever two opposite sites are affine. Using this we proved in \Cref{prop:pushing-pre-Ab-object-to-2-rings} that applying $\bQ$ to a semi-separated \preAbObjb in stacks gives a semi-separated \preAbObjb in $\oAff$. The same reasoning implies that applying $\bQ$ sends \monicb morphisms of semi-separated \preAbObjb to \monicb morphisms. 
\begin{proposition}\label{prop:pushing-S-pal-to-2-rings}
	Applying $\bQ$ induces a functor 
	\[
		\bQ\colon \glGrp(\Stk)^{\ori,\inj}\to \glGrp^{\ori,\inj}_{\cat}.
	\]
\end{proposition}
\begin{proof}
    By definition, a preoriented semi-separated \preAbObjb in stacks $\bm{C}$ is oriented and curval if and only if $\bQ(\bm{C})$ oriented and curval.
\end{proof}
\begin{notation}
    We call the composite functor 
    \[
        (\glGrp(\Stk)^{\ori,\inj})^{\op}\too[\bQ](\glGrp^{\ori,\inj}_{\cat})^{\op}\too[\Gamma_{\gl}] \CAlg(\Spglab)
    \]
    \tdef{genuine global sections} and denote it by $\mdef{\Gamma_{\gl}}$. By similar abuse of notation we denote the image of $\bm{C}$ under the composite functor
    \[
        (\glGrp(\Stk)^{\ori,\inj})^{\op}\too[\bQ](\glGrp^{\ori,\inj}_{\cat})^{\op}\too[\bH_{\bullet}(-,-)] \FamCohTstsep
    \]
    by $\mdef{\bH_{\bullet}(-,C)}\colon \Sp_{\bullet}^{\omega,\op}\Rightarrow \bQ(\bm{C}(\bullet))$. 
\end{notation}

\subsubsection{The (co)homology theory represented by genuine global sections}

We end this by making explicit the relationship between the family of equivariant cohomology theories $\bH_{\bullet}(-,C)$ and the cohomology theory represented by the genuine global sections of $\bm{C}$. We begin by making the counit of the adjunction \ref{thm:ur-adjunction} explicit:
\begin{definition}\label{defn:homology-theory-of-s-pal}
    Let $\bm{C}$ be an oriented \Spalb in $\Stk$ and let $T$ be a torus. Following \citeDef{3.19}{DaviesLinskensTokic} we denote the Ind extension of the composite  
    \[
        \bH_T(\bD(-),C)\colon \Sp_T^{\omega} \too[\bD] \Sp_T^{\omega,\op}\too[\bH_T(-,C)] \bQ(\bm{C}(T))
    \]
    by $\mdef{\unit_{\bm{C}(T)}\otimes -}\colon \Sp_T\to \bQ(\bm{C}(T))$. Here, $\bD$ is Spanier--Whitehead duality. By \Cref{prop:factorization-system-in-affine-ctxt}, we may uniquely factor the morphism $\unit_{\bm{C}(T)}\otimes -$
    in $\CAlg(\PrLst)$ into an affine morphism (\Cref{defn:affine-morphism-of-2-rings}) followed by a morphism whose right adjoint preserves the monoidal unit. Unwinding definitions, see \cref{constr:counit-ur-adjunction}, the affine morphism is 
    \[
        \Gamma_T(C)\otimes-\colon \Sp_T\too  \Mod_{\Gamma_T(C)}(\Sp_T).
    \]
    We denote the second functor by 
    \[
    \mdef{\unit_{\bm{C}(T)}\otimes_{\Gamma} -}\colon \Mod_{\Gamma_T(C)}(\Sp_T) \too\bQ(\bm{C}(T))
    \]
    so that $$\unit_{\bm{C}(T)}\otimes_{\Gamma}\left(\Gamma_T(C)\otimes-\right)\;\simeq \; \unit_{\bm{C}(T)}\otimes - .$$ 
    Again unwinding \cref{constr:counit-ur-adjunction}, the functor $\unit_{\bm{C}(T)}\otimes_{\Gamma} -$ is the counit of the adjunction \ref{thm:ur-adjunction} evaluated at $\bQ(\bm{C})\in \glGrp_{\cat}^{\ori}$ and $T\in \Tori$. 
\end{definition}

\begin{remark}\label{rem:relatien-to-affineness-of-TMF}
	If $\bm{C}$ is an oriented elliptic curve, then \citeDef{3.19}{DaviesLinskensTokic} denote the functor $\unit_{\bm{C}(T)}\otimes -$ by $\cO_{\bm{C}(T)}\otimes-$. They denote the right adjoint of $\cO_{\bm{C}(T)}\otimes-$ by $\underline{\Gamma}(\bm{C}(T),-)$, so that $\Gamma_T(C)=\underline{\Gamma}(\bm{C}(T),\unit_{C(T)})$. Similarly, \citeDef{3.19}{DaviesLinskensTokic} denote $\unit_{\bm{C}(T)}\otimes_{\Gamma} -$ by $\cO_{\bm{C}(T)}\otimes_{\Gamma_T(\bm{C})}-$. For an oriented elliptic curve defined over an $0$-affine base, e.g. the universal one, the map $\unit_{\bm{C}(T)}\otimes_{\Gamma} -$ is an equivalence by \citeThm{B}{DaviesLinskensTokic}. They dub this \tdef{$T$-equivariant affineness} of the oriented elliptic curve $\bm{C}$.
\end{remark}

 By construction, we obtain a commutative diagram of symmetric monoidal left exact functors 
\[\begin{tikzcd}[cramped]
	{(\Sp_{T}^{\omega})^{\op}} && \\
	\\
	{\Mod_{\Gamma_{T}(C)}(\Sp_{T})} && {\bQ(\bm{C}(T))}
	\arrow["{\Hom_{\Sp_{T}}(-,\Gamma_{T}(C))}"', from=1-1, to=3-1]
	\arrow["{\bH_{T}(-,C)}", from=1-1, to=3-3]
	\arrow["{\unit_{C(T)}\!\otimes_{\Gamma}-}", from=3-1, to=3-3]
\end{tikzcd}\]
Morita theory immediately implies that $\unit_{\bm{C}(T)}\otimes_{\Gamma} -$ restricts to an equivalence
\[
    \unit_{\bm{C}(T)}\otimes_{\Gamma} - \colon \Mod_{\Gamma_T(C)}(\Sp_T)^{\omega}\isoo \thick\left(\im\bH_T(-,C)\right)
\]
between dualizable objects in $\Mod_{\Gamma_T(C)}(\Sp_T)$ and the thick subcategory of $\bQ(\bm{C}(T))$ spanned by the image of $\bH_{T}(-,C)$, cf. \eqref{eq:counit-on-dualizables} in \Cref{thm:lax-morita-left-adjoint-of-modules}.
In particular, we have constructed a symmetric monoidal thick subcategory inclusion 
	\[
	\unit_{\bm{C}(T)}\otimes_{\Gamma} - \colon \; \Mod_{\Gamma_{T}(C)}(\Sp_{T})^{\omega}\, \intoo \,  \bQ(\bm{C}(T)).
	\]
Let us compute what this functor does:
\begin{remark}
	Let $\bm{C}$ be an oriented \Spalb in stacks. Let $H\le T$ be a closed subgroup, $V\colon T\to T'\coloneqq T/H$ the quotient map, and $e\colon 1\to T'$ the inclusion. Combining the above commutative triangle with \Cref{cor:cohomology-at-orbits} we learn:
	\begin{equation}\label{eq:eps-C-at-orbits}\begin{tikzcd}[cramped]
			{\Gamma_T(C)\otimes \Sigma^{\infty}_+ T/H\quad} &&& {\quad V^*\bD(e_*\unit).}
			\arrow["{\unit_{\bm{C}(T)}\otimes_{\Gamma} -}", maps to, from=1-1, to=1-4] 
	\end{tikzcd}\end{equation}
	Moreover, in the 1-dimensional case $T=\bT$, cf.  \Cref{eq:cohomology-of-taut-sphere-as-augmentation-ideal}, we find that
	\begin{equation}\label{eq:tautological-rep-sphere-in-modules-vs-ideal} 
		\begin{tikzcd}[cramped]
			{\Gamma_{\bT}(C)\otimes \bS^{-\tau}\qquad} &&& {\qquad \cO(-e)}
			\arrow["{\unit_{\bm{C}(\bT)}\otimes_{\Gamma} -}", maps to, from=1-1, to=1-4]
		\end{tikzcd}
	\end{equation}
\end{remark}
	
We obtain the following theorem:

\begin{theorem}\label{thm:comparing-modules-in-spectra-with-qcoh}
	There is a commutative diagram 
\[\begin{tikzcd}[cramped]
	{(\Sp_{\bullet}^{\omega})^{\op}} && \\
	\\
	{\Mod_{\Gamma_{\bullet}(C)}(\Sp_{\bullet})} && {\bQ(\bm{C}(\bullet))}
	\arrow["{\Hom_{\Sp_{\bullet}}(-,\Gamma_{\bullet}(C))}"', Rightarrow, from=1-1, to=3-1]
	\arrow["{\bH_{\bullet}(-,C)}", Rightarrow, from=1-1, to=3-3]
	\arrow["{\unit_{\bm{C}(\bullet)}\otimes_{\Gamma}-}", Rightarrow, from=3-1, to=3-3]
\end{tikzcd}\]
	of functors $\Glori^{\op}\to \Cat^{\otimes}_{\lex}$, where $\unit_{\bm{C}(\bullet)}\otimes_{\Gamma}-$ lifts to $\CAlg(\PrLst)$. Moreover, this diagram is natural in the oriented global group $\bm{C}$ and restricts to an equivalence 
	\begin{align}\label{eq:counit-on-dualizables-global-group}
		\unit_{\bm{C}(\bullet)}\otimes_{\Gamma}-\colon  \Mod_{\Gamma_{\bullet}(C)}(\Sp_{\bullet})^{\omega} \xRightarrow{\;\simeq\;} \thick\left(\im\bH_{\bullet}(-,C)\right) \; \subseteq \; \bQ(\bm{C}(\bullet))
	\end{align}
	of full subfunctors $\Glori^{\op}\to \Cat_{\lex}^{\otimes}$ under $(\Sp_{\bullet}^{\omega})^{\op}$.
\end{theorem}
\begin{proof}
	This is \Cref{thm:lax-morita-left-adjoint-of-modules}.(\ref{item:additional-property-counit} applied to the image of 
	\[
		\bH_{\bullet}(-,-)\colon (\glGrp(\Stk)^{\inj,\ori})^{\op}\too \FamCohTstsep.\qedhere
	\]
\end{proof}
We record the following immediate criterion for tori-equivariant affineness:
\begin{corollary}\label{cor:criterion-for-equivariant-affiness}
	Let $C$ be an oriented \Spalb in stacks. 
	\begin{enumerate}[label=(\roman*)]
		\item\label{item:when-genuine-modules-agree-wit-gltwoGrp-at-fixed-T} Let $T\in \Tori$. Then, the functor $\unit_{\bm{C}(T)}\otimes_{\Gamma} -\colon \Mod_{\Gamma_{T}(C)}(\Sp_{T})\to \bQ(\bm{C}(T))$ is an equivalence if and only if the set of dualizable objects 
		\[
		\{V^*e_*\unit_{\bm{Q}(C(0))} \;:\; V\colon T\to T' \text{ surjective map of Tori}\}
		\]
		compactly generates $\bQ(\bm{C}(T))$.
		\item\label{item:when-global-group-is-affine} If $C\in \glGrp_{\cat}^{\ori}$ then the counit of the adjunction \ref{thm:ur-adjunction} evaluates to an equivalence at $C$ if and only if \ref{item:when-genuine-modules-agree-wit-gltwoGrp-at-fixed-T} holds for all $T\in \Tori$.
	\end{enumerate}
\end{corollary}
\section{Examples of \Spals}
\label{sec_5examples}
In this section, we discuss examples of \Spalsb that stem from (spectral) algebraic geometry.\footnote{We will discuss examples that stem from equivariant homotopy theory in \Cref{sec:T-unipotent-global-rings} and \Cref{sec_8Thom_spectra_and_global_groups}.} In particular, we show that formal groups, elliptic curves and 1-dimensional algebraic tori all define \Spalsb in étale stacks.

Moreover, we will also prove that in each of these examples, our notion of orientation of \Spalsb agrees with the other definitions of orientation that can be found in the literature, in particular in \cite{ell2} and \cite{GM1}. To this purpose, we will introduce \emph{pal-curves}, a large class of curval pals including elliptic curves and 1-dimensional tori, which complete to formal groups. An orientation of a pal-curve is then equivalent to an orientation of its completion. At last, we will explain that one also bypass the need to work with the completion by directly defining its putative category of quasi-coherent sheaves and characterizing orientations using it.

On the way, we also compute the automorphism sheaf of the spectral multiplicative group in \Cref{prop:endomorphisms-strict-Gm} and determine the moduli of oriented $1$-dimensional tori in \Cref{thm:moduli-of-oriented-tori-as-quotient-stack}. 

\subsection{Preamble on pals in \texorpdfstring{$\Stk_{\tau}$}{tau-stacks}}
We let $\tau$ be a Grothendieck pretopology on $\CAlg(\Sp)^{\op}$ for which the functor $R\mapsto \Mod_{R}(\Sp)$ satisfies descent. For example, $\tau$ can be any topology coarser than the fpqc-topology, see \Cref{exmp:qcoh-context-on-CAlgSp}. We let ${\Stk_{\tau}} \coloneqq {\Stk_{\tau}}(\CAlg(\Sp)^{\op})$ denote the category of $\tau$-stacks (\Cref{secC_sag}). We also denote by $\glGrp_{\tau}$ the category $\glGrp(\Stk_\tau)$, and similarly with any additional decorations. We begin with some general remarks on the category $\glGrp_{\tau}$ of \Spalsb in $\Stk_{\tau}$.

\begin{observation}
Let $\tau', \tau$ be two topologies on $\CAlg(\Sp)^{\op}$ as above and suppose that $\tau'$ is finer than $\tau$. Finally let $C$ be a \Spalb in $\tau$-stacks. Then, the $\tau'$-sheafification of $C$ is a \Spalb in $\tau'$-stacks. Indeed, $\tau'$-sheafification induces an equivalence of categories of quasi-coherent sheaves and preserves fiber products and affine morphisms. The latter follows from affineness being $\tau'$-local on the target (\Cref{cor:affine-fact-in-tau-qcoh-ctxt}). 
\end{observation}

Note that the pullback of a \Spalb over a stack $\cM$ along any map $f\colon \cN\to \cM$ of stacks is a \Spalb over $\cN$, by affine base-change. The same holds for (pre)oriented \Spals. We have the following partial converse.
\begin{proposition}\label{prop:global-group-on-cover}
	Let $\cM$ be a stack and let $C\colon\LatZ^{\op}\to {\Stk_{\tau}}$ be a functor with $C(0)=\cM$. If there is a set $\{r_{\alpha}\colon U_{\alpha}\to \cM\}$ of maps of stacks such that
	\begin{enumerate}
		\item $\sqcup_{\alpha} U_\alpha\to \cM$ is an effective epimorphism of stacks;
		\item the pullback $C_{\alpha}:=C\times_{\cM}U_{\alpha}$ is a \Spalb for all $\alpha$;
	\end{enumerate}
	then $C$ is a \Spal. Additionally, if $\sigma$ is a preorientation of $C$ which restricts to an orientation on each $C_\alpha$, then $\sigma$ is an orientation of $C$.
\end{proposition}
\begin{proof}
	Since the pullback functors ${\Stk_{\tau}}_{/\cM}\to {\Stk_{\tau}}_{/U_{\alpha}}$ are jointly conservative, $C$ is a \preAbObj. Whether the identity section $e\colon C(0)\to C(\Z)$ is affine is local on the target (\Cref{cor:affine-fact-in-tau-qcoh-ctxt}); therefore, $C$ is semi-separated. By affine base change, the Beck-Chevalley map induces an equivalence $$r_{\alpha}^*\cO(-e)\too \cO(-e_\alpha)\qin \QCoh(C_{\alpha}(\Z))$$
	where $e_{\alpha}$ is the identity section of $C_{\alpha}$. Because $\{r_{\alpha}^*\}$ is a jointly conservative set of symmetric monoidal functors, $\cO(-e)\in \QCoh(C(\Z))$ is $\otimes$-invertible.
	We conclude that $C$ is a \Spal. The claim about orientations follows similarly.
\end{proof}
\begin{remark}
	Because taking slices ${\Stk_{\tau}}_{/-}$ preserves small limits, we conclude that the functor $\cM\mapsto \{\text{\Spalsb over }\cM\}$ is small-limit-preserving as well.
\end{remark}

\subsection{Formal groups}\label{sec:formal_groups}
Just as Quillen associated a formal group law to a complex-oriented homotopy ring spectrum, Lurie associated to every complex-periodic $\bE_{\infty}$-ring $R$ a spectral formal group $\widehat{\bG}_{Q,R}$, the \emph{Quillen formal group} \citeSec{4.1}{ell2}.
In this section we recall Lurie's theory and extend it from affine bases to arbitrary, possibly non-connective, étale stacks $\cM$. We show that every $1$-dimensional spectral formal group $\widehat{C}$ over $\cM$ is a \Spal (\Cref{prop:formal-group-forgets-to-global-group}) and that its (pre)orientations as a \Spal agree with its (pre)orientations as a formal group, as defined by Lurie (\Cref{lem:bott-map-agrees-with-Luries-def}). We then construct the Quillen formal group $\widehat{\bG}_{Q,\cM}$ over any, necessarily complex-periodic\footnote{As we recall in \Cref{prop:formal-group-implies-complex-periodic}}, étale stack $\cM$. We recall how precomposition with the canonical preorientation of $\widehat{\bG}_{Q,\cM}$ identifies preorientations of $\widehat{C}$ with maps of formal groups $\widehat{\bG}_{Q,\cM}\to\widehat{C}$ (\Cref{lem:classification-of-preorientations-of-formal-group}), and a preorientation is an orientation if and only if the corresponding map is an equivalence (\Cref{thm:orientatet-formal-group-is-quillen-formal-group}).

This description of orientations has two applications in the remainder of the article. First, in \Cref{sec:ell-curves} we show that a preorientation of a spectral elliptic curve $E$ over $\cM$ is an orientation if and only if the induced map 
\[
    \widehat{\bG}_{Q,\cM}\too \widehat{E}
\]
from the Quillen formal group of $\cM$ to the completion of the curve at its identity section is an equivalence (\Cref{cor:orientation-in-terms-of-completion-preAbcurve}). This recovers the orientation condition of Gepner--Meier \cite{GM1} (\Cref{rem:orientation-of-elliptic-curves}). Second, as we have seen above, any oriented formal group over a ring $R$ is equivalent to the Quillen formal group $\widehat{\bG}_{Q,R}$. The value of $\widehat{\bG}_{Q,R}$ at $\mathbb{Z}^d$ has the Borel cohomology ring $R^{\Bclas{\bT^d}}$ as global sections. This allows us to compute the genuine global sections of the \Spalb $\widehat{\bG}_{Q,R}$: they form the Borel theory $R^b$ of $R$ (\Cref{thm:genuine-global-sections-of-formal-group}).

\subsubsection{Formal groups over a connective base}

We first show that a formal group over a connective étale stack defines a \Spalb in \'etale stacks.

\begin{remark}
Since the formal spectrum of an adic ring satisfies étale descent but not fpqc descent, it is crucial that we work with the étale topology in this section. We refer to \Cref{secC_sag} for a reminder on non-connective spectral algebraic geometry.  
\end{remark}

Heuristically, formal groups are abelian group objects which locally on the base look like the formal spectrum of a power series algebra. The most elegant way to talk about power series algebras in spectral algebraic geometry is studying their continuous duals, namely smooth coalgebras.

Let $R$ be an $\bE_{\infty}$-ring. \phantomsection\label{page:commutative-coalgebras}Lurie defines a full subcategory 
$$\mdef{\cCAlg^{\sm}_R} \; \subseteq \; \cCAlg_R \,:= \CAlg(\Mod_R(\Sp)^{\op})^{\op}$$
spanned by \tdef{smooth} coalgebras, whose definition we recall below. Suppose $R$ is connective, and let  $\mdef{\CAlg_R^{\cn,\cpl}}$ denote the category of complete adic connective $\bE_{\infty}$-$R$-algebras. Then the cospectrum functor $\mdef{\cSpec}$, \phantomsection\label{page:continuous-dual}continuous duality $\mdef{(-)^{\vee}}$ and the formal spectrum functor $\mdef{\Spf}$ provide a commutative diagram
\[\begin{tikzcd}[cramped]
	{\cCAlg^{\sm}_R} && {\left(\CAlg_R^{\cn,\cpl}\right)^{\op}} \\
	\\
	& {\FSpDm_{/\Spet(R)}.}
	\arrow["{(-)^{\vee}}", hook, from=1-1, to=1-3]
	\arrow["\cSpec"{description}, hook, from=1-1, to=3-2]
	\arrow["\Spf"{description}, hook', from=1-3, to=3-2]
\end{tikzcd}\]
The top and right functors are fully faithful by \citeThm{1.3.15}{ell2} and \citeCor{8.1.5.4}{SAG} respectively, and therefore so is their composite. 
Moreover, the functor $\cSpec$ preserves finite products by \citeRem{1.5.6}{ell2}. 
\begin{recollection}\label{rmk:what-is-a-smooth-coalgebra}
    We recall that a coalgebra $C\in\cCAlg_R$ over a connective $\bE_\infty$-ring $R$ is smooth in the sense of \citeDef{1.2.4}{ell2} if it is flat over $R$ and $\pi_0(C)$ is a smooth coalgebra over $\pi_0(R)$ in the sense of \citeDef{1.1.14}{ell2}. By \citeProp{1.4.11}{ell2}, a complete adic $R$-algebra $A\in\CAlg_R^{\cn,\cpl}$ is the continuous dual of a smooth coalgebra if and only if $\pi_*(A)$ is a completed symmetric algebra over $\pi_*(R)$ on a finite projective $\pi_0(R)$-module whose image in $\pi_0(A)$ generates an ideal of definition. Zariski locally on $\Spec(R)$ we may choose a basis for this module. After completed base change this gives the formal power series description of \citeProp{1.4.10}{ell2}. Concretely, we say that $A$ is a formal power series algebra over $R$ if there exists a graded $\pi_*(R)$-algebra isomorphism
    \[
         u\colon \, \pi_*(R)[[t_1,\cdots, t_d]]\isoo \pi_*(A)
    \]
    and the topology on $\pi_0(A)$ has ideal of definition $(u(t_1),\cdots, u(t_d))$.
\end{recollection}

By \Cref{prop:embedding-of-FSpDm}, any formal spectral DM-stack represents an accessible étale stack, and this yields a fully faithful finite-limit-preserving embedding
\[
	\FSpDm\into{\Stk_{\et}^{\cn}}.
\] 
\begin{definition}\label{defn:connective-relative-hyperplane}
	Let $\cM$ be a connective étale stack. A map of connective étale stacks $\cX\to \cM$ is called a relative formal hyperplane (of dimension $d$) if for all connective $\bE_\infty$-rings $R$ and all maps $\Spec(R)\to \cM$, the pullback
	\[
		\cX\times_{\cM}\Spec(R) \too \Spec(R)
	\] 
	is representable by the cospectrum of a smooth coalgebra (of dimension $d$). 
	We obtain a full subcategory $\mdef{\Hyp^d_{/\cM}}\subseteq {\Stk_{\et}^{\cn}}_{/\cM}$ of relative formal hyperplanes (of dimension $d$). 
\end{definition}
\begin{remark}\label{rem:hyperplane-is-etale-local-on-target}
    Whether a morphism of étale stacks $\cX\to \cM$ is a relative formal hyperplane is étale local on the target in the sense of \Cref{defn:local-on-target-stacks}. Indeed, the functor $R\mapsto \cCAlg^{\sm}_R$ satisfies étale descent by \citeProp{1.2.13}{ell2}, so the claim follows from the general principle recalled in \Cref{thm:property-extension-result}.
\end{remark}
We now have all the ingredients to give the definition of a formal group in connective spectral algebraic geometry. It will be useful to work over an arbitrary connective base stack $\cM$, e.g. this could be the moduli stack of formal groups itself.
\begin{definition}\label{defn:formal-group}
	Let $\cM\in {\Stk_{\et}^{\cn}}$ be a connective étale stack. An abelian group object $\widehat{C}\colon \LatZ^{\op}\to {\Stk_{\et}}_{/\cM}^{\cn}$ is called \tdef{relative $1$-dimensional spectral formal group} if $\widehat{C}(\Z)\to \cM$ is a relative formal hyperplane of dimension $1$. For brevity, we just say \tdef{formal group}.
\end{definition}
\begin{remark}\label{rem:formal-group-vs-Lurie-connective}
	By \Cref{prop:embedding-of-FSpDm}, the embedding of formal spectral DM-stacks into connective étale stacks preserves finite limits. Over a connective affine base, our definition therefore agrees with Lurie's definition of a $1$-dimensional spectral formal group, see \citeDef{1.6.1}{ell2} and \citeRem{1.6.5}{ell2}.
\end{remark}
To prove that a formal group defines a \Spalb in étale stacks we need to study its augmentation ideal $\cO(-e)$.
\begin{lemma}\label{lem:section-of-formal-hyp-over-affine-base}
	Let $p\colon \cX\to \Spec(R)$ be a $d$-dimensional formal hyperplane over a connective $\bE_{\infty}$-ring $R$. Let $e\colon \Spec(R)\to \cX$ be a section of $p$. Consider the fiber sequence 
	\[
	\cO(-e)\too \unit_{\cX}\too e_*\unit_R \qin \QCoh(\cX).
	\] 
	The following hold:
	\begin{enumerate}[label=\alph*)]
		\item\label{item:locally-free-ideal-FG-over-affine-base} If $d=1$, then étale locally on $\Spec(R)$, the quasi-coherent sheaf $\cO(-e)$ is equivalent to $\unit_{\cX}$. 
		\item\label{item:formal-hyp-as-completion-at-section} The $R$-algebra $p_*\unit_{\cX}$ is connective and $\cX\to \Spec(p_*\unit_{\cX})$ is the completion at $\im(|e|)$. 
		\item\label{item:affine-section-of-formal-hyp-over-affine-base} The section $e\colon\Spec(R)\to \cX$ is an affine map of étale stacks. 
	\end{enumerate}
\end{lemma}
\begin{proof}
	Consider the smooth coalgebra $C$ over $R$ with $\cSpec(C)=\cX$. Choose an isomorphism of coaugmented coalgebras $\pi_0(C)\cong \Gamma^*_{\pi_0(R)}(M)$, where $M$ is the $\pi_0(R)$-module of $e$-primitive elements of $\pi_0(C)$. Dually, $\pi_0(p_*\unit_{\cX})\cong \widehat{\Sym}_{\pi_0(R)}(M^{\vee})$. By \citeProp{1.4.11}{ell2}, the ideal generated by $M^{\vee}$ in $\pi_0(p_*\unit_{\cX})$ makes $p_*\unit_{\cX}$ into a complete adic $\bE_{\infty}$-$R$-algebra with $\cX\simeq \Spf(p_*\unit_{\cX})$ over $\Spec(R)$. Moreover, the graded ideal generated by $M^{\vee}$ is equivalent to $\pi_*(p_*\cO(-e))$. This establishes property \ref{item:formal-hyp-as-completion-at-section}. Since $M$ is locally free of rank $d$, property \ref{item:locally-free-ideal-FG-over-affine-base} follows from the same fact by invoking \Cref{thm:qcoh-of-compl}.
	For any $\Spec(A)\to \cX$, the map $$\Spec(A)\times_{\cX} \Spec(R) \too \Spec(A)\times_{\Spec(p_*\unit_{\cX})} \Spec(R)$$ is an equivalence since $\cX\to \Spec(p_*\unit_{\cX})$ is a monomorphism by \ref{item:formal-hyp-as-completion-at-section}. This establishes \ref{item:affine-section-of-formal-hyp-over-affine-base}.
\end{proof}

\begin{proposition}\label{prop:formal-group-is-global-group-connective}
	Let $\cM\in {\Stk_{\et}^{\cn}}$ be a connective étale stack. Then any formal group over $\cM$ is a \Spal. 
\end{proposition}
\begin{proof}
	By \Cref{prop:global-group-on-cover} we may assume that $\cM=\Spec(R)$ for some connective $\bE_\infty$-ring $R$. The result follows from \Cref{lem:section-of-formal-hyp-over-affine-base}.
\end{proof}

We now formally extend the previous constructions to a non-connective base.

\begin{definition}\label{defn:formal-group-non-connective}
	Let $\cM$ be an étale stack. A (relative) formal group over $\cM$ is a functor $\widehat{C}\colon \LatZ^{\op}\to {\Stk_{\et}}_{/\cM}$ together with a formal group $\widehat{C_0}\colon \LatZ^{\op}\to {\Stk_{\et}^{\cn}}_{/\tau_{\ge 0}\cM}$ over $\tau_{\ge 0}\cM$ in the sense of \Cref{defn:formal-group} and an equivalence 
	\[
		\widehat{C} \isoo \widehat{C_0} \times_{\tau_{\ge 0}\cM} \cM
	\]
	of functors $\LatZ^{\op}\to {\Stk_{\et}}$. We write $\FG(\cM)$ for the category of formal groups over $\cM$.
\end{definition}
In contrast to the connective case, we do not define formal groups as a full subcategory of abelian group objects over $\cM$. For example, we do not claim that $\tau_{\ge 0}\widehat{C} \to \widehat{C_0}$ is an equivalence. Instead, \Cref{defn:formal-group-non-connective} is rigged to make the following tautologically true.
\begin{observation}
	For any étale stack $\cM$, base change along $\cM\to \tau_{\ge 0}\cM$ induces an equivalence of categories 
	\[
		\FG(\tau_{\ge 0}\cM) \isoo\FG(\cM).
	\]
\end{observation}
\begin{corollary}
	For any $\bE_\infty$-ring $R$, the category $\FG(\Spec(R))$ is naturally equivalent to the full subcategory of formal groups over $R$ in the sense of Lurie spanned by the $1$-dimensional formal groups, see \citeDef{1.6.1}{ell2} and \citeVar{1.6.2}{ell2}.
\end{corollary}
\begin{proof}
    By \citeProp{1.2.8}{ell2} base-change along $\tau_{\ge 0}R\to R$ induces an equivalence $\cCAlg^{\sm}_{\tau_{\ge 0}R}\to \cCAlg^{\sm}_R$ and the result follows from the connective case, recorded in \Cref{rem:formal-group-vs-Lurie-connective}.
\end{proof}
\begin{proposition}\label{prop:formal-group-forgets-to-global-group}
	Let $\cM$ be an étale stack. The forgetful functor 
	\[	
		\FG(\cM) \too \Fun(\LatZ^{\op}, {\Stk_{\et}})
	\]
	factors through the full subcategory of \Spalsb over $\cM$. 
\end{proposition}
\begin{proof}
	 The base change of a \Spalb is a \Spal. Consequently, the result follows from \Cref{prop:formal-group-is-global-group-connective}.
\end{proof}

Let $\cM$ be an étale stack. Let $\widehat{C_0}\colon \LatZ^{\op}\to {\Stk_{\et}}_{/\tau_{\ge 0}\cM}^{\cn}$ be a formal group over $\tau_{\ge 0}\cM$ and let 
\[
\widehat{C} \isoo \widehat{C_0}\times_{\tau_{\ge 0} \cM} \cM
\] 
be the associated formal group over $\cM$. 

\begin{lemma}\label{lem:preorientation-of-FG-base-changed-from-cover}
Base change along $\cM\to \tau_{\ge 0}\cM$ induces an equivalence between the space of preorientations of the \Spalb $\widehat{C_0}$ and the space of preorientations of the \Spalb $\widehat{C}$.
\end{lemma}

\begin{proof}
By adjunction,
\begin{align*}
	\Map_{/\cM}(\Bclas{\bT}\times \cM, \widehat{C})\simeq \Map_{/\tau_{\ge0}\cM}(\Bclas{\bT}\times \cM, \widehat{C_0} )\simeq \Map_{/\tau_{\ge0}\cM}(\tau_{\ge 0}(\Bclas{\bT}\times \cM), \widehat{C_0} )
\end{align*}
Since the functor $\tau_{\ge 0}\colon {\Stk_{\et}}\to {\Stk_{\et}^{\cn}}$ preserves small colimits by definition, it commutes with tensoring by spaces. Hence the canonical map $\tau_{\ge 0}(\Bclas{\bT}\times \cM)\too \Bclas{\bT}\times \tau_{\ge 0}\cM$ is an equivalence.
\end{proof}

We recall the definitions of (pre)orientations from \cite[Definitions 4.3.1 and 4.3.9]{ell2}. By descent we may descend these definitions to arbitrary base stacks.

\begin{proposition}
Let $\widehat{C}$ be a formal group over $\cM$. Then the space of preorientations of $\widehat{C}$ as a \Spalb agrees with the space of prorientations of $\widehat{C}$ as a pointed formal hyperplane. 
\end{proposition}

\begin{proof}
By descent we may assume that $\cM \simeq \Spec(R)$. In both cases, preorientations of $\widehat{C}$ are basechanged from $\Spec(\tau_{\geq 0} R)$, and so we may assume $R$ is connective. In this case a preorientation of $\widehat{C}$ is a class
\[
\sigma \in \Omega^2\Map_{{\Stk_{\et}}_{/\cM}}(\cM, \widehat{C}(\Z)),
\]
which manifestly agrees with Lurie's definition. 
\end{proof}

Recall that a preorientation of a pointed formal hyperplane $\widehat{C}$ over $\Spec(R)$ is an orientation if and only if a certain Bott map defined by Lurie is an equivalence. The same is true of $\widehat{C}$, viewed as a \preAbObj, by \cref{lem:orientation-in-AG-context}.

\begin{proposition}\label{lem:bott-map-agrees-with-Luries-def}
Let $\widehat{C}$ be a formal group over $\cM$. Then the space of orientations of $\widehat{C}$ as a \Spalb agrees with the space of orientations of $\widehat{C}$ as a pointed formal hyperplane.
\end{proposition}

\begin{proof}
By the previous proposition, it suffices to prove that a preorientation is an orientation in one sense if and only if it is in the other. This can be checked locally in either case. Therefore by the discussion before the proposition, it suffices to prove that our definition of the Bott map naturally agrees with that of Lurie \citeConstr{4.3.7}{ell2} when $\cM\simeq \Spec(R)$ is affine. However, both Bott maps basechange, see \citeRem{4.3.10}{ell2}, and so we may further assume that $R$ is connective. We can then directly compare our definition with Lurie's construction. Upon unraveling the definitions, it suffices to note that the equivalence $S^1\simeq \pt\times_{\Bclas{\bT}}\pt$ factors as the following composite $$S^1 \too \Omega\Sigma S^1 \simeq \Omega S^2 \too[\Omega \gamma] \Omega \Bclas{\bT}.$$
Here, the pointed map $\gamma\colon S^2\to \Bclas{\bT}$ exhibits $\Bclas{\bT}$ as the free abelian group object on the pointed \spaceb $S^2$.
\end{proof}

Before we move on to discuss other examples, we would recall the Quillen formal group as defined by Lurie and recall its connection to (pre)orientations of formal groups. To do so we essentially have to understand the tensor $\Bclas{\bT}\otimes \cM$ computed in the category of formal groups over $\cM$. For this it is necessary to take the perspective of smooth coalgebras.

\subsubsection{Formal groups via coalgebras}

\begin{definition}\label{glossary:G068c}
	Let $\cM$ be an étale stack. We define the category of coalgebras over $\cM$ as
	\[
	\cCAlg_{\cM}\,:= \, \CAlg(\QCoh(\cM)^{\op})^{\op}.
	\] 
	We say that a coalgebra $C$ is smooth if for any $\bE_\infty$-ring $R$ and map $f\colon\Spec(R)\to \cM$, the pullback $f^*C\in \cCAlg_R$ is smooth in the sense of \Cref{rmk:what-is-a-smooth-coalgebra}.
\end{definition}

\begin{proposition}
	The functor $\cM \mapsto \cCAlg^{\sm}_{\cM}$ preserves small limits. For any étale stack $\cM$, pullback along $\cM\to \tau_{\ge 0}\cM$ induces an equivalence of categories
	\[
	\cCAlg^{\sm}_{\tau_{\ge 0}\cM}\too \cCAlg^{\sm}_{\cM}.
	\]
\end{proposition}
\begin{proof}
	The functor $\cM\mapsto \cCAlg_{\cM}$ preserves small limits since the functors $\QCoh(-)$ and $\CAlg$ both do. Whether a coalgebra over an $\bE_\infty$-ring is smooth can be checked on an étale cover, by \citeProp{1.2.13}{ell2}. Whether pullback along $\cM\to \tau_{\ge 0}\cM$ is an equivalence reduces to the case $\cM=\Spec(R)$ by descent, and this case is covered by \citeProp{1.2.8}{ell2}.
\end{proof}
\begin{construction}
	Let $\cM$ be an étale stack. We construct the relative $\cSpec$ functor
	\[
	\cSpec_{\cM}\colon \cCAlg^{\sm}_{\cM} \too {\Stk_{\et}}_{/\cM}
	\]
	as follows. Suppose first that $\cM$ is connective and $C\in\cCAlg^{\sm}_{\cM}$ is a smooth coalgebra. Then the functor
	\[	
	({\Stk_{\et}}_{/\cM})^{\op}\to \Spc, \quad (f\colon \cN\to \cM) \mapsto \Map_{\cCAlg_{\cN}}(\unit_{\cN}, f^*C)
	\]
	is representable in ${\Stk_{\et}}_{/\cM}$. Indeed, suppose first that $\cM=\Spec(R)$ with $R$ connective. On connective $R$-algebras the displayed functor is $\cSpec(C)$ by \citeConstr{1.5.4}{ell2}, and \citeProp{1.5.8}{ell2} identifies $\cSpec(C)$ with $\Spf(C^\vee)$. For any $R$-algebra $B$, the map $R\to B$ factors through $\tau_{\ge 0}B$. By \citeProp{1.2.8}{ell2}, base change along $\tau_{\ge 0}B\to B$ is an equivalence on flat coalgebras and carries the unit to the unit. Hence the displayed mapping space has the same value on $B$ as on $\tau_{\ge 0}B$. By \citeRem{1.5.7}{ell2}, the affine constructions are compatible with base change and therefore glue over $\cM$ by descent. Finally, writing $\cN$ as a colimit of affines identifies the displayed mapping space with the limit of the corresponding mapping spaces on those affines.
	In the general case, we define $\cSpec_{\cM}$ as the composite functor
	\begin{align*}
		\cCAlg^{\sm}_{\cM} \osi \cCAlg^{\sm}_{\tau_{\ge 0}\cM} \xrightarrow{\cSpec}   {\Stk_{\et}}_{/\tau_{\ge 0}\cM} \to {\Stk_{\et}}_{/\cM},
	\end{align*}
	where the last functor is base-change along $\cM\to \tau_{\ge 0}\cM$.
\end{construction}
For an étale stack $\cM$, let
\[
	\mdef{\Ab(\cCAlg^{\sm}_{\cM})_{1\text{-}\mathrm{dim}}}\subseteq \Ab(\cCAlg^{\sm}_{\cM})
\]
denote the full subcategory spanned by those abelian group objects $C$ such that, for every $\bE_\infty$-ring $R$ and every map $f\colon\Spec(R)\to\cM$, the smooth coalgebra $f^*C(\Z)$ has dimension $1$ in the sense of \citeDef{1.2.4}{ell2}.
\begin{proposition}\label{prop:formal-groups-as-smooth-coalgebras}
	Let $\cM$ be an étale stack. Then, the functor
	\begin{align*}
		\cSpec_{\cM}\colon \cCAlg^{\sm}_{\cM}\too {\Stk_{\et}}_{/\cM}
	\end{align*}
	preserves finite products and induces an equivalence of categories
	\begin{align*}
		\cSpec_{\cM}\colon\; \Ab(\cCAlg^{\sm}_{\cM})_{1\text{-}\mathrm{dim}} \isoo \FG(\cM).
	\end{align*}
\end{proposition}
\begin{proof}
	By étale descent and the construction of $\cSpec_{\cM}$, it suffices to consider $\cM=\Spec(R)$ with $R$ connective. Continuous duality $C\mapsto C^\vee$ is fully faithful by \citeThm{1.3.15}{ell2}, and Lurie identifies $\cSpec(C)$ with $\Spf(C^\vee)$ by \citeProp{1.5.8}{ell2}. Lurie's formal-spectrum construction is fully faithful as a functor to formal spectral Deligne--Mumford stacks by \citeThm{8.1.5.1}{SAG} and \citeCor{8.1.5.4}{SAG}, and the latter embed fully faithfully into connective étale stacks by \Cref{prop:embedding-of-FSpDm}. Hence $\cSpec$ is fully faithful. It preserves finite products by \citeRem{1.5.6}{ell2}; these products agree with those in connective étale stacks by \Cref{prop:embedding-of-FSpDm}. Thus $\cSpec$ induces a fully faithful functor on abelian group objects. By \Cref{defn:formal-group} and étale descent for smooth coalgebras, its essential image on $\Ab(\cCAlg^{\sm}_{\cM})_{1\text{-}\mathrm{dim}} $ is precisely $\FG(\Spec(R))$.
\end{proof}

\subsubsection{The Quillen formal group}
\begin{definition}
	An étale stack $\cM$ is called complex-periodic if for any $\bE_\infty$-ring $R$ and any map $\Spec(R)\to \cM$, the $\bE_\infty$-ring $R$ is complex orientable and weakly $2$-periodic, i.e., $\Sigma^{2}R$ is a locally free $R$-module of rank $1$.
\end{definition}
\begin{proposition}\label{prop:formal-group-implies-complex-periodic}
	If there exists an oriented formal group over an étale stack $\cM$, then $\cM$ is complex-periodic in the sense of \citeDef{4.0.0.1}{balderrama2025affinenessreconstructioncomplexperiodicgeometry}.
\end{proposition}
\begin{proof}
	We can assume that $\cM$ is affine, in which case the result follows from \citeProp{4.3.23}{ell2}. We also remark on Lurie's result in \Cref{rem:complex-orientability-of-the-base}.
\end{proof}
Over any complex-periodic étale stack we construct a formal group as follows. 
The order in which things are done in the following construction is important; see \cite[Warning 4.1.15]{ell2}.
\begin{construction}\label{constr:Quillen-formal-group}
	Let $\cM$ be a complex-periodic étale stack and $d\in \N$. The tensor $$\Bclas{\bT^d}\otimes \unit \qin \cCAlg_{\cM}$$
	is smooth by \citeRem{4.1.12}{ell2}. Consequently, we may lift the functor
	\[
		\Glori \to \cCAlg_{\cM}^{\sm}, \qquad \Bgl{\bT^d}\mapsto \Bclas{\bT^d}\otimes \unit
	\]
	uniquely along the base change $\cCAlg_{\tau_{\ge 0}\cM}^{\sm}\to \cCAlg_{\cM}^{\sm}$. 
	We denote the lift by $\mdef{C_{Q,\cM}}$. The functor 
	$
	\cSpec\left( C_{Q,\cM}\right)
	$
	defines a preoriented formal group over $\tau_{\ge 0}\cM$. We define the Quillen formal group 
	\[	
		\mdef{\widehat{\mathbb{G}}_{Q,\cM}}\coloneqq \cSpec\left(C_{Q,\cM}\right)\times_{\tau_{\ge 0}\cM}\cM \qin \FG(\cM)
	\]
	as the preoriented formal group over $\cM$ obtained from $\cSpec\left( C_{Q,\cM}\right)$ via base-change along $\cM\to\tau_{\ge 0}\cM$.
\end{construction}
If $\cM$ is a complex-periodic étale stack, the preorientation 
\begin{align}\label{eq:preorientation-of-Quillen-formal-group}
	\Bclas{\bT}\otimes \cM\to\widehat{\mathbb{G}}_{Q,\cM} 
\end{align}
of the Quillen formal group is obtained via the colimit-interchange map from the functor $\cSpec_{\cM}\colon \cCAlg^{\sm}_{\cM}\to {\Stk_{\et}}_{/\cM}$.
\begin{lemma}\label{lem:classification-of-preorientations-of-formal-group}
	Let $\cM$ be a complex-periodic étale stack and $\widehat{C}$ a formal group over $\cM$. Precomposition with the preorientation (\ref{eq:preorientation-of-Quillen-formal-group}) induces an equivalence between the space of maps of formal groups $ \widehat{\mathbb{G}}_{Q,\cM}\to  \widehat{C}$ and the space of preorientations of the \Spalb $\widehat{C}$.
\end{lemma}
\begin{proof}
	Note that $\cSpec\colon \cCAlg^{\sm}_{\tau_{\ge 0}\cM} \to {\Stk_{\et}}_{/\tau_{\ge 0}\cM}$ is fully faithful. The result follows from the universal property of the tensor and \Cref{lem:preorientation-of-FG-base-changed-from-cover}.
\end{proof}
\begin{theorem}\label{thm:orientatet-formal-group-is-quillen-formal-group}
	Let $\widehat{C}$ be a preoriented formal group over a complex-periodic étale stack $\cM$. Then, $\widehat{C}$ is an oriented \Spalb if and only if the map of formal groups
	\[
		\widehat{\mathbb{G}}_{Q,\cM}\to  \widehat{C}
	\]
	from \Cref{lem:classification-of-preorientations-of-formal-group} is an equivalence. 
\end{theorem}
\begin{proof}
	By descent, we may assume that $\cM=\Spec(R)$ for a complex-periodic $\bE_{\infty}$-ring $R$. In this case the result is \citeProp{4.3.23}{ell2}.
\end{proof}
\subsection{Elliptic and other \preAbcurves}\label{sec:ell-curves}

Recall the definition of a (strict) elliptic curve over an \'etale stack: 

\begin{definition}\label{glossary:G073}
Let $\cM$ be an étale stack. An abelian group object $\ecurve\colon \LatZ^{\op}\to {\Stk_{\et}}_{/\cM}$ is called an \mdef{elliptic curve} if for any $\bE_{\infty}$-ring $R$ and map $\Spec(R)\to \cM$, the pullback
\[
    \Spec(R)\times_{\cM} \ecurve(\Z)\to \Spec(R)
\]
is representable by a $1$-dimensional variety over $R$ in the sense of \citeDef{1.1.1}{ell1}.
\end{definition} 

Every abelian group object is a pal and it is also not hard to show that the identity section is affine and the corresponding ideal sheaf is invertible. In other words, every elliptic curve defines a curval pal. 

The only question is to understand precisely when an elliptic curve is oriented as a pal-object. Recall that, a preorientation of an elliptic curve $\ecurve$ is an orientation precisely when it induces an orientation of the formal group $\widehat{\ecurve}$ obtained by completing at the identity section. We will show this is in fact the case for a large class of \Spals; namely essentially those whose identity section is a Cartier divisor. This includes elliptic curves, and so we will conclude via the results of the previous section that an elliptic curve is oriented precisely if it oriented as a \Spal.


\subsubsection{Recollection on Cartier divisors}
We begin with a recollection on Cartier divisors.
\begin{definition}\label{defn:Cartier-divisor}
    Let $\cX\to \cS$ be a map of spectral DM-stacks. A section $s\colon \cS\to \cX$ is called a \tdef{Cartier divisor (locally contained in an $\cS$-affine neighborhood)} 
    if $s$ is a closed immersion and, upon passing to a cover of $\cS$ consisting of étale maps, there exists a factorization
	\[
	 	s\colon \cS \too[c ] U \too[j] \cX
	\]
 such that $j\colon U \to \cX$ is an open immersion, $U$ is affine over $\cS$, and $$\cO(-c)\coloneqq \fib(\unit\to c_*\unit)\in \QCoh(U)$$ is étale locally on $U$ equivalent to $\unit\in \QCoh(U)$. 
\end{definition}
\begin{remark}
    As opposed to classical algebraic geometry, Cartier divisors in this sense are stable under base-change, and not only under flat base-change. 
\end{remark}
The following result gives a good supply of Cartier divisors:
\begin{lemma}\label{lem:cartier-divisor-quasi-projective}
	Let $s\colon \cS\to \cX$ be a section of a flat map of spectral Deligne-Mumford stacks $\cX\to \cS$. Suppose that the underlying map of classical stacks $\cX^{\heart}\to \cS^{\heart}$ is quasi-projective and $s^{\heart}$ is an effective Cartier divisor, then $s$ is a Cartier divisor in the sense of \Cref{defn:Cartier-divisor}.
\end{lemma}
\begin{proof}
	We might assume that $\cS=\Spec(R)$ for some connective $\bE_{\infty}$-ring $R$. It is a standard result in classical algebraic geometry \citeLem{5.4.17}{GabberRamero2003} that the section $\cS^{\heart}\to \cX^{\heart}$ factors through an open immersion $j^{\heart}\colon U^{\heart}\to \cX^{\heart}$, where $U^{\heart}$ is affine over $\pi_0(R)$. Because $j^{\heart}$ is an open immersion, we lift this factorization to a factorization of $s$ 
	\[
		\cS\to U \to \cX
	\]
	of spectral DM-stacks, where $U$ is an open immersion. By \citeCor{1.4.7.3 and Rem.~2.4.4.2}{SAG} $U$ is affine over $\cS$. Then, $U\simeq \Spec(A)$ for a flat, connective $\bE_{\infty}$-$R$-algebra $A$. We need to show that $\fib(A\to R)$ is locally on $A$ a free $A$-module of rank $1$. This follows from the corresponding assertion on $\pi_0$ because $R\to A$ is flat. Finally, closed immersion of spectral schemes are detected on underlying classical schemes.
\end{proof}
In classical algebraic geometry, any section of a smooth morphism of schemes is a regular embedding \cite[\href{https://stacks.math.columbia.edu/tag/067R}{Lemma 067R}]{stacks-project}. Regular codimension $1$ embeddings are precisely effective Cartier divisors. 
\begin{corollary}\label{cor:points-of-smooth-curves-are-cartier-divisor}
    Let $s\colon \cS\to \cX$ be a section of a flat map of spectral Deligne-Mumford stacks $p\colon \cX\to \cS$. Suppose $p^{\heart}$ is smooth and quasi-projective of relative dimension $1$, then $s$ is a Cartier divisor in the sense of \Cref{defn:Cartier-divisor}.
\end{corollary}
Our main application of Cartier divisors is the following.
\begin{proposition}\label{prop:completion-at-cartier-divisor}
    Let $s\colon \cS\to \cX$ be a section of a map of spectral Deligne--Mumford stacks $\cX\to \cS$. If $s$ is a Cartier divisor in the sense of \Cref{defn:Cartier-divisor}, then the \hyperref[defn:formal-completion]{completion} $\cX_{s}^{\wedge}$ of $\cX$ at the image of $s$ exists and $\cX_s^{\wedge}\to \cS$ is a \hyperref[defn:connective-relative-hyperplane]{relative formal hyperplane of dimension $1$}.
\end{proposition}
\begin{proof}
    To justify that the completion exists in formal DM-stacks, we argue that the complement of $s$ is quasi-compact and cite \Cref{thm:formal-completion}. The former can be checked on an étale cover of the target by \citeEx{6.3.1.9}{SAG} and therefore follows from the Cartier condition: Cover by the complement itself and the local neighborhoods required in the \Cref{defn:Cartier-divisor}. 

    To prove that $\cX_{s}^{\wedge}$ is representable by a formal hyperplane, we can argue locally on $\cS$ (\Cref{rem:hyperplane-is-etale-local-on-target}).  
    By replacing $\cX$ with the $\cS$-affine neighborhood required in \Cref{defn:Cartier-divisor}, we might assume that $\cX$ is affine over $\cS$. We may further assume that $\cS=\Spec(S)$ and $\cX=\Spec(A)$ are affine and $\cO(-s)=\fib(A\to S)$ is a free $A$-module of rank $1$. Then, there exists an $x\in \pi_0(A)$ inducing a split fiber sequence 
    \[
    A\too[\cdot x] A \too S
    \]
    of $S$-modules. We conclude that the image of the closed immersion $s$, corresponds to the ideal in $\pi_0(A)$ generated by $x$. It follows from \citeProp{7.3.2.1}{SAG} that the underlying $A$-module of the completion of $A$ at $x$ is $A^{\wedge}_{(x)}\simeq \lim_n A/x^n$. By induction on $n$, we obtain an equivalence of $S$-modules 
    \[
        \bigoplus_{i=0}^n S \too A/x^{n+1}
    \]
    whose $i$-th component is the composite $S\to A\too[x^i]A/x^{n+1}$. We obtain an isomorphism of adic rings $\pi_*(A^{\wedge}_{(x)})\cong \pi_*(S)[[x]]$, so that $\cX_s^{\wedge}\simeq \Spf(A_{(x)}^{\wedge})$ is a 1-dimensional formal hyperplane over $S$ by virtue of \citeProp{1.4.10}{ell2}.
\end{proof}
\subsubsection{Pal-curves over a connective base}

\begin{definition}\label{defn:global-group-affine-around-identity-connective}
    A \preAbObjb in spectral Deligne-Mumford stacks $C\colon \LatZ^{\op}\to \SpDm$ is called a \tdef{\preAbcurve} if for every $d\ge 0$ the identity section $e_d\colon C(\Z^d)\to C(\Z^{d}\times \Z)$ is a Cartier divisor in the sense of \Cref{defn:Cartier-divisor}.
\end{definition}

\begin{remark}
By assumption the identity section of a \preAbcurveb is a Cartier divisor, and so the augmentation ideal $\cO(-e)$ is locally free of rank 1. In particular it is invertible, and so a \preAbcurveb is a \Spal. 
\end{remark}

We begin by discussing examples.

\begin{lemma}\label{lem:abelian-group-gives-preAb-curve}
	Let $\cS\in \SpDm$. Let $C\colon \LatZ^{\op}\to \SpDm_{/\cS}$ be an abelian group object over $\cS$. Suppose that the identity section $e_0\colon \cS\to C(\Z)$ is a Cartier divisor in the sense of \Cref{defn:Cartier-divisor}
	Then, $C$ is a \preAbcurve.
\end{lemma}
\begin{proof}
	Let $d\ge 1$. Consider the following diagram of cartesian squares
	\[\begin{tikzcd}[cramped]
		{C(\Z^d)} & {U'} & {C(\Z^d\times \Z)} & {C(\Z^d)} \\
		{C(0)} & U & {C(\Z)} & {C(0)}
		\arrow[from=1-1, to=1-2]
		\arrow[from=1-1, to=2-1]
		\arrow[from=1-2, to=1-3]
		\arrow[from=1-2, to=2-2]
		\arrow["\lrcorner"{anchor=center, pos=0.125}, draw=none, from=1-2, to=2-3]
		\arrow[from=1-3, to=1-4]
		\arrow[from=1-3, to=2-3]
		\arrow[from=1-4, to=2-4]
		\arrow[from=2-1, to=2-2]
		\arrow[from=2-2, to=2-3]
		\arrow[from=2-3, to=2-4]
	\end{tikzcd}\]
	where the horizontal row exhibits $e_0$ as an Cartier divisor. The top horizontal row exhibits $e_d$ as a Cartier divisor. 
\end{proof}
\begin{remark}
	Note that we needed $C$ to be an abelian group object in the proof of \Cref{lem:abelian-group-gives-preAb-curve} to conclude that $U'\to C(\Z^d)$ is affine. 
\end{remark}
Combining the previous \Cref{lem:abelian-group-gives-preAb-curve} with our supply of Cartier divisors \Cref{cor:points-of-smooth-curves-are-cartier-divisor}, we obtain the following examples:
\begin{proposition}\label{prop:smooth-abelian-curve-is-completable-global-group}
    Let $\cS\in \SpDm$ and let $C\colon \LatZ^{\op}\to \SpDm_{/\cS}$ be an abelian group object over $\cS$. Suppose that the structure map $p\colon C(\Z)\to \cS$ is flat and $p^{\heart}$ is smooth and quasi-projective of relative dimension $1$. Then, $C$ is a \preAbcurve.
\end{proposition}
\begin{examples}
   The previous \Cref{prop:smooth-abelian-curve-is-completable-global-group} clearly applies to spectral elliptic curves. But, it also applies to $\bG_m\coloneqq \Spec(R[t^{\pm 1}])$ over any connective $R$.  
\end{examples}
We proceed to show that the completion of a \preAbcurveb is a spectral formal group. 
\begin{lemma}
    Let $C\colon \LatZ^{\op}\to \SpDm$ be a \preAbcurveb and let $d\ge 0$. Then, the completion $C(\Z^{d})^{\wedge}_{e}$ of $C(\Z^d)$ at the image of the identity section $e\colon C(0)\to C(\Z^d)$ exists and $C(\Z^{d})^{\wedge}_{e}\to C(0)$ is a $d$-dimensional relative formal hyperplane. 
\end{lemma}
\begin{proof}
    We proceed by induction on $d\ge 0$.
    Unraveling \Cref{defn:formal-completion}, the canonical map between the functor of points
    \begin{align}
        C(\Z^d \times \Z)_{e}^{\wedge} \too C(\Z^d)_{e}^{\wedge}\times_{C(\Z^d)} C(\Z^d\times \Z)_{e_d}^{\wedge}
    \end{align}
    is an equivalence. We need to show that the composite map 
    \[
        C(\Z^d)_{e}^{\wedge}\times_{C(\Z^d)} C(\Z^d\times \Z)_{e_d}^{\wedge} \too C(\Z^d)_{e}^{\wedge}\too C(0)
    \]
    is representable by a relative formal hyperplane of dimension $d+1$. By induction hypothesis, $C(\Z^d)_{e}^{\wedge}\to C(0)$ is representable by a relative formal hyperplane of dimension $d$. By \Cref{prop:completion-at-cartier-divisor}, $C(\Z^d\times \Z)_{e_d}^{\wedge}\to C(\Z^d)$ is representable by a relative formal hyperplane of dimension $1$, consequently, the base-change $C(\Z^d)_{e}^{\wedge}\times_{C(\Z^d)} C(\Z^d\times \Z)_{e_d}^{\wedge} \to C(\Z^d)_{e}^{\wedge}$ is a $1$-dimensional relative formal hyperplane, too. The result follows because a composition of relative formal hyperplanes is a relative formal hyperplane. 
\end{proof}
\begin{definition}\label{defn:completion-of-connective-preabcurve}
    Let $C\colon \LatZ^{\op}\to \SpDm$ be a \preAbcurve. We define the completion of $C$ as the functor 
    \[
        \widehat{C}\colon \LatZ^{\op}\too \Hyp_{/C(0)},\qquad \Z^d\mapsto C(\Z^{d})^{\wedge}_{e}
    \]
    that sends $\Z^d$ to the completion of $C(\Z^d)$ at the identity section. 
\end{definition}
\begin{proposition}
    Let $C\colon \LatZ^{\op}\to \SpDm$ be a \preAbcurve. Then, the completion of $C$ is a $1$-dimensional formal group over $C(0)$.
\end{proposition}
\begin{proof}
    We need to show that the \preAbObjb $\widehat{C}\colon \LatZ^{\op}\to \Hyp_{/C(0)}$ preserves products. By descent, we might assume that $C(0)=\Spec(R)$ for some connective $\bE_{\infty}$-ring $R$. Using the definitional equivalence $\Hyp_{/\Spec(R)}\simeq \cCAlg^{\sm}_{R}$ it suffices to show that any unital \preAbObjb in $\cCAlg^{\sm}_R$ is an abelian group object. By flatness, taking $\pi_0$ defines a conservative product preserving functor $\cCAlg^{\sm}_R\to \cCAlg_{\pi_0(R)}^{\sm}$. We are left to show that any unital \preAbObjb in the ordinary category $ \cCAlg_{\pi_0(R)}^{\sm}$ is an abelian group object. A terminal object preserving functor $\LatZ^{\op}\to \cCAlg^{\sm}_{\pi_0(R)}$ factors through pointed objects, i.e.~smooth coalgebras equipped with a grouplike element. Any smooth coalgebra over $\pi_0(R)$ equipped with a grouplike element $\eta$ is equivalent to the divided power algebra on the projective module of $\eta$-primitive element. In particular, taking primitive elements with respect to $\eta$ defines a conservative functor from pointed formal hyperplanes over $R$ to projective $\pi_0(R)$-modules. Hence, it suffices to show that any unital \preAbObjb in projective $\pi_0(R)$-modules is an abelian group object. But any unital \preAbObjb in an abelian category is an abelian group object.
\end{proof}
\begin{proposition}\label{prop:preorientation-in-terms-of-completion}
    Let $C$ be a \preAbcurve. Then, any map of \preAbObjs
    \[
        \Bclas{\bT}\otimes C(0)\too C
    \]
    over $C(0)$ factors uniquely through the completion $\widehat{C}\to C$.
\end{proposition}
\begin{proof}
    Since the map $\widehat{C}(\Z^d)\to C(\Z^d)$ is a monomorphism, it suffices to show that the map of stacks $\sigma\colon\Bclas{\bT^d}\otimes C(0)\to C(\Z^d)$ induced by the given map of \preAbObjsb factors through $\widehat{C}(\Z^d)$. By definition of $\widehat{C}$, we need to show that for any open immersion $U\subseteq C(\Z^d)$ with $U\times_{C(\Z^d)} C(0)=\emptyset$, the pullback $U\times_{C(\Z^d)}(\Bclas{\bT^d}\otimes C(0)) $ is empty. Since $\sigma$ preserves the identity section, this pullback is empty after base change along the effective epimorphism $C(0)\to\Bclas{\bT^d}\otimes C(0)$, and hence is empty.
\end{proof}
\subsubsection{\PreAbcurvesb over a non-connective base}
In order to discuss orientations we need to leave the world of connective spectral algebraic geometry. Just like for formal groups also \preAbcurvesb over a nonconnective stack are defined as \preAbcurvesb over the connective cover.
\begin{definition}
    Let $\cS$ be a non-connective spectral Deligne--Mumford stack. A \tdef{\preAbcurveb over $\cS$} is a functor $C\colon \LatZ^{\op}\to {\Stk_{\et}}_{/\cS}$ together with a \preAbcurveb $C_0$ over $\tau_{\ge 0}\cS$ and an equivalence 
    \[
        C \isoo C_0 \times_{\tau_{\ge 0}\cS} \cS
    \]
    of functors $C\colon \LatZ^{\op}\to {\Stk_{\et}}_{/\cS}$. 

    We call the functor $C$ the underlying \Spalb over $\cS$. We call $C_0$ the underlying connective \preAbcurve. 
\end{definition}

\begin{remark}\label{rem:elliptic-curve-is-Spal}
    When $\cS$ is not connective, the forgetful functor from \preAbcurvesb to \Spalsb over $\cS$ is generally not fully faithful. But it is fully-faithful if $C(\Z^d)\to C(0)$ is flat for all $d\ge 1$ by \citeProp{2.8.2.10}{SAG}. In particular the category of elliptic curves is fully faithful inside \Spals.
\end{remark}

Following the philosophy that everything is just base-changed from the connective cover, we obtain the following definition of completion of a \preAbcurve. 

\begin{definition}
    Let $\cS$ be a non-connective spectral Deligne--Mumford stack. Let $C$ be a \preAbcurveb over $\cS$. Then, the completion of $C$ at the identity section is the formal group 
    \[
        \widehat{C}\coloneqq  \widehat{C_0}\times_{\tau_{\ge 0}\cS} \cS \qin \FG(\cS).
    \]
    Here $\widehat{C_0}$ is the completion of the connective \preAbcurveb underlying $C$, cf. \Cref{defn:completion-of-connective-preabcurve}.
\end{definition}
A preorientation of a \preAbcurvesb $C$ factors uniquely through the completion:
\begin{lemma}\label{lem:preorientation-of-preAb-curve}
    Let $\cS\in \SpDm^{\nc}$. Let $C$ be a \preAbcurvesb over $\cS$ with underlying connective \preAbcurveb $C_0$. Base-change along $\cS\to \tau_{\ge 0}\cS$ induces an equivalence between preorientations of $C_0$ and preorientations of the underlying \Spalb of $C$. 
    
    Moreover, given a preorientation $\sigma\colon \Bclas{\bT}\otimes \tau_{\ge 0}\cS\to C_0$ there is a unique factorization of $\sigma\times_{\tau_{\ge 0}\cS}\cS$ through $\widehat{C}\to C$ and this factorization is the base-change along $\cS\to \tau_{\ge 0}\cS$ of a unique factorization of $\sigma$ through $\widehat{C_0}\to C_0$.
\end{lemma}
\begin{proof}
    The first statement is the same adjunction-argument as in \Cref{lem:preorientation-of-FG-base-changed-from-cover}. When $\cS$ is connective we have proven the unique factorization in \Cref{prop:preorientation-in-terms-of-completion}. Finally, combining with \Cref{lem:preorientation-of-FG-base-changed-from-cover} we obtain the required chain of equivalences of mapping spaces.
\end{proof}
\Cref{lem:preorientation-of-preAb-curve} shows that the map $\widehat{C}\to C$ of \Spalsb induces an equivalence between the space of preorientations of the formal group $\widehat{C}$ and the space of preorientations of the \Spalb $C$. We proceed to show that this restricts to an equivalence between the subspaces of orientations.
\begin{proposition}\label{prop:elliptic-curve-oriented-iff-completion}
    Let $C$ be a \preAbcurveb over a non-connective spectral Deligne--Mumford stack $\cM$. The map $\widehat{C}\to C$ of \Spalsb induces an equivalence between the space of orientations of the formal group $\widehat{C}$ and the space of orientations of the \Spalb $C$.
\end{proposition}
\begin{proof}
    Consider a preorientation of a \preAbcurveb 
    $$  \Bclas{\bT}\otimes \cM\to C\simeq C_0 \times_{\tau_{\ge 0}\cM}\cM$$
    and its factorization through the completion $\widehat{C} \to C$. By \Cref{lem:preorientation-of-preAb-curve} this whole factorization is base-changed along $\cM\to \tau_{\ge 0}\cM$ from a factorization 
    \[
        \sigma\colon  \Bclas{\bT}\otimes \tau_{\ge 0}\cM \too[\hat{\sigma}]\widehat{C_0}\too[\iota]  C_0.
    \]
    Here $\iota\colon \widehat{C_0}\to C_0$ is the canonical map.
    By \Cref{lem:orientation-in-AG-context} $\sigma$ is an orientation of the underlying \Spalb of $C$ if and only if the Bott map $\beta_{\sigma}$ of the preoriented \Spalb $C_0$ becomes an equivalence after pullback along $\cM \to \tau_{\ge 0}\cM$. Analogously, $\hat{\sigma}$ is an orientation of the formal group $\widehat{C}$ if and only if the Bott map of $\widehat{C_0}$ becomes an equivalence along the same pullback. Consequently, it suffices to show that in the case that $\cM$ is a \emph{connective} spectral Deligne--Mumford stack, the Bott maps $\beta_{\sigma}$ and $\beta_{\hat{\sigma}}$ are equivalent in $\QCoh(\cM)$. To show this we consider the commutative diagram
    \begin{equation}\label{diag:completion-and-orientation}\begin{tikzcd}[cramped]
	{S^1\otimes\cM} && \cM && \cM \\
	\cM && {\widehat{C}(\Z)} && {C(\Z)}
	\arrow[from=1-1, to=1-3]
	\arrow[from=1-1, to=2-1]
	\arrow["\id", from=1-3, to=1-5]
	\arrow["{\hat{e}}", from=1-3, to=2-3]
	\arrow["e"', from=1-5, to=2-5]
	\arrow["{\hat{e}}", from=2-1, to=2-3]
	\arrow["i", hook, from=2-3, to=2-5]
\end{tikzcd}\end{equation}
    By the pasting rule for Beck-Chevalley transformations \citeLem{2.2.5(2)}{ambi_in_chromatic}, the horizontal Beck-Chevalley transformation of the total square
    \[
        \tj_{\sigma}\colon e^*i_*\hat{e}_*(-) \too (-)^{S^1}
    \]
    factors as the composite 
    \[
        e^*i_*\hat{e}_*(-) \too[\mathrm{BC}_*\hat{e}_*] \hat{e}^*\hat{e}_*(-) \too[\tj_{\hat{\sigma}}] (-)^{S^1}
    \]
    of the horizontal Beck-Chevalley transformation of the right square followed by the horizontal Beck-Chevalley transformation of the left square in the diagram (\ref{diag:completion-and-orientation}). 
    
    Unraveling the construction of the Bott map, see \Cref{def:aug_and_bott}, it suffices to show that the natural transformation $$\mathrm{BC}_*\hat{e}_*\colon e^*i_*\hat{e}_*(-)\to \hat{e}^*\hat{e}_*(-) $$ evaluates to an equivalence at the monoidal unit. By definition of the Beck-Chevalley transformation, this natural transformation is defined as the composite
    \[
        e^*i_*\hat{e}_*(-)\simeq  \hat{e}^*i^*i_*\hat{e}_*(-)\too[\mathrm{counit}] \hat{e}^*\hat{e}_*(-).
    \]
    By \Cref{thm:qcoh-of-compl} the counit of the adjunction $i^*\dashv i_*$ evaluates to an equivalence on all connective quasi-coherent sheaves. It remains to be checked that $\hat{e}_*(\unit_{\cM})$ is connective. By descent, we might assume that $\cM=\Spec(R)$ for a connective $\bE_{\infty}$-ring $R$ and the result follows from \Cref{lem:section-of-formal-hyp-over-affine-base}.
\end{proof}
The following summarizes our results on orientations of \preAbcurves.
\begin{corollary}\label{cor:orientation-in-terms-of-completion-preAbcurve}
    Let $\cS$ be a non-connective spectral Deligne--Mumford stack. If there exists an oriented \preAbcurveb over $\cS$, then $\cS$ is complex periodic. Now suppose $\cS$ is complex-periodic and $C$ is a \preAbcurveb over $\cS$. Any preorientation $\sigma$ of the underlying \Spalb of $C$ admits a unique factorization 
    \[
       \sigma\colon  \Bclas{\bT}\otimes C(0)\too \widehat{\bG}_{Q,\cS} \too \widehat{C}\too C
    \]
    where the first map is the canonical preorientation \eqref{eq:preorientation-of-Quillen-formal-group} of the Quillen formal group $\widehat{\bG}_{Q,\cS} $ of $\cS$, the map $\widehat{\bG}_{Q,\cS} \to \widehat{C}$ is a morphism of formal groups over $\cS$ and $\widehat{C}\into C$ is the completion map. Moreover, $\sigma$ is an orientation if and only if this map $\widehat{\bG}_{Q,\cS} \to \widehat{C}$ is an equivalence of formal groups over $\cS$. 
\end{corollary}
\begin{proof}
    If there exists an oriented \preAbcurveb over $\cS$, then its completion is is an oriented formal group by \Cref{prop:elliptic-curve-oriented-iff-completion}. It follows from \Cref{prop:formal-group-implies-complex-periodic} that $\cS$ is complex-periodic. 

    Any preorientation factors uniquely through the completion by \Cref{lem:preorientation-of-preAb-curve} and any preorientation of a formal group over a complex-periodic stack factors uniquely through the canonical preorientation \eqref{eq:preorientation-of-Quillen-formal-group} of the Quillen formal group by \Cref{lem:classification-of-preorientations-of-formal-group}. By \Cref{prop:elliptic-curve-oriented-iff-completion}, $\sigma$ is an orientation if and only the induced map  $\Bclas{\bT}\otimes C(0)\to \widehat{C}$ is an orientation. By \Cref{thm:orientatet-formal-group-is-quillen-formal-group} this happens if and only if this map $\widehat{\bG}_{Q,\cS} \to \widehat{C}$ is an equivalence of formal groups over $\cS$. 
\end{proof}

\begin{remark}\label{rem:orientation-of-elliptic-curves}
\Cref{cor:orientation-in-terms-of-completion-preAbcurve} implies that for an elliptic curve over a nonconnective spectral DM-stack our notion of orientation agrees with Gepner--Meier's \cite{GM1}. 
\end{remark}

We end this section by recalling Lurie's theory of orientation classifiers \citeSec{4.3.3}{ell2}. This is the universal extension of the base over which a \preAbcurveb becomes oriented. We will apply this later to $\bG_m\coloneqq \Spec(\bS[t^{\pm 1}])$, whose orientation classifier is $\KU$.
\begin{proposition}\label{prop:orientation-classifiers}
    Let $D$ be a \preAbcurveb over an $\bE_{\infty}$-ring $S$. There exists an $S$-algebra $S_{D}^{\ori}$ co-representing the functor
    \[
        \CAlg_S \to \Spc, \; S'\mapsto \{\text{orientations of } D\times_{\Spec(S)}\Spec(S')\}.
    \]
    The $S$-algebra $S_D^{\ori}$ is called an \tdef{orientation classifier}. In particular, the \Spalb $$D^{\ori}\coloneqq D\times_{\Spec(S)}\Spec(S_{D}^{\ori})$$ admits a preferred orientation $\sigma^{\univ}$. This orientation has the following universal property. For any oriented \Spalb $C$ over an affine scheme, post-composition by $D^{\ori}\to D$ induces an equivalence
    \[
        \Map_{\ori,\inj}(C, D^{\ori})\too \Map_{\inj}(C,D)
    \]
    of mapping \spacesb computed in $\glGrp^{\inj,\ori}_{\et}$ and $\glGrp^{\inj}_{\et}$, respectively.
\end{proposition}
\begin{proof}
    To prove existence of the orientation classifier we might assume that $D$ is a formal group by \Cref{prop:elliptic-curve-oriented-iff-completion}. In this situation, the existence is a result of Lurie's \citeProp{4.3.13}{ell2}. 

    Now let $C$ be an oriented \Spalb with $C(0)=\Spec(R)$ for some $\bE_{\infty}$-ring $R$. By pullback pasting, a morphism $C\to D^{\ori}$
	is \monicb if and only if the composite
	\[
		C \to D^{\ori}\to D
	\]
	is \monic.
	Let $f\colon C\to D$ be a \monicb morphism and regard $R$ as an
	$S$-algebra via the map induced by $f(0)$. Write
	$D_R\coloneqq D\times_{\Spec(S)}\Spec(R)$ and let
	$f_R\colon C\to D_R$ be the induced morphism over $\Spec(R)$.
	Since $f_R$ is \monic, it induces an equivalence
	$\omega_{D_R}\to\omega_C$ compatible with the Bott maps, by
	\Cref{lem:monic-morphism-in-AG-context}. Thus composing the
	orientation of $C$ with $f_R$ gives an orientation $\sigma_f$
	of $D_R$ by \Cref{lem:orientation-in-AG-context}.

	By the mapping-space formula for the cartesian unstraightening in
	\Cref{defn:category-of-preoriented-preAb-objects}, a lift of $f$
	to an orientation-preserving morphism $C\to D^{\ori}$ amounts to
	an $S$-algebra map $f_0\colon S_D^{\ori}\to R$ together with a
	path from $f_0^*\sigma^{\univ}$ to $\sigma_f$. Hence the fiber of
	\[
	    \Map_{\ori,\inj}(C,D^{\ori})\too\Map_{\inj}(C,D)
	\]
	over $f$ is the fiber over $\sigma_f$ of
	\[
	    \Map_{\CAlg_S}(S_D^{\ori},R)\too\operatorname{Or}(D_R),
	    \qquad f_0\mapsto f_0^*\sigma^{\univ}.
	\]
	The latter map is an equivalence by the defining property of
	$S_D^{\ori}$. Its fiber over $\sigma_f$ is therefore contractible.
	This proves the proposition.
\end{proof}
\subsection{1-dimensional algebraic tori}

We now introduce a further class of examples coming from the multiplicative group $\mathbb{G}_m$.

\begin{example}\label{exmp:multiplicative-group}
	The (flat) multiplicative group 
	$$\bG_m\colon \LatZ^{\op}\to {\Stk_{\et}}, \qquad \Z^d\mapsto \Spec(\bS[\Z^d])$$
	defines a \preAbcurveb and, consequently, also a \Spal.
\end{example}

\begin{remark}
We will prove in \Cref{sec:gen-global-sect-of-G-m} that the equivariant family of cohomology theories associated to $\bG_{m,\KU}^{\ori}$ is precisely equivariant complex $K$-theory. Moreover, its associated global ring $\Gamma_{\gl}(\bG_{m,\KU}^{\ori})$ is equivalent to $\KU_{\gl}$, as defined by Schwede.
\end{remark}

\begin{definition}\label{defn:form-of-multiplicative-group}
    Let $R$ be an $\bE_{\infty}$-ring. A
    \tdef{$1$-dimensional algebraic torus over $R$}
    is an abelian group object $C$ in ${\Stk_{\et}}_{/\Spec(R)}$ such that
    there is a faithfully flat étale\footnote{Classically, a torus is defined by fpqc-local splitting \cite[Exp.~IX, D\'efinition~1.3]{SGA3II}. See also \citeDef{A.1}{LawsonNaumann2014} in rank one. Such a torus splits étale locally by \cite[Exp.~X, Corollaire~4.5]{SGA3II}. We prove the spectral analogue in \Cref{prop:fpqc-descent-for-algebraic-tori}.} morphism of $\bE_{\infty}$-rings
    $R\to R'$ and an equivalence
    \[
        C\times_{\Spec(R)}\Spec(R')
        \simeq
        \bG_{m,R'},
        \qquad
        \bG_{m,R'}\coloneqq \bG_m\times\Spec(R'),
    \]
    of abelian group objects in ${\Stk_{\et}}_{/\Spec(R')}$.

    Let $\cM$ be an étale stack. A
    \tdef{$1$-dimensional algebraic torus over $\cM$}
    is an abelian group object $C$ in ${\Stk_{\et}}_{/\cM}$ such that, for
    every $\bE_{\infty}$-ring $A$ and every map
    $\Spec(A)\to\cM$, the pullback
    \[
        C\times_{\cM}\Spec(A)
    \]
    is a $1$-dimensional algebraic torus over $A$.
\end{definition}
\begin{observation}
	By flatness, the category of $1$-dimensional algebraic tori over a nonconnective spectral DM-stack $\cM$ sits fully faithfully in the category of \preAbcurvesb over $\cM$.
\end{observation}
\begin{definition}
An \tdef{oriented $1$-dimensional algebraic torus over $\cM$}
is a $1$-dimensional algebraic torus over $\cM$ together with an orientation of the underlying \Spal.
\end{definition}

\begin{example}\label{glossary:G075}
By \citeCor{4.3.27}{ell2} and Snaith's theorem, the orientation classifier of $\bG_m$ is periodic complex $K$-theory $\mathrm{KU}$, so that the base-change $\bG_{m,\KU}$ is an oriented $1$-dimensional algebraic torus over $\Spec(\KU)$.
\end{example}
\begin{example}
    We say an algebraic torus over $\Spec(R)$ is split if it is equivalent to $\bG_{m,R}$. Not all algebraic tori are split. A classic example is the subvariety of the plane $\mathbb{A}^2_{\mathbb{R}}$ cut out by the equation $x^2+y^2-1=0$ equipped with complex multiplication. This is not isomorphic to $\bG_m$, but becomes $\bG_m$ after extension to $\mathbb{C}$. 
\end{example}

\subsubsection{The universal 1-dimensional algebraic torus}

\begin{definition}\label{glossary:G076}
We denote the functor $\CAlg\to \An$ that sends $R$ to the groupoid core of the category of $1$-dimensional algebraic tori over $R$ by $\mdef{\cM_{\bG_m}}$. We denote the functor $\CAlg\to \An$ that sends $R$ to the groupoid core of the full subcategory of \emph{oriented} \Spalsb over $R$ spanned by 1-dimensional algebraic tori by $\mdef{\cM_{\bG_m}^{\ori}}$.
\end{definition}

Let us denote quotients by groupoid actions $\cG \curvearrowright  \cM$ in $\Stk_{\et}$ by \phantomsection\label{page:quotient-stack}$\cM\sslash \cG$.

\begin{proposition}\label{prop:moduli-of-forms-of-mulitplicative-group}
	The map $\pt \to \cM_{\bG_m}$ classifying $\bG_m$ descends to an equivalence
	\[
		\pt \sslash C_2 \too  \cM_{\bG_m}
	\]
	in $\Stk_{\et}$.
\end{proposition}


\begin{proof}
By \Cref{prop:stacks-are-small-sheaves} we may work in the category of étale sheaves on large \spaces.
By the definition of an algebraic torus, the map $p\colon\pt \to \cM_{\bG_m}$ is an étale effective epimorphism. Since groupoids in étale sheaves are effective, it suffices to show that the \v{C}ech nerve of $p$ is equivalent to the group object $C_2$. By the definition of $\cM_{\bG_m}$, the \v{C}ech nerve of $p\colon\pt\to\cM_{\bG_m}$ is the groupoid object associated to the automorphism sheaf
	\[
		\CAlg \too \Grp(\An), \qquad R \mapsto \operatorname{Aut}_{\Ab(\CAlg_R^{\op})}(\bG_{m,R}).
	\]
	By \Cref{prop:endomorphisms-strict-Gm}, the endomorphism sheaf is the locally constant ring sheaf $\underline{\Z}_{\mathrm{Zar}}$. Its subsheaf of units, which is the automorphism sheaf displayed above, is $\underline{\Z}_{\mathrm{Zar}}^{\times}=\{\pm1\}\cong C_2$. This proves the result.
\end{proof}
To compute endomorphisms of $\bG_{m,R}\coloneqq \bG_m \times \Spec(R)$, we need to introduce notation.
\begin{notation}[Coalgebras]
	For an $\bE_{\infty}$-ring $R$, write
	\[
	\cCAlg_R
	\coloneqq
	\CAlg\bigl(\Mod_R(\Sp)^{\op}\bigr)^{\op}
	\]
	for the category of commutative coalgebra objects in $\Mod_R(\Sp)$.
	The symmetric monoidal functor
	\[
	R\otimes_{\bS}\Sigma^\infty_+(-)
	\colon
	(\Spc,\times)
	\longrightarrow
	(\Mod_R(\Sp),\otimes_R)
	\]
	equips
	\[
	R[\Z]=R\otimes_{\bS}\Sigma^\infty_+\Z
	\]
	with its canonical commutative coalgebra structure.
\end{notation}
Let $\underline{\Z}_{\mathrm{Zar}}\colon \CAlg^{\heart}\to \Set$ denote the Zariski
sheafification of the constant presheaf with value $\Z$.

\begin{proposition}[Cartier dual of the strict multiplicative group]
	\label{prop:endomorphisms-strict-Gm}
	Let $R$ be an $\bE_{\infty}$-ring. There are natural equivalences of \spacesb
	\begin{align}
		\Map_{\Ab(\CAlg_R^{\op})}
		\bigl(\bG_{m,R},\bG_{m,R}\bigr)
		\simeq
		\Map_{\cCAlg_R}\bigl(R,R[\Z]\bigr)\simeq \underline{\Z}_{\mathrm{Zar}}(\pi_0(R)).
		\label{eq:endomorphisms-strict-Gm}
	\end{align}
	In particular, these \spacesb are $0$-truncated. This isomorphism $\End(\bG_{m,R})\to \underline{\Z}_{\mathrm{Zar}}(\pi_0(R))$ is a ring isomorphism.
\end{proposition}
\begin{remark}\label{rem:relative-spherical-group-rings}
	The conclusion of
	\Cref{prop:endomorphisms-strict-Gm} is also asserted in
	\citeRem{~6.10}{HedenlundMoulinos2025}. In their argument, the authors incorrectly
	cite \citeThm{~1.1}{CarmeliNikolausYuan2024}, applying the theorem after replacing the sphere spectrum $\bS$ by an arbitrary $\bE_{\infty}$-ring.
	However, the cited result is false in this generality.
\end{remark}

\begin{proof}[Proof of \Cref{prop:endomorphisms-strict-Gm}]
	Let
	\[
	\cG_R\colon
	\CAlg_R
	\longrightarrow \Ab(\Spc)
	\]
	denote the functor of points of $\bG_{m,R}$. The Yoneda lemma provides an equivalence
	\[
	\Map_{\Ab(\CAlg_R^{\op})}
	\bigl(\bG_{m,R},\bG_{m,R}\bigr)
	\simeq
	\Map_{\Fun(\CAlg_R,\Ab(\Spc))}
	(\cG_R,\cG_R).
	\]
	
	Let
	\[
	U\colon
	\Ab(\Spc)
	\longrightarrow
	\CMon(\Spc)
	\]
	be the forgetful functor, and let
	\[
	\bA^1_R\colon\CAlg_R\to\CMon(\Spc), \qquad A\mapsto \Omega^{\infty}A
	\]
	denote the multiplicative $\bE_{\infty}$-space underlying an $R$-algebra, see \citeConstr{3.5.1}{ell1}. The universal property of the strict
	multiplicative group
	\citeConstr{1.6.10}{ell2} (cf. \citeRem{~1.6.13}{ell2})
	gives, for $M\in\Ab(\Spc)$ and
	$A\in\CAlg_R$, natural equivalences
	\[
	\Map_{\Ab(\Spc)}
	\bigl(M,\cG_R(A)\bigr)
	\simeq
	\Map_{\CMon(\Spc)}
	\bigl(UM,\bA^1_R(A)\bigr).
	\]
	Applying this adjunction pointwise gives
	\[
	\Map_{\Fun(\CAlg_R,\Ab(\Spc))}
	(\cG_R,\cG_R)
	\simeq
	\Map_{\Fun(\CAlg_R,\CMon(\An))}
	\bigl(U\cG_R,\bA^1_R\bigr).
	\]
	\citeRem{~1.6.13}{ell2} gives
	\[
	U\cG_R(A)
	\simeq
	\Map_{\CAlg_R}\bigl(R[\Z],A\bigr),
	\]
	and the $\bE_{\infty}$-monoid structure on the right is induced by
	the $\bE_{\infty}$-coalgebra structure on $R[\Z]$, as in
	\citeNot{~3.4.1 and Var.~3.4.2}{ell1}. Consequently,
	\[
	\Map_{\Fun(\CAlg_R,\Ab(\Spc))}
	(\cG_R,\cG_R)
	\simeq
	\Map_{\Fun(\CAlg_R,\CMon)}
	\left(
	\Map_{\CAlg_R}(R[\Z],-),
	\mathbb{A}^1_R \right).
	\]
	
	The universal property of the affine line  \citeProp{~3.5.6}{ell1} now gives
	\[
	\Map_{\Fun(\CAlg_R,\CMon)}
	\left(
	\Map_{\CAlg_R}(R[\Z],-),
	\bA_R^1
	\right)
	\simeq
	\Map_{\cCAlg_R}\bigl(R,R[\Z]\bigr).
	\]
	This proves the first equivalence in
	\eqref{eq:endomorphisms-strict-Gm}.
	
	Suppose next that $R$ is connective and $d$-truncated. For every
	nonempty finite subset
	$S\subset\Z$, let
	\[
	H_S\coloneqq
	R\otimes_{\bS}\Sigma^\infty_+S.
	\]
	The canonical coalgebra structure on the finite space $S$ makes
	$H_S$ a commutative $R$-coalgebra. Since
	\[
	\Z\simeq
	\underset{\substack{S\subset\Z\\0<|S|<\infty}}{\colim} \; S,
	\]
	we obtain
	\[
	R[\Z]\simeq
	\underset{\substack{S\subset\Z\\0<|S|<\infty}}{\colim} \; H_S
	\]
	as a flat commutative $R$-coalgebra; see
	\citeSec{~1.2.3}{ell2}. The unit coalgebra is compact among flat
	commutative $R$-coalgebras by \citeProp{~1.2.14}{ell2}; here we use
	that $R$ is truncated. Hence
	\[
	\Map_{\cCAlg_R}\bigl(R,R[\Z]\bigr)
	\simeq
	\underset{\substack{S\subset\Z\\0<|S|<\infty}}{\colim}\;
	\Map_{\cCAlg_R}(R,H_S).
	\]
	
	For finite $S$, the $R$-module $H_S$ is dualizable and
	$
	H_S^\vee\simeq R^S=\prod_{s\in S} R,
	$
	with coordinatewise multiplication. Finite
	coalgebra-algebra duality \citeCor{~3.2.5}{ell1} reverses arrows and
	gives
	\[
	\Map_{\cCAlg_R}(R,H_S)
	\simeq
	\Map_{\CAlg_R}
	\left(R^S,R\right).
	\]
	The $R$-algebra $R^S$ is finite \'{e}tale. By
	\'{e}tale rigidity \citeThm{~7.5.0.6}{HA} (or by an elementary direct argument), this mapping space is
	discrete and is canonically identified with
	\[
	\Map_{\CAlg_{\pi_0(R)}^{\heart}}
	\left(\pi_0(R)^S, \pi_0R\right).
	\]
	Its elements are the families $(e_s)_{s\in S}$ of idempotents in
	$\pi_0R$ satisfying
	\[
	e_s^2=e_s,
	\qquad
	e_se_{s'}=0\quad(s\neq s'),
	\qquad
	\sum_{s\in S}e_s=1.
	\]
	Equivalently,
	\[
	\Map_{\cCAlg_R}(R,H_S)
	\simeq
	\operatorname{C}
	\bigl(
	\lvert\Spec(\pi_0R)\rvert,
	S
	\bigr)_{\mathrm{disc}}
	\]
	is the set of continuous functions $|\Spec(\pi_0R)|\to S$ from the Zariski spectrum of $\pi_0(R)$.
	Passing to the filtered colimit gives
	\[
	\Map_{\cCAlg_R}\bigl(R,R[\Z]\bigr)
	\simeq
	\operatorname{C}
	\bigl(
	\lvert\Spec(\pi_0R)\rvert,
	\Z
	\bigr)_{\mathrm{disc}},
	\]
	in agreement with the description of constant groups in
	\citeEx{~2.5.7}{ell2}. Here every continuous $\Z$-valued
	function has finite image because $|\Spec(\pi_0R)|$ is quasi-compact.
	
	For an arbitrary connective $\bE_{\infty}$-ring $R$, nilcompleteness of
	flat coalgebras \citeProp{~1.2.11}{ell2} gives
	\[
	\cCAlg_R^{\mathrm{flat}}
	\simeq
	\lim_d\cCAlg_{\tau_{\leq d}R}^{\mathrm{flat}}.
	\]
	Consequently,
	\[
	\Map_{\cCAlg_R}\bigl(R,R[\Z]\bigr)
	\simeq
	\lim_d
	\Map_{\cCAlg_{\tau_{\leq d}R}}
	\left(
	\tau_{\leq d}R,
	(\tau_{\leq d}R)[\Z]
	\right).
	\]
	Every term is the same discrete space and the transition maps are the identity under
	these identifications.
	
	Finally, for nonconnective $R$, extension of scalars induces an
	equivalence
	\[
	\cCAlg_{\tau_{\geq0}R}^{\mathrm{flat}}
	\xrightarrow{\ \simeq\ }
	\cCAlg_R^{\mathrm{flat}}
	\]
	by \citeProp{~1.2.8}{ell2}. It carries the unit coalgebra
	$\tau_{\geq0}R$ to $R$ and
	$(\tau_{\geq0}R)[\Z]$ to $R[\Z]$. The result therefore follows from
	the connective case. 

	Compatibility with the ring structures does not involve any higher coherences and can be checked by tracing through the isomorphism.
\end{proof}

We can now easily deduce the oriented analog of the previous result. 

\begin{theorem}\label{thm:moduli-of-oriented-tori-as-quotient-stack}
	There is an equivalence of étale sheaves with values in large \spaces
	\[
		\Spec(\KU)\sslash C_2 \too \cM^{\ori}_{\bG_m}.
	\]
	In particular, $\cM^{\ori}_{\bG_m}\in {\Stk_{\et}}$ lies in étale stacks. The action of $C_2$ on $\KU$ is by complex conjugation. 
\end{theorem}
\begin{proof}
	The fiber of the forgetful morphism $\cM^{\ori}_{\bG_m}\to \cM_{\bG_m}$ over the point $\pt\to \cM_{\bG_m}$ classifying $\bG_m$ is the functor 
	\[
		R \mapsto \mathrm{Or}_R(\bG_{m,R}).
	\]
	$\KU$ being the orientation classifier of $\bG_m$ precisely says that the latter functor is represented by $\Spec(\KU)$. As effective epimorphisms are stable under pullbacks, the map $f\colon \Spec(\KU)\to \cM^{\ori}_{\bG_m}$ is an effective epimorphism. Pulling back the \v{C}ech nerve of $\pt \to \cM_{\bG_m}\simeq \pt \sslash C_2$ identifies the \v{C}ech nerve of $f$ with an action groupoid of a $C_2$-action on $\Spec(\KU)$. Since groupoid objects in étale sheaves are effective, we obtain an equivalence
	\[
		\Spec(\KU)\sslash C_2 \isoo \cM^{\ori}_{\bG_m}.
	\]
	This action on $\KU$ corresponds to the action of $C_2$ on $\mathrm{Or}_{\KU}(\bG_{m,\KU})$ induced by the $C_2$-action on $\bG_m$ via $[-1]\colon \bG_{m}\to \bG_m$. This action on $\KU$ can be identified with the stable Adams operation $\Psi^{-1}$; cf. \cite[p.~936]{Davies2025AdamsOperations}.
\end{proof}

\begin{definition}\label{constr:universal-oriented-form-of-Gm}
	We let $\cT^{\ori}_{\univ} \in \glGrp^{\ori}_{/\cM_{\bG_m}^{\ori}}$ denote the universal oriented torus. 
\end{definition}

\begin{example}[A non-split spectral torus]\label{exmp:non-split-spectral-torus}

	By the theorem, a 1-dimensional algebraic torus over $\Spec(R)$ is equivalent to a $C_2$-\'etale torsor, which by \'etale rigidity is equivalent to an \'etale $C_2$-Galois extension of $\pi_0(R)$. The associated algebraic torus is defined by the pullback:
    \[\begin{tikzcd}
	{\cT_{\rho}} & {\bG_m\sslash C_2} \\
	{\Spec(R)} & {\pt\sslash C_2.}
	\arrow[from=1-1, to=1-2]
	\arrow[from=1-1, to=2-1]
	\arrow["\lrcorner"{anchor=center, pos=0.125}, draw=none, from=1-1, to=2-2]
	\arrow[from=1-2, to=2-2]
	\arrow["\rho", from=2-1, to=2-2],
\end{tikzcd}\]
    where $C_2$ acts on $\bG_m$ by inversion and $\rho$ is the \'etale torsor classifying the Galois extension. Clearly $\cT_{\rho}$ is an example of a 1-dimensional algebraic torus. We denote by $\KU_{\rho}$ the orientation classifier of $\cT_{\rho}$. This is a form of $K$-theory, as envisioned by Morava \cite{Morava1989} and studied by Lawson--Naumann \cite[Ap.~A]{LawsonNaumann2014}. See also \cref{rem:Lawson-Naumann} below.

    As a concrete example we may consider the \'{e}tale $C_2$-Galois extension $\Z[\frac{1}{2},i]/\Z[\frac{1}{2}]$. Applying the construction above we obtain a 1-dimensional algebraic torus $\cT_{\mathrm{nd}}$ over $\mathbb{S}[\frac{1}{2}]$, which we can compute explicitly. Namely, since $2$ is invertible, the homotopy fixed-point spectral sequence gives, naturally in $L\in \LatZ$,
	\[
	\pi_*\Gamma\bigl(\cT_{\mathrm{nd}}(L)\bigr)
	\cong
	\pi_*\bS[1/2]\otimes_{\Z[\frac{1}{2}]}\bigl(\Z[1/2,i][L]\bigr)^{C_2},
	\]
    where $C_2$ acts by complex conjugation on the coefficients and by $-1$ on $L$. In particular, $\pi_0\Gamma(\cT_{\mathrm{nd}}(\Z))$ is the classical coordinate algebra of the non-split torus:
	\[
		\frac{\Z[\frac{1}{2}, a, b]}{(a^2+b^2-1)}.
	\] 
    By descent, the orientation classifier of $\cT_{\mathrm{nd}}$ is
	\[
	\mdef{\KU_{\mathrm{nd}}}
	\coloneqq
	\left(\KU[1/2,i]\right)^{hC_2}.
	\]
	The base change $\cT_{\mathrm{nd}}^{\ori}\coloneqq\cT_{\mathrm{nd}}\times_{\Spec(\bS[1/2])} \Spec(\KU_{\mathrm{nd}})$ is by definition canonically an oriented $1$-dimensional algebraic torus.

\end{example}

Let us end with some more observations. The following result is essentially the content of \citeEx{4.2.3.2}{balderrama2025affinenessreconstructioncomplexperiodicgeometry}. We use the terminology from \citeDef{4.6.1.1}{balderrama2025affinenessreconstructioncomplexperiodicgeometry}.
\begin{proposition}\label{prop:universal-oriented-torus-is-zero-affine}
	The functor $\cT^{\ori}_{\univ}\colon\LatZ^{\op}\to {\Stk_{\et}}$ underlying the universal oriented torus factors through $0$-affine, reconstructible, separated non-connective spectral Deligne-Mumford stacks. 
\end{proposition}
\begin{proof}
	By \citeThm{3.2.1.3}{balderrama2025affinenessreconstructioncomplexperiodicgeometry}, the fully faithful embedding of non-connective spectral Deligne-Mumford stacks preserves colimits when restricted to the wide subcategory of étale morphisms. Since the \v{C}ech nerve of $\Spec(\KU)\to \cM^{\ori}_{\bG_m}$ factors through étale morphisms of affine schemes, $\cM^{\ori}_{\bG_m}$ is representable by a separated spectral Deligne-Mumford stack. We proceed as in \citeEx{4.2.3.2}{balderrama2025affinenessreconstructioncomplexperiodicgeometry} to learn that $\cM^{\ori}_{\bG_m}$ is chromatically affine and therefore $0$-affine by \citeThm{4.4.0.2 and Ex.~4.6.2.3}{balderrama2025affinenessreconstructioncomplexperiodicgeometry}. Now, for all $L\in \LatZ$, the map $\cT^{\ori}_{\univ}(L)\to \cM_{\bG_m}^{\ori}$ is affine. We conclude that $\cT^{\ori}_{\univ}$ factors through $0$-affine, chromatically affine fpqc-stacks. But $0$-affine $+$ chromatically affine implies reconstructible by \citeThm{4.6.2.1}{balderrama2025affinenessreconstructioncomplexperiodicgeometry}.
\end{proof}
Note that by our definition of \preAbcurves, they take values in non-connective spectral DM-stacks. The rest of the \preAbcurveb axioms satisfy étale descent, so we conclude:
\begin{corollary}
    The universal oriented torus is a \preAbcurve.
\end{corollary}
Note that the underlying classical DM-stack of $\cM^{\ori}_{\bG_m}$ is $$(\cM^{\ori}_{\bG_m})^{\heart}\simeq \Spec(\pi_0\KU)\sslash C_2 \simeq \Spec(\Z)\sslash C_2,$$ the moduli stack of 1-dimensional algebraic tori over classical rings. In particular, $\cM^{\ori}_{\bG_m}$ is a separated $1$-localic complex-periodic spectral DM-stack. As the map $\Spec(\KU)\to\cM^{\ori}_{\bG_m} $ is faithfully flat, the structure sheaf of $\cM^{\ori}_{\bG_m}$ vanishes in odd degrees.
\begin{remark}\label{rem:Lawson-Naumann}
	Note that the structure sheaf of $\cM^{\ori}_{\bG_m}$ is an even weakly-$2$-periodic sheaf of $\bE_{\infty}$-rings on the small étale site of $\Spec(\Z)\sslash C_2$. We expect this sheaf to agree with the Lawson--Naumann construction \citeThm{~A.5}{LawsonNaumann2014}.
\end{remark}

Finally we observe that $\cM^{\ori}_{\bG_m}$, while defined tautologically to be an étale stack, is in fact an fpqc stack.

\begin{proposition}\label{prop:fpqc-descent-for-algebraic-tori}
    Let $R$ be an $\bE_{\infty}$-ring and $C$ an abelian group object in ${\Stk_{\et}}_{/\Spec(R)}$, which factors through fpqc-sheaves (\Cref{prop:stacks-are-small-sheaves}). Let $R\to R'$ be a faithfully flat $\bE_{\infty}$-algebra map and suppose there exists an equivalence $\Spec(R')\times_{\Spec(R)} C\simeq \bG_{m,R'}$ over $\Spec(R')$, then $C$ is a $1$-dimensional algebraic torus.
\end{proposition}
\begin{proof}
    It suffices to show that the moduli stack $\cM_{\bG_m}$ satisfies fpqc-descent. 
    By \Cref{prop:moduli-of-forms-of-mulitplicative-group} and the same argument as in \Cref{prop:universal-oriented-torus-is-zero-affine} the étale stack $\cM_{\bG_m}$ is representable by a separated non-connective spectral DM-stack. By \citeProp{3.2.2.4}{balderrama2025affinenessreconstructioncomplexperiodicgeometry}, any separated non-connective spectral DM-stack satisfies fpqc-descent.
\end{proof}

\subsection{Orientation in terms of completion for categorical curval pals}\label{sub:orientation-in-terms-of-completion}
In this digression, we prove a categorified version of \Cref{prop:elliptic-curve-oriented-iff-completion}. The latter states that a preorientation of an elliptic curve is an orientation if and only if it identifies the completion of the elliptic curve with the Quillen formal group. An advantage of our categorified version of \Cref{prop:elliptic-curve-oriented-iff-completion} is that it holds for all \Spalsb over a 0-affine base. The idea is to define the category of quasi-coherent sheaves on the completion without having to define the completion itself. 

\begin{convention}
    Let $\bQ\colon \Stk^{\op}\to \CAlg(\PrLst)$ be a category of stacks, $\bQ$ their quasi-coherent sheaves, and suppose the assignment satisfies the standard axioms \Cref{defn:geometric-context}. Let us fix a semi-separated \preAbObjb $C$ in stacks. 
\end{convention}
\begin{notation}\label{not:for-digression-orientation-in-terms-of-completion}
	For all $n\ge 0$, we denote the morphism induced by $\Z^n\to 0$ by $e\colon C(0)\to C(\Z^n)$. Let us write $\mdef{\bQ(C(\Z^n))_0} \subseteq \bQ(C(\Z^n))$ for the full subcategory of $e_*\!\unit$-local objects.
\end{notation}
\begin{warning}
    In this subsection we will denote the map $C(0)\to C(\Z^n)$ by $e$, independently of $n\ge 1$. In the rest of the article, the letter $e$ is reserved for the identity section $e\colon C(0)\to C(\Z)$. 
\end{warning}
\begin{remark}
By applying the affineness of $e$, we find that $X \in \bQ(C(\Z^n))_0$ if and only if $\map(M,X) = 0$ for all $M$ such that $e^* M = 0$.
\end{remark}

\begin{example}\label{exmp:qcoh-of-oriented-global-group}
    Suppose $\Stk={\Stk_{\et}^{\cn}}$ denotes the category of étale stacks on connective $\bE_{\infty}$-rings and $\bQ=\QCoh$ takes quasi-coherent sheaves. Suppose $e\colon C(0)\to C(\Z^n)$ is a closed immersion of spectral DM-stacks. Let $j\colon U\to C(\Z^n)$ denote the open complement of $Z:=\im(|e|)$.
    
    For $M\in \bQ(C(\Z^n))$ we have $e^*M\simeq 0$ if and only if $M\to  j_*j^*M$ is an equivalence. Consequently, the full subcategory $\bQ(C(\Z^n))_0$ consists precisely of the $Z$-complete objects in the sense of \Cref{sub:qcoh-on-completion-of-DM}. The 
    functor $$\bQ(C(\Z^n))_0 \too \QCoh\left(C(\Z^n)_{Z}^{\wedge}\right)$$ 
    induces an equivalence on connective objects, see \Cref{thm:qcoh-of-compl}.
\end{example}

\begin{definition}\label{glossary:G081}
We denote the left adjoint of the inclusion $\bQ(C(\Z^n))_0 \subseteq \bQ(C(\Z^n))$ by $\mdef{L_{0}^{\wedge}}\colon \bQ(C(\Z^n)) \to \bQ(C(\Z^n))_0$. 
\end{definition}

\begin{lemma}
Let $C$ be a semi-separated pal-object in $\Stk$. Then $\bQ(C(\Z^n))_0$ admits a unique symmetric monoidal structure such that $L_0^\wedge$ is symmetric monoidal.
\end{lemma}

\begin{proof}
Let $\cK=\ker(e^*)$. Since $e^*$ is a morphism in $\PrLst$, the pullback $\cK\simeq \bQ(C(\Z^n))\times_{\bQ(C(0))}0$ is presentable by \citeProp{5.5.3.13}{HTT}. Choose a small set $\{M_i\}$ of colimit-generators of $\cK$, enlarged to be closed under shifts. Then $\bQ(C(\Z^n))_0=\cK^\perp$ is the subcategory of objects local with respect to the maps $0\to M_i$, so its inclusion admits a left adjoint by \citeProp{5.5.4.15}{HTT}. Moreover, $\cK$ is a tensor ideal because $e^*$ is symmetric monoidal. Thus this localization is compatible with the symmetric monoidal structure, and \citeProp{2.2.1.9}{HA} equips it with the asserted symmetric monoidal structure.
\end{proof}

\begin{lemma}\label{lem:bousfield-completion-at-identity-section}
	Let $n\ge 0$ and suppose that $e_*\unit \in \bQ(C(\Z^n))$ is dualizable. 
	\begin{enumerate}[label=\alph*)]
		\item \label{item:restriction-conservative-on-completion} The functor $L_{0}^{\wedge}\colon\bQ(C(\Z^n))\to \bQ(C(\Z^n))_0 $ is the Bousfield localization at those morphisms $f$ with $e^*f$ an equivalence in $\bQ(C(0))$.
		\item\label{item:comanadic-completion} The functor $e^*\colon \bQ(C(\Z^n))\to \bQ(C(0))$ restricts to a conservative and limit-preserving functor $\bQ(C(\Z^n))_0 \to \bQ(C(0))$.
	\end{enumerate}
\end{lemma} 
\begin{proof}
	\ref{item:restriction-conservative-on-completion} follows directly from the definition of $\bQ(C(\Z^n))_0$. Note that since $C$ is semi-separated and therefore $e^*$ is affine, $e_*\colon  \bQ(C(0))\to \bQ(C(\Z^n))$ preserves and reflects limits. The composite functor
	\[
		\bQ(C(\Z^n))_0 \subseteq \bQ(C(\Z^n))\too[e^*]\bQ(C(0))\too[e_*]\bQ(C(\Z^n))
	\]
	is equivalent to $(e_*\unit)\otimes(-)$ by the projection formula. Since $e_*\unit$ is dualizable, this composite preserves limits. On the other hand, tensoring by $e_*\unit$ is always conservative on $e_*\unit$-local objects, and so we conclude \ref{item:comanadic-completion}.
\end{proof}
\begin{remark}\label{rem:coinduction-of-unit-dualizable}
    If $\cO(-e)\in \bQ(C(\Z))$ is dualizable, e.g., if $C$ is a \Spal, then so is $e_*\unit$. If $C$ is an orientable \Spal, then
    \begin{align}\label{eq:global-group-cohomology-of-full-induction}
        e_*\unit\, \simeq \,  \bH_{\bT^n}(\Sigma^{\infty}_+\bT^n,C) \qin\bQ(C(\Z^n)) 
    \end{align}
    is dualizable for all $n\ge 0$, by symmetric monoidality of $\bH_{\bT^n}(-,C)$, cf. \Cref{rem:cohomology-at-orbits}
\end{remark}

\begin{construction}
	Let $\sigma$ be a preorientation of the \preAbObjb $C$. For any $n\ge 0$, the preorientation $\bQ(C(\Z^n))\to \bQ(C(0))^{\Bclas{\bT^n}}$ inverts morphisms $f$ for which $e^*f$ is an equivalence. We obtain a unique symmetric monoidal factorization $\bQ(C(\Z^n))_0\to \bQ(C(0))^{\Bclas{\bT^n}}$ through the localization.
\end{construction}
\begin{theorem}\label{thm:orientation-in-terms-of-bousfield-completion}
	Let $\sigma$ be a preorientation of a \Spalb $C$. Suppose the monoidal unit generates $\bQ(C(0))$ as a localizing subcategory. Then the following are equivalent:
	\begin{enumerate}[label=\alph*)]
		\item $\sigma$ is an orientation.
		\item $\sigma$ induces an equivalence $\bQ(C(\Z))_0 \simeq \bQ(C(0))^{\Bclas{\bT}}$.
        \item\label{item:ur-completion-theorem} The preorientation $\sigma$ factors through an equivalence $\bQ(C(\PDual{-}))_0\xRightarrow{\simeq} \bQ(C(0))^{\Bclas{-}}$ of functors $\Glori^{\op}\to \CAlg(\PrLst)$. 
    \end{enumerate}
\end{theorem}
\begin{proof}
	Consider the following commutative diagram
	\[\begin{tikzcd}[cramped]
		{\bQ(C(\Z^n))_0} && {\bQ(C(0))^{\Bclas{\bT^n}}} \\
		& {\bQ(C(0))}
		\arrow["\sigma", from=1-1, to=1-3]
		\arrow["{e^*}"', from=1-1, to=2-2]
		\arrow["{\ev_{\pt}}", from=1-3, to=2-2]
	\end{tikzcd}\]
	of symmetric monoidal categories. The vertical functors admit right adjoints $e_*$ and $\Ran_{\pt}^{\Bclas{\bT^n}}$. If $n=1$ or $C$ is oriented, both adjunctions $e^*\!\dashv \!e_*$ and $\ev_{\pt}\!\dashv \Ran_{\pt}^{\Bclas{\bT^n}}$ are comonadic because \Cref{lem:bousfield-completion-at-identity-section} applies by \Cref{rem:coinduction-of-unit-dualizable}. In this case, by the co-Barr-Beck-Lurie theorem \citeCor{4.7.3.16}{HA}, the functor $\sigma\colon \bQ(C(\Z^n))_0\to \bQ(C(0))^{\Bclas{\bT}^n}$ is an equivalence if and only if the associated natural transformation
	$ e^*e_*(-) \Rightarrow (-)^{(S^1)^n}$ of endofunctors of $\bQ(C(0))$ is an equivalence. Since $e$ is affine, both functors preserve small colimits. Because $\bQ(C(0))$ is generated as a localizing category by the monoidal unit, the natural transformation is an equivalence if and only if it evaluates to an equivalence $e^*e_*\unit \to \unit^{(S^1)^n}$ at the monoidal unit.
	
	By \Cref{lem:orientation-in-AG-context}, the map $\tj_{\sigma}\colon e^*e_*\unit \to \unit^{S^1}$ is an equivalence if and only if $\sigma$ is an orientation. Finally, if $\sigma$ is an orientation, then $e^*e_*\unit \to \unit^{(S^1)^{n}}$ is an equivalence; indeed, a diagram chase identifies this map with the pullback of the equivalence \Cref{eq:global-group-cohomology-of-full-induction} along $e^*$. If you'd like to avoid the diagram chase, apply \Cref{prop:higher-dim-self-intersection-of-unit} to $\bQ\circ C$ and conclude by affine base-change \Cref{prop:affine-pullbacks}.
\end{proof}

\begin{remark}
    Our condition that the monoidal unit generates $\bQ(C(0))$ as a localizing subcategory is slight weaker than the notion of $0$-affineness, which also demands that the unit is compact. Thus, \cref{thm:orientation-in-terms-of-bousfield-completion} applies to all the examples of $0$-affine stacks $C(0)$ from \cite{MathewMeier} and \cite{balderrama2025affinenessreconstructioncomplexperiodicgeometry}, e.g.\ many spectral schemes and the moduli of oriented $1$-dimensional tori or elliptic curves. But it also applies to examples with non-compact unit like the quotient stack $C(0) = \Spec \mathbb{F}_2[u^{\pm 1}]\sslash C_2$ (with $|u|=2$). 
\end{remark}

\section{Curval pals in affine schemes}
\label{sec:T-unipotent-global-rings}
In this section we specialize and consider \Spalsb in the category of affine schemes $\CAlg(\Sp)^{\op}$. Recall that $\CAlg(\Sp)^{\op}$ is canonically a full subcategory of $\oAff$ via identifying an $\bE_{\infty}$-ring with its symmetric monoidal category of modules. In particular we can restrict the adjunction
\[
    \Mod_{\bullet}\colon \CAlg(\Spglab)\rightleftarrows (\glGrp_{\cat}^{\ori,\inj})^{\op}\noloc \Gamma_{\gl}
\]
of \Cref{thm:ur-adjunction} to $\glGrp_{\aff}$, the category of \Spalsb in affine schemes. As the main result of this section, we will show that the adjunction above restricts to an equivalence
\[
    (-)^{\bullet}\colon \CAlg(\Spglab)_{\TAff}\xleftrightarrow{\;\simeq\;}(\glGrp_{\aff}^{\ori,\inj})^{\op}\noloc \Gamma_{\gl},
\]
onto the category of $\cT$-unipotent global rings, which we define in \Cref{subsec:T-unipotent-rings}.

The section is structured as follows:
As mentioned, in \Cref{subsec:T-unipotent-rings}, we introduce the definition of the full subcategory $\CAlg(\Spglab)_{\TAff} \subseteq \CAlg(\Spglab)$ of \TAffineb \abglRings. Most conveniently, \Cref{prop:recognition-of-T-unipotence-of-global-ring} gives an easy way to recognize when an \abglRingb is \TAffine. In \Cref{subsec:wood-types}, we discuss a large class of $\bE_{\infty}$-rings whose Borel theories are \TAffine. Finally, in \Cref{subsec:classification-of-unipotent-abl-global-rings} we prove the above equivalence of categories: \TAffineb \abglRingsb are classified by their torus fixed point diagrams.

\subsection{\texorpdfstring{\TAffine}{T-unipotent} global rings}\label{subsec:T-unipotent-rings}
We begin by recalling a characterization of equivariant unipotence, following \cite{Greenlees_monogenic}. We begin with the following lemma, whose proof is a mild generalization of the arguments in \citeLem{4.4}{Greenlees_monogenic}.
\begin{proposition}\label{prop:recognition-of-unipotence-at-a-torus}
	Let $T$ be a torus and $R\in \CAlg(\Sp_T)$. Then, the following are equivalent:
	\begin{enumerate}[label=(\alph*)]
		\item The fixed point functor $(-)^T\colon \Mod_{R}(\Sp_T)\to \Mod_{R^T}(\Sp)$ is a (necessarily symmetric monoidal) equivalence of categories.
		\item\label{item:recognition-of-T-unipotent} For all surjective characters $W\colon T\onto\bT$ the invertible  $R$-module $R\otimes \Sigma^{\infty}S^W$ lies in the thick subcategory of $\Mod_{R}(\Sp_T)$ generated by the unit. 
	\end{enumerate}
\end{proposition}
\begin{proof}
	For the proof, and often throughout this section, we identify pointed spaces with their suspension spectra. The forward direction is clear, so let us assume that \ref{item:recognition-of-T-unipotent} holds. By the Schwede-Shipley theorem, see \Cref{rec:taking-modules-as-left-adjoint}, it suffices to show that $\Mod_R(\Sp_T)$ is compactly generated by the unit. To finish the proof, we show by induction on the codimension of $H\le T$ that $R\otimes (T/H)_+$ lies in the thick subcategory of $\Mod_{R}(\Sp_T)$ generated by the unit.
	
	We start with the case that $\dim(H)=\dim(T)$ and thus $H=T$. 
    Thus, $R\otimes (T/H)_+ =R$ and there is nothing to show.
	
	Now let $1\le n\le \dim(T)$ and assume that $R\otimes (T/A)_+\in \mathrm{thick}(R)$ for all $A\le T$ of codimension $<n$. Let $H\le T$ be of codimension $n$. We need to show that $R\otimes (T/H)_+\in \mathrm{thick}(R)$. We can choose a chain of subgroups $H\le A\le T$ such that the quotient group $A/H$ is a $1$-dimensional torus: Indeed, upon passage to Pontryagin duals, this amounts to the fact that any surjective map $f\colon\Z^{\dim(T)}\to \PDual{H}$ of abelian groups with $\mathrm{rank}(\ker(f))\ge 1$ can be factored into a composite $f\colon \Z^{\dim(T)}\too[g]\PDual{A}\too[h]\PDual{H}$ with $g$ and $h$ surjective and $\ker{h}$ free of rank $1$.
	
	We write $V\colon A\onto A/H\cong \bT$ for the quotient map. We have a cofiber sequence of pointed $A$-spaces
	\[
	(A/H)_+ \too S^0\too[s_0] S^V.
	\] 
	Applying $R\otimes \Ind_A^T(-)$, we obtain a cofiber sequence of $R$-modules
	\[
	R\otimes (T/H)_+ \too R\otimes (T/A)_+ \too R\otimes \Ind_A^T(S^V). 
	\]
	Note that by our choice of $A\le T$, the subgroup $A$ has codimension less than $n$ in $T$. By the induction hypothesis, $R\otimes (T/A)_+$ lies in the thick subcategory generated by the unit. Thus, it suffices to show that $R\otimes \Ind_A^T(S^V)$ lies in the thick subcategory generated by the unit. We can extend $V\colon A\onto \bT$ to a surjective character $W\colon T\onto \bT$. Then, $S^V=\Res_A^T(S^W)$ and the left projection formula provides an equivalence of $R$-modules
	\[
	R\otimes \Ind_A^T(S^V) \isoo \left(R\otimes S^W\right)\otimes_R (R\otimes (T/A)_+).
	\]
	We already noted that $(R\otimes  (T/A)_+)$ lies in the thick subcategory generated by the unit and $\left(R\otimes S^W\right)\in \mathrm{thick}(R)$ holds by assumption. Because the thick subcategory generated by the unit of $\Mod_R(\Sp_T)$ is closed under tensor products, we are done.
\end{proof}
\begin{definition}\label{defn:T-uni-potent-global-ring}
	An \abglRingb $R\in \CAlg(\Spglab)$ is called \tdef{\TAffine} if for all $T\in \Tori$ the $T$-fixed point functor 
	\[
	(-)^T\colon \Mod_{R_T}(\Sp_T) \too \Mod_{R^{\Bgl{T}}}(\Sp)
	\]
	is a (necessarily symmetric monoidal) equivalence. 
\end{definition}
\begin{proposition}\label{prop:recognition-of-T-unipotence-of-global-ring}
	An \abglRingb $R_{\gl}\in \CAlg(\Spglab)$ is \TAffineb if and only if the invertible $R_{\bT}$-module $R_{\bT}\otimes \Sigma^{\infty}S^{\tau}$ lies in the thick subcategory of $\Mod_{R_{\bT}}(\Sp_{\bT})$ generated by $R_{\bT}$.
\end{proposition}
\begin{proof}
		Once again we identify pointed spaces with their suspension spectra. The \enquote{only if} is clear, so let us assume that $R_{\bT}\otimes S^{\tau}$ lies in the thick subcategory of $\Mod_{R_{\bT}}(\Sp_{\bT})$ generated by the unit and let $T\in \Tori$. By \Cref{prop:recognition-of-unipotence-at-a-torus} we need to show that for any surjective character $W\colon T\to \bT$ the $R_T$-module $R_{T}\otimes S^{W}$ lies in the thick subcategory of $\Mod_{R_{T}}(\Sp_{T})$ generated by the unit. Because $W^*(S^{\tau})=S^W$ it suffices to show that the full subcategory
	\[
			(W^*)^{-1}(\mathrm{thick}(R_T)):=\, \left\{ X \in  \Mod_{R_{\bT}}(\Sp_{\bT}) \,\mid\, W^*X \in \mathrm{thick}(R_T)  \right\} \; \subseteq \Mod_{R_{\bT}}(\Sp_{\bT})
	\]
		contains $R_{\bT}\otimes S^{\tau}$. Because $W^*\colon \Mod_{R_{\bT}}(\Sp_{\bT}) \to  \Mod_{R_{T}}(\Sp_{T})$ is a symmetric monoidal left adjoint, $(W^*)^{-1}(\mathrm{thick}(R_T))$ is a thick subcategory containing the unit. Using our assumption, we see indeed
	\[
			R_{\bT}\otimes S^{\tau} \;\in \; \mathrm{thick}(R_{\bT}) \; \subseteq \; (W^*)^{-1}(\mathrm{thick}(R_T)).\qedhere
	\]
\end{proof}
This simple result has the following interesting corollary. 

\begin{corollary}\label{cor:T-affine-downwoard-closed}
    Let $R_{\gl}\to S_{\gl}$ be a morphism of \abglRingsb. If $R_{\gl}$ is \TAffine, then so is $S_{\gl}$.
\end{corollary}
\begin{examples}\label{exmp:unipotent-global-spectra}
	Recall that whenever $R_{\gl}\in \CAlg(\Spglab)$ is complex orientable in the sense of \Cref{defn:complex-orientation-global-ring}, it admits Thom isomorphisms and so $R_{\bT}\otimes S^{\tau}\simeq \Sigma^2R_{\bT}$ is complex stable. In particular, any complex orientable global ring $R_{\gl}$, such as $\KU_{\gl}$ and $\MU_{\gl}$, are \TAffine. However, there are many more examples, such as global topological $K$-theory $\KO_{\gl}\in \CAlg(\Spglab)$, which is \TAffine by \citeThm{9.14}{MNN17} but not complex orientable.
\end{examples}

\subsection{Wood-type Borel theories are \texorpdfstring{\TAffine}{T-affine}}\label{subsec:wood-types}
We fix notation for the Borel construction.
\begin{notation}\label{not:Borel-construction}
    Let $(-)^b\colon \Sp \to \Spglab$ denote the right adjoint of the restriction to the trivial group. For any $A\in \Ab_{\CptLie}$, uniqueness of right adjoints identifies the composite functor 
    \[
        \Sp \too[(-)^b] \Spglab \too[\Res_{A}] \Sp_A
    \]
    with the $A$-equivariant Borel construction, that is, the composite functor
    \[
        \mdef{(-)^b}\colon \Sp \too[\const] \Fun(\Bclas{A}, \Sp)\too[\sigma_*] \Sp_A.
    \]
    Here the second functor is the right adjoint of the underlying naive $A$-spectrum functor $\sigma^*$. 
\end{notation}
The following theorem implies that the Borel construction of an $\bE_{\infty}$-ring is a \TAffineb \abglRingb if it admits a complex-orientable, finite and descendable \enquote{extension}. We want to highlight that this extension does not need to admit any multiplicative structure.
\begin{theorem}\label{thm:wood-type-implies-T-affine}
    Let $R$ be an $\bE_{\infty}$-ring and let $X$ be a compact $R$-module. Suppose that:
    \begin{enumerate}[label=(W\arabic*)]
        \item\label{item:complex-orientable-spectrum} there is an $R$-module map $u\colon \Sigma^{\infty}\Bclas{\bT}\otimes X\to \Sigma^2 X$ such that the composite
    \[
        \Sigma^2X \simeq X\otimes \Sigma^{\infty} \C\bP^1\too X\otimes \Sigma^{\infty}\Bclas{\bT} \too[u] \Sigma^2 X
    \] is an equivalence; and 
    \item\label{item:thick-generation} $X$ thickly generates $R$, in the sense that 
    $
            R \in \thick_{\Mod_R}(X).
    $
    \end{enumerate}
    Then, the global Borel construction $R^b$ is a \TAffineb \abglRing. 
\end{theorem} 
\begin{proof}
    Our goal is to apply the criterion from \Cref{prop:recognition-of-T-unipotence-of-global-ring}. Let $\underline{X}$ denote $X$ equipped with the trivial $\Bclas{\bT}$-action. Since homotopy orbits are left adjoint to the
    constant-object functor, there are natural equivalences
    \begin{align}\label{eq:pf-wood-implies-T-uni-adjunction}
        &\Map_{
            \Fun(\Bclas{\bT},\Mod_R)
        }
        \bigl(
            \sigma^*\bS^\tau\otimes\underline{X},
            \Sigma^2\underline{X}
        \bigr) \nonumber\\
        &\qquad \simeq
        \Map_{\Mod_R}
        \bigl(
            (\sigma^*\bS^\tau\otimes\underline{X})_{h\bT},
            \Sigma^2X
        \bigr) \nonumber\\
        &\qquad\simeq
        \Map_{\Mod_R}
        \bigl(
            (\sigma^*\bS^\tau)_{h\bT}\otimes X,
            \Sigma^2 X
        \bigr). 
    \end{align} 
	    Note that the left adjoint $(-)_{h\bT}\circ\sigma^*\colon \Sp_{\bT}\to \Sp$ of the Borel construction sends the zero section $S^0\to  S^{\tau}$ to the zero section
    \[
        s_0\colon \Bclas{\bT}_+ \too \Bclas{\bT}^{\gamma_1}
    \]
	    of the Thom space of the universal line bundle; see, e.g., \Cref{eq:orbits-of-zero-section} for a generalization of this fact. In the following, we will implicitly use that the zero-section restricts to an equivalence $s_0\colon \Bclas{\bT}\to \Bclas{\bT}^{\gamma_1}$ of pointed spaces. Consider the map
    \begin{align*}
        u^{\sharp}\colon \sigma^*\bS^{\tau}\otimes  \underline{X} \too  \Sigma^2\underline{X} \qin \Fun(\Bclas{\bT},\Mod_R)
    \end{align*}
    corresponding to $u$ under the above equivalence \eqref{eq:pf-wood-implies-T-uni-adjunction}. A diagram chase identifies the underlying map of $R$-modules of $u^{\sharp}$ with the composite in \ref{item:complex-orientable-spectrum}. Since equivalences in $\Fun(\Bclas{\bT},\Mod_R)$ are detected on underlying objects, $u^{\sharp}$ is an equivalence, as well.
    Applying $\sigma_*$, we obtain an equivalence
    \begin{align*}
        \bS^{\tau}\otimes X^{b} \isoo \sigma_*(\sigma^*\bS^{\tau}\otimes  \underline{X})\xrightarrow{\sigma_* u^{\sharp}} \Sigma^2 X^b.
    \end{align*}
   The projection formula applies here because $\bS^\tau$ is dualizable in $\Sp_{\bT}$ and $\sigma^*$ is a symmetric monoidal left adjoint to $\sigma_*$.
   
   It follows that $\bS^{\tau}\otimes X^b$ lies in the thick subcategory of $\Mod_{R^b}(\Sp_{\bT})$ spanned by $X^b$. Since $R$ is thickly generated by $X$, we conclude that $\bS^{\tau}\otimes R^b$ lies in the thick subcategory generated by $\bS^{\tau}\otimes X^b$. Consequently,
    \[
        \bS^{\tau}\otimes R^b \;\in\; \thick(\bS^{\tau}\otimes X^b)\, \subseteq \, \thick(X^b) \,\subseteq \, \thick(R^b),
    \]
    where these denote thick subcategories of $\Mod_{R^b}(\Sp_{\bT})$.
    In the last step, we used that $X$ is a compact $R$-module.
\end{proof}
Wood's theorem is that the $\mathrm{ko}$-module map $\mathrm{ko}\otimes \cofib(\eta)\to \mathrm{ku}$ is an equivalence (the map is induced by the $\bE_{\infty}$-ring map $\mathrm{ko} \to \mathrm{ku}$ and vanishing of $\eta$ in $\pi_1\mathrm{ku}$). Because $\bS\in \thick_{\Sp}(\cofib(\eta))$ this an instance of the following situation (set $R=\mathrm{ko}$ and $F=\cofib(\eta)$):
\begin{corollary}\label{cor:complex-oriented-christian}
    Consider a $\bE_{\infty}$-ring $R$. Suppose there exists a spectrum $F$ such that $X\coloneqq R\otimes F$ is a compact $R$-module with $R\in \thick_{\Mod_R}(X)$ and $X$ is a complex-orientable spectrum in the sense of Carrick \citeDef{2.3}{Carrick_2026}. Then, the global Borel construction $R^b$ is a \TAffineb \abglRing.
\end{corollary}
\begin{proof}
	It remains to verify condition \ref{item:complex-orientable-spectrum}.
    Since $X$ is complex-orientable, the splitting in \cite[proof of Prop.~2.7]{Carrick_2026}, shows that the bottom-cell inclusion
    $X \otimes \Sigma^\infty\C\bP^1\to X\otimes \Sigma^\infty\Bclas{\bT}$
    admits a retraction $v$ in spectra. The composite map
    \[
        F\otimes \Sigma^\infty\Bclas{\bT} \to X\otimes \Sigma^\infty\Bclas{\bT}\too[v] X\otimes \Sigma^\infty\C\bP^1
    \]
    is adjoint to an $R$-module map $u\colon X\otimes \Sigma^\infty \Bclas{\bT}\to \Sigma^2X $ which restricts to the identity on the bottom cell. 
\end{proof}
\begin{example}
    By Wood's classical theorem, the hypotheses of \Cref{cor:complex-oriented-christian} are met for $R=\mathrm{ko}$. Therefore, the Borel theory $\mathrm{ko}^b$ is \TAffine, even though $\mathrm{ko}$ is not complex orientable. 
\end{example}
\begin{examples}[Wood-type $\bE_{\infty}$-rings]\label{exp:wood-type-rings}
    Let $p$ be a prime and $R$ be a $p$-local $\bE_{\infty}$-ring. Suppose there is $F\in \Sp_{(p)}^{\omega}$ with non-zero rational homology such that $X\coloneqq R\otimes F$ is complex-oriented in the sense of Carrick \citeDef{2.3}{Carrick_2026}. By the thick subcategory theorem $\bS_{(p)}\in \thick_{\Sp_{(p)}}(F)$ and \Cref{cor:complex-oriented-christian} applies to the compact $R$-module $X$. Any finite $\mathrm{BP}$-projective spectrum $F$ has non-zero rational homology, so that the previous discussion applies to any \tdef{wood-type} $\bE_{\infty}$-ring $R$ in the sense of Carrick \citeDef{2.30}{Carrick_2026}.  We conclude that $R^b$ is a \TAffineb \abglRing.
    
    For example, for any prime $p$, $p$-local $\mathrm{tmf}$ is Wood-type, e.g. see \citeEx{2.32}{Carrick_2026}. Consequently, the Borel theory $(\mathrm{tmf}_{(p)})^b$ is a \TAffineb \abglRing.
\end{examples}

\begin{examples}[Higher real $K$-theory]
	      Fix a height $n$ formal group $\Gamma$ over a perfect field $k$ of characteristic $p$ and a finite subgroup  $G$ of the corresponding Morava stabilizer group. Let $\mathrm{EO}_n(G)$ denote the homotopy fixed points of the Lubin-Tate theory $E(k,\Gamma)$ with respect to $G$. It is a theorem of Meier–Naumann–Noel that $\mathrm{EO}_n(G)$ is Wood-type in the sense of Carrick; see \citeEx{2.31}{Carrick_2026}. By \Cref{exp:wood-type-rings}, the Ab-global Borel theory associated to the higher real $K$-theory $\mathrm{EO}_n(G)$ is \TAffine.
\end{examples}
We end with a non-example. Let $p$ be a prime. Let $R$ be an $\bE_{\infty}$-ring that admits an $\bE_{\infty}$-ring map $R\to \bS_{p}^{\wedge}$ to the $p$-complete sphere, then the Borel theory $R^b$ is not \TAffine. By \Cref{cor:T-affine-downwoard-closed}, it suffices to show that $(\bS_{p}^{\wedge})^b$ is not \TAffine.
\begin{example}\label{exm:Borel-sphere-not-unipotent}
    Let $R$ be a nonzero connective $\bE_{\infty}$-ring and suppose the Borel theory $R^b$ is \TAffine. Since $\Mod_{R^b}(\Sp_{\bullet})$ is an oriented \Spalb in $\oAff$, the canonical map 
    \[
        \tj\colon R\otimes_{R^{\Bclas{\bT}}} R \too R^{S^1}
    \]
    is an equivalence, cf. \Cref{lem:orientation-in-AG-context}. Thus, $R^{\Bclas{\bT}}$ can't be connective. But $(\bS_{p}^{\wedge})^{\Bclas{\bT}}$ is connective by the $S^1$-Segal conjecture \cite{nishida1983segal}. 
\end{example}

\subsection{Classifying \texorpdfstring{$\cT$}{T}-unipotent Ab-global \texorpdfstring{$\bE_{\infty}$}{Eoo}-rings}\label{subsec:classification-of-unipotent-abl-global-rings}
In this \Cref{subsec:classification-of-unipotent-abl-global-rings}, we prove that \TAffineb \abglRingsb are classified by their torus fixed-points diagrams. 
Consider a category of stacks $\Stk$ as in \Cref{defn:geometric-context}. It comes with a quasi-coherent sheaf functor $\bQ\colon \Stk^{\op}\to \CAlg(\PrL).$
\begin{proposition}\label{prop:T-unipotent-gen-global-secs}
	Let $C\colon \LatZ^{\op}\to\Stk$ be a \Spalb in stacks. For any orientation of $C$, the following are equivalent:
	\begin{enumerate}
		\item The \hyperref[eq:genuine-global-section-functor]{genuine global sections} $\Gamma_{\gl}(C)\in \CAlg(\Spglab)$ of $C$ define a \hyperref[defn:T-uni-potent-global-ring]{\TAffine} \abglRing.
		\item The ideal sheaf $\cO(-e)$ lies in the thick subcategory of $\bQ(C(\Z))$ generated by the unit.
	\end{enumerate} 
\end{proposition}
\begin{proof}
	By \Cref{prop:recognition-of-T-unipotence-of-global-ring}, $\Gamma_{\gl}(C)$ is \TAffineb if and only if $S^{\tau}\otimes \Gamma_{\bT}(C)$ lies in the thick subcategory of $\Mod_{\Gamma_{\bT}(C)}(\Sp_{\bT})$ generated by the unit. By the equivalence of categories in \Cref{eq:counit-on-dualizables-global-group}, this happens if and only if the Spanier--Whitehead dual $\bD(\cO(-e))$ lies in the thick subcategory generated by the unit of $\bQ(C(\Z))$, cf. \Cref{eq:tautological-rep-sphere-in-modules-vs-ideal}. As the thick subcategory generated by the unit is closed under taking duals, we get the result.
\end{proof}
\begin{example}
    If $C(\Z)$ is an affine scheme, then $\bQ(C(\Z))^{\dbl}\simeq \Mod_{\Gamma(C(\Z))}(\Sp)^{\omega}$ is generated thickly by $\unit$, so that $\Gamma_{\gl}(C)$ is \TAffine.
\end{example}
\begin{examples}
    The genuine global sections of an oriented elliptic curve are not \TAffine. Indeed, let $p\colon E \to S$ be a an oriented elliptic curve over a non-empty locally even-periodic spectral scheme $S$. Suppose that $\cO(-e)$ lies in the thick subcategory generated by $\cO_{E}$. We can reduce to the case that there exists a section $P\colon S \to E$ that is disjoint from $e\colon S \to E$, by replacing $E$ by $E\times_S E\setminus e$ and $S$ by $E\setminus e$. Observe that  $\thick(\cO_{E})$ is closed under tensor products, duals and translation by $P$. Thus, $\cO(P-e) = \cO(P)\otimes \cO(-e)$ is in $\thick(\cO_{E})$. To arrive at a contradiction, we can reduce to the case that $S$ is affine and even periodic. We claim that $\map_{\cO_E}(\cO_{E}, \cO(P-e)) = \Gamma(\cO(P-e)) =0$, which is in contradiction with $\cO(P-e) \neq 0$. 

    Denoting by $E^{\heartsuit}$ the underlying classical scheme of $E$, the sheaves $\pi_i\cO_{E}(P-e)$ are zero for $i$ odd and $\cO_{E^{\heartsuit}}(P-e)$ for $i$ even. 
    We have
    $\mathrm{H}^i(E^{\heartsuit}; \cO_{E^{\heartsuit}}(P-e)) = 0$ for all $i\geq 0$ and hence $\mathrm{H}^i(E^{\heartsuit}; \pi_*\cO(P-e)) = 0$. (If $E^{\heartsuit}$ is an elliptic curve over a field, this is true since every global section of $\cO_{E^{\heartsuit}}(P)$ is constant and the Euler characteristic of $\cO_{E^{\heartsuit}}(P-e)$ equals its degree, i.e.\ zero. The general case follows by cohomology and base change.) The descent spectral sequence then implies that $\Gamma(\cO(P-e)) = 0$. 

    A different argument is given in Remark 1.4 of \cite{DaviesLinskensTokic}.
\end{examples}
The following \Cref{thm:unipotent-global-groups} implies that we can uniquely recover a \TAffineb \abglRingb $R_{\gl}$ by remembering the following data:
\begin{enumerate}[label=\arabic*)]
	\item The torus fixed points of $R_{\gl}$, viewed as a functor $\Tori^{\op}\to \CAlg(\Sp), \;T\mapsto R^{\Bgl{T}}$.
	\item The natural maps $R^{\Bgl{T}}\to (R_1)^{\Bclas{T}}$ to the $R_1$-cohomology of the classifying space $\Bclas{T}$. Here $R_1\in \CAlg(\Sp)$ is the underlying $\bE_{\infty}$-algebra.
\end{enumerate} 
In fact, this forgetful functor restricts to an equivalence of categories, so that we also get a description of the mapping spaces between \TAffineb \abglRingsb in terms of natural transformations $R^{\Bgl{-}}\Rightarrow S^{\Bgl{-}}$. 

\begin{notation}\label{glossary:G035}
    We denote by 
	\[
	\mdef{\CAlg(\Spglab)_{\TAff}}\; \subseteq\;\CAlg(\Spglab)
	\]
	the full subcategory spanned by \TAffineb \abglRings. We let $\mdef{\mglGrp_{\aff}}$ denote the category of \Spalsb with values in the category of affine schemes $\CAlg(\Sp)^{\op}$. Note that the category of affine schemes together with module spectra for quasi-coherent sheaves can be taken as a category of stacks in the sense of \Cref{defn:geometric-context}.
\end{notation}
\begin{theorem}\label{thm:unipotent-global-groups}
	The adjunction from \Cref{thm:ur-adjunction} restricts to an adjoint equivalence on the following full subcategories:
	\[
	\mdef{(-)^{\bullet}}\colon\CAlg(\Spglab)_{\TAff}^{\op} \xleftrightarrow{\quad\simeq\quad} \glGrp_{\aff}^{\ori,\inj}\noloc\Gamma_{\gl}(-).
	\]
	The functor $(-)^{\bullet}$ naturally sends $R_{\gl}$ to the \Spalb in $\CAlg(\Sp)^{\op}$ given by the torus fixed points of $R_{\gl}$:
	\begin{align}\label{eq:inverse-of-global-section-T-affine}
	\Glori^{\op} \too \CAlg(\Sp),\qquad  \Bgl{T} \mapsto \mdef{R^{\Bgl{T}}}:=(R_T)^T =\map_{\Spglab}(\Sigma^{\infty}_+\Bgl{T},R_{\gl}). 
	\end{align}
	Here the natural \hyperref[defn:preorientation-of-pre-Ab-Object]{preorientation} $R^{\Bgl{-}} \Rightarrow R^{\Bclas{-}}$ is the map induced on fixed points by the adjunction unit  $R_{\gl}\to R^b$, where $R^b$ denotes the Borel construction on $R:=R_1\in \CAlg$.
\end{theorem}
\begin{proof}
    To begin with we show that the adjunction restricts to an equivalence. Recall from \Cref{rec:taking-modules-as-left-adjoint} that the functor 
	\begin{align}\label{eq:inclusion-of-affine-global-groups}
	\Mod_{-}(\Sp)\colon  \glGrp_{\aff}^{\ori,\inj} \too \glGrp_{\cat}^{\ori,\inj} 
	\end{align}
	is fully faithful, with essential image consisting of those \Spalsb $C\colon \LatZ^{\op}\to \oAff$ for which the functor
    \[
        \map_{\bQ(C(\Z^n))}(\unit,-)\colon \bQ(C(\Z^n)) \too \Mod_{\Gamma(C(\Z^n))}(\Sp)
    \]
	    is an equivalence for all $\Z^n\in \LatZ$. By definition of \TAffiness, the functor 
        \[
            \Mod_{\bullet}\colon \CAlg(\Spglab)_{\TAff}\subseteq \CAlg(\Spglab)\intoo (\glGrp_{\cat}^{\ori,\inj})^{\op}
        \]
        factors through $(\glGrp_{\aff}^{\ori,\inj})^{\op}$. By the Criterion \ref{cor:criterion-for-equivariant-affiness} for equivariant affineness the counit of the adjunction $\Mod_{\bullet}\dashv \Gamma_{\gl}$ from \Cref{thm:ur-adjunction} evaluates to an equivalence on the image of the functor \eqref{eq:inclusion-of-affine-global-groups}.

    Next we establish the explicit formula for $(-)^{\bullet}$. Recall the inverse of $\Gamma_{\gl}$ is the opposite of the composite functor
    \[
        (-)^{\bullet}\colon \CAlg(\Spglab)_{\TAff} \subseteq \CAlg(\Spglab) \too[\Mod_{\bullet}] (\glGrp^{\ori,\inj}_{\cat})^{\op} \too[\End_{\bullet}(\unit)]\Fun(\Glori^{\op}, \CAlg(\Sp))
    \]
    where the final functor is levelwise induced by the right adjoint
    \[
        \CAlg(\PrLst)\to \CAlg(\Sp),\qquad \cC\mapsto \End_{\cC}(\unit)
    \]
    of $\Mod_{-}(\Sp)$.
    We may naturally identify 
    $$\End_{\Mod_{R_{T}}(\Sp_{T})}(\unit) \, \simeq \,  \map_{\Sp_T}(\bS, R_T)\, =\, (R_T)^T$$
    to get the description \eqref{eq:inverse-of-global-section-T-affine} for the functor $(-)^{\bullet}$. Finally we identify the pre-orientation of $R_{\gl}^\bullet$. Applying the functor $(-)^{\bullet}$ to the adjunction unit $R_{\gl}\to R^b$ reduces the statement to the claim that the equivalence 
     \begin{align}\label{eq:proof-of-T-uni-equiv-preorientation}
	        \Fun^{\preAbo}(\Glori, \CAlg(\Sp)^{\op}) \too \preAb{\CAlg(\Sp)^{\op}}^{\preor}
     \end{align}
     from \Cref{thm:preorientation-of-preAbObj-is-lift-to-Glo} sends $(R^b)^{\bullet}$ to the canonical preorientation of $R^{\Bclas{-}}$ by the identity. Here we used that $R^b$ is \TAffineb by \Cref{cor:T-affine-downwoard-closed} so that $(R^b)^{\bullet}$ is a \preAbObj. 
     
     Applying the adjunction $\Res_1\dashv (-)^b$ to the formula
     $
	(R^b)^{\Bgl{T}} \simeq \map(\Sigma^{\infty}_+ \Bgl{T}, R^b)
     $
     from \eqref{eq:inverse-of-global-section-T-affine}, we find that $(R^b)^{\bullet}$ is equivalent to the tensoring of $R\in \CAlg(\Sp)^{\op}$ with the functor $\Map(\Bgl{1},-)\colon \Glori \into \Spc$. The Yoneda Lemma implies that  $(R^b)^{\bullet}$ is the initial functor $\Glori\to \CAlg(\Sp)^{\op}$ that sends $\Bgl{1}$ to $R$. Since \Cref{eq:proof-of-T-uni-equiv-preorientation} depicts an equivalence of categories, this establishes the claim.
\end{proof}

\section{Examples of genuine global sections}
\label{sec_7examples_of_gen_global_secs}
In \Cref{sec_5examples} we introduced many examples of oriented \Spalsb in étale stacks. In this section, we compute their associated \abglRings under the genuine global sections functor. In particular we will show that the genuine global sections of $\bG_{m,\KU}$ and the universal oriented 1-dimensional algebraic torus $\cT^{\ori}_{\univ}$ recover periodic complex and real global $K$-theory $\KU_{\gl}$ and $\KO_{\gl}$ respectively, as defined by Schwede.

As an application of this identification, we will completely compute the \spacesb of $\bE_{\infty}$-endomorphisms of these two global $\bE_\infty$-rings. In the case of $\KU_{\gl}$ we find that it is discrete with two points, corresponding to the identity and complex conjugation, while for $\KO_{\gl}$ it is contractible.

\subsection{Global \texorpdfstring{$\TMF$}{TMF}}
We begin by discussing the genuine global sections of oriented elliptic curves. 
\begin{definition}\label{glossary:G086b}
    Recall that by \Cref{rem:elliptic-curve-is-Spal} and \ref{rem:orientation-of-elliptic-curves}, any oriented elliptic curve $\ecurve$ over a non-connective spectral DM-stack $\cM$ is an oriented \Spal. We define \tdef{global $\ecurve$-elliptic cohomology} as the genuine global sections
    \[
        \Gamma_{\gl}(\ecurve) \qin \CAlg(\Spglab).
    \]
\end{definition}

\begin{remark}
    Since our definitions are modeled on those of Gepner--Meier, cf.\ \Cref{sec:informal-ell-cohomology}, the $\bT$-spectrum $\Gamma_{\bT}(\ecurve)\in \CAlg(\Sp_{\bT})$ agrees naturally with Gepner--Meier's construction in \citeConstr{~9.3}{GM1}.
\end{remark}

The universal oriented elliptic curve \phantomsection\label{page:universal-oriented-elliptic-curve}$\ecurve^{\univ}$ defines an oriented \Spalb over the moduli of oriented elliptic curves $\Mell^{\ori}$. 
\begin{definition}\label{glossary:G086}
    We define the \abglRingb of global topological modular forms as the genuine global sections
    \[
        \mdef{\TMF_{\gl}}\coloneqq \Gamma_{\gl}(\ecurve^{\univ}) \qin \CAlg(\Spglab).
    \]
    We might view $\TMF_{\gl}$ as a global spectrum with respect to the family of all compact Lie groups by right induction along $\Gloab\to \Glo$.
\end{definition} 

In general, the following descent result is useful:

\begin{lemma}\label{lem:genuine-global-sections-limit-on-base}
	Let $\bm{C}$ be an oriented \Spalb over an étale stack $\cM$. Suppose that $\cM\simeq\colim_i\cN_i$ is a colimit presentation by étale stacks.
	Let $\bm{C}_i$ denote the pullback of $\bm{C}$ along $\cN_i\to \cM$. 
	Then the limit interchange map
	\[
		\Gamma_{\gl}(\bm{C}) \too \underset{i}{\lim}\, \Gamma_{\gl}(\bm{C}_i)
	\]
	is an equivalence of \abglRings.
\end{lemma}
\begin{proof}
	The colimit of $i\mapsto \bm{C}_i$ exists in $\glGrp_{\et}^{\ori,\inj}$ and $\colim_i \bm{C}_i\to \bm{C}$ is an equivalence. As the functor $\QCoh\colon \Stk\to \oAff$ preserves small colimits, so does the functor 
	\[
		\QCoh\colon \glGrp^{\ori,\inj}_{\et}\too \glGrp_{\cat}^{\ori,\inj}
	\]
    from \Cref{prop:pushing-S-pal-to-2-rings}.
	The functor $\Gamma_{\gl}\colon (\glGrp_{\cat}^{\ori,\inj})^{\op}\to \CAlg(\Spglab)$ preserves small limits by adjunction, cf. \Cref{thm:ur-adjunction}.
	By definition, $\Gamma_{\gl}(-)=\Gamma_{\gl}(\QCoh(-))$, so the limit interchange map is an equivalence.
\end{proof}

\begin{remark}
Choose any diagram $\colim_i \Spec(R_i)\iso \Mell^{\ori}$ exhibiting $\Mell^{\ori}$ as a colimit of affine schemes. 
Let $\ecurve_i$ denote the pullback of the universal oriented elliptic curve $\ecurve^{\univ}$ along $\Spec(R_i)\to \Mell^{\ori}$. 
By \Cref{lem:genuine-global-sections-limit-on-base}, the limit interchange map
\[
    \TMF_{\gl} \too \lim_i \Gamma_{\gl}\left(\ecurve_i\right)
\]
is an equivalence of \abglRings. By \Cref{rem:GLP-genuine-global-sections}, our construction of global elliptic cohomology and our definition of $\TMF_{\gl}$ are equivalent to Gepner--Linskens--Pol's definition \citeSec{~14}{GLP}.
\end{remark}

\subsection{Genuine global sections of formal groups}
Recall that the global Borel construction $(-)^b\colon \Sp\to \Spglab$ is right adjoint to the underlying spectrum functor $(-)_1\colon \Spglab\to \Sp$. The genuine global sections of the underlying \Spalb of an oriented formal group are easy to describe:

\begin{theorem}\label{thm:genuine-global-sections-of-formal-group}
    Let $\widehat{C}$ be an oriented formal group over an étale stack $\cM$. Let us write
    \[
    R\coloneqq \Gamma(\cM) \simeq \Gamma_1(\widehat{C}) \qin \CAlg(\Sp).
    \]
    Then, the adjunction unit $\Gamma_{\gl}(\widehat{C})\to R^b$ is an equivalence of \abglRings.
\end{theorem}
\begin{proof}
    By \Cref{lem:genuine-global-sections-limit-on-base}, the result is local on the target, so we may assume that $\cM=\Spec(R)$ is an affine scheme and choose a coordinate for the augmentation ideal.
    By \Cref{prop:formal-group-implies-complex-periodic}, $R$ is a complex-periodic $\bE_{\infty}$-ring and by \Cref{thm:orientatet-formal-group-is-quillen-formal-group}, we may assume that $\widehat{C}$ is the Quillen formal group of $R$:
    \[
        \widehat{C}
        \simeq
        \Spec(R)\times_{\Spec(\tau_{\ge 0}R)}\cSpec(C_{Q,R})
        \qin \glGrp^{\ori}.
    \]
    The notation is from \Cref{constr:Quillen-formal-group}. Let $C_{Q,R}^{\vee}$ denote the pointwise continuous dual of $C_{Q,R}$, and write
    \[
        (uC_{Q,R}^{\vee})_R
        \coloneqq R\otimes_{\tau_{\ge 0}R}uC_{Q,R}^{\vee}
    \]
    for the base change of its underlying $\bE_{\infty}$-algebra $\mdef{uC_{Q,R}^{\vee}}$ to $R$.
    
    We claim that the natural map
    \[
        (uC_{Q,R}^{\vee})_R \too \Gamma(\widehat{C})
    \]
    pointwise exhibits the target as the completion of the source at the ideal generated by the kernel of the augmentation $\pi_0(C_{Q,R}^{\vee})\to\pi_0R$.
    Writing $\Spf(C_{Q,R}^{\vee})$ as a colimit of affines as in \citeSec{8.1.2}{SAG} and base-changing to $\Spec(R)$ describes $\Gamma(\widehat C)$ as an inverse limit. The augmentation ideal acts nilpotently at each stage, so each stage is complete, and hence so is $\Gamma(\widehat C)$.

     At $\Bgl{\bT^d}$ the chosen $d$ coordinates generate the augmentation ideal and form a regular sequence on $\pi_*(uC_{Q,R}^{\vee})$ by the power series description of the dual of a smooth coalgebra \cite[Rem.~1.4.9 and Prop.~1.4.10]{ell2}. Taking the successive cofibers of multiplication by these coordinates therefore gives $\tau_{\ge 0}R$ as a $uC_{Q,R}^{\vee}$-module. Base-changing to $R$, this implies $R$ is dualizable over $(uC_{Q,R}^{\vee})_R$.

    It follows that, pointwise,
    \begin{equation}\label{eq:quillen-formal-group-zero-section}
    \begin{aligned}
        \Gamma(\widehat C)\otimes_{(uC_{Q,R}^{\vee})_R}R
        &\simeq
        \Gamma\!\left(
            \widehat C
            \times_{\Spec((uC_{Q,R}^{\vee})_R)}
            \Spec(R)
        \right)\\
        &\simeq R .
    \end{aligned}
    \end{equation}
    For the first equivalence, we use dualizability to commute tensoring with $R$ over $(uC_{Q,R}^{\vee})_R$ with the inverse limit computing $\Gamma(\widehat C)$. For the second equivalence, the map $\widehat C\to\Spec((uC_{Q,R}^{\vee})_R)$ is the base change of
    the monomorphism $\Spf(C_{Q,R}^{\vee})\to\Spec(uC_{Q,R}^{\vee})$, and the zero section factors through this monomorphism. Thus the fiber product in \eqref{eq:quillen-formal-group-zero-section} is $\Spec(R)$. Under these identifications the map
    $(uC_{Q,R}^{\vee})_R\to\Gamma(\widehat C)$ induces the identity of $R$ after quotienting out the ideal (in the derived sense). It therefore induces
    an equivalence on completions. This proves the claim.

    Since $C_{Q,R}$ is pointwise smooth over $\tau_{\ge 0}R$ and the
    augmentation ideal defines the coradical topology
    \cite[Warning~1.3.12]{ell2}, \citeProp{1.3.13}{ell2} identifies
    the canonical map
    \[
        (uC_{Q,R}^{\vee})_R
        \too
        \Hom_R(R\otimes_{\tau_{\ge 0}R}C_{Q,R},R)
    \]
    pointwise with completion at the same ideal. By the construction of the Quillen formal group,
    \[
        \Hom_R(R\otimes_{\tau_{\ge 0}R}C_{Q,R},R)
        \simeq R^{\Bclas{-}} .
    \]
    All together, we obtain a natural equivalence $\Gamma(\widehat C)\simeq R^{\Bclas{-}}$.

    Apply the adjunction unit $\id\to\Spec(\Gamma(-))$ to the functor
    $\widehat C\colon\Glori\to\Stk$ to obtain a natural transformation
    of functors $\Glori\to\Stk$:
    \begin{equation}\label{eq:affinization-of-quillen-formal-group}
        \eta\colon\widehat C\too C^{\aff}\coloneqq\Spec(R^{\Bclas{-}}).
    \end{equation}
    
    By \Cref{thm:unipotent-global-groups} and
    \Cref{thm:wood-type-implies-T-affine}, we learn that $C^{\aff}$
    is a global group with values in affine schemes and that the
    adjunction unit
    \[
        \Gamma_{\gl}\bigl(\Spec(\Gamma(\widehat C))\bigr)\too R^b
    \]
    is an equivalence of \abglRings.

    It remains to show that the map $\eta\colon\widehat C\to C^{\aff}$
    from \eqref{eq:affinization-of-quillen-formal-group} is \monicb and that $\Gamma_{\gl}(\eta)$ is an equivalence of \abglRings.

    To check that $\eta$ is monic, evaluate at $\Bgl{\bT}$. Applying $\Spec$ to \eqref{eq:quillen-formal-group-zero-section} gives
    \[
        \Spec(\Gamma(\widehat C))
        \times_{\Spec((uC_{Q,R}^{\vee})_R)}\Spec(R)
        \simeq \Spec(R),
    \]
    with the map to $\Spec(\Gamma(\widehat C))$ given by the zero section.
    Pulling back along $\eta$ and using the fiber product computed in
    \eqref{eq:quillen-formal-group-zero-section}, we obtain
    \[
        \widehat{C} \times_{\Spec(\Gamma(\widehat C))}\Spec(R)
        \simeq
        \widehat{C} \times_{\Spec((uC_{Q,R}^{\vee})_R)}\Spec(R)
        \simeq \Spec(R).
    \]
    So $\eta$ is \monic, by the criterion \Cref{lem:monic-morphism-in-AG-context}.

    Since $\Gamma_{\gl}(C^{\aff})$ is \TAffine, so is
    $\Gamma_{\gl}(\widehat C)$ by \Cref{cor:T-affine-downwoard-closed}.
    Thus, \Cref{thm:unipotent-global-groups} implies that
    $\Gamma_{\gl}(\eta)$ is an equivalence if it evaluates to an
    equivalence on all torus fixed points. Indeed,
    \[
        \Gamma_{\gl}(\eta)^{\Bgl{\bT^d}}
        \simeq \Gamma(\eta_{\Bgl{\bT^d}})
    \]
    is an equivalence by definition of $\eta$.
\end{proof}
The following allows us realize the Borel theory associated to any connective $\bE_{\infty}$-ring as the genuine global sections of an oriented formal group.
\begin{example}\label{glossary:G129}
	Let $\MUP$ denote the periodic complex bordism $\bE_{\infty}$-ring. Let us write 
	\[
		D_{\MUP} \qin \Stk_{\et}
	\]	
	for the realization of the \v{C}ech nerve of $\Spec(\MUP)\to \Spec(\bS)$.
	Then, $D_{\MUP}$ is complex-periodic and we might consider its Quillen formal group
	$\widehat{\bG}\coloneqq \widehat{\bG}_{Q,D_{\MUP}}$. We remark that the map $D_{\MUP}\to\Mfg^{\ori}$ classifying $\widehat{\bG}$ becomes an equivalence upon fpqc-sheafification by \citeThm{4.1.2.4}{balderrama2025affinenessreconstructioncomplexperiodicgeometry}. 

	Let $R$ be an $\MU$-nilpotent complete $\bE_{\infty}$-ring, e.g., when $R$ is connective. Then
	$R\to \Gamma(D_{\MUP}\times \Spec(R))$ is an equivalence, so that
	\[
		\Gamma_{\gl}(\widehat{\bG}\times \Spec(R)) \isoo R^b
	\]	
	is an equivalence of \abglRingsb by \Cref{thm:genuine-global-sections-of-formal-group}. Here $D_{\MUP}\times \Spec(R)$ fpqc-sheafifies to the complex-periodification \cite[Def.~4.5.1.1]{balderrama2025affinenessreconstructioncomplexperiodicgeometry} of $R$.
\end{example}

\subsection{Globally equivariant complex K-theory}\label{sec:gen-global-sect-of-G-m}
In this subsection we prove a uniqueness statement for globally equivariant
periodic complex $K$-theory. This allows us to construct $\bE_{\infty}$-equivalences between the following global $\bE_{\infty}$-algebras:
\begin{enumerate}
	\item Joachim's periodic global $K$-theory spectrum, see \citeConstr{6.4.9}{schwede2018global};
	\item the genuine global sections of the multiplicative group over
	$\KU$, see \Cref{exmp:multiplicative-group}.
\end{enumerate}

To begin with we construct the \emph{naive} global spectrum $KU^\bullet\in \Fun(\Glo^{\op},\Sp)$ which will underlie global $K$-theory.

\begin{construction}\label{constr:vect}
	Consider the $(2,1)$-category of topological stacks $\mathrm{TopStk}$ in the sense of \citeDef{2.1}{GM1}. 
	There is a commutative semiring structure on the topological stack
	\[
		\Vect^{\simeq}_{\C}\coloneqq \bigsqcup_{d\ge 0} \Bclas{U(d)} \qin \mathrm{TopStk}.
	\]
	Indeed, the represented functor $\Vect^{\simeq}_{\C}(-)$ sends a topological space $T$ to the ordinary groupoid of complex vector bundles on $T$. This functor admits a semiring structure via direct sum and tensor product of complex vector bundles.
	
	In \citeSec{2}{GM1}, Gepner--Meier construct a finite-product-preserving functor
	\[
		\mathrm{TopStk}\too \Spcgl, \qquad \Bclas{G}\mapsto \Bgl{G}.
	\]
	Applying \citeThm{A}{cnossen2025homotopicalcommutativeringsbispans}, we obtain a commutative semiring structure on the image of $\Vect^{\simeq}_{\C}$, namely on
	\[
		\bigsqcup_{d\ge 0} \Bgl{U(d)} \qin \Spcgl\coloneqq \Fun(\Glo^{\op},\Spc).
	\]
	Applying additive group completion pointwise and using the equivalence \citeCor{B}{cnossen2025homotopicalcommutativeringsbispans}
	\[
		\CAlg(\Sp_{\ge 0}) \simeq \mathrm{CRig}(\Spc)^{\grp},
	\]
	we obtain a functor 
	\begin{align*}
		\ku^{\bullet}\colon \Glo^{\op} \too \CAlg(\Sp_{\ge 0}), \qquad \Bgl{G}\mapsto \ku^{\Bgl{G}}.
	\end{align*}
	Since $\ku^{\pt}=\ku$, this functor refines to a functor $\Glo^{\op}\to \CAlg_{\ku}$, and we define
	\begin{align}
		\KU^{\bullet}\colon \Glo^{\op}\too \CAlg_{\KU},\qquad \Bgl{G}\mapsto \ku^{\Bgl{G}}\otimes_{\ku}\KU\label{eq:constr-fixed-points-global-KU}
	\end{align}
    as the base-change to periodic complex $K$-thoery.
\end{construction}
\begin{recollection}\label{rec:right-induction-of-family}
	Let $\cF \subseteq \cF'$ be an inclusion of global families. Consider the restriction functor
	\[
		\operatorname{res}^{\cF'}_{\cF}
		\colon
		\SpglFp\longrightarrow\SpglF.
	\]
	By \citeThm{~4.5.1}{schwede2018global}, it admits a fully faithful
	right adjoint
	\[
		\operatorname{RInd}^{\cF'}_{\cF}
		\colon
		\SpglF\longrightarrow\SpglFp,
	\]
	called right induction. If both $\cF'$ and $\cF$ are
	multiplicative global families, i.e., closed under products, restriction is symmetric monoidal. We obtain an induced adjunction
	\[
		\operatorname{res}^{\cF'}_{\cF}
		\colon
		\CAlg(\SpglFp)
		\rightleftarrows
		\CAlg(\SpglF)
		\noloc
		\operatorname{RInd}^{\cF'}_{\cF}.
	\]
\end{recollection}
\begin{definition}\label{defn:global-KU}
	An $\bE_{\infty}$-algebra in global spectra $\KU_{\gl}\in \CAlg(\Spgl)$ is called a \tdef{global periodic complex $K$-theory spectrum}
	if it satisfies the following axioms.
	\begin{enumerate}[label=(A\arabic*)]
		\item\label{KU-axiom-right-induced} $\KU_{\gl}$ is right induced from the family of abelian compact Lie groups.
		\item\label{KU-axiom-cpx-orien} The restriction $\KU_{\gl}\in \CAlg(\Spglab)$ is \TAffineb in the sense of \Cref{prop:recognition-of-T-unipotence-of-global-ring}.
		\item\label{KU-axiom-fixed-points} The torus fixed point functor 
			\[
				\KU_{\gl}^{\bullet}\colon \Glori^{\op} \to \CAlg(\Sp), \qquad \Bgl{T}\mapsto (\KU_{T})^{T}
			\]
			is equivalent to the restriction of the functor \eqref{eq:constr-fixed-points-global-KU} from \Cref{constr:vect} to $\Glori^{\op}$.
	\end{enumerate}
\end{definition}

Uniqueness of global periodic complex $K$-theory is easily deduced from the classification of \TAffineb \abglRingsb by their torus-fixed-point diagrams.

\begin{proposition}\label{prop:any-gl-KU-equivalent}
Any two global periodic complex $K$-theory spectra are equivalent in $\CAlg(\Spgl)$.
\end{proposition}

\begin{proof}
	Since right induction is fully faithful, it suffices to compare
	the restrictions to \abglRings. By
	\ref{KU-axiom-cpx-orien}, both restrictions are \TAffine.
	The equivalence of \Cref{thm:unipotent-global-groups} implies
	that a morphism, and in particular an equivalence, between such
	global rings is uniquely determined by the corresponding
	morphism of oriented torus fixed-point diagrams. The desired
	equivalence therefore follows from
	\ref{KU-axiom-fixed-points}.
\end{proof}

We now recall the usual construction of global complex $K$-theory, due to Joachim and Schwede, and show that it satisfies the axioms of \Cref{defn:global-KU} (\Cref{prop:Sch-global-K-theory}). Together with \Cref{prop:any-gl-KU-equivalent}, this shows that every global periodic complex $K$-theory spectrum is equivalent to Schwede's model $\KU_{\gl}^{\mathrm{Sch}}$, and hence represents equivariant vector bundles: 
\begin{remark}
    By \citeCor{6.4.23}{schwede2018global}, for every compact Lie group $G$ and every compact $G$-CW-complex $X$, the ring $\KU_G^0(X)$ is naturally isomorphic to the Grothendieck ring of isomorphism classes of $G$-equivariant complex vector bundles on $X$, with multiplication induced by the tensor product.
\end{remark}
\subsubsection{Joachim--Schwede global complex $K$-theory}\label{subsec:joachim-schwede-k-theory}

Let
\[
\KU_{\gl}^{\mathrm{Sch}}\in\CAlg(\Spgl)
\]
denote the $\bE_{\infty}$-ring underlying Schwede's periodic
ultra-commutative global complex $K$-theory spectrum from
\citeSec{~6.4}{schwede2018global}. Its construction goes back to
Joachim \cite{Joachim04}. We write
\[
(\KU_{\gl}^{\mathrm{Sch}})^{\bullet}\colon
\Glo^{\op}\longrightarrow\CAlg(\Sp), \qquad \Bgl{G}\mapsto (\KU_{\gl}^{\mathrm{Sch}})^{\Bgl{G}}=
(\KU_G^{\mathrm{Sch}})^G
\]
for its genuine fixed-point functor. We will now show that $\KU_{\gl}^{\mathrm{Sch}}$ satisfies axioms \ref{defn:global-KU}. We begin by computing the fixed points of $\KU_{\gl}^{\mathrm{Sch}}$.

\begin{proposition}
	\label{prop:comparison-models-global-KU}
	There is a zigzag of equivalences
	\[
	\left.\KU^{\bullet}\right|_{\Gloab^{\op}}
	\osi \;
	\KU
	\otimes_{\Sigma^{\infty}_+\!\Bclas{\bT}}\left( \Sigma^{\infty}_+
	 \Map_{\Glo}(\bullet,\Bgl{\bT})\right)\; 
	\iso
	\left.
	(\KU_{\gl}^{\mathrm{Sch}})^{\bullet}
	\right|_{\Gloab^{\op}}
	\]
	in
	$\Fun(\Gloab^{\op},\CAlg_{\KU})$.
\end{proposition}
\begin{remark}
	Note that for an abelian compact Lie group $A$, the natural map 
	\[
		\Map_{\Glo}(\Bgl{A},\Bgl{\bT})\too \PDual{A}\times \Bclas{\bT}
	\]
	is an equivalence; see \citeProp{~2.12}{GM1}. We obtain an equivalence
	\begin{align}\label{eq:character-discription-of-KU-fixed-points}
		\KU
		\otimes_{\Sigma^{\infty}_+\!\Bclas{\bT}}\left( \Sigma^{\infty}_+
		\Map_{\Glo}(\Bgl{A},\Bgl{\bT})\right) \isoo \KU\otimes \,\Sigma^{\infty}_+\! \PDual{A}
	\end{align}
	in $\CAlg_{\KU}$, naturally in the abelian compact Lie group $A$. We do not claim this equivalence is natural in $\Bgl{A}\in \Glori$.
\end{remark}
\begin{proof}[Proof of \Cref{prop:comparison-models-global-KU}]
	Gepner--Meier construct in \citeLem{~4.5}{GM1}, naturally in
	$\Bgl{A}\in\Gloab$, a morphism
	\[
	\ku
	\otimes_{\Sigma^{\infty}_+\!\Bclas{\bT}}
	\Sigma^{\infty}_+
	\Map_{\Glo}(\Bgl{A},\Bgl{\bT})
	\longrightarrow
	\ku^{\Bgl{A}}
	\]
	in $\CAlg_{\ku}$ and prove that it is an equivalence. Base change
	along $\ku\to\KU$ gives the first equivalence.
	
	We now compare with Schwede's model.
	In notation of \citeRem{~6.4.26}{schwede2018global}, the composite
	\[
	\Sigma^{\infty}_{+,\gl} \Bgl{\bT}
	\simeq
	\ku[1]
	\longrightarrow
	\ku
	\longrightarrow
	\KU_{\gl}^{\mathrm{Sch}}
	\]
	is a morphism of ultra-commutative ring spectra. After adjunction, it induces a morphism of global
	multiplicative $\bE_{\infty}$-spaces
	\[
	\Bgl{\bT}
	\longrightarrow
	\Omega^{\infty}_{\gl}\KU_{\gl}^{\mathrm{Sch}} \qin \Fun(\Glo^{\op}, \CMon(\Spc)).
	\]
	Applying the adjunction $\Sigma^{\infty}_+ \dashv \Omega^{\infty}$ pointwise gives a morphism
	\[
	\Sigma^{\infty}_+
	\Map_{\Glo}(\bullet,\Bgl{\bT})
	\longrightarrow
	(\KU_{\gl}^{\mathrm{Sch}})^{\bullet}
	\]
	in $\Fun(\Glo^{\op},\CAlg_{\Sigma^{\infty}_+ \!\Bclas{\bT}})$. 
	Together with the $\bE_{\infty}$-equivalence
	\[
	\KU\longrightarrow
	\KU_{1}^{\mathrm{Sch}},
	\]
	the universal property of the
	pushout produces a morphism
	\begin{align}
		\Phi\colon \KU
		\otimes_{\Sigma^{\infty}_+\!\Bclas{\bT}}\left( \Sigma^{\infty}_+
		\Map_{\Glo}(\bullet,\Bgl{\bT})\right)
		\longrightarrow
		(\KU_{\gl}^{\mathrm{Sch}})^{\bullet}
		\label{eq:comparison-character-and-Schwede}
	\end{align}
	in $\Fun(\Glo^{\op},\CAlg_{\KU})$.
		
	It remains to prove that \eqref{eq:comparison-character-and-Schwede}
	evaluates to an equivalence on $\Bgl{A}$ when $A$ is abelian.
	Schwede's identification of the zeroth
	equivariant homotopy group with the representation ring
	\citeCor{~6.4.23 and Thm.~6.4.24}{schwede2018global}, together
	with equivariant Bott periodicity
	\citeThm{~6.4.29}{schwede2018global}, gives
	\[
	\pi_*
	\bigl((\KU_A^{\mathrm{Sch}})^A\bigr)
	\cong
	RU(A)[\beta^{\pm1}].
	\]
	Under this identification and the equivalence \eqref{eq:character-discription-of-KU-fixed-points}, Remark~6.4.26 of
	\cite{schwede2018global} shows that $\pi_0(\Phi_{\Bgl{A}})$ is
	the homomorphism
	\[
	\Z[\PDual{A}]
	\longrightarrow
	RU(A),
	\qquad
	[\chi]\longmapsto[\C_{\chi}].
	\]
	Every finite-dimensional complex representation of a compact
	abelian Lie group is a direct sum of one-dimensional characters.
	Hence this homomorphism is an isomorphism. Since
	$\Phi_{\Bgl{A}}$ is $\KU$-linear, Bott periodicity shows that it
	is an isomorphism on all homotopy groups, and therefore an
	equivalence.
\end{proof}
The following gives our first existence result of a global periodic complex $K$-theory spectrum.
\begin{proposition}
	\label{prop:Sch-global-K-theory}
	The global $\bE_{\infty}$-ring
	$\KU_{\gl}^{\mathrm{Sch}}$ satisfies the axioms of
	\Cref{defn:global-KU}.
\end{proposition}

\begin{proof}
	By \citeEx{~6.4.27}{schwede2018global},
	$\KU_{\gl}^{\mathrm{Sch}}$ is right induced from the family
	$\mathrm{Cyc}$ of finite cyclic groups. Right induction is computed on underlying global spectra. Since the restriction functors associated with
	\[
	\mathrm{Cyc}\subseteq\Ab\subseteq\mathrm{All}
	\]
	compose, $\KU_{\gl}^{\mathrm{Sch}}$ is also right induced from
	compact abelian Lie groups. This proves
	\ref{KU-axiom-right-induced}.
	
	By \citeRem{~6.4.31}{schwede2018global}, the equivariant Bott
	class induces an equivalence
	\[
	\KU_{\bT}^{\mathrm{Sch}}\otimes S^{\tau}
	\xrightarrow{\ \simeq\ }
	\KU_{\bT}^{\mathrm{Sch}}
	\]
	of $\KU_{\bT}^{\mathrm{Sch}}$-modules. In particular,
	$\KU_{\bT}^{\mathrm{Sch}}\otimes S^\tau$ belongs to the thick
	subcategory generated by the unit. Hence
	\Cref{prop:recognition-of-T-unipotence-of-global-ring} proves
	\ref{KU-axiom-cpx-orien}. Finally, restricting
	\Cref{prop:comparison-models-global-KU} to tori proves
	\ref{KU-axiom-fixed-points}.
\end{proof}

\subsubsection{Genuine global sections of $\mathbb{G}_{m,\KU}$}
We will now move on and give a second construction of a global periodic complex $K$-theory spectrum using the technology of this article. Namely we will prove that the genuine global sections of the universally oriented multiplicative group $\bG_m$ give an example.

\begin{theorem}
	\label{thm:genuine-global-sections-of-Gm}
	The right induction
	\[
	\KU_{\gl}^{\mathrm{alg}}
	\coloneqq
	\operatorname{RInd}_{\Ab}
	\Gamma_{\gl}
	\bigl(\bG_m\times\Spec(\KU)\bigr)
	\in
	\CAlg(\Spgl)
	\]
	of the genuine global sections of the multiplicative oriented
	global group from \Cref{exmp:multiplicative-group} is a global
	periodic complex $K$-theory spectrum.
\end{theorem}

\begin{proof}
	The first axiom holds by construction.	
	Since $\bG_m\times\Spec(\KU)$ is a global group with values in
	affine schemes, \Cref{thm:unipotent-global-groups} implies that
	\[
	\Gamma_{\gl}
	\bigl(\bG_m\times\Spec(\KU)\bigr)
	\in\CAlg(\Spglab)
	\]
	is \TAffineb. This proves \ref{KU-axiom-cpx-orien}.
	
	The fixed points of genuine global sections are naturally equivalent to the pointwise global sections by \Cref{eq:fixed-points-of-gen-global-secs}, i.e., we have an equivalence
	\[
	\Gamma_{\gl}
	\bigl(\bG_m\times\Spec(\KU)\bigr)^{\bullet}
	\, \simeq \, 
	\Gamma
	\bigl(\bG_m\times\Spec(\KU)\bigr)
	\]
	of functors $\Glori^{\op}\to \CAlg$. 
	\citeThm{~4.1}{GM1} shows that the latter functor is equivalent to the restriction of
	$\KU^{\bullet}$. This proves \ref{KU-axiom-fixed-points}.
\end{proof}

From the uniqueness of global periodic complex $K$-theory, we immediately obtain the following comparison.

\begin{corollary}
	\label{cor:Schwede-KU-agrees-with-global-sections}
	There are equivalences of $\bE_{\infty}$-rings
	\[
	\operatorname{res}_{\Ab}
	\bigl(\KU_{\gl}^{\mathrm{Sch}}\bigr)
	\simeq
	\Gamma_{\gl}
	\bigl(\bG_m\times\Spec(\KU)\bigr)
	\qquad\text{in }\CAlg(\Spglab)
	\]
	and
	\[
	\KU_{\gl}^{\mathrm{Sch}}
	\simeq
	\operatorname{RInd}_{\Ab}
	\Gamma_{\gl}
	\bigl(\bG_m\times\Spec(\KU)\bigr)
	=
	\KU_{\gl}^{\mathrm{alg}}
	\qquad\text{in }\CAlg(\Spgl).
	\]
\end{corollary}

\begin{proof}
	By \Cref{prop:Sch-global-K-theory} and
	\Cref{thm:genuine-global-sections-of-Gm}, both sides of the
	second equivalence are global periodic complex $K$-theory
	spectra. Hence the second equivalence follows from
	\Cref{prop:any-gl-KU-equivalent}. Restricting it to compact
	abelian Lie groups gives the first equivalence.
\end{proof}

\begin{remark}
	In \Cref{sec:mapping-spaces-global-K-theory} we considerably
	strengthen \Cref{prop:any-gl-KU-equivalent} by proving that
	\[
	\Map_{\CAlg(\Spgl)}
	(\KU_{\gl},\KU_{\gl})
	\simeq
	\{\id,\mathrm{conj}\}_{\mathrm{disc}}.
	\]
	Thus the full subcategory of $\CAlg(\Spgl)$ spanned by global
	periodic complex $K$-theory rings is equivalent to
	$\Bclas{C_2}$.
\end{remark}

\begin{remark}
We note that as a consequence of this, the family cohomology theory $\bH_{\bullet}(-,\bG_{m,\KU})$ associated to $\bG_{m,\KU}$ agrees on tori with that of equivariant complex periodic $K$-theory. 
\end{remark}


\subsection{Endomorphisms of global complex K-theory}
\label{sec:mapping-spaces-global-K-theory}

In this section we prove that the endomorphism space of the global periodic complex $K$-theory $\bE_{\infty}$-ring is discrete, consisting of just the identity and complex conjugation. We invite the reader to set $\cF$ to be the family of all compact Lie groups in the following theorem.
\begin{theorem}
\label{thm:endomorphisms-global-K-theory}
	Let $\cF$ be a multiplicative global family of compact Lie groups
	containing all compact abelian Lie groups. Write
	\[
		\KU_{\gl,\cF}\in\CAlg(\SpglF)
	\]
	for the restriction of global complex $K$-theory to $\cF$. Then, the mapping space 
	\[
		\Map_{\CAlg(\SpglF)}(\KU_{\gl,\cF},\KU_{\gl,\cF})
		\simeq
		\bigl\{
			1,
			\conj
		\bigr\}_{\mathrm{disc}}
	\]
	is discrete with two points corresponding to the identity and the complex conjugation automorphism defined by Schwede.
\end{theorem}

In order to prove \Cref{thm:endomorphisms-global-K-theory}, we start with a general computation of maps out of
\[
	\KU_{\gl,\Ab} = \Gamma_{\gl}\left(\bG_m\times \Spec(\KU)\right) \qin \CAlg(\Spglab).
\]
Let us abbreviate $\KU_{\gl}\coloneqq \KU_{\gl,\Ab}$ throughout the remainder of this subsubsection.
\begin{proposition}\label{prop:maps-from-global-K-theory}
	Let $R_{\gl}\in\CAlg(\Spglab)$ be a \TAffineb \abglRing.
	Let $\Spec(R^\bullet)$ denote the associated oriented global group and let $\Spec(R^{\Bgl{(-)}})$ denote its underlying global group with values in affine schemes.
	Then there is a natural equivalence
	\begin{align}
		\Map_{\CAlg(\Spglab)}(\KU_{\gl},R_{\gl})
		&\simeq
		\Map_{\glGrp_{\aff}^{\inj}}
		\bigl(\Spec(R^{\Bgl{(-)}}), \bG_m\bigr).
		\label{eq:maps-from-global-K-theory}
	\end{align}
\end{proposition}
\begin{proof}
	Let
	\[
		\bG_{m,\KU}^{\ori}\coloneqq
		\bG_m\times\Spec(\KU)\colon \Glori\to\CAlg^{\op}
	\]
	be equipped with its universal orientation. The
	fixed-point/global-section anti-equivalence of
	\Cref{thm:unipotent-global-groups} gives
	\[
		\Map_{\CAlg(\Spglab)}(\KU_{\gl},R_{\gl})
		\simeq
		\Map_{\glGrp_{\aff}^{\ori,\inj}}
		\bigl(\Spec(R^\bullet),\bG_{m,\KU}^{\ori}\bigr).
	\]
    Because $\bG_{m,\KU}$ is universally oriented, post-composition by $\bG_{m,\KU}\to \bG_m$ induces an equivalence 
    \[
        \Map_{\glGrp_{\inj}^{\aff,\ori}}
		\bigl(\Spec(R^\bullet),\bG_{m,\KU}^{\ori}\bigr)\too \Map_{\glGrp_{\inj}^{\aff}}
		\bigl(\Spec(R^{\Bgl{(-)}}),\bG_{m}\bigr).
	\]
    on mapping \spacesb (\Cref{prop:orientation-classifiers}). 
\end{proof}
For an $\bE_{\infty}$-ring $R$, we write
\[
	\bG_{m,R}\coloneqq \bG_m\times\Spec(R)
	\qin\Ab(\CAlg_R^{\op})\coloneqq \Fun^{\times}(\LatZ^{\op},\CAlg_R^{\op}).
\]
Specializing \Cref{prop:maps-from-global-K-theory}, we obtain the following:
\begin{corollary}\label{cor:endomorphism-of-KU-in-terms-of-Gm}
	The space 
	\[
		\Map_{\CAlg(\Spglab)}(\KU_{\gl},\KU_{\gl}) 
	\]
	is equivalent to the subspace of 
	\[
		\Map_{\Ab(\CAlg^{\op}_{\KU})}(\bG_{m,\KU}, \bG_{m,\KU})
	\]
	consisting of those maps $f\colon \bG_{m,\KU}\to \bG_{m,\KU}$ for which the projection
	\[
		\bG_{m,\KU} \times_{\bG_{m,\KU}} \Spec(\KU)\too \Spec(\KU)
	\]
	is an equivalence. Here the pullback is along $f$ and the identity section. 
\end{corollary}

\begin{proof}[Proof of \Cref{thm:endomorphisms-global-K-theory}]
    Since right induction is fully faithful by \citeThm{~4.5.1}{schwede2018global}, 
    it suffices to prove the special case where $\cF$ is the family of compact abelian Lie groups. By \Cref{cor:endomorphism-of-KU-in-terms-of-Gm}, we have an equivalence
	\begin{equation*}
		\Map_{\CAlg(\Spglab)}(\KU_{\gl},\KU_{\gl})
		\simeq
		\Map^{\inj}_{\Ab(\CAlg_{\KU}^{\op})}
		\bigl(\bG_{m,\KU},\bG_{m,\KU}\bigr).
	\end{equation*}

	Since $\pi_0\KU=\Z$ has connected Zariski spectrum,
	\Cref{prop:endomorphisms-strict-Gm} identifies 
	\[
		\Map_{\Ab(\CAlg_{\KU}^{\op})}
		\bigl(\bG_{m,\KU},\bG_{m,\KU}\bigr) \simeq \Z_{\mathrm{disc}}.
	\]
	The integer $n$ corresponds to $\Spec(\KU[-])$ applied to the multiplication-by-$n$ map $\Z\to \Z$.
	Thus the relevant subspace is
	\[
		\{1,-1\}_{\mathrm{disc}}.
	\]
	We conclude that the mapping space $\Map_{\CAlg(\Spglab)}(\KU_{\gl},\KU_{\gl})$ is a two-component discrete space. We will recall the definition of the complex conjugation automorphism on $\KU_{\gl}$ in the next subsection. By computing its effect on cohomology we see that it not homotopic to the identity, and so 
    must correspond to the point $-1$.
\end{proof}

\begin{remark}\label{rem:non-equivariant-E-infty-endomorphism-space-of-KU}
We note that the result of \cref{thm:endomorphisms-global-K-theory} does not hold for the trivial family, the space of $\bE_\infty$-automorphisms of $\KU$ has homotopy groups in all odd degrees. To compute this one may take the region $0\le s\le t$ spectral sequence $E_{2}^{s,t}\Rightarrow \pi_{t-s}\Map_{\CAlg}(\KU,\KU)$ \citeThm{4.5}{GoerssHopkins2004} where the only non-zero entries for $t>0$ are in the line $E_2^{1,*}\cong \pi_*(\KU) \otimes \widehat{\Z}/\Z$ by \cite[Rem. 9.4 and \S6]{BakerRichter2005}, see also \cite[Lemma 6.1.2]{BalderramaDaviesLinskensNorms}. We do not know the minimal multiplicative family for which the result above is true.
\end{remark}

\subsubsection{Complex conjugation}

In this subsection we recall the presentation of the non-trivial automorphism of $\KU_{\gl}$ via its definition in terms of equivariant vector-bundles. Specifically, we recall the construction of complex conjugation on $\KU_{\gl}$ as an automorphism of global $\bE_\infty$-rings due to Schwede.

\begin{construction}\label{glossary:G090}
		We leverage Schwede's construction of a lift of global periodic complex $K$-theory to an ultra-commutative Real-global spectrum. The point-set forgetful functor from Real-global spectra to global spectra equipped with a naive $C_2$-action descends symmetric monoidally to the $\infty$-categorical localizations, yielding
		\[
		U_{\mathrm{naive}}\colon
		\Sp_{C_2\hyphenglobal}
		\longrightarrow
		\Fun(\Bclas{C_2},\Spgl).
		\]
		In \citeConstr{~B.43}{SchwedeRealGlobal2026}, Schwede lifts his ultra-commutative global periodic complex $K$-theory spectrum to an ultra-commutative Real-global spectrum. Forgetting to $\bE_{\infty}$-algebras in global spectra, we obtain a lift
		\[
		\KU_{\gl} \qin \Fun(\Bclas{C_2}, \CAlg(\Spgl))
		\]		
		of the global periodic complex $K$-theory $\bE_{\infty}$-ring to a naive $C_2$-object. We denote the action of the non-identity element of $C_2$ by 
		\begin{align}
			\conj \colon \KU_{\gl}\too[\bE_{\infty}] \KU_{\gl} \label{eq:complex-conjugation} 
		\end{align}
		and refer to it as complex conjugation. 
\end{construction}

We recall how complex conjugation acts on the level of cohomology theories.

\begin{proposition}
	\label{prop:properties-of-complex-conjugation}
	Let $G$ be a compact Lie group and let $\xi$ and $\eta$ denote $G$-equivariant complex vector bundles on a compact $G$-CW-complex $X$. The cohomology operation induced by the complex conjugation automorphism \eqref{eq:complex-conjugation} acts by 
	\[
	[\xi]-[\eta]
	\longmapsto
	[\overline{\xi}]-[\overline{\eta}]
	\]
	on $\KU^0_G(X)$, where $\overline{\xi}$ and $\overline{\eta}$ denote the complex-conjugate $G$-equivariant complex vector bundles. In particular,
	\[
	\conj(\beta)=-\beta
	\]
	for the Bott element $\beta\in KU^0_e(S^2)$, and so $\conj$ is not homotopic to the identity. 
\end{proposition}

\begin{proof}
	By \citeThm{~B.52}{SchwedeRealGlobal2026}, the action of
	$\conj$ on $\Omega^{\infty}\KU_{\gl}$ agrees with the
	$C_2$-action on the representing Real-global space $(\bigsqcup_{d\ge 0}\Bgl{U(d)})^{\mathrm{gp}}$.
	Under the classification of equivariant vector bundles from
	\citeThm{~B.12}{SchwedeRealGlobal2026}, this action is determined
	on \textbf{Gr} by its effect on the tautological bundles
	$\gamma_V$. The involution of \textbf{Gr} sends a complex
	subspace $L$ to its conjugate $\overline L$ by
	\citeConstr{~B.1 and B.3}{SchwedeRealGlobal2026}; hence
	\[
	 	\gamma_V\mapsto \overline{\gamma_V}.
	\]
	It follows, after group completion, that
	\[
	\conj\bigl([\xi]-[\eta]\bigr)
	=
	[\overline{\xi}]-[\overline{\eta}].
	\]
	Represent the Bott class by
	\[
	\beta=[L]-1\in\widetilde{\KU}^0(\C \bP^1),
	\]
	where $L$ is the tautological line bundle. Since
	$([L]-1)^2=0$, we have $[L]^{-1}=2-[L]$. Finally, $\overline{L}=L^{-1}$ implies
	\[
	\conj(\beta)
	=[L^{-1}]-1 = 1-[L] = -\beta. \qedhere
	\]
\end{proof}

\subsection{Algebraic tori and real K-theory}\label{sec:gen-global-sect-of-G-m-mod-C-2}
For any oriented algebraic torus $\cT$ in the sense of \Cref{defn:form-of-multiplicative-group}, we obtain an \abglRingb $\Gamma_{\gl}(\cT)$.
\begin{example}
	Let $\cT_{\mathrm{nd}}^{\ori}$ denote the non-split torus from \Cref{exmp:non-split-spectral-torus}. Then, $\Gamma_{\gl}(\cT_{\mathrm{nd}}^{\ori})$ is an \abglRing. To our knowledge, the associated equivariant cohomology theory has not yet appeared in the literature, but the rationalization $\Gamma_{\bT}(\cT_{\mathrm{nd}}^{\ori})\otimes \mathbb{Q}$ has already been constructed by Greenlees in \citeSec{4.B}{Greenlees2007AlgebraicGroups}. Note that $\Gamma_{\gl}(\cT_{\mathrm{nd}}^{\ori})$ is \TAffineb but not complex orientable, even after rationalization. Indeed, the kernel of
    \[
        \frac{\mathbb{Q}[a,b]}{(a^2+b^2-1)}\too \mathbb{Q}, \qquad a\mapsto 1, \; b\mapsto 0
    \]
    is the non-principal invertible ideal $(a-1,b)$, which obstructs equivariant complex-orientability by \Cref{cor:global-section-equivalences-orientable}.
\end{example}
\begin{theorem}\label{thm:genuine-global-sections-of-universal-torus}
	Let $\cT^{\ori}_{\univ}$ denote the universal oriented 1-dimensional algebraic torus from \Cref{constr:universal-oriented-form-of-Gm}. The map $\bG_{m,\KU}\to \cT^{\ori}_{\univ}$ of oriented global groups induces an $\bE_{\infty}$-map
	\[
		\Gamma_{\gl}(\cT^{\ori}_{\univ})\too \KU_{\gl}
	\]
	and we have an equivalence $\Gamma_{\gl}(\cT^{\ori}_{\univ})\simeq \KO_{\gl}$ of \abglRingsb over $\KU_{\gl}$. 
\end{theorem}
\begin{proof}
	By \citeThm{9.17}{MNN17}, the restriction of the map $\KO_{\gl}\to\KU_{\gl}^{hC_2}$ to every compact Lie group is an equivalence. Since the restrictions to all compact Lie groups are jointly conservative, this map is an equivalence.
	The $C_2$-equivariant map $\bG_{m,\KU}\to \cT^{\ori}_{\univ}$ induces a $C_2$-equivariant map $\Gamma_{\gl}(\cT^{\ori}_{\univ})\too \KU_{\gl}$, where $\Gamma_{\gl}(\cT^{\ori}_{\univ})$ carries the trivial action and $\KU_{\gl}$ carries the action by complex conjugation. We claim that the induced map $\Gamma_{\gl}(\cT^{\ori}_{\univ})\isoo \KU_{\gl}^{hC_2}$ is an equivalence.
	To prove the claim, note that the \abglRingb $\Gamma_{\gl}(\cT^{\ori}_{\univ})$ is \TAffineb by \Cref{prop:T-unipotent-gen-global-secs} and \Cref{prop:universal-oriented-torus-is-zero-affine}. The \abglRingb $\KU_{\gl}^{hC_2}$ is \TAffineb by \Cref{exmp:unipotent-global-spectra}. Hence, by \Cref{thm:unipotent-global-groups}, it suffices to show that for all $n\in \N_0$ the map
	\[
		\Gamma(\cT^{\ori}_{\univ}(\Z^n))\too \Gamma(\bG_{m,\KU}(\Z^n))^{hC_2}
	\]
	induced by the $C_2$-equivariant map $\bG_{m,\KU}\to \cT^{\ori}_{\univ}$ of functors $\LatZ^{\op}\to \Stk$ is an equivalence. Since $\Spec(\KU)_{\sslash C_2}\too \cM_{\bG_m}^{\ori}$ is an equivalence by \Cref{thm:moduli-of-oriented-tori-as-quotient-stack}, the claim follows from the construction of $\cT^{\ori}_{\univ}$ and étale descent.
\end{proof}
\begin{corollary}
	For any oriented algebraic torus $\cT$, the \abglRingb $\Gamma_{\gl}(\cT)$ is an $\bE_{\infty}$-$\KO_{\gl}$-algebra.
\end{corollary}
We deduce Tori-equivariant affineness, in the sense of \cite{DaviesLinskensTokic}, of the universal oriented algebraic torus:
\begin{corollary}
	For any $n\in \N$, there is a symmetric monoidal equivalence
	\[
		\Mod_{\KO_{\bT^n}}(\Sp_{\bT^n}) \isoo \QCoh(\cT^{\ori}_{\univ}(\Z^n)),
	\]
	where $\cT^{\ori}_{\univ}(\Z^n)$ is the $n$-fold product of the underlying object $\cT^{\ori}_{\univ}(\Z)\in \Stk_{/\cM_{\bG_m}^{\ori}}$ of the universal 1-dimensional oriented algebraic torus.
\end{corollary}
\begin{proof}
	   We have seen in \Cref{prop:universal-oriented-torus-is-zero-affine} that $\cT_{\univ}^{\ori}(\Z^n)$ is $0$-affine. So, our equivariant affiness criterion \Cref{cor:criterion-for-equivariant-affiness}.(i) is satisfied.
\end{proof}
We end the section with a computation of the \spaceb of $\bE_{\infty}$-endomorphisms of global topological $K$-theory.
\begin{theorem}\label{thm:endomorphism-of-KO}
    Let $\cF$ be any multiplicative family of compact Lie groups containing the family of abelian compact Lie groups. Then, the \spaceb of $\bE_{\infty}$-endomorphisms
    \[
        \Map_{\CAlg(\SpglF)}(\KO_{\gl},\KO_{\gl})\;\simeq \; \pt
    \]
    is contractible.
\end{theorem}
\begin{proof}
    Because $\KO_{\gl}=\KU_{\gl}^{hC_2}$ is right induced from abelian compact Lie groups, we can choose $\cF=\Ab$, cf. \Cref{rec:right-induction-of-family}.
    By chromatic reconstruction \citeProp{4.6.1.2}{balderrama2025affinenessreconstructioncomplexperiodicgeometry}, the map 
    \[
        \Map_{\Fun(\Glori,\Stk_{\et})}(\cT_{\univ}^{\ori}, \cT_{\univ}^{\ori})\isoo \Map_{\Fun(\Glori^{\op}, \CAlg)}(\Gamma(\cT_{\univ}^{\ori}),\Gamma(\cT_{\univ}^{\ori}))
    \]
    is an equivalence. Here we used that $\cT_{\univ}^{\ori}$ factors through reconstructible stacks by \Cref{prop:universal-oriented-torus-is-zero-affine}. By \Cref{thm:genuine-global-sections-of-universal-torus}, the right hand side identitfies with 
    \[
        \Map_{\Fun(\Glori^{\op}, \CAlg)}(\Gamma(\cT_{\univ}^{\ori}),\Gamma(\cT_{\univ}^{\ori})) \isoo \Map_{\Fun(\Glori^{\op}, \CAlg)}(\KO^{\bullet}_{\gl},\KO^{\bullet}_{\gl}).
    \]
    Because $\KO_{\gl}$ is \TAffine, the classification by torus fixed points \ref{thm:unipotent-global-groups} gives an equivalence
    \[
        \Map_{\CAlg(\Spglab)}(\KO_{\gl},\KO_{\gl})\isoo \Map_{\glGrp_{\aff}^{\ori,\inj}}(\Spec(\KO_{\gl}^{\bullet}),\Spec(\KO_{\gl}^{\bullet})).
    \]
    Putting everything together, we obtain a monomorphism
    \[
        \Map_{\CAlg(\Spglab)}(\KO_{\gl},\KO_{\gl}) \intoo \Map_{\glGrp_{\et}^{\ori}}(\cT_{\univ}^{\ori},\cT_{\univ}^{\ori})
    \]
    with essential image those maps, where the augmentation ideal pulls back to the augmentation ideal, cf. \Cref{lem:monic-morphism-in-AG-context}. By another application of \Cref{lem:monic-morphism-in-AG-context} these are precisely the \monicb morphisms. Note that any \monicb morphism $f\colon \cT_{\univ}^{\ori}\to \cT_{\univ}^{\ori} $ is cartesian, i.e. the square 
    \[\begin{tikzcd}[cramped]
    	{\cT_{\univ}^{\ori}(\Z^d)} & {\cT_{\univ}^{\ori}(\Z^d)} \\
    	{\cM_{\bG_m}^{\ori}} & {\cM_{\bG_m}^{\ori}}
    	\arrow["{f_{\Z^d}}", from=1-1, to=1-2]
    	\arrow[from=1-1, to=2-1]
    	\arrow[from=1-2, to=2-2]
    	\arrow["{f_0}", from=2-1, to=2-2]
    \end{tikzcd}\]
    is a pullback for all $d\ge 1$. Indeed, by descending along an affine cover of $\cM^{\ori}_{\bG_m}$, we see that the map $f\colon \cT_{\univ}^{\ori}\to \cM^{\ori}_{\bG_m}\times_{f_0,\cM^{\ori}_{\bG_m}}\cT^{\ori}_{\univ}$ is an equivalence, whenever $f$ is \monic. Conversely, any cartesian morphism of algebraic tori is clearly \monic. Thus, we need to show that the space of cartesian endomorphisms of $\cT^{\ori}_{\univ}$ is contractible. But, the \emph{universal} oriented torus $\cT_{\univ}^{\ori}$ is defined as the terminal object in the category of oriented algebraic tori and cartesian morphism.
\end{proof}
\begin{remark}
We note that the result of \cref{thm:endomorphism-of-KO} does not hold for the trivial family, the space of $\bE_\infty$-automorphisms of $\KO$ has homotopy groups in every degree congruent to $3$ mod $4$. One can compute as in the complex case, \cref{rem:non-equivariant-E-infty-endomorphism-space-of-KU}, appealing now to \citeRem{9.4 and Thm.~7.1(b)}{BakerRichter2005}. See also \cite[Lemma 6.1.2]{BalderramaDaviesLinskensNorms} again.
\end{remark}

\section{Complex orientations and global group laws}
\label{sec_8Thom_spectra_and_global_groups}
Quillen assigned a natural formal group law to a complex-oriented homotopy ring spectrum. Hausmann studied the globally equivariant analog by defining \emph{global group laws} and showing that the torus fixed points of a complex-oriented \abglRingb carry such a global group law \citeProp{5.19}{Haus_GGL}. He made these definitions to compute $\pi_*^{T}(\MU_{T})$ by showing that global equivariant complex bordism $\MU_{\gl}$ carries the universal graded global group law. Our main result, Theorem~D, lifts Hausmann's construction along graded homotopy rings $\pi_*$ to an equivalence of categories 
\[
\CAlg(\Spglab)^{\unCori}\;\xrightarrow{\;\simeq\;}\;\GGL^{\ori},
\qquad
R_{\gl}\longmapsto\bigl(\Bgl{T}\mapsto R^{\Bgl{T}}\bigr),\qquad(\text{Theorem~D})
\]
between \abglRings with a (not necessarly normalized) complex orientation and oriented (spectral) global group laws (\Cref{thm:oriented-global-group-laws-is-complex-oriented-Ab-global-rings}). In other words, a complex-oriented \abglRingb is fully determined by its fixed points at tori as a diagram of $\bE_{\infty}$-rings, together with a generator of the augmentation ideal. All of the additional data encoded in an \abglRing, such as its values at non-toral groups, its transfers and its $\RO(G)$-graded extensions, can be recovered from this. We also a discuss a variant for usual, a.k.a. normalized, complex orientations, cf. \Cref{subsec:normalized-variant}.

\subsubsection{Overview of \cref{sec_8Thom_spectra_and_global_groups}}
We begin in \Cref{sec:equivariant-complex-orientations} by recalling equivariant and global complex orientations, which both lead to Thom isomorphisms in cohomology. The global notion has the benefit of being very economical, consisting of a single $\RO(\bT)$-graded unit $t\in R_\bT^2(S^\tau)$, where $\tau$ is the tautological $\bT$-representation. We then compare these two notions, recalling the fact that a global complex orientation, restricts to a complex orientation at every abelian group $G$. We show that conversely, $A$-equivariant complex orientations of a  commutative homotopy ring $A$-spectrum $R$ are in one-to-one correspondence with orientations of its \emph{relative Borel construction} $R^{ bA}$, where 
\[
(-)^{bA}\colon \Sp_A\to \Spglab\] 
is the right adjoint of restriction to $\Sp_A$ (\Cref{thm:cmplx-orientation-in-terms-of-borel}). Already for $A=1$, this sharpens the familiar fact that the Borel theory of a complex-oriented ring spectrum is equivariantly complex-oriented.

In the next section we give an algebro-geometric interpretation of global complex orientations: they correspond precisely to trivializations of the augmentation ideal $\cO(-e)$. This is reminiscent of the fact that a 1-dimensional formal group law is a formal group together with a generator of its augmentation ideal. More precisely we show that complex orientations of the genuine global sections of an oriented \Spalb are the same as trivializations $\cO(-e)\simeq\Sigma^{-2}\unit$ (\Cref{prop:when-genuine-global-sections-are-complex-orientable}). 
Since complex-orientable \abglRings are \TAffine, we can then restrict \Cref{thm:introThmAffinePals} (\Cref{thm:unipotent-global-groups}) to identify them with those oriented \Spalsb in affine schemes whose augmentation ideal is free up to a shift (\Cref{cor:global-section-equivalences-orientable}).

This leads naturally to our definition of a (spectral) \emph{global group law} in \Cref{sec:GGLs}. Namely we define it to be a \preAbObj $R(-)\colon\LatZ\to\CAlg(\Sp)$ in affine schemes together with a generator
\[
t(\tau)\colon\Sigma^{-2}R(\Z)\;\xrightarrow{\;\simeq\;}\;\cO(-e)=\fib\bigl(R(\Z)\to R(0)\bigr).
\]
We connect this definition to that of Hausmann by associating to any pair $(R(-),t(\tau))$ a set of \emph{Euler classes} for characters. We then show that $(R(-),t(\tau))$ is a global group law in our sense if and only if $(\pi_\ast R(-),e_\tau)$ is a (graded) global group law in Hausmann's sense (\Cref{cor:global-group-law-homotopy-groups}). Next we study preorientations global group laws, proving that it is an orientation if and only if the image of $t(\tau)$ is a (non-equivariant) complex orientation of $R(0)\in\CAlg$ (\Cref{cor:orientation-of-global-group-law}). We then have all the components necessary to conclude Theorem~D, which we record as \Cref{thm:oriented-global-group-laws-is-complex-oriented-Ab-global-rings}. 

Finally, in \Cref{subsec:computing-the-initial-oriented-global-group-law} and \Cref{subsubsec:normalized_universal} we discuss the universal examples of global group laws with unnormalized and normalized orientations respectively, giving a description of its genuine global sections. By our results, the genuine global sections of the initial oriented global group law gives the initial \abglRingb with an unnormalized complex orientation, and we show, using the results \Cref{sec:equivariant-complex-orientations}, that its restriction to any compact abelian Lie group $A$ corepresents unnormalized $A$-equivariant complex orientations of $\bE_\infty$-algebras in $\Sp_A$ (\Cref{cor:oriented-e-infty-lazard-at-each-group}). At the trivial group, the initial $\bE_\infty$-ring with a normalized complex orientation is the free $\bE_\infty$-ring on $\Sigma^{\infty-2}\Bclas{\bT}$ pointed by the inclusion of its bottom cell \citeSec{6}{BakerRichter2014}. Its universal property identifies it with $\mathrm{MX}_1$, the first stage of the Hopkins--Lawson filtration of $\MU$ \citeThm{1(2)}{hopkins2017strictlycommutativecomplexorientation}.

\subsection{Equivariant complex orientations}\label{sec:equivariant-complex-orientations}
To begin with we recall the definitions of \emph{equivariant} and \emph{globally equivariant} complex orientation and their relation.

\subsubsection{Recalling equivariant complex orientations}

An (equivariant) complex orientation of an equivariant cohomology theory $R$ is a universal Thom class giving rise to a Thom-isomorphism in $R$-cohomology, naturally for all equivariant complex vector bundles. To recall these notions in more detail, we begin by recalling the major players. Let $X$ be a $G$-CW-complex $X$ and let $\xi$ be a $G$-equivariant unitary bundle on $X$. Then the Thom space of $\xi$, denoted $\mdef{X^{\xi}}$, is defined as cofiber of the sphere bundle projection $S(\xi)\to X$. For example, for a unitary $G$-representation $V$, viewed as a $G$-equivariant bundle over the point, the Thom space is the representation sphere $S^V$. We now recall the following standard notations:

\begin{notation} We fix a compact Lie group $G$.
	\begin{enumerate}
		\item By a commutative homotopy ring $G$-spectrum $R$, we mean a commutative algebra object $R$ in the homotopy category of $G$-spectra $\Sp_G$\footnote{In other words, $R$ is the datum of a $G$-spectrum $R\in \Sp_G$ together with a multiplication $R\otimes R\to R$ and a unit $\bS\to R$ satisfying commutativity, associativity, and unitality, up to homotopy.} Analogously, we define a commutative homotopy ring ($\Ab$-)global spectrum.  
		\item For $R, X\in \Sp_G$ and $H\le G$, we write $R_H\in \Sp_H$ for the restriction of $R$ to $H$ and 
		\[R_G^n(X):=[X,\,R\otimes \bS^n\,]^G:=\pi_{-n}\map_{\Sp_G}(X,R) \]
		for the $n$-th \emph{reduced} $R$-cohomology of $X$. When $X\in \SpcpG$ is a pointed $G$-space, we write its suspension spectrum $\Sigma^{\infty} X \in \Sp_G$ simply as $X$ when the context is clear.
        \item All 
	\end{enumerate}
\end{notation}
A complex orientation of $R$ is, heuristically, a collection of Thom classes $t(\xi)\in R^{\dim_{\R}(\xi)}_G(X^\xi)$ such that the product with $t(\xi)$ induces an isomorphism
\[
R^*_G(X_{+})\cong R^{*+\dim_{\R}(\xi)}_G(X^{\xi}).
\] 
Moreover, these classes should be chosen naturally in $X$ and $\xi$, and preserve products of vector bundles. Some special cases bear mentioning: for example when $X$ is a point, a Thom class is precisely an $\RO(G)$-graded unit:
\begin{definition}\label{defn:RO-graded-unit}
	Let $V$ be a $G$-representation, $n\in \Z$ and $R$ a commutative homotopy ring $G$-spectrum.
	A class $t(V)\in R^n_G(S^{V})$ in the $n$-th reduced $R$-cohomology is an \mdef{$\RO(G)$-graded unit} if multiplication by $t(V)$ induces an equivalence
	\[
	R\otimes S^V \too[ \;\cdot t(V)] R\otimes \bS^n.
	\]
\end{definition}
\begin{remark}
	A class $t(V)$ is an $\RO(G)$-graded unit if and only if there exists a class $\tau(V)\in  {R}_{G}^{-n}(\bS^{-V})$ in the $n$-th reduced homology of $S^V$ such that the composite
	\[
	\bS^n \too[\tau(V)]R\otimes \Sigma^{\infty}S^V \xrightarrow{ \cdot t(V)} R\otimes \bS^n
	\]
	is homotopic to the $n$-fold suspension of the unit of $R$.
\end{remark}
It is a theorem of \cite{Cole2002TheUO} that for an \emph{abelian} group of equivariance, natural Thom classes (inducing Thom isomorphisms) for all complex equivariant vector bundles can be encoded by a single universal Thom class. We introduce the space over which this class lives now.

\begin{definition}\label{glossary:G092}
We write $\Bclass{G}{U(n)}$ for the classifying $G$-space of $G$-equivariant $n$-dimensional complex vector bundles. The tautological bundle on $\Bclass{G}{U(n)}$ is denoted by $\gamma_n$.
\end{definition}

\begin{definition}\label{defn:A-equiv-cmplx-orientation}
	Let $A$ be an abelian compact Lie group,  $R$ a commutative homotopy ring $A$-spectrum and let
	\begin{align}
		t(\gamma_1) \; \in R^2_A( \Bclass{A}{U(1)}^{\gamma_1})
	\end{align}
	be a reduced cohomology class. For any $A$-equivariant complex line bundle $\xi\colon  X\to \Bclass{A}{U(1)}$ the class
	\[
	\mdef{t(\xi)} \; \qin \; R^2_A(X^{\xi})
	\]
	is defined as the pullback of $t(\gamma_1)$ along the induced map on Thom-spaces
	\[
	\thom_A(\xi)\colon X^{\xi} \too \Bclass{A}{U(1)}^{\gamma_1}.
	\]
	We say that $t(\gamma_1)$ is a \tdef{unnormalized complex orientation} if for any character $V\colon \pt \to \Bclass{A}{U(1)}$ the class $t(V)$ is an $\RO(A)$-graded unit. We say that $t(\gamma_1)$ is a \tdef{complex orientation} if, additionally, the class of the trivial character $t(\epsilon)\in R^2_A(S^2)$ is \emph{equal} to the 2-fold suspension of the unit of $R$.
    In case $t(\gamma_1)$ is a complex orientation, $t(\xi)$ is called the \tdef{$\xi$-Thom class.}
\end{definition}

\begin{remark}
An unnormalized complex orientation is a collection of natural Thom classes for all equivariant line bundles. One can interpret \citeThm{1.2}{Cole2002TheUO} as the claim that a complex orientation determines uniquely a multiplicative and natural collection of Thom classes for \emph{all} $G$-equivariant complex vector bundles when $G$ is \emph{abelian}, as in the non-equivariant case. This a posteriori justifies the definition.
\end{remark}

\begin{remark}
Our definition follows \citeLem{2.20}{Julius}. Moreover, Groenjes identifies this definition with the other definitions of equivariant complex orientations appearing in the literature, using that the zero section induces an equivalence
\[
	s_0\colon\Bclass{A}{U(1)} \xrightarrow{\;\simeq\;} \Bclass{A}{U(1)}^{\gamma_1}
\]
of pointed $A$-spaces; cf. \citeConstr{2.15}{Julius}. Note that in some sources, e.g. \cite{cole1996complex}, a complex orientation does not need to be normalized.
\end{remark}

\subsubsection{Global complex orientations}

We now introduce complex orientations in the $\Ab$-global context.  The normalized definition below appears as \citeDef{5.18}{Haus_GGL}.

\begin{definition}\label{defn:complex-orientation-global-ring}
	Let $R_{\gl}$ be a commutative homotopy ring $\Ab$-global spectrum. An \tdef{unnormalized complex orientation} of $R_{\gl}$ is an $\RO(\bT)$-graded unit $t\in R_{\bT}^2(S^{\tau})$. The class $t$ is called a \tdef{complex orientation} if it restricts to $\Sigma^2 1\in R_1^2(S^2)$ at the trivial group.
\end{definition}

While it may not immediately be clear, this notion is closely connected to the notions of equivariant complex orientations discussed before. For example, by \citeSec{5.4.1}{Haus_GGL} a complex orientation of $R_{\gl}$ induces a complex orientation of the $A$-restriction $R_A\in \Sp_A$, for any $A$.\footnote{We also give a proof of this fact in \Cref{lem:restricted-orientation}.} In the other direction, we will now show that you can encode equivariant orientations as global orientations. To state our precise theorem, we first introduce the following generalization of the Borel construction from $A=1$ to a general abelian compact Lie group $A$:

\begin{definition}\label{defn:relative-Borel}
	 The $A$-restriction functor $(-)_A\colon \Spglab\to \Sp_A$ admits a right adjoint, which we refer to as the \tdef{relative Borel construction} and denote by $\mdef{(-)^{bA}}\colon \Sp_A\to \Spglab$.
\end{definition}

\begin{theorem}[{\Cref{thm:cmplx-orientation-in-terms-of-borel}}]\label{mot-thm:orientation-of-borel-Theory}
    Let $A$ be a compact abelian Lie group, let $R$ be a commutative homotopy ring $A$-spectrum. There is a natural isomorphism 
    \begin{align*}
        R^2_A(\Bclass{A}{U(1)}^{\gamma_1})\;\isoo \; (R^{bA})^2_{\bT}(S^{\tau}), \qquad t\mapsto t^{\flat}
    \end{align*}
    Moreover, a class $t\in R^2_A(\Bclass{A}{U(1)}^{\gamma_1})$ defines an (unnormalized) complex orientation of $R$ if and only if $t^{\flat}$ defines an (unnormalized) complex orientation of the relative Borel theory $R^{bA}$.
\end{theorem}

The rest of this section is dedicated to proving \Cref{mot-thm:orientation-of-borel-Theory}. The first part of the theorem will follow from the global structure of the equivariant Thom space functor, which we introduce below. To prove the second part, we show that the Thom class for the universal virtual $(-1)$-dimensional vector bundle gives rise to an $\RO(\bT)$-graded inverse of $t^{\flat}$. To prove this we appeal to the global structure of the equivariant Thom \emph{spectrum} functor, as well as its multiplicativity. Therefore we begin by recalling this theory, due to \cite{Brink-Lenz-26}.

\subsubsection{Recollection on equivariant Thom spectra}
It is intuitively clear that passing to Thom spaces is compatible with restricting group actions, that is $\alpha^*(X^{\xi})\simeq (\alpha^*X)^{\alpha^*(\xi)}$ for every homomorphism $\alpha\colon G\to K$. The following makes this precise. 

\begin{definition}\label{glossary:G093}
We write $\mdef{\bglO}:=\coprod_{d=0}^{\infty}\Bgl{O(d)}$. This is canonically a commutative monoid in $\Spcgl$ by taking block sum of matrices. We also denote by $\mdef{\Vect_{G}^\simeq}$ its restriction to a compact Lie group $G$.
\end{definition}

The restriction of the global classifying space $\Bgl{O(n)}\in \Spcgl$ to $G$ is the classifying space $\Bclass{G}{O(n)}$ of $G$-equivariant vector bundles of rank $n$. So $\Vect_{G}^\simeq$ is a classifying space for equivariant vector bundles, where the rank can potentially change over different connected components. From this perspective the monoid structure on $\Vect_{G}^\simeq$ classifies the Whitney sum of $G$-equivariant vector bundles.

\begin{construction}[{\cite[Unstable version of 8.30]{Brink-Lenz-26}}]\label{constr:monoid-of-representations}
	The \tdef{equivariant Thom space functor} is a natural transformation
	\begin{align}\label{eq:equivariant-thom-space-functor}
		\thom_{\bullet}\colon (\Spc_{\bullet})_{/\bGO[\bullet]} \Rightarrow \Spc_{\bullet,\ast}
	\end{align}
    of functors $\Glo^{\op}\to \CAlg(\PrL)$.
    
    To explain what this does we appeal to \citeThm{9.57}{Brink-Lenz-26}. Firstly, an object of $(\Spc_{G})_{/\bGO[G]}$ can be represented by a $G$-CW-complex $X$ and a $G$-equivariant vector bundle $\xi$ over it. Under this identification the symmetric monoidal structure on $(\Spc_{G})_{/\bGO[G]}$ can be identified with the exterior product of vector bundles and the $G$-equivariant Thom space functor
	\[
	\thom_{G}\colon (\Spc_{G})_{/\bGO[G]}\too \Spc_{G,\ast}
	\]
	sends $\xi$ to the $G$-equivariant homotopy type of the Thom space $\mdef{X^{\xi}}\in \Spc_{G,*}$.
\end{construction}

\begin{remark}[{\cite[Unstable version of 8.30]{Brink-Lenz-26}}]
	The natural transformation \eqref{eq:equivariant-thom-space-functor} is uniquely determined by the following properties:
	\begin{enumerate}
		\item For any compact Lie group $G$ and any closed subgroup $H\le G$, the Beck-Chevalley transformation $\Ind_H^G(\thom_H(-)) \Rightarrow \thom_G(\Ind_H^G(-))$ is an equivalence.
		\item Naturally in the compact Lie group $G$, the Thom space functor restricts to the symmetric monoidal functor
		\[
			j_G\colon \bGO[G]\subseteq (\Spc_{G})_{/\bGO[G]}\too[\thom_G] \Spc_{G,\ast}, \qquad  (V\colon\pt\to 	\bGO[G]) \mapsto S^V
		\]	
		that sends a $G$-representation to its representation sphere.
	\end{enumerate}
\end{remark}

The connection to global homotopy theory comes from the global structure of the equivariant Thom space functor:
\begin{proposition}[{\cite[8.25 and 8.34]{Brink-Lenz-26}}]\label{prop:global-thom-space-functor}
	There is a symmetric monoidal left adjoint \tdef{global Thom space functor}
	\[
		\thom_{\gl}\colon (\Spcgl)_{/\bglO} \too \Spc_{\gl,\ast}
	\]
	together with a commutative diagram
	\[\begin{tikzcd}[cramped]
		{(\Spcgl)_{/\bglO} } && { \Spc_{\gl,\ast}} \\
		{(\Spc_G)_{/\bGO} } && { \Spc_{G,\ast}}
		\arrow["{\thom_{\gl}}", from=1-1, to=1-3]
		\arrow["{(-)_G}"', from=1-1, to=2-1]
		\arrow["{(-)_G}", from=1-3, to=2-3]
		\arrow["{\thom_G}", from=2-1, to=2-3]
	\end{tikzcd}\]
	of symmetric monoidal left adjoint functors for any compact Lie group $G$. Moreover, the canonical Beck-Chevalley transformation witnesses the square
	\[\begin{tikzcd}[cramped]
		{(\Spcgl)_{/\bglO} } && { \Spc_{\gl,\ast}} \\
		{(\Spc_G)_{/\bGO} } && { \Spc_{G,\ast}}
		\arrow["{\thom_{\gl}}", from=1-1, to=1-3]
		\arrow["{(-)_{\sslash G}}", from=2-1, to=1-1]
		\arrow["{\thom_G}"', from=2-1, to=2-3]
        \arrow["{(-)_{\sslash G}}"', from=2-3, to=1-3]
	\end{tikzcd}\]
	as commutative.
\end{proposition}
As a consequence of the naturality above, we can identify a global lift for the zero section of the universal equivariant bundle. 
\begin{construction}\label{constr:thom-of-tautological-bundle-as-homotopy-orbits}
	Let $d\in \N_0$ and let $A$ be a compact Lie group. \Cref{prop:global-thom-space-functor} provides a commutative diagram
	\[\begin{tikzcd}[cramped]
		{(\Spc_{U(d)})_{/\bGO[U(d)]} } && {\Spc_{U(d),\ast}} \\
		\\
		{(\Spcgl)_{/\bglO} } && {\Spc_{\gl,\ast}} \\
		\\
		{(\Spc_A)_{/\bGO[A]} } && { \Spc_{A,\ast}}
		\arrow["{\thom_{U(d)}}", from=1-1, to=1-3]
		\arrow["{(-)_{\sslash U(d)}}", from=1-1, to=3-1]
		\arrow["{(-)_{\sslash U(d)}}", from=1-3, to=3-3]
		\arrow["{\thom_{\gl}}", from=3-1, to=3-3]
		\arrow["{\Res_A}"', from=3-1, to=5-1]
		\arrow["{\Res_A}", from=3-3, to=5-3]
		\arrow["{\thom_A}"', from=5-1, to=5-3]
	\end{tikzcd}\]
	of left adjoint functors. We trace through the diagram to see what happens to the tautological $U(d)$-representation. By definition, this representation is classified by the adjuncts $$\nu_d\colon \pt\to \Bclass{U(d)}{O(2d)} \to \bGO[U(d)]$$ of the canonical maps 
	$$
	\can \colon \Bgl{U(d)}\to \Bgl{O(2d)} \to \bglO.$$
	So, its image under the above diagram can be described as follows:
	\[\begin{tikzcd}[cramped]
		{\left(\nu_d\colon\pt\to \bGO[U(d)]\right)} && {S^{\nu_d}} \\
		\\
		{\left(\Bgl{U(d)}\to \bglO\right)} && {S^{\nu_d}_{\sslash U(d)}} \\
		\\
		{\left(\gamma_d\colon\Bclass{A}{U(d)}\to \bGO[A]\right) } && {\Bclass{A}{U(d)}^{\gamma_d}}
		\arrow["{\thom_{U(d)}}", maps to, from=1-1, to=1-3]
		\arrow["{(-)_{\sslash U(d)}}", maps to, from=1-1, to=3-1]
		\arrow["{(-)_{\sslash U(d)}}", maps to, from=1-3, to=3-3]
		\arrow["{\thom_{\gl}}", maps to, from=3-1, to=3-3]
		\arrow["{\Res_A}"', maps to, from=3-1, to=5-1]
		\arrow["{\Res_A}", maps to, from=3-3, to=5-3]
		\arrow["{\thom_A}"', maps to, from=5-1, to=5-3]
	\end{tikzcd}\]
    We learn that the functor
	\begin{align}
		{\Res_A}\circ {(-)_{\sslash U(d)}}\colon \Spc_{U(d),\ast} \too \Spc_{A,\ast} \label{eq:from-U-d-to-A-via-global}
	\end{align}
	sends $S^{\nu_d}$ to $\Bclass{A}{U(d)}^{\gamma_d} $:
    \begin{align}
       (S^{\nu_d}_{\sslash U(d)})_A \; \simeq \; \Bclass{A}{U(d)}^{\gamma_d} \label{eq:A-restriction-of-quotient-of-taut-rep-sphere}
    \end{align}By the same argument applied to the trivial bundle $0\colon \pt \to \bGO[U(d)]$, we learn that the $0$-dimensional sphere $S^0$ is send to $\Bclass{A}{U(d)}_+$. Consequently, the functor \eqref{eq:from-U-d-to-A-via-global} sends the inclusion of the origin $S^0\to S^{\nu_d}$ to a map
	\begin{align}\label{eq:orbits-of-zero-section}
	    s_0\colon \Bclass{A}{U(d)}_+ \too \Bclass{A}{U(d)}^{\gamma_d} 
	\end{align}
	of pointed $A$-spaces. 
\end{construction}
\begin{remark}
    The map \eqref{eq:orbits-of-zero-section} agrees with the zero section upon choosing a point set-model. Indeed, the linear-isometric-embedding-indexed construction of \citeConstr{8.16 and 8.17}{Brink-Lenz-26} sends $0\to\nu_d$ to the inclusion of the origin $S^0\to S^{\nu_d}$. Combining \citeLem{2.50}{Brink-Lenz-26} with \citeRem{3.50}{Brink-Lenz-26}, its $A$-restriction is represented in the associated-bundle model by
    $
        [e]\longmapsto[e,0].
    $
    Under the explicit Thom-space formula of \citeEx{9.11}{Brink-Lenz-26}, the point $[e,0]$ is the zero vector in the fiber over $[e]$. 
\end{remark}
\begin{warning}
    In what follows, we use both $\nu_1$ and $\tau$ for the same tautological one-dimensional complex representation of $U(1)=\bT$, depending on whether we want to emphasize that $U(1)$ is the $1$-dimensional unitary group or that $\bT$ is the circle group.
\end{warning}

We start with the construction of the natural equivalence in \Cref{mot-thm:orientation-of-borel-Theory}.
\begin{construction}
	Let $A$ be an abelian compact Lie group and $R$ a commutative homotopy ring $A$-spectrum.
	\Cref{eq:A-restriction-of-quotient-of-taut-rep-sphere} and adjunction identify the following sets of homotopy classes of maps, for $n\in \Z$:
	\begin{align}\label{eq:adjunctions-for-borel-orientation}
		R^n_A(\Bclass{A}{U(1)}^{\gamma_1})&= [\Bclass{A}{U(1)}^{\gamma_1}, R\otimes S^n] \isoo [\left(S^{\nu_1}_{\hgl U(1)}\right)_A, R\otimes S^n]\isoo [S^{\nu_1}_{\hgl U(1)}, R^{bA}\otimes S^n ]\nonumber\\&\isoo  [S^{\nu_1}, (R^{bA})_{U(1)}\otimes S^n]=(R^{bA})_{U(1)}^n(S^{\nu_1}) 
	\end{align}
\end{construction}
The isomorphism (\ref{eq:A-restriction-of-quotient-of-taut-rep-sphere}) also allows us to recall the following result.
\begin{proposition}[{\citeSec{5.4.1}{Haus_GGL}}]\label{lem:restricted-orientation}
		Let $(R_{\gl},t)$ be an (unnormalized) complex-oriented commutative homotopy ring $\Ab$-global spectrum. Let $A$ be a compact abelian Lie group. Then, the $A$-restriction $t_A$ of the map $\bS^{\nu_1}_{\hgl U(1)}\to \Sigma^2 R_{\gl}$ adjoint to $t\colon \bS^{\nu_1}\to \Sigma^2R_{U(1)}$ defines an (unnormalized) complex orientation of $R_A$. Moreover, for any character $V\colon A\to U(1)$ we have
	\begin{align}
		V^*(t) = t_A(V) \qin R_A^2(S^V), \nonumber
	\end{align}
    where $t_A(V)$ is the $V$-Thom class associated to $t_A\colon \Sigma^{\infty}\Bclass{A}{U(1)}^{\gamma_1}\too \Sigma^2R_A$.
\end{proposition}
\begin{proof}
	The first statement follows from the second, as $\RO$-graded units are stable under inflation and restriction, while he second statement is a diagram chase with the triangle identities. 
\end{proof}
Recall that our goal is to show that an (unnormalized) complex orientation of an $A$-spectrum $R$ is the same datum as an (unnormalized) complex orientation of the associated relative Borel theory $R^{bA}$. A convenient way to prove this is via the equivariant and global Thom spectrum functor, which we will use to lift the Thom spectrum of the universal \emph{virtual} equivariant line bundle to a global spectrum.

\subsubsection{Recollection on equivariant Thom spectra}
The $G$-equivariant Thom spectrum functor extends the suspension spectrum valued equivariant Thom space functor 
\[
   (\An_G)_{/\bGO[G]}\to \Sp_G,\qquad  \xi \mapsto \Sigma^{\infty} X^{\xi}
\]
to virtual vector bundles. For example, the formal inverse of a representation $V$, viewed as an equivariant virtual bundle over the point, is send to the $\otimes$-inverse $\bS^{-V}$ of $\bS^V=\Sigma^{\infty}S^V$. The equivariant Thom spectrum functor can be made symmetric monoidal and natural in the equivariance group:
\begin{construction}[{\cite[8.30]{Brink-Lenz-26}}]\label{constr:Thom-functor-Glo-parametrized-equivariant}
	We write $\mdef{\BglOP}$ for the group completion of the monoid $\bglO$. Then, for all compact Lie groups $G$ the $G$-restriction $\mdef{\BGOP[G]}$ is the group completion of the monoid $\bGO[G]$ from \Cref{constr:monoid-of-representations}. There is a unique natural transformation 
	\begin{align}\label{eq:equivariant-thom-spectrum-functor}
		\Thom_{\bullet}\colon (\Spc_{\bullet})_{/\BGOP[\bullet]} \Rightarrow \Sp_{\bullet} \qquad \text{of functors }\; \Glo^{\op}\to \CAlg(\PrL)
	\end{align}
	satisfying the following properties:
	\begin{enumerate}
		\item For any compact Lie group $G$ and any closed subgroup $H\le G$, the Beck-Chevalley transformation $\Ind_H^G(\Thom_H(-)) \Rightarrow \Thom_G(\Ind_H^G(-))$ is an equivalence.
		\item The following diagram
		\[\begin{tikzcd}[cramped]
			{(\Spc_{\bullet})_{/\bGO[\bullet]}} && {(\Spc_{\bullet})_{/\BGOP[\bullet]}} \\
			{\Spc_{\bullet,\ast}} && {\Sp_{\bullet}}
			\arrow[Rightarrow, from=1-1, to=1-3]
			\arrow["{\thom_{\bullet}}"', Rightarrow, from=1-1, to=2-1]
			\arrow["{\Thom_{\bullet}}", Rightarrow, from=1-3, to=2-3]
			\arrow["{\Sigma^{\infty}}", Rightarrow, from=2-1, to=2-3]
		\end{tikzcd}\]
		of functors $\Glo^{\op}\to \CAlg(\PrL)$ commutes. 
	\end{enumerate}
\end{construction}
\begin{notation}
	Let $G$ be a compact Lie group and $\xi\colon X\to \bGO$ be a $G$-equivariant vector bundle. We write $\mdef{-\xi}$ for the virtual $G$-equivariant vector bundle classified by the composite
	\[
		X\too[\xi] \bGO \too \BGOP[G] \too[\mathrm{inverse}]\BGOP[G].
	\]
	We write $\mdef{X^{-\xi}}:=\Thom_G(-\xi)\in \Sp_G$ for the Thom spectrum of $-\xi$.
\end{notation}
Just as in the unstable situation, we will crucially use a global variant of the Thom spectrum functor.
\begin{theorem}[{\cite[8.25 and 8.34]{Brink-Lenz-26}}]\label{prop:global-thom-spectrum-functor}
	There is a symmetric monoidal left adjoint, which we call the \tdef{global Thom spectrum functor},
	\[
	\Thom_{\gl}\colon (\Spcgl)_{/\BglOP} \too \Sp_{\gl}
	\]
	together with commutative diagrams
	\[\begin{tikzcd}[cramped,column sep=scriptsize]
		{(\Spcgl)_{/\BglOP} } && { \Spgl} && {(\Spcgl)_{/\bglO}} && {(\Spcgl)_{/\BglOP}} \\
		{(\Spc_G)_{/\BGOP} } && { \Sp_G} && {\Spc_{\gl,\ast}} && \Spgl
		\arrow["{\Thom_{\gl}}", from=1-1, to=1-3]
		\arrow["{(-)_G}", from=1-1, to=2-1]
		\arrow["{(-)_G}", from=1-3, to=2-3]
		\arrow[from=1-5, to=1-7]
		\arrow["{\thom_{\gl}}"', from=1-5, to=2-5]
		\arrow["{\Thom_{\gl}}"', from=1-7, to=2-7]
		\arrow["{\Thom_G}", from=2-1, to=2-3]
		\arrow["{\Sigma^{\infty}}", from=2-5, to=2-7]
	\end{tikzcd}\]
	of symmetric monoidal left adjoint functors for any compact Lie group $G$. The Beck-Chevalley transformation
	\[\begin{tikzcd}[cramped]
		{(\Spcgl)_{/\BglOP} } && { \Spgl} \\
		{(\Spc_G)_{/\BGOP} } && { \Sp_G}
		\arrow["{\Thom_{\gl}}", from=1-1, to=1-3]
		\arrow["{(-)_{\sslash G}}", from=2-1, to=1-1]
		\arrow["{\Thom_G}"', from=2-1, to=2-3]
		\arrow[Rightarrow, shorten =3mm, from=2-3, to=1-1]
		\arrow["{(-)_{\sslash G}}"', from=2-3, to=1-3]
	\end{tikzcd}\]
	is an equivalence.
\end{theorem}
\subsubsection{Proof of \Cref{mot-thm:orientation-of-borel-Theory}}
We now have all the tools at hand to prove the main theorem of this \Cref{sec:equivariant-complex-orientations}.

\begin{theorem}\label{thm:cmplx-orientation-in-terms-of-borel}
	Let $A$ be a compact abelian Lie group, let $R$ be a commutative homotopy ring $A$-spectrum, and let $t(\gamma_1)\in R^2_A(\Bclass{A}{U(1)}^{\gamma_1})$ be a reduced cohomology class. The following are equivalent:
	\begin{enumerate}[label=\alph*)]
		\item The class $t(\gamma_1)$ defines an unnormalized complex orientation of $R$. \label{item:complex-orientation-A-spectrum}
		\item For any complex line bundle $\xi\colon X\to \Bclass{A}{U(1)}$ the homomorphism
		\begin{align*}
			R^{*-2}_A(X^{-\xi})\too[ \text{\hyperref[defn:A-equiv-cmplx-orientation]{$t(\xi)$}}\cdot ] R^{*}_A\left( X^{-\xi}\otimes X^{\xi}\right) \too[\Delta^*_{\xi}]R^{*}_A(X_+)
		\end{align*}
		is an isomorphism.
		Here $\Delta_{\xi}\colon X_+\to X^{-\xi}\wedge X^{\xi}$ is the map induced on Thom spectra by the map of virtual $A$-equivariant bundles $0\to (-\xi)\boxtimes \xi$ over the diagonal $\Delta\colon X\to X\times X$. \label{item:Thom-iso-for-universal-line-bundle}
		\item The class $t^{\flat}$ corresponding to $t(\gamma_1)$ under the isomorphisms 
		\[
			R_A^2(\Bclass{A}{U(1)}^{\gamma_1}) \isoo  (R^{bA})^2_{U(1)}(S^{\nu_1})
		\]  
		of \Cref{eq:adjunctions-for-borel-orientation} is an $\RO(U(1))$-graded unit.\label{item:orientation-of-Borel-theory} 
	\end{enumerate}
	In particular, $t(\gamma_1)$ defines an (unnormalized) complex orientation of $R$ if and only if $t^{\flat}$ defines an (unnormalized) complex orientation of $R^{bA}$.
\end{theorem}
\begin{remark}
	In the situation of \Cref{thm:cmplx-orientation-in-terms-of-borel}, let $\mdef{t(-\gamma_1)}\in R^{-2}_{A}(\Bclass{A}{U(1)}^{-\gamma_1})$ denote the preimage of the unit under the isomorphism in \ref{item:Thom-iso-for-universal-line-bundle}. We will see in the proof that under the isomorphism 
	\[
		 R^{-2}_{A}(\Bclass{A}{U(1)}^{-\gamma_1}) \isoo (R^{bA})^{-2}_{U(1)}(\bS^{-\nu_1}),
	\] 
    see (\ref{eq:adjunctions-for-borel-orientation}), the class $t(-\gamma_1)$ corresponds to the $\RO(U(1))$-graded inverse of $t^{\flat}$. In the literature, the class $t(-\gamma_1)$ (or its adjunct) is sometimes referred to as an \enquote{inverse Thom class}; see \cite{schwede2018global}.
\end{remark}
\begin{proof}
	Let us assume \ref{item:complex-orientation-A-spectrum} and show \ref{item:Thom-iso-for-universal-line-bundle}. 
	 The slice category of $A$-spaces over $\Bclass{A}{U(1)}$ is generated under small colimits by maps $V\colon A/H\to \Bclass{A}{U(1)}$ that classify a character of $H$. The class of objects of the slice category for which the homomorphism under inspection is an isomorphism is closed under retracts, cofibers and filtered colimits. Hence, it suffices to prove the result for bundles $V$ of the above form. Upon the adjunction $\Ind_H^A\dashv \Res_H^A$ the homomorphism under inspection is given by
	 \begin{align*}
		R^{*-2}_H(\bS^{-V})\too[ \text{\hyperref[defn:A-equiv-cmplx-orientation]{$t(V)$}}\cdot ] R^{*}_H\left( S^{-V}\otimes S^{V}\right) \too[\Delta^*_V]R^{*}_H(\bS).
	 \end{align*}
	 So, we ask whether $t(V)\in R_H^2(S^V)$ is an $\RO(H)$-graded unit. We can extend the character $V$ to a character $W$ of $A$, so that $t(V)=\Res_H^A(t(W))$. Because $\Res_H^A$ preserves $\RO$-graded units, it suffices to show that $t(W)$ is an $\RO(A)$-graded unit. This is precisely what we required in \Cref{defn:A-equiv-cmplx-orientation}.
	
	Now let us assume that \ref{item:Thom-iso-for-universal-line-bundle} holds. Then, taking $\xi=\gamma_1$ to be the universal $A$-equivariant complex line bundle, we learn that the composite map of mapping spectra
	\begin{align}\label{eq:universal-inverse-thom-class}
		\map(S^2\otimes \Bclass{A}{U(1)}^{-\gamma_1}, R)&\too[ t(\gamma_1)\cdot ] \map( \Bclass{A}{U(1)}^{-\gamma_1}\otimes \Bclass{A}{U(1)}^{\gamma_1}, R)\nonumber\\& 
		\too[\Delta^*_{\gamma_1}]\map( \Bclass{A}{U(1)}_+, R)
	\end{align}
	is an equivalence on homotopy groups. We want to pass to adjoints in these mapping spectra. To this end, we want to lift $\Delta_{\gamma_1}$ along $A$-restriction. From \Cref{prop:global-thom-spectrum-functor} we obtain an equivalence
    \begin{align}
        (-)_A \circ (-)_{\sslash U(1)} \circ \Thom_{U(1)} \; \simeq \; \Thom_A \circ (-)_A \circ (-)_{\sslash U(1)} \label{eq:equivalent-oplax-monoidal-functors}
    \end{align}
    of oplax symmetric monoidal functors $(\Spc_{U(1)})_{/\BGOP[U(1)]}\too \Sp_A$. Because the oplax symmetric monoidal structure of the functor $(-)_{\sslash U(1)}$ evaluates at $(-\nu_1) \boxtimes \nu_1$ to the diagram 
\[\begin{tikzcd}[cramped]
	{\Bgl{U(1)}} && {\Bgl{U(1)}\times \Bgl{U(1)}} \\
	\\
	& \BglOP
	\arrow["\Delta", from=1-1, to=1-3]
	\arrow["(-\can) \oplus \can "', from=1-1, to=3-2]
	\arrow["{(-\can)\boxtimes\can}", from=1-3, to=3-2]
\end{tikzcd}\]
    in $(\Spcgl)_{/\BglOP}$, the oplax symmetric monoidal structure map at $(-\nu_1) \boxtimes \nu_1$ of the right functor in \Cref{eq:equivalent-oplax-monoidal-functors} is $\Delta_{\gamma_1}$.
    The oplax symmetric monoidal structure map at $(-\nu_1) \boxtimes \nu_1$ of the left composite functor in \Cref{eq:equivalent-oplax-monoidal-functors} is the $A$-restriction of the morphism
	\begin{align}
		 \mdef{c_{\nu_1}}\colon \Sigma_{+}^{\infty}\Bgl{U(1)}\simeq \bS_{\sslash U(1)}
		\iso
		(\bS^{-\nu_1}\otimes\bS^{\nu_1})_{\sslash U(1)}
		\xrightarrow{\oplax}
		\bS^{-\nu_1}_{\sslash U(1)}\otimes\bS^{\nu_1}_{\sslash U(1)}, \qin \Spgl,\label{eq:canditate-diagonal}
	 \end{align}
	where the last arrow is the oplax symmetric monoidal structure. 
     
	Let us denote the map $S^{\nu_1}_{\sslash U(1)}\to R^{bA}\otimes S^2$ adjunct to $t(\gamma_1)$ by $t^{\sharp}$. Since $\Delta_{\gamma_1}\simeq c_{\nu_1,A}$, upon passage to adjuncts along $\Res_A\dashv (-)^{bA}$ the map in \Cref{eq:universal-inverse-thom-class} is equivalent to the composite map
	\begin{align*}
		 \map(S^2\otimes \bS^{-\nu_1}_{\sslash U(1)}, R^{bA}) \too[t^\sharp\cdot]\map(\bS^{-\nu_1}_{\sslash U(1)}\otimes\bS^{\nu_1}_{\sslash U(1)} , R^{bA}) \too[(c_{\nu_1})^*]\map(\Sigma_{+}^{\infty}\Bgl{U(1)}, R^{bA}).
	\end{align*}
	Passing to adjuncts along $(-)_{\sslash U(1)}\dashv (-)_{U(1)}$ we learn that the map in \Cref{eq:universal-inverse-thom-class} is equivalent to the composite map
	\begin{align*}
		\map(S^2\otimes \bS^{-\nu_1}, (R^{bA})_{U(1)})\too[t^{\flat}\cdot ]\map(\bS^{-\nu_1}\otimes \bS^{\nu_1},(R^{bA})_{U(1)})\iso\map(\bS, (R^{bA})_{U(1)}).
	\end{align*} 
	Consequently, multiplication by $t^{\flat}$ is an equivalence on homotopy groups.
	The preimage of the homotopy class of the unit produces an $\RO(U(1))$-graded inverse of $t^{\flat}$. So, $t^{\flat}$ is an $\RO(U(1))$-graded unit and \ref{item:orientation-of-Borel-theory} holds.
	
	Finally we assume \ref{item:orientation-of-Borel-theory} and prove \ref{item:complex-orientation-A-spectrum}. Suppose $t^{\flat}$ is a (unnormalized) complex orientation of $R^{bA}$, then $\Res_A(t^{\flat})$ is a (unnormalized) complex orientation of $(R^{bA})_A$ by \Cref{lem:restricted-orientation}. The counit $(R^{bA})_A\to R$ is a morphism of commutative homotopy ring $A$-spectra that sends $(t^\flat)_A$ to $t$ by the triangle identities. So, $t$ is a complex orientation, as well.
\end{proof}


\subsection{Curval pals with free augmentation ideal}

Having recalled the relevant theory of equivariant and global complex orientations, in this section we describe the category of complex orientable \abglRings as a subcategory of oriented \Spalsb in affine schemes.

\begin{notation}\label{glossary:G100}
We write $\mdef{{\CAlg(\Spglab)^{\Corbl}}}$ for the full subcategory of $\CAlg(\Spglab)$ consisting of \hyperref[defn:complex-orientation-global-ring]{complex orientable} $\bE_{\infty}$-algebras in $\Ab$-global spectra.
\end{notation}

Inspecting the definitions we see that every complex oriented \abglRingb is clearly $\cT$-unipotent: the complex orientation is an $\RO(\bT)$-graded unit which gives an equivalence $R\otimes S^\tau \simeq R\otimes S^2$.

Therefore we obtain a fully faithful functor
\[
	{\CAlg(\Spglab)^{\Corbl}}\subseteq \CAlg(\Spglab)_{\TAff}\isoo(\glGrp_{\aff}^{\ori,\inj})^{\op}, \quad R_{\gl}\mapsto R^{\bullet}.
\]
To identify its image, we use the following two more general results, which hold for any choice of category of stacks $\Stk$ as in \Cref{defn:geometric-context}.

\begin{proposition}\label{prop:when-genuine-global-sections-are-complex-orientable}
	Let $C\in \glGrp(\Stk)^{\ori}$ be an oriented \Spalb in stacks. Then there is a natural equivalence between the space of \hyperref[defn:complex-orientation-global-ring]{unnormalized complex orientations} of the genuine global sections $\Gamma_{\gl}(C)\in \CAlg(\Spglab)$ and the space of equivalences
	\[
	\cO(-e) \too \Sigma^{-2}\unit  \qin \bQ(C(\Z)).
	\]
	The subspace of complex orientations of $\Gamma_{\gl}(C)$ corresponds to the subspace of equivalences $\cO(-e) \simeq  \Sigma^{-2}\unit$ that lift the \hyperref[eq:defn-Bott-map]{Bott map} along $e^*(-)\colon \bQ(C(\Z))\to \bQ(C(0))$.
\end{proposition}
\begin{proof}
	By passing to duals, the space of unnormalized complex orientations of $\Gamma_{\gl}(C)$ is the space of equivalences of $\Gamma_{\bT}(C)$-modules
	\[
		\Gamma_{\bT}(C)\otimes \bS^{-\tau} \too \Gamma_{\bT}(C)\otimes \bS^{-2}.
	\]
	The equivalence \eqref{eq:counit-on-dualizables-global-group} from \Cref{thm:comparing-modules-in-spectra-with-qcoh} identifies this space naturally with the space of equivalences
	\[
		\cO(-e) \too \Sigma^{-2}\unit
	\]
	in $\bQ(C(\Z))$, cf. \Cref{eq:tautological-rep-sphere-in-modules-vs-ideal}. Moreover, an equivalence $\Gamma_{\bT}(C)\otimes \bS^{-\tau} \iso \Gamma_{\bT}(C)\otimes \bS^{-2}$ corresponds to a complex orientation if and only if it restricts to the $2$-fold desuspension of the unit at the trivial group. By the same equivalence \eqref{eq:counit-on-dualizables-global-group}, we might equivalently demand that the corresponding equivalence $\cO(-e) \too \Sigma^{-2}\unit$ lifts the Bott map along $e^*(-)$.
\end{proof}
\begin{corollary}\label{cor:when-global-sections-are-oriented}
		Let $C$ be an oriented global group. Then the \abglRingb $\Gamma_{\gl}(C)$ is \hyperref[defn:complex-orientation-global-ring]{complex orientable} if and only if the $2$-fold suspension of the ideal sheaf $\cO(-e)$ is equivalent to the unit of $\bQ(C(\Z))$. 
\end{corollary}
\begin{proof}
	Because the Bott map is an equivalence, we can renormalize any equivalence $\cO(-e)\simeq \Sigma^{-2}\unit$ so that it is sent to the Bott map by $e^*(-)$. The result follows from the previous \Cref{prop:when-genuine-global-sections-are-complex-orientable}.
\end{proof}
\begin{definition}\label{glossary:G101}
	Let $\mdef{\mglGrp^{\ori,\mathrm{frinj}}_{\aff}}\subset \glGrp^{\ori}_{\aff}$ denote the subcategory of oriented \Spalsb with values in affine schemes for which $\Sigma^2\cO(-e)$ is equivalent to the unit of $\bQ(C(\Z))$; morphisms are required to be \monic.
\end{definition}
We simply restrict the equivalence of categories from \Cref{thm:unipotent-global-groups} to the full subcategory corresponding to complex orientable \abglRings.
\begin{corollary}\label{cor:global-section-equivalences-orientable}
	The \hyperref[eq:genuine-global-section-functor]{genuine global sections} functor $$\Gamma_{\gl}(-)\colon (\glGrp^{\ori,\inj}_{\aff})^{\op}\to \CAlg(\Spglab)$$ and the genuine fixed points functor
	$$(-)^{\bullet}\colon \CAlg(\Spglab)_{\TAff}\to (\glGrp^{\ori,\inj}_{\aff})^{\op}\subset \Fun(\Glori^{\op},\CAlg(\Sp))$$
	sending $R_{\gl}$ to the diagram $ (\Bgl{T}\mapsto R^{\Bgl{T}})$ restrict to mutually inverse equivalences
	\[
	\Gamma_{\gl}(-)\colon \; (\glGrp^{\ori,\mathrm{frinj}}_{\aff})^{\op} \xleftrightarrow{\;\; \simeq \;\;} {\CAlg(\Spglab)^{\Corbl}}\noloc (-)^{\bullet}
	\]
	of categories. 
\end{corollary}
\begin{proof}
	By \Cref{exmp:unipotent-global-spectra} and \Cref{cor:when-global-sections-are-oriented} the functors restrict to the respective subcategories. By \Cref{thm:unipotent-global-groups} these functors are mutually inverse.
\end{proof}
\subsection{Global group laws}\label{sec:GGLs}
Global group laws on classical rings were introduced by Hausmann in his computation of the equivariant complex bordism ring \cite{Haus_GGL}. To begin with we extend the definition to arbitrary $\bE_{\infty}$-rings. As the main result of this section we establish an equivalence between the category of oriented global group laws and the category of complex-oriented \abglRings.

\begin{notation}
For any $R\in \CAlg(\Sp)$, we write $\CAlg_R\coloneqq \CAlg(\Mod_R(\Sp))$ for the category of $\bE_{\infty}$-$R$-algebras.
\end{notation}

Recall that a $1$-dimensional formal group law is a $1$-dimensional formal group together with a generator of the augmentation ideal. Similarly, we define a global group law to be a \Spalb in affine schemes together with a generator of the augmentation ideal. Note that a \preAbObjb in affine schemes is equivalently encoded by a functor $R(-)\colon \LatZ\to \CAlg$.

\begin{definition}\label{defn:global group law}
	A \tdef{global group law} $(R(-),t(\tau))$ is a \hyperref[defn:preAb-object]{\preAbObj} $R(-)\colon \LatZ\to \CAlg$ in affine schemes together with an equivalence
	$$ t(\tau)\colon \Sigma^{-2}R(\Z) \isoo \cO(-e)$$
	of $R(\Z)$-modules.
\end{definition}

In the study of equivariant complex-oriented cohomology theories, the Euler classes associated to characters play a fundamental role, for instance in computations of geometric fixed points; see \citeSec{5.7}{Haus_GGL}. This notion admits the following analogue for global group laws:

\begin{notation}\label{notation:euler-class}
	Let $R(-)\colon \LatZ\to \CAlg$ be a functor and 
	$$ t(\tau)\colon \Sigma^{-2}R(\Z) \too \mdef{\cO(-e)}:=\fib(R(\Z)\to R(0))$$
	be an $R(\Z)$-module map. For any split injection $V\colon \Z\to T$ in $\LatZ$ we write $\mdef{t(V)}$
	for the composite map 
	\[
\Sigma^{-2}R(T)\too[R(T)\otimes_{R(\Z)} t(\tau)] R(T)\otimes_{R(\Z)}\cO(-e)\too \fib\left(R(T)\to R(T/\Z)\right)
	\] 	
	of $R(T)$-modules.
	We define the \tdef{Euler class} $\mdef{e_V}\in \pi_{-2}R(T)$ as the homotopy class of the composite
	\[
	\Sigma^{-2}\bS\too[\text{unit}]\Sigma^{-2}R(T)\too[t(V)] \fib\left(R(T)\to R(T/\Z)\right)\too R(T),
	\]
	so that $e_V=(R(\Z)\to R(T))_*e_{\tau}$ for $\tau:=\id\colon \Z\to \Z$. 
\end{notation}
The following characterization of global group laws mimics Hausmann's original definition \citeDef{~5.1}{Haus_GGL}.
\begin{lemma}\label{lem:global-group-vs-law}
	Let $R(-)\colon \LatZ \to \CAlg$ be a functor together with a morphism
	$$ t(\tau)\colon  \Sigma^{-2}R(\Z) \too \cO(-e)$$
	of $R(\Z)$-modules.
	Then $(R(-),t(\tau))$ defines a global group law if and only if for any split injection $V\colon \Z \to T$ in $\LatZ$ the sequence
	\[
	\Sigma^{-2}R(T)\too[e_V\cdot(-)]  R(T)\too R(T/\Z)
	\]
	is exact with respect to the nullhomotopy specified in the
    construction of $e_V$. In other words, $t(V)\colon \Sigma^{-2}R(T)\to \fib\left(R(T)\to R(T/\Z)\right)$ is an equivalence.
\end{lemma}

\begin{remark}
The careful reader will note that translating between our definitions and those of Hausmann requires applying the Pontryagin duality equivalence $\Tori^{\op}\simeq \LatZ$.
\end{remark}

\begin{proof}
	The map $t(\tau)\colon \Sigma^{-2} R(\Z)\to \cO(-e)$ is an isomorphism by definition for a global group law and by taking $V=\id_{\Z}$ under the exactness hypothesis. It remains to compare exactness for all $V$ with the condition that $R(-)$ be a \preAbObj. So let $V\colon \Z\to T$ be a split injection in $\LatZ$. We obtain a morphism of horizontal sequences in spectra
	\[\begin{tikzcd}[cramped]
		{R(T)\otimes_{R(\Z)}\Sigma^{-2} R(\Z)} &&& {R(T)\otimes_{R(\Z)}R(\Z)} && {R(T)\otimes_{R(\Z)} R(0)} \\
		{\Sigma^{-2}R(T)} &&& {R(T)} && {R(T/\Z)}
		\arrow[from=1-1, to=1-4]
		\arrow["\simeq", from=1-1, to=2-1]
		\arrow[from=1-4, to=1-6]
		\arrow["\simeq", from=1-4, to=2-4]
		\arrow[from=1-6, to=2-6]
		\arrow["{e_V\cdot(-)}", from=2-1, to=2-4]
		\arrow[from=2-4, to=2-6]
	\end{tikzcd}\]
	compatible with the respective nullhomotopies. The top horizontal sequence is a fiber sequence and the left and middle vertical arrows are equivalences. So, the lower sequence is a fiber sequence for all split injections $V$ if and only if the right vertical arrow is an equivalence for all split injections $V$. However this is equivalent to $R(-)$ being a \preAbObjb by the definition thereof and \Cref{lem:split-injective-pullback}. This proves the lemma.
\end{proof}

In particular we may observe that our definition of global group laws is precisely a lift of Hausmann's original definition through the functor 
\[\pi_*\colon \Fun(\LatZ,\CAlg(\Sp)) \to\Fun(\LatZ,\CAlg(\mathrm{grAb}))
\] taking homotopy groups.

\begin{corollary}\label{cor:global-group-law-homotopy-groups}
	A pair consisting of a functor $R(-)\colon \LatZ \to \CAlg$ and a morphism
	$$ t(\tau)\colon \Sigma^{-2}R(\Z) \too \cO(-e)$$
	of $R(\Z)$-modules is a global group law in the sense of \Cref{defn:global group law} if and only if $(\pi_*R(-), e_{\tau})$ is a graded global group law in the sense of Hausmann \citeDef{~5.5}{Haus_GGL}.
\end{corollary}
\begin{proof}
	By Hausmann's definition, the pair $(\pi_*R(-), e_{\tau})$ is a global group law if and only if for every split injection $V\colon \Z\to T$ in $\LatZ$ the sequence
	\[
	\pi_{*+2}R(T)\too[\cdot e_V]  \pi_*R(T)\too \pi_*R(T/\Z)
	\]
	is short exact. The result follows from \Cref{lem:global-group-vs-law} because $R(T)\to R(T/\Z)$ admits a section. 
\end{proof}
\subsubsection{The category of global group laws}

We now define the category of global group laws. As we will see, it comes equipped with a forgetful functor to the opposite category of \Spalsb in affine schemes and monic morphisms.

\begin{construction}\label{constr:category-of-global-group-laws}
	Let $\Z[t(\tau)]\in \Fun(\LatZ, \CAlg)$ be the object corepresenting the functor
	\[
	\Fun(\LatZ, \CAlg)\to \Spc, \quad R(-)\mapsto \Map_{\Sp}\left(\Sigma^{-2}\bS,\fib\left(R(\Z)\to R(0)\right)\right).
	\]
	We define the \tdef{category of global group laws} as the full subcategory 
	\[
	\mdef{\GGL} \hookrightarrow \Fun(\LatZ, \CAlg)_{\Z[t(\tau)]/}
	\]
	of the slice category under $\Z[t(\tau)]$ spanned by global group laws. 
\end{construction}

The following interesting observation allows us to consider various universal constructions in global group laws.

\begin{proposition}\label{prop:global-group-laws-is-presentable}
	The inclusion of the category $\GGL$ of global group laws into the slice category of functors $\LatZ\to \CAlg$ under $\Z[t(\tau)]$ admits a left adjoint. In particular, the category $\GGL$ is presentable.
\end{proposition}
\begin{proof}
	Let $\Z \xrightarrow{V} T$ be a split injection in $\LatZ$ and $n\in \Z$. 
    For any $R\in \Fun(\LatZ, \CAlg)_{\Z[t(\tau)]/}$ the $R(T)$-module map $t(V)$ from \Cref{notation:euler-class} induces a natural map of \spaces
	\begin{align}\label{eq:corepresenting-tV}
	\Map_{\Sp}(\bS^{-n}, \Sigma^{-2}R(T)) \too[t(V)] \Map_{\Sp}\left(\bS^{-n},\fib\left(R(T)\to R(T/\Z)\right)\right).
	\end{align}
    Let $f_{V,T}^{n}$ be the preimage in $\Fun(\LatZ,\CAlg)_{\Z[t(\tau)]/}$ of the natural transformation in \Cref{eq:corepresenting-tV} under the coYoneda embedding
    \[
        (\Fun(\LatZ,\CAlg)_{\Z[t(\tau)]/})^{\op} \intoo \Fun(\,\Fun(\LatZ,\CAlg)_{\Z[t(\tau)]/}, \Spc), \; R\mapsto \Map(R,-)
    \]
    The preimage exists, because the source and target of \Cref{eq:corepresenting-tV} define corepresentable functors in $R$.
	By \Cref{lem:global-group-vs-law} the category of global group laws consists precisely of the local objects with respect to the set of morphisms 
	\[
	\{f_{V,T}^{n}\colon \Z\to T\, \text{split injective}, n \in \Z \}.
	\]
	The result follows from \citeProp{5.5.4.15}{HTT}.
\end{proof}

We also give a $\Glori$-indexed variant of the previous category, which will become relevant for our discussion of preorientations.

\begin{remark}\label{rem:cat-of-preor-glo-GGL}
	In \Cref{constr:category-of-global-group-laws} we could change the domain of our functors to $\Glori^{\op}$ instead. In particular, we let $\Bgl{\bT}[t(\tau)]\colon \Glori^{\op} \to \CAlg$ denote the functor that co-represents $R(-)\mapsto \Map_{\Sp}\left(\Sigma^{-2}\bS,\fib\left(R(\Bgl{\bT})\to R(\Bgl{1})\right)\right)$. Moreover, we denote by
	\begin{align}\label{defn:cat-of-glo-GGL}
		\mdef{\Fun^{\GGL}(\Glori^{\op},\CAlg)_{\Bgl{\bT}[t(\tau)]/}} \; \subseteq \; \Fun(\Glori^{\op}, \CAlg)_{\Bgl{\bT}[t(\tau)]/} 
	\end{align}
	the full subcategory spanned by those functors $\Glori^{\op}\to \CAlg$ that restrict along shifted Pontryagin duality $\Bgl{\PDual{(-)}}\colon \LatZ \to \Glori^{\op}$ to a global group law. The same argument as in the proof of \Cref{prop:global-group-laws-is-presentable} shows that the above full subcategory inclusion admits a left adjoint.
\end{remark}
\subsubsection{Preorientation of global group laws}
Our definition of preorientation for \preAbObjsb in affine schemes carries over to global group laws.
\begin{definition}\label{def:preorientation-of-global-group-law}
	Let $C=(R(-), t(\tau))$ be a global group law. A \tdef{preorientation} of $C$ is a natural transformation 
	\begin{align*}
		\sigma_C\colon R(-) \Rightarrow R(0)^{\Bclas{\PDual{(-)}}}\qquad \text{ of functors }\;\LatZ\to \CAlg_{R(0)}. 
	\end{align*}
	Analogously to \Cref{defn:category-of-preoriented-preAb-objects} we can construct a category $\mdef{\GGL^{\preor}}$ over $\GGL$ whose: 
	\begin{itemize}
		\item objects are given by a pair of a global group law together with a preorientation.
		\item morphisms consist of a morphism of the underlying global group laws together with a homotopy making the square consisting of preorientations commute.
	\end{itemize}
\end{definition}

\begin{proposition}\label{prop:preorientation-of-global-group-laws-is-lift-to-Glo}
	Precomposition by $\Bgl{(-)}\colon \Tori \to \Glori$ induces an equivalence of categories
	\[
	\Fun^{\GGL}(\Glori^{\op},\CAlg)_{\Bgl{\bT}[t(\tau)]/}\isoo \GGL^{\preor},
	\]
	over $\GGL$, where the category $\Fun^{\GGL}(\Glori^{\op},\CAlg)_{\Bgl{\bT}[t(\tau)]/}$ is presentable by \Cref{rem:cat-of-preor-glo-GGL}. 
\end{proposition}
\begin{proof}
	We start with the equivalence in \Cref{thm:preorientation-of-preAbObj-is-lift-to-Glo} applied to $\cD=\CAlg^{\op}$. Then we pass to the slice categories over $\Spec(\Bgl{\bT}[t(\tau)])$ and restrict to the full subcategories of global group laws.
\end{proof}
\subsubsection{Orientation vs. complex-orientations of the base}

We think that it is worthwhile to do the following discussion for \preAbObjb in a general category of stacks in the sense of \Cref{defn:geometric-context}. Following \citeProp{4.3.23}{ell2} we relate the orientation of a \preAbObjb to the complex orientability of the base. Afterwards, we specialize to global group laws.

\begin{convention}\label{conv:tautological-bundle}
    We write $e\colon\pt\to\Bclas{\bT}$ for the identity section of the abelian group object $\Bclas{\bT}$ in $\Spc$. Let
    \[
        \gamma\colon S^2=\Sigma S^1\longrightarrow\Bclas{\bT}
    \]
    be the map adjoint to the canonical equivalence $S^1=\bT\simeq\Omega\Bclas{\bT}$ under the suspension--loop adjunction $\Sigma\dashv\Omega$ in $\Spc_*$. Its underlying map classifies the \tdef{tautological bundle} on $S^2\cong\C\bP^1$.
\end{convention} 

\begin{proposition}\label{prop:complex-orientation-via-bott-map}
	Let $C$ be a \hyperref[defn:semi-separated]{semi-separated} \hyperref[defn:preAb-object]{\preAbObj} in stacks. Let $\mathrm{unit}\colon \unit \to e_*\unit$ denote the unit map in $\bQ(C(\Z))$ and $p\colon C(\Z)\to C(0)$ the structure map. Then, naturally in \hyperref[defn:preorientation-of-pre-Ab-Object]{preorientations} $\sigma\colon \Bclas{\bT}\otimes C(0)\to C$ of $C$, the following square
	\[\begin{tikzcd}[cramped]
		{p_*\cO(-e)} && {C_{\red}(\Bclas{\bT},\unit)} \\
		{p_*(\cO(-e)\otimes e_*\unit)} \\
		{\omega_C} && {C_{\red}(S^2,\unit)}
		\arrow["{\sigma(\Z)}", from=1-1, to=1-3]
		\arrow["{p_*(\cO(-e)\otimes\mathrm{unit})}"', from=1-1, to=2-1]
		\arrow["{\gamma^*}", from=1-3, to=3-3]
		\arrow["\simeq"', from=2-1, to=3-1]
		\arrow["{\beta_{\sigma}}", from=3-1, to=3-3]
	\end{tikzcd}\]
	commutes in $\bQ(C(0))$. Here $C_{\red}(-,\unit)\colon \Spc_{*}^{\op}\to \bQ(C(0))$ denotes the canonical cotensoring by pointed \spaces. 
\end{proposition}

\begin{proof}
    By \Cref{prop:pushing-pre-Ab-object-to-2-rings}, we may assume $\Stk=\oAff$. 
	Let us abbreviate the base by $\cS\coloneqq C(0)$ and write $\unit \in \bQ(\cS)$ for the monoidal unit.
	By \Cref{conv:tautological-bundle}, $\gamma$ is the composite
    \[
        S^2 \simeq \pt\amalg_{S^1}\pt
        \isoo \pt\amalg_{\pt\times_{\Bclas{\bT}}\pt}\pt
        \too[e\amalg_{\pi}e] \Bclas{\bT},
    \]
    where the last map is the counit of $\Sigma\dashv\Omega$ at $\Bclas{\bT}$. 
	Here and in the following we will write $\pi$ for the composite map from the upper left to the bottom right corner of a pullback square.

	Because the preorientation preserves the idenitity section, we obtain the right commutative square in the following diagram: 
   
    \begin{equation}\label{eq:complex-orientation-via-bott-pushouts}
    \begin{tikzcd}[cramped]
        &&& {\cS\amalg_{\cS\times_{C(\Z)}\cS}\cS} &&& {C(\Z)} \\
        {\cS\otimes S^2} & {\cS\amalg_{\cS\otimes S^1}\cS} && {\cS\amalg_{\cS\times_{\cS\otimes\Bclas{\bT}}\cS}\cS} &&& {\cS\otimes \Bclas{\bT}}
        \arrow["{e\amalg_{\pi}e}", from=1-4, to=1-7]
        \arrow["\simeq", from=2-1, to=2-2]
        \arrow[dashed, from=2-2, to=1-4]
        \arrow[from=2-2, to=2-4]
        \arrow["{\cS\amalg_{\cS\times_{\sigma(\Z)}\cS}\cS}"', from=2-4, to=1-4]
        \arrow["{(\cS\otimes e)\amalg_{\pi}(\cS\otimes e)}"', from=2-4, to=2-7]
        \arrow["{\sigma(\Z)}"', from=2-7, to=1-7]
    \end{tikzcd}
    \end{equation}
    The bottom composite is $\cS\otimes\gamma$. The dashed arrow is $\cS\amalg_{j_\sigma}\cS$ by the definition of $j_\sigma$ in \eqref{eq:constr-j-sigma}.
    Applying the \tdef{relative global sections} functor
    \[
        (\oAff_{/\cS})^{\op}\longrightarrow\CAlg(\bQ(\cS)),
        \qquad (q\colon\cX\to\cS)\longmapsto q_*\unit_{\cX},
    \]
    to the outer commutative square in \eqref{eq:complex-orientation-via-bott-pushouts} gives
    \begin{equation}\label{eq:complex-orientation-via-bott-augmentations}
    \begin{tikzcd}[cramped]
        {\unit\times_{e^*e_*\unit}\unit} && {p_*\unit_{C(\Z)}} \\
        {\unit\times_{\unit^{S^1}}\unit} \\
        {\unit^{S^2}} && {\unit^{\Bclas{\bT}}}
        \arrow["{\unit\times_{\tj_{\sigma}}\unit}", from=1-1, to=2-1]
        \arrow[from=1-3, to=1-1]
        \arrow["{\sigma(\Z)^*}"', from=1-3, to=3-3]
        \arrow["\simeq", from=2-1, to=3-1]
        \arrow["{\gamma^*}"', from=3-3, to=3-1]
    \end{tikzcd}
    \end{equation}
    Since $e\colon\cS\to C(\Z)$ is affine, affine base change identifies the relative global sections of $\cS\times_{C(\Z)}\cS$ with $e^*e_*\unit$. 
	Under this identification, pullback along $j_\sigma$ is $\tj_\sigma$ by \eqref{eq:defn-j-sigma-beck-chevalley}.

    The above commutative square \eqref{eq:complex-orientation-via-bott-pushouts} in $\oAff$ is pointed over $\cS$. 
	In each pushout we take the inclusion of the second copy of $\cS$. 
	The maps between the pushouts preserve these sections, 
	and the two horizontal maps carry them to $\cS\otimes e$ and $e\colon\cS\to C(\Z)$, respectively. 
	Restriction along the sections therefore defines a natural transformation from \eqref{eq:complex-orientation-via-bott-augmentations} 
	to the constant square at $\unit$. 
	On the two pullbacks the augmentation is projection to the second factor. 
	On $p_*\unit_{C(\Z)}$ it is $p_*(\unit_{C(\Z)} \to e_*\unit)$. On $\unit^{\Bclas{\bT}}$ it is evaluation at $e\colon\pt\to\Bclas{\bT}$, 
	and on $\unit^{S^2}$ it is evaluation at the basepoint of $S^2$.

    To get the square in the statement we want to take the fibers of these augmentations in $\bQ(\cS)$. 
	At $p_*\unit_{C(\Z)}$ the fiber is $p_*\cO(-e)$. At the upper-left corner, we get the dualizing line
    \[
        \fib\!\left(
            \unit\times_{e^*e_*\unit}\unit
            \xrightarrow{\mathrm{pr}_2}\unit
        \right)
        \simeq \fib\!\left(\unit\to e^*e_*\unit\right)
        \simeq e^*\cO(-e)=\omega_C.
    \]
   Similarly, the fiber of the second projection from $\unit\times_{\unit^{S^1}}\unit$ is $C_{\red}(S^{2},\unit)=\fib(\unit\to\unit^{S^1})$. 
   The map between these two fibers is induced by $\tj_\sigma$, so it is $\beta_\sigma$ by \Cref{def:aug_and_bott}. 
    Taking fibers of the basepoint evaluations gives the reduced cochains, with maps induced by $\sigma(\Z)$ and $\gamma$.

    It remains to identify the map on fibers of the top horizontal arrow in \eqref{eq:complex-orientation-via-bott-augmentations}. 
	By affine base change for the pullback of $e\colon\cS\to C(\Z)$ along itself, this arrow is the map into the pullback induced by
    \begin{equation}\label{eq:complex-orientation-via-bott-restriction}
    \begin{tikzcd}[cramped]
        p_*\unit_{C(\Z)} \ar[r] \ar[d] &
        e^*\unit_{C(\Z)} \ar[d] \\
        p_*e_*\unit \ar[r] &
        e^*e_*\unit.
    \end{tikzcd}
    \end{equation}
    The horizontal arrows in \eqref{eq:complex-orientation-via-bott-restriction} are the components of the natural transformation\footnote{$p_*$ applied to the adjunction unit $\id\Rightarrow e_*e^*$.} $p_*\Rightarrow e^*$ 
	at the source and target of $\unit_{C(\Z)}\to e_*\unit$. 
	Passing to vertical fibers therefore gives the component of this natural transformation at $\cO(-e)$. 
	By the projection formula for $e$, this is the composite
    \[
        p_*\cO(-e)
        \too[p_*(\cO(-e)\otimes\mathrm{unit})]
        p_*(\cO(-e)\otimes e_*\unit)
        \simeq e^*\cO(-e)=\omega_C.
    \]
    Thus the square obtained by taking augmentation fibers in \eqref{eq:complex-orientation-via-bott-augmentations} is the square in the statement. The construction is natural in $\sigma$.
\end{proof}

\begin{remark}\label{rem:complex-orientability-of-the-base}
The diagram in the proposition appears in \citeProp{4.3.23}{ell2}, where it is used to deduce that any $R\in \CAlg$ such that there exists an oriented formal group over $\Spec(R)$ is necessarily complex oriented. To see the connection, we suppose $C$ is an \preAbObj in $\Stk_{\tau}$ and that $\sigma$ is an orientation. Then $\beta_\sigma$ is an equivalence, so the diagram shows that $C(0)$ is locally complex-orientable whenever the left vertical map is locally surjective on $\pi_{-2}$. This hypothesis holds, for example, if $C(\Z)$ is affine over $C(0)$ and the identity section is a Cartier divisor. For an oriented \preAbcurve, local complex orientability of the base also follows by passing to the formal completion at the identity \Cref{cor:orientation-in-terms-of-completion-preAbcurve}. If $C$ is a general oriented \Spal, then $C(0)$ does not have to be locally complex-orientable. An example is the \preAbObj in affine schemes associated to $\KO_{\gl}$, because $\KO$ admits no complex orientable étale extension (étale in the Lurie sense).
\end{remark}

\subsubsection{Orientation of global group laws}
Let $C=(R(-), t(\tau))$ be a global group law. Let $\sigma_C\colon R(-)\Rightarrow R(0)^{\Bclas{\PDual{(-)}}}$ be a preorientation. By \Cref{lem:orientation-in-AG-context} the preoriented global group $(R(-),t(\tau))$ with values in affine schemes is  \hyperref[defn:orientation-of-pre-Ab-Obj]{oriented} if and only if the \hyperref[eq:defn-Bott-map]{Bott map}
\[
\beta_C\colon R(0)\otimes_{R(\Z)} \cO(-e) \too \Sigma^{-2}R(0)
\]
is an equivalence. 
To analyze orientability we consider the commutative square of $R(0)$-modules that we constructed in \Cref{prop:complex-orientation-via-bott-map}:
\begin{equation}\label{diag:complex-orientation-of-global-group-law}\begin{tikzcd}[cramped]
		{\Sigma^{-2}R(\Z)} &&& {\cO(-e)} && {R(0)^{\Sigma^{\infty}\!\Bclas{\bT}}} \\
		{\Sigma^{-2}R(0)} &&& {R(0)\otimes_{R(\Z)}\cO(-e)} && {\Sigma^{-2}R(0)}
		\arrow["{t(\tau)}", from=1-1, to=1-4]
		\arrow[from=1-1, to=2-1]
		\arrow["{\sigma(\Z)}", from=1-4, to=1-6]
		\arrow[from=1-4, to=2-4]
		\arrow["{\gamma^*}"', from=1-6, to=2-6]
		\arrow["{R(0)\otimes_{R(\Z)}t(\tau)}", from=2-1, to=2-4]
		\arrow["{\beta_C}", from=2-4, to=2-6]
\end{tikzcd}\end{equation}
Note that the left square consists of horizontal equivalences. 
\begin{definition}\label{glossary:G106}
	Let $(C,\sigma_C)$ be a preoriented global group law, with $C=(R(-),t(\tau))$. Consider the composite $R(0)$-module map
	\begin{align}
		\Sigma^{-2}R(0) \too[R(0)\otimes_{R(\Z)}t(\tau)] R(0)\otimes_{R(\Z)} \cO(-e) \too[\beta_C] \Sigma^{-2}R(0).
	\end{align}
	Its $2$-fold suspension is an endomorphism of the free rank-one $R(0)$-module. Under the natural equivalence
	\[
		\Map_{\Mod_{R(0)}(\Sp)}(R(0),R(0))\simeq \Omega^{\infty}R(0),
	\]
	it determines a natural point, called the \tdef{Bott point},
	\[
		\mdef{\widetilde{u}_C}\in\Omega^{\infty}R(0).
	\]
	The \tdef{Bott element} $\mdef{u_C}\in\pi_0R(0)$ is the connected component represented by $\widetilde{u}_C$.
\end{definition}
The following characterization of orientation follows directly from the commutativity of the diagram (\ref{diag:complex-orientation-of-global-group-law}) and \Cref{lem:orientation-in-AG-context}. 
\begin{corollary}\label{cor:orientation-of-global-group-law}
	Let $C=(R(-), t(\tau))$ be a global group law and $\sigma$ a preorientation of $C$.
	\begin{itemize}
		\item \emph{Unnormalized Case:} The following are equivalent:
		\begin{itemize}
			\item The Bott element $u_C\in \pi_0 R(0)$ is invertible.
			\item The composite 
			\[
			\Sigma^{-2}\bS\too[\mathrm{unit}]\Sigma^{-2}R(\Z)\too[t(\tau)]\cO(-e) \too[\sigma(\Z)]R(0)^{\Sigma^{\infty}\!\Bclas{\bT}}
			\]
			defines an unnormalized complex orientation of $R(0)$.
			\item The underlying \preAbObjb of $C$ defines an \emph{oriented} \Spalb and $t(\tau)$ corresponds to an unnormalized complex orientation of the \abglRingb $\Gamma_{\gl}(C)$ under the bijection in \Cref{prop:when-genuine-global-sections-are-complex-orientable}.
		\end{itemize}
		\item\emph{Normalized Case:} The following are equivalent:
		\begin{itemize}
			\item The Bott element $u_C$ is equal to $1\in \pi_0 R(0)$.
			\item The composite 
			\[
			\Sigma^{-2}\bS\too[\mathrm{unit}]\Sigma^{-2}R(\Z)\too[t(\tau)]\cO(-e) \too[\sigma(\Z)]R(0)^{\Sigma^{\infty}\!\Bclas{\bT}}
			\]
			defines a complex orientation of $R(0)$.
			\item The underlying \preAbObjb of $C$ defines an \emph{oriented} \Spalb and $t(\tau)$ corresponds to a complex orientation of the \abglRingb $\Gamma_{\gl}(C)$ under the bijection in \Cref{prop:when-genuine-global-sections-are-complex-orientable}.
			\item The base change $t(\epsilon):=R(0)\otimes_{R(\Z)} t(\tau)$ is an inverse of the Bott map.
		\end{itemize}   
	\end{itemize}
\end{corollary}
We use the unnormalized variant of the previous \Cref{cor:orientation-of-global-group-law} as our definition.
\begin{definition}\label{glossary:G107}
	We say that a preoriented global group law is \tdef{oriented} if its Bott element is invertible.
	We denote by $\mdef{\GGL^{\ori}}\subseteq \GGL^{\preor}$ the full subcategory spanned by oriented global group laws. 
\end{definition}

We note that any preoriented global group law admits an initial map to an oriented global group law. Indeed, the associated oriented global group law is obtained by base-changing along the localization at the Bott element:

\begin{proposition}\label{prop:orienting-pre-oriented-global-group-laws}
	Let $C=(R(-),t(\tau))$ be a preoriented global group law. Then $R(0)[u_C^{-1}]$ is initial in the category of $R(0)$-algebras $S$ for which the base change $(S\otimes_{R(0)} R(-), t(\tau))$ is an oriented global group law.
	
	The inclusion  $\GGL^{\ori}\subseteq \GGL^{\preor}$ admits a left adjoint with unit given by the base change map
	\[
	(R(-), t(\tau)) \too ( R(0)[u_C^{-1}]\otimes_{R(0)} R(-), t(\tau)).
	\]
	Applying this procedure to the initial preoriented global group law $\mdef{L^{\preor}}$ yields the initial oriented global group law $\mdef{L^{\ori}}$.
	The forgetful map $\GGL^{\preor}_{L^{\ori}/}\to \GGL^{\preor}$ factors through an equivalence $$\GGL^{\preor}_{L^{\ori}/}\simeq \GGL^{\ori}.$$
\end{proposition}
\begin{proof}
	The first statement and the adjunction follow from the universal property of localization. Because a left adjoint functor preserves initial objects, $L^{\ori}$ is the initial oriented global group law. The last statement follows because for a map of preoriented global group laws with oriented source, the target is oriented, as well.
\end{proof}
\subsubsection{Classification of complex-oriented \abglRings}
We finish this subsection by showing that a complex-oriented \abglRingsb is completely classified by its underlying oriented global group law, obtained by recording the toral fixed points.  
We begin by defining the category of complex-oriented \abglRings.
\begin{definition}\label{glossary:G109}
	We write $\mdef{\CAlg(\Spglab)^{\unCori}}$ for the category of pairs $(R_{\gl},t)$ of an \abglRingb $R_{\gl}$ together with an $\RO(\bT)$-graded unit $t\in R_{\bT}^{2}(S^{\tau})$. More formally, we may define it as the evident full subcategory of the slice category of $\CAlg(\Spglab)$ under the free $\bE_{\infty}$-algebra on $(\bS^{\tau-2})_{\sslash \bT} \in \Spglab$.
\end{definition}

Next, we construct a comparison functor between the category of oriented global group laws and the category of complex-oriented \abglRings.

\begin{construction}\label{glossary:G110}
	Let us write $\mdef{L_{\ori,\gl}}\in \CAlg(\Spglab)$ for the genuine global sections of the initial oriented global group law, which exists since $\GGL^{\ori}$ is presentable. By \Cref{cor:orientation-of-global-group-law}, $L_{\ori,\gl}$
	inherits a preferred unnormalized complex orientation $\mdef{t(\tau)_{\univ}}\in L_{\ori,\bT}^2(S^{\tau})$.
	The composite functor 
	\begin{align*}
		\GGL^{\ori}\too[\fgt] (\glGrp_{\aff}^{\ori,\mathrm{frinj}})^{\op} \xrightarrow[\simeq]{\Gamma_{\gl}(-)} {\CAlg(\Spglab)^{\Corbl}}
	\end{align*}
	from \Cref{cor:global-section-equivalences-orientable} factors uniquely through an initial-object-preserving morphism
	\begin{align*}
		\GGL^{\ori} \too \CAlg(\Spglab)_{L_{\ori,\gl}/}.
	\end{align*}
	The forgetful functor 
	\[
	\CAlg(\Spglab)_{L_{\ori,\gl}/} \too \CAlg(\Spglab)
	\]
	lifts to a unique functor $\CAlg(\Spglab)_{L_{\ori,\gl}/}\too \CAlg(\Spglab)^{\unCori}$ compatible with the unnormalized complex orientation of $L_{\ori,\gl}$. We denote the composite functor by
	\begin{align}\label{eq:global-realization-of-complex-oriented-global-group-laws}
		\mdef{(-)_{\gl}}\colon \GGL^{\ori} \too \CAlg(\Spglab)^{\unCori}. 
	\end{align}
\end{construction}
We arrive at our classification theorem:
\begin{theorem}\label{thm:oriented-global-group-laws-is-complex-oriented-Ab-global-rings}
	The functor \hyperref[eq:global-realization-of-complex-oriented-global-group-laws]{$(-)_{\gl}$}$\colon \GGL^{\ori}\too \CAlg(\Spglab)^{\unCori}$ is an equivalence of categories and the composite functor
	\[
	 \CAlg(\Spglab)^{\unCori}\too[(-)_{\gl}^{-1}] \GGL^{\ori}\too[\fgt] \Fun(\Glori^{\op}, \CAlg) 
	\]
	is given by the genuine fixed point functors $R_{\gl}\mapsto (\Bgl{T}\mapsto R^{\Bgl{T}})$.
\end{theorem}
\begin{proof}
	By definition, the functor
    \[
        \GGL^{\ori}\longrightarrow
    (\glGrp_{\aff}^{\ori,\mathrm{frinj}})^{\op}
    \]
    forgets the second part of the pair \(C=(R(-),t(\tau))\), where
    \[
        R(-)\in(\glGrp_{\aff}^{\ori,\mathrm{frinj}})^{\op}
    \qquad \text{and} \qquad 
    t(\tau)\colon \Sigma^{-2}R(\mathbb Z)\xrightarrow{\simeq}\cO(-e)
    \]
    is an equivalence of \(R(\mathbb Z)\)-modules. Similarly, the functor
    \[
    \CAlg(\Spglab)^{\unCori}\longrightarrow
    {\CAlg(\Spglab)^{\Corbl}}
    \]
    forgets the equivalence in a pair \((R_{\gl},t)\), consisting of an object
    \[
    R_{\gl}\in{\CAlg(\Spglab)^{\Corbl}} \quad \text{
    and an equivalence} \quad t\colon S^{\tau}\otimes R_{\bT}
       \xrightarrow{\simeq}
       S^2\otimes R_{\bT}
    \]
    of $R_{\bT}$-modules.
    By \Cref{cor:global-section-equivalences-orientable}, the global-sections functor induces an equivalence
    \[
        (\glGrp_{\aff}^{\ori,\mathrm{frinj}})^{\op}\xrightarrow[\simeq]{\Gamma_{\gl}(-)}{\CAlg(\Spglab)^{\Corbl}}
    \]
    between the categories underlying these two categories of pairs. It therefore remains only to verify that this equivalence identifies the additional orientation data.

    For every $C=(R(-),t(\tau))\in\GGL^{\ori}$, the \abglRingb $\Gamma_{\gl}(C)$ is \hyperref[defn:T-uni-potent-global-ring]{\TAffine}. Consequently, the natural map
    \[
        \Mod_{\Gamma_{\bT}(C)}(\Sp_{\bT})\simeq
    \Mod_{R(\mathbb Z)}(\Sp)
    \]
    is an equivalence, and it follows from \Cref{prop:when-genuine-global-sections-are-complex-orientable} that the \spacesb of additional orientation data are naturally identified.
\end{proof}

\begin{remark}
The previous results imply in particular that the functor
\[
\CAlg(\Spglab)_{L_{\ori,\gl}/}\too \CAlg(\Spglab)^{\unCori}
\]
is an equivalence.
\end{remark}

\subsection{Computing the initial oriented global group law}\label{subsec:computing-the-initial-oriented-global-group-law}
We fix a compact abelian Lie group $A$. The goal is to compute the $A$-restriction $L_{\ori, A}$ of the initial unnormalized complex-oriented \abglRing. Note that by \Cref{thm:oriented-global-group-laws-is-complex-oriented-Ab-global-rings} the fixed points $(L_{\ori,T})^{T}\simeq L^{\ori}(\Bgl{T})$ compute the values of $L^{\ori}$ naturally in $\Bgl{T}\in \Glori^{\op}$.
\begin{definition}\label{glossary:G109b}
	We write $\mdef{{\CAlg(\Sp_A)^{\unCori}}}$ for the category of unnormalized complex-oriented $\bE_{\infty}$-algebras $(R,t(\gamma_1))$ in $\CAlg(\Sp_A)$ and orientation-preserving maps. That is, ${\CAlg(\Sp_A)^{\unCori}}$ is defined as the full subcategory of the slice category of $\CAlg(\Sp_A)$ under the free $\bE_{\infty}$-algebra on $\Sigma^{\infty-2}\Bclass{A}{U(1)}^{\gamma_1}\in \Sp_A$ spanned by unnormalized complex orientations.
\end{definition}
The passage between complex-oriented \abglRingsb and $A$-equivariantly complex-oriented $\bE_{\infty}$-rings is governed by the following adjunction. 
\begin{lemma}\label{lem:adjunction-between-A-oriented-and-global-oriented}
	Let $A$ be a compact abelian Lie group. The adjunction $(-)_A\dashv (-)^{bA}$ from \Cref{defn:relative-Borel} induces an adjunction 
	\[
	\adj{(-)_A}{\CAlg(\Spglab)^{\unCori}}{{\CAlg(\Sp_A)^{\unCori}}}{(-)^{bA}}
	\]
	where the induced unnormalized complex orientations are described in \Cref{lem:restricted-orientation} and \Cref{thm:cmplx-orientation-in-terms-of-borel}.
\end{lemma}
\begin{proof}
	The adjunction induces an adjunction of slice categories by \Cref{eq:A-restriction-of-quotient-of-taut-rep-sphere}. The adjunction restricts to the relevant two full subcategories of the slices $$\CAlg(\Spglab)^{\unCori}\quad\text{and}\quad {\CAlg(\Sp_A)^{\unCori}}$$
    by \Cref{thm:cmplx-orientation-in-terms-of-borel}. 
\end{proof}
The following computes the universal property of the $A$-restriction of the initial unnormalized complex-oriented \abglRing.
\begin{theorem}\label{cor:oriented-e-infty-lazard-at-each-group}
	The $A$-restriction $L_{\ori,A}$ of $L_{\ori,\gl}$ is initial in ${\CAlg(\Sp_A)^{\unCori}}$. The functor that sends $R\in \CAlg(\Sp_A)$ to the space of unnormalized complex orientations of $R$ is corepresented by $L_{\ori,A}$. 
\end{theorem}
\begin{proof}
    Since left adjoint functors preserve the initial object, this follows from the adjunction in \Cref{lem:adjunction-between-A-oriented-and-global-oriented}.
\end{proof}
\subsection{Variant: Normalized complex orientations}\label{subsec:normalized-variant}
The results of the previous subsections \ref{sec:GGLs} and \ref{subsec:computing-the-initial-oriented-global-group-law}, excepting \Cref{prop:orienting-pre-oriented-global-group-laws}, clearly admit analogs for normalized complex orientations. We record these below.

\subsubsection{The category of complex oriented global group laws}\label{subsubsec:normalized_universal}
We begin by defining the category of complex oriented global group laws. To this end, we co-represesent the functor that extracts normalizations of the Bott point.
\begin{construction}\label{glossary:G112}
    For a preoriented global group law $(C,\sigma_C)$ over $R(0)$, let
    \[
    	\mdef{\cN}(C,\sigma_C)
        \coloneqq \operatorname{Path}_{\Omega^{\infty}R(0)}(\widetilde{u}_C,1_C)
    	\coloneqq \{\widetilde{u}_C\}\underset{\Omega^{\infty}R(0),\,\ev_0}{\times}
    	(\Omega^{\infty}R(0))^{\Delta^1}
    	\underset{\ev_1,\,\Omega^{\infty}R(0)}{\times}\{1_C\}
    \]
    denote the \spaceb of \tdef{normalizations} of $\sigma_C$.
    Here $1_C$ is the point induced by the unit of $R(0)$. Naturality of the Bott point and of the unit makes this construction a functor
    \[
    	\cN\colon\GGL^{\preor}\longrightarrow\Spc.
    \]
    This functor is accessible and preserves small limits: evaluation at $0$, passage to the underlying infinite loop space, exponentiation by $\Delta^1$, and the displayed pullback all have these properties. Since $\GGL^{\preor}$ is presentable by \Cref{prop:preorientation-of-global-group-laws-is-lift-to-Glo}, the adjoint functor theorem gives a left adjoint $\Spc\to\GGL^{\preor}$ to $\cN$. Let $\mdef{L^{\Cori}}$ denote the image of the terminal anima. Then
    \[
    	\Map_{\GGL^{\preor}}(L^{\Cori},(C,\sigma_C))\simeq \cN(C,\sigma_C)
    \]
    naturally in $(C,\sigma_C)$.
\end{construction} 
Observe that the following category is presentable by  \Cref{prop:preorientation-of-global-group-laws-is-lift-to-Glo}. 
\begin{definition}\label{glossary:G113b}We define the category of \tdef{complex-oriented global group laws} by
    \[
    	\mdef{\GGL^{\Cori}}:=(\GGL^{\preor})_{L^{\Cori}/}.
    \]
\end{definition}
Note that an object of $\GGL^{\Cori}$ is a preoriented global group law equipped with a chosen path from the actual Bott point $\widetilde{u}_C$ to the unit point. The equality $u_C=1$ in $\pi_0R(0)$ records only the existence of such a path, not its choice.
\subsubsection{Classification of complex oriented \abglRings}	
We begin by defining the category of complex-oriented \abglRings. 
\begin{definition}\label{glossary:G114}
    The category $\mdef{{\CAlg(\Spglab)^{\Cori}}}$ of complex-oriented \abglRingsb is the full subcategory of the slice category of \abglRingsb under the free $\bE_{\infty}$-algebra on the $\bE_{0}$-algebra\footnote{Here $\epsilon\colon \pt\to\Bclas{\bT}$ classifies the trivial complex line, and $\Thom(\epsilon)\colon\Sigma^{\infty}S^2\to \Sigma^{\infty}\Bclas{\bT}^{\gamma_1}$ is the map of Thom spectra induced by the canonical map $\epsilon^*\gamma_1\to\gamma_1$ over $\epsilon$. The displayed map is adjoint to the 2-fold desuspension of $\Thom(\epsilon)$.}
    $
    	\Sigma^{-2}\Thom_{\gl}(\epsilon)  \colon \bS \to \bS^{\tau-2}_{\sslash \bT}
    $
    spanned by complex orientations (\Cref{defn:complex-orientation-global-ring}).
\end{definition}

Analogously to the unnormalized case, one proves:
\begin{theorem}\label{thm:complex-oriented-ab-gl-ring-is-global-group-law}
    The functor
\[
	(-)^{\bullet}\colon {\CAlg(\Spglab)^{\Cori}} \isoo \GGL^{\Cori}, \qquad R_{\gl}\mapsto (\Bgl{T}\mapsto R^{\Bgl{T}})
\]
is an equivalence.
\end{theorem}
Let us denote by \phantomsection\label{page:initial-oriented-global-ring}$\mdef{L_{\Cori,\gl}}\in{\CAlg(\Spglab)^{\Cori}} $ the initial object of ${\CAlg(\Spglab)^{\Cori}}$. Then, the torus fixed points of $L_{\Cori,\gl}$ give back the initial complex oriented global group law: 
$$(L_{\Cori,T})^T\simeq L^{\Cori}(\Bgl{T})\qquad \text{naturally in }\Bgl{T}\in \Glori^{\op}.$$
\subsubsection{Computing the initial complex oriented global group law}
Similarly, to the unnormalized case we compute the restrictions of $L_{\Cori,\gl}$ to $A$-equivariant spectra. For any compact abelian Lie group $A$, we denote by \phantomsection\label{page:normalized-equivariant-orientations}$\mdef{{\CAlg(\Sp_A)^{\Cori}}}$ the full subcategory of the slice category under the free $\bE_{\infty}$-algebra on the $\bE_{0}$-algebra
\[
	\Sigma^{-2}\Thom_A(\epsilon)\colon\;\bS=\Sigma^{\infty-2}S^2\too \Sigma^{\infty-2}\Bclass{A}{\bT}^{\gamma_1}
\] 
spanned by complex oriented $\bE_{\infty}$-algebras in $A$-spectra.
Analogously to \Cref{lem:adjunction-between-A-oriented-and-global-oriented}, we obtain an induced adjunction
\[
    \adj{(-)_A}{{\CAlg(\Spglab)^{\Cori}}}{{\CAlg(\Sp_A)^{\Cori}}}{(-)^{bA}}.
\]
Because the left adjoint $(-)_A$ preserves the initial object, we conclude: 
\begin{proposition}\label{prop:initial-oriented-equivariant-ring}
    For any abelian compact Lie group $A$, the $A$-restriction of the initial complex oriented global $\bE_{\infty}$-algebra corepresents the functor that sends $R\in \CAlg(\Sp_A)$ to the space of complex orientations of $R$.
\end{proposition}
We may specialize to the following \enquote{classical} example:
\begin{example}\label{glossary:G115c}
    Specializing to the trivial group $A=1$, the underlying $\bE_{\infty}$-ring 
    $$L_{\Cori,1}\simeq L^{\Cori}(0)\qin \CAlg(\Sp)$$
    of the \abglRingb $L_{\Cori,\gl}$ is the free $\bE_{\infty}$-algebra on the $\bE_{0}$-algebra 
    \[
        \bS=\Sigma^{\infty-2}S^2\too[\Sigma^{-2}\gamma] \Sigma^{\infty-2}\Bclas{\bT}.
    \]
    Baker--Richter construct this free commutative algebra in \citeSec{6}{BakerRichter2014}. Its universal property identifies $L_{\Cori,1}$ with the Thom spectrum $\mathrm{MX}_1$ of Hopkins--Lawson \citeThm{1(2)}{hopkins2017strictlycommutativecomplexorientation}. By \citeLem{6.1}{BakerRichter2014}, the canonical map $\mathrm{MX}_1\to\MU$ is a rational equivalence and fails to be an equivalence integrally.
\end{example}
\newpage
\appendix
\section{Factorization systems}
\label{secA_factorization_systems}
In this appendix we recall the notion of an (orthogonal) factorization system. Then we give a useful recognition principle for them.

\begin{definition}\label{defn:orthogonal-factorization-system}
    A \tdef{factorization system} in a category $\cD$ is a pair $(\cL, \cR)$ of full subcategories of the arrow category of $\cD$ satisfying the following conditions:
    \begin{enumerate}[label=\roman*)]
        \item\label{item:defn-perpendicular-class-of-morphims} For all commutative squares in $\cD$
        \[\begin{tikzcd}
        	W & Y \\
        	X & Z
        	\arrow[from=1-1, to=1-2]
        	\arrow["{\cL\ni f}"', from=1-1, to=2-1]
        	\arrow["{g\in \cR}", from=1-2, to=2-2]
        	\arrow["{\exists!}", dashed, from=2-1, to=1-2]
        	\arrow[from=2-1, to=2-2]
        \end{tikzcd}\]
        with $f\in \cL$ and $g\in \cR$, the \spaceb of dotted maps $X\to Y$ making the above diagram commute is contractible.
        \item Every map $f\colon X\to Y$ in $\cD$ admits a factorization $f = p u \colon X\to W \to Y$ with $u\in \cL$ and $p\in \cR$.
    \end{enumerate}
\end{definition}
\begin{remark}
    Let $(\cL,\cR)$ be a factorization system on $\cD$. Then a morphism $f\colon W\to X$ lies in $\cL$ if and only if it satisfies \Cref{defn:orthogonal-factorization-system}.\ref{item:defn-perpendicular-class-of-morphims} when tested against all $g\in \cR$ \citeLem{3.1.9}{Anel_2022}, and dually for morphisms in $\cR$. In brief, we obtain $\cL=\prescript{\perp}{}{\cR}$ and $\cR = \cL^\perp$. Consequently, by \citeProp{5.2.8.6}{HTT}, the classes $\cR$ and $\cL$ enjoy the following properties:
    \begin{enumerate}
        \item $\cL$ and $\cR$ are each closed under composition in $\cD$.  Because both classes contain all equivalences of $\cD$, they define wide subcategories $\cL,\cR\subset \cD$ of $\cD$.
        \item Both classes $\cL$ and $\cR$ are closed under retracts in the arrow category of $\cD$.
        \item The classes $\cL$ and $\cR$ are closed under colimits and limits in the arrow category of $\cD$, respectively.
        \item $\cR$ is left cancellative, i.e., for all $Y\in \cD$, the slice inclusion $\cR_{/Y}\to \cD_{/Y}$ is fully faithful. Dually, $\cL$ is right cancellative.
        \item $\cR$ is closed under base-change in $\cD$ and dually, $\cL$ is closed under co-base-change in $\cD$. 
    \end{enumerate}
\end{remark}

The following lemma gives a useful criteria for establishing the existence of a factorization system.


\begin{lemma}[Local-to-Global principle for factorization systems]\label{lem:local-to-global-factorization-system}
	Let $\cD$ be a category with finite limits.
	Let $\cR\subseteq \cD$ be a wide subcategory such that:
    \begin{enumerate}
        \item $\cR$ is closed under pullbacks along arbitrary morphisms in $\cD$,
        \item For all $X\in \cD$, the induced functor $\cR_{/X}\to \cD_{/X}$ is fully faithful and admits a left adjoint $L_X\colon \cD_{/X}\to \cR_{/X}$.
    \end{enumerate} 
    Then $\cR$ is the right class of a factorization system on $\cD$. Moreover:
	\begin{enumerate}[label=\alph*)]
		\item \label{item:identification-of-left-orthogonal} A morphism $f\colon W\to X$ is in $\mdef{{}^\perp \cR}$, the class of morphisms left orthogonal to $\cR$, if and only if $L_X(f)$ is an equivalence in $\cD$.
		\item\label{item:adjunction-unit-in-left-orthogonal} For any $f\in \cD_{/X}$, the adjunction unit $u\colon f\to L_X(f)$ is sent by the forgetful functor $\cD_{/X}\to \cD$ to a morphism in ${}^\perp \cR$.
	\end{enumerate} 
\end{lemma}
\begin{proof}
    We let ${}^\perp \cR$ denote the class of maps left orthogonal to $\cR$ in $\cD$. Then, $\cR$ is the right class of a factorization system if and only if every map in $\cD$ admits a factorization as a map in ${}^\perp \cR$ followed by a map in $\cR$. This is immediately implied by claim $(b)$, since the unit map 
    \[\begin{tikzcd}
	W && A \\
	& X,
	\arrow["e\in {}^\perp \cR", from=1-1, to=1-3]
	\arrow["f"', from=1-1, to=2-2]
	\arrow["{L_X(f)\in \cR}", from=1-3, to=2-2]
    \end{tikzcd}\]
    viewed as a triangle in $\cD$, provides the necessary factorization of any $f\colon W\to X$. 
    
    Therefore, it suffices to prove \ref{item:identification-of-left-orthogonal} and \ref{item:adjunction-unit-in-left-orthogonal}. We begin with the first. Recall that a morphism $f\colon W\to X$ is in ${}^\perp \cR$ if and only if for every square
    \[\begin{tikzcd}
	W & Y \\
	X & Z
	\arrow[from=1-1, to=1-2]
	\arrow["f"', from=1-1, to=2-1]
	\arrow["{g\in \cR}", from=1-2, to=2-2]
	\arrow["{\exists!}", dashed, from=2-1, to=1-2]
	\arrow[from=2-1, to=2-2]
\end{tikzcd}\]
    there exists a contractible \spaceb of dotted maps making the square commutative. Pulling $g\colon Y\to Z$ back along $X\to Z$, this is equivalent to a contractible \spaceb of lifts
    \[\begin{tikzcd}
	W & {X\times_Z Y} & Y \\
	X & X & Z.
	\arrow[from=1-1, to=1-2]
	\arrow["f"', from=1-1, to=2-1]
	\arrow[from=1-2, to=1-3]
	\arrow["{\pi_1}", from=1-2, to=2-2]
	\arrow["\lrcorner"{anchor=center, pos=0.125}, draw=none, from=1-2, to=2-3]
	\arrow["{g\in\cR}", from=1-3, to=2-3]
	\arrow["{\exists!}", dashed, from=2-1, to=1-2]
	\arrow[equals, from=2-1, to=2-2]
	\arrow[from=2-2, to=2-3]
\end{tikzcd}\]
    for every $\pi_1$ that is a pullback of a map in $\cR$ to $X$. Since $\cR$ is closed under pullback by assumption, this is simply the condition that $\pi_1\in \cR$. Therefore, $f\in{}^\perp \cR$ is equivalent to the induced map
    \[
	\Map_{\cD_{/X}}(\id_X,h) \xrightarrow{f^*} \Map_{\cD_{/X}}(f,h)
	\]
    being an equivalence for all $h\in \cR_{/X}$. By the standard theory of Bousfield localizations, this is the case if and only if the unique map $L_X(f)\to L_X(\id_X)=\id_X$ is an equivalence in $\cR_{/X}$. This proves \ref{item:identification-of-left-orthogonal}.
	
	Now let $f\colon W\to X$ be a morphism in $\cD$, viewed as an object of $\cD_{/X}$. The adjunction unit $u\colon f\to L_X(f)$ is given by a triangle
    \[\begin{tikzcd}
	W && A \\
	& X
	\arrow["e", from=1-1, to=1-3]
	\arrow["f"', from=1-1, to=2-2]
	\arrow["{L_X(f)}", from=1-3, to=2-2]
    \end{tikzcd}\]
    in $\cD$. Similarly, we may consider the adjunction unit $u'\colon e\to L_A(e)$ for $e$ viewed as an object of $\cD_{/A}$, obtaining an extension to the diagram
    \[\begin{tikzcd}
	&B&  \\
	W && A \\
	&X& 
	\arrow["{L_A(e)}", from=1-2, to=2-3]
	\arrow["{e'}", from=2-1, to=1-2]
	\arrow["e", from=2-1, to=2-3]
	\arrow["f"', from=2-1, to=3-2]
	\arrow["{L_X(f)}", from=2-3, to=3-2]
    \end{tikzcd}\]
    Since the composite $L_X(f)L_A(e)$ is in $\cR$, the universal property of $L_X(f)$ gives a commutative diagram 
    \[\begin{tikzcd}
	W & A & B \\
	& X.
	\arrow["e", from=1-1, to=1-2]
	\arrow["{e'}", curve={height=-24pt}, from=1-1, to=1-3]
	\arrow["f"', from=1-1, to=2-2]
	\arrow["g", from=1-2, to=1-3]
	\arrow["{L_X(f)}"{description}, from=1-2, to=2-2]
	\arrow["{L_X(f)L_A(e)}", from=1-3, to=2-2]
\end{tikzcd}\]
    From this, we obtain that the following diagram commutes
    \[\begin{tikzcd}
	& W & \\
	A && A \\
	& X,
	\arrow["e"', from=1-2, to=2-1]
	\arrow["e", from=1-2, to=2-3]
	\arrow["{L_A(e)g}", from=2-1, to=2-3]
	\arrow["{L_X(f)}"', from=2-1, to=3-2]
	\arrow["{L_X(f)}", from=2-3, to=3-2]
\end{tikzcd}\]
    and therefore $L_A(e)g$ is equivalent to $L_X(-)$ applied to the identity of $f$ as an object of $\cD_{/X}$, and so is itself the identity. Given this, we can also form the following commutative diagram
\[\begin{tikzcd}[cramped]
	&& W && \\
	B && A && B \\
	&& A
	\arrow["{e'}"', from=1-3, to=2-1]
	\arrow["e", from=1-3, to=2-3]
	\arrow["{e'}", from=1-3, to=2-5]
	\arrow["{L_A(e)}"{description}, from=2-1, to=2-3]
	\arrow["{L_A(e)}"', from=2-1, to=3-3]
	\arrow["g"{description}, from=2-3, to=2-5]
	\arrow["\id", from=2-3, to=3-3]
	\arrow["{L_A(e)}", from=2-5, to=3-3]
\end{tikzcd}\]
	in $\cD$, which again witnesses the composite $g L_A(e)$ as the image of $\id_e$ under the functor $L_A(-)$. We conclude that $g L_A(e)$ is the identity. In total, we have shown that $g$ and $L_A(e)$ are inverses, and so $L_A(e)$ is an equivalence.
\end{proof}

Passing to cartesian unstraightenings we obtain the following adjunction. 
\begin{lemma}[{\citeLem{5.2.8.19}{HTT}}]\label{lem:convserse-of-local-to-global}
    Let $\cR\subseteq \cD$ be the right class of an orthogonal factorization system on a category $\cD$. Then, the inclusion of the full subcategory of the arrow category spanned by $\cR$ admits a left adjoint $$\mdef{\fact}\colon \Ar(\cD)\to \mdef{\Ar^{\cR}(\cD)}.$$
    The adjunction unit evaluates at a morphism $f\colon X\to Y$ in $\cD$ to a square of the following form
    \[\begin{tikzcd}[cramped]
	X && W \\
	Y && Y
    	\arrow["{\in {}^{\perp}\cR}", from=1-1, to=1-3]
    	\arrow[from=1-1, to=2-1]
    	\arrow["{\in\cR}", from=1-3, to=2-3]
    	\arrow["\id", from=2-1, to=2-3]
    \end{tikzcd}\]
\end{lemma}
\begin{observation}\label{obsv:convserse-of-local-to-global}
    For every $X\in \cD$, the adjunction of \Cref{lem:convserse-of-local-to-global} induces a left adjoint $L_{X}\colon \cD_{/X}\to \cR_{/X}$ to the inclusion $\cR_{/X}\subseteq \cD_{/X}$. For any $f\in \cD_{/X}$, the adjunction unit lies in ${}^\perp \cR$.
    In particular, if $\cD$ admits finite limits, then the converse of the local-to-global principle \ref{lem:local-to-global-factorization-system} holds. 
\end{observation}
The following rule for base change in factorization systems will be used in the proof of \Cref{prop:affine-cohomology-theories}.
\begin{remark}\label{rmk:fact-syst-base-change}
    Let $\cR\subseteq \cD$ be the right class of an orthogonal factorization system on a category $\cD$ with finite limits. For any morphism $f\colon X\to Y$ in $\cD$, the pullback functor $f^*\colon \cD_{/Y}\to \cD_{/X}$ restricts to the full subcategories
    \[
        \mdef{f^*}\colon \cR_{/Y}\too \cR_{/X}
    \] 
    spanned by morphisms in $\cR$. This functor $\cR_{/Y}\to \cR_{/X}$ is right adjoint to the composite 
    \[
         \cR_{/X} \too \cR_{/Y}, \qquad g\mapsto L_Y(fg)
    \]
    of $f_*\colon\cR_{/X}\subseteq \cD_{/X}\to \cD_{/Y}$ followed by the reflection $L_Y\colon \cD_{/Y}\to \cR_{/Y}$.
\end{remark}

\section{Families of equivariant cohomology theories}\label{sec:families}


One of the main contributions in \cite{GLP} is the association of an $\bE_\infty$-algebra in global spectra to genuine global 2-rings, which are certain well-behaved functors $\cC_\bullet\colon \Glo^{\op}\to \CAlg(\PrLst)$.

In this appendix we reinterpret and improve on their construction by exhibiting it as the partial right adjoint of a faithful functor $\CAlg(\SpglF)\to \Fun(\Glo_{\cF}^{\op},\CAlg(\PrLst))$ which sends any global ring $R_{\gl}\in \CAlg(\SpglF)$ to the functor 
\[
\Mod_{R_\bullet}(\Sp_\bullet)\colon \Glo_{\cF}^{\op}\to \CAlg(\PrLst),\quad \Bgl{G}\mapsto \Mod_{R_G}(\Sp_G).
\]
This is the analog for global rings of the Morita-theoretic $\Mod$-$\mathrm{End}(\unit)$ adjunction for ordinary $\bE_\infty$-rings, see \cref{rec:taking-modules-as-left-adjoint}. To do so we follow \cite{GLP} by factoring the functor $\CAlg(\SpglF)\to \Fun(\Glo^{\op}_{\cF},\CAlg(\PrLst))$ 
as a composite
\begin{align}
    \CAlg(\SpglF)&\to\Rep{\cF}\to\FamCohF\to \Fun(\Glo_{\cF}^{\op},\CAlg(\PrLst))\label{eq:chain-of-forgetful-functors}
\end{align}
\begin{enumerate}
    \item Where $\CAlg(\SpglF)\to\Rep{\cF}$ is a fully faithful left adjoint and $\Rep{\cF}$ is the category encoding coherent families of cohomology theories on $G$-spectra for $G\in \Glo_{\cF}$.
    \item The category $\CohoDF$ is the category encoding coherent families of cohomology theories on $G$-space for $G\in \Glo_{\cF}$ and the functor $\Rep{\cF}\to \CohoDF$ is the evident forgetful functor. We show it is faithful and identify its essential image.
    \item The functor $\FamCohF\to \Fun(\Glo_{\cF}^{\op},\CAlg(\PrLst))$ is an equivalence when $\cF$ is closed under subgroups.
\end{enumerate}

\begin{remark}\label{rem:relation-to-GLP}
The unraveling of a naive global $2$-ring, as defined in \cite{GLP}, is a section of the final functor. In particular, it necessarily gives an inverse thereof.
\end{remark}

Summarizing the results of this section, we obtain the following theorem.

\begin{theorem}\label{thm:motivating-theorem-2-ring}
    Suppose $\cF$ is closed under subgroups. Then the functor $R_{\gl}\mapsto \Mod_{R_{\bullet}}(\Sp_{\bullet})$ defines a faithful functor
    \[
        \CAlg(\SpglF)\; \subset \; \Fun(\Glo_{\cF}^{\op}, \CAlg(\PrLst))
    \]
    which admits a right adjoint on the subcategory spanned by the image of the faithful functor $\Rep{\cF}\subset \Fun(\Glo_{\cF}^{\op}, \CAlg(\PrLst))$.
\end{theorem}

\begin{remark}
    Our arguments allow one to describe the image of the faithful functor $\Rep{\cF} \subset \Fun(\Glo_{\cF}^{\op}, \CAlg(\PrLst))$ completely explicitly (\Cref{prop:when-coefficient-functor-is-oriented,thm:stabilization-of-family-cohomology-F}). We phrase the answer with the extra flexibility of a subcategory $\cT\subseteq\cF$, requiring only that the family of cohomology theories stabilize upon restriction to $\cT$. The case $\Rep{\cF}$ is $\cT=\cF$. 
\end{remark}

\begin{convention}
In this appendix we fix a full subcategory $\cF$ of the category of compact Lie groups. We let $\Glo_{\cF}$ denote the full subcategory of the global orbit category spanned by the global orbits of $\cF$. For a recollection on unstable globally equivariant homotopy theory see \Cref{rec:on-equivariant}. By abuse of notation we write $G\in \cF$ for the objects of $\Glo_{\cF}$ and we denote a generic morphism in $\Glo_{\cF}$ by $\alpha\colon H\to G$, where we implicitly represent $\alpha$ by a homomorphism of Lie groups in $\cF$.  We write $\Orb_{\cF}$ for the wide subcategory of $\Glo_{\cF}$ spanned by injective group homomorphisms. We write $$\Sp_{\bullet}\colon \Glo_{\cF}^{\op}\to \CAlg(\PrL), \qquad G\mapsto \Sp_G$$ 
for the functor that sends the global orbit of a group in $\cF$ to the category of genuine equivariant spectra associated to that group, together with restriction functoriality. See \cite{LNP} for a construction of this functor. 
\end{convention}

\begin{warning}
We do not assume any closure properties of $\cF$ except, in the final step where we prove that $\FamCohF\to \Fun(\Glo_{\cF},\oAff)^{\op}$ is an equivalence. There we must impose that $\cF$ is closed under subgroups (\ref{conv:closed-under-subgroups}).
\end{warning}

Here is an outline of \Cref{sec:families}:
\begin{enumerate}
    \item In \Cref{secC_global_Morita_theory} we construct the global ring representing a family cohomology theory and show that this defines a right adjoint to $\Mod_\bullet\colon \CAlg(\SpglF)\to \Rep{\cF}$. We describe the adjunction counit is explicitly in \Cref{thm:lax-morita-left-adjoint-of-modules}.
    \item In \Cref{subsect:stabilizing-families-of-cohomology-theories} we use the universal property of genuine equivariant spectra to prove that the forgetful functor $\Rep{\cF}\to \CohoDF$ from stable to unstable cohomology theories is faithful and describe its essential image.
    \item In \Cref{subsection:geometrification} we prove that the forgetful functor 
    \[
    \CoH_{\cF}\to \Fun(\Glo_{\cF}^{\op},\CAlg(\PrLst))
    \]
    sending a family cohomology theory to its coefficient functor is an equivalence when $\cF$ is closed under subgroups. This means that the apriori complicated and intricate data of a family cohomology theory is actually determined by its categories of coefficients.
    
\end{enumerate}
\subsection{Representing family cohomology theories}
\label{secC_global_Morita_theory}

We begin by formally defining the category encoding families of stable equivariant cohomology theories.

\begin{definition}\label{defn:stable-cohomology-family}
	Let $\Cat^{\otimes}$ denote the category of large symmetric monoidal categories and symmetric monoidal functors. We consider the (non-full) subcategory of \tdef{stable family cohomology theories\footnote{More accurately, the objects of the category are families of stable equivariant cohomology theories. Unfortunately this is a bit of a mouthful.}}
    \[
        \mdef{\Rep{\cF}}\, \subseteq \; \Fun(\Glo_{\cF}^{\op},\Cat^{\otimes})_{(\Sp_{\bullet}^{\omega})^{\op}/}
    \]
    whose objects $\bH_{\bullet}(-)\colon \Sp_{\bullet}^{\omega,\op} \xRightarrow{\;\;\;\;}\cC_{\bullet}$ satisfy the following additional properties:
    \begin{enumerate}[label=(\alph*)]
        \item The functor $\cC_{\bullet}$ factors through the subcategory $\CAlg(\PrLst)\subset \Cat^{\otimes}$ of presentably symmetric monoidal stable categories and symmetric monoidal left adjoint functors. 
	        \item For each $G \in  \cF$, the functor
	        $
	            \bH_{G}(-)\colon  \;\Sp_{G}^{\omega,\op} \to \cC_G
	        $
         preserves finite limits. 
         \item\label{item:stable-family-cohomology-Beck-Chevalley} For every morphism $\alpha\colon H\to G$ in $\Orb_{\cF}$, the Beck-Chevalley transformation
         \[
	            \bH_{G}(\alpha_!(-)) \Longrightarrow \alpha_* \bH_H(-)
         \]
         is an equivalence of functors $\Sp_H^{\omega,\op}\to \cC_{G}$. Here $\alpha_*$ denotes the right adjoint of $\alpha^*\coloneqq\cC_{\alpha}$. 
    \end{enumerate}
	    A morphism of stable family cohomology theories are those morphisms 
        \[\begin{tikzcd}
	   & {(\Sp_\bullet^{\omega})^{\op}} & \\
	{\cC_\bullet} && {\cD_\bullet}
	\arrow["{\bH_\bullet}"', from=1-2, to=2-1]
	\arrow["{\bH_\bullet'}", from=1-2, to=2-3]
	\arrow[from=2-1, to=2-3]
    \end{tikzcd}\] in the slice category such that the functor $\cC_G\to \cD_G$ is a left adjoint for all $G\in \cF$.
\end{definition}

\begin{notation}
An object $\bH\in \Rep{\cF}$ consists of a pair $(\cC_{\bullet}, \bH_{\bullet}(-))$ of a
\begin{enumerate}
    \item \tdef{coefficient functor} $\cC_{\bullet}\colon \Glo_{\cF}^{\op}\to \Cat^{\otimes}$ sending $G$ to the category $\cC_{G}$,
    \item and a natural transformation $\bH_{\bullet}(-)\colon \Sp_{\bullet}^{\omega,\op} \Rightarrow \cC_{\bullet}$ with components $\bH_G(-)$.
\end{enumerate}
By definition we obtain a forgetful functor
\[
\mdef{\mathrm{coeff}}\colon \Rep{\cF}\too \Fun(\Glo_{\cF}^{\op}, \CAlg(\PrLst)).
\]
\end{notation}

Let us also immediately introduce a convenient model for global spectra.
\begin{definition}\label{glossary:G056}
	We first define
	\[
		\mdef{\SpIgllax} := \Nat^{\lax}(\Delta(\pt), \Sp_{\bullet})=\laxlim_{G \in \Glo_{\cF}^{\op}} \Sp_G
	\] 
	as the lax limit of the functor 
	\[ 	\Glo_{\cF}^{\op}\to \Catl,\qquad \qquad  G\mapsto \Sp_G,\]
    which inherits a symmetric monoidal structure via \citeProp{2.9}{GLP}. 
\end{definition}

    \begin{remark}
    An object $M_{\gl}\in \SpIgllax$ is a collection of $G$-spectra $M_G \in  \Sp_G$ together with a coherent family of morphisms $\{\alpha^*M_K\to M_G\}$ indexed by all maps $\alpha\colon G\to K$ in $\cF$. The symmetric monoidal structure is \enquote{pointwise}, so that the projection functors
	\[
	\mdef{(-)_G}\colon \SpIgllax\to \Sp_G, \qquad M_{\gl} \mapsto M_G
	\]
	are symmetric monoidal.
    \end{remark}
    
    \begin{definition}\label{defn:global-spectra}
    We define the category of \tdef{$\cF$-global spectra} as the symmetric monoidal full subcategory 
	$$
		\mdef{\SpIgl} \; \subseteq \; \SpIgllax
	$$
	spanned by those objects $M_{\gl}$ for which the structure map $\alpha^*M_K\to M_G$ is an equivalence, whenever $\alpha\colon G\to K$ lies in $\Orb_{\cF}$.
    \end{definition}
    
    In the literature, this subcategory is referred to as the \textit{partially lax limit}.

    \begin{remark}\label{exm:global-spectra}
	In \cite[Theorem 11.10]{LNP} Schwede's model of global spectra is proven to be equivalent to the partially lax limit from \Cref{defn:global-spectra}. Although \cite{LNP} only state this for the full family of all compact Lie groups their proof works for any family closed under subgroups, quotients, finite products and isomorphism, see their remark in the beginning of \cite[Part II]{LNP}. Schwede only defines global spectra for families closed under these operations; else we will take the partially lax limit \ref{defn:global-spectra} for a definition.
    \end{remark}


The main result of this section will be a coreflective adjunction
	\[
		\adj{\left(\Mod_{\bullet}, \Hom\right)}{\CAlg(\SpglF)}{\Rep{\cF}}{\Gamma_{\gl}}
	\] 
for any family of compact Lie groups $\cF$. 

\begin{motivation}\label{motivation:Spec-Gamma-adjunction}
Let us informally describe the adjunction above. The left adjoint sends $R_{\gl}$ to the \tdef{family of equivariant cohomology theories represented by $R_{\gl}$}. By this we mean the collection of functors
\[
\Hom_{\Sp_G}(-,R_G)\colon (\Sp_G^{\omega})^{\op}\to \Mod_{R_G}(\Sp_G).
\]
On the other hand, the right adjoint at a stable family cohomology theory is described at $(\bH_{\bullet},\cC_{\bullet})\in \Rep{\cF}$ as follows: $\Gamma_{\gl}(\bH_{\bullet},\cC_{\bullet})$ is the collection $\{\Gamma_G(\bH_G)\}$, where  $\Gamma_G(\bH_G)$ is defined via Brown representability to be the unique $G$-spectrum such that there is a natural equivalence
\[
\map_{\Sp_G}(-,\Gamma_G(\bH))\simeq \map_{\cC_{G}}(\unit, \bH_G(-))\]
of lax symmetric monoidal functors. The difficulty is making clear how this description varies in $G$ so as to define a global spectrum, and then in family cohomology theories. Our approach is to first construct $\Gamma_{\gl}$ and the counit in one go. At a family cohomology theory $\bH_{\bullet}(-)$ with coefficient functor $\cC_{\bullet}$ we have a unique factorization 
\[
    \Sp_G \too[\in \aff] \Mod_{\Gamma_G(\bH)}(\Sp_G)\too[\in \perpAff] \cC_G
\]
in $\CAlg(\PrLst)$ of the Ind-extension of $\bH_G(\bD(-))$. The natural morphism $\Mod_{\Gamma_{\bullet}(\bH)}(\Sp_{\bullet})\to \cC_{\bullet}$ in $\perpAff$ then serves as the adjunction counit. 
\end{motivation}

\subsubsection{The case of \texorpdfstring{$\SpIgllax$}{Spgllax}}
To obtain the desired adjunction we will first construct a closely related adjunction
    \[
	\adj{\left(\Mod_{\bullet}, \Hom\right)}{\CAlg(\SpIgllax)}{\Replax{\cF}}{\Gamma_{\gl}},
	\]
    where $\Replax{\cF}$ is defined exactly as $\Rep{\cF}$ except that we don't require the condition \ref{item:stable-family-cohomology-Beck-Chevalley}. We will then show that this adjunction restricts as desired.
    
    \begin{recollection}
	For our arguments we will use the following properties:
	\begin{itemize}
		\item For all $G \in  \cF$, the category $\Sp_G$ is stable and rigidly compactly generated: it is compactly generated and its compact objects are precisely its dualizable objects.
		\item For all morphisms $\alpha\colon H\to G$ in $\Orb_{\cF}$, the functor $\alpha^*\colon \Sp_G\to \Sp_H$ admits a left adjoint $\alpha_!\colon \Sp_H\to \Sp_G$ satisfying the left projection formula, i.e., the natural transformation
		$\alpha_!((-)\otimes \alpha^*(-))\Rightarrow\alpha_!(-)\otimes (-)$ is an equivalence of functors $\Sp_H\times \Sp_G \to \Sp_G$. 
	\end{itemize} 
    \end{recollection}

    We now construct the desired functors and the putative counit of the adjunction.
    
\begin{construction}\label{constr-counit-of-genuine-global-sections}
		For each $G \in  \cF$, the category of compact objects $\Sp_G^{\omega}$ is a symmetric monoidal subcategory of $\Sp_G$ consisting precisely of the dualizable objects. We obtain a functor $\Glo_{\cF}^{\op}\to\Cat^{\otimes}, G\mapsto \Sp_G^{\omega}$. By \citeThm{5.8}{HLAS}, dualization $$X\mapsto \bD(X)\coloneqq \Hom_{\Sp_G}(X,\unit)$$ is naturally functorial on rigid symmetric monoidal categories. That is, we obtain a natural transformation
		\begin{align*}
			\bD(-)\colon\Sp_{\bullet}^{\omega} \Longrightarrow (\Sp_{\bullet}^{\omega})^{\op} \qquad \text{of functors } \Glo_{\cF}^{\op}\to \Cat^{\otimes}.
		\end{align*}
		For any $\bH\in  \Replax{\cF}$ with coefficient functor $\cC_{\bullet}\colon \Glo_{\cF}^{\op}\to \CAlg(\PrLst)$, we get a natural transformation
		\begin{align*}
			\bH_{\bullet}(\bD(-))\colon \Sp_{\bullet}^{\omega}\xRightarrow{\bD(-)}(\Sp_{\bullet}^{\omega})^{\op}\xRightarrow{\,\bH_{\bullet}(-)\,} \cC_{\bullet}
		\end{align*} 
		of functors $\Glo_{\cF}^{\op}\to \Cat^{\otimes}_{\rex}$, where $\Cat^{\otimes}_{\rex}$ denotes symmetric monoidal categories with finite colimits, for which the tensor product preserves finite colimits in each variable, and finite colimit preserving symmetric monoidal functors.  Recall that the ind-extension functor $\Ind\colon \Cat_{\rex,\text{small}}^{\otimes} \to \CAlg(\PrL)$ is a partial left adjoint of the forgetful functor $\CAlg(\PrL)\to \Cat_{\rex}^{\otimes}$, so that the above natural transformation is adjoint to a natural transformation
		\begin{align}
			\mdef{F_{\bullet}(-,\bH)}\colon \Sp_{\bullet} \Rightarrow \cC_{\bullet}\qquad \text{of functors }\Glo_{\cF}^{\op}\to \CAlg(\PrLst).
		\end{align}
		Recall from \Cref{prop:factorization-system-in-affine-ctxt} that there is an orthogonal factorization system on $\CAlg(\PrLst)$ whose left class consists of the affine morphisms in the sense of \Cref{defn:affine-morphism-of-2-rings}. In particular, for any $G \in  \cF$, there exists a unique pair consisting of an $\bE_{\infty}$-algebra $\Gamma_G(\bH)\in \CAlg(\Sp_G)$ and a factorization of the functor $F_{G}(-,\bH)$ in $\CAlg(\PrLst)$ of the following form:
		\begin{align}\label{eq:factorization-of-ind-extension-through-modules}
			\Sp_{G}\too[\Gamma_G(\bH)\otimes(-)] \Mod_{\Gamma_G(\bH)}(\Sp_G) \too[\epsilon_{G}(\bH)] \cC_{G}.
		\end{align}
		By \citeProp{5.2.8.17}{HTT}, this construction assembles into a functor 
		\begin{align}\label{eq:counit-lift-to-CAlgPrL}
			\Replax{\cF}&\too  \Ar\left(\Fun\left(\Glo_{\cF}^{\op},\CAlg(\PrLst)\right)_{\Sp_{\bullet}/}\right),\nonumber\\&\bH \mapsto \left[\epsilon_{\bullet}(\bH)\colon \Mod_{\Gamma_{\bullet}(\bH)}(\Sp_{\bullet})\Rightarrow \cC_{\bullet}\right]. 
		\end{align}
        
		Moreover, the functor appearing after projection to the source of the arrows $$\mdef{\Mod_{\Gamma_{\bullet}(-)}(\Sp_{\bullet})}\colon \Replax{\cF}\to \Fun\left(\Glo_{\cF}^{\op},\CAlg(\PrLst)\right)_{\Sp_{\bullet}/}$$ factors as follows  
        \begin{align}\label{eq:factorization-of-family-cohomology-theory-through-affines}
			\Replax{\cF}\too[\mdef{\Gamma_{\gl}}] \CAlg(\SpIgllax)\too[\left(\Mod_{\bullet}, \Hom\right)]\Fun\left(\Glo_{\cF}^{\op},\CAlg(\PrLst)\right)_{\Sp_{\bullet}/}. 
		\end{align}
		Indeed, the latter functor is fully faithful, as it is obtained by applying $\laxlim_{G \in \Glo_{\cF}^{\op}}(-)$ to the following natural transformation of fully faithful functors:
		\begin{align*}
			\Mod_{-}(\Sp_{\bullet})\colon \CAlg(\Sp_{\bullet}) \xRightarrow{\;\subseteq \; } \CAlg(\PrLwst)_{\Sp_{\bullet}/}\qquad \text{of functors } \Glo_{\cF}^{\op}\to \Catl. 
		\end{align*}
		We call the left functor in \Cref{eq:factorization-of-family-cohomology-theory-through-affines}
		\[
			\mdef{\Gamma_{\gl}}\colon \Replax{\cF}\too \CAlg(\SpIgllax), \qquad \bH \mapsto \{\mdef{\Gamma_{G}(\bH)}\}_{G \in \cF}
		\]
		the \tdef{global sections} functor. 
		
		We use the same notation for the inverse duality, followed by the inclusion of compact objects,
		\begin{align*}
			\bD(-)\colon(\Sp_{\bullet}^{\omega})^{\op} \xRightarrow{\;\simeq\;} \Sp_{\bullet}^{\omega} \xRightarrow{\;\subseteq\;} \Sp_{\bullet}
			\qquad \text{of functors } \Glo_{\cF}^{\op}\to \Cat^{\otimes}.
		\end{align*}
		Precomposition by this natural transformation defines a functor $$\bD^*\colon \Fun(\Glo_{\cF}^{\op},\CAlg(\PrLst))_{\Sp_{\bullet}/}\to \Replax{\cF}.$$ Since dualization on compact objects is involutive, the composite functor
		\begin{align}\label{eq:counit-of-gamma-gl-adjunction}
			\Replax{\cF}&\too[(\ref{eq:counit-lift-to-CAlgPrL})] \Ar\left(\Fun\left(\Glo_{\cF}^{\op},\CAlg(\PrLst)\right)_{\Sp_{\bullet}/}\right)\too[\bD^*] \Ar\left(\Replax{\cF}\right), \nonumber\\
			&\bH \mapsto \left[\epsilon_{\bullet}(\bH)\colon \Mod_{\Gamma_{\bullet}(\bH)}(\Sp_{\bullet})\Rightarrow \cC_{\bullet}\right] 
		\end{align}
		defines a natural transformation $\mdef{\epsilon}\colon \left(\Mod_{\bullet}, \Hom\right)\circ \Gamma_{\gl} \Rightarrow (-)$ to the identity functor of $\Replax{\cF}$. 
\end{construction}
\begin{lemma}\label{lem:module-global-secions-adjunction-absolute-case}
	The functors from \Cref{constr-counit-of-genuine-global-sections} participate in an adjunction
	\[
	{\left(\Mod_{\bullet}, \Hom\right)}\colon {\CAlg(\SpIgllax)}\rightleftarrows {\Replax{\cF}}\noloc{\Gamma_{\gl}}
	\] 
	with counit $\epsilon$ constructed in \Cref{eq:counit-of-gamma-gl-adjunction}. The adjunction unit is an equivalence.
\end{lemma}
\begin{proof}
	Let us abbreviate $\Spec\coloneqq \left(\Mod_{\bullet}, \Hom\right)$ and denote the composite functor
	\[
	\Replax{\cF}\too[\Gamma_{\gl}] \CAlg(\SpIgllax) \too[\Spec]\Replax{\cF}
	\]
	by $\Psi$. 
	By the uniqueness of the factorization in \Cref{eq:factorization-of-ind-extension-through-modules}, we obtain the following claims:
	\begin{enumerate}[label=(\roman*)]
		\item\label{item:counit-is-equivalence-on-modules} The natural transformation $\epsilon$ evaluates to an equivalence on the image of the functor $\Spec\colon 
		\CAlg(\SpIgllax) \to\Replax{\cF}$. 
		\item\label{item:gamma-gl-inverts-counit} The natural transformation $\Psi(\epsilon)\colon \Psi^2\to \Psi$ is an equivalence.
	\end{enumerate}
	By the well-known detection principal for coreflective adjunctions (\Cref{lem:bousfield-adjunction-detection}) it remains to show that the composite 
	\[
	\CAlg(\SpIgllax)\too[\Spec] \Replax{\cF}\too[\Gamma_{\gl}] \CAlg(\SpIgllax) 
	\]
	is an equivalence of categories. By construction of $\Gamma_{\gl}$, this functor is obtained by applying $\laxlim_{G \in \Glo_{\cF}^{\op}}(-)$ to the composite lax natural transformation
	\begin{align}\label{eq:composite-Mod-Gamma-gl-levelwise}
		\CAlg(\Sp_{\bullet})&\xRightarrow{\Mod_{-}(\Sp_{\bullet})}\CAlg(\PrLst)_{\Sp_{\bullet}/} \Rightarrow \CAlg(\Sp_{\bullet}), 
	\end{align}
	where the second lax natural transformation consists of the componentwise right adjoints of the former natural transformation. Because the functors $\Mod_{-}(\Sp_G)\colon \CAlg(\Sp_{G})\to \CAlg(\PrL)_{\Sp_{G}/}$ are fully faithful by \Cref{rec:taking-modules-as-left-adjoint}, the natural transformation \Cref{eq:composite-Mod-Gamma-gl-levelwise} is an equivalence.
\end{proof}

\begin{remark}\label{rem:description-of-Mod}
	Let $R_{\gl}\in \CAlg(\SpIgllax)$. Unraveling \Cref{constr-counit-of-genuine-global-sections}, the functor 
	\[
		\left(\Mod_{\bullet}, \Hom\right)\colon\,\CAlg(\SpIgllax)\too \Replax{\cF}
	\]
	sends $R_{\gl}$ to the composite natural transformation 
	\[
		(\Sp_{\bullet}^{\omega})^{\op}  \xRightarrow{\bD(-)} \Sp_{\bullet}\xRightarrow{R_{\bullet}\otimes (-)} \Mod_{R_{\bullet}}(\Sp_{\bullet})
	\]
	of functors $\Glo_{\cF}^{\op}\to \bCat^{\otimes}_{\lex}$. Because the compact objects in $\Sp_G$ are dualizable, this natural transformation is equivalent to 
	\[
		\Hom_{\Sp_{\bullet}}(-,R_{\bullet})\colon (\Sp_{\bullet}^{\omega})^{\op} \Longrightarrow \Mod_{R_{\bullet}}(\Sp_{\bullet}).
	\]
	In particular, the counit of the adjunction (\ref{lem:module-global-secions-adjunction-absolute-case}) evaluates at $\bH\colon (\Sp_{\bullet}^{\omega})^{\op}\Rightarrow \cC_{\bullet}$ to the following commutative diagram
	\[\begin{tikzcd}[cramped]
		{(\Sp_{\bullet}^{\omega})^{\op}} && \\
		\\
		{\Mod_{\Gamma_{\bullet}(\bH)}(\Sp_{\bullet})} && {\cC_{\bullet}}
		\arrow["{\Hom_{\Sp_{\bullet}}(-,\Gamma_{\bullet}(\bH))}"', Rightarrow, from=1-1, to=3-1]
		\arrow["\bH", Rightarrow, from=1-1, to=3-3]
		\arrow[Rightarrow, from=3-1, to=3-3]
	\end{tikzcd}\]
	of functors $\Glo_{\cF}^{\op}\to \Cat^{\otimes}_{\lex}$, where the lower horizontal natural transformation lifts to $\CAlg(\PrLst)$. 
\end{remark}
\subsubsection{Identifying the representing ring}\label{subsection:identifying-representing-ring}
Our construction of $\Gamma_{\gl}$ does not make it immediately clear that it agrees with the description given in \cref{motivation:Spec-Gamma-adjunction}. In this section we show this is the case.

\begin{construction}\label{rem:global-sections-via-adjoints-vs-precomp}
	Let $\bH_{\bullet}\colon (\Sp_{\bullet}^{\omega})^{\op}\Rightarrow \cC_{\bullet}$ be an element of $\Replax{\cF}$. 
    
    For any $G \in \cF$, we constructed a symmetric monoidal left adjoint $F_G(-,\bH)\colon \Sp_G\to \cC_G$. Let $\mdef{R_G(-,\bH)}\colon \cC_G\to \Sp_G$ denote the lax symmetric monoidal right adjoint of $F_G$. By definition,
	$
	R_G(\unit,\bH)= \Gamma_G(\bH) \in \CAlg(\Sp_G).
	$
	We obtain an equivalence
	\begin{align*}
		\map_{\Sp_G}(-,\Gamma_G(\bH)) &=\map_{\cC_G}(F_G(-,\bH),\unit)= \map_{\cC_G}(\bH(\bD(-)),\unit)\simeq \map_{\cC_{G}}(\bD(\bH(-)), \unit) \\&\simeq \map_{\cC_{G}}(\unit, \bH(-)) \quad \text{of lax symmetric monoidal functors } (\Sp_G^{\omega})^{\op}\to\Sp.
	\end{align*}
	The rest of this \Cref{subsection:identifying-representing-ring} is devoted to making this equivalence natural with respect to the family of cohomology theories. Postcomposition by the oplax transformation $\map_{\cC_{\bullet}}(\unit,-)\colon \cC_{\bullet}\Rightarrow \Delta(\Sp)$ defines a functor
	\begin{align}\label{eq:pre-composition-by-global-sections}
		\Replax{\cF}\too \Nat^{\oplax}((\Sp_{\bullet}^{\omega})^{\op},\Delta(\Sp)), \qquad \bH\mapsto \map_{\cC_{\bullet}}(\unit, \bH_{\bullet}(-)). 
	\end{align}
	Making the assignment $R_{\gl}\mapsto \map_{\Sp_{\bullet}}(-,R_{\bullet})$ natural in $R_{\gl}\in \CAlg(\SpIgllax)$ requires the following construction.
\end{construction}
\begin{construction}
		Recall from \citeCor{A.4}{GLP} that the Yoneda embeddings assemble into a natural equivalence $\yo\colon \CAlg(\Sp_{\bullet})\Rightarrow \Fun^{\otimes\text{-lax}}_{\lex}((\Sp_{\bullet}^{\omega})^{\op}, \Delta(\Sp))$ of functors $\Glo_{\cF}\to \bCat$. In the following display, the first equivalence is induced by passing to right-adjoint diagrams as in \citeProp{2.21}{GLP}, and the second is induced by the Yoneda embeddings:
	\begin{align}\label{eq:constr-lax-yoneda}
		\CAlg(\SpIgllax)&=\Nat^{\lax}_{\Glo_{\cF}^{\op}}(\Delta(\pt), \CAlg(\Sp_{\bullet}))\simeq \Nat^{\oplax}_{\Glo_{\cF}}(\Delta(\pt), \CAlg(\Sp_{\bullet}))\nonumber\\&\iso \Nat^{\oplax}_{\Glo_{\cF}}(\Delta(\pt), \Fun^{\otimes\text{-lax}}_{\lex}((\Sp_{\bullet}^{\omega})^{\op}, \Delta(\Sp)))\osi \Nat^{\oplax}_{\Glo_{\cF}^{\op}}((\Sp_{\bullet}^{\omega})^{\op}, \Sp). 
	\end{align}
	The last equivalence is explained in \citeConstr{2.13}{GLP}: An oplax natural transformation $\bH_{\bullet}(-)\colon(\Sp_{\bullet}^{\omega})^{\op}\Rightarrow \Sp$ of functors $\Glo_{\cF}^{\op}\to \bCatlaxt_{\lex}$ is sent to the oplax natural transformation
	\[
	\Delta(\ast) \xRightarrow{\oplax} \Fun^{\lex,\otimes\text{-lax}}((\Sp_{\bullet}^{\omega})^{\op}, \Delta(\Sp)) \qquad \text{ of functors } \Glo_{\cF}\to \bCat
	\]
		that evaluates at $G \in \cF$ to $\bH_G(-)\in \Fun^{\lex,\otimes\text{-lax}}((\Sp_G^{\omega})^{\op}, \Sp)$. So, unraveling the constructions in \Cref{eq:constr-lax-yoneda}, the composite equivalence is given by
	\begin{align}\label{eq:lax-yoneda}
		\CAlg(\SpIgllax) \isoo \Nat^{\oplax}((\Sp_{\bullet}^{\omega})^{\op}, \Delta(\Sp)), \qquad R_{\gl}\mapsto \map_{\Sp_{\bullet}}(-,R_{\bullet}) .
	\end{align}
\end{construction}
\begin{proposition}\label{prop:description-of-global-sections-via-yoneda}
	The composite functor
	\begin{align*}
			\Replax{\cF}&\too[\Gamma_{\gl}]\CAlg(\SpIgllax) \xrightarrow[(\ref{eq:lax-yoneda})]{\,\sim\,} \Nat^{\oplax}((\Sp_{\bullet}^{\omega})^{\op},\Delta(\Sp))\\& (\cC_{\bullet},\bH_{\bullet})\mapsto \map_{\Sp_{\bullet}}(-,\Gamma_{\bullet}(\bH))
	\end{align*}
	is equivalent to the functor 
    \[
        (\cC_{\bullet},\bH_{\bullet}) \mapsto \map_{\cC_{\bullet}}(\unit, \bH_{\bullet}(-))
    \] 
    from \Cref{eq:pre-composition-by-global-sections}. 
     
\end{proposition}
In other words, for any $G \in \cF$ there is an equivalence
	\[
	\map_{\Sp_G}(-,\Gamma_G(\bH))\simeq \map_{\cC_{G}}(\unit, \bH_G(-)) \quad \text{of lax symmetric monoidal functors } (\Sp_G^{\omega})^{\op}\to\Sp
	\] 
		and these equivalences assemble into an oplax natural transformation indexed by $\Glo_{\cF}^{\op}$ and are natural in the family of stable cohomology theories $(\cC_{\bullet},\bH_{\bullet})$.
\begin{proof}
	By the chain of equivalences in \Cref{eq:constr-lax-yoneda} it suffices to show that the two functors 
	\begin{align*}
		&\Replax{\cF}\too \Nat^{\oplax}_{\Glo_{\cF}}(\Delta(\pt), \Fun^{\otimes\text{-lax}}_{\lex}((\Sp_{\bullet}^{\omega})^{\op}, \Delta(\Sp)))\\
		&\bH \mapsto \{\map_{\Sp_G}(-,\Gamma_G(\bH))\}_{G \in \cF}\qquad \text{and}\qquad 
		\bH\mapsto \{ \map_{\cC_{G}}(\unit, \bH_G(-))\}_{G \in \cF}
	\end{align*}
	are equivalent. In \Cref{rem:global-sections-via-adjoints-vs-precomp} we identified the former functor with 
	\[
		\bH\mapsto \{\map_{\cC_{G}}(\bH_G(\bD(-)),\unit)\}_{G \in \cF}
	\]
	 By duality, the functor 
	 \[
	 	\bH\mapsto \{ \map_{\cC_{G}}(\unit, \bH_G(-))\}_{G \in \cF} \;\text{ is equivalent to }\;\bH\mapsto \{\map_{\cC_{G}}(\bD(\bH_G(-)),\unit)\}_{G \in \cF}.
	 \]
	 The result follows because symmetric monoidal functors preserve duals. 
\end{proof}
\subsubsection{The family representability theorem}\label{subsection:family-representability-theorem}
In this section we prove the adjunction \cref{lem:module-global-secions-adjunction-absolute-case} restricts as desired. To start with we need to describe the image of $\CAlg(\SpIgl)$ in $\Replax{\cF}$ under the fully faithful left adjoint.

\begin{lemma}\label{lem:lax-structure-map-in-terms-of-Yoneda}
	An oplax natural transformation $\cH_{\bullet}\colon (\Sp_{\bullet}^{\omega})^{\op}\Rightarrow \Delta(\Sp)$ of functors with values in $\bCatlaxt_{\lex}$ lies in the image of the fully faithful composite
	\[
		\CAlg(\SpIgl) \;\subseteq \; \CAlg(\SpIgllax) \xrightarrow[(\ref{eq:lax-yoneda})]{\,\sim\,} \Nat^{\oplax}((\Sp_{\bullet}^{\omega})^{\op},\Delta(\Sp))
	\]
		if and only if for all morphisms $\alpha\colon H\to G$ in $\Orb_{\cF}$, the Beck-Chevalley transformation $\cH_{G}(\alpha_!(-))\Rightarrow \cH_H(-)$ is an equivalence of functors $(\Sp_H^{\omega})^{\op}\to \Sp$.
\end{lemma}
\begin{proof}
	We can trace through every step of the composite equivalence (\ref{eq:lax-yoneda}) and identify the image of the full subcategory $\CAlg(\SpIgl)$: 
	\begin{itemize}
			\item In $ \Nat^{\lax}_{\Glo_{\cF}^{\op}}(\Delta(\pt), \CAlg(\Sp_{\bullet}))$ we get those elements $\{R_G\}_{G \in \cF}$ of the lax limit for which the lax structure $\alpha^*R_G\to R_H$ is an equivalence for all $\alpha\colon H \to G $ in $\Orb_{\cF}$.
			\item In $\Nat^{\oplax}_{\Glo_{\cF}}(\Delta(\pt), \CAlg(\Sp_{\bullet}))$ we get those elements $\{R_G\}_{G \in \cF}$ of the oplax limit for which the adjoint $\alpha^*R_G\to R_H$ of the oplax structure map $R_G\to \alpha_* R_H$ is an equivalence whenever $\alpha\colon H\to G$ lies in $\Orb_{\cF}$.
			\item In $\Nat^{\oplax}_{\Glo_{\cF}}(\Delta(\pt), \Fun^{\otimes\text{-lax}}_{\lex}((\Sp_{\bullet}^{\omega})^{\op}, \Delta(\Sp)))$ we also get those elements $\{\cH_G(-)\}_{\cF}$ of the oplax limit for which the adjoint $(\alpha_!)^*\cH_G(-)\to \cH_H(-)$ of the oplax structure map $\cH_G(-)\to (\alpha^*)^*\cH_H(-)$ is an equivalence whenever $\alpha\colon H\to G$ lies in $\Orb_{\cF}$.
	\end{itemize}  
	
	For an oplax natural transformation $\cH_{\bullet}\colon(\Sp_{\bullet}^{\omega})^{\op}\Rightarrow \Delta(\Sp)$, we depict the oplax structure map and its Beck-Chevalley transformation at $\alpha\colon H\to G$ by the following squares:
    \[\begin{tikzcd}[cramped]
    	{(\Sp_G^{\omega})^{\op}} && \Sp && {(\Sp_G^{\omega})^{\op}} && \Sp \\
    	{(\Sp_H^{\omega})^{\op}} && \Sp && {(\Sp_H^{\omega})^{\op}} && \Sp
    	\arrow["{\cH_G(-)}", from=1-1, to=1-3]
    	\arrow["{\alpha^*}", from=1-1, to=2-1]
    	\arrow["{Q_{\alpha}}"{description}, Rightarrow, from=1-3, to=2-1, shorten > = 1.5mm, shorten < = 2.5mm]
    	\arrow["\id", from=1-3, to=2-3]
    	\arrow["{\cH_G(-)}", from=1-5, to=1-7]
    	\arrow["{T_{\alpha}}"{description}, Rightarrow, from=1-5, to=2-7, shorten > = 3mm, shorten < = 1.5mm]
    	\arrow["{\cH_H(-)}"', from=2-1, to=2-3]
    	\arrow["{\alpha_!}"', from=2-5, to=1-5]
    	\arrow["{\cH_H(-)}"', from=2-5, to=2-7]
    	\arrow["\id"', from=2-7, to=1-7]
    \end{tikzcd}\]
	The image of this oplax natural transformation under the equivalence
	\begin{align*}
		&\Nat^{\oplax}_{\Glo_{\cF}^{\op}}((\Sp_{\bullet}^{\omega})^{\op},\Delta(\Sp))\isoo \Nat^{\oplax}_{\Glo_{\cF}}\left(\Delta(\pt),\Fun^{\otimes\text{-lax}}_{\lex}((\Sp_{\bullet}^{\omega})^{\op}, \Delta(\Sp))\right),\\&\left( \cH_{\bullet}\colon(\Sp_{\bullet}^{\omega})^{\op}\Rightarrow \Delta(\Sp)\right)\mapsto \{\cH_{G}(-)\colon(\Sp_{G}^{\omega})^{\op}\to \Sp\}_{G \in \cF}
	\end{align*}
	has oplax structure map $Q_{\alpha}\colon \cH_G(-)\to (\alpha^*)^*\cH_H$. Because precomposition by an adjunction gives an adjunction on functor categories, the map $Q_{\alpha}$ is adjoint to $T_{\alpha}\colon (\alpha_!)^*\cH_G(-)\to \cH_H$. So, the adjoint of the oplax structure map of $\{\cH_{G}(-)\}_{G \in \cF}$ is an equivalence if and only if the Beck-Chevalley transformation of $Q_{\alpha}$ is an equivalence. Indeed, both of these maps are (equivalent to) $T_{\alpha}$.
\end{proof}
\begin{theorem}\label{thm:lax-morita-left-adjoint-of-modules}
	The functors from \Cref{constr-counit-of-genuine-global-sections} participate in an adjunction
	\[
	{\left(\Mod_{\bullet}, \Hom\right)}\colon {\CAlg(\SpIgl)}\rightleftarrows{\Rep{\cF}}\noloc {\Gamma_{\gl}}
	\] 
	with counit $\epsilon$ constructed in \Cref{eq:counit-of-gamma-gl-adjunction}. The adjunction unit is an equivalence. Moreover, the construction enjoys the following properties:
	\begin{enumerate}[label=\arabic*)]
		\item \label{item:aditional-property-represented-functor} For any object $\bH_{\bullet}\colon(\Sp_{\bullet}^{\omega})^{\op}\Rightarrow \cC_{\bullet}$ of $ \Rep{\cF}$ and $G \in \cF$, there is an equivalence
		\[
			\map_{\Sp_G}(-,\Gamma_G(\bH))\simeq \map_{\cC_{G}}(\unit, \bH_G(-)) \quad \text{of lax symmetric monoidal functors } (\Sp_G^{\omega})^{\op}\to\Sp
		\] 
			and these equivalences assemble into an oplax natural transformation indexed by $\Glo_{\cF}^{\op}$ and are natural in $\bH_{\bullet}\in  \Rep{\cF}$.
		\item\label{item:additional-property-counit} The counit of the adjunction evaluates at $\bH\colon (\Sp_{\bullet}^{\omega})^{\op}\Rightarrow \cC_{\bullet}$ to a commutative diagram of functors $\Glo_{\cF}^{\op}\to \Cat^{\otimes}_{\lex}$ of the following form:
		\[\begin{tikzcd}[cramped]
			{(\Sp_{\bullet}^{\omega})^{\op}} && \\
			\\
			{\Mod_{\Gamma_{\bullet}(\bH)}(\Sp_{\bullet})} && {\cC_{\bullet}}
			\arrow["{\Hom_{\Sp_{\bullet}}(-,\Gamma_{\bullet}(\bH))}"', Rightarrow, from=1-1, to=3-1]
			\arrow["{\bH_{\bullet}(-)}", Rightarrow, from=1-1, to=3-3]
			\arrow["{\epsilon_{\bH}}"', Rightarrow, from=3-1, to=3-3]
		\end{tikzcd}\]
		The lower horizontal natural transformation lifts to $\CAlg(\PrLst)$. Moreover, $\epsilon_{\bH}$ restricts to an equivalence 
		\begin{align}\label{eq:counit-on-dualizables}
			\epsilon_{\bH}^{\dbl}\colon\, \Mod_{\Gamma_{\bullet}(\bH)}(\Sp_{\bullet})^{\omega} \xRightarrow{\;\simeq\;} \thick\left(\im\bH_{\bullet}\right) \; \subseteq \; \cC_{\bullet} 
		\end{align}
		of full subfunctors $\Glo_{\cF}^{\op}\to \Cat_{\lex}^{\otimes}$ under $(\Sp_{\bullet}^{\omega})^{\op}$. In particular, the counit $\epsilon$ evaluates to an equivalence at $\bH$ if and only if for all $G \in \cF$, the category $\cC_{G}$ is compactly generated by $\im\bH_{G}$.
	\end{enumerate}
\end{theorem}
\begin{proof}
	To deduce the adjunction from \Cref{lem:module-global-secions-adjunction-absolute-case}, we need to check that the functor $\Gamma_{\gl}$ sends $\Rep{\cF}$ to $\CAlg(\SpIgl)$ and, conversely, that the functor $\left(\Mod_{\bullet}, \Hom\right)$ sends $\CAlg(\SpIgl)$ to $\Rep{\cF}$.
	\begin{itemize}
			\item For the first claim, let $\bH_{\bullet}\colon(\Sp_{\bullet}^{\omega})^{\op}\Rightarrow \cC_{\bullet}$ be an object of $\Rep{\cF}$. To check whether $\Gamma_{\gl}(\bH)$ lies in $\CAlg(\SpIgl)$, we apply the criterion from \Cref{lem:lax-structure-map-in-terms-of-Yoneda}. Let $\alpha\colon H\to G$ be a morphism in $\Orb_{\cF}$. Combining \Cref{prop:description-of-global-sections-via-yoneda} with \Cref{lem:lax-structure-map-in-terms-of-Yoneda}, we need to check whether for the composite oplax natural transformation
		\[
				(\Sp_{\bullet}^{\omega})^{\op}\xRightarrow{\,\bH_{\bullet}(-)\,}\cC_{\bullet}\xRightarrow{\map_{\cC_{\bullet}}(\unit,-)} \Delta(\Sp)
		\]
		the Beck-Chevalley transformation is an equivalence at $\alpha$. The Beck-Chevalley transformation can be pasted from the individual Beck-Chevalley transformations in the following diagram:
    \[\begin{tikzcd}[cramped]
    	{(\Sp_G^{\omega})^{\op}} && {\cC_G} &&& \Sp \\
    	{(\Sp_H^{\omega})^{\op}} && {\cC_H} &&& \Sp
    	\arrow["{\bH_G(-)}", from=1-1, to=1-3]
    	\arrow[Rightarrow, from=1-1, to=2-3, shorten > = 5pt]
    	\arrow["{\map_{\cC_G}(\unit,-)}", from=1-3, to=1-6]
    	\arrow[Rightarrow, from=1-3, to=2-6, shorten=4mm]
    	\arrow["{\alpha_!}"', from=2-1, to=1-1]
    	\arrow["{\bH_H(-)}"', from=2-1, to=2-3]
    	\arrow["{\alpha_*}"', from=2-3, to=1-3]
    	\arrow["{\map_{\cC_H}(\unit,-)}"', from=2-3, to=2-6]
    	\arrow["\id"', from=2-6, to=1-6]
    \end{tikzcd}\]
		The right Beck-Chevalley transformation is an equivalence by adjunction $\alpha^*\dashv \alpha_*$ and the left transformation is an equivalence by definition of $\Rep{\cF}$. 
		\item\label{item:additional-property-when-counit-is-equiv} For the second claim, consider $R_{\gl}\in \CAlg(\SpIgl)$. Let $\alpha\colon H\to G$ be a morphism in $\Orb_{\cF}$. We need to check whether the commutative square 
    \[\begin{tikzcd}[cramped]
    	{(\Sp_G^{\omega})^{\op}} &&& {\Mod_{R_G}(\Sp_G)} \\
    	{(\Sp_H^{\omega})^{\op}} &&& {\Mod_{R_H}(\Sp_H)}
    	\arrow["{\Hom_{\Sp_G}(-,R_G)}", from=1-1, to=1-4]
    	\arrow["{\alpha^*}"', from=1-1, to=2-1]
    	\arrow["{\alpha^*(-)\otimes_{\alpha^*R_G}R_H}", from=1-4, to=2-4]
    	\arrow["{\Hom_{\Sp_H}(-,R_H)}"', from=2-1, to=2-4]
    \end{tikzcd}\]
		is vertically right adjointable. Let $T_{\alpha}\colon  \Hom_{\Sp_G}(\alpha_!(-),R_G)\Rightarrow \alpha_* \Hom_{\Sp_H}(-,R_H)$ denote the Beck-Chevalley transformation. Unraveling the definition, $T_{\alpha}$ evaluates at $X\in \Sp_H^{\omega}$ to the composite
	        \[
	            \Hom_{\Sp_G}(\alpha_!(X),R_G)\too \alpha_*\Hom_{\Sp_H}(X,\alpha^*R_G) \too[(\alpha^*R_G\to R_H)_*]\alpha_*\Hom_{\Sp_H}(X,R_H).
	        \]
	        The first morphism is obtained from the left projection formula $$\alpha_!(X\otimes \alpha^*(-))\Rightarrow\alpha_!(X)\otimes (-)$$ by passing to right adjoint functors and evaluating at $R_G$, and hence is an equivalence. The second morphism is an equivalence because $R_{\gl}\in\CAlg(\SpIgl)$ and $\alpha\in \Orb_{\cF}$, so the structure map $\alpha^*R_G\to R_H$ is an equivalence. Thus, $T_{\alpha}$ is an equivalence.
	\end{itemize}
	This finishes the proof of the adjunction. The additional property \ref{item:aditional-property-represented-functor} follows from \Cref{prop:description-of-global-sections-via-yoneda}. Let us prove the additional property \ref{item:additional-property-counit}. Because $\bH_G$ is symmetric monoidal for all $G \in \cF$, the thick subcategory of $\cC_{G}$ generated by $\im\bH_{G}$ is closed under tensor products and duals in $\cC_{G}$. Thus, $\epsilon_{\bH}$ restricts to a morphism of full subfunctors as in \Cref{eq:counit-on-dualizables}. Let $G \in \cF$. It suffices to prove that the Ind-extension
	\begin{align}
		\Ind(\epsilon_{\bH}^{\dbl}(G))\colon \Mod_{\Gamma_{G}(\bH)}(\Sp_{G}) \to \Ind(\thick(\im{\bH_G}))
	\end{align}
		is an equivalence of categories. By construction of $\Gamma_G(\bH)$, it suffices to show that the Ind-extension of $\bH(\bD(-))\colon \Sp_G^{\omega}\to \thick(\im{\bH_G})$ is affine in the sense of \Cref{defn:affine-morphism-of-2-rings}. We check the recognition criterion from \Cref{rec:taking-modules-as-left-adjoint2}. Let $F_G\colon \Sp_G\to \Ind(\thick(\im{\bH_G}))$ denote the Ind-extension and let $R_G(-)$ denote its right adjoint. Because both categories are compactly generated by dualizables, the projection formula for the adjunction $F_G\dashv R_G(-)$ is automatic. Recall that the right adjoint functor $R_G(-)$ is conservative if the image of the left adjoint $F_G$ generates. Moreover, a right adjoint $R_G(-)$ between compactly generated stable categories preserves small colimits if the left adjoint $F_G$ preserves compact objects. Both of these conditions are satisfied for $F_G$, essentially by construction.
\end{proof}
\subsection{Stabilizing family cohomology theories}\label{subsect:stabilizing-families-of-cohomology-theories}

Let $\bH_G(-)\colon (\Sp^{\omega}_G)^{\op} \to \cC$ be a multiplicative stable cohomology theory. Then the universal property of $G$-spectra implies that $\bH_G$ is uniquely determined by its restriction 
\[
\bH_G(\Sigma^\infty_+(-))\colon (\Spc_G^\omega)^{\op} \to \CAlg(\cC),
\]
along the equivariant suspension spectrum functor, viewed as a coproduct-preserving functor into $\bE_\infty$-algebras in $\cC$. In this section we will make this observation precise, and extend it to families.


\begin{definition}\label{defn:family-cohomology-oriented-strict-oAff}
    Consider the pullback of the cospan
    \[
    \Fun(\Glo_{\cF}^{\op}, \CAlg(\PrLst)) \too[\CAlg(-)]\Fun(\Glo_{\cF}^{\op}, \Catl) \longleftarrow \Fun(\Glo_{\cF}^{\op},\Catl)_{(\Spc_{\bullet}^{\omega})^{\op}/},
    \]
    whose objects consists of the pair of a coefficient functor $\cC_{\bullet}\colon \Glo_{\cF}^{\op}\to \CAlg(\PrLst)$ and a natural transformation 
    \[
        \bH_{\bullet}(-)\colon (\Spc_{\bullet}^{\omega})^{\op}\Longrightarrow  \CAlg(\cC_{\bullet}).
    \]
    We define the category $\mdef{\FamCohForist}$ as the full subcategory of this pullback spanned by those pairs which satisfy the following additional properties
    \begin{enumerate}
        \item For all $G\in \cF$, the functor $\bH_G(-)\colon \Spc_G^{\omega,\op}\to \CAlg(\cC_G)$ preserves finite limits and finite coproducts. 
        \item For any morphism $\alpha\colon H\to G$ in $\Orb_{\cF}$ the Beck-Chevalley transformation
        \[
            T_{\alpha}\colon \bH_{G}(\alpha_!(-))\Longrightarrow \alpha_* \bH_H(-)
        \]
        is an equivalence of functors $\Spc_H^{\omega,\op}\to \CAlg(\cC_G)$.
    \end{enumerate}
\end{definition}

Our goal is to construct a fully faithful functor 
\[
\Rep{\cF}\to \FamCohForist, \quad \{\bH_G(-)\} \mapsto \{\bH_G(\Sigma^\infty_+ - )\}
\]

To do so it will be convenient to introduce the following intermediate categories:

\begin{definition}\label{defn:unstable-cohomology-theories}
    We define the (non-full) subcategories 
    \[
        \mdef{\Repust{\cF}}\; \subset\; \Fun(\Glo_{\cF}^{\op},\Cat^{\otimes})_{(\Spc_{\bullet}^{\omega})^{\op}/} \quad \text{and} \quad \mdef{\Reppt{\cF}}\; \subset\; \Fun(\Glo_{\cF}^{\op},\Cat^{\otimes})_{(\Spc_{\bullet,\ast}^{\omega})^{\op}/}
    \]
    of unstable (resp. pointed unstable) family cohomology theories analogously to \Cref{defn:stable-cohomology-family}.
\end{definition}

\begin{construction}\label{const:stable-to-unstable}
We can then define the desired functor as a composite:
\[
\Rep{\cF} \xrightarrow[\subseteq]{(\Sigma^\infty)^*} \Reppt{\cF} \xrightarrow[\simeq]{((-)_+)^*} \Repust{\cF} \xleftarrow[\simeq]{\fgt} \FamCohForist
\]
in which 
\begin{enumerate}
    \item the first functor is given by restriction along the natural transformation
    \[
    \Sigma^{\infty}\colon (\Spc_{\bullet,\ast}^{\omega})^{\op} \Rightarrow (\Sp_{\bullet}^{\omega})^{\op}.
    \]
    By the universal property of equivariant spectra the resulting functor is fully faithful with essential image those families $\{\bH_{\bullet}(-)\}$ such that $\bH_G(S^V)\in \cC_G$ is $\otimes$-invertible for all $G\in \cF$ and all orthogonal $G$-representations $V$. This is obtained by passage to opposite categories from \cite[Propositions 11.6, 11.8]{GLP}. 
    \item The second functor is given by restriction along the natural transformation \[
    (-)_+\colon (\Spc_{\bullet}^{\omega})^{\op} \Rightarrow (\Spc_{\bullet,\ast}^{\omega})^{\op}
    \]
    in the source. The universal property of passing to pointed objects proves that this is an equivalence, see \cite[Proposition 11.1]{GLP} for example.
    \item The final functor is built using the universal property of cocartesian monoidal structures. It is an equivalence by the proposition below.
\end{enumerate}
\end{construction}

\begin{proposition}\label{prop:different-descriptions-of-unstable-family-cohomology-theories}
Post-composition by the natural transformation $\fgt\colon \CAlg(-)\Rightarrow \id$ of functors $\CAlg(\PrLst)\to \Cat^{\otimes}$ induces a functor 
\[
\FamCohForist\too \Repust{\cF}.
\]
This is an equivalence of categories. 
\end{proposition}

\begin{proof}
The categories $\Spc_{G}^{\omega,\op}$ and $\CAlg(\cC)$ for any $\cC\in \CAlg(\PrLst)$ are cocartesian symmetric monoidal. Therefore the span
\[
\Fun^{\sqcup}((\Spc_{\bullet}^{\omega})^{\op},\CAlg(\cC))\leftarrow \Fun^{\otimes}((\Spc_{\bullet}^{\omega})^{\op},\CAlg(\cC))\too \Fun^{\otimes}((\Spc_{\bullet}^{\omega})^{\op},\cC)
\]
consists of equivalences, see \citeProp{2.4.3.8}{HA}. Since these equivalences are natural in $G$ and $\cC$, we obtain the result.
\end{proof}

Let $V$ be an orthogonal $G$-representation, and denote by $S(V)$ the unit vectors in $V$ as a $G$-space. We recall that the representation sphere $S^V$ is equivalent to the cofiber of the map $S(V)\to \pt$ as a pointed $G$-anima. Therefore we may summarize the results of this section in the following result: 
\begin{theorem}\label{thm:stabilization-of-family-cohomology-F}
The functor 
\[
\Rep{\cF}\to \FamCohForist,\quad \{\bH_{G}\} \mapsto \{\bH_G(\Sigma^\infty_+(-))\}
\]
is fully faithful with essential image those families 
\[
\bH_\bullet\colon (\Spc_{\bullet}^{\omega})^{\op} \to \CAlg(\cC_\bullet)
\] 
such that for $G\in \cF$ and every irreducible complex $G$-representation $V$, the fiber
\[
\bH_G(S^V) \coloneqq \mathrm{fib}(\bH_G(\pt)\to \bH_G(S(V))), 
\]
taken in $\cC_G$, is $\otimes$-invertible.
\end{theorem}

\begin{proof}
The discussion in \cref{const:stable-to-unstable} implies that the functor is fully faithful with essential image those unstable family cohomology theories whose extension to pointed objects inverts the representation spheres. This is clearly the condition in the theorem, up to the observation that a symmetric monoidal functor $F\colon (\An_{G,\ast}^\omega)^{\op}\to \cC$ which send representation spheres of irreducible complex $G$-representations inverts all representation spheres. Since $S^{V\oplus W}\simeq S^V\otimes S^W$, we find that $F$ inverts all complex representation spheres. Now any orthogonal representation is a summand of its complexification, and so we can conclude by the observation that if $X\otimes Y$ is an invertible object in $\cC$ then both $X$ and $Y$ are invertible.
\end{proof}

\subsection{Constructing family cohomology theories}\label{subsection:geometrification}

Our next goal is to prove that the forgetful functor 
\[
\FamCohForist \to \Fun(\Glo_{\cF}^{\op},\CAlg(\PrLst))
\]
forgets no data, but only forgets properties. For this section it is conceptually illuminating to change perspectives and view cohomology theories geometrically. Recall that we have defined the category of 1-affine Gestalten $\oAff$ to be $\CAlg(\PrLst)^{\op}$. Then a cohomology theory 
\[
\bH_G(-)\colon (\An_G^\omega)^{\op}\to \CAlg(\cC) 
\]
as before is equivalent to a finite-colimit and finite-product preserving functor
\[
\bH_G(-)\colon \An_G^\omega\to \aff_{/\cC}
\]
What we explain will be valid for more general notions of stacks as we defined in the body.

\begin{convention}
Let $\aff \subseteq \Stk$ be as in \Cref{conv:affine-context}. 
\end{convention}

We may immediately translate the \Cref{defn:family-cohomology-oriented-strict-oAff} of  $\FamCohForist$ to our more general setting:

\begin{definition}\label{defn:family-cohomology-oriented-strict-stack}
    The pullback of the cospan
    \[
        \Fun(\Glo_{\cF}^{\op}, \Stk^{\op})\too[(-)^{\op}\circ\aff_{/-}\circ(-)]\Fun(\Glo_{\cF}^{\op}, \Catl) \longleftarrow \Fun(\Glo_{\cF}^{\op},\Catl)_{\Spc_{\bullet}^{\omega,\op}/}
    \]
    consists of pairs of a \mdef{coefficient functor} $\bm{C}_f\colon \Glo_{\cF}\to \Stk$ and a natural transformation 
    \[
        \bH_{\bullet}(-,C)\colon \Spc_{\bullet}^{\omega,\op}\Longrightarrow  \aff_{/\bm{C}_f(\bullet)}^{\op}.
    \]
    We define the category $\mdef{\FamCohForist}$ as the full subcategory of this pullback spanned by those pairs satisfying the additional properties
    \begin{enumerate}
        \item For all $G\in \cF$, the functor $\bH_G(-,C)\colon \Spc_G^{\omega,\op}\to \aff_{/\bm{C}_f(G)}^{\op}$ preserves finite limits and finite coproducts. 
        \item For any morphism $\alpha\colon H\to G$ in $\Orb_{\cF}$ the Beck-Chevalley transformation
        \[
            T_{\alpha}\colon \bH_{G}(\alpha_!(-),C)\Longrightarrow \alpha_* \bH_H(-,C)
        \]
        is an equivalence of functors $\Spc_H^{\omega,\op}\to \aff_{/\bm{C}_f(G)}^{\op}$.
    \end{enumerate}
\end{definition}

\begin{remark}
    If $\Stk=\oAff$, then clearly both definitions (\ref{defn:family-cohomology-oriented-strict-oAff} and \ref{defn:family-cohomology-oriented-strict-stack}) of $\FamCohForist$ agree upon identifying $\aff_{/-}\simeq \CAlg(-)^{\op}$ as functors $\Stk^{\op}\to \Catl$.
\end{remark}

As mentioned our goal is to prove that extracting the coefficient functor from a family cohomology theory defines a faithful functor. To do so we will begin in \Cref{subsection:geometric-families-of-cohomology-theories} by constructing an enlarged category of family cohomology theories $\FamCohF$, where the functors $\An_{G}\to\aff_{/\bm{C}_f(G)}$ are allowed to vary oplaxly in the group $G$. Then in \Cref{subsection:T-oriented-families} we prove that $\FamCohForist$ is canonically a subcategory of $\FamCohF$. Finally in \Cref{subsec:constructing-famcoh} we prove that the functor \[\mathrm{coeff}\colon \FamCohF\to \Fun(\Glo_{\cF},\Stk)^{\op}\] extracting the coefficient functor is an equivalence of categories. Finally, in \Cref{subsec:describing-famcoh}, we describe the unique family cohomology theory associated to a coefficient functor $\Glo_{\cF}\to \Stk$. This gives a description of the image of the subcategory inclusion $\FamCohForist\to \Fun(\Glo_{\cF},\Stk)^{\op}$.

\subsubsection{Families of cohomology theories}\label{subsection:geometric-families-of-cohomology-theories}
\begin{construction}
	Consider the functor 
    \[
    \Stk^{\op}\to \Catl,\qquad \cX\mapsto \aff_{/\cX}
    \] which sends a morphism to pullback along it.
    The composite functor
	\begin{align}
		\Fun(\Glo_{\cF},\Stk)^{\op}&\simeq \Fun(\Glo_{\cF}^{\op},\Stk^{\op})\too[(\aff_{/-})_*] \Fun(\Glo_{\cF}^{\op}, \Catl)\too[(-)^{\op}\circ\Nat^{\oplax}(\Spc_{\bullet}^{\omega},-)] \Catl \label{eq:constr-coho}
	\end{align}
	sends a coefficient functor $\bm{C}_{f}\colon \Glo_{\cF}\to \Stk$ to the opposite of the category of oplax natural transformations 
    \[
\Spc_{\bullet}^{\omega}\xRightarrow{\;\oplax\;} \aff_{/\bm{C}_{f}(\bullet)} \quad\text{ of functors }\;\Glo_{\cF}^{\op}\to \Catl.
\]
We refer to \citeSec{2}{GLP} for the basics of oplax natural transformations. We denote the coCartesian unstraightening of (\ref{eq:constr-coho}) by $$\mdef{\laxsliceF}.$$
\end{construction}

We will now spell out the data contained in an object of the category previously defined. To simplify formulas we make the following notational conventions. 

\begin{convention}\label{conv:standard-abbreviation}
For functors $\bm{C}_{f}\colon\Glo_{\cF}\to \Stk$ and $\Bgl{G}\in \Glo_{\cF}$ we abbreviate $\bm{C}_{f}(\Bgl{G})$ by $\bm{C}_{f}(G)$. 
\end{convention} 

\begin{notation}\label{not:Beck-Chevalley}
By definition, an object of the category $$\laxsliceF$$ is a pair $(\bm{C}_{f},\bH_\bullet(-,C))$ of a \tdef{coefficient functor} $\bm{C}_{f}\colon \Glo_{\cF}\to \Stk$ together with an oplax natural transformation
\[
\bH_\bullet(-,C) \colon \Spc^{\omega}_{\bullet} \xRightarrow{\,\oplax\,}\aff_{/\bm{C}_{f}(\bullet)}.
\]
This in turn is the datum of a functor
\[
\bH_{G}(-,C)\colon \Spc^{\omega}_G \to \aff_{/\bm{C}_{f}(G)}
\]
for all $\Bgl{G}\in \Glo_{\cF}$ and a natural transformation
\[\begin{tikzcd}[cramped]
	{\Spc^{\omega}_G} && {\aff_{\!/\bm{C}_{f}(G)}} \\
	\\
	{\Spc^{\omega}_H} && {\aff_{\!/\bm{C}_{f}(H)}}
	\arrow["{\bH_{G}(-,C)}", from=1-1, to=1-3]
	\arrow["{\alpha^*}"', from=1-1, to=3-1]
	\arrow["{\bm{C}_{f}(\alpha)^*}", from=1-3, to=3-3]
	\arrow["{\mdef{Q_\alpha}}"{description}, Rightarrow, from=3-1, to=1-3]
	\arrow["{\bH_{H}(-,C)}"', from=3-1, to=3-3]
\end{tikzcd}\]
for every $\Bgl{\alpha}\colon \Bgl{H}\to \Bgl{G}$. Recall the adjunction $\bm{C}_{f}(\alpha)_*\dashv \bm{C}_{f}(\alpha)^*$ from \Cref{rmk:fact-syst-base-change} and the adjunction $\alpha_!\dashv \alpha^*$. We denote by $\mdef{T_{\alpha}}$ the Beck--Chevalley transformation obtained by passing to vertical left adjoints.
\[\begin{tikzcd}[cramped]
	{\Spc^{\omega}_G} && {\aff_{\!/\bm{C}_{f}(G)}} \\
	\\
	{\Spc^{\omega}_H} && {\aff_{\!/\bm{C}_{f}(H)}}
	\arrow["{\bH_{G}(-,C)}", from=1-1, to=1-3]
	\arrow["{\alpha_!}", from=3-1, to=1-1]
	\arrow["{\bH_{H}(-,C)}"', from=3-1, to=3-3]
	\arrow["{T_\alpha}"{description}, Rightarrow, from=3-3, to=1-1]
	\arrow["{\bm{C}_{f}(\alpha)_*}"', from=3-3, to=1-3]
\end{tikzcd}\]
\end{notation}




We will now define the category encoding \emph{families of equivariant cohomology theories} as a suitable subcategory of the cocartesian unstraightening of \Cref{eq:constr-coho}.

\begin{definition}\label{defn:family-of-cohomology-theories-in-aff-ctxt}
    We consider the full subcategory  $$\mdef{\CohoDF}\subseteq \laxsliceF$$ 
    of pairs $(\bm{C}_{f},\bH_{\bullet}(-,C))$ of a coefficient functor $\bm{C}_{f}\colon  \Glo_{\cF}\to \Stk$ together with an oplax natural transformation
	\[ \bH_{\bullet}(-,C)\colon \Spc_{\bullet}^{\omega}\xRightarrow{\;\oplax\;} \aff_{\!/\bm{C}_{f}(\bullet)}\]
	of functors $\Glo_{\cF}^{\op}\to \Catl$ satisfying the following properties:
    \begin{enumerate}
        \item for all $\Bgl{G}\in \Glo_{\cF}$ the functor
	\[
	\bH_{G}(-,C)\colon \Spc_{G}^{\omega}\too \aff_{\!/\bm{C}_{f}(G)}
	\]
	preserves the terminal object and finite colimits,
    \item and for every injective group homomorphism $\alpha\colon H\to G$, the transformation 
     \[
		\mdef{T_{\alpha}}\colon \; \bm{C}_{f}(\alpha)_* \bH_{H}(-,C)\Longrightarrow \bH_G(\alpha_!(-),C) \qin \aff_{/\bm{C}_{f}(G)}
		\]  
        of \Cref{not:Beck-Chevalley} is an 
        equivalence.

      \end{enumerate}
      We call an object of $\CohoDF$ a family of (equivariant) cohomology theories, or simply a \tdef{family  cohomology theory}.
\end{definition}
\subsubsection{\texorpdfstring{$\cT$}{T}-oriented families}\label{subsection:T-oriented-families}
We want to find $\FamCohForist$ inside $\FamCohF$. Of course, this will be just those oplax natural transformations which are actually strict. Because this issue arises in practice (\Cref{rem:failure-target-not-torus}), we need the flexibility that the cohomology theory is only strict on a subcategory $\Glori\subseteq \Glo_{\cF}$. 
\begin{definition}\label{defn:family-of-cohomology-theories-oriented}
	 Let $\cT\subseteq \cF$ be a full subcategory. We write 
	\[
	\mdef{\FamCohFTori} \; \subset \: \FamCohF
	\]
	for the (non-full) subcategory 
	\begin{itemize}
		\item spanned on objects by pairs $(\bm{C}_{f}, \bH_{\bullet}(-,C))$ for which the restriction of the oplax natural transformation $\bH_{\bullet}(-,C)$ along $\Glori^{\op}\to \Glo_{\cF}^{\op}$ is strict and the functor $\bH_T(-,C)$ preservers finite products for all $T\in \cT$; 
        \item A general morphism of family cohomology theories consists of a pair $F\colon\bm{C}_f\too \bm{D}_f$ and coherently for all $G\in \cF$ a natural transformation filling the triangle 
    \begin{equation}\label{eq:lax_morphism}
        \begin{tikzcd}[column sep = small]
    	& {\An^\omega_G} & \\
    	{\aff_{/\bm{D}_f(G)}} && {\aff_{/\bm{C}_f(G)}}
    	\arrow[""{name=1, anchor=center, inner sep=0}, "{\bH_{G}(-,D)}"', from=1-2, to=2-1]
    	\arrow[""{name=0, anchor=center, inner sep=0}, "{\bH_{G}(-,C)}", from=1-2, to=2-3]
    	\arrow["{F^*}"', from=2-1, to=2-3]
    	\arrow[Rightarrow, from=0, to=2-1, shorten=4mm]
    \end{tikzcd}
    \end{equation}
    We let $\FamCohFTori$ have precisely those morphisms in $\FamCohF$ for which this natural transformation \eqref{eq:lax_morphism} is an equivalence for all $G\in \cT$.
	\end{itemize}
\end{definition}
Here is how we go from strict to oplax families (and back).

\begin{proposition}\label{prop:from-strict-to-lax}
    The functor\footnote{We give a formal construction of this functor in the proof.} $$\FamCohForist\too \CoH_{\cF}, \qquad (\bH_{\bullet}(-,C),\bm{C}_f)\mapsto (\bH_{\bullet}(-,C),\bm{C}_f)$$
    factors through an equivalence
    \[
        \FamCohForist\isoo \FamCohFFori \, \subset \, \CoH_{\cF}.
    \]
\end{proposition}
The following proof is more notational heavy than it needs to be but we can recycle its diagrams later. 
\begin{proof}
    Let $\CatR$ denote the category of large categories and right adjoint functors. Let $\Fun^{\lax,R}([1],\bCat)$ denote the category of functors together with lax natural transformations which are right adjoints on source and target. By \citeThm{7.21}{haugseng2023twovariablefibrationsfactorisationsystems}, the cocartesian fibration $\laxsliceF\to \Fun(\Glo_{\cF}, \Stk)^{\op}$ classifying the composite functor in \Cref{eq:constr-coho} fits into a commutative diagram
	\begin{equation}\label{diag:unstraightening-of-lax-slice}\begin{tikzcd}[cramped]
	\laxsliceF &&& {\{\Spc_{\bullet}^{\omega}\}\times\Fun(\Glo_{\cF},\Stk)^{\op}} \\
	&&& {\{\Spc_{\bullet}^{\omega}\}\times\Fun(\Glo_{\cF},\CatL)^{\op}} \\
	{\Spc_{\bullet}^{\omega}\!\uparrow^{\lax}\bFun^{\oplax}_R(\Glo_{\cF}^{\op},\bCat)} &&& {\{\Spc_\bullet^{\omega}\}\times\Fun(\Glo_{\cF}^{\op},\CatR)} \\
	\\
	{\Fun(\Glo_{\cF}^{\op},\Fun^{\lax,R}([1],\bCat))} &&& {\Fun(\Glo_{\cF}^{\op},\CatR)\times\Fun(\Glo_{\cF}^{\op},\CatR)}
	\arrow[from=1-1, to=1-4]
	\arrow[from=1-1, to=3-1]
	\arrow["{\{\Spc_{\bullet}^{\omega}\}\times\left(\aff_{/-}\right)_*}"', from=1-4, to=2-4]
	\arrow["\simeq"', from=2-4, to=3-4]
	\arrow[from=3-1, to=3-4]
	\arrow[from=3-1, to=5-1]
	\arrow[from=3-4, to=5-4]
	\arrow["{(s,t)}", from=5-1, to=5-4]
\end{tikzcd}
	\end{equation}
	consisting of pullback squares of (very large) categories. If we replace the bottom left corner by its (non-full) subcategory $\Fun(\Glo_{\cF}^{\op},\Fun([1], \Catl)) $ the pullback of the big-square is precisely the pullback of the cospan  
    \[
        \Fun(\Glo_{\cF}^{\op}, \Stk^{\op})\too[(-)^{\op}\circ\aff_{/-}\circ(-)]\Fun(\Glo_{\cF}^{\op}, \Catl) \longleftarrow \Fun(\Glo_{\cF}^{\op},\Catl)_{\Spc_{\bullet}^{\omega,\op}/}.
    \]
    Now $\FamCohForist$ is defined as a full-subcategory of the pullback of the latter cospan. We obtain a functor 
    \[
        \FamCohForist\too \laxsliceF
    \]
    and $\FamCohFFori$ is precisely \emph{defined} as the image of $\FamCohForist$. 
\end{proof}

\subsubsection{The family cohomology theory associated to a coefficient functor}\label{subsec:constructing-famcoh}
    We will now show that a family cohomology theory is uniquely pinned down by its coefficient functor. Intuitively:
    \begin{itemize}
        \item Because $\bH_{H}(-,C)$ preserves terminal objects, the base-change condition implies that $\bm{C}_{f}$ uniquely determines the effect of $\bH_{G}(-,C)$ on any orbit $G/H$.
        \item  Because $\bH_{G}(-,C)$ preserves finite colimits, its values on the orbits uniquely dictate the entire functor.
    \end{itemize}
    Similar arguments suggest that the transformations $T_\alpha$ are uniquely determined.
    
\begin{theorem}\label{prop:affine-cohomology-theories}
	Suppose $\cF$ is closed under subgroup and let $\Stk$ be as in \Cref{conv:affine-context}. Then the forgetful functor 
	\[
	\CohoDF \too \Fun(\Glo_{\cF}, \Stk)^{\op}
	\]
	is an equivalence of categories. 
\end{theorem}

\begin{remark}
The family cohomology theory associated to a coefficient functor was previously constructed, in slightly different form, in \cite[\S 8]{GLP}. \Cref{prop:affine-cohomology-theories} improves on this by showing that the family cohomology theory so constructed is \emph{unique}, something we will crucially use later.
\end{remark}

The proof of \Cref{prop:affine-cohomology-theories} will construct the family cohomology theory $\bH_{\bullet}(-,C)$ associated to $\bm{C}_{f}$ by rigorously implementing the strategy indicated informally in \Cref{sec:informal-ell-cohomology}.
The technical implementation of this idea starts with an alternative simpler descriptions of the category $\FamCohF$.
\begin{convention}\label{conv:closed-under-subgroups}
    From now until the end of this \Cref{subsection:geometrification} the category $\cF$ is assumed to be closed under subgroups.
\end{convention}
\begin{definition}\label{defn:FamCohF-Orb}
	We let $\FamCohFOrb$ denote the full subcategory of the cocartesian unstraightening
	\[
		\int_{\bm{C}_f\in \Fun(\Glo_{\cF},\Stk)} \Nat^{\lax}(\Orb_{\bullet}, \aff_{/\bm{C}_f(\bullet)})
	\]
	spanned by pairs $(\bm{C}_f, \Orb_{\bullet}\xRightarrow{\lax}\aff_{/\bm{C}_f(\bullet)})$ 
	for which the lax natural transformation is strict on $\Orb$ and for each $G\in \cF$ the functor $\Orb_G\to \aff_{/\bm{C}_f(G)}$ 
	preserves the terminal object. 
\end{definition}
Here the functors $\Orb_{\bullet}\colon \Glo\to \Cat$ and $\aff_{/-}\colon \Stk\to \Cat$ are instance of the following general construction:
\begin{lemma}\label{lem:unstraightening-of-right-class}
	Let $\cR$ be the right class of an orthogonal factorization system. Then, the target functor $t\colon \Ar^{\cR}(\cD)\to \cD$ is the coCartesian unstraigthening of a functor 
    \begin{align}
        \cR_{/\bullet}\colon \cD\too \Cat, \qquad d\mapsto \cR_{/d}. \label{eq:straighening-of-marked-target}
    \end{align}
    This functor evaluates at a morphism $f\colon X\to Y$ to the composite functor 
    \[
        \cR_{/X}\subseteq \cD_{/X}\too[f_*]\cD_{/Y}\too[L_{Y}] \cR_{/Y}
    \]
    with $L_Y$ the  left adjoint of the inclusion $\cR_{/Y}\subseteq \cD_{/Y}$ from \Cref{obsv:convserse-of-local-to-global}. 
	
    Moreover, if $\cD$ admits pullbacks along morphisms in $\cR$, then the base-change functor $\cR_{/-}\colon \cD^{\op}\to \Cat$ factors through the subcategory of right adjoint functors and the functor \eqref{eq:straighening-of-marked-target} is the opposite of the composite functor
	\[
		\cR_{/\bullet}\colon \cD^{\op}\to \CatR \isoo \CatL^{\op}\to \Cat^{\op}.
	\]
\end{lemma}
\begin{proof}
    The first statement is \citeProp{6.7}{LNP}. Moreover, if $\cD$ admits pullbacks along morphisms in $\cR$ the target functor $t\colon \Ar^{\cR}(\cD)\to \cD $ is the cartesian fibration classifying $\cR_{/\bullet}\colon \cD^{\op}\to \Cat$. Hence, the latter functor is obtained from \Cref{eq:straighening-of-marked-target} by passing to right adjoints (\citeSec{4.7.4}{HA}).
\end{proof}

\begin{proposition}\label{prop:passing-to-mates-in-fam-coh}
	Passing to the mates $T_{\alpha}$ of the lax structure maps $Q_\alpha$ and restricting to orbits defines a functor
	\[
	(\CohoDF)^{\op} \too \FamCohFOrb, \qquad (\bm{C}_f, \bH_{\bullet}(-,C))\mapsto (\bm{C}_f, \bH_{\bullet}((-)_{\vert \Orb_{\bullet}},C))
	\]
	This is an equivalence of categories.
\end{proposition}
\begin{proof}
 	By the second mate-equivalence \citeThm{5.3.5}{haugseng2024laxmonoidaladjunctionstwovariable}, 
	the diagram \eqref{diag:unstraightening-of-lax-slice} is obtained by $(-)^{\op}\colon\Catl\to \Catl$ from the following
    \[\begin{tikzcd}[cramped]
    	{\left(\laxsliceF\right)^{\op}} &&& {\{\Spc_{\bullet}^{\omega}\}\times\Fun(\Glo_{\cF},\Stk)} \\
    	\\
    	{\Spc_{\bullet}^{\omega}\!\uparrow^{\oplax}\bFun^{\oplax,L}(\Glo_{\cF},\bCat)} &&& {\{\Spc_{\bullet}^{\omega}\}\times\Fun(\Glo_{\cF},\CatL)} \\
    	\\
    	{\Fun(\Glo_{\cF},\Fun^{\oplax,L}([1],\bCat))} &&& {\Fun(\Glo_{\cF},\CatL)\times\Fun(\Glo_{\cF},\CatL)}
    	\arrow[from=1-1, to=1-4]
    	\arrow[from=1-1, to=3-1]
    	\arrow["{\{\Spc_{\bullet}^{\omega}\}\times\left(\aff_{/-}\right)_*}"{description}, from=1-4, to=3-4]
    	\arrow[from=3-1, to=3-4]
    	\arrow[from=3-1, to=5-1]
    	\arrow[from=3-4, to=5-4]
    	\arrow["{(s,t)}", from=5-1, to=5-4]
    \end{tikzcd}\]
	which is a cartesian diagram in $\Catl$. 
	By \citeThm{7.21}{haugseng2023twovariablefibrationsfactorisationsystems}, the top horizontal functor is the cocartesian fibration classifying the composite functor
	\begin{align}
    \Fun(\Glo_{\cF},\Stk)\too[\left(\aff_{/-}\right)_*] \Fun(\Glo_{\cF},\Catl)\too[\Nat^{\lax}(\Spc_{\bullet}^{\omega},-)] \Catl. \label{eq:straighening-of-oplax-cohomology-theories}
	\end{align}
	Restriction along $\Orb_{\bullet}\subseteq \Spc_{\bullet}^{\omega}$ defines a functor to the coCartesian unstraightening of 
	the above composite with $\Spc_{\bullet}^{\omega}$ replaced by $\Orb_{\bullet}$. 
	This functor restrictics to the desired equivalence $(\CohoDF)^{\op} \too \FamCohFOrb$ because we assumed the family cohomology theories to preserve finite colimits.
\end{proof}
We can directly compute the unstraightening of the functor in \Cref{defn:FamCohF-Orb}. 
\begin{proposition}\label{prop:unstraigthening-of-orb-into-aff}
	The unstraightening of the functor 
	\[
		\Fun(\Glo_{\cF}, \Stk)\to\Cat,\qquad \bm{C}_f\mapsto \Nat^{\lax}(\Orb_{\bullet}, \aff_{/\bm{C}_f(\bullet)})
	\]
	is the forgetful functor from the category of commutative squares 
	\[\begin{tikzcd}[cramped]
		{\Ar^{\ff}(\Glo_{\cF})} && {\Ar^{\aff}(\Stk)} \\
		{\Glo_{\cF}} && \Stk
		\arrow[dashed, from=1-1, to=1-3]
		\arrow["{\mathrm{target}}", from=1-1, to=2-1]
		\arrow["{\mathrm{target}}", from=1-3, to=2-3]
		\arrow[dashed, from=2-1, to=2-3]
	\end{tikzcd}\]
	to the lower horizontal arrow.
\end{proposition}
\begin{proof}
	By virtue of \Cref{lem:unstraightening-of-right-class} this is an instance of the following general fact \ref{lem:unstraightening-of-lax-into-composite}.
\end{proof}
\begin{lemma}\label{lem:unstraightening-of-lax-into-composite}
    Let $F_{i}\colon \cD_i \to \Cat$ be two functors $i=1,2$. Then, the projection 
    \begin{align}
        \Fun(\Unco{F_1},\Unco{F_2})\times_{\Fun(\Unco{F_1},\cD_2)} \Fun(\cD_1,\cD_2)\too \Fun(\cD_1,\cD_2). \label{eq:unstraightening-of-lax-between-composite}
    \end{align}
    is the unstraightening of the functor 
    \[
        \Fun(\cD_1,\cD_2)\too \Cat,\qquad  G \mapsto \Nat^{\lax}_{\cD_1}(F_1,F_2\circ G).
    \]
\end{lemma}
\begin{proof}
Denote by $p_i\colon \Unco{F_i} \to \cD_i$ the cocartesian unstraightening of $F_i$. By the dual of \citeProp{8.1}{GHN}, the functor 
\[
(p_2)_*\colon \Fun(\Unco{F_1},\Unco{F_2}) \to \Fun(\Unco{F_1},\cD_2)
\]
is a cocartesian fibration classifying the functor
\[
[H\colon \Unco{F_1}\to  \cD_2] \mapsto \laxlim F_2\circ H.
\]
Taking the pullback amounts to precomposition after unstraightening and so (\ref{eq:unstraightening-of-lax-between-composite}) is the unstraightening of the functor
\[
[G\colon \cD_1\to \cD_2] \mapsto \laxlim F_2 \circ G \circ p_1.
\]
Therefore to conclude the result we may apply the natural equivalences
\begin{align*}
\laxlim F_2 \circ G \circ p_1 &\simeq \Fun_{\Unco{F_1}}(\Unco{F_1},\Unco{F_2\circ G \circ p_1}) \\ 
&\simeq \Fun_{\cD_1}(\Unco{F_1}, \Unco{F_2\circ G}) \\ 
&\simeq \Nat^{\lax}_{\cD_1}(F_1,F_2\circ G),
\end{align*}
where the third is the result of \citeThm{E}{haugseng2024laxmonoidaladjunctionstwovariable} on Hom-categories, see \cite[Remark 2.7]{GLP}.
\end{proof}

Now let us re-interpret what objects of $\FamCohFOrb$ are, in terms of \Cref{prop:unstraigthening-of-orb-into-aff}.
\begin{notation}
	A \tdef{coefficient lift} is a commutative square as in \Cref{prop:unstraigthening-of-orb-into-aff}. It consists of a coefficient functor $\bm{C}_f$ and a lift $\widetilde{\bm{C}}_f$ between the arrow categories over $\bm{C}_f$, with respect to their target projections. We denote the category of coefficient lifts by
	\[
		\begin{aligned}
			\bigl\{\Ar^{\ff}(\Glo_{\cF})\too[\text{over }t]\Ar^{\aff}(\Stk)\bigr\}
			&\coloneqq \Fun\bigl(\Ar^{\ff}(\Glo_{\cF}),\Ar^{\aff}(\Stk)\bigr)\\[-2pt]
			&\qquad {}\times_{\Fun(\Ar^{\ff}(\Glo_{\cF}),\Stk)}\Fun(\Glo_{\cF},\Stk).
		\end{aligned}
	\]
	As for $\bm{C}_f$, we omit $\cB$ in the argument of $\widetilde{\bm{C}}_f$. Thus, for a faithful $\Bgl{\alpha}\colon\Bgl{H}\to\Bgl{G}$, we write $\widetilde{\bm{C}}_f(\alpha)$ for the corresponding affine morphism of stacks with target $\bm{C}_f(G)$.
\end{notation}

	Under the identification of \Cref{prop:unstraigthening-of-orb-into-aff}, the full subcategory 
	\[
		\int_{\bm{C}_f}\left\{ \Orb_{\bullet}\xRightarrow{\lax,\text{term}}\aff_{/\bm{C}_f(\bullet)}\right\}\subseteq \int_{\bm{C}_f}\Nat^{\lax}(\Orb_{\bullet}, \aff_{/\bm{C}_f(\bullet)})
	\]
	of lax natural transformations for which $\Orb_G\to \aff_{/\bm{C}_f(G)}$ preserves the terminal object for every $G\in \cF$
	corresponds to a full subcategory 
	\[
		\mdef{\left\{\Ar^{\ff}(\Glo_{\cF})\too[\text{over }t] \Ar^{\aff}(\Stk)\right\}^{\mathrm{term}}} \;\subseteq \; \left\{\Ar^{\ff}(\Glo_{\cF})\too[\text{over }t] \Ar^{\aff}(\Stk)\right\}.
	\]
	Via straightening, we see that a coefficient lift $\widetilde{\bm{C}}_f$ lies in this full subcategory, if and only if, it is \tdef{identity-preserving}, i.e.\ it sends each equivalence in $\Glo_{\cF}$, regarded as an object of $\Ar^{\ff}(\Glo_{\cF})$, to an equivalence in $\Stk$. 
	We call an identity-preserving coefficient lift \tdef{Orb-strict} if $\widetilde{\bm{C}}_f$ also preserves $t$-coCartesian lifts of faithful morphisms. This condition corresponds to strictness of the correspondix lax natural-transformation on $\Orb_{\cF}$. We therefore identify the category
	\[
		\FamCohFOrb\subseteq \int_{\bm{C}_f}\left\{ \Orb_{\bullet}\xRightarrow{\lax,\text{term}}\aff_{/\bm{C}_f(\bullet)}\right\}
	\]
	of \Cref{defn:FamCohF-Orb} with the full subcategory of Orb-strict coefficient lifts.

\begin{remark}\label{rem:descrp-orb-strict}	By \citeProp{6.7}{LNP}, the condition on coCartesian lifts defing Orb-strictness amounts to sending
	a morphism from $(\Bgl{H}\to \Bgl{G})$ to $(\Bgl{H'}\to \Bgl{G'})$ of the form 
    \[\begin{tikzcd}[cramped]
    	{\Bgl{H}} && {\Bgl{H'}} \\
    	{\Bgl{G}} && {\Bgl{G'}}
    	\arrow["{\text{equivalence}}", from=1-1, to=1-3]
    	\arrow[hook, from=1-1, to=2-1]
    	\arrow[hook, from=1-3, to=2-3]
    	\arrow["{\mathrm{faithful}}", hook, from=2-1, to=2-3]
    \end{tikzcd}\]
	to a square in stacks with the top horizontal arrow in the left orthogonal class of affine morphisms. To translate from \citeProp{6.7}{LNP} to this form, we use that affine morphisms are left cancellative and that a morphism which are both in the right and left class of an orthogonal factorization system are equivalences.  
	\end{remark}
The goal now is to show that any coefficient functor admits a unique Orb-strict coefficient lift. The following observation suggest that any Orb-strict coefficient lift can necessarily be reconstructed as follows: Applying the coefficient functor to each arrow and then factoring the result into an affine morphisms of stacks.
\begin{observation}\label{obsv:Orb-strict-implies-determined-by-coeff}
    For a faithful morphism $\Bgl{\alpha}\colon\Bgl{H}\into\Bgl{G}$ consider the following commutative square 
    \begin{equation}
	\begin{tikzcd}[column sep=large]
		\Bgl{H} \arrow[r,"\id"] \arrow[d,"\id"'] & \Bgl{H} \arrow[d,"{\Bgl{\alpha}}"] \\
		\Bgl{H} \arrow[r,"{\Bgl{\alpha}}"'] & \Bgl{G}
	\end{tikzcd}.
	\end{equation}
    which we interpret as a morphism from $\id_{\Bgl{H}}$ to $\Bgl{\alpha}$ in $\Ar^{\ff}(\Glo_{\cF})$. This morhism is $t$-coCartesian. Therefore, for any Orb-strict coefficient lift $\widetilde{\bm{C}}_f$ we can identify the image of that morphism under $\widetilde{\bm{C}}_f$ as a commutative square 
    \[\begin{tikzcd}[cramped]
    	{\bm{C}_f(H)} && {\text{source}(\widetilde{\bm{C}}_f(\alpha))} \\
    	{\bm{C}_f(H)} && {\bm{C}_f(G)}
    	\arrow["{\in \perpAff}", from=1-1, to=1-3]
    	\arrow["\id"', from=1-1, to=2-1]
    	\arrow["{\widetilde{\bm{C}}_f(\alpha)}", from=1-3, to=2-3]
    	\arrow["{\bm{C}_f(\alpha)}", from=2-1, to=2-3]
    \end{tikzcd}\]
    exhibiting the right composite as a factorization of $\bm{C}_f(\alpha)$ in the affine-factorization system.   Consequently, $\widetilde{\bm{C}}_f(\alpha)$ is the affinization of the morphism $\bm{C}_f(\alpha)$
\end{observation}
The previous \Cref{obsv:Orb-strict-implies-determined-by-coeff} suggests that $\widetilde{\bm{C}}_f$ can be recovered from $\bm{C}_f$ via the affinization factorization functor $\mdef{\fact}\colon \Ar(\Stk)\to \Ar^{\aff}(\Stk)$ from \Cref{lem:convserse-of-local-to-global}.
\begin{proposition}\label{prop:section-of-unstraightening-of-lax-into-composite}
	The functor that takes a coefficient functor $\bm{C}_f\colon \Glo_{\cF}\to \Stk$ to the composite
	\[
		\Ar^{\ff}(\Glo_{\cF})\too[\Ar(\bm{C}_f)] \Ar(\Stk)\too[\fact] \Ar^{\aff}(\Stk)
	\]
	induces a fully faithful left adjoint to the forgetful functor 
	\[
		\left\{\Ar^{\ff}(\Glo_{\cF})\too[\mathrm{over}\,\mathrm{t}] \Ar^{\aff}(\Stk)\right\}^{\mathrm{term}}\too \Fun(\Glo_{\cF},\Stk).
	\]
	The essential image of this left adjoint is the full subcategory of Orb-strict coefficient lifts.
\end{proposition}
We first deduce \Cref{prop:affine-cohomology-theories} from this proposition.
\begin{proof}[Proof of \Cref{prop:affine-cohomology-theories}]
	By \Cref{prop:passing-to-mates-in-fam-coh,prop:section-of-unstraightening-of-lax-into-composite}, we have equivalences
	\[
		(\CohoDF)^{\op}\isoo\FamCohFOrb\isoo\Fun(\Glo_{\cF},\Stk).
	\]
	The opposite of their composite is the claimed forgetful functor.
\end{proof}
\begin{proof}[Proof of \Cref{prop:section-of-unstraightening-of-lax-into-composite}]
	We use \Cref{lem:bousfield-adjunction-detection} to recognize the proposed section as a fully faithful left adjoint. The forgetful functor composed with the section is the identity. It therefore suffices to construct a natural map
	\[
		\epsilon_C\colon \fact\circ\Ar(\bm{C}_f)\longrightarrow\widetilde{\bm{C}}_f
	\]
	over the identity of $\bm{C}_f$ for each identity-preserving coefficient lift $\widetilde{\bm{C}_f}$, and to show that $\epsilon_C$ is an equivalence on the image of the section. The lemma then identifies $\epsilon_C$ as the counit.

	Since $\fact$ is left adjoint to the inclusion $\Ar^{\aff}(\Stk)\into\Ar(\Stk)$ and its unit lies over the identity on targets, it suffices to construct a natural transformation
	\[
		\left.\Ar(\bm{C}_f)\right|_{\Ar^{\ff}(\Glo_{\cF})}\longrightarrow\widetilde{\bm{C}}_f
	\]
	over $\bm{C}_f\circ t$. At an object $(\Bgl{\alpha}\colon\Bgl{H}\to\Bgl{G})\in \Ar^{\ff}(\Glo_{\cF})$, its component must be a morphism from $\bm{C}_f(\alpha)$ to $\widetilde{\bm{C}}_f(\alpha)$ over $\id_{\bm{C}_f(G)}$ on the target.

	Write $s$ and $t$ for source and target, and $\const$ for the functor taking an object to its identity arrow. We recall the well-known natural transformation $\const\circ s\to\id$ of endofunctors of $\Ar(\Glo_{\cF})$. Its component at $\Bgl{\alpha}$ is the square
	\begin{equation}\label{eq:map-from-const-to-id}
	\begin{tikzcd}[column sep=large]
		\Bgl{H} \arrow[r,"\id"] \arrow[d,"\id"'] & \Bgl{H} \arrow[d,"{\Bgl{\alpha}}"] \\
		\Bgl{H} \arrow[r,"{\Bgl{\alpha}}"'] & \Bgl{G}
	\end{tikzcd}.
	\end{equation}
	Applying $\widetilde{\bm{C}}_f$ gives the following square over $\bm{C}_f(\alpha)$ in $\Stk$.
	\[
	\begin{tikzcd}[column sep=large]
		s\widetilde{\bm{C}}_f(\id_H) \arrow[r] \arrow[d,"{\widetilde{\bm{C}}_f(\id_H)}"'] &
		s\widetilde{\bm{C}}_f(\alpha) \arrow[d,"{\widetilde{\bm{C}}_f(\alpha)}"] \\
		\bm{C}_f(H) \arrow[r,"{\bm{C}_f(\alpha)}"'] & \bm{C}_f(G)
	\end{tikzcd}.
	\]
	We can assume that the left edge is $\id_{\bm{C}_f(H)}$ because $\widetilde{\bm{C}}_f$ was identity preserving by assumption. To obtain the required square over $\id_{\bm{C}_f(G)}$, we decompose the bottom arrow as $\bm{C}_f(\alpha)$ followed by $\id_{\bm{C}_f(G)}$. On the top row we insert $\id_{\bm{C}_f(H)}$ before the map just obtained. The middle vertical arrow is then $\bm{C}_f(\alpha)$.
	\begin{equation}\label{eq:inserting-identity-in-arrows}
	\begin{tikzcd}[column sep=large]
		\bm{C}_f(H) \arrow[r,"\id"] \arrow[d,"\id"'] &
		\bm{C}_f(H) \arrow[r] \arrow[d,"{\bm{C}_f(\alpha)}"'] &
		s\widetilde{\bm{C}}_f(\alpha) \arrow[d,"{\widetilde{\bm{C}}_f(\alpha)}"] \\
		\bm{C}_f(H) \arrow[r,"{\bm{C}_f(\alpha)}"'] &
		\bm{C}_f(G) \arrow[r,"\id"'] & \bm{C}_f(G)
	\end{tikzcd}
	\end{equation}
    Here, the outer square was previously construced and we need to explain how to naturally extract the right square of this diagram. But, the left-hand square is the coCartesian lift of $\bm{C}_f(\alpha)$ at $\id_{\bm{C}_f(H)}$ for $t\colon\Ar(\Stk)\to\Stk$. Its universal property gives the right-hand square over the identity. This construction is natural in $\Bgl{\alpha}$ and in the original square. Indeed, the transformation $\const\circ s\Rightarrow \id$ is obviously natural, and preservation of identity arrows implies that the natural map $\widetilde{\bm{C}}_f\circ\const\to \const\circ\bm{C}_f$ is an equivalence. Hence the right-hand squares give the desired natural transformation.
	Passing back across the adjunction $\fact\colon \Ar(\Stk)\rightleftarrows \Ar^{\aff}(\Stk)\noloc \text{incl}$ gives $\epsilon_C$. 

	Unraveling the construction, $\epsilon_C$ evaluates to an equivalence on $\fact\circ \Ar(\bm{C}_f)$ for any coefficient functor $\bm{C}_f$. Therefore, the detection principle \Cref{lem:bousfield-adjunction-detection} for co-reflective adjunctions, implies that $\fact\circ \Ar(-)$ is a fully faithful left adjoint of the forgetful functor. It remains to identify the essential image of the left adjoint.

    For any coefficient  functor $\bm{C}_f$ the coefficient lift $\fact\circ \Ar(\bm{C}_f)$ preserves identity morphisms. Checking the condition in \Cref{rem:descrp-orb-strict} we see that $\fact\circ \Ar(\bm{C}_f)$ is moroever Orb-strict (use that $\perpAff$ is right cancellative). 
	Conversely, suppose we are given an Orb-strict coefficient lift $\widetilde{\bm{C}}_f$. By \Cref{lem:bousfield-adjunction-detection}, it lies in the essential image of the fully faithful left adjoint, if and only if, $\epsilon_C$ evaluates to an equivalence at any 
    $$(\Bgl{\alpha}\colon \Bgl{H}\to \Bgl{G} ) \in \Ar^{\ff}(\Glo_{\cF}).$$
    To check this we unravel our construction.
    The morphism from $\id_{\Bgl{H}}$ to $\Bgl{\alpha}$ in \eqref{eq:map-from-const-to-id} is $t$-coCartesian over the faithful morphism $\Bgl{\alpha}$, so its image under $\widetilde{\bm{C}}_f$ is coCartesian. Thus the top arrow of the right-hand square in the rectangle \eqref{eq:inserting-identity-in-arrows} belongs to $\perpAff$. Since the right vertical arrow is affine, the square exhibits $\widetilde{\bm{C}}_f(\alpha)$ as the affinization of $\bm{C}_f(\alpha)$. By uniqueness of factorization, $\epsilon_C$ evaluates to an equivalence at $\Bgl{\alpha}$, as required.
\end{proof}
\begin{remark}\label{remark:works-for-all-fact-systems}
    The arguments and definitions used to show that $$\FamCohFOrb\to \Fun(\Glo_{\cF}, \Stk)$$ is an equivalence of categories didn't use any special properties of the categories $\Glo_{\cF}$ and $\Orb_{\cF}$. In fact, they work for any two categories $\cD_1=\Glo_{\cF}$ and $\cD_2=\Stk$, each equipped with an orthogonal factorization system with right class $\cR_1=\Orb_{\cF}$ and $\cR_2=\aff$. 
\end{remark}
We are now in a good position to describe an inverse of the functor $(\bm{C}_f,\bH_{\bullet}(-,C))\mapsto \bm{C}_f$. The following gives a formal construction, whose effect on objets we then unravel in \Cref{subsec:describing-famcoh}.
\begin{construction}\label{constr:family-cohomology-theory}
   We apply \Cref{remark:works-for-all-fact-systems} to replace $\Glo_{\cF}$ by $\SpcglF\coloneqq \cP(\Glo_{\cF})$ equipped with the induced faithful-quotient factorization system \citeDef{3.13}{GLP}; we again observe that we only need $\cF$ to be closed under subgroups (\Cref{thm:fact-symstem-on-Glo}). For any coefficient functor $\bm{C}_f\colon \Glo_{\cF}\to \Stk$ we obtain a unique lax natural transformation 
    \[
        (\SpcglF^{\ff})_{/\cX}  \xRightarrow{\lax}\aff_{/\Lan \bm{C}_f(\cX)},\qquad \cX\in \SpcglF
    \]
    over the Yoneda extension $\Lan \bm{C}_f\colon \SpcglF\to \Stk$, that is strict on faithful morphism and preserves terminal objects. By the analog of \Cref{prop:section-of-unstraightening-of-lax-into-composite} applied in this situation, we observe that upon straigthening the lax natural transformation is naturally given by the composite functor
    \[
        \Ar^{\ff}(\SpcglF)\too[\Ar(\Lan \bm{C}_f)] \Ar(\Stk)\too[\fact]\Ar^{\aff}(\Stk),
    \]
    which is a lift of $\Lan \bm{C}_f$ along the target functors.
    We restrict to $\cX\in \Glo_{\cF}\subseteq \SpcglF$ to obtain a lax natural transformation 
    \begin{equation}
         \Spc_{\bullet}  \xRightarrow{\lax}\aff_{/ \bm{C}_f}(\bullet)\quad \text{of functors } \Glo_{\cF}\to \Catl\text{ over }\bm{C}_f, \label{eq:construction-of-fam-coh-lax}
    \end{equation}
     where we used \citeThm{3.15}{GLP} to identify $\Spc_G\simeq (\SpcglF^{\ff})_{/\Bgl{G}}$.  Unraveling the construction, for each $G\in \Glo_{\cF}$ the functor $
        \Spc_G \to \aff_{/\bm{C}_f(G)}$
    is given by the composite functor
    \[
        \Spc_G\too[\Lan \bm{C}_f\circ (-)_{\sslash G}] \Stk_{/\Lan \bm{C}_f(\pt_{\sslash G})} =\Stk_{/\bm{C}_f(G)} \too \aff_{/\bm{C}_f(G)},
    \]
    where the final functor is the left adjoint of the inclusion. In particular, this functor preserves small colimits.
    Passing to mates and restricting \eqref{eq:construction-of-fam-coh-lax} to compact equivariant spaces, as in the proof of \Cref{prop:passing-to-mates-in-fam-coh}, we obtain a family cohomology theory in the sense of \Cref{defn:family-of-cohomology-theories-in-aff-ctxt}, i.e.\ an oplax natural transformation
    \[
        \Spc_{\bullet}^{\omega}  \xRightarrow{\oplax}\aff_{/ \bm{C}_f(\bullet)} \quad \text{ of functors }\Glo_{\cF}^{\op}\to \Catl,
    \]
   whose mates are equivalences at faithful morphisms and which levelwise preserves terminal objects and finite colimits.
    This construction, gives a section of the forgetful functor
    \[
        \FamCohF\too \Fun(\Glo_{\cF},\Stk)^{\op}, \quad (\bm{C}_f,\bH_{\bullet}(-,C))\mapsto \bm{C}_f
    \]
    and, consequently, is an equivalence of categories by \Cref{prop:affine-cohomology-theories}. 
\end{construction}
\subsubsection{Computing the cohomology theory associated to a coefficient functor}\label{subsec:describing-famcoh}
\begin{definition}
Given $\bm{C}_{f}\colon \Glo_{\cF}\to \Stk$, we use the notation of \Cref{not:Beck-Chevalley} to denote the unique object of $\CohoDF$ lifting $\bm{C}_{f}$.
\end{definition}
In this \Cref{subsec:describing-famcoh} we provide a concrete description of the oplax natural transformation $\bH_{\bullet}(-,C)$ by unraveling its construction \ref{constr:family-cohomology-theory}.

	\medskip
	\noindent\textbf{1. Setup.}
	We denote by 
	\[ \Lan \bm{C}_{f}\colon \Spc_{\cF\!\hyphenglobal} \to \Stk \] 
	the Yoneda extension of $\bm{C}_{f}$ to $\cF$-global anima.
	
	\medskip
	\noindent\textbf{2. Pointwise Identification.}
	By \Cref{defn:family-of-cohomology-theories-in-aff-ctxt}, for an injective morphism $\alpha\colon H \to G$ in $\cF$, the Beck-Chevalley transformation of $Q_{\alpha}$ induces an equivalence 
    \[T_{\alpha}\colon L_{{\bm{C}_f}(G)} \bm{C}_{f}(H) \iso \bH_{G}(G/H,C) \qin \aff_{/\bm{C}_{f}(G)},\]
    where $L_{\bm{C}_{f}(G)}$ is the left adjoint to the inclusion $\aff_{/\bm{C}_{f}(G)}\subseteq  \Stk_{/\bm{C}_{f}(G)}$ (cf. \Cref{rmk:fact-syst-base-change}).
	Unraveling \Cref{constr:family-cohomology-theory}, these equivalences assemble into a natural equivalence of functors $\Orb_G\to\aff_{/\bm{C}_{f}(G)}$. By the universal property of Yoneda extension, this extends uniquely to an equivalence of functors $\Spc_G^{\omega} \to \aff_{/\bm{C}_{f}(G)}$:
	\begin{equation}\label{eq:equivalence-lan-f-coho}
		L_{\bm{C}_{f}(G)} \circ (\Lan \bm{C}_{f}) \circ (-)_{\sslash G} \xRightarrow{\;\simeq\;} \bH_{G}(-,C),
	\end{equation}
	where $(-)_{\sslash G}\colon \Spc_G \to \Spc_{\cF\!\hyphenglobal}$ is the global orbit functor from \Cref{eq:global-orbit-functor}. 
	
	\medskip
	\noindent\textbf{3. The Oplax Structure.} 
	Let $V\colon G \to K$ be a morphism in $\cF$ and $X \in \Spc_K^{\omega}$ a compact $K$-space. The pullback square in $\Spc_{\cF\!\hyphenglobal}$ (left) induces a commutative square in $\Stk$ (right) via $\Lan \bm{C}_{f}$:
	\[
	\begin{tikzcd}[cramped, column sep=small]
		{(V^*X)_{\sslash G}} \arrow[r] \arrow[d] \arrow[dr, "\lrcorner"{anchor=center, pos=0.125}, draw=none] & {X_{\sslash K}} \arrow[d] \\
		{\Bgl{G}} \arrow[r, "V"'] & {\Bgl{K}}
	\end{tikzcd}
	\quad \xrightarrow{\Lan \bm{C}_{f}} \quad
	\begin{tikzcd}[cramped, column sep=small]
		{\Lan \bm{C}_{f}((V^*X)_{\sslash G})} \arrow[r] \arrow[d] & {\Lan \bm{C}_{f} ( X_{\sslash K})} \arrow[d] \\
		{\bm{C}_{f}(G)} \arrow[r, "V"'] & {\bm{C}_{f}(K)}
	\end{tikzcd}
	\]
	Applying the factorization functor $\fact\colon \Ar(\Stk)\to \Ar^{\aff}(\Stk)$ from \Cref{lem:convserse-of-local-to-global} to the vertical morphisms provides the diagram
	\begin{equation}\label{diag:lax-structure-via-Kan-extension}
		\begin{tikzcd}[cramped]
			{(\Lan \bm{C}_{f})((V^*X)_{\sslash G})} && {(\Lan \bm{C}_{f})(X_{\sslash K})} \\
			{\bH_G(V^*X,C)} && {\bH_K(X,C)} \\
			{\bm{C}_{f}(G)} && {\bm{C}_{f}(K),}
			\arrow[from=1-1, to=1-3]
			\arrow[from=1-1, to=2-1]
			\arrow[from=1-3, to=2-3]
			\arrow[from=2-1, to=2-3]
			\arrow[from=2-1, to=3-1]
			\arrow[from=2-3, to=3-3]
			\arrow["V"', from=3-1, to=3-3]
		\end{tikzcd}
	\end{equation}
	where the map $\bH_G(V^*(X),C) \to \bH_K(X,C) \times_{\bm{C}_{f}(K)} \bm{C}_{f}(G)$ induced by the lower square is exactly the oplax structure map $Q_{V}(X)$ of the oplax natural transformation $\bH_{\bullet}(-,C)$.
    
	\medskip
	\noindent\textbf{4. Morphisms of family cohomology theories} 
    Let $\bm{D}_f\colon \Glo_{\cF}\to \Stk$ be another coefficient functor and let $f\colon \bm{C}_f\to \bm{D}_f$ be a natural transformation. We obtain a unique morphism 
    \[
		\tilde{f}\colon (\bm{D}_f,\bH_{\bullet}(-,D))\to (\bm{C}_{f},\bH_{\bullet}(-,C))
	\]
	in $\FamCohF$ lifting $f^{\op}$. The morphism $\tilde{f}$ constists of $f$ and, additionally, of natural transformations filling the triangles
    \begin{equation}\label{eq:lax_morphism-at-G}
    \begin{tikzcd}[cramped]
    	& {\An^\omega_G} & \\
    	{\aff_{/\bm{D}_f(G)}} && {\aff_{/\bm{C}_f(G)}}
    	\arrow["{\bH_{G}(-,D)}"', from=1-2, to=2-1]
    	\arrow[""{name=0, anchor=center, inner sep=0}, "{\bH_{G}(-,C)}", from=1-2, to=2-3]
    	\arrow["{f^*}"', from=2-1, to=2-3]
    	\arrow[ Rightarrow, from=0, to=2-1, shorten = 4mm]
    \end{tikzcd}
    \end{equation}
    naturally in $\Bgl{G}\in \Glo_{\cF}$.  Let $G\in \cF$. We give a more direct description of the natural transformation
    \begin{align}
		\tilde{f}_G\colon \bH_{G}(-,C) \Longrightarrow f_G^*\bH_G(-,D) \label{eq:morphism-of-families-at-G}
	\end{align}
	of functors $\Spc_G^{\omega} \to \aff_{/\bm{C}_f(G)}$. 
    Let $X\in \Spc_G^{\omega}$. Note that the natural transformation $f\colon\Lan \bm{C}_{f}\to \Lan \bm{D}_f$ induces a commutative diagram
    \[\begin{tikzcd}[cramped]
    	{\Lan \bm{C}_f(X_{\sslash G})} && {\Lan \bm{D}_f(X_{\sslash G})} \\
    	{\bH_G(X,C)} && {\bH_G(X,D)} \\
    	{\bm{C}_f(G)} && {\bm{D}_f(G)}
    	\arrow["{\Lan f(X_{\sslash G})}"', from=1-1, to=1-3]
    	\arrow["{\in \perpAff}", from=1-1, to=2-1]
    	\arrow["{\in\perpAff}", from=1-3, to=2-3]
    	\arrow[from=2-1, to=2-3]
    	\arrow["{\in \aff}", from=2-1, to=3-1]
    	\arrow["{\in \aff}", from=2-3, to=3-3]
    	\arrow["{f_G}", from=3-1, to=3-3]
    \end{tikzcd}\]
	in $\Stk$. Then, the natural transformation \eqref{eq:morphism-of-families-at-G} evaluates at $X$ to the map
    \[
         \bH_G(X,C)\too    \bH_G(X,D)\times_{\bm{D}_f(G)}\bm{C}_f(G)\qin \aff_{/\bm{C}_f(G)}
    \]
    induced by the lower square.
    Indeed, if we unravel \Cref{constr:family-cohomology-theory} we see that the adjoint map $(f_G)_*\bH_G(X,C)\to \bH_G(X,D)$ is the map induced by $\Lan \bm{C}_f(X_{\sslash G})\to\Lan \bm{D}_f(X_{\sslash G}) $ upon reflection into $\aff_{/\bm{D}_f(G)}$.
\subsubsection{When is a coefficient functor $\cT$-oriented?}
The following is not used in the article but we think it might be of independent interest. Especially, in the case of $\Stk=\CAlg(\PrLst)^{\op}$, where the result is closely connected to the definition of genuine global $2$-rings \cite{GLP}.
Throughout this subsubsection, we let $\cF$ be a full subcategory of compact Lie groups closed under subgroups and $\cT\subseteq \cF$ a full subcategory.
We want to describe the image of the composite functor
$$\FamCohFTori \too[\subset] \FamCohF \isoo \Fun(\Glo_{\cF},\Stk)^{\op}.$$
This functor is faithful. 
To describe its image on objects, we find a condition  for when the family of cohomology theories associated with a coefficient functor $\bm{C}_f\colon \Glo_{\cF}\to \Stk$ is $\cT$-oriented in the sense of \Cref{defn:family-of-cohomology-theories-oriented}.
To formulate the answer entirely in terms of the coefficient functor $\bm{C}_f$, we introduce the following notion.
\begin{definition}
    We say that a commutative square 
    \[\begin{tikzcd}[cramped]
    	{\cY'} & \cY \\
    	{\cX'} & \cX
    	\arrow[from=1-1, to=1-2]
    	\arrow[from=1-1, to=2-1]
    	\arrow[from=1-2, to=2-2]
    	\arrow[from=2-1, to=2-2]
    \end{tikzcd}\] 
    in $\Stk$ becomes \tdef{cartesian upon vertical affinization} if the lower square in the induced diagram 
    \[\begin{tikzcd}[cramped]
    	{\cY'} & \cY \\
    	{\cA'} & \cA \\
    	{\cX'} & \cX
    	\arrow[from=1-1, to=1-2]
    	\arrow["{\perpAff\ni}"', from=1-1, to=2-1]
    	\arrow["{\in\perpAff}", from=1-2, to=2-2]
    	\arrow[from=2-1, to=2-2]
    	\arrow["{\aff\ni}"', from=2-1, to=3-1]
    	\arrow["{\in\aff}", from=2-2, to=3-2]
    	\arrow[from=3-1, to=3-2]
    \end{tikzcd}\]
    is cartesian in $\Stk$. 
\end{definition}
\begin{example}
    By \Cref{prop:affine-pullbacks} and the pasting law for Beck-Chevalley transformations a square in $\oAff=\CAlg(\PrLst)^{\op}$ is cartesian upon vertical affinization if and only if the Beck-Chevalley transformation, obtained from passage to vertical right adjoints, evaluates to an equivalence at the monoidal unit. 
\end{example}
\begin{proposition}\label{prop:when-coefficient-functor-is-oriented}
	The image of the faithful functor 
    \[
        \FamCohFTori \too \Fun(\Glo_{\cF},\Stk)^{\op}
    \]
    consists precisely 
    \begin{enumerate}[label=(\roman*)]
        \item\label{item:when-coefficient-functor-is-T-oriented} of those coefficient functors $\bm{C}_f\colon \Glo_{\cF}\to \Stk$ such that 
        \begin{enumerate}
            \item $\Lan\bm{C}_f$ sends any cartesian square 
        \[\begin{tikzcd}[cramped]
        	\cX & {\Bgl{H}} \\
        	{\Bgl{T'}} & {\Bgl{T}}
        	\arrow[from=1-1, to=1-2]
        	\arrow[from=1-1, to=2-1]
        	\arrow["\lrcorner"{anchor=center, pos=0.125}, draw=none, from=1-1, to=2-2]
        	\arrow["\alpha", from=1-2, to=2-2]
        	\arrow["V"', from=2-1, to=2-2]
        \end{tikzcd}\]
        of $\cF$-global \spacesb with $\alpha\colon H\into T$ in $\Orb_{\cF}$ and $V\colon T'\to T$ in $\cT$ to a square that becomes cartesian upon vertical affinization; 
        \item and for every $T\in\cT$ and every pair of subgroup inclusions $H_1,H_2\into T$, the pullback square defining $\Bgl{H_1}\times_{\Bgl{T}}\Bgl{H_2}$ is sent to a cartesian square by the composite of $\Lan\bm{C}_f$ followed by the factorization functor $\Stk_{/\bm{C}_f(T)}\to \aff_{/\bm{C}_f(T)}$.
        \end{enumerate}
        \item of those morphisms of coefficient functors $f\colon \bm{C}_f\to \bm{D}_f$ such that for injective morphism $\alpha\colon H\to T$ in $\cF$ with $T\in \cT$ the square 
        \[\begin{tikzcd}[cramped]
        	{\bm{C}_f(H)} & {\bm{D}_f(H)} \\
        	{\bm{C}_f(T)} & {\bm{D}_f(T)}
        	\arrow["{f_H}"', from=1-1, to=1-2]
        	\arrow[from=1-1, to=2-1]
        	\arrow[from=1-2, to=2-2]
        	\arrow["{f_T}", from=2-1, to=2-2]
        \end{tikzcd}\]
        becomes cartesian upon vertical affinization.
    \end{enumerate}
\end{proposition}
We will be brief in the proof, since the arguments are similar to the special case of abelian compact Lie groups discussed in \Cref{sec_3:Families_of_Cohomology_Theories}.
\begin{proof}
      Let $\bm{C}_f$ be a coefficient functor.
	  We need to show that the family cohomology theory associated to $\bm{C}_f$ is $\cT$-oriented (\Cref{defn:family-of-cohomology-theories-oriented}) if and only if 
	  the two conditions of \ref{item:when-coefficient-functor-is-T-oriented} hold.
	  For each morphism $V\colon T'\to T$ in $\cT$, the two functors compared by $Q_V$ preserve finite colimits, by \Cref{lem:pullback-of-affines-preserves-finite-colimits}. 
	  So, it suffices to check whether $Q_V$ is an equivalence on the orbit of any closed subgroup $H\le T$. 
	  By the discussion in \Cref{subsec:describing-famcoh}, the transformation $Q_V$ evaluates to an equivalence at $T/H$ precisely when the square depicted in this proposition becomes cartesian upon affinization. 
	  Similarly, for each $T\in \cT$ the functor $\bH_{T}(-,C)$ preserves finite products of compact $T$-spaces if and only if it preserves binary products of orbits.
      Recall that $(T/H_1\times T/H_2)_{\sslash T}$ identifies with $\Bgl{H_1}\times_{\Bgl{T}}\Bgl{H_2}$, compatibly with the projections, so that $\bH_{T}(-,C)$
	  preserves the product of the two orbits if and only if the second condition of \ref{item:when-coefficient-functor-is-T-oriented} is satisfied, cf. \Cref{eq:equivalence-lan-f-coho}.

	  Let $f\colon \bm{C}_f\to \bm{D}_f$ be a morphism of coefficient functors. 
	  We need to show that the natural transformation in \Cref{eq:morphism-of-families-at-G} is an equivalence for all $T\in \cT$ if and only if the second condition of this proposition holds.
	  We again reduce to checking this natural transformation evaluates to an equivalence on all orbits $T/H$. But, as explained in \Cref{subsec:describing-famcoh} the natural transformation evaluates to an equivalence at $T/H$ precisely if the depicted square becomes cartesian upon vertical affinization.
\end{proof}

\section{Stacks on large sites}\label{sec:stacks-on-large-site}
In this appendix we recall a convenient setup for algebraic geometry. We will recall properties of sheaf categories, with the twist that our Grothendieck topologies are allowed to be defined on large categories. The suitable locally small replacement of sheaves is called stacks.

We will generally apply this theory to the étale and flat topology, but strive to work in complete generality. We begin by recalling basic properties of the category of stacks. Then we study when a presheaf is representable by a stack. We also study properties of morphisms that are stable under base-change and local on the target. 

Finally, we apply this theory to affine morphisms of stacks. We prove that affine morphisms form the right class of an orthogonal factorization system on stacks, whenever the Grothendieck topology satisfies an effective version of subcanonicity (\Cref{defn:objects-of-C-satisfy-descent}). We will apply these results to nonconnective spectral algebraic geometry in \Cref{secC_sag}.
\subsection{Basic properties of stacks}\label{subsec:basic-properties-of-stk}
In this section, we consider a subcanonical\footnote{Recall that a Grothendieck topology $\tau$ on $\cC$ is subcanonical if the Yoneda embedding $\cC \to  \Fun(\cC^{\op},\Spc)$
factors through $\tau$-sheaves.} Grothendieck pre-topology $\tau$ on a locally small category $\cC$ with finite limits. These categorical hypotheses hold, for example, if $\cC^{\op}$ is presentable.

By \citeProp{2.1.2.2}{balderrama2025affinenessreconstructioncomplexperiodicgeometry} there is a fully faithful functor $\Spec\colon \cC\to \Stk_{\tau}(\cC)$ characterized by the universal property:
\begin{proposition}\label{prop:universal-property-of-stacks}
	For any category $\cD$ with small limits, restriction along $\Spec\colon \cC\to \Stk_{\tau}(\cC)$ induces a fully faithful embedding 
	\[
	\Fun^R(\Stk_{\tau}(\cC)^{\op}, \cD) \too \Fun(\cC^{\op},\cD)
	\]
	with essential image spanned by the $\tau$-sheaves $\cC^{\op}\to \cD$.
\end{proposition}
The category of \mdef{$\tau$-stacks} is convenient because of its categorical properties. For example, $\Stk_{\tau}(\cC)$ is locally small, admits finite limits and small colimits, and any object of $\Stk_{\tau}(\cC)$ is a colimit of a small diagram in $\cC$. Most importantly, $\Stk_{\tau}(\cC)$ satisfies \emph{descent}, i.e. the functor $\Stk_{\tau}(\cC)^{\op}\to \Catl$ sending $X$ to $\Stk_{\tau}(\cC)_{/X}$ preserves small limits. In particular, in $\Stk_{\tau}(\cC)$ coproducts are disjoint and groupoids are effective. These facts are all directly taken from \citeSec{2.1}{balderrama2025affinenessreconstructioncomplexperiodicgeometry}. The following fact is of a similar spirit:
\begin{proposition}\label{prop:left-adjoint-of-Spec}
    If $\cC$ admits small colimits, then the fully faithful functor $\Spec\colon \cC\to \Stk_{\tau}(\cC)$ admits a left adjoint.
\end{proposition}
\begin{proof}
    The identitity functor $\id\colon \cC^{\op}\to \cC^{\op}$ is a $\tau$-sheaf if and only if $\Map_{\cC}(\id(-),x)\colon \cC^{\op}\to \Spc$ is a $\tau$-sheaf for all $x\in \cC$. This holds, as we assumed $\tau$ to be subcanonical. By the universal property of stacks \ref{prop:universal-property-of-stacks} we get a small colimit preserving functor $\Gamma\colon \Stk_{\tau}(\cC)\to \cC$ that restricts along $\Spec$ to the identitity functor. It suffices to show that for any $X\in \Stk_{\tau}(\cC)$ the functors 
    \[
        \Map_{\cC}(\Gamma(X),-) \qquad \text{and}\qquad \Map_{\Stk_{\tau}(\cC)}(X,\Spec(-))
    \]
    are naturally equivalent. By \citeCor{ 2.1.2.7}{balderrama2025affinenessreconstructioncomplexperiodicgeometry} we can choose a small diagram $i\mapsto U_i$ in $\cC$ with $X\simeq \colim_i \Spec(U_i)$. We conclude that both functors are naturally equivalent to 
    \[
        \lim_i \Map_{\cC}( \Gamma(\Spec(U_i)), -) \; \simeq  \lim_i \Map_{\cC}(U_i, -) \;\simeq \; \lim_i  \Map_{\Stk_{\tau}(\cC)}(\Spec(U_i),\Spec(-)).\qedhere
    \]
\end{proof}
\begin{notation}
    We call objects in the essential image of $\Spec(-)$ \tdef{affine stacks}. The (opposite of the) left adjoint of $\Spec$ is usually called \tdef{global sections}.
\end{notation}
Many results about $\tau$-stacks relative to a base, can be deduced from absolute case. For this we study slice categories:
\begin{definition}
	Let $\cS=\Spec(R)$ be an affine stack. There is an evident forgetful functor $\cC_{/\cS}\to \cC$, which creates a Grothendieck topology $\tau$ on $\cC_{/\cS}$. 
\end{definition}
\begin{proposition}\label{prop:more-on-descent}
	The inclusion $\cC_{/\cS} \into \Stk_{\tau}(\cC)_{/\cS}$ is a $\tau$-cosheaf and therefore extends to a unique small colimit preserving functor
	\[
		\Stk_{\tau}(\cC_{/\cS}) \too \Stk_{\tau}(\cC)_{/\cS}.
	\]
	This functor is an equivalence of categories.
\end{proposition}
\begin{proof}
	We apply \citeProp{2.1.2.10}{balderrama2025affinenessreconstructioncomplexperiodicgeometry} to the functor $f\colon \cC^{\op}\to \Spc$ represented by $\cS$. Then, $\Map_{\Stk_{\tau}(\cC)}(-,\cS)\colon \Stk_{\tau}(\cC)^{\op}\to \An$ is the limit preserving extension of $f$ and has cartesian unstraightening $\Stk_{\tau}(\cC)_{/\cS}$. So the cited proposition identifies the universal properties of $\Spec\colon \cC_{/\cS}\to \Stk_{\tau}(\cC_{/\cS})$ and $\cC_{/\cS}\to \Stk_{\tau}(\cC)_{/\cS}$.
\end{proof}
\subsection{Stacks are \texorpdfstring{$\tau$}{tau}-small large sheaves}\label{subsec:small-sheaves}
We still work with a locally small category $\cC$ equipped with a subcanonical Grothendieck pretopology. 
The downside of our universal-property-definition of the category of $\tau$-stacks $\Stk_{\tau}(\cC)$ is that it is not immediately clear whether a certain $\tau$-sheaf $\cC^{\op}\to \Spc$ is representable in $\Stk_{\tau}(\cC)$. We work towards a class of $\tau$-sheaves that \emph{are} representable.
\begin{definition}\label{glossary:G117}
    The category of \tdef{large \spaces} $\mdef{\widehat{\Spc}}\subseteq \Catl$ is the full subcategory of the category of large categories spanned by groupoids. We denote by $$\mdef{\widehat{\Shv_{\tau}}(\cC)}\, \subseteq \, \Fun(\cC^{\op}, \widehat{\Spc})$$ the category of $\tau$-sheaves on $\cC$ with values in large \spaces. 
\end{definition}
We will show that the following definition characterizes the class of presheaves that are representable in $\Stk_{\tau}(\cC)$. 
\begin{definition}
    We say that a functor $\cC^{\op}\to \widehat{\Spc}$ is a \mdef{$\tau$-small sheaf} if it is contained in the smallest full subcategory of $\widehat{\Shv}_{\tau}(\cC)$, which is closed under small colimits (computed in $\widehat{\Shv}_{\tau}(\cC)$) and contains the Yoneda image.  
\end{definition}
\begin{theorem}\label{prop:stacks-are-small-sheaves}
    The Yoneda embedding $\cC\to \widehat{\Shv_{\tau}}(\cC)$ extends to a unique small colimit preserving functor
    \[
        \Stk_{\tau}(\cC)\too \widehat{\Shv_{\tau}}(\cC)
    \]
    along $\Spec\colon \cC\to \Stk_{\tau}(\cC)$.
    This functor is fully faithful with essential image the $\tau$-small sheaves. Moreover, this functor sends a $\tau$-stack $\cX\in \Stk_{\tau}(\cC)$ to the $\tau$-sheaf
    \[
        \cC^{\op}\to \widehat{\Spc},\qquad c\mapsto \Map_{\Stk_{\tau}(\cC)}(\Spec(c),\cX)
    \]
    that it represents.
\end{theorem}
\begin{proof}

    By the universal property of stacks, restriction along $\Spec$ defines an equivalence of categories
    \[
        \Spec^*\colon \Fun^{R}(\Stk_{\tau}(\cC)^{\op}, \widehat{\An})\isoo \widehat{\Shv_{\tau}}(\cC).
    \]
    Here the $R$-decoration indicates the full subcategory of \emph{small} limit preserving funtors. We claim that the Yoneda embedding 
    \[
       \mdef{\yo}\colon \Stk_{\tau}(\cC)\intoo \Fun^{R}(\Stk_{\tau}(\cC)^{\op}, \widehat{\An}),\qquad \cX\mapsto \yo(\cX)\coloneqq \Map_{\Stk_{\tau}(\cC)}(-,\cX)
    \]
    preserves small colimits. We show the claim by direct computation. Let $i\mapsto \cX_i$ be a small diagram of $\tau$-stacks. We denote the colimit by $\cX\in \Stk_{\tau}(\cC)$. Let $F\colon \Stk_{\tau}(\cC)^{\op}\to \widehat{\An}$ be a small limit preserving functor. We obtain an equivalence of large \spaces 
    \begin{align*}
        \Map(\yo(\cX),F) \simeq F(\cX) \simeq \lim_i F(\cX_i)\simeq \lim_i \Map(\yo(\cX_i),F) 
    \end{align*}
    Here, the first and last equivalence are an instance of the Yoneda Lemma. The middle equivalence is $F$ preserving a small limit. Because this equivalence is natural in the limit preserving functor $F$, we conclude that $\yo(\cX)$ is a colimit of $i\mapsto \yo(\cX_i)$ in the category of small limit preserving presheaves. It follows from the claim that the composite functor 
    \begin{equation}
        \Stk_{\tau}(\cC)\xhookrightarrow{\;\yo\;} \Fun^{R}(\Stk_{\tau}(\cC)^{\op}, \widehat{\An})\xrightarrow{\Spec^*}\widehat{\Shv}_{\tau}(\cC) \label{eq:Spec-restricted-Yoneda}
    \end{equation}
    preserves small colimits. Since, the second functor is an equivalence, the composite is fully faithful. Moreover, note that the composite functors sends a stack $\cX$ to the restricted Yoneda image $\Map(\Spec(-),\cX)$. 

    Since $\Spec(-)$ is fully faithful, the composite functor \eqref{eq:Spec-restricted-Yoneda} restricts along $\Spec(-)$ to the Yoneda embedding. Now, the universal property of stacks (\Cref{prop:universal-property-of-stacks}) establishes the uniqueness assertion.

    Finally, any $\tau$-stack is a small colimit (computed in $\Stk_{\tau}(\cC)$) of a diagram in $\cC$. Consequently, the essential image of any small colimit preserving extension $\Stk_{\tau}(\cC)\to \widehat{\Shv}_{\tau}(\cC)$ of the Yoneda embedding consists precisely of the $\tau$-small sheaves. 
\end{proof}

\begin{corollary}
    Any $\tau$-small sheaf takes values in \spacesb $\Spc\subseteq \widehat{\Spc}$.
\end{corollary}
\begin{proof}
    The category $\Stk_{\tau}(\cC)$ is locally small, so its Yoneda embedding factors through \spaces. The result follows from \Cref{prop:stacks-are-small-sheaves}. 
\end{proof}
\begin{remark}
    Clearly, a $\tau$-sheaf $\cC^{\op}\to \Spc$ which is small as a presheaf is also $\tau$-small.\footnote{The converse is generally false, but it holds for many sites that arise in practice, for example, if $\cC$ is an accessible site \citeRem{2.1.2.3}{balderrama2025affinenessreconstructioncomplexperiodicgeometry}.} Sometimes this can be checked in practice: If $\cC^{\op}$ is an accessible category, then a presheaf $F\colon \cC^{\op}\to \Spc$ is small if and only if $F$ is accessible, i.e. preserves $\kappa$-filtered colimits for some regular cardinal $\kappa$, see \citeProp{A.2}{Dirac_II}. 
\end{remark}
 \Cref{prop:stacks-are-small-sheaves} implies that the restricted Yoneda embedding 
 $$h_{(-)}\colon \Stk_{\tau}(\cC)\to \Fun(\cC^{\op},\Spc), \qquad \cX\mapsto \Map_{\Stk_{\tau}(\cC)}(\Spec(-),\cX)$$
is fully faithful, i.e. $\Spec\colon \cC\to \Stk_{\tau}(\cC)$ is a \emph{dense} functor. As a convenient consequence, certain embeddings are automatically \emph{unique}.
\begin{corollary}\label{cor:unique-embedding-denseness}
    Let $\cD\subseteq \Stk_{\tau}(\cC)$ be any full subcategory containing the image of $\Spec$. Then, there is a \emph{unique} fully faithful functor $j\colon \cD\to \Stk_{\tau}(\cC)$ with $\Spec \simeq j\circ \Spec$. 
\end{corollary}
\begin{proof}
    The fully faithful functor 
    \[
        	(h_{(-)})_*\colon \Fun(\cD, \Stk_{\tau}(\cC))\too \Fun(\cD, \Fun(\cC^{\op},\Spc))
    \]
    sends $j$ to the restricted Yoneda embedding $d\mapsto \Map_{\Stk_{\tau}(\cC)}(\Spec(-),d)$. The latter is independent of $j$.
\end{proof}

\subsection{Properties of morphisms}\label{subsec:properties-of-morphisms}

In this section explain how to extend properties defined only for maps with affine target to a property for general maps of stacks. These results are surely well-known, but we did not find a reference in the generality we discuss below. We apply this to affine morphisms of stacks in the next section. 

\begin{convention}
    Let $\tau$ be a subcanonical Grothendieck pre-topology on a coaccessible locally small category $\cC$ with finite limits. We abbreviate the category of stacks by $\mdef{\Stk}\coloneqq \Stk_{\tau}(\cC)$.
\end{convention}
\begin{definition}\label{defn:local-on-target-stacks}
    A property $\bP$ of morphisms of stacks that is closed under base-change is called \tdef{$\tau$-local on the target} if for any morphisms of stacks $f\colon \cN\to \cS$ the following condition holds: If there is a set of morphisms of stacks $\{\cS_i\to \cS\}_I$ such that $\sqcup_i \cS_i \to \cS$ is an effective epimorphism and for every $i\in I$ the pullback
        \[
            f_i\colon \cS_i\times_{\cS} \cN\to \cS_i
        \]
        has property $\bP$, then $f$ has property $\bP$. 
\end{definition}
\begin{lemma}\label{prop:extended-property-is-local-on-the-target}
    Let $\bP$ be a property of morphism of stacks that is closed under base-change and $\tau$-local on the target. The following conditions on a morphism of stacks $f\colon \cN\to \cS$ are equivalent:
    \begin{enumerate}[label=(\alph*)]
        \item\label{item:property-by-essential-image} $f$ has property $\bP$.
        \item\label{item:property-on-every-affine} for every $R\in\cC$ and every map $\Spec(R)\to\cS$, the pullback
        \[
            \Spec(R)\times_{\cS}\cN \longrightarrow\Spec(R)
        \]
        has property $\bP$.
        \item\label{item:property-on-cover-by-affines} There is a set of morphisms of stacks $\{\Spec(R_i)\to \cS\}_I$ with affine source such that $\sqcup_i \Spec(R_i)\to \cS$ is an effective epimorphism and for every $i\in I$ the pullback
        \[
            \Spec(R_i)\times_{\cS} \cN\to \Spec(R_i)
        \]
        has property $\bP$.
        \item\label{item:property-on-cover} There is a set of morphisms of stacks $\{\cS_i\to \cS\}_I$ such that $\sqcup_i \cS_i \to \cS$ is an effective epimorphism and for every $i\in I$ the pullback
        \[
            f_i\colon \cS_i\times_{\cS} \cN\to \cS_i
        \]
        has property $\bP$. 
    \end{enumerate}
\end{lemma}
\begin{proof}
    \ref{item:property-by-essential-image}$\Rightarrow$\ref{item:property-on-every-affine} follows because the property $\bP$ is stable under base-change.
    We have \ref{item:property-on-every-affine}$\Rightarrow$\ref{item:property-on-cover-by-affines} because any stack admits an effective epimorphisms from a disjoint union of objects in $\cC$. Indeed, by \citeCor{2.1.2.7}{balderrama2025affinenessreconstructioncomplexperiodicgeometry}, any stack can be written as a small colimit $\cS\simeq \colim_i \Spec(R_i)$ of a diagram in $\cC$, and in this case $\sqcup_i \Spec(R_i)\to \cS$ is an effective epimorphism. 
    We deduce \ref{item:property-on-cover-by-affines}$\Rightarrow$\ref{item:property-on-cover} by setting $\{\cS_i\to \cS\}$ to be the cover $\{\Spec(R_i)\to \cS\}$ we assumed in \ref{item:property-on-cover-by-affines}.
    We have \ref{item:property-on-cover} implies \ref{item:property-by-essential-image} because $\bP$ is $\tau$-local on the target. 
\end{proof}
Here is a characterization for when a property of stacks is local on the target. 
\begin{lemma}\label{lem:stacky-local-on-target-if-limit-preserving}
    The following conditions on a $\bP$ of morphisms of stacks that is closed under base-change are equivalent:
    \begin{enumerate}
        \item $\bP$ is $\tau$-local on the target.
        \item The functor
        \[
            \Stk^{\op}\longrightarrow\Catl,
            \qquad \cS\longmapsto\bP_{/\cS},
        \]
        preserves small limits. Here
        \[
            \bP_{/\cS}\subseteq\Stk_{/\cS}
        \]
        is the \emph{full} subcategory spanned by morphisms having the property $\bP$, and the transition functors are given by base-change.
    \end{enumerate}
\end{lemma}
\begin{proof}
    Let us assume that $\bP$ is $\tau$-local on the target. Let $\cS\simeq \colim_i \cS_i$. By descent, the canonical map $\Stk_{/\cS}\to \lim_i \Stk_{/\cS_i}$ is an equivalence. Consequently, the induced functor $\bP_{/\cS}\to \lim_i \bP_{/\cS_i}$ is fully-faithful. Since $\{\cS_i\to \cS\}_i$ is an effective epimoprhism and $\bP$ is $\tau$-local on the target the functor $\bP_{/\cS}\to \lim_i \bP_{/\cS_i}$ is also essentially surjective. 

    Conversely, suppose $\bP_{/-}$ preserves limits. Let $f\colon \cN\to \cS$ be a morphism of stacks and suppose there is a set of morphisms of stacks $\{\cS_i\to \cS\}_I$ such that $\sqcup_i \cS_i \to \cS$ is an effective epimorphism and for every $i\in I$ the pullback
    \[
        f_i\colon \cS_i\times_{\cS} \cN\to \cS_i
    \]
    has property $\bP$. Then, $\cS$ is the realization of the \v{C}ech nerve of $\sqcup \cS_i \to \cS$. We apply the limit preserving functor $\bP_{/-}$  to this colimit diagram for $\cS$ to learn that $f$ has property $\bP$ if and only if the pullback of $f$ to $\sqcup \cS_i$ has property $\bP$. Indeed, the further pullbacks of $f$ along the \v{C}ech nerve will automatically have property $\bP$, as $\bP$ is closed under further base-change. Since $\bP_{/-}$ and $\Stk_{/-}$ sends coproducts of stacks to products, we conclude that $f$ lies in $\bP_{/\cS}$ if and only if $f_i$ has property $\bP$ for all $i$. Consequently, $\bP$ is $\tau$-local on the target.
\end{proof}
We say that a morphism of stacks $\cS\to \cN$ has affine target, respectively affine source, if $\cN$, respectively $\cS$, is in the image of the fully faithful functor $\Spec\colon \cC\into \Stk$. We define $\Stk_{/\aff}$ to be the full subcategory of $\Ar(\Stk)$ spanned by morphisms with affine target. A \tdef{property of morphism with affine target} is a full subcategory of $\Stk_{/\aff}$.

The universal property of stacks \ref{prop:universal-property-of-stacks} says that any small limit preserving functor $\Stk^{\op}\to \Catl$ restricts along $\Spec$ to a $\tau$-sheaf. We apply this fact in situation of \Cref{lem:stacky-local-on-target-if-limit-preserving} to see that any property of morphisms of arbitrary $\tau$-stacks, which is stable under base change and $\tau$-local on the target, restricts to a property of morphisms with affine target that satisfies the following \Cref{defn:prototypical-property}.  
\begin{definition}\label{defn:prototypical-property}
    A property $\bP$ of morphisms of $\tau$-stacks with affine
    target, which is stable under
    base change along morphisms in $\cC$, is called \tdef{$\tau$-local on the target} if the functor
    \[
        \cC^{\op} \longrightarrow\Catl,
        \qquad R\longmapsto\bP_{/\Spec(R)},
    \]
    is a $\tau$-sheaf. Here
    \[
        \bP_{/\Spec(R)}\subseteq\Stk_{/\Spec(R)}
    \]
    is the full subcategory spanned by morphisms having property $\bP$, and the transition functors are given by base change.
\end{definition}
Our main result is the following:
\begin{theorem}\label{thm:property-extension-result}
    Let $\bP$ be a property of morphisms of $\tau$-stacks with affine target. If $\bP$ is closed under base-change and $\tau$-local on the target, then there exists a unique property $\overline{\bP}$ of morphisms of stacks
    \begin{enumerate}
        \item that is closed under base-change and $\tau$-local on the target, and 
        \item such that a morphism with affine target satisfies property $\overline{\bP}$, if and only, it satisfies property $\bP$.
    \end{enumerate} 
    Moreover, a morphisms of stacks $f\colon \cN\to \cS$ has property $\overline{\bP}$ if and only if for every $R\in\cC$ and every map $\Spec(R)\to\cS$, the pullback
    \[
        \Spec(R)\times_{\cS}\cN \longrightarrow\Spec(R)
    \]
    has property $\bP$.
\end{theorem}
\begin{proof}
    To begin with we note that the final statement immediately follows from the first by \Cref{prop:extended-property-is-local-on-the-target}.
    By the previous lemma, to prove the main statement it suffices to show that restriction along $\Spec$ defines an equivalence between the category of full subfunctors of 
    \[
        \Stk^{\op}\to \Catl, \quad \cS\mapsto \Stk_{/\cS}
    \]
    that preserve small limits and the category of full subfunctors of 
    \[
        \cC^{\op}\to \Catl, \quad R\mapsto \Stk_{/\Spec(R)}
    \]
    that are $\tau$-sheaves. By the universal property of stacks it suffices to show that if $\overline{\bP}(-)\Rightarrow \Stk_{/-} $ is a natural transformation of  small limit preserving functors $\Stk^{\op}\to \Catl$ such that for all $R\in \cC$ the functor $\overline{\bP}(\Spec(R))\to\Stk_{/\Spec(R)}$ is fully faithful, then for all $\cS\in \Stk$ the functor $\overline{\bP}(\cS)\to\Stk_{/\cS} $ is fully faithful, as well. This follows because $\cS$ can be written as a small colimit of affines.
\end{proof}

\subsection{Affine morphisms}\label{sec:affine-morphisms}

Affine morphisms of stacks on $\bE_{\infty}$-rings play an important role in this article. In this appendix we discuss this notion in the following large generality:

\begin{definition}\label{defn:objects-of-C-satisfy-descent}
    Let $\tau$ be a Grothendieck pre-topology on a category $\cC$. We say that \tdef{the objects of $\cC$ satisfy effective $\tau$-descent} if the functor 
    \[
        \cC^{\op}\to \Catl, \qquad R\mapsto \cC_{/R}
    \]
    is a $\tau$-sheaf.
\end{definition}

\begin{remark}
This definition strengthens the subcanonicity of $\tau$, which is equivalent to the limit comparison functor associated to a cover being fully faithful.
\end{remark}

\begin{definition}
    We say that a morphism $\cS\to \Spec(R)$ of stacks with affine target is \tdef{affine} if $\cS\simeq \Spec(S)$ for some $S\in \cC$. 
\end{definition}
Since $\Spec\colon\cC\into \Stk$ is a limit preserving fully faithful functor, affine morphisms are closed under base-change along morphisms in $\cC$. Consequently, the objects of $\cC$ satisfy effective $\tau$-descent, if and only if, affineness is $\tau$-local on the target in the sense of \Cref{defn:prototypical-property}. Let us assume this holds for the rest of this subsection:
\begin{convention}
    We fix a Grothendieck pre-topology $\tau$ on a category $\cC$ such that the objects of $\cC$ satisfy effective $\tau$-descent. 
\end{convention}
\begin{definition}\label{defn:affine-morphism-in-sheaves}
    Following \Cref{thm:property-extension-result} we say that a morphism of stacks $\cS\to \cN$ is affine if for any $R\in \cC$ and map $\Spec(R)\to \cN$ the pullback $\cS\times_{\cN}\Spec(R)\to \Spec(R)$ is affine, i.e. representable in $\cC$.
\end{definition}
\begin{lemma}\label{lem:properties-of-affine-morphisms-general-sheaf-cat}
    The class of affine morphisms of stacks is stable under base-change, composition, satisfies left cancellation, and contains all equivalences. Moreover, whether a morphism is affine can be checked $\tau$-locally on the target in the sense of \Cref{defn:local-on-target-stacks}.
\end{lemma}
\begin{proof}
    Affine morphisms are stable under base-change and $\tau$-local on the target by \Cref{thm:property-extension-result}. Clearly, any equivalence is affine. Pullback pasting, directly implies that affine morphisms are closed under composition.

    We show that affine morphisms satisfy left cancellation. Suppose $f\colon X\to Y$ and $g\colon Y\to Z$ are morphisms such that both $g$ and the composite $h=g\circ f\colon X\to Z$ are affine. Let $\Spec(A)\to Y$ be a map. Then $\Spec(A)\times_Z Y\simeq\Spec(B)$ and $\Spec(A)\times_Z X\simeq \Spec(C)$ for some $B,C\in \cC$. Pullback pasting implies that
	\[ 
	\Spec(A)\times_Y X\isoo \Spec(A)\times_{\Spec(B)}\Spec(C)\osi \Spec(A\times_B C),
	\]
 	so that $f$ is affine, as well.
\end{proof}

We finish this subsection by proving that the affine morphisms form the right class of an factorization system (\Cref{defn:orthogonal-factorization-system}) on the category $\Stk$. 

\begin{theorem}\label{thm:affine-morphisms-are-left-class-of-fact-systems}
    Let $\tau$ be a Grothendieck pre-topology on a category $\cC$ such that \hyperref[defn:objects-of-C-satisfy-descent]{the objects of $\cC$ satisfy effective $\tau$-descent}. If $\cC^{\op}$ is presentable, then the affine morphisms form the right class of an factorization system on the category of stacks $\Stk\coloneqq \Stk_{\tau}(\cC)$.
    
    Moreover, for any $\cS\in \Stk$ the inclusion $\aff_{/\cS}\subseteq \Stk_{/\cS}$ of affine morphisms admits a left adjoint and the category $(\aff_{/\cS})^{\op}$ is presentable.  A morphism $f\colon\cN\to \cS $ lies in the left class if and only the left adjoint $\Stk_{/\cS}\to \aff_{/\cS}$ sends $f$ to an equivalence.
\end{theorem}

\begin{proof}
    Given the local-to-global criterion of  \Cref{lem:local-to-global-factorization-system} and the previous lemma, the claim that the inclusion $\aff_{/\cS}\subseteq \Stk_{/\cS}$ admits a left adjoint for all stacks $\cS\in \Stk$ implies that the affine maps are the right class of a factorization system whose left class is characterized as in the theorem. So it remains to construct the adjoint. 
    
    First assume that $\cS=\Spec(R)$ lies in the essential image of $\cC$. Then, by \Cref{prop:more-on-descent} the inclusion $\aff_{/\cS}\into \Stk_{/\cS}$ identifies with $\Spec\colon \cC_{/R}\into \Stk_{\tau}(\cC_{/R})$. The latter admits a left adjoint by \Cref{prop:left-adjoint-of-Spec}. 
    
    In the general case, we may choose a colimit presentation of $\cS$ by affines, see \citeCor{2.1.2.7}{balderrama2025affinenessreconstructioncomplexperiodicgeometry}. By \Cref{lem:stacky-local-on-target-if-limit-preserving}, the inclusion $\aff_{/\cS}\into \Stk_{/\cS}$ is the induced functor on limits of the inclusion of subfunctors 
    \[
        \aff_{/\Spec(R_i)} \; \xRightarrow{\,\,\subseteq\,\,}\;\Stk_{/\Spec(R_i)}. 
    \]
    Unfortunately this natural transformation is generally not left  adjointable, so a left adjoint on limits is not for free. Instead we argue by observing that the diagram $(\aff_{/\Spec(R_i)})^{\op}\simeq (\cC_{/R_i})^{\op}$ lies in the category of presentable categories and left adjoint functors. Therefore, by \citeProp{5.5.3.13}{HTT}, the limit of this diagram  $$\lim_i (\aff_{/\Spec(R_i)})^{\op}\, \simeq \; (\lim_{i} \aff_{/\Spec(R_i)})^{\op}\; \simeq \; (\aff_{/\cS})^{\op}$$ 
   is again presentable and each projection $(\aff_{/\cS})^{\op}\to (\aff_{/\Spec(R_i)})^{\op}$ admits a right adjoint. Now, the composites 
    \[
        \aff_{/\cS}\to \aff_{/\Spec(R_i)}\into \Stk_{/\Spec(R_i)}
    \]
    form a cone and for each $i$ admit a left adjoint. By \citeCor{1.3}{Horev-Yanovski} the induced functor 
    $$\aff_{/\cS}\to \lim_i \Stk_{/\Spec(R_i)}\simeq \Stk_{/\cS}$$ admits a left adjoint and so we are done. 
\end{proof}

\section{Spectral algebraic geometry}\label{secC_sag}
In this \Cref{secC_sag} we give the necessary background on (non-connective) spectral algebraic geometry to discuss the examples of \Spalsb from \Cref{sec_5examples}. We first recall quasi-coherent sheaves, relative global sections and affine morphisms. Then, we specialize to the étale topology. In the context of étale stacks, we discuss relative (formal) spectral Deligne--Mumford stacks and their quasi-coherent sheaves. 

\subsection{Quasi-coherent sheaves and affine morphisms}\label{subsec:sag-qcoh-context}
To begin we recall nonconnective spectral algebraic geometry after \cite{balderrama2025affinenessreconstructioncomplexperiodicgeometry}. Then, we compute that the affinization of a morphism of stacks $f\colon \cX\to \cS$, as defined before, by taking relative-$\Spec$ of $f_*\unit$. The following is \citeEx{2.1.3.3}{balderrama2025affinenessreconstructioncomplexperiodicgeometry}.
\begin{definition}\label{defn:qcoh-context}
    A \tdef{tautological quasi-coherent sheaf context} $(\cC,\tau)$ is a stable presentably symmetric monoidal category $\cC\in \CAlg(\PrLst)$ together with a Grothendieck pretopology $\tau$ on $\CAlg(\cC)^{\op}$ with respect to which 
    \[
        \CAlg(\cC)\to \CAlg(\PrLst),\qquad R\mapsto \Mod_R(\cC)
    \]
    satisfies descent. 
\end{definition}

\begin{example}\label{exmp:qcoh-context-on-CAlgSp}
	We let $\tau$ be any Grothendieck pretopology on $\CAlg(\Sp)^{\op}$ coarser than the fpqc-topology \citeDef{3.1.1.1}{balderrama2025affinenessreconstructioncomplexperiodicgeometry}. By \citeCor{D.6.3.3}{SAG} the functor $\Mod_{-}(\Sp)$ is a $\tau$-sheaf, so that $(\Sp,\tau)$ is an example of a tautological quasi-coherent sheaf context. 
\end{example}

We fix a tautological quasi-coherent sheaf context $(\cC,\tau)$ for the remainder of the section. 

\begin{lemma}\label{lem:Qcoh-context-is-effective-subcanonical}
    The objects of $\CAlg(\cC)^{\op}$ satisfy effective $\tau$-descent, i.e. the functor $$\CAlg(\cC)\to \Catl,\qquad  R\mapsto \CAlg(\cC)_{R/}$$ is a $\tau$-sheaf. In particular, $\tau$ is subcanonical.
\end{lemma}
\begin{proof}
    This functor is the composite of $R\mapsto \Mod_R(\cC)$ and the limit preserving functor $\CAlg(\PrLst)\to \Catl,\; \cE\mapsto \CAlg(\cE)$. 
\end{proof}
\begin{notation}\label{not:stacks-in-qcoh-context}
    We write $\mdef{\Stk_{\tau}}\coloneqq \Stk_{\tau}(\CAlg(\cC)^{\op})$ for the category of $\tau$-stacks on $\CAlg(\cC)^{\op}$ in the sense of \Cref{subsec:basic-properties-of-stk}. 
\end{notation}
We now define the category of quasi-coherent sheaves associated to any stack:
\begin{definition}\label{defn:qcoh-in-a-qcoh-context}
    We denote the unique small limit preserving extension of $\Mod_{-}(\cC)$ by 
    \[
        \mdef{\QCoh}\colon \Stk_{\tau}^{\op}\too  \CAlg(\PrLst).\; 
    \]
\end{definition}
The results from \Cref{sec:affine-morphisms} apply to $\Stk_{\tau}$:
\begin{corollary}\label{cor:affine-fact-in-tau-qcoh-ctxt}
    The affine morphisms (\Cref{defn:affine-morphism-in-sheaves}) form the right class of an orthogonal factorization system on $\Stk_\tau$. Moreover, whether a morphism is affine can be checked $\tau$-locally on the target. 
\end{corollary}
\begin{proof}
    The assumptions of \Cref{thm:affine-morphisms-are-left-class-of-fact-systems} hold by \Cref{lem:Qcoh-context-is-effective-subcanonical}.  
\end{proof}
In this subsection, we want to describe the interplay between affine morphisms of stacks and quasi-coherent sheaves.
For convenience, we write $\oAff\coloneqq \CAlg(\PrLst)^{\op}$ and recall that the affine morphisms (\Cref{defn:affine-morphism-of-2-rings}) in $\oAff$ again form the right class of a factorization system. 
\begin{lemma}\label{lem:affine-base-change-for-qcoh-context}
    If $f\colon \cX\to \cY$ is an affine morphism in stacks, then $f^*\colon\QCoh(\cY)\to \QCoh(\cX)$ is affine in $\oAff$. Moreover, $\QCoh$ satisfies affine base-change, 
    i.e. for any cartesian square in $\Stk$, in which two opposite arrows are affine, the image under $\QCoh$ is cartesian in $\oAff$, as well. 
\end{lemma}
\begin{proof}
    This is \citeProp{2.2.2.5}{balderrama2025affinenessreconstructioncomplexperiodicgeometry} and \citeProp{2.2.1.11}{balderrama2025affinenessreconstructioncomplexperiodicgeometry}. 
\end{proof}
Consequently, $\QCoh$ restricts to a natural transformation 
\[
    \QCoh\colon \aff_{/\cS}\Rightarrow \aff_{/\QCoh(\cS)}\simeq \CAlg(\QCoh(\cS))^{\op} 
\]
of small limit preserving functors $\Stk^{\op}\to \Catl$. 
This natural transformation is an equivalence because it restricts to the equivalence 
\[
     \CAlg_R(\cC)^{\op} \Rightarrow \CAlg(\Mod_R(\cC))^{\op} \qquad \text{along} \; \Spec\colon \CAlg^{\op} \into \Stk.
\]
For a more detailed argument, see \citeThm{2.2.3.1}{balderrama2025affinenessreconstructioncomplexperiodicgeometry}. We record the result:
\begin{lemma}
    For any $\cS\in \Stk_{\tau}$ the functor $\QCoh$ restricts to affine morphisms on slice categories $\aff_{/\cS} \to \aff_{/\QCoh(\cS)}$. This is an equivalence and natural in $\cS$.
\end{lemma}
Let $\Spec_{\cS}\colon \CAlg(\QCoh(\cS))^{\op}\simeq \aff_{/\cS}$ denote the inverse equivalence. If $f\colon \cX\to \cS$ is a morphism of stacks, we want to prove that there is a (necessarily) unique factorization of $f$ as 
\[
	 \cX\too[\in \prescript{\perp}{}{\aff}] \Spec_{\cS}(f_*\unit) \too[\in \aff] \cS,
\]
where $\cX\to \Spec_{\cS}(f_*\unit)$ is left orthogonal to all affine morphisms of stacks. We already established that the affine morphisms form the right class of a factorization system (\Cref{cor:affine-fact-in-tau-qcoh-ctxt}). By \Cref{lem:local-to-global-factorization-system}.\ref{item:adjunction-unit-in-left-orthogonal}, it remains to identify the left adjoint of the inclusion $\aff_{/\cS}\subseteq {\Stk_{\tau}}_{/\cS}$ with $f\mapsto \Spec_{\cS}(f_*\unit)$. This is achieved by \Cref{prop:affine-factorization-compatible-with-qcoh}, because in the following square the left adjoint of the right vertical morphism is $f\mapsto f_*\unit $ (cf. \Cref{rec:taking-modules-as-left-adjoint}).
\begin{proposition}\label{prop:affine-factorization-compatible-with-qcoh}
    For any stack $\cS$ the square 
    \[\begin{tikzcd}[cramped]
    	{{\Stk_{\tau}}_{/\cS}} && {\oAff_{/\QCoh(\cS)}} \\
    	{\aff_{/\cS}} && {\aff_{/\QCoh(\cS)}}
    	\arrow["\QCoh", from=1-1, to=1-3]
    	\arrow[hook, from=2-1, to=1-1]
    	\arrow["\simeq"', from=2-1, to=2-3]
    	\arrow[hook', from=2-3, to=1-3]
    \end{tikzcd}\]
    is vertically left adjointable. 
\end{proposition}
\begin{proof}
    The adjoints exists because the affine morphisms form the right class of an orthogonal factorization system in both cases.

    Let us abbreviate $\QCoh$ by $\mathrm{Q}$. Consider a morphism $f\colon \cX\to \cS$ and an affine morphism $a\colon \cA\to \cS$. We claim that $\mathrm{Q}$ induces an equivalence 
    \begin{align*}
         \mathrm{Q}\colon \;\Map_{{\Stk_{\tau}}_{/\cS}}(f, a)\too \Map_{\oAff_{/\mathrm{Q}(\cS)}}(\mathrm{Q}(f), \mathrm{Q}(a))
    \end{align*}
    on mapping \spaces. Pulling back along $f$, we might equivalently show that $\mathrm{Q}$ induces an equivalence
    \begin{align*}
        \mathrm{Q}\colon \Map_{{\Stk_{\tau}}_{/\cX}}(\id_{\cX}, f^*a)\too \Map_{\oAff_{/\mathrm{Q}(\cX)}}(\id_{\mathrm{Q}(\cX)}, \mathrm{Q}(f)^*\mathrm{Q}(a)).
    \end{align*}
    The morphism $f^*a$ is affine and $\mathrm{Q}$ preserves affine pullbacks $\mathrm{Q}(f^*a)\simeq \mathrm{Q}(f)^*\mathrm{Q}(a)$ by \Cref{lem:affine-base-change-for-qcoh-context}. The claim follows as $\mathrm{Q}$ restricts to a fully-faithful functor on $\aff_{/\cX}$. 

    We denote the vertical adjoints by $L_{\cS}$ and $L_{\mathrm{Q}\cS}$, respectively. A diagram chase shows that the composite map
    \begin{align*}
        \Map_{\aff_{/\mathrm{Q}(\cS)}}(\mathrm{Q}(L_{\cS}(f)),\mathrm{Q}(a))&\simeq \Map_{{\Stk_{\tau}}_{/\cS}}(f,a)\too[\mathrm{Q}] \Map_{\oAff_{/\mathrm{Q}(\cS)}}(\mathrm{Q}(f), \mathrm{Q}(a)) \\&\simeq \Map_{\aff_{/\mathrm{Q}(\cS)}}(L_{\mathrm{Q}\cS}(\mathrm{Q}(f)), \mathrm{Q}(a))
    \end{align*}
    is precomposition by the Beck-Chevalley map $L_{\mathrm{Q}\cS}(\mathrm{Q}(f))\to \mathrm{Q}(L_{\cS}(f))$. By the claim, the functor $\Map_{\aff_{/\mathrm{Q}(\cS)}}(-,\mathrm{Q}(a))$ inverts this Beck-Chevalley map. Since, $\mathrm{Q}$ is essentially surjective on affine morphisms, the result follows by the Yoneda Lemma.
\end{proof}
In \Cref{conv:affine-context} we gave a list of axioms for an algebro-geometric context with affine factorization that is suitable for the arguments of the paper. These axioms essentially summarize the properties of stacks we so-far discussed in this subsection.
\begin{proposition}\label{prop:stacks-are-affine-ctxt}
   Let $(\cC,\tau)$ be a tautological quasi-coherent sheaf context. The triple $(\Stk_{\tau}, \aff,\QCoh)$ satisfies the axioms of \Cref{conv:affine-context}.
\end{proposition}
\begin{proof}
    This is immediate from \Cref{lem:affine-base-change-for-qcoh-context} and \Cref{prop:affine-factorization-compatible-with-qcoh}.   
\end{proof}
\subsection{Étale and (formal) spectral Deligne-Mumford stacks}
In the body of the article, we mainly work with the étale topology. The reason is that the theory of (formal) spectral Deligne-Mumford stacks was extensively treated in the literature \cite{SAG} and this theory embeds nicely into étale stacks. In this section, we revisit this embedding and its effect on quasi-coherent sheaves. 
We begin by recalling the étale topology on (non-connective) $\bE_{\infty}$-rings.
\subsubsection{Revisiting the étale topology}
Recall that a morphism of $\bE_{\infty}$-rings $R\to S$ is \tdef{étale} if it is flat and $\pi_0(R)\to \pi_0(S)$ is étale. This induces compatible Grothendieck pre-topologies on affine schemes $\CAlg(\Sp)^{\op}$, connective affine schemes $\CAlg(\Sp_{\ge 0})^{\op}$ and classical affine schemes $\CAlg(\Sp^{\heart})^{\op}$, where $\{R\to R_i\}_{i\in I}$ is a cover if there is a finite subset $J\subseteq I$ such that $R\to \prod_{i\in J} R_i$ is faithfully flat and étale.

The passage between these sites works exactly as discussed in \citeSec{3.1.1}{balderrama2025affinenessreconstructioncomplexperiodicgeometry}:
\begin{proposition}
    The adjunctions 
    \[\begin{tikzcd}[cramped]
    	{\CAlg(\Sp^{\heart})} & {\CAlg(\Sp_{\ge 0})} & {\CAlg(\Sp)}
    	\arrow[from=1-1, to=1-2]
    	\arrow["{\tau_{\le 0}}"', shift right=3, from=1-2, to=1-1]
    	\arrow[from=1-2, to=1-3]
    	\arrow["{\tau_{\ge 0}}", shift left=3, from=1-3, to=1-2]
    \end{tikzcd}\]
    extend to adjunctions between the categories of stacks for the étale topology
    \begin{equation}\label{diag:connective-stacks}\begin{tikzcd}[cramped]
    	{\Stk^{\heart}_{\et}} & {\Stk^{\cn}_{\et}} & {\Stk_{\et}}
    	\arrow[from=1-1, to=1-2]
    	\arrow["{\tau_{\le 0}}", shift left=3, from=1-2, to=1-1]
    	\arrow[from=1-2, to=1-3]
    	\arrow["{\tau_{\ge 0}}"', shift right=3, from=1-3, to=1-2]
    \end{tikzcd}\end{equation}
    Moreover, in the diagram \eqref{diag:connective-stacks} all functors preserves small colimits and the unlabelled functors are fully faithful. 
\end{proposition}
\begin{proof}
    The arguments in \citeSec{3.1.1}{balderrama2025affinenessreconstructioncomplexperiodicgeometry} work verbatim for the étale instead of the fpqc topology.
\end{proof}
\begin{notation}\label{glossary:G119d}
    We call the composite $\mdef{(-)^{\heart}}\coloneqq \tau_{\le 0}\tau_{\ge 0}(-)\colon \Stk_{\et}\to \Stk^{\heart}_{\et}$ the underlying classical stack. For example, $(\Spec(\KU)\sslash C_2)^{\heart}\simeq \pt_{\sslash C_2}$ is the classifying space of $C_2$-torsors, even if $C_2$ acts by complex conjugation on $\KU$.
\end{notation}

As discussed in \Cref{exmp:qcoh-context-on-CAlgSp}, the pair $(\Sp,\et)$ is a tautological quasi-coherent sheaf context in the sense of \Cref{defn:qcoh-context}. Consequently, for étale stacks $\Stk_{\et}$ we have well-defined notions of quasi-coherent sheaves $\mdef{\QCoh}$ and \tdef{affine} morphisms, whose properties we studied in \Cref{subsec:sag-qcoh-context}.
\subsubsection{Spectral Deligne-Mumford stacks}\label{subsec:SPDM}
There is a rich theory of spectral Deligne-Mumford stacks, as developed extensively by Lurie in \cite{SAG}. In this subsection we recall how the category \mdef{$\SpDm^{\nc}$} of non-connective spectral Deligne--Mumford stacks (\citeDef{1.4.4.2}{SAG}) embeds nicely into the category of étale stacks $\Stk_{\et}\coloneqq \Stk_{\et}(\CAlg(\Sp)^{\op})$.
For brevity we say \tdef{non-connective DM-stack} if we mean a non-connective spectral Deligne--Mumford stack.

\begin{theorem}[{\citeThm{3.2.1.3}{balderrama2025affinenessreconstructioncomplexperiodicgeometry}}]
\label{thm:embedding-of-DM-stacks}
There is a unique fully faithful functor
\[
    h_{(-)}\colon \SpDm^{\nc}\longrightarrow \Stk_\et
\]
whose restriction to affine non-connective DM-stacks is the canonical functor $\Spet(R)\mapsto\Spec(R)$.
Under the embedding of stacks into sheaves
(\Cref{prop:stacks-are-small-sheaves}), this functor identifies with the restricted Yoneda embedding:
\[
    h_{\cX}( R )
    \simeq \Map_{\SpDm^{\nc}}(\Spet( R ),\cX),
\]
naturally in $\cX\in\SpDm^{\nc}$ and $R \in\CAlg(\Sp)$.
The functor $h_{(-)}$ preserves finite limits and colimits of small diagrams all of whose morphisms are étale. Moreover, there is a natural equivalence
\[
    \QCoh(h_{\cX})\simeq\QCoh(\cX),
    \qquad \cX\in\SpDm^{\nc}.
\]
\end{theorem}
Whether a morphism of étale stacks is a \emph{relative} DM-stack should be étale local on the target. To establish this fact we follow the recipe from \Cref{subsec:properties-of-morphisms}. The missing ingredient is the following:
\begin{lemma}\label{lem:etale-descent-for-DM-stacks}
	Let $\bP$ be a property of morphisms of non-connective DM-stacks that is closed under abitrary base-change and étale local on the target. For any $\cS\in \SpDm^{\nc}$, we denote by $\SpDm^{\bP}_{/\cS}\subseteq \SpDm_{/\cS}^{\nc}$ the category of morphisms $\cX\to\cS$ with property $\bP$. Then, the functor $$\CAlg(\Sp)\to \Catl,\qquad R\mapsto \SpDm^{\bP}_{R}$$ satisfies étale descent.
\end{lemma}
For connective DM-stacks this is \citeLem{D.3}{GM1}. For the convenience of the reader we repeat the nonconnective variant of their proof here.
\begin{proof}
	The  general case follows easily from the special case that $\bP$ consists of all morphisms in $\SpDm^{\nc}$. It suffices to show the following two claims:
	\begin{enumerate}
		\item The functor $(\SpDm^{\nc})^{\op}\to \Catl, \cS\mapsto \SpDm^{\nc}_{/\cS}$ preserves small products.
		\item For any faithfully flat étale morphism $R\to S$ of $\bE_{\infty}$-ring with \v{C}ech nerve $R\to S^{\bullet}$ the induced functor 
		\[
			\SpDm^{\nc}_{/\Spet(R)} \too \lim_{[n]\in \Delta} \SpDm^{\nc}_{/\Spet(S^{[n]})}
		\]
		is an equivalence of categories. 
	\end{enumerate}
	To prove both claims it suffices to show that for any étale diagram $\cS_i$ of DM-stacks with colimit $\cS$, the composite functor
	\[
	\SpDm^{\nc}_{/\cS} \subseteq \Stk_{/h_{\cS}}\isoo  \lim_{i\in I^{\op}} \Stk_{/h_{\cS_i}}
	\]
	has essential image precisely 
	\[
		\lim_{i\in I^{\op}} 	\SpDm^{\nc}_{/\cS_i} \; \subseteq \; \lim_{i\in I^{\op}} 	\Stk_{/h_{\cS_i}}.
	\]
	Here, the functor $\Stk_{/h_{\cS}} \to  \lim_{i\in I^{\op}} \Stk_{/h_{\cS_i}}$ is an equivalence because $h_{(-)}$ preserves the colimit of $i\mapsto \cS_i$ by \Cref{thm:embedding-of-DM-stacks} and $\Stk_{/-}$ preserves small limits by descent. Because $h_{(-)}$ preserves pullbacks, we have 
	\[
		\SpDm^{\nc}_{/\cS} \subseteq \lim_{i\in I^{\op}} 	\SpDm^{\nc}_{/\cS_i}.
	\]
	Conversely, consider $\cN\in \Stk_{/h_{\cS}}$ such that $h_{\cS_i}\times_{h_{\cS}}\cN\simeq h_{\cN_i}$ for some $\cN_i\in \SpDm^{\nc}_{/\cS_i}$ for all $i\in I$. Then,  $\cN\simeq \colim_{i\in I} h_{\cN_i}$.  Because $h_{(-)}$ preserves the colimit of the diagram $i\mapsto \cN_i$  (cf. \Cref{thm:embedding-of-DM-stacks}), $\cN$ is the image of $\colim_i \cN_i$ under $h_{(-)}\colon\SpDm^{\nc}_{/\cS} \into \Stk_{/h_{\cS}}$. 
\end{proof}
Following our general recipe for properties of morphisms of stacks \Cref{thm:property-extension-result} we make the following definition.
\begin{definition}
	Let $\bP$ be a property of morphisms of nonconnective spectral Deligne-Mumford stacks that is closed under abitrary base-change and étale local on the target.
	
	We say that a morphisms of étale stacks $f\colon \cX\to \cS$ is a \tdef{relative non-connective DM-stack with property $\bP$} if for any $\bE_{\infty}$-ring $R$ and map $\Spec(R)\to \cS$ the base-change $\Spec(R)\times_{\cS} \cX$ is representable by a non-connective DM-stack and $\Spec(R)\times_{\cS} \cX\to \Spec(R)$ has property $\bP$.
\end{definition}
\begin{proposition}\label{prop:relative-DM-is-local-on-target}
	Let $\bP$ be a property of morphisms of non-connective spectral Deligne-Mumford stacks that is closed under arbitrary base-change and étale local on the target. Whether a morphism of étale stacks is a relative non-connective DM-stack with property $\bP$ is closed under arbitrary base-change and étale local on the target (in the sense of \Cref{defn:local-on-target-stacks}).
\end{proposition}
\begin{proof}
	By our general theory (\Cref{thm:property-extension-result}) of extending properties of morphisms with affine target to stacks, it suffices to check that $R\mapsto \SpDm^{\bP}_{R}$ satisfies étale descent. This was the content of the previous \Cref{lem:etale-descent-for-DM-stacks}.
\end{proof}
\subsubsection{Formal spectral Deligne-Mumford stacks}

We will often need to complete connective spectral Deligne--Mumford stacks at closed subsets. Doing so, we obtain a formal spectral Deligne--Mumford stack, defined by Lurie in \citeDef{8.1.3.1}{SAG}. The goal of this subsection is two-fold. Firstly, we will embed formal spectral Deligne-Mumford stacks into étale stacks. Secondly, we will study their quasi-coherent sheaves. 

We begin by recalling adic $\bE_{\infty}$-rings. Recall from \citeDef{8.1.1.5}{SAG} that an adic $\bE_{\infty}$-ring is a connective $\bE_{\infty}$-ring $R$ together with a closed subset $K\subseteq \Spec(\pi_0(R))$ with quasi-compact complement. Adic $\bE_{\infty}$-rings form a category $\CAlg_{\ad}$ by $\bE_{\infty}$-ring maps $f\colon R_1\to R_2$ with $\Spec(f)(K_2) \subseteq K_1$. Any cocompact closed subset of $\Spec(\pi_0(R)) $ is the vanishing locus of some finitely generated ideal $I=(x_0,\cdots, x_n)\le \pi_0(R)$. We define 
$\mdef{\Mod_R^{I\hyphencpl}} \; \subseteq \; \Mod_R $
as the full subcategory spanned by those $M\in \Mod_R$ for which the limit of the tower
\[
	M \xleftarrow{\cdot x_i} M \xleftarrow{\cdot x_i} M \xleftarrow{\cdot x_i} M \leftarrow \cdots 
\]
vanishes for $i=0,\cdots, n$. Note that the category depends only on the radical of $I$.
\begin{definition}
	An adic $\bE_{\infty}$-ring $(R,K)$ is called complete if $R\in \Mod_R^{I\hyphencpl}$ for $K=V(I)$. We denote their full subcategory by $\CAlg_{\ad}^{\cpl}\subseteq \CAlg_{\ad}$.
\end{definition}

In \cite[Construction 8.1.1.10]{SAG}, Lurie associates to every adic $\mathbb{E}_\infty$-ring $(R,K)$ a spectrally ringed $\infty$-topos \phantomsection\label{page:formal-spectrum}$\mathrm{Spf}(R)$, its \tdef{formal spectrum}.  We follow Lurie in defining the category \phantomsection\label{page:formal-spectral-dm-stacks}$\FSpDm$ of formal spectral Deligne--Mumford stacks as the full subcategory of locally spectrally ringed $\infty$-topoi that admit a cover by formal spectra of complete adic $\bE_{\infty}$-rings. 
\begin{theorem}\label{prop:embedding-of-FSpDm}
There is a unique fully faithful functor
\[
    h_{(-)}\colon \FSpDm\longrightarrow \Stk_\et^{\cn}
\]
whose restriction to affine formal spectra of connective $\bE_{\infty}$-rings equipped with the discrete adic topology is the canonical functor $\Spet(R)\mapsto\Spec(R)$.
Under the embedding of stacks into sheaves
(\Cref{prop:stacks-are-small-sheaves}), this functor identifies
with the restricted Yoneda embedding:
\[
    h_{\cX}( R )
    \simeq \Map_{\FSpDm}(\Spet( R ),\cX),
\]
naturally in $\cX\in\FSpDm$ and $R \in\CAlg(\Sp_{\ge 0})$.
The functor $h_{(-)}$ preserves finite limits and colimits of small diagrams all of whose morphisms are étale\footnote{Here, we mean étale in the sense of spectrally ringed topoi \citeVar{21.4.6.3}{SAG}, i.e. $f\colon \cY\to \cX$ is étale if it determines an equivalence $(\cY, \cO_{\cY})\simeq (\cX_{/U},{ \cO_{\cX}}_{\vert U})$ for some $U$ in the $\infty$-topos $\cX$}. 
\end{theorem}
\begin{proof}
	In the proof of \citeThm{8.1.5.1}{SAG}, Lurie starts by showing that the restricted Yoneda embedding preserves colimits of small diagrams all of whose morphisms are étale. The statement of \citeThm{8.1.5.1}{SAG} is that the restricted Yoneda embedding is fully faithful. Moreover, it is clearly a finite limit preserving functor. 
    Uniqueness of $h_{(-)}$ follows from the density of $\Spec$, see \Cref{cor:unique-embedding-denseness}.
\end{proof}
\begin{remark}
    The same argument as \Cref{lem:etale-descent-for-DM-stacks} shows that the functor $R\mapsto \FSpDm_{/R}$ satisfies étale descent. We say that morphism $f\colon \cX\to \cS$ of connective étale stacks is a relative formal DM-stack if for any connective $\bE_{\infty}$-ring $R$ together with a map $\Spec(R)\to \cS$, the base change $\Spec(R)\times_{\cS}\cX$ is representable by a formal spectral DM-stack. It follows from \Cref{thm:property-extension-result} that this condition is closed under arbitrary base-change and étale local on the target.
\end{remark}
Examples of formal spectral Deligne-Mumford stacks arise from the completion of (connective) spectral Deligne--Mumford stacks.

\begin{definition}\label{defn:formal-completion}
	Let $\cX$ be a spectral Deligne-Mumford stack. Denoting by $|\cX|$ the underlying topological space of $\cX$, let $K\subseteq |\cX|$ be a closed subset. We will say that a morphism of étale stacks $i\colon \cX_K^{\wedge}\to \cX$ exhibits $\cX_K^{\wedge}$ as a formal completion of $\cX$ along $K$ if the following universal property is satisfied: for every connective $\bE_{\infty}$-ring $R$, composition with $i$ induces an inclusion
	\[
	\Map(\Spec(R), \cX_K^{\wedge})\too 	\Map(\Spec(R), \cX)
	\]
	of the components spanned by those maps $f \colon \Spec(R)\to X$  for which the underlying map of topological spaces $|\Spec(R)|\to |X|$ factors through $K$.
\end{definition}
\begin{example}[{\citeProp{8.1.5.2}{SAG}}]
	One can identify the formal spectrum $\mathrm{Spf}(R)$ of a complete adic $\bE_{\infty}$-ring $(R,K)$ as the completion of $\Spec(R)$ at $K$.
\end{example}

\begin{theorem}[{\citeProp{8.1.6.6}{SAG}}]\label{thm:formal-completion}
	Let $\cX$ be a spectral Deligne--Mumford stack and $j\colon U\to \cX$ a quasi-compact open immersion. Let $K$ be the complement of $U$ in $|\cX|$, then the formal completion $\cX_K^{\wedge}$ exists and is representable by a formal Deligne--Mumford stack.
\end{theorem}
\subsubsection{Quasi-Coherent Sheaves on the Completion}\label{sub:qcoh-on-completion-of-DM}

Let $\cX$ be a spectral Deligne--Mumford stack and $j\colon U\to \cX$ a quasicompact open, with complement $K$ in $|\cX|$. We now move on and discuss the category of quasi-coherent sheaves $\QCoh(\cX_K^\wedge)$ on the formal completion, by which we mean the category of quasi-coherent sheaves on its associated étale stack. 

Let us denote the right orthogonal of the embedding $j_*\colon \QCoh(U)\into \QCoh(\cX)$ by
\[
\QCoh(\cX)^{K\hyphencpl} \; \subseteq \QCoh(\cX).
\]
We call objects of this subcategory \tdef{$K$-complete}. By \citeCh{7}{SAG}, the inclusion admits a symmetric monoidal left adjoint
\[	
	\hat{i}\colon \QCoh(\cX)\to \QCoh(\cX)^{K\hyphencpl},
\]
called the \tdef{completion functor}. 
\begin{example}
	Let $(R,K)$ be a complete adic $\bE_{\infty}$-ring so that $K$ is the vanishing locus of a f.g. ideal $I=(x_1,\cdots, x_n)\le \pi_0(R)$. 
	By \citeProp{8.2.1.3}{SAG}, if $j\colon U\to \Spec(R)$ denotes the inclusion of the open complement of $K$, then the essential image of 
	$j_*$ consists of those $R$-modules which are right orthogonal to the localizing tensor ideal generated by
	\[
	R/I  := R/x_1 \otimes_{R} \cdots  \otimes_{R}  R/x_n. 
	\]
	Consequently, $M\in \Mod_{R}$ is complete if and only if the limit of the tower 
	\[
	M \xleftarrow{\cdot x_i} M  \xleftarrow{\cdot x_i} M \xleftarrow{\cdot x_i} M \leftarrow \cdots
	\]
	vanishes for $i=1,\cdots, n$. In particular, we recover the definition of complete modules from the beginning of the subsection.
\end{example}

Recall that for a connective stack $\cX\in \Stk^{\cn}$, a quasi-coherent sheaf $M\in \QCoh(\cX)$ is called \tdef{connective} if for all $f\colon \Spec(R)\to X$ the pullback $f^*M$ is connective. In the situation of \Cref{defn:formal-completion}, there is a $t$-structure on $\QCoh(\cX)^{K\hyphencpl} $, where $M\in\QCoh(\cX)^{K\hyphencpl}$ is connective if and only if it is connective as an object of $\QCoh(\cX)$.
The completion functor preserves connective objects by the proof of \citeProp{8.2.5.3}{SAG}. Consequently, the subcategory of connective objects $\QCoh(\cX)^{K\hyphencpl}_{\ge 0}$ is closed under the tensor products of $\QCoh(\cX)^{K\hyphencpl}$. We recall the following result of Lurie.
 \begin{theorem}\label{thm:qcoh-of-compl}
	In the situation of \Cref{defn:formal-completion}, there is a unique commutative diagram of symmetric monoidal left adjoint functors
 	\[\begin{tikzcd}[cramped]
 		{\QCoh(\cX)} & {\QCoh(\cX_K^{\wedge})} \\
 		{\QCoh(\cX)^{K\hyphencpl}}
 		\arrow["{i^*}", from=1-1, to=1-2]
 		\arrow["{\hat{i}}", from=1-1, to=2-1]
 		\arrow[dashed, from=2-1, to=1-2]
 	\end{tikzcd}\]
 	and the dashed arrow induces a symmetric monoidal equivalence 
 	\[
		\QCoh(\cX)^{K\hyphencpl}_{\ge 0}\isoo \QCoh(\cX_K^{\wedge})_{\ge 0}
 	\]
 	on connective objects. 
 \end{theorem}
\begin{proof}
	We treat the first statement first. By the universal property of Bousfield localizations it suffices to show that $i^*$ sends the image of $j_*\colon \QCoh(U)\to \QCoh(\cX)$ to zero. This follows as the pullback $U\times_{\cX} \cX_K^{\wedge}$ is empty. 
	
	The second statement reduces to the case that $\cX=\Spec(R)$ by descent. The result then follows from \citeCor{8.2.5.4}{SAG} and \citeThm{8.3.4.4}{SAG}.
\end{proof}

\clearpage
\begingroup
\providecommand{\ArticleRef}[2]{\hyperlink{#1}{#2}}
\renewcommand{\GlossaryNotationFraction}{.25}
\renewcommand{\GlossaryReferenceFraction}{.23}
\renewcommand{\GlossaryMeaningFraction}{.52}
\section*{Glossary of notation}




\GlossaryGroup{1}{Categorical notation}

\begin{GlossaryTable}

\GlossaryEntry{N001}{\(\Spc\)}{The category of anima/spaces/$\infty$-groupoids.}{\GlossaryPage{page:anima-and-mapping-objects}}

\GlossaryEntry{G117}{\(\widehat{\Spc}\)}{The category of large anima.}{\GlossaryRef{glossary:G117}}

\GlossaryEntry{N006}{\(\Sp\)}{The category of spectra.}{}

\GlossaryEntry{N002}{\(\Cat\)}{The (very large) category of large categories.}{\GlossaryPage{page:categories}}

\GlossaryEntry{N002}{\(\Cat_{\mathrm{small}}\)}{The (large) category of small categories.}{\GlossaryPage{page:categories}}

\GlossaryEntry{N003}{\(\PrL,\ \PrLst\)}{The category of presentable categories and left adjoints; its stable subcategory.}{\GlossaryPage{page:presentable-categories}}

\GlossaryEntry{G140}{\(\Map\)}{Mapping anima.}{\GlossaryPage{page:anima-and-mapping-objects}}
	
\GlossaryEntry{G140b}{\(\map\)}{Mapping spectra.}{\GlossaryPage{page:anima-and-mapping-objects}}
	
\GlossaryEntry{G140c}{\(\Hom\)}{The internal Hom of a monoidal category.}{\GlossaryPage{page:anima-and-mapping-objects}}

\GlossaryEntry{N007}{\(\unit_{\cC}\)}{The tensor unit of $\cC$.}{}

\GlossaryEntry{G039}{\(\bD(X)\)}{The monoidal dual of $X$.}{\GlossaryPage{page:monoidal-dual}}

\GlossaryEntry{G139}{\(\Fun^R(-,-)\)}{The category of small-limit-preserving functors.}{\GlossaryRef{prop:universal-property-of-stacks}}

\GlossaryEntry{N008}{\(\cC^\omega\)}{The full subcategory of compact objects of $\cC$.}{}

\GlossaryEntry{N009}{\(\Ind(\cC)\)}{The Ind-completion of $\cC$.}{}

\GlossaryEntry{N010}{\(\thick_{\cC}(S)\)}{The thick subcategory of $\cC$ generated by $S$.}{}

\GlossaryEntry{N011}{\(\Ar(\cC)\)}{The arrow category of $\cC$.}{\GlossaryRef{lem:convserse-of-local-to-global}}

\GlossaryEntry{N012}{\(\Ar^{\cR}(\cC)\)}{The full subcategory of arrows belonging to $\cR\subset \cC$.}{\GlossaryRef{lem:convserse-of-local-to-global}}

\GlossaryEntry{N013}{\(\Nat^{\lax}(F,G)\)\par\vspace{1pt}\noindent\(\Nat^{\oplax}(F,G)\)}{The categories of lax and oplax natural transformations.}{}

\GlossaryEntry{N014}{\(\laxlim F\)}{The lax limit of $F$.}{\GlossaryRef{glossary:G056}}


\GlossaryEntry{N004}{\(\cP(\cC)\)}{The category of anima-valued presheaves on $\cC$.}{}

\GlossaryEntry{N005}{\(\Shv_\tau(\cC)\)}{The category of anima-valued $\tau$-sheaves on $\cC$.}{\GlossaryPage{page:sheaves-on-a-site}}

\GlossaryEntry{G117b}{\(\widehat{\Shv_\tau}(\cC)\)}{The category of large-anima-valued $\tau$-sheaves on $\cC$.}{\GlossaryRef{glossary:G117}}

\end{GlossaryTable}

\GlossaryGroup{2}{Equivariant notation}

\begin{GlossaryTable}

\GlossaryEntry{G001}{\(\bT\)}{The circle group.}{\GlossaryPage{page:circle-group}}

\GlossaryEntry{G001b}{\(\tau\)}{The tautological complex representation of $\bT$.}{\GlossaryPage{page:tautological-representation}}

\GlossaryEntry{G002}{\(\LatZ\)}{The category of finitely generated free abelian groups.}{\GlossaryRef{glossary:G002}}

\GlossaryEntry{G002b}{\(\Ab_{\fg}\)}{The category of finitely generated abelian groups.}{\GlossaryRef{glossary:G002}}

\GlossaryEntry{G003}{\(\PDual A\)}{The Pontryagin dual of a finitely generated abelian group.}{\GlossaryRef{ex:BT}}



\GlossaryEntry{G005b}{\(\cF\)}{A generic full subcategory of compact Lie groups, e.g.\ a global family or $\cT$.}{\GlossaryRef{defn:global-family}}

\GlossaryEntry{G004b}{\(\Ab\)}{The global family of abelian compact Lie groups.}{\GlossaryPage{page:abelian-family}}

\GlossaryEntry{G004b}{\(\cT\)}{The full subcategory of $\Ab$ spanned by tori.}{\GlossaryPage{page:torus-family}}

\GlossaryEntry{G006}{\hypertarget{glossary-entry-G006b}{}\hypertarget{glossary-entry-G006c}{}\hypertarget{glossary-entry-G006d}{}\(\Glo_{\cF}\)}{The full subcategory of the global indexing category spanned by $\Bgl{G}$, $G\in \cF$.}{\GlossaryRef{defn:global-family}}

\GlossaryEntry{G009}{\hypertarget{glossary-entry-G009b}{}\(\Orb_{\cF}\)}{The wide subcategory of faithful maps in $\Glo_{\cF}$.}{\GlossaryRef{def:faithful-map-in-Glo}}

\GlossaryEntry{G007}{\(\Bgl G\)}{The global orbit $[\pt/G]\in \Glo_{\cF}$ for $G\in \cF$.}{\GlossaryPage{rec:on-equivariant}}

\GlossaryEntry{G007b}{\(\Bclas G\)}{The classifying anima of a compact Lie group $G$.}{\GlossaryRef{rem:Glo-abelian-case}}


\GlossaryEntry{G009c}{\(\Orb_G\)}{The orbit category of a compact Lie group $G$.}{\GlossaryRef{def:faithful-map-in-Glo}}

\GlossaryEntry{G010}{\hypertarget{glossary-entry-G010b}{}\hypertarget{glossary-entry-G010c}{}\(\SpcglF\)}{The category of $\cF$-global anima.}{\GlossaryRef{defn:global-family}}

\GlossaryEntry{G011}{\(\Spc_G\)}{The category of (genuine) $G$-anima.}{\GlossaryRef{not:Spc-bullet}}


\GlossaryEntry{G012}{\((-)_{\sslash G}\)}{The global quotient functor from $G$-anima to global anima.}{\GlossaryPage{eq:global-orbit-functor}}

\end{GlossaryTable}

\GlossaryGroup{3}{Stacks and formal geometry}

\begin{GlossaryTable}

\GlossaryEntry{G023}{\(\Stk\)}{A generic category of ``stacks''.}{\GlossaryRef{defn:geometric-context}}


\GlossaryEntry{G116a}{\(\Stk_\tau\)}{The category of stacks for a topology on $\CAlg(\Sp)^{\op}$.}{\GlossaryRef{not:stacks-in-qcoh-context}}



\GlossaryEntry{G119c}{\(\Stk_\et\)}{The category of (spectral) étale stacks.}{\GlossaryPage{diag:connective-stacks}}


\GlossaryEntry{G119b}{\(\Stk_\et^{\cn}\)}{The category of connective étale stacks.}{\GlossaryPage{diag:connective-stacks}}


\GlossaryEntry{G119}{\(\Stk_\et^{\heart}\)}{The category of classical étale stacks.}{\GlossaryPage{diag:connective-stacks}}


\GlossaryEntry{G119d}{\((-)^{\heart}\)}{The underlying classical stack of a spectral stack.}{\GlossaryRef{glossary:G119d}}

\GlossaryEntry{G024}{\(\oAff\simeq \CAlg(\PrLst)^{\op}\)}{The category of one-affine Gestalten, the terminal choice for $\Stk$.}{\GlossaryRef{exm:1Aff}}

\GlossaryEntry{G023c}{\(\bQ\colon \Stk\to\oAff\)}{The ``quasi-coherent sheaves'' functor.}{\GlossaryRef{defn:geometric-context}}

\GlossaryEntry{G023d}{\(\QCoh(\cX)\)}{The category of quasi-coherent sheaves on $\cX$.}{\GlossaryRef{defn:qcoh-in-a-qcoh-context}}

\GlossaryEntry{G023e}{\(f^*,\ f_*\)}{Pullback and its right adjoint on quasi-coherent sheaves.}{\GlossaryRef{defn:affine-morphism-of-2-rings}}

\GlossaryEntry{G023b}{\(\aff\)}{The class of affine morphisms in $\Stk$.}{\GlossaryRef{conv:affine-context}}

\GlossaryEntry{G026}{\(\perpAff\)}{The class of morphisms which are left orthogonal to $\aff$.}{\GlossaryRef{prop:factorization-system-in-affine-ctxt}}




\GlossaryEntry{G116b}{\(\Spec\)}{The affine embedding $\CAlg(\Sp)^{\op}\to\Stk_\tau$.}{\GlossaryPage{prop:universal-property-of-stacks}}


\GlossaryEntry{G120}{\(\SpDm^{\nc}\)}{The category of nonconnective spectral Deligne--Mumford stacks.}{\GlossaryPage{subsec:SPDM}}

\GlossaryEntry{G120b}{\(\FSpDm\)}{The category of formal spectral Deligne--Mumford stacks.}{\GlossaryPage{page:formal-spectral-dm-stacks}}

\GlossaryEntry{G120c}{\(\Spet(R)\)}{The affine spectral Deligne--Mumford stack associated to $R\in \CAlg(\Sp)$.}{\GlossaryRef{thm:embedding-of-DM-stacks}}




\GlossaryEntry{G121c}{\(\Spf(R)\)}{The formal spectrum of an adic ring.}{\GlossaryPage{page:formal-spectrum}}

\GlossaryEntry{G122a}{\(|\cX|\)}{The underlying topological space of a spectral DM-stack.}{\GlossaryRef{defn:formal-completion}}

\GlossaryEntry{G122}{\(\cX_K^\wedge\)}{The formal completion of $\cX$ along $K$.}{\GlossaryRef{defn:formal-completion}}

\GlossaryEntry{G123}{\(\QCoh(\cX)^{K\hyphencpl}\)}{The category of $K$-complete quasi-coherent sheaves on $\cX$.}{\GlossaryPage{sub:qcoh-on-completion-of-DM}}


\GlossaryEntry{G077}{\(\cM\sslash\cG\)}{A quotient stack.}{\GlossaryPage{page:quotient-stack}}

\GlossaryEntry{G068}{\(\cCAlg_R\)}{The category of commutative $R$-coalgebras.}{\GlossaryPage{page:commutative-coalgebras}}
%

\GlossaryEntry{G068c}{\(\cCAlg_\cM^{\sm}\)}{The category of smooth coalgebras over a stack $\cM$.}{\GlossaryRef{glossary:G068c}}

\GlossaryEntry{G069b}{\((-)^\vee\)}{The continuous algebra dual of a smooth coalgebra.}{\GlossaryPage{page:continuous-dual}}




\GlossaryEntry{G071}{\(\FG(\cM)\)}{The category of one-dimensional formal groups over $\cM$.}{\GlossaryRef{defn:formal-group}}


\GlossaryEntry{G072}{\(C_{Q,\cM}\)}{The Quillen coalgebra over $\cM$.}{\GlossaryRef{constr:Quillen-formal-group}}

\GlossaryEntry{G072b}{\(\widehat{\bG}_{Q,\cM}\)}{The Quillen formal group over $\cM$.}{\GlossaryRef{constr:Quillen-formal-group}}




\end{GlossaryTable}

\GlossaryGroup{4}{Pal-objects}

\begin{GlossaryTable}

\GlossaryEntry{G013}{\(\preAb{\cD}\)}{The category of pals in $\cD$.}{\GlossaryRef{defn:unital-pre-Ab-object}}

%

%
%

\GlossaryEntry{G015}{\(\preAb{\cD,X}\)}{The category of pals in $\cD$ over a fixed object $X$.}{\GlossaryRef{glossary:G015}}

\GlossaryEntry{G015b}{\(\uPreAb{\cD}\)}{The category of unital pals in $\cD$.}{\GlossaryRef{defn:uPreAb-object}}

\GlossaryEntry{G016b}{\(\preAb{\cD}^{\preor}\)}{The category of preoriented pals in $\cD$.}{\GlossaryRef{defn:category-of-preoriented-preAb-objects}}

\GlossaryEntry{G016c}{\(\preAb{\cD,X}^{\preor}\)}{The category of preoriented pals in $\cD$ over $X$.}{\GlossaryRef{defn:category-of-preoriented-preAb-objects}}

\GlossaryEntry{G028}{\(\preAb{\cD}_{\inj}\)}{The category of pals in $\cD$ with monic morphisms.}{\GlossaryRef{defn:monic-morphism-of-pre-Ab-Obj}}

\GlossaryEntry{G016d}{\(C\)}{A generic pal.}{\GlossaryRef{defn:preAb-object}}

\GlossaryEntry{G016}{\(\sigma\)}{A generic preorientation of a pal.}{\GlossaryRef{defn:preorientation-of-pre-Ab-Object}}

\GlossaryEntry{G017}{\(C_{\tors}, \bm C, \bm C_{\tors}\)}{The unique extensions of a preoriented pal to $\Ab_{\fg}^{\op}$, $\Glori$, and $\Gloab$, respectively.}{\GlossaryRef{glossary:G017}}

%
%



\GlossaryEntry{G141}{\(\Fun^{\preAbo}(\Ab_{\fg}^{\op},\cD)\)}{The subcategory of functors whose restriction to $\LatZ^{\op}$ is a pal.}{\GlossaryRef{glossary:G141}}

\GlossaryEntry{G020}{\hypertarget{glossary-entry-G020b}{}\(\Fun^{\preAbo}(\Glo_{\cF},\cD)\), for $\cF=\cT$ or $\Ab$}{The subcategory of functors whose restriction to $\LatZ^{\op}$ is a pal.}{\GlossaryRef{glossary:G020}\newline \GlossaryRef{glossary:G020b}}

%

\end{GlossaryTable}

\Needspace{10\baselineskip}

\GlossaryGroup{5}{Families of cohomology theories}

 \GlossaryRef{sec:families} gives definitions analogous to those below for more general families.\par\smallskip

\begin{GlossaryTable}

\GlossaryEntry{G040a}{\(\bm{C}_f, \bm C, C_f, C\)}{A generic coefficient functor, and its restrictions to $\Glori,\Ab_{\fg}^{\op},\LatZ^{\op}$, respectively.}{\GlossaryRef{conv:coefficient_functor}}

\GlossaryEntry{G041}{\(\bH_A(-,C)\)}{The $A$-equivariant cohomology theory associated to $\bm{C}_f$.}{\GlossaryRef{def:intuitive_family_cohomology}}

\GlossaryEntry{G042}{\(Q_\alpha\)}{The change-of-group comparison map.}{\GlossaryRef{def:intuitive_family_cohomology}}

\GlossaryEntry{G042b}{\(T_\alpha\)}{The mate of $Q_\alpha$.}{\GlossaryRef{def:intuitive_family_cohomology}}



\addlinespace[4pt]
\GlossaryEntry{G040}{\hypertarget{glossary-entry-G040b}{}\(\CohoAb\)\par\vspace{1pt}\noindent\(\CoH_{\cT}\)}{The category of $\Ab/\cT$-indexed family cohomology theories (FCTs).}{\GlossaryRef{def:Fam_Coh_Ab_intuitively}}


\addlinespace[4pt]
\GlossaryEntry{G049}{\hypertarget{glossary-entry-G050}{}\(\FamCohAbTorisep\)\par\vspace{1pt}\noindent\(\FamCohTorisep\)}{The category of semi-separated, $\cT$-strict FCTs.}{\GlossaryRef{glossary:G049}\par\vspace{1pt}\noindent \GlossaryRef{defn:tori-oriented-tori-family-cohomology}}

\addlinespace[4pt]
\GlossaryEntry{G050b}{\hypertarget{glossary-entry-G051}{}\(\FamCohAbTstsep\)\par\vspace{1pt}\noindent\(\FamCohTstsep\)}{The category of semi-separated, $\cT$-oriented FCTs inverting representation spheres on tori.}{\GlossaryRef{glossary:G051}\par\vspace{1pt}\noindent \GlossaryRef{glossary:G050b}}
\addlinespace[4pt]






\end{GlossaryTable}

\GlossaryGroup{6}{Curval pals}

\begin{GlossaryTable}
	
\GlossaryEntry{G027}{\(\preAb{\Stk}_{\sep}\)}{The category of semi-separated pals in $\Stk$.}{\GlossaryRef{defn:semi-separated}}

\GlossaryEntry{G033}{\(\glGrp(\Stk)\)}{The category of curval pals in $\Stk$.}{\GlossaryRef{glossary:G033}}



\GlossaryEntry{G034}{\(\glGrp^{\ori,\inj}(\Stk)\)}{Oriented curval pals in $\Stk$ with monic morphisms.}{\GlossaryRef{glossary:G033b}}

\GlossaryEntry{G034b}{\(\glGrp_{\cat}^{\ori,\inj}\)}{Oriented categorified curval pals with monic morphisms.}{\GlossaryRef{not:pal-stack-family}}

\GlossaryEntry{G035}{\(\glGrp_{\aff}^{\ori,\inj}\)}{Oriented affine curval pals with monic morphisms.}{\GlossaryRef{glossary:G035}}

\GlossaryEntry{G101}{\(\glGrp_{\aff}^{\ori,\mathrm{frinj}}\)}{Oriented affine curval pals with $\Sigma^2\cO(-e)$ free of rank one.}{\GlossaryRef{glossary:G101}}

\GlossaryEntry{G029}{\(j_\sigma\)}{The geometric orientation comparison map.}{\GlossaryRef{defn:orientation-of-pre-Ab-Obj-in-1Aff}}

\GlossaryEntry{G029b}{\(\tj_\sigma\)}{The categorical orientation comparison map.}{\GlossaryRef{glossary:G029b}}

\GlossaryEntry{G030}{\(\cO(-e)\)}{The augmentation ideal of a pal.}{\GlossaryRef{def:aug_and_bott}}

\GlossaryEntry{G030b}{\(\omega_C\)}{The dualizing line of a pal $C$.}{\GlossaryRef{def:aug_and_bott}}

\GlossaryEntry{G031}{\(\beta_\sigma\)}{The Bott map $\omega_C\to\Sigma^{-2}\unit$ associated to an orientation $\sigma$.}{\GlossaryRef{def:aug_and_bott}}


%
%

\GlossaryEntry{G081b}{\(\bQ(C(\Z))_0\)}{The localization of $\bQ(C(\Z))$ at the identity section.}{\GlossaryRef{glossary:G081}}

\GlossaryEntry{G081}{\(L_0^\wedge\)}{The canonical functor \(\bQ(C(\Z))\to \bQ(C(\Z))_0\).}{\GlossaryRef{glossary:G081}}

\GlossaryEntry{G038}{\(S_C^{\ori}\)}{The orientation classifier of a Cartier pal $C$.}{\GlossaryRef{prop:orientation-classifiers}}

\GlossaryEntry{G038b}{\(C^{\ori}\)}{The base change of a Cartier pal $C$ to its orientation classifier.}{\GlossaryRef{prop:orientation-classifiers}}

\GlossaryEntry{G038c}{\(\sigma^{\univ}\)}{The universal orientation of $C^{\ori}$.}{\GlossaryRef{prop:orientation-classifiers}}

\end{GlossaryTable}

\GlossaryGroup{7}{Global and equivariant spectra}

\begin{GlossaryTable}


\GlossaryEntry{G055}{\hypertarget{glossary-entry-G055b}{}\hypertarget{glossary-entry-G055c}{}\hypertarget{glossary-entry-G055d}{}\(\SpglF\)}{The category of $\cF$-global spectra.}{\GlossaryRef{glossary:G055}}

\GlossaryEntry{G142}{\(\Sp_G\)}{The category of genuine $G$-spectra.}{\GlossaryRef{glossary:G055}}

\GlossaryEntry{S001}{\(R_{\gl}\)}{A generic $\bE_\infty$-object in global spectra.}{\GlossaryRef{defn:ab-global-ring}}

\GlossaryEntry{G057b}{\(R_A\)}{The restriction of $R_{\gl}$ to $\Sp_A$.}{\GlossaryRef{not:genuine-fixed-point-of-global}}

\GlossaryEntry{G057c}{\(R_{\gl}^{\Bgl A}\)}{The $A$-fixed points of $R_A$.}{\GlossaryRef{not:genuine-fixed-point-of-global}}


\GlossaryEntry{G066}{\(\res^{\cF'}_{\cF}\)}{Restriction from $\cF'$-global to $\cF$-global spectra.}{\GlossaryRef{rec:right-induction-of-family}}

\GlossaryEntry{G066b}{\(\operatorname{RInd}^{\cF'}_{\cF}\)}{Right induction from $\cF'$-global to $\cF$-global spectra.}{\GlossaryRef{rec:right-induction-of-family}}

\GlossaryEntry{G065}{\(R^b\)}{The global Borel construction on a spectrum $R$.}{\GlossaryRef{not:Borel-construction}}

\GlossaryEntry{G065b}{\(R^{bA}\)}{The relative Borel construction on an $A$-spectrum $R$.}{\GlossaryRef{defn:relative-Borel}}

%
%
%
%

\GlossaryEntry{G058}{\(\CAlg(\Spglab)_{\TAff}\)}{The category of torus-unipotent $\Ab$-global rings.}{\GlossaryRef{defn:T-uni-potent-global-ring}}

\end{GlossaryTable}

\GlossaryGroup{8}{Genuine global sections}

\begin{GlossaryTable}

\GlossaryEntry{G059}{\(\Gamma\colon \cC\to \Sp\)}{The functor $\map_{\cC}(\unit, -)$ for $\cC$ a stable symmetric monoidal category.}{\GlossaryRef{glossary:G059}}

\GlossaryEntry{G059b}{\(\Gamma_T(C)\)}{The genuine $T$-equivariant global sections of $C$.}{\GlossaryRef{glossary:G059b}}

\GlossaryEntry{G059c}{\(\Gamma_{\gl}(C)\)}{The genuine global sections of $C$.}{\GlossaryRef{glossary:G059b}}

\GlossaryEntry{G060}{\(\Gamma_T(\bH)\)}{The $T$-ring representing a stable family cohomology theory (FCT).}{\GlossaryPage{page:representing-torus-ring}}

\GlossaryEntry{G060b}{\(\Gamma_{\gl}(\bH)\)}{The genuine global sections of a stable FCT.}{\GlossaryRef{eq:T-family-Brown-representability}}

\GlossaryEntry{G061}{\(\Mod_\bullet\)}{The categorified curval pal associated to $R_{\gl}$.}{\GlossaryRef{lem:family-represented-by-ab-global-ring}}

\GlossaryEntry{G061b}{\((\Mod_\bullet,\Hom)\)}{The FCT represented by $R_{\gl}$.}{\GlossaryRef{lem:family-represented-by-ab-global-ring}}

\GlossaryEntry{G062}{\(\epsilon\)}{The genuine-global-sections counit on FCTs.}{\GlossaryRef{mot:proof-of-ur-adjunction}}

\GlossaryEntry{G062b}{\(\bar\epsilon\)}{The genuine-global-sections counit on categorified curval pals.}{\GlossaryRef{constr:counit-ur-adjunction}}

\GlossaryEntry{G063}{\(\unit_{\bm C(T)}\otimes -\)}{The equivariant homology functor of an oriented curval pal $C$.}{\GlossaryRef{defn:homology-theory-of-s-pal}}

\GlossaryEntry{G063b}{\(\unit_{\bm C(T)}\otimes_{\Gamma}-\)}{The factorization thereof through modules over $\Gamma_\bullet C$.}{\GlossaryRef{defn:homology-theory-of-s-pal}}


\end{GlossaryTable}

\GlossaryGroup{9}{Examples of pals}

\begin{GlossaryTable}

\GlossaryEntry{G073}{\(\ecurve\)}{An elliptic curve, viewed as a pal.}{\GlossaryRef{glossary:G073}}

\GlossaryEntry{G073c}{\(\Mell^{\ori}\)}{The moduli stack of oriented elliptic curves.}{\GlossaryPage{page:universal-oriented-elliptic-curve}}

\GlossaryEntry{G073b}{\(\ecurve^{\univ}\)}{The universal oriented elliptic curve.}{\GlossaryPage{page:universal-oriented-elliptic-curve}}


\GlossaryEntry{G074b}{\(\bG_{m,R}\)}{The multiplicative group over $R\in \CAlg(\Sp)$.}{\GlossaryRef{defn:form-of-multiplicative-group}}

\GlossaryEntry{G076}{\(\cM_{\bG_m}\)}{The moduli stack of one-dimensional algebraic tori.}{\GlossaryRef{glossary:G076}}

\GlossaryEntry{G078}{\(\cT_{\univ}^{\ori}\)}{The universal oriented one-dimensional algebraic torus.}{\GlossaryRef{constr:universal-oriented-form-of-Gm}}

\GlossaryEntry{G080}{\(\cT_{\mathrm{nd}}\)}{The non-split torus over $\bS[1/2]$.}{\GlossaryRef{exmp:non-split-spectral-torus}}

\GlossaryEntry{G075}{\(\bG_{m,\KU}^{\ori}\)}{The universally oriented multiplicative group.}{\GlossaryRef{glossary:G075}}

\GlossaryEntry{G080c}{\(\cT_{\mathrm{nd}}^{\ori}\)}{The universally oriented one-dimensional algebraic torus.}{\GlossaryRef{exmp:non-split-spectral-torus}}

\GlossaryEntry{G076b}{\(\cM_{\bG_m}^{\ori}\)}{The moduli stack of oriented one-dimensional algebraic tori.}{\GlossaryRef{glossary:G076}}




\end{GlossaryTable}

\GlossaryGroup{10}{Named global spectra}

\begin{GlossaryTable}

\GlossaryEntry{G082}{\hypertarget{glossary-entry-G082b}{}\(\KU_{\gl}\)}{Global equivariant periodic complex K-theory.}{\GlossaryRef{defn:global-KU}}

\GlossaryEntry{G083}{\(\KU_{\gl}^{\mathrm{Sch}}\)}{The Joachim--Schwede model of global complex K-theory.}{\GlossaryPage{subsec:joachim-schwede-k-theory}}

\GlossaryEntry{G083b}{\(\KU_{\gl}^{\mathrm{alg}}\)}{The algebraic model $\Gamma_{\gl}(\bG_{m,\KU})$ of global complex K-theory.}{\GlossaryRef{thm:genuine-global-sections-of-Gm}}


\GlossaryEntry{G084b}{\(\KU^\bullet\)}{The fixed-point diagram of $\KU_{\gl}$.}{\GlossaryRef{constr:vect}}

\GlossaryEntry{G085}{\(\KO_{\gl}\)}{Global equivariant periodic real K-theory.}{\GlossaryRef{thm:genuine-global-sections-of-universal-torus}}

\GlossaryEntry{G086}{\(\TMF_{\gl}\)}{Global topological modular forms.}{\GlossaryRef{glossary:G086}}

\GlossaryEntry{G086b}{\(\Gamma_{\gl}(\ecurve)\)}{Global elliptic cohomology.}{\GlossaryRef{glossary:G086b}}

\GlossaryEntry{G087}{\(\bS^b\)}{The global Borel sphere.}{\GlossaryRef{glossary:G129}}

\GlossaryEntry{G088}{\(\MU_{\gl}\)}{Global complex bordism.}{\GlossaryPage{sec_8Thom_spectra_and_global_groups}}




\GlossaryEntry{G090}{\(\conj\)}{Complex conjugation on global complex K-theory.}{\GlossaryRef{glossary:G090}}






\end{GlossaryTable}

\GlossaryGroup{11}{Thom objects and complex orientations}

\begin{GlossaryTable}

\GlossaryEntry{G092}{\(\Bclass{G}{\bigU(n)}\)}{The classifying $G$-anima for complex rank-$n$ vector bundles.}{\GlossaryRef{glossary:G092}}

\GlossaryEntry{G092b}{\(\gamma_n\)}{The universal complex rank-$n$ vector bundle over $\Bclass{G}{\bigU(n)}$.}{\GlossaryRef{glossary:G092}}

\GlossaryEntry{G093}{\(\bglO\)}{The classifying global anima of real vector bundles.}{\GlossaryRef{glossary:G093}}

\GlossaryEntry{G093b}{\(\bGO[G]\)}{The classifying $G$-anima of $G$-equivariant vector bundles.}{\GlossaryRef{glossary:G093}}

\GlossaryEntry{G094}{\(\BglOP\)}{The group completion of $\bglO$.}{\GlossaryRef{constr:Thom-functor-Glo-parametrized-equivariant}}

\GlossaryEntry{G094b}{\(\BGOP[G]\)}{The group completion of $\bGO[G]$.}{\GlossaryRef{constr:Thom-functor-Glo-parametrized-equivariant}}

\GlossaryEntry{G095}{\(\thom_G,\ \thom_{\gl}\)}{The equivariant and global Thom-space functors.}{\GlossaryRef{constr:monoid-of-representations}\newline \GlossaryRef{prop:global-thom-space-functor}}

\GlossaryEntry{G096}{\(\Thom_G,\ \Thom_{\gl}\)}{The equivariant and global Thom-spectrum functors.}{\GlossaryRef{constr:Thom-functor-Glo-parametrized-equivariant}}

\GlossaryEntry{G096b}{\(X^\xi\)}{The Thom space or spectrum of the (virtual) bundle $\xi$ over $X$.}{\GlossaryRef{prop:global-thom-spectrum-functor}}

\GlossaryEntry{G097}{\(t(\xi),\ t(V)\)}{Equivariant Thom classes.}{\GlossaryRef{defn:RO-graded-unit}\newline \GlossaryRef{defn:A-equiv-cmplx-orientation}}


\GlossaryEntry{G098}{\(t\in R_{\bT}^2(S^\tau)\)}{A global complex orientation.}{\GlossaryRef{defn:complex-orientation-global-ring}}

\GlossaryEntry{G099}{\(t^\flat\)}{The adjoint global complex orientation.}{\GlossaryRef{mot-thm:orientation-of-borel-Theory}}

\GlossaryEntry{G100}{\(\CAlg(\Spglab)^{\Corbl}\)}{The category of complex-orientable $\Ab$-global rings.}{\GlossaryRef{glossary:G100}}

\GlossaryEntry{G133}{\(S(V)\)}{The unit sphere of a $G$-representation $V$.}{\GlossaryPage{page:representation-spheres}}

\GlossaryEntry{G133b}{\(S^V\)}{The representation sphere of $V$.}{\GlossaryPage{page:representation-spheres}}

\GlossaryEntry{G134}{\(\nu_d\)}{The tautological $d$-dimensional complex representation of $\bigU(d)$.}{\GlossaryRef{constr:thom-of-tautological-bundle-as-homotopy-orbits}}


\end{GlossaryTable}

\GlossaryGroup{12}{Global group laws}

\begin{GlossaryTable}

\GlossaryEntry{G102}{\(\GGL\)}{The category of spectral global group laws.}{\GlossaryRef{defn:global group law}}

\GlossaryEntry{G102b}{\((R(-),t(\tau))\)}{A generic global group law.}{\GlossaryRef{defn:global group law}}

\GlossaryEntry{G103}{\(t(V)\)}{The Thom class associated to a (split) character $V$.}{\GlossaryRef{notation:euler-class}}

\GlossaryEntry{G103b}{\(e_V\)}{The Euler class associated to a (split) character $V$.}{\GlossaryRef{notation:euler-class}}




\GlossaryEntry{G105b}{\(\GGL^{\preor}\)}{The category of preoriented spectral global group laws.}{\GlossaryRef{def:preorientation-of-global-group-law}}

\GlossaryEntry{G106}{\(\widetilde u_C, u_C\)}{The Bott point and Bott element living in $\Omega^\infty R(0)$ and $\pi_0 R(0)$, respectively, for $C=(R(-),t(\tau))$.}{\GlossaryRef{glossary:G106}}
%

\GlossaryEntry{G107}{\(\GGL^{\ori}\)}{The category of oriented spectral global group laws.}{\GlossaryRef{glossary:G107}}

\GlossaryEntry{G107b}{\(\GGL^{\heart}\)}{The category of algebraic (graded) global group laws.}{\GlossaryPage{page:graded-global-group-laws}}

\GlossaryEntry{G108}{\(L^{\preor}\)}{The initial preoriented spectral global group law.}{\GlossaryRef{prop:orienting-pre-oriented-global-group-laws}}

\GlossaryEntry{G108b}{\(L^{\ori}\)}{The initial oriented spectral global group law.}{\GlossaryRef{prop:orienting-pre-oriented-global-group-laws}}

\GlossaryEntry{G109}{\(\CAlg(\Spglab)^{\unCori}\)}{$\Ab$-global rings with a chosen unnormalized complex orientation.}{\GlossaryRef{glossary:G109}}

\GlossaryEntry{G109b}{\(\CAlg(\Sp_A)^{\unCori}\)}{$A$-equivariant rings with a chosen unnormalized complex orientation.}{\GlossaryRef{glossary:G109b}}

\GlossaryEntry{G110}{\(L_{\ori,\gl}\)}{The universal unnormalized complex-oriented $\Ab$-global ring.}{\GlossaryRef{glossary:G110}}

\GlossaryEntry{G110b}{\(L_{\ori,A}\)}{The universal unnormalized complex-oriented $A$-equivariant ring.}{\GlossaryRef{cor:oriented-e-infty-lazard-at-each-group}}


\GlossaryEntry{G111}{\((-)_{\gl}\)}{The global realization of an oriented spectral global group law.}{\GlossaryRef{glossary:G110}}


\GlossaryEntry{G113}{\(L^{\Cori}\)}{The universal normalized complex-oriented global group law.}{\GlossaryRef{glossary:G112}}

\GlossaryEntry{G113b}{\(\GGL^{\Cori}\)}{The category of normalized complex-oriented global group laws.}{\GlossaryRef{glossary:G113b}}

\GlossaryEntry{G114}{\(\CAlg(\Spglab)^{\Cori}\)}{$\Ab$-global rings with a chosen normalized complex orientation.}{\GlossaryRef{glossary:G114}}

\GlossaryEntry{G114b}{\(\CAlg(\Sp_A)^{\Cori}\)}{$A$-equivariant rings with a chosen normalized complex orientation.}{\GlossaryPage{page:normalized-equivariant-orientations}}

\GlossaryEntry{G115}{\(L_{\Cori,\gl}\)}{The universal normalized complex-oriented $\Ab$-global ring.}{\GlossaryPage{page:initial-oriented-global-ring}}

\GlossaryEntry{G115}{\(L_{\Cori,A}\)}{The universal normalized complex-oriented $A$-equivariant ring.}{\GlossaryPage{prop:initial-oriented-equivariant-ring}}



\GlossaryEntry{G115d}{\(\mathrm{MX}_1\)}{The universal normalized complex-oriented ring $L_{\Cori,1}$.}{\GlossaryRef{glossary:G115c}}

\GlossaryEntry{G137}{\(t(\epsilon)\)}{The augmentation ideal generator after base change to the identity.}{\GlossaryRef{cor:orientation-of-global-group-law}}

\end{GlossaryTable}

\endgroup

\bibliographystyle{alphaurl}
\bibliography{bibliography_2}
\end{document}